\pdfoutput=1
\documentclass[12pt,letterpaper]{amsart}
\usepackage[margin=1in,headheight=14pt]{geometry}
\usepackage{amsmath,amssymb,amsthm,mathtools,mathrsfs}
\usepackage{lmodern,microtype}
\usepackage{booktabs,tabularx,array,enumitem}
\usepackage[numbers,sort&compress]{natbib}
\usepackage{xcolor,graphicx}
\usepackage[colorlinks=true,linkcolor=blue!45!black,citecolor=blue!45!black,urlcolor=blue!45!black]{hyperref}
\usepackage{doi}
\hypersetup{pdftitle={Sharp lifespan and small-data gradient blow-up for the one-dimensional ion Euler–Poisson system},pdfauthor={Justin Holmer and Katherine Zhiyuan Zhang}}
\hypersetup{bookmarksdepth=2}
\newtheorem{theorem}{Theorem}[section]
\newtheorem{proposition}[theorem]{Proposition}
\newtheorem{lemma}[theorem]{Lemma}
\newtheorem{corollary}[theorem]{Corollary}
\theoremstyle{definition}

\theoremstyle{remark}
\newtheorem{remark}[theorem]{Remark}
\numberwithin{equation}{section}
\title[Sharp lifespan and gradient blow-up for ion Euler--Poisson]{Sharp lifespan and small-data gradient blow-up for the one-dimensional ion Euler--Poisson system}
\author{Justin Holmer}
\address{Brown University}
\author{Katherine Zhiyuan Zhang}
\address{Northeastern University}
\newcommand{\proofcontents}[2]{%
  \par\addvspace{.55\baselineskip}%
  \noindent\textit{Proof of Theorem~\ref{#1}.\enspace #2}\par\nobreak
  \vspace{.12\baselineskip}}
\begin{document}
\begin{abstract}
For the one-dimensional isothermal ion Euler--Poisson system with
Boltzmann electrons, we determine the order of the shortest classical
lifespan on a small unweighted Sobolev ball. For every fixed real
$s\ge4$ and every fixed positive ion sound speed, the infimum over
data of size at most $\delta$ in $H^s\times H^s$ is comparable to
$\delta^{-6}\log(1/\delta)$. The lower bound follows from a relative
energy estimate on intervals of length comparable to $\delta^{-6}$.
For the upper bound we construct a packet whose group velocity
equals the speed of an acoustic characteristic at rest. The packet contracts neighboring
characteristics at rate comparable to $\delta^6$. A localized
perturbation then produces gradient blow-up while density and
velocity remain bounded and density stays positive. The construction
works for every real $s>5/2$.
\end{abstract}
\maketitle

\begingroup
\linespread{1.00}\small
\tableofcontents
\endgroup
\clearpage

\section{Introduction}\label{sec:intro}
We consider positive ion density $\rho$, ion velocity $u$ and electrostatic potential $\phi$ on $x\in\mathbb R$, with
\begin{equation}\label{eq:ep}
 \rho_t+(\rho u)_x=0,\qquad
 u_t+\partial_x\big(\tfrac12u^2+c^2\log\rho+\phi\big)=0,\qquad
 -\phi_{xx}=\rho-e^\phi .
\end{equation}

The constant $c>0$ is the isothermal ion sound speed. The state at
infinity is $(1,0,0)$. Write $n=\rho-1$, so the homogeneous state in
the perturbation variables is $(n,u)=(0,0)$, and put
\[
 \|(n,u)\|_s^2=\|n\|_{H^s(\mathbb R)}^2+\|u\|_{H^s(\mathbb R)}^2 .
\]
The elliptic equation determines the potential from the density.
For $U_0=(\rho_{\rm in}-1,u_{\rm in})$ let $T_{\max}(U_0)$ be the
maximal forward classical existence time in the original variables
of \eqref{eq:ep}. With $c$ fixed, set
\[
 \mathcal T_s(\delta)
   =\inf_{\|U_0\|_s\le\delta} T_{\max}(U_0),
 \qquad
 \mathcal L(\delta)=\delta^{-6}\log(1/\delta).
\]
In the range of our main result, smallness of the norm ensures
positive initial density. We impose no spatial moment, mean
condition or restriction to a single acoustic branch.

\begin{theorem}[Uniform lifespan]\label{thm:lifespan}
Fix $c>0$ and a real $s\ge4$. There are constants $b,C,\delta_0>0$
and $0<\theta<1/100$, depending only on $c,s$, such that for
$0<\delta\le\delta_0$ and $\|U_0\|_s\le\delta$ the solution exists
on $[0,b\mathcal L(\delta)]$ and satisfies
\[
 \inf_{t,x}\rho(t,x)\ge\tfrac12,\qquad
 \sup_{0\le t\le b\mathcal L(\delta)}
       \|(\rho(t)-1,u(t))\|_s \le C\delta^{1-\theta}.
\]
Higher Sobolev regularity of the data persists on this interval.
For every fixed $0\le r<1$ the $H^r\times H^r$ norm stays
bounded by $C_{r,c,s}\delta$ on the same interval.
For each fixed $A>0$ one also has
\[
 \sup_{0\le t\le A\delta^{-6}}\|(\rho(t)-1,u(t))\|_s
    \le C_{A,c,s}\delta
\]
for sufficiently small $\delta$ depending on $A,c,s$.
\end{theorem}

The next theorem gives the opposite bound by a family of initial
data depending on $\delta$.

\begin{theorem}[Compressive instability]\label{thm:breaking}
Fix $c>0$ and a real $s>5/2$. For each sufficiently small $\delta>0$ there are smooth positive-density initial data for \eqref{eq:ep} with $\|(\rho_{\rm in}-1,u_{\rm in})\|_s\le\delta$ and a finite maximal classical time
\[
 T_{\max}\le C_{c,s}\delta^{-6}\log(1/\delta).
\]
The density and velocity stay bounded, the density stays bounded away from zero, and at least one of $u\pm c\log\rho$ has unbounded negative spatial derivative along a sequence approaching $T_{\max}$. In particular the solution passes through any prescribed fixed positive $H^s\times H^s$ size above its launch size while it is still classical.
\end{theorem}

Combining the two theorems gives, for every fixed $c>0$ and $s\ge4$,
\begin{equation}\label{eq:sharp-time}
 \boxed{\displaystyle
 b_{c,s}\,\delta^{-6}\log(1/\delta)
 \ \le\ \mathcal T_s(\delta)\
 \le\ C_{c,s}\,\delta^{-6}\log(1/\delta).}
\end{equation}
For $A,B\ge0$ we write $A\lesssim B$ if $A\le CB$ for a uniform constant
$C>0$, and $A\sim B$ if $A\lesssim B$ and $B\lesssim A$. Subscripts
indicate allowed dependence of the constants. Thus \eqref{eq:sharp-time}
reads $\mathcal T_s(\delta)\sim_{c,s}\mathcal L(\delta)$, with no claim
that the ratio tends to one.

The bounds in \eqref{eq:sharp-time} persist for the infimum over smooth
data. In particular, for $s\ge4$ the solutions of
Theorem~\ref{thm:breaking} satisfy $T_{\max}\sim_{c,s}\mathcal L(\delta)$.
The sharp lower bound for $5/2<s<4$ remains open.

\subsection*{Comparison with earlier work}
For comparison, the elementary energy estimate gives a lifespan
of order at least $\delta^{-1}$ for every $s>3/2$. To see this,
put $h=\log\rho$, $A(D)=(c^2+(1-\partial_x^2)^{-1})^{1/2}$ and
$W_\pm=(u\pm A(D)h)/2$. Then $E_s=\sum_\pm\|W_\pm\|_{H^s}^2$
is equivalent to $\|(n,u)\|_s^2$ near zero. The linear part is
skew-adjoint. The transport commutator, the smoothing of $A(D)-c$
and the quadratic elliptic remainder give
the following bounds by $H^s\hookrightarrow W^{1,\infty}$ and
local continuation (cf.\ \cite{LLS,BCK}),
\begin{equation}\label{eq:elementary-lifespan}
 |\dot E_s|\lesssim_{c,s} E_s^{3/2},\qquad
 T_{\max}(U_0)\gtrsim_{c,s}\|U_0\|_s^{-1}
 \quad (0<\|U_0\|_s\ll1).
\end{equation} The issue in
Theorem~\ref{thm:lifespan} is to bound the cumulative transfer
of energy over much longer intervals.

Earlier long-wave estimates attain the quadratic time on specific
families. The isothermal Cauchy estimate
of Lannes, Linares and Saut \cite[\S10.4.1]{LLS}, specialized to
one-dimensional longitudinal flow, allows independent density and velocity
profiles. For fixed smooth Sobolev profiles $(N,U)$ satisfying their
density bound and initial perturbation
$\varepsilon(N,U)(\sqrt{\varepsilon}\,x)$, their estimate gives physical
time $T\varepsilon^{-3/2}$. A nonzero pair of profiles has physical
$H^s$ size $\delta\sim\varepsilon^{3/4}$, so this already gives a
$\delta^{-2}$ lifespan for that family. Guo and Pu \cite{GuoPu} reach
any fixed multiple of $\varepsilon^{-3/2}$ for suitably prepared
unidirectional data, with the smallness threshold depending on that
multiple. Their warm-ion estimate allows an $H^2$ remainder in the
stretched coordinate about a smooth expansion. The smallness assumption
of Theorem~\ref{thm:lifespan} allows both acoustic branches and arbitrary
distribution of the initial norm among frequencies. For smooth
nonzero profiles as above, \eqref{eq:sharp-time} gives a uniform
existence lower bound of order $\varepsilon^{-9/2}\log(1/\varepsilon)$.
This comparison concerns existence alone. Approximation by a
long-wave equation on that interval would require a separate argument.

At fixed nonzero carrier frequency, Liu and Pu \cite{LP} justify a
nonlinear Schr\"odinger approximation for an ion wave packet by normal
forms and a modified energy. Liu, Lu and Pu \cite{LLP} treat two
counterpropagating packets. For amplitude $a$ and width $a^{-1}$,
both results control the approximation through $T_0a^{-2}$ with
physical Sobolev error $O(a^{3/2})$ under their profile and regularity
hypotheses. A fixed nonzero envelope gives $\delta\sim a^{1/2}$,
so this interval has length of order $\delta^{-4}$ for those data.
The proof of Theorem~\ref{thm:breaking} needs to follow one particular
packet beyond that interval, until its cumulative effect on acoustic
characteristics becomes large.

Dimension and the choice of mobile species also affect the small-data
problem. For the ionic system in two and three dimensions, respectively,
Cui \cite{Cui} and Guo and Pausader \cite{GuoPausader} prove global
existence for small, sufficiently regular, localized, irrotational perturbations
of the constant state. The one-dimensional global theorem of Guo, Han and
Zhang \cite{GuoHanZhang} treats an electron fluid with cubic pressure and
a fixed ion background. In \eqref{eq:ep} the ions move and the electrons
obey the Boltzmann relation.

Liu, Lu and Pu \cite[p.~3]{LLP} ask whether shocks can form near the
constant ion equilibrium in one dimension.
Theorem~\ref{thm:breaking} concerns the loss of classical regularity
for data small in an unweighted Sobolev norm. It leaves open the
subsequent evolution.

For singularity formation, write $R_\pm=u\pm c\log\rho$. In the
isothermal case, Bae, Choi and Kwon \cite[Theorem~1.1]{BCK} assume
small amplitude and energy together with a sufficiently large value of
$-\rho^{-1/2}\partial_xR_+$ or $-\rho^{-1/2}\partial_xR_-$ at one
initial point. They prove finite-time gradient blow-up with bounded
density and velocity. For data close to a steep
Burgers profile in a weighted $C^4$ topology, Bae, Kim and Kwon
\cite[Theorem~1.1]{BKK} obtain the sharp H\"older exponent $1/3$
for both density and velocity at breakdown. For the data of
Theorem~\ref{thm:breaking}, Sobolev embedding gives
$\|\partial_xR_\pm(0)\|_\infty\lesssim_{c,s}\delta$ for both families.
In Theorem~\ref{thm:breaking} the carrier produces compression
dynamically from data small even in a prescribed high Sobolev norm.
The location and profile of its first singularity remain undetermined.

\subsection*{Breakdown at lower regularity}
Smallness in any fixed $H^s\times H^s$ is compatible with finite
classical lifespan, since data small in a higher norm are also small
in that norm. At $s=5/2$ this observation gives the upper bound of
Theorem~\ref{thm:breaking}, including its logarithm. Below $5/2$
one can also concentrate the initial compression in space.
Appendix~\ref{app:low} gives quantitative consequences of the
characteristic identity of Bae, Choi and Kwon \cite{BCK}, together with
the additional arguments needed to determine which norms become large.

For $3/2<s<5/2$ there are smooth compactly supported perturbations of
size $\delta$ with $T_{\max}\sim_{c,s}\delta^{-1/(5/2-s)}$ and
unbounded $H^s\times H^s$ norm at breakdown. This gives a shorter
upper bound than Theorem~\ref{thm:breaking} for $s\le 7/3$ in this
range. For $7/3<s<5/2$ the carrier gives the better of the two upper
bounds for the shortest lifespan. At $s=7/3$ the concentrated examples have
lifespan comparable to $\delta^{-6}$, which already rules out the
logarithmic gain in \eqref{eq:sharp-time} at that index. For
$3/2<s<7/3$ they rule out even a uniform lower bound of order
$\delta^{-6}$. They also exclude a uniform quadratic lower bound
for $3/2<s<2$ and break on the quadratic time scale at $s=2$.

For $s\le 3/2$, arbitrarily small smooth data can lose classical
regularity in arbitrarily short time. For $5/6\le s\le 3/2$ we
give such data for which the $H^s\times H^s$ norm itself diverges
as $t\uparrow T_{\max}$. The proof estimates both the Riemann
invariant and the distance between neighboring characteristics
in the initial label. For $1/2\le s<5/6$ we prove norm inflation. More precisely,
given any $\delta,\tau,M>0$, a smooth solution with initial norm
at most $\delta$ attains norm larger than $M$ before time $\tau$,
while it is still classical. Divergence on a single trajectory in
this range remains a separate question. For $s<1/2$, the smooth
localized examples considered here retain bounded $H^s\times H^s$
norm through their classical lifespan and have a strong trace in that
space at the breaking time, by conservation of energy and a bound on
total variation.

\subsection*{Ideas of the proofs}
Both proofs single out the same frequency. Write
\[
 F(k)=k\sqrt{c^2+(1+k^2)^{-1}},\qquad F'(p)=c,\quad p>0.
\]
The two linear branches have frequencies $\pm F(k)$. At high
frequency the positive branch has limiting group velocity $c$,
which is also its group velocity at $p$. A wave packet near $p$
can therefore interact with the high frequencies over a long
time. The lower bound must control this interaction for arbitrary
data. For the upper bound we arrange for it to compress an
acoustic characteristic.

\smallskip
\noindent\emph{Interaction Morawetz estimates.}
For Theorem~\ref{thm:lifespan} we adapt the method of Ifrim and Tataru
\cite{ITMorawetz,ITFocusing,ITQuasilinear,ITGeneral} for small data
without spatial weights. They pair the balance laws for corrected,
frequency-localized mass and momentum densities, allowing a relative
spatial translation. For two smooth, rapidly decaying densities
transported at constant speeds, the identity \eqref{ls:early-halfline}
at zero translation reads
\[
 (\partial_t+v_i\partial_x)e_i=0
 \quad\Longrightarrow\quad
 \frac{d}{dt}\iint_{y<x} e_1(t,x)e_2(t,y)\,dy\,dx
   =(v_1-v_2)\int e_1e_2\,dx .
\]
For nonnegative densities, integration in time thus bounds their
overlap at the cost of $|v_1-v_2|^{-1}$. In \eqref{eq:ep} we first
have to remove the quadratic transport coupling the acoustic branches.
We incorporate transport by low frequencies into the phase
\eqref{ls:early-primitive} and apply the quadratic normal form
\eqref{ls:early-division} to the remaining terms. Further, the
strictly convex symbols in \cite{ITGeneral} allow decaying curvature,
whereas here $F''$ changes sign. Even widely separated frequencies can
have equal velocities, and $F'(p)-F'(N)\sim_c N^{-2}$ as $N\to\infty$
by \eqref{ls:early-curvature}--\eqref{ls:early-match}. On moderate
bands the mass--momentum pairing \eqref{ls:action} yields the two
terms in \eqref{ls:moderateR}, a squared product derivative with
weight $N^{-3}$ and a sixth power with weight $N^3$. The favorable sign of
the latter requires the computation \eqref{ls:selfdiag}. At higher
frequencies we retain the sign of the energy transfer near the pairs
\eqref{ls:matchregion}--\eqref{ls:oppregion}.

\smallskip
\noindent\emph{Why a logarithm appears in the lower bound.}
Write $X(t)=\|(n(t),u(t))\|_s$. Allow $X$ to reach
$\varepsilon=\delta^{1-\eta}$ for a small fixed $\eta>0$.
The central estimate, \eqref{ls:target}, implies that on every
interval $J=[t_0,t_1]$ of length at most $c_0\delta^{-6}$
within this bootstrap,
\[
 \delta+\sup_{t\in J} X(t)\le C_*(\delta+X(t_0)).
\]
The constants $c_0,C_*$ are independent of $\varepsilon/\delta$.
Consequently one can take a small multiple of $\log(1/\delta)$
such steps before using up the allowed growth. An estimate
on intervals of length $X(t_0)^{-6}$ would lose this conclusion
as soon as the norm started to grow.

Two features of the proof keep the interval length tied to
$\delta$. First, conservation of energy controls the spatial
$L^2$ norm at the initial scale. On intervals of length
$\delta^{-4}$ we use this control to restart dispersive estimates
on fixed bands of nonzero curvature. In particular
Proposition~\ref{ls:datareg} recovers a normalized $L^4_tL^\infty_x$
bound of order $\delta^2$ near $p$, even if the high Sobolev
norm has grown. Estimates for products of waves with separated
velocities control the error in the phase correction, including
the contributions of the inflection bands.

Second, the energy estimate must retain the sign of two
interactions. One involves two compact frequencies near the
matched pair $p,-p$. In the other the compact waves lie on
opposite branches, with moduli near $p$ and the number $q>0$
given by $F(q)+cq=F(p)-cp$. For the high frequency tail we test
the energy transfer both by a constant and by a spatial
primitive of the current near $q$. In the first test each
frequency band must be allowed its own terminal time, since
the band energies can peak at different times. The second test
uses a common interval and permits separate spatial translations.
The distinction enters explicitly in
\eqref{ls:signedtail1}--\eqref{ls:signedtail2}.

\smallskip
\noindent\emph{How the upper bound attains this scale.}
To prove Theorem~\ref{thm:breaking}, we center the packet at the
frequency $p$ defined above.
The prepared envelope travels at $V=c+\nu a^2$.
We average the characteristic velocity over the carrier oscillations
and choose $\nu$ to place an attracting ray where the mean velocity
decreases most steeply on the falling flank of the envelope.
For neighboring rays $X_0(t,\alpha)$ of the
exact carrier, their separation is measured by
\[
 J_0(t,\alpha)=\partial_\alpha X_0(t,\alpha)\sim e^{-\lambda t},
 \qquad \lambda=\lambda_0a^3,\quad \lambda_0>0 .
\]
On the $a^{-2}$ modulation interval the accumulated mean strain
$\lambda t$ is only $O(a)$. To reach $\lambda t=B\log(1/a)$ for fixed
$B>0$, we choose the truncation order of the carrier expansion so that
the residual is $O(e^{-b/a})$ for some $b>0$, then control the
difference from the exact evolution on successive intervals.

We then add a much smaller, localized perturbation to $R_+$ with zero
value and negative slope at the chosen initial point. We follow its
right-going characteristic and compare its normalized slope with the
carrier slope at the same spatial point. After weighting the difference
by a factor comparable to $J_0^2$, its Riccati equation has a positive
quadratic coefficient comparable to $J_0^{-2}$. A time-weighted
physical $L^2$ estimate for the difference of the two solutions and a flux
estimate across opposite characteristics control the integrated forcing
without differentiating the perturbation. The integral of $J_0^{-2}$
then grows large enough to preclude smooth continuation. The combined
data have size $O(\sqrt a)$, so taking $a$ proportional to $\delta^2$
gives the stated upper bound. The perturbation alone stays smooth
for a time much longer than $\mathcal L(\delta)$, as we show in
Remark~\ref{rem:seed-alone}. A separate high-frequency perturbation of
the exact carrier yields fixed-size Sobolev growth while the solution
is still smooth (Corollary~\ref{cor:probe-growth}).

\subsection*{From a wave packet to a steep slope}
\begin{figure}[!ht]
\centering
\includegraphics{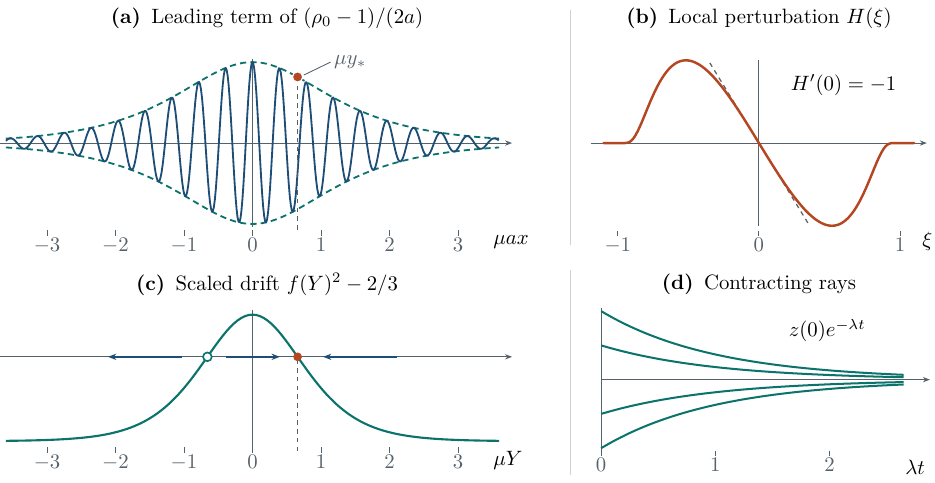}
\caption{\label{fig:launch}The packet and the contracting rays.
The oscillations in (a) are spread out for visibility. The dot
marks the attracting zero of the drift in (c). Panel (b) resolves
the scale $N^{-1}\ll a^{-1}$. Panel (d) shows the linear model
$z(t)=r(t)z(0)$ with $r(t)=e^{-\lambda t}$.}
\end{figure}

Figure~\ref{fig:launch} shows the two spatial scales in \eqref{eq:finish-data}.
By \eqref{eq:packet-first} and \eqref{eq:bright}, the leading density
perturbation is $2a f(ax)\cos(px)$ with $f(y)=\operatorname{sech}(\mu y)$.
On the falling flank, choose $y_*>0$ with $f(y_*)^2=2/3$ and set
$\alpha_0=y_*/a+O(a)$ as in Section~\ref{sec:pump}. Keeping $R_-$
fixed, we add to $R_+$ a perturbation as in \eqref{eq:break-seed}, for example
\[
 w_+(0,x)=\sqrt{\rho_0(0,\alpha_0)}\,E H(\xi),\quad
 \xi=N(x-\alpha_0),\quad
 H(\xi)=
 \begin{cases}
 -\xi e^{-\xi^2/(1-\xi^2)},&|\xi|<1,\\
 0,&|\xi|\ge1 .
 \end{cases}
\]
The reason for this placement is visible in Figure~\ref{fig:launch}(c).
By \eqref{eq:ray-avg} and \eqref{eq:packet-rate}, the leading drift
$a^3D_+(f(Y)^2-2/3)$ changes from positive to negative at $y_*$,
drawing neighboring rays together.

\begin{figure}[!ht]
\centering
\includegraphics{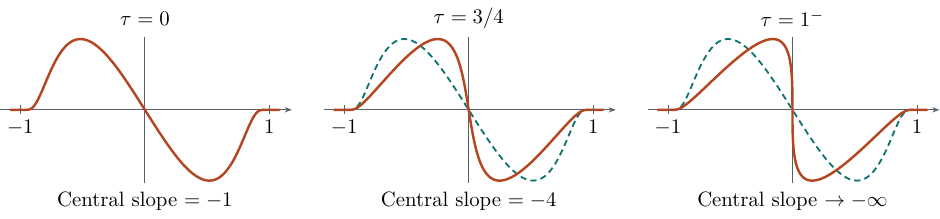}
\caption{\label{fig:steepening}Profiles of the scalar model \eqref{eq:intro-model}
in coordinates $(Nz/r,rw/E)$. The dashed curve omits $w/2$ in the
speed. The solid curve steepens at fixed rescaled height.}
\end{figure}

\noindent
To separate contraction from nonlinear steepening in
\eqref{eq:break-transport}, measure $z$ from the central ray, prescribe
drift $-\lambda z$ and growth rate $\lambda$, and omit the forcing.
Retaining the change $w/2$ in speed gives the scalar model
\[
 w_t+(-\lambda z+w/2)w_z=\lambda w,\qquad
 w(0,z)=E H(Nz),\qquad EN=g_{\rm seed}.
\]
Along each characteristic $(rw)'=0$ and $(z/r)'=w/(2r)$. For $\xi=Nz(0)$,
\begin{equation}\label{eq:intro-model}
 \frac{Nz}{r}=\xi+\tau H(\xi),\qquad
 \frac{rw}{E}=H(\xi),\qquad
 \tau=\frac{g_{\rm seed}}{2}\int_0^t r(s)^{-2}\,ds
 =\frac{g_{\rm seed}}{4\lambda}(r^{-2}-1).
\end{equation}
Since $\min H'=H'(0)=-1$, the first vertical tangent in
Figure~\ref{fig:steepening} occurs at $\tau=1$. Indeed,
\[
 -w_z(t,0)=\underbrace{g_{\rm seed}\,r^{-2}}_{\text{linear amplification}}
             \,\cdot\,\underbrace{(1-\tau)^{-1}}_{\text{nonlinear steepening}},
 \qquad 0\le\tau<1.
\]

\noindent
For Euler--Poisson, \eqref{eq:break-amplification} gives the linear
gain $J_0^{-2}\sim r^{-2}$. For $k_0>0$ as in \eqref{eq:break-kappa},
the Riccati comparison \eqref{eq:break-comparison}--\eqref{eq:break-deadline} gives
\[
 t<\min\{T,T_{\max}\}
 \quad\Longrightarrow\quad
 \frac{k_0}{2}\,\tau(t)
 =\frac{k_0g_{\rm seed}}{4}\int_0^t r(s)^{-2}\,ds<1 .
\]
Thus \eqref{eq:finish-bound} bounds $T_{\max}$. The first singularity
may occur on a different ray, and its profile remains open.

\subsection*{Smallness in weighted spaces}
For fixed $s>5/2$ and $\sigma\ge0$, write
$\|U\|_{s,\sigma}=\|\langle x\rangle^\sigma U\|_s$, where
$\langle x\rangle=(1+x^2)^{1/2}$ and $U=(\rho-1,u)$. The data in
Theorem~\ref{thm:breaking} satisfy
\[
 \|U(0)\|_{s,\sigma}\sim_{c,s,\sigma} a^{1/2-\sigma}.
\]
Indeed the leading density is $2a f(ax)\cos(px)$, and its squared
weighted $L^2$ norm divided by $a^{1-2\sigma}$ converges to
$2\int |y|^{2\sigma}f(y)^2\,dy>0$ by the change of variable $y=ax$
and oscillatory averaging. Fixed physical derivatives preserve the
upper bound since $p$ is fixed. Proposition~\ref{prop:gevrey} gives
an extra factor $a$ for the remaining carrier terms, including their
derivatives and exponential decay in $ax$. The compact perturbation
in the construction of Section~\ref{sec:conclusion} is centered at
$|x|=O(a^{-1})$ and costs $o(\sqrt a)$ in $H^m$ for an integer
$m\ge s$ by \eqref{eq:break-cost}. Its weighted cost is therefore
$o(a^{1/2-\sigma})$. These examples exclude global classical existence
for all data sufficiently small in $\|\cdot\|_{s,\sigma}$ when
$\sigma<1/2$. At $\sigma=1/2$ their initial norms stay bounded away
from zero, and for $\sigma>1/2$ they grow. A global theorem assuming
sufficient smallness with either of these stronger weights, for example
a small first moment, remains compatible with Theorem~\ref{thm:breaking}.
The lower-regularity concentrated examples in Appendix~\ref{app:low}
are supported initially in a fixed compact set and retain their
smallness under any fixed polynomial spatial weight.

\subsection*{Organization of the paper}
The tables on pages~\pageref{sec:lifespan} and~\pageref{sec:pump}
give the main estimates for Theorems~\ref{thm:lifespan}
and~\ref{thm:breaking}, respectively. For the lower bound,
Section~\ref{sec:lifespan} reduces the problem to \eqref{ls:target}.
Sections~\ref{sec:preliminary}--\ref{sec:initial-scale} recover the
initial scale on regular bands. Section~\ref{sec:signed-sources}
isolates two signed sources. Sections~\ref{sec:weak-moment}--\ref{sec:moderate-increment}
control the moderate frequencies and
Sections~\ref{sec:opposite}--\ref{sec:tail-conclusion} the high frequencies.

For the upper bound, Sections~\ref{sec:pump} and~\ref{sec:compression}
reduce breakdown to the three hypotheses of Theorem~\ref{thm:conditional}.
Sections~\ref{sec:compact} and~\ref{sec:comparison} develop the estimates
for \eqref{eq:cm-goals}. Proposition~\ref{prop:physical-two-way-transfer}
couples the carrier and mean frequencies to the remaining spectrum.
Section~\ref{sec:unseeded-propagation} constructs the exact reference,
Section~\ref{sec:constrained-comparison} controls the perturbation,
and Section~\ref{sec:conclusion} completes the proof.
Appendix~\ref{app:low} treats breakdown at lower regularity.

\subsection*{Statement on the use of artificial intelligence}
We studied the work of Guo and Pu \cite{GuoPu}
on the KdV limit in the Gardner--Morikawa frame, and initiated a
project to revisit their analysis, completing an unpublished note
establishing convergence for prepared data using a low/high frequency
decomposition and a singular perturbation analysis of the Hamiltonian
structure. The time scale obtained in that analysis prompted the main
question addressed in the present paper, concerning the lifespan of
small Sobolev data in the original physical variables.
We directed ChatGPT~6.3 Astra to investigate whether gradient blow-up
could be produced from arbitrarily small Sobolev data by combining the
nonlinear Schr\"odinger modulation of dispersive wave packets studied
by Liu and Pu \cite{LP} with the characteristic
analysis of Bae, Choi and Kwon \cite{BCK}.
Once the analysis yielded the lifespan upper bound of order
$\delta^{-6}\log(1/\delta)$, we sought a matching uniform lower bound.
We employed Shatah's method of normal forms \cite{Shatah} and used
ChatGPT~6.3 Astra to help adapt the frequency-localized interaction
Morawetz approach developed by Ifrim and Tataru \cite{ITMorawetz,ITQuasilinear}
for one-dimensional dispersive equations with small, spatially
unweighted initial data.
ChatGPT was also used in the preparation and revision of the manuscript.
The authors have reviewed the mathematical arguments and take
responsibility for the contents of the paper.

\subsection*{Acknowledgments}
J.~Holmer was partially supported by NSF Grant~DMS-2452781.
K.~Z.~Zhang acknowledges support from a Simons Foundation TSM grant.

\clearpage
\addtocontents{toc}{\protect\proofcontents{thm:lifespan}{Uniform lifespan}}
\begingroup
\newcommand{\bb}{\mathcal B}
\newcommand{\nn}{\mathcal N}
\newcommand{\la}[1]{\langle #1\rangle}
\newcommand{\dd}{\,d}
\newcommand{\R}{\mathbb R}
\newcommand{\Ga}{\mathcal G}
\newcommand{\calI}{\mathcal I}
\newcommand{\av}{\mathop{\mathrm{av}}}
\newcommand{\tr}{\mathcal T}
\newcommand{\sd}{\mathcal D}
\newcommand{\ov}{\mathcal X}
\newcommand{\sz}{\mathcal K}
\newcommand{\rt}{\mathcal M}
\newcommand{\ep}{\varepsilon}
\allowdisplaybreaks
\section{Relative growth and the transformed equations}\label{sec:lifespan}

To prove Theorem~\ref{thm:lifespan} we iterate \eqref{ls:step-goal}
on intervals of length $c_0\delta^{-6}$. The right side depends on
the Sobolev norm at the beginning of each interval. Even as this
norm grows, the interval length depends only on the initial size
$\delta$.

The two signed estimates stated in Section~\ref{sec:opposite}
and proved in Section~\ref{sec:tail-conclusion} enter the energy
inequality through the following implications.
\[
 \eqref{ls:signedtail1},\ \eqref{ls:signedtail2}
 \ \xRightarrow{\ \text{Prop.~\ref{ls:tailimp}}\ }\
 \eqref{ls:target}
 \ \xRightarrow{\ \text{Prop.~\ref{ls:red}}\ }\
 \eqref{ls:step-goal}
 \ \Longrightarrow\ \mathcal T_s(\delta)\gtrsim_{c,s}\mathcal L(\delta).
\]
The first implication also uses the mass increment at moderate
frequencies in Proposition~\ref{ls:moderateinc}. Its main inputs
are the recovery of the initial scale in Proposition~\ref{ls:datareg},
the weak moment \eqref{ls:weakone} and the pressure inequality
\eqref{ls:pressureineq}. Proposition~\ref{ls:weakmoment} also gives
the $H^r$ bound for $0\le r<1$.

\begin{center}
\small
\begin{tabularx}{\linewidth}{@{}cXlr@{}}
\toprule
Section & Step in the proof of Theorem~\ref{thm:lifespan} & Estimate & Start p.\\
\midrule
\ref{sec:lifespan} & Relative energy growth on one interval & \eqref{ls:target} & \pageref{sec:lifespan}\\
\ref{sec:preliminary} & Dispersive bounds at the scale $\varepsilon=\delta^{1-\eta}$ & \eqref{ls:initial:Y} & \pageref{sec:preliminary}\\
\ref{sec:initial-scale} & Recovery of the initial scale near $\pm p,\pm q$ & \eqref{ls:dataregsource} & \pageref{sec:initial-scale}\\
\ref{sec:signed-sources} & Separation of the two signed sources & \eqref{ls:mid-two-sources} & \pageref{sec:signed-sources}\\
\ref{sec:weak-moment} & Uniform control of each dyadic band & \eqref{ls:weakone} & \pageref{sec:weak-moment}\\
\ref{sec:pressure} & Local pressure inequality & \eqref{ls:pressureineq} & \pageref{sec:pressure}\\
\ref{sec:moderate-increment} & Relative mass increment on moderate bands & \eqref{ls:modinc} & \pageref{sec:moderate-increment}\\
\ref{sec:opposite} & Upper mass bound assuming the two signed estimates & \eqref{ls:tail-mass} & \pageref{sec:opposite}\\
\ref{sec:tail-conclusion} & Proof of the two signed estimates & \eqref{ls:signedtail1}, \eqref{ls:signedtail2} & \pageref{sec:tail-conclusion}\\
\bottomrule
\end{tabularx}
\end{center}

\noindent\emph{Notation for the lower bound.}
In Sections~\ref{sec:lifespan}--\ref{sec:tail-conclusion} we write
$a=c$ for the fixed ion sound speed. In the carrier construction
beginning in Section~\ref{sec:pump}, $c$ again denotes this speed
and $a$ denotes the small packet amplitude. In the lower bound
estimates the spatial domain is $\mathbb R$, $\|\cdot\|_r$ denotes
the spatial $L^r$ norm, and we write the Sobolev exponent explicitly.

We call a smooth frequency cutoff a \emph{pass} and its region
of constant value one its \emph{plateau}. An enlargement has
plateau containing the support of the original cutoff.
An \emph{upper} wave belongs to the high frequency pair in an
interaction. The terms \emph{lower} and \emph{upper} refer to
frequency magnitude, independently of the branch sign. Throughout
the proof, weights on upper waves are Sobolev weights in frequency.

\subsection{The estimate needed on a single interval}\label{ls:1}
Fix $s\ge4$ and let $U=(n,u)$, $n=\rho-1$, as in
Section~\ref{sec:intro}. For $X(t)=\|U(t)\|_{H^s\times H^s}$ our aim
on each interval $J=[t_0,t_1]$ of a smooth solution satisfying
the smallness assumption below is the implication
\begin{equation}\label{ls:step-goal}
 |J|\le c_0\delta^{-6}
 \quad\Longrightarrow\quad
 \delta+\sup_{t\in J}X(t)\le C_*(\delta+X(t_0)).
\end{equation}
Here $c_0$ and $C_*$ must be independent of $X(t_0)/\delta$. This
allows us to keep the same interval length when $X(t_0)$ grows.
We first reduce \eqref{ls:step-goal} to a bound on the transfer of
energy to the individual frequency bands.

\subsubsection*{Size and time conventions}
To allow a logarithmic number of applications of \eqref{ls:step-goal},
fix $0<\eta<1/100$ sufficiently small, to be specified at the end.
Use the following bounds on the norm and the total time,
\begin{equation}\label{ls:early-scales}
 \ep=\delta^{1-\eta},\qquad
 \mathfrak T=T_*(1+\log(1/\delta)),\qquad T_*=\delta^{-6}.
\end{equation}
Within each interval of length at most $T_*$ we also use shorter
intervals of length $L_0=\delta^{-4}$. On these we recover the
initial size on regular frequency bands in
Proposition~\ref{ls:datareg}.
A \emph{trial} is a smooth solution on an interval $[0,t']$ with
$t'\le\mathfrak T$, $X(0)\le\delta$ and
$\sup_{0\le t\le t'}X(t)\le\ep$.
A smooth solution here has finite norms of every Sobolev order on
compact intervals of existence. Implicit constants must be uniform in
the higher norms and in the length of the prefix. We may use the
conserved bound
\begin{equation}\label{ls:low-energy}
 \sup_t\big(\|U(t)\|_2+\|\phi(t)\|_{H^1}\big)\lesssim_a\delta.
\end{equation}
Indeed the potential is determined on the small branch by contraction
in $H^{s+2}$ using $(1-\partial_x^2)^{-1}$. The functional
\[
 \int\left(\tfrac12\rho u^2+a^2(\rho\log\rho-\rho+1)
       +n\phi-\tfrac12\phi_x^2-e^\phi+1+\phi\right)\dd x
\]
has zero variation in $\phi$ and fluid variations
$u^2/2+a^2\log\rho+\phi,\rho u$. It is conserved by integration by parts.
Substituting $n=-\phi_{xx}+e^\phi-1$ replaces its last five terms
under the integral by $\phi_x^2/2+(\phi-1)e^\phi+1$.
Smallness now gives \eqref{ls:low-energy} by Taylor expansion.

\subsubsection*{A separate time for each frequency band}
To use the energy identity on a single band we integrate up to
the time at which its energy is largest. These times need not
coincide. This is the reason for the separate intervals $J_N$ in
\eqref{ls:signedtail1}. Use smooth real even inhomogeneous dyadic masks $\chi_N$ on the
Fourier side with bounded overlap and a square partition of unity,
$N=1,2,4,\ldots$ with $N=1$ the ball. On a subinterval
$J=[t_0,t_1]$ of length at most $T_*$ we therefore take the
supremum before summation,
\begin{equation}\label{ls:band-maxima}
 E_J^2=\delta^2+\sum_N N^{2s}\sup_{t\in J}
                      \|\chi_N(D)U(t)\|_2^2,\qquad D=-i\partial_x.
\end{equation}
The square partition gives
\[
 \delta^2+\sup_J X^2\lesssim E_J^2
 \lesssim\delta^2+
 \left(\sum_N N^{-2}\right)\sup_J\|U\|_{H^{s+1}\times H^{s+1}}^2.
\]
The extra derivative proves finiteness for smooth solutions.
The trial bound alone does not give $E_J\lesssim\ep$.

\begin{proposition}[Reduction to relative growth]\label{ls:red}
Suppose that for some fixed $\eta$ as above, every trial and
every such $J$ satisfy
\begin{equation}\label{ls:target}
 E_J^2\le C(\delta^2+X(t_0)^2)
      +C\left(\left(\frac{|J|+L_0}{T_*}\right)^{1/4}
                         +r(\delta)\right) E_J^2
\end{equation}
with $r(\delta)\to0$ independently of the trial and $J$.
Then, for sufficiently small $\delta$,
\[
 \mathcal T_s(\delta)\ge b_{a,s}\delta^{-6}\log(1/\delta).
\]
On that interval $X(t)\lesssim\delta^{1-\eta/2}$, density stays
above $1/2$ and all higher Sobolev regularity persists.
\end{proposition}
\begin{proof}
Choose $0<c_0<1$ with $Cc_0^{1/4}<1/4$. If $|J|\le c_0 T_*$,
then for small $\delta$,
\[
 C\left[\left(\frac{|J|+L_0}{T_*}\right)^{1/4}+r(\delta)\right]
 \le Cc_0^{1/4}+C\delta^{1/2}+Cr(\delta)<\tfrac12.
\]
Thus \eqref{ls:target} and \eqref{ls:band-maxima} give
$E_J^2\le 2C(\delta^2+X(t_0)^2)$ and hence
\eqref{ls:step-goal} with a fixed $C_*>1$.
Choose $0<b<\min(1,c_0\eta/(2\log C_*))$.
Cover the trial through $b T_*\log(1/\delta)$ by consecutive intervals
of length $c_0T_*$, shortening the last as necessary. Iterating
\eqref{ls:step-goal} gives
\[
 \delta+\sup X\le 2\delta C_*^{1+(b/c_0)\log(1/\delta)}
                  \le 2C_*\delta^{1-\eta/2}=o(\ep).
\]
Here the trial bound $\sup X\le\ep$ is imposed from time zero
throughout the iteration.
Through $A T_*$ with $A$ fixed we need at most $1+A/c_0$
steps, so the same iteration gives $X(t)\lesssim_{A,a,s}\delta$.

For completeness, $(a\log\rho,u)$ has symmetric transport matrix
with diagonal $u$ and off-diagonal $a$. The elliptic force is locally
Lipschitz on the small $H^s$ ball and tame at higher orders by the
elliptic equation. Symmetric hyperbolic local theory \cite{Kato,IT} thus gives
continuation and persistence on finite intervals as long as $X$
stays small. The strict improvement gives the conclusion for smooth
data. Approximate general data by Schwartz functions in the same closed
ball, using a scalar contraction if necessary. Continuous dependence
on each compact subinterval of the maximal interval passes the improved
bound to the limit, and the same continuation argument applies.
\end{proof}

\subsubsection*{The order of the estimates}
The positive exponents used below are fixed before the iteration.
We reserve a small power $\gamma_s$ for summing high frequencies,
weight the preliminary supremum estimate by $\omega_s$, and use
$\beta_s$ for the decay of products at separated frequencies. We take
\[
 \gamma_s=1/64,\qquad \omega_s=31/12,\qquad \beta_s=s-2\ge2 .
\]
The denominator $T$ of a time norm will be indicated locally.
For any interval $I$ with $|I|\le T$ set
\[
 \av f=T^{-1}\int_I f(t)\dd t,\quad
 [f]_r=(\av |f|^r)^{1/r},\quad
 Y_r(f)=[\|f\|_\infty]_r,\quad Y=Y_2,\quad Z(f)=[\|f\|_1]_2 .
\]
In particular no denominator is changed on taking a shorter prefix.
For the preliminary estimates below, $T\ge\ep^{-4}$ is arbitrary.
They require only the trial size. The finer estimates on
the full prefix use $\mathfrak T$ to propagate a weak first moment in
frequency. Those on $J$ use $T_*$ to measure changes of
individual dyadic masses. Reconstruction on the shorter intervals
uses the denominator $L_0$ and must recover the original data size
from \eqref{ls:low-energy} on each restart. If the latter intervals start
at $t_0$ and partition $J$, shortening only the last, averaging their
bounds costs
\[
 \frac{L_0}{T_*}\left\lceil\frac{|J|}{L_0}\right\rceil
 \le \frac{|J|+L_0}{T_*}.
\]
This explains the extra term in \eqref{ls:target}.

Use $\widehat f(k)=\int e^{-ixk}f(x)\dd x$ with inverse measure
$\dd k/(2\pi)$. A kernel bound denotes total variation of the inverse
Fourier transform of a multiplier in all its input variables.
It permits independent translations before taking products.
Linear substitutions preserve a bound by pushforward. After rescaling
a bounded box, control of finitely many derivatives suffices by
Fourier inversion. More generally a smooth symbol in $d$ variables
supported on volume $V_0$ with derivatives through integer order
$m>d/2$ bounded by $A_0$ has kernel mass $\lesssim_m A_0\sqrt{V_0}$,
by Plancherel and Cauchy with weight $\la{x}^{-m}$.
We use dyadic scales and boundedly many signed patches per scale,
with estimates on fixed smooth enlargements.

\paragraph{Substitution in a density.}
To differentiate a multilinear density we need a bound that is
uniform in the number of terms produced by the substitution. Suppose the raw maximum
bracket is $M$, and a homogeneous vertex of degree at most ten
of the $w$ equation in Subsection~\ref{ls:2} replaces a slot of an old density.
First impose smooth low passes at $C M$ on its effective arguments,
equal to one on all possible sums. If the old kernel costs $K_M$,
the inserted kernel costs at most $C M K_M$. Indeed pullback by
the linear sum map pushes the old kernel forward by its transpose.
Each homogeneous term of \eqref{ls:flux} is a finite sum of products
of constants and $A^{\pm1},L$ on linear forms, by the recursive
elliptic equation. Each multiplier has bounded kernel mass.
The derivative on the inserted sum costs $C M$ by a further
smooth low pass. Products of symbols convolve their kernels.
All these facts apply before inversion in the raw variables,
also on a plane if total frequency is preserved.
To select a largest slot telescope low passes on the raw inputs.
When the total is much smaller than $M$, a second slot of
comparable size can be selected the same way, using a sufficiently
small fixed fraction of $M$. Only boundedly many terms result.

\subsection{Equations and the output phase}\label{ls:2}
We need two forms of the equations. The logarithmic density gives
the same transport velocity in both equations, as required for the
high frequency energy estimate. The density itself puts the nonlinear
terms in divergence form, which we use to construct a phase.

\subsubsection*{The two acoustic branches}
Dividing the continuity equation in \eqref{eq:ep} by $\rho$ gives
\begin{equation}\label{eq:lf-log}
 h=\log(1+n)=\frac{R_+-R_-}{2a},\qquad
 \begin{cases}
 h_t+u h_x=-u_x,\\
 u_t+u u_x=-a^2h_x-\phi_x,\\
 (1-\partial_x^2)\phi=e^h-1-(e^\phi-1-\phi).
 \end{cases}
\end{equation}
At $h=\phi=0$ the last equation linearizes to
$(1+k^2)\widehat\phi(k)=\widehat h(k)$. Thus the linear part of
the potential has multiplier $L=(1-\partial_x^2)^{-1}$, with
symbol $L_k=(1+k^2)^{-1}$. We use the same letter for a multiplier
and its symbol. The linearized system and its left eigenvectors satisfy
\begin{equation}\label{eq:lf-linear}
 \begin{aligned}
 \partial_t\binom{\widehat h}{\widehat u}
 &=-ik\begin{pmatrix}0&1\\ a^2+L_k&0\end{pmatrix}
                   \binom{\widehat h}{\widehat u},\\
 (\lambda,1)\begin{pmatrix}0&1\\a^2+L_k&0\end{pmatrix}
 &=\lambda(\lambda,1)
 \quad\Longleftrightarrow\quad \lambda^2=a^2+L_k .
 \end{aligned}
\end{equation}
Taking both roots in \eqref{eq:lf-linear} and normalizing the
sum of the two waves to recover $u$ yields
\begin{equation}\label{eq:lf-branches}
 \begin{aligned}
 A(k)&=\sqrt{a^2+L_k},\qquad F(k)=kA(k),\qquad \sigma=\pm1,\\
 W_\sigma&=\tfrac12(u+\sigma Ah)
  =\tfrac12 R_\sigma+\tfrac{\sigma}{2}(A-a)h,\\
 u&=W_++W_-,\qquad Ah=W_+-W_- .
 \end{aligned}
\end{equation}
Along the linear flow,
$\widehat W_\sigma(t,k)=e^{-it\sigma F(k)}\widehat W_\sigma(0,k)$.
In particular the energy of Section~\ref{sec:intro} is conserved
by that flow, and for small $X(t)$,
\[
 \sum_\sigma\|W_\sigma\|_{H^s}^2
 =\tfrac12\big(\|u\|_{H^s}^2+\|Ah\|_{H^s}^2\big)\sim X(t)^2 .
\]

To control the velocity and its derivative, let $P_j$ denote the
inhomogeneous dyadic projections, $P_1$ the low pass. By Bernstein,
\begin{equation}\label{ls:early-B}
 B(t):=\sum_{\sigma,\,j\ge1}j\|P_jW_\sigma(t)\|_\infty
 \lesssim X(t)\sum_{j\ge1}j^{3/2-s}\lesssim\ep .
\end{equation}
Here $P_j$ and the sum over $j$ use the dyadic convention of
\eqref{ls:band-maxima}. Both $A^{\pm1}$ are constants
plus convolution with integrable kernels.

\subsubsection*{Group velocities}
The phase estimates use the curvature of $F$. The linear velocity
at zero and the limiting high frequency velocity are different,
\begin{equation}\label{ls:early-curvature}
 \begin{aligned}
 V&=A(0)=F'(0),\qquad
 F'(k)=\frac{a^2+L_k^2}{A(k)},\qquad
 \lim_{|k|\to\infty}F'(k)=a,\\
 F''(k)&=\frac{kL_k^2}{A(k)^3}\{a^2(1-4L_k)-3L_k^2\}.
 \end{aligned}
\end{equation}
The braces increase from $-3a^2-3$ to $a^2$ on the positive axis.
Denote their unique positive zero by $K$. Then $F'$ decreases from
$V$ to $F'(K)$ and increases to $a$, so $0<F'(K)<a<V$.
The inflection at $K$ also enters the radial estimates of Guo and
Pausader \cite[\S2]{GuoPausader} in three dimensions and the linear
dispersive estimates of Miao, Yang and Zhang \cite[(1.14)]{MYZ} about
one-dimensional solitary waves.
There is a unique $p\in(0,K)$ at which the group velocity agrees
with the high frequency limit. At frequency $-q$ on the opposite branch the phase in the frame
of speed $a$ is $-F(-q)+aq$. Since $F(p)-ap>0$ and $F'+a>0$,
there is a unique $q$ with the same phase as the first branch at $p$.
Thus
\begin{equation}\label{ls:early-match}
 F'(p)=a,\qquad F(q)+aq=F(p)-ap,\qquad 0<q<p<K.
\end{equation}
These are the compact frequencies at which the later signed estimates
must resolve interactions with the high tail. We write $v=F'$ for
the group velocity without its branch sign. The letters $p,q$ may
also denote local integration variables or Lebesgue indices.

\subsubsection*{The nonlinear flux}
The equations for $n,u$ in \eqref{eq:ep} read
\[
 n_t=-\partial_x(u+nu),\qquad
 u_t=-\partial_x\big((a^2+L)n+u^2/2+a^2(h-n)+\phi-Ln\big).
\]
As $h=n+O(n^2)$, the linear part is still \eqref{eq:lf-linear}
with $n$ in place of $h$. This time we normalize the sum to recover
$n$. Thus by \eqref{eq:lf-branches},
\begin{equation}\label{ls:early-convert}
 \begin{aligned}
 w_\sigma&=\tfrac12(n+\sigma A^{-1}u),\qquad
 n=w_++w_-,\quad u=A(w_+-w_-),\\
 W_\sigma&=\sigma A w_\sigma+\tfrac{\sigma}{2}A(h-n),\qquad
 \|W_\sigma-\sigma A w_\sigma\|_{H^s}\lesssim\ep^2.
 \end{aligned}
\end{equation}
Applying \eqref{ls:early-convert} to the divergence form of the
equations gives, with $m(t)=\|U(t)\|_\infty$,
\begin{align}
 (\partial_t+i\sigma F)w_\sigma&=\bb_\sigma=-\partial_x\nn_\sigma,\nonumber\\
 2\nn_\sigma&=nu+\sigma A^{-1}
     [u^2/2+a^2(h-n)+\phi-Ln],\nonumber\\
 \|\nn\|_1&\lesssim\ep^2,\qquad
 \|\nn\|_{H^s}\lesssim\ep m,\qquad
 \|\nn_{\ge3}\|_1\lesssim\ep^2 m . \label{ls:flux}
\end{align}
Indeed \eqref{eq:lf-log} gives $\phi=L(n-(e^\phi-1-\phi))$.
The maximum principle gives $\|\phi\|_\infty\lesssim m$, hence
$\|\phi-Ln\|_2\lesssim\ep m$. Tame products give the first two norm
bounds in \eqref{ls:flux}. For the last, the quadratic terms are
determined by
\[
 h-n=-\tfrac12 n^2+O_{L^1}(\ep^2m),\qquad
 \phi-Ln=-\tfrac12 L[(Ln)^2]+O_{L^1}(\ep^2m),
\]
since $\|\phi^2-(Ln)^2\|_1\le\|\phi-Ln\|_2\|\phi+Ln\|_2$.
Inserting \eqref{ls:early-convert} in the quadratic flux and
symmetrizing $nu$ in the two inputs $w_\mu(k),w_\nu(l)$ gives
the ordered coefficient
\begin{equation}\label{ls:early-vertex}
 M_{\sigma\mu\nu}(k,l)=\frac{\mu A(k)+\nu A(l)}4+
 \frac{\sigma}{4A(k+l)}
 (\mu\nu A(k)A(l)-a^2-L_{k+l}L_kL_l).
\end{equation}
The elliptic series follows by iterating
$\phi=L(n-(e^\phi-1-\phi))$. Its degree-$j$ kernel mass is at most $C^j$ by the analytic
scalar majorant $z=y+e^z-1-z$.

For an output annulus $P\gg1$ the last bound in \eqref{ls:flux}
gains $P^{-s}$. Indeed at analytic degree $d$ at least one
input must exceed $cP/d$. Telescope the complement of the product of
smooth low passes on the $d$ slots. Use that input in $L^2$ at cost
$C d^s P^{-s}\ep$, one other in $L^2$ and the rest in supremum.
The polynomial loss sums against the analytic majorant for small $\ep$.

\subsubsection*{The block estimate}
To use dispersion repeatedly, we need a bound in which the time
length of each block balances its initial norm against its source.
Suppose the two-time kernel from spatial $L^1$ to $L^\infty$ is
bounded by $CM^2|t-t'|^{-2/p}$, $p=4$ or $6$. By duality and
fractional integration the homogeneous $L^2$ to $L^p_tL^\infty_x$
bound is $CM$. For a block of length at most $d\le T$ the retarded
bound into this latter space is $CM^2d^{1/2-1/p}$ times the
$L^2_tL^1_x$ source norm by Young's inequality. One can retain the full
time exponent $p$ under repeated restarts. Suppose the energy at
every restart is bounded by $E$. On the given interval of length
at most $T$, let $r(t)$ be the spatial $L^1$ norm of the source
and $Z=[r]_2$. Partition by successive increments $d$ of the
measure $(1+r(t)^2/Z^2)\dd t$, allowing a last shorter piece.
Use ordinary time when $Z=0$. There are at most $3T/d$ intervals,
each with length at most $d$ and source second time norm at most
$\sqrt d Z$. Thus the unnormalized $p$ norm per piece costs
$C(ME+M^2d^{1-1/p}Z)$. Sum $p$th powers, divide by $T$ and take
roots to obtain
\begin{equation}\label{ls:block}
          Y\le Y_p\lesssim ME d^{-1/p}+M^2 d^{1-2/p} Z.
\end{equation}
The first comparison uses the normalized measure of mass at most
one. This choice of intervals is only for the linear estimate.
In particular it leaves the endpoints of the energy tests fixed.

\subsubsection*{Choosing the phase and the quadratic correction}
The quadratic flux \eqref{ls:early-vertex} has coefficient
$-ieP_N(e)M_{\sigma\mu\nu}(k,l)$ in the equation for
$f=P_N w_\sigma$, where $P_N$ is a signed band and $e=k+l$.
Along the free flow, applying $\partial_t+i\sigma F(e)$ to
$\widehat w_\mu(k)\widehat w_\nu(l)$ multiplies the product by $-i\Delta$, where
\begin{equation}\label{ls:early-phase}
 \Delta=\mu F(k)+\nu F(l)-\sigma F(e).
\end{equation}
For $\nu=\sigma$ this phase vanishes at $k=0$, whereas the flux
coefficient need not vanish there. We first incorporate the
interaction with a low frequency in a phase, then apply a quadratic
normal form in the sense of Shatah \cite{Shatah} to the remaining
coefficient. For related phase corrections in the Benjamin--Ono
equation, see Tao \cite{TaoBO} and Ifrim and Tataru \cite{ITBO}.
Here the phase depends on the output frequency $\xi$.

Let $\Pi$ be a smooth enlargement of the band and $\theta$ an even
soft cutoff so small that two shifts by its support preserve the
plateau of $\Pi$ on the band. With $v_\mu=\theta w_\mu$,
\eqref{ls:flux} gives
\[
 \partial_t v_\mu=-\partial_x(\mu A v_\mu+\theta\nn_\mu).
\]
Thus for real coefficients $b_\mu(k,\xi)$ even in $k$, the following
equations for a real phase are compatible. Normalize its value at
$(t,x)=(0,0)$ to zero for each output parameter $\xi$ and take
\begin{equation}\label{ls:early-primitive}
 \Psi_x=\sum_\mu b_\mu(D,\xi)v_\mu,\qquad
 \Psi_t=-\sum_\mu b_\mu(D,\xi)(\mu A v_\mu+\theta\nn_\mu).
\end{equation}
Here $D=-i\partial_x$. To compute the effect of \eqref{ls:early-primitive},
write
\begin{equation}\label{ls:early-transform}
 \calI_t(H)(\xi)=\Pi(\xi)\int e^{-ix\xi+i\Psi(t,x,\xi)}
 H(x,\xi)\dd x,\qquad \widehat{\Ga_t f}=\calI_t(f).
\end{equation}
The frequency $l$ of a tested input need not equal $\xi$. Use
$d_F(x,y)=(F(x)-F(y))/(x-y)$, extended smoothly to $x=y$.
Integration by parts in \eqref{ls:early-transform} gives
\[
 \calI_t((\xi-D)H)=\calI_t(\Psi_x H),\qquad
 F(\xi)-F(l)=(\xi-l)d_F(\xi,l).
\]
Combining $i\sigma(F(\xi)-F(l))$ with the linear part of $i\Psi_t$
therefore gives $iT_{C_\mu(\xi)}(v_\mu,f)$ summed over $\mu$, where
$T_C$ denotes bilinear multiplication by the indicated symbol and
\[
 C_\mu(\xi;k,l)=b_\mu(k,\xi)(\sigma d_F(\xi,l)-\mu A(k)).
\]
Separate its value at $\xi=e$ from the difference. The latter has
a factor $\xi-e$ which gives another $\Psi_x$ on integration by
parts, hence a cubic term. This determines the two symbols
\begin{equation}\label{ls:early-secants}
 \begin{aligned}
 T_{\mu\nu}(k,l)&=\mathbf 1_{\nu=\sigma}\theta(k)P_N(l)C_\mu(e;k,l),\\
 D_\mu(\xi;k,l)&=\frac{C_\mu(\xi;k,l)-C_\mu(e;k,l)}{\xi-e}.
 \end{aligned}
\end{equation}
At $\xi=e$ the quotient is understood by continuity.

We subtract $Q=Q_N(w,w)$ from $f$. By \eqref{ls:early-phase}
and \eqref{ls:early-secants}, cancellation of the remaining
quadratic terms requires
\begin{equation}\label{ls:early-division}
 \Delta\,\operatorname{symbol}(Q_N)_{\mu\nu}(k,l)
 =eP_N(e)M_{\sigma\mu\nu}(k,l)
  -\tfrac12\big(T_{\mu\nu}(k,l)+T_{\nu\mu}(l,k)\big).
\end{equation}
This defines the symbol by division off $\Delta=0$.
For $\nu=\sigma$ the necessary cancellation at $k=0$ is
\begin{equation}\label{ls:early-axis}
 b_\mu(0,l)(\sigma F'(l)-\mu V)=2l M_{\sigma\mu\sigma}(0,l)
 \qquad (P_N(l)\ne0).
\end{equation}
Subsections~\ref{ls:4} and~\ref{ls:5} choose the extension in $k$
and justify the division on compact and high bands respectively.
The resulting exact equation for $z=f-Q$ is
\[
 (\partial_t+i\sigma F(\xi))\widehat{\Ga_t z}=\calI_t(R),
\]
where
\begin{equation}\label{ls:early-source}
 \begin{aligned}
 R={}&-P_N\partial_x\nn_{\sigma,\ge3}-Q_N(\bb,w)-Q_N(w,\bb)\\
 &-i\sum_\mu b_\mu(D,\xi)(\theta\nn_\mu)z
 -i\sum_\mu T_{C_\mu(\xi)}(v_\mu,Q)\\
 &+i\sum_{\mu,\nu}b_\nu(D,\xi)v_\nu T_{D_\mu(\xi)}(v_\mu,f).
 \end{aligned}
\end{equation}
Here $b_\nu(D,\xi)$ acts only on the adjacent factor.

\subsubsection*{Reconstruction and passage to general inputs}
Use $Z_*$ for $Z$ with
the spatial $L^1$ norm replaced by the sum of $L^1_x$ norms of the
parameter suprema of $(N\partial_\xi)^j R$, $0\le j\le4$.
One extra uniform derivative before taking suprema suffices.

Apply $\Ga_t^*$ to the Duhamel formula for
\eqref{ls:early-source} on each block. In \eqref{ls:block} we can use
$E=C\sup_t\|z(t)\|_2$, $Z_*(R)$ and add $Y_p(Q)$, provided
$\Ga_t^*\Ga_t-|\Pi|^2$ has small Schur norm and the two-time bound
holds for this phase. Indeed the former gives the $L^2$ bound on
$\Ga_t$ and absorbs the reconstruction error since the plateau
contains the support of $z$. The source majorant defining
$Z_*(R)$ is fixed before the subdivision. The same phase can be
used on the whole interval.

To justify the parameter norm, the kernel on the source point has
an extra amplitude depending on $\xi$. The one-dimensional oscillatory
integral bound uses only its supremum and total variation. The
equal-time error follows by interpolation from zero phase perturbation
and four scaled integrations by parts when $N|x-y|\ge1$. If each
fixed scaled derivative of the perturbation is bounded by
$\chi N|x-y|$ for $\chi$ small, the resulting kernel is
$O(\chi N\la{N(x-y)}^{-3})$. The short-distance estimate follows
directly. In compact bands below, the width replaces $N$ in these
kernel arguments.

All linear oscillatory integrals can first be computed with Schwartz
input and then extended by the equal-time estimate. More explicitly,
at each fixed band the transformed linear terms define bounded maps
from $L^2_x$ to $L^2_\xi$, also after a bounded smooth coefficient
in $(x,\xi)$ with bounded scaled parameter derivatives is inserted.
For the latter assertion expand the coefficient in a Fourier series
on a slightly larger parameter interval and sum the operator norms.
This applies to $\Psi_t$ and $\Psi_x$ by the primitive equations.
On a compact smooth time interval one may thus pass from Schwartz
approximations of the tested inputs in $C^1_tH^1_x$ to the exact
identity in distributions. The phase is held fixed in this
approximation. For time differentiation with fixed Schwartz input
use the bounded time derivative of the phase, and for general input
use the preceding operator bounds. The multipliers in the quadratic
and higher terms below have finite kernel mass at fixed bands or
converge by the dyadic estimates given there. No spatial moment is
required.

To apply \eqref{ls:block} it remains to estimate $Z_*(R)$ for
the source \eqref{ls:early-source}. Section~\ref{sec:preliminary}
uses the trial size $\ep$. Section~\ref{sec:initial-scale}
recovers the initial scale $\delta$ near $\pm p,\pm q$.
\section{Local currents and preliminary dispersive estimates}\label{sec:preliminary}

We seek the bounds in \eqref{ls:initial:Y} under the sole size
assumption $X(t)\le\ep$. Away from the zeros of $F''$, the
phase in \eqref{ls:early-transform} gives a dispersive estimate
once we control its source. Near $0$ and $\pm K$ we use the
separation of group velocities in \eqref{ls:early-curvature}
to estimate products directly. The two arguments depend on each
other, so we close their estimates together in \eqref{ls:joint}.

\subsection{Local currents and simultaneous estimates}\label{ls:3}
To estimate the cubic terms in \eqref{ls:early-source}, we can
put one input in $L^2_x$ and the other two in a spacetime product.
The kernels allow independent spatial translations. We therefore
measure the product at every fixed relative displacement,
\begin{equation}\label{ls:early-products}
 \|f\|_{\rm av}=(\av\|f\|_2^2)^{1/2},\qquad
 \mathcal P(g,h)=\sup_z\|g(t,x)h(t,x-z)\|_{\rm av}.
\end{equation}
The distinct speeds $F'(0),F'(K),a$ in \eqref{ls:early-curvature}
determine which pairs we measure in \eqref{ls:early-products}.
Fix smooth plateaux $\chi_0$ near zero, real even, and $\chi_+$ near
$K$, together with its reflection. Use small fixed widths.
Set
\[
 l_\mu=\sqrt A\,\chi_0 w_\mu,\qquad
 g_\mu=\chi_+ w_\mu.
\]
Choose a fixed dyadic $P_0$ well above these bands. For the weighted
tops $f_N=N^s P_NW_\lambda$, take $N\ge N_0$ sufficiently large
relative to $P_0$ with signed projections and both labels. Define
\begin{align*}
 \sd&=\ep^{-2}\sum_{\sigma,P\ge P_0}
                  P\big(Y(P_Pw_\sigma)+Y(P_P W_\sigma)\big),\\
 \ov^2&=\ep^{-6}\left(
 \sum_{N,\lambda,h}\mathcal P(f_N,h)^2+
 \sum_{\mu,\nu}\mathcal P(g_\mu,l_\nu)^2\right),
\end{align*}
where $h$ ranges over $l_\mu,g_\mu,\overline{g_\mu}$ for both
signs of $\mu$. We use a smooth dyadic
partition with fixed enlargements. Choose a compact regular set
away from $0,\pm K$ covering the transition collars of the
plateaux and all remaining frequencies through a large fixed
multiple of $N_0$, apart from smaller inner plateaux.
Write $\rt_0$ for one plus the sum of $\ep^{-2}Y$ on smooth
regular masks of $w$ with plateaux on this set. The outer radius may
be increased by any fixed factor. Set
$\sz=1+\sd+\ov+\rt_0$. These numbers are finite on the trial.

We will show
\begin{equation}\label{ls:joint}
 \ov^2\lesssim\sz,\qquad
 \rt_0+\sd\lesssim 1+\sz^{1/3},\qquad
 \sz\lesssim 1 .
\end{equation}
Indeed the first two bounds imply
\[
 \sz\lesssim 1+\sz^{1/2}+\sz^{1/3},
\]
which gives the last. We prove the bound on $\ov$ here using
local conservation laws, that on $\rt_0$ in Subsection~\ref{ls:4}
and that on $\sd$ in Subsection~\ref{ls:5}. We will
also obtain the same bound as for $\rt_0$ for any additional fixed
compact regular masks, without increasing $\sz$.

\subsubsection*{Translated products}
For any fixed compact filtered input $h$ from $w$ or $W$ we have
\begin{equation}\label{ls:prod}
          \left(\sum_N\mathcal P(f_N,h)^2\right)^{1/2}
                       \lesssim\ep^3\sz .
\end{equation}
Indeed split it by the original plateaux, fixed regular masks, and
higher passes. For regular and higher masks use the spatial supremum
at each time and sum the top energies before time integration. For
the original plateaux use the definition and convolution. By \eqref{ls:early-convert}, conversion
between $w$ and $W$ costs $O(\ep^2)$ in $H^s$ and hence $O(\ep^3)$
in this estimate, also for conversion on the weighted top itself.
Normalized derivatives, translations and further bounded-mass
multipliers may depend on $N$ by Minkowski and the shift supremum
at fixed $N$. For each measured top enlargement resolve it into a
fixed number of adjacent bands. Any additional bands at the lower
edge use $\rt_0$ on that band against energy on $h$. The bound holds
also for the sum of passes of $h$ above $P_0$ with up to one
derivative, by $\sd$. For that sum use the common time-dependent
sum of derivative suprema, even for further restrictions depending
on $N$.

\subsubsection*{Compact mass and signed momentum}
Use the density $|g_\mu|^2$ with flux having sesquilinear symbol
$\mu d_F(k,l)$ and output $k-l$. For the low waves use the single
signed density $\sum_\mu\mu l_\mu^2$ and flux
$\sum_\mu T_{d_F(k,-l)}(l_\mu,l_\mu)$, now with output $k+l$.
Indeed the multipliers of $\partial_x$ acting on the fluxes
cancel the linear time derivatives since
\[
 (k-l)d_F(k,l)=F(k)-F(l),\qquad
 (k+l)d_F(k,-l)=F(k)+F(l).
\] We claim that each density and flux admits cubic
corrections $e_3,j_3$ such that the corrected pair $e,j$ has
\begin{equation}\label{ls:curr}
 \|e,j\|_1\lesssim\ep^2,\quad
 \|e_3,j_3\|_1+\|e_3,j_3\|_\infty\lesssim\ep^3,\quad
 \|\partial_t e+\partial_x j\|_1\lesssim\ep^4 .
\end{equation}

Write $a_\lambda(k,l)$ for the symmetric quadratic density coefficient
on two $w_\lambda$ inputs. For the complex mass use
$(\chi_+(k)\chi_+(-l)+\chi_+(-k)\chi_+(l))/2$ at $\lambda=\mu$,
zero otherwise. For the low pair use
$\lambda\sqrt{A(k)A(l)}\chi_0(k)\chi_0(l)$.
Inserting the quadratic part of \eqref{ls:flux} into either slot
and symmetrizing the three inputs gives the source $iB_3$ with
\begin{equation}\label{ls:early-B3}
 B_3=-\tfrac23\sum_i (k_j+k_l)a_{\sigma_i}(k_i,k_j+k_l)
                        M_{\sigma_i\sigma_j\sigma_l}(k_j,k_l).
\end{equation}
Here the sum uses the three choices of exterior slot $i$ and
$\{i,j,l\}=\{1,2,3\}$. Write $p=\sum k_i$ for the total frequency
in this calculation and $\Phi=\sum\sigma_i F(k_i)$. The free
derivative of a density contributes $-i\Phi C_3$ and the derivative
of a flux contributes $ipJ_3$. Thus the required symbols solve
\begin{equation}\label{ls:early-current}
 B_3-\Phi C_3+pJ_3=0.
\end{equation}
First restrict to $p=0$, where the flux cannot contribute.
We obtain $C_3^0=B_3/\Phi$ on this plane. This is smooth with bounded
ordinary derivatives. At the zero singleton of mixed labels the
exterior singleton row vanishes and the other rows cancel by
reflection. The phase divided by that frequency is up to sign
a positive secant plus $A$. With equal labels the same cancellation
holds at each axis. Divide successively by all three frequencies.
The remaining phase is nonzero at the origin by the cubic term,
on the axes away from zero by $F'(k)<V$ for $k\ne0$, and elsewhere
by strict subadditivity on the positive axis. At infinity a nonzero
row forces one compact exterior leg. For equal high labels divide
through by the exterior frequency, using $A(k)>a$ on its compact
range and convergence of the high secant to $a$. Opposite high
labels give a divisor of the order of the high size. These divisions
give all stated derivative bounds by the segment formula.

Extend $C_3^0$ to $C_3$ by replacing the third frequency by
$-k_1-k_2$, multiplying by a smooth even cutoff on $p$ equal to one
near zero and symmetrizing. By \eqref{ls:early-current} the flux is
$J_3=(\Phi C_3-B_3)/p$.
All ordinary derivatives including order zero are bounded. On the
cutoff strip write $\Phi C_3$ using the on-plane numerator plus
the phase difference times the on-plane quotient. The difference
is bounded with its derivatives since $F'$ has bounded derivatives.
Divide by a segment near zero, and outside the strip use
$-B_3/p$. The corrections with symbols $C_3,J_3$ are real and
cancel the cubic source.

On maximum input bracket $M$ the kernel mass of either symbol is
$O(M^{3/2})$ by Cauchy and Plancherel with two ordinary derivatives
in three variables. Telescope smooth low passes to place a largest
input on an annulus. In supremum this input costs
$C\ep M^{1/2-s}$, in second norm $C\ep M^{-s}$.
Use a further second norm for spatial first norm estimates.
Differentiating the cubic nonlinearly inserts a field of $H^{s-1}$
size $O(\ep^2)$. Even when largest, the resulting cost in
first norm sums by $\sum_M M^{5/2-s}<\infty$. The higher flux in
the original quadratic law costs $O(\ep^3)$ in second norm
before pairing. This proves \eqref{ls:curr}.

We use a support property of the corrections. At least one input
is on a slightly enlarged mask of its current. This holds for
$B_3$ by the exterior leg, for the on-plane quotient by continuity,
and for the extension and flux by choosing the strip sufficiently
thin. Split successively by smooth masks to mark such a leg, either
inside the original plateau or on a regular collar. The union
property suffices. A collar leg has $Y\lesssim\ep^2\rt_0$.

\subsubsection*{High sources}
The high frequency estimates need the transport velocity $u$
on both branches. Commuting $A$ past $u$ in
\eqref{eq:lf-log}--\eqref{eq:lf-branches} gives
\begin{equation}\label{ls:early-transport}
 (\partial_t+i\lambda F)W_\lambda=-u\partial_xW_\lambda+G_\lambda,
 \quad G_\lambda=-\lambda[A,u]h_x/2-\partial_x(\phi-Lh)/2.
\end{equation}
We use \eqref{ls:early-B} to bound
$\|u\|_{W^{1,\infty}}+\|h\|_{W^{1,\infty}}\lesssim B$ and claim
\begin{equation}\label{ls:tame}
 \|G_{\lambda,\ge j}\|_{H^s}\lesssim \ep B^{j-1},\quad j=2,3,4.
\end{equation}
Indeed $A-a$ has order minus two. For the commutator apply the tame
bound to $uh_x$ in $H^{s-2}$ and to $u(A-a)h_x$ in $H^s$.
For the potential use $\phi=L(e^h-1-(e^\phi-1-\phi))$ and
$\|\phi\|_\infty\le\|h\|_\infty$. Subtracting its successive Taylor
terms gives remainders of order $j$ bounded by $CB^j$ in supremum
and $C\ep B^{j-1}$ in $H^{s+2}$. For example, with $p_1,p_2$
the first two homogeneous terms, the quartic remainder from the square
uses $\phi^2-p_1^2-2p_1p_2=2p_1(\phi-p_1-p_2)+(\phi-p_1)^2$.
For the cube use the factorization of $\phi^3-p_1^3$. These estimates
use tame products and $s-2>1/2$.

For later insertions we also record the bound without a time gain,
\begin{equation}\label{ls:analytic:high}
 \|G_{\lambda,\ge r}\|_{H^s}\lesssim_{a,s,r}\ep^r,\qquad 5\le r\le8 .
\end{equation}
Indeed the commutator is quadratic in $(h,u)$. The map
$(h,\phi)\mapsto\phi-L(e^h-1-(e^\phi-1-\phi))$ from
$H^s\times H^{s+2}$ to $H^{s+2}$ is analytic near zero by
the Sobolev algebra estimate, with derivative in $\phi$ equal
to the identity there. The Taylor remainder of $\phi(h)$ after
degree $r-1$ therefore costs $O(\ep^r)$ in $H^{s+2}$, which
allows the derivative in the force.

Apply $N^sP_N$ to \eqref{ls:early-transport}. This gives
\begin{equation}\label{ls:early-RN}
 (\partial_t+i\lambda F+u\partial_x)f_N=R_N,\quad
 R_N=N^s(P_NG_\lambda-[P_N,u]\partial_x W_\lambda).
\end{equation}
Then
\begin{equation}\label{ls:hsrc}
  \|R_N\|_{\ell^2_N L^2_{\rm av}}\lesssim\ep^3\sz,\qquad
  \sum_N\av\|S_N\|_1\lesssim\ep^4\sz,\quad
  S_N=2\Re(\bar f_N R_N)+u_x|f_N|^2 ,
\end{equation}
where the first norm uses $\|\cdot\|_{\rm av}$ before the square sum.
For the commutator with $u$ below $cN$, only $W_{\sim N}$
contributes. Expand the advector difference along the segment.
The kernel first moment $O(N^{-1})$ cancels the derivative cost $N$,
and the translated derivative of $u$ paired with the top uses
\eqref{ls:prod}. With advector $u_J$ at $J\gtrsim N$, in the inner
projection pair the weighted $J$ advector with the differentiated
field. In the outer product the differentiated projection uses
$\sd$. Sum with $(N/J)^s$ by dyadic convolution. For the latter
product, use the common derivative supremum and the instantaneous
square sum of weighted advectors.

The quadratic $G$ terms are linear combinations of
\[
 \partial_x L(h^2-(Lh)^2),\qquad (A-a)(u h_x),\qquad u(A-a)h_x .
\]
For maximum input $J\gtrsim N$ use the weighted $J$ input and
\eqref{ls:prod} on the other. The only large derivative on $J$ before
output smoothing costs $O(J/N^2)$, so $(N/J)^{s-1}$ suffices.
Higher terms cost $C\ep^3$ by \eqref{ls:tame}. Thus the first
bound holds separately for projected $G$ and the commutator.
The second follows by Cauchy using \eqref{ls:prod} also on $u_x$.
The high mass law has density $|f_N|^2$, flux given by the
sesquilinear $\lambda d_F$ plus $u|f_N|^2$, and source $S_N$.

\subsubsection*{Pairing currents}
The interaction Morawetz estimate of Colliander, Keel, Staffilani,
Takaoka and Tao \cite{CKSTT} and the one-dimensional identities of
Planchon and Vega \cite{PV} and Colliander, Grillakis and Tzirakis
\cite{CGT} are precedents for this argument. Following Ifrim and
Tataru \cite[\S5]{ITMorawetz}, we pair the high law with either
compact current and separately pair the two compact currents. For $\partial_t e_i+\partial_x j_i=S_i$
the half-line primitive has the useful property that its spatial
derivative recovers the second density at the prescribed shift.
Integration by parts gives the interaction identity for two balance
laws (see also Golse and Perthame \cite[\S2]{GolsePerthame}),
\begin{equation}\label{ls:early-halfline}
 \begin{aligned}
 &\frac{d}{dt}\int e_1(x)\int_{-\infty}^{x-z}e_2(y)\dd y\dd x\\
 &\quad=\int\big[j_1(x)e_2(x-z)-e_1(x)j_2(x-z)\big]\dd x\\
 &\qquad+\int\!\int_{y<x-z}\big[S_1(x)e_2(y)+e_1(x)S_2(y)\big]
          \dd y\dd x .
 \end{aligned}
\end{equation}
Consequently the absolute value of the time average of the flux
difference in \eqref{ls:early-halfline} is bounded by the endpoint
mass products divided by $T$ plus the averaged first norms of
the sources multiplied by the opposite masses, uniformly in $z$.
For the high pairing the sum in $N$ costs
\[
 C(\ep^4/T+\ep^6\sz)
\]
by \eqref{ls:curr}, \eqref{ls:hsrc} and the instantaneous square sum.
This also bounds the compact pairing without that sum.

Replace high, fold and low secants by $a,F'(K),V$ respectively.
On the high signed patch the error kernel costs $O(N^{-2})$ by
rescaling. On a compact patch of width $r$ it costs $O(r)$ by the
segment formula. By Cauchy on the two translated pairs these
contribute arbitrarily small multiples of the corresponding squared
product suprema, choosing $r$ small and then $N_0$ large. The
transport term adds a factor $O(\ep)$ against a quadratic
compact density. The main coefficients for the low law are
$V-\mu v$, with $v$ the signed speed of the opposing current,
all positive. For a fold against a high mode orient the sign by
the nonzero velocity difference. The sum of positive terms
controls the separate shift suprema up to a fixed factor.

In a cubic correction paired with a high quadratic term, put
the marked compact leg against a translated weighted top by
\eqref{ls:prod}. Use the second top in energy and both remaining
inputs in supremum. For large maximum bracket $M$ one of the latter
is largest, giving the summable $M^{2-s}$ with kernel cost.
The same estimate applies to the extra transport flux by the
trial supremum. In a compact pairing, the marked leg in the
inner plateau pairs with the other current's leading wave by
$\ep^3\ov$. On a collar use its $Y$ bound and energy on that wave.
Of the remaining three fields put a largest spare cubic input
in energy and the other two in supremum. The kernel sum now
costs $\sum M^{3/2-s}$. In each case the averaged error is
$O(\ep^6\sz)$. Products of two cubic corrections use
\eqref{ls:curr} directly. Thus after absorption
$\ov^2\lesssim\sz$, the first inequality of \eqref{ls:joint}.

\subsection{Regular compact outputs}\label{ls:4}
For the regular part of \eqref{ls:joint} we need a bound uniform
on each fixed compact band away from $0,\pm K$. We keep track of
the cost of approaching these three points because estimating the
source in \eqref{ls:early-source} requires a slightly larger band.
Write $L_*$ for a large parameter, unrelated to the elliptic $L$.
Fix an outer radius $R_0$ above the compact masks needed for
$\rt_0$ and above $10P_0$. Take a smooth mask $m_{L_*}$ equal
to one on
\[
  1/L_*\le |k|\le R_0,\qquad ||k|-K|\ge1/L_*,
\]
supported with half the two exclusions and twice the outer
radius, with polynomial derivative costs. Define
$M_{L_*}=1+\ep^{-2}\max_\sigma Y(m_{L_*}w_\sigma)$.
We claim that for some fixed $A_0,C,B_0>1$ and small $\epsilon>0$,
\begin{equation}\label{ls:rec}
 M_{L_*}\le C L_*^{A_0}\left[1+(\sz+M_{B_0 L_*})^{1/3}\right],
 \qquad L_{\min}\le L_*\le\ep^{-\epsilon}.
\end{equation}

Use a polynomial number of signed patches of inverse polynomial
width, with both the spectral enlargement and the two soft
shifts still separated from zero and the folds by $1/(4L_*)$.
At an input axis the phase in \eqref{ls:early-phase} satisfies
\[
 \Delta(k,l)=k\big(\mu A(k)-\sigma d_F(k+l,l)\big)
 \qquad(\nu=\sigma).
\]
Since $V-F'(\xi)\gtrsim L_*^{-2}$ on the enlarged band, we can
solve \eqref{ls:early-axis} and extend the result constantly in $k$,
\begin{equation}\label{ls:early-compact-phase}
 b_\mu(\xi)=\frac{2\xi M_{\sigma\mu\sigma}(0,\xi)}
                    {\sigma F'(\xi)-\mu V}.
\end{equation}
This gives polynomial bounds for the coefficients of
\eqref{ls:early-primitive}.
In the kernel with $\tau=t-t'$ the perturbation to
$(x-y)\xi-\sigma\tau F(\xi)$ has all needed ordinary derivatives
bounded by $C L_*^A\ep(|x-y|+|\tau|)$ by the primitive equations.
In the cone $|x-y|\le C_0|\tau|$ preserve the curvature gap
$\gtrsim L_*^{-1}|\tau|$ by reducing $\epsilon$.
Outside use the first derivative bound for $|\tau|\ge1$,
and otherwise the trivial bound. Hence \eqref{ls:block} holds
with $p=4$ and polynomial cost, including equal-time absorption.
All polynomial exponents $A$ here are fixed independently of the
iteration depth.

\paragraph{Division at the input axes.}
The $Q$ kernel of \eqref{ls:early-division} has polynomial cost as well. On bounded input
boxes the only zeros are input axes with the other sign
matching the output. Divide the numerator and phase there by
the vanishing input, using the choice of $b$ and the velocity
gap. Away from inverse-polynomial axis strips, for matching signs
use $x(A(x)-A(2x))$ with $x$ the smallest magnitude in the triad.
Mixed labels admit the singleton division from Subsection~\ref{ls:3}.
At large opposing inputs keep $e$ as coordinate and use $1/k$
on the other slot. For equal signs the limiting phase is
$e(\mu a-\sigma A(e))$, with inverse polynomial gap, and
opposite signs allow division by $k$ first. The ratios extend
smoothly in the reciprocal coordinate past infinity with
polynomial bounds on any fixed derivatives, by
$F(k)=ak+O(k^{-1})$ with a smooth reciprocal expansion.
Subtract the limiting symbol times a high pass. The remainder
has summable $O(L_*^A/H)$ kernel bounds on large dyads $H$ by
rescaling in $k$ and $e$. The polynomially bounded interior uses
ordinary Fourier inversion. These observations justify the
claimed cost, including the soft and parameter derivatives.

\paragraph{The transformed source.}
In \eqref{ls:early-source} all terms of degree at least four
cost $C L_*^A\ep^4$ in the starred first norm pointwise.
Indeed $\|\bb_{\ge j}\|_{H^{s-1}}\lesssim\ep^j$ for $j=2,3$,
and two second norms suffice for products. The higher flux on
the compact output uses two energies and at least two suprema.
The cubic terms have measure kernels of polynomial cost with
at most one derivative on an input. Split each slot into
frequencies below $2c/L_*$, within $2c/L_*$ of a fold, high
passes above $P_0$ and the remaining regular part through
$m_{B_0 L_*}$. Make $c$ small and then $B_0$ large. A high or
regular slot gives
$C L_*^A\ep^4(\sd+M_{B_0 L_*})$ in $Z_*$ by its averaged
supremum and two energies. A fold and a low slot give
$C L_*^A\ep^4\ov$ by their translated product and a third
energy. The derivative costs at most a fixed constant on
these two narrow slots. Three low inputs are excluded by support.

For three fold inputs the possible output centers are $\pm K$
and $\pm3K$. The former are excluded. At the latter the absolute
temporal sum at the centers is $F(K)$ or $3F(K)$ and
$F(K)<F(3K)<3F(K)$. Divide the cubic by
$-i(\sum\sigma_jF(k_j)-\sigma F(\xi))$ with the external
parameter held fixed, on a small enlargement of the actual
output and spectral patch. The divisor has a fixed gap by the
choice of widths. Subtract the resulting $\calI_t(H)$ from
$\widehat{\Ga_t z}$. Its free derivative cancels this source.
Each nonlinear substitution costs $C L_*^A\ep^4$ in the
starred first norm, as does $\Psi_t H$. The spectral second
norm and reconstructed supremum of the correction are
$O(L_*^A\ep^3)$ by compact support. No parameter derivative
of an absolute primitive is required.

Thus the corrected source has $Z_*$ at most
$C L_*^A\ep^4(\sz+M_{B_0 L_*})$. Apply \eqref{ls:block} with
$d=\min(T,\ep^{-4}(\sz+M_{B_0 L_*})^{-4/3})$,
restoring $Q$ at cost $C L_*^A\ep^2$. In fact, for $S=\sz+M_{B_0L_*}$ the two costs in
\eqref{ls:block} have the same order,
\[
 \ep d^{-1/4}=\ep^2 S^{1/3},\qquad
 d^{1/2}\ep^4 S=\ep^2 S^{1/3},
\]
since $T\ge\ep^{-4}$ and $S\ge1$. This proves \eqref{ls:rec}.
Divide by $1+\sz^{1/3}$ and iterate, bounding the next
factor by the maximum of one and the next normalized value
raised to $1/3$. The product of polynomial constants is finite
since $\sum_j3^{-j}\log(B_0^j L_*)<\infty$. From a fixed starting
value the last trial bound $O(1+\ep^{-1})$ is raised to
$3^{-j}$ with $j\gtrsim\log(1/\ep)$ and is harmless.
This proves the asserted bound for $\rt_0$ and any fixed regular
mask by enlarging $R_0$ in this argument.

\subsection{A phase with a growing low frequency cutoff}\label{ls:5}

To estimate $\sd$ in \eqref{ls:joint} we must sum the bound
over high frequencies with one derivative. The small input may now
grow with the output. For a matching large label the divisor in
\eqref{ls:early-division} is $k(\mu A(k)-\sigma d_F(k+l,l))$.
The gap between $A(k)$ and the limiting velocity $a$ shrinks like
$\la{k}^{-2}$. We retain $A(k)$ in the phase coefficient to account
for this gap.

For signed \(P\gg1\), fix a sufficiently small constant \(\lambda_0>0\) and let \(R=\lambda_0 P\) and \(\theta_R(k)=\theta(k/R)\), one through $R$, zero above \(2R\). Choose the relative parent masks first and make \(\lambda_0\) small enough for two soft shifts to stay on their connected signed enlargement. The small constant is fixed before subdividing the parent into any narrow cells.
Take $P$ sufficiently large. To extend \eqref{ls:early-axis} evenly
in $k$, replace $k+\xi$ by $\xi$ in the output multipliers of
$M_{\sigma\mu\sigma}(k,\xi)$ in \eqref{ls:early-vertex}. This gives
\[
 \begin{aligned} \widetilde M_\mu(k,\xi)&=\frac{\mu A(k)+\sigma A(\xi)}4+
 \frac{\sigma}{4A(\xi)}
       \big(\mu\sigma A(k)A(\xi)-a^2-L_\xi^2 L_k\big),\\
 b^{\rm old}_\mu(k,\xi)&=\frac{2\xi\widetilde M_\mu(k,\xi)}
                        {\sigma F'(\xi)-\mu A(k)} .\end{aligned}
\]
The resulting coefficient is real and even in $k$ and matches
\eqref{ls:early-compact-phase} at zero. At large output we want
the leading phase to be linear in $\xi$ so that it does not affect
the second derivative test. In the formula above the substitution
$(A(\xi),F'(\xi),L_\xi)=(a,a,0)$ gives
\[
 2\widetilde M_\mu\ \longmapsto\ \mu A(k),\qquad
 b^{\rm old}_\mu\ \longmapsto\
           \xi\,\frac{\mu A(k)}{\sigma a-\mu A(k)}.
\] Let $\zeta$ be smooth even, one on the unit ball and zero outside
the doubled ball. With $b_{\mu,0}(k)=\mu A(k)/(\sigma a-\mu A(k))$
use the primitive \eqref{ls:early-primitive} with
\[
 b_\mu(k,\xi)=\xi b_{\mu,0}(k)+\zeta(k)
            \big(b^{\rm old}_\mu(k,\xi)-\xi b_{\mu,0}(k)\big).
\]
Thus the nonlinear dependence on the spectral parameter is kept
only at bounded soft frequencies.

In all symbol estimates with soft input write \(J=1\) for the bounded ball and otherwise \(|k|\sim J\), \(J\lesssim R\). Bounds include fixed derivatives in the scaled variables \(k/J,\xi/P\) and \(l/P\) for a high argument $l$. The denominator has size comparable to \(J^{-2}\) for matching signs and to 1 otherwise, by \(F'(\xi)=a+O(P^{-2})\) and \(A(k)-a\sim\langle k\rangle^{-2}\). We have
\begin{equation}
 b_\mu(k,\xi)=\xi\,b_{\mu,0}(k)+O(P^{-1})\mathbf1_{|k|\le2},\qquad
 |b_{\mu,0}(k)|\lesssim J^2 .                                        \label{ls:phasea}
\end{equation}
Indeed replace \(A(\xi),F'(\xi),L_\xi\) by \(a,a,0\) respectively inside the ratio. The denominator variation costs \(O(P^{-2}J^4)\) after inversion in $b^{\rm old}$, and this error is retained only for bounded $J$. All differentiated bounds follow by rescaled differentiation on these boxes.

For a derivative of the phase in $t$ or $x$ the linear-in-\(\xi\) coefficient is \(O(\ep)\) in supremum. Sum \(C\ep J^{5/2-s}\) using the trial and \(\|\mathcal N\|_{H^s}\lesssim\ep^2\). The remainder after \eqref{ls:phasea}, with scaled parameter derivatives, is
\[
          O(P^{-1}\ep)
\]
by the fixed support of the remainder. These bounds apply to increments between \((t,x),(t',y)\) after multiplication by \(|t-t'|+|x-y|\). Thus in the physical cone $|x-y|\le C_0|t-t'|$ the phase curvature in the scaled parameter has perturbation \(O(P^{-1}\ep|t-t'|)\) against the gap \(\gtrsim P^{-1}|t-t'|\). Outside the cone the linear coefficient is small and the first derivative dominates. At equal time the full scaled perturbation costs \(O(P\ep |x-y|)\) using the unsplit bound \(|b|\lesssim PJ^2\). This proves the two-time and inversion estimates with \(M=C P^{3/4}\), \(p=4\), including the Schur absorption. No absolute primitive bound is used.

\subsubsection*{The quadratic correction}

In \eqref{ls:early-secants} the secant differs from $a$ by \(O(P^{-2})\), so $C$ has size \(O(P)\) and $D$ size \(O(1)\) on each $J$, including scaled derivatives. The argument also applies to $C$ acting on $Q$ with $l$ on the slightly enlarged high band.

For the two inputs at scale $P$ and smaller bracket \(J\lesssim P\), the kernel of the quadratic correction $Q$ now has mass bounded by
\begin{equation}
                   C c_J,\qquad
 c_J=\begin{cases}J^2&\text{through the plateau},\\
                   PJ& J\gtrsim R .
      \end{cases}                                                     \label{ls:phaseb}
\end{equation}
Use the second case on all transition dyads. When the large input label differs from \(\sigma\) and \(J\ll P\), the gap is \(\gtrsim P\) and the numerator \(O(P)\). For matching large label, \(e=k+l\) and \(|k|\le R\), the numerator is
\[
  eP_P(e) M_{\sigma\mu\sigma}(k,l)-
  eP_P(l)\widetilde M_\mu(k,e)
       \frac{\sigma d_F(e,l)-\mu A(k)}{\sigma F'(e)-\mu A(k)} .
\]
This formula is for $b^{\rm old}$. The new coefficient
adds to the numerator at most $O(P^{-1}J^2)$ on $|k|\ge1$,
and adds nothing below. Indeed the discarded part of the old
coefficient costs $O(P^{-1}J^4)$ for matching signs and
$O(P^{-1})$ otherwise. It is multiplied by the secant gap
of size $O(J^{-2})$ or $O(1)$ respectively. Hence the extra
term is $O(J)$ with scaled derivatives. On bounded $k$ it is
$O(|k|/P)$, as needed in the later principal coefficient.
The mask difference is \(O(J/P)\), the $M$ difference is \(O(J/P)\) or smaller by the explicit vertex, and the ratio differs from one by \(O(J^3/P^3)\) by the second derivative of $F$. Thus the numerator is \(O(J)\). The gap is \(k(\mu A(k)-\sigma d_F(e,l))\) of magnitude at least \(c/J\) on annuli. On the bounded ball factor $k$ by smooth division first, using vanishing for every $l$ at zero and the same derivative estimates. The resulting estimates hold with all fixed scaled derivatives. On transition dyads $C$ costs $P$ and the gap is as before. For $R\lesssim J\lesssim P$ outside the cutoff, rescale both inputs by their sizes. For equal signs the phase has magnitude $\gtrsim J^{-1}$ by strict subadditivity with gap at least $x(A(x)-A(2x))$ for the smallest triad magnitude $x$. Its scaled derivatives cost $O(J^{-1})$ after subtraction of the linear part. For mixed signs factor the singleton frequency, leaving a positive sum of $A$ and a secant up to sign. This also gives the requisite derivatives by subtracting the linear part of $F$. For maximum dyad $H\gg P$ use coordinates $e/P,k/H$. With opposite labels the phase has size comparable to $H$. Otherwise $F(k)+F(e-k)=ae+O(P/H^2)$ with scaled derivatives by the secant formula. Thus the phase is of size comparable to $P^{-1}$ or $P$. The numerator costs $O(P)$, so Fourier inversion here gives mass $O(P^2)$.

It follows that
\[
 \|Q\|_2\lesssim\ep^2 P^{-s},\qquad
 \|Q\|_\infty\lesssim\ep^2 P^{1/2-s}.
\]
Indeed \(c_J\lesssim J^2\) throughout, with constants depending on \(\lambda_0\), since the second range requires \(J\gtrsim\lambda_0 P\).
Thus \(\sum c_J J^{1/2-s}\lesssim 1\), and
\(P^2\sum_{H\gg P} H^{1/2-2s}\lesssim P^{-s}\).
Apply output Bernstein. In particular the restart bound
\(C\ep P^{-s}\) applies without any upper cutoff on $P$.

\subsubsection*{One bound for the source kernels}
Write $R_P$ for the amplitude $R$ in \eqref{ls:early-source} on this parent.
At degree $d\ge3$ fix the dyads of the raw inputs, ordered by
bracket $H\ge J\ge L\ge J_4\ge\cdots$.
With any fixed number of scaled parameter derivatives, the
kernel mass is at most
\begin{equation}\label{ls:rawkernel}
          C^d H J^2 L^{2\mathbf1_{d\ge4}},\qquad H\gtrsim P/d .
\end{equation}
In fact the raw spatial sum lies on the parent up to at most two
soft shifts. In $Q$ either the output or a singleton with a soft
companion is measured. A nonlinear insertion preserves the group
sum. The $C$ term or a projected soft flux adds at most one shift
to $Q$, and the $D$ term adds two to $f$. This argument concerns the
amplitude before multiplication by the exponential.

The direct flux costs $CP$. In a substitution into $Q$ one
argument omits a chosen largest raw child. Thus the smaller
effective bracket $I$ is at most $CdJ$. When the larger
bracket is comparable to $P$, sum $I^2$ through $CdJ$. When
the brackets are both $A\gg P$ sum the kernel mass $CP^2$
over $A\lesssim dJ$, using $P^2\lesssim A^2$. The differentiated
group costs at most $CdH$. The same sums apply to $T_C(v,Q)$
since the $C$ coefficient costs $CP$ at the fixed raw soft bracket.
Projection of a group translates its children together.
The analytic vertices cost at most $C^d$ as in Subsection~\ref{ls:2}.

For the nonlinear primitive derivative against $f$, the soft
group has bracket at most $CdJ$. Either it omits the largest
slot or the remaining $f$ is itself comparable to $P$. Sum the
cost $CPI^2$ on these brackets. The same bound applies to
the $b$ slot in $(bv)T_D(v,f)$, where $D$ has constant cost
at the fixed other soft bracket.

Finally consider the nonlinear primitive derivative times $Q$.
Let $A\ge B$ be the brackets of the two singleton children of
$Q$, and $D$ the largest bracket in the disjoint flux group. The
former coefficient costs $CB^2$ including in the opposing case.
Since $A\gtrsim P$, the projected soft bracket $I$ is at most
$Cd\min(A,D)$. The product $B\min(A,D)$ is the product of
the two smallest of $A,B,D$, hence at most $JL$. Summing
$CPI^2 B^2$ proves \eqref{ls:rawkernel} since this term has
degree at least four. Fixed powers of $d$ and the choices of
marked slots are absorbed in the degree constant. For all
series sums select only the three largest labels, breaking
ties by slot number, at a cost at most $d^3$. Sum the remaining
brackets independently, without ordering their slots.

\subsubsection*{The first time estimate}
We first show
\begin{equation}\label{ls:firstforcing}
          Z_*(R_P)\lesssim\ep^4\sz P^{1-s}.
\end{equation}
At degree three take the $H$ and $L$ inputs in a translated
product of normalized second norm $C\ep^3\sz H^{-s}L^{-1}$.
For bounded $L$ use \eqref{ls:prod} with the linear conversion
of the upper, whose quadratic error suffices by the trial.
For $L\ge P_0$ use the derivative sum in $\sd$ with the
instantaneous $H$ energy. The $J$ energy is $C\ep J^{-s}$,
so the remaining sums are bounded by
$\sum_J J^{2-s}\sum_{L\le J}L^{-1}$ on inhomogeneous dyads.
At $d\ge4$ take $H$ and $J$ in energy, all others in trial
supremum. The $J$ and $L$ exponents are $2-s$ and $5/2-s$.
In both cases sum $H^{1-s}$ for $H\gtrsim P/d$ at cost
$C_s d^{s-1}P^{1-s}$ and use convergence of the series.
An extra scaled parameter derivative before the fundamental
theorem of calculus gives the supremum inside the spatial
norm. This proves \eqref{ls:firstforcing}. On taking
\[
 d=\min(T,\ep^{-4}P^{-7/3} \sz^{-4/3})
\]
\eqref{ls:block} and reconstruction now give
\begin{equation}\label{ls:early-high-four}
 Y_4(P_P w_\sigma)\lesssim\ep^2[
 P^{3/4-s}+\sz^{1/3}P^{4/3-s}+P^{1/2-s} ] .
\end{equation}
Indeed the forcing
and homogeneous costs have the same power before \(-s\), since
\(3/2+1-7/6=3/4+7/12=4/3\).
The estimates of the phase, correction and source above apply to every sufficiently large $P$. All three powers are summable with one derivative. The conversion to $W$ adds \(C\ep^2 P^{1/2-s}\) before the derivative. The finite initial segment above $P_0$ uses the regular estimate of Subsection \ref{ls:4}. This completes \eqref{ls:joint}.

\subsection{Fourth norms and inflection bands}\label{ls:6}\label{ls:sec:long}

We need fourth time norms on bands with nonzero curvature and a
weaker second time norm near $\pm K$. We first work at scale $\ep$.
Proposition~\ref{ls:datareg} will recover $\delta$ on the regular
compact bands.

Use \eqref{ls:joint} on any subinterval of length at most
$L_{\ep}=\ep^{-4}$ with denominator $L_{\ep}$. Only the trial size
enters at the start of the interval. The current endpoints cost at
most $C\ep^4/L_{\ep}$, which is admissible in Subsection~\ref{ls:3}.

For $V_J=P_Jw_\mu$ or $P_JW_\mu$ at large $J$, and $V_{\rm reg}$
any fixed compact pass of either field away from $0,\pm K$, we have
\begin{equation}\label{ls:initial:Y}
 Y(V_J)\lesssim\ep^2 J^{4/3-s},\qquad
 Y_4(V_J)\lesssim\ep^2 J^{4/3-s},\qquad
 Y_4(V_{\rm reg})\lesssim\ep^2 .
\end{equation}
The first bound follows from \eqref{ls:early-high-four} on every high dyad.
Subsection~\ref{ls:9} will improve the exponent to $1-s$ after a compact product estimate. We will also use the weaker powers $3/2-s$ and $3-s$, respectively.
For the high dyads the $Y_4$ estimate already follows from
Subsection~\ref{ls:5} after absorbing the
joint bound. For fixed regular passes use \eqref{ls:block} with
$p=4$ on the intervals of denominator $L_\ep$, using the
source of Subsection~\ref{ls:4} and its fixed cubic correction when needed.
The restoration costs $O(\ep^2)$ in supremum. For $W$ also use
the instantaneous $H^s$ error $O(\ep^2)$ in conversion.
Summing fourth powers on at most $2T/L_\ep$ intervals proves
the result with denominator $T$. Further filters of bounded
kernel mass are allowed.

\subsubsection*{Inflection bands}
We first improve the averaged supremum on the folds. For a fixed
smooth compact mask $m$ supported away from zero we claim
\begin{equation}\label{ls:compactfive:fold}
                  Y(mw_\lambda)\lesssim_m\ep^{3/2}.
\end{equation}
Away from the folds the regular estimate already gives $O_m(\ep^2)$.
Choose small signed neighborhoods of $\pm K$ where $|F'''|$ is bounded
below, and let $X$ be the sum of $Y$ for smooth masks on these
neighborhoods with smaller inner plateaux, on both branches.

Use the compact output phase \eqref{ls:early-compact-phase}.
Although $F''(\pm K)=0$, the derivative of the braces in
\eqref{ls:early-curvature} does not vanish there.
Choose the spectral enlargement and the two soft shifts small enough
to stay away from zero. The quadratic kernel estimates apply since
$V-F'(\xi)$ has a fixed gap there. In particular the restart second
norm is $O(\ep)$ and $Y(Q)\lesssim\ep^2$. In the physical cone
$|x-y|\le C_0|t-t'|$ the perturbation of the third phase derivative
is $O(\ep|t-t'|)$ by the primitive equations. Thus the third
derivative test gives the kernel bound for $p=6$ in \eqref{ls:block}.
Outside the cone use the first derivative for $|t-t'|\ge1$ and the
trivial bound otherwise. Equal-time inversion is unchanged.

At fixed spectral parameter each cubic term of the transformed source
has spatial output in the chosen band plus at most two soft shifts.
Indeed the numerator defining $Q$ allows one shift, and a product
with a soft input or a soft projected flux adds at most one more.
The last term of \eqref{ls:early-source} adds two shifts to the projected field.
Thus at least one of the three inputs is a fixed distance from zero.
Mark such a slot by smooth cutoffs. Its averaged supremum costs
$C(X+\ep^2)$ by the fold plateaux, the regular estimate on the
remaining compact set including the collars, and the high derivative
sum. The other two inputs cost $C\ep$ each in energy. The possible
single derivative on an input is allowed in all three placements.
The same compact kernel bounds apply after parameter differentiation.
Higher terms cost $O(\ep^4)$, whence
$Z_*(R)\lesssim\ep^2X+\ep^4$. Taking $d=c\ep^{-3}$ in
\eqref{ls:block} gives
\[
 X\lesssim c^{-1/6}\ep^{3/2}+c^{2/3}(X+\ep^2)+\ep^2 .
\]
Absorb with $c>0$ small to prove \eqref{ls:compactfive:fold}.

For any fixed $r>0$ we can therefore use a common time function
$U_r(t)$ satisfying
\begin{equation}\label{ls:compactfive:envelope}
                (\av U_r^2)^{1/2}\lesssim_r\ep^{3/2}.
\end{equation}
It dominates the suprema of smooth passes of $w$ away from $(-r,r)$
on a prescribed compact set, with uniform bounds on their symbol
derivatives. Use a finite cover by fold and regular masks. Include
also $\sum_{\lambda,M\gg1} M^{\omega_s}\|P_M w_\lambda(t)\|_\infty$, which
is admissible by \eqref{ls:initial:Y} and $s\ge4$. Further smooth
low-pass restrictions of bounded kernel mass are allowed.
\section{Separated velocities and recovery of the initial scale}\label{sec:initial-scale}

On a fixed regular band the last estimate in \eqref{ls:initial:Y}
allows a loss of $(\ep/\delta)^2$. To remove this loss we restart
the dispersive estimate on each interval of length at most
$L_0=\delta^{-4}$. Near $\pm p,\pm q$, apply \eqref{ls:block}
with fourth time exponent. For the transformed wave $z$ in
\eqref{ls:dataregsource} it suffices to show
\[
 L_0^{-1/4}\sup_t\|z(t)\|_2\lesssim\delta^2,\qquad
 L_0^{1/2}Z_*(R)\lesssim\delta^2 .
\]
Conservation in \eqref{ls:low-energy} supplies the initial scale
for the first term. For the second we improve the product estimates
for waves with separated velocities before returning to the source
in Proposition~\ref{ls:datareg}.

\subsection{A filtered law for two upper waves}\label{ls:7}\label{ls:sec:upper}

The estimate \eqref{ls:prod} gives a product of size $\ep^3$.
For the separated velocities in Proposition~\ref{ls:transverse}
we need $\ep^4$. The leading term in \eqref{ls:early-halfline}
is a squared product. Against a compact mass of size $\ep^2$,
we therefore seek the improvement
\[
 \sum_N\av\|S_N\|_1\lesssim\ep^4
 \quad\longrightarrow\quad
 \sum_N\av\|\partial_t e_N+\partial_xj_N\|_1\lesssim\ep^6 .
\]
The first bound is \eqref{ls:hsrc} with \eqref{ls:joint}. To gain
the other two powers of $\ep$ we correct the cubic terms after
restricting the total output frequency of the current.

Fix a real even smooth cutoff $\Theta$, supported on $|p|\le P_*$ and
equal to one near zero. Its plateau will contain the frequencies of the
quadratic tests used against the law. The filter on the whole current
will allow us to put a total derivative on a fixed convolution.

\begin{lemma}[Filtered current for two upper waves]\label{ls:upper:law}
Let $s\ge4$ and take the trial with $T\ge\ep^{-4}$ and bounded
$\sz$. For $N\ge N_1$ sufficiently large, let $m=m_N,n=n_N$ be
possibly complex masks on $|\xi|\sim N$, uniformly smooth in $\xi/N$.
On one branch $\lambda$ put
\[
 U_m=N^s m(D)W_\lambda,\qquad U_n=N^s n(D)W_\lambda,\qquad
 E_N=U_mU_n,\qquad J_N=\lambda T_{d_F(\xi,-\eta)}(U_m,U_n).
\]
We use unbarred frequencies, so $n(\xi)=\overline{m(-\xi)}$ gives the
mass. There are cubic corrections such that
\begin{align}
 e_N&=\Theta(D)E_N+e_{3N},&
 j_N&=\Theta(D)(J_N+uE_N)+j_{3N},\nonumber\\
 \sup_t\sum_N\|(e_N,j_N)(t)\|_1&\lesssim\ep^2,&
 \sum_N\av\|\partial_t e_N+\partial_xj_N\|_1&\lesssim\ep^6 .
 \label{ls:upper:est}
\end{align}
Each correction is a sum of translated products of two weighted
fields $H^s\widetilde P_H W_\sigma$ on comparable enlarged upper bands
and one unweighted field $\widetilde P_J W_\mu$ at bracket $J\lesssim H$.
The two upper labels may differ. For $H\gtrsim N$ the kernel mass per
choice of scales is bounded by
\begin{equation}\label{ls:upper:kernel}
                         C (N/H)^{2s-1}J^2 .
\end{equation}
There are boundedly many terms per choice, and the estimates are
bilinear in fixed finite seminorms of the two masks. If their supports and their reflections have a
margin $\gamma$ inside prescribed enlarged bands in scaled frequency,
each cubic summand can be arranged to retain a slot of label $\lambda$
on one of those enlarged bands. The constants then lose at most a
fixed power of $\gamma^{-1}$.
\end{lemma}

\begin{proof}
For enlarged upper waves $U_H$ write
$A_H(b)=\mathcal P(U_H,b)$. We may take $N_1$ large enough that
all upper bands below are measured, including fixed enlargements
and largest children of products of up to four fields giving output
at $N$. By \eqref{ls:prod}, \eqref{ls:hsrc} and the trial,
\begin{align*}
 (\partial_t+i\sigma F+u\partial_x)U_H&=R_H,\qquad
 \sup_t\sum_H\|U_H(t)\|_2^2\lesssim\ep^2,\\
 \sum_H\big(\|R_H\|_{\rm av}^2+A_H(b)^2\big)&\lesssim\ep^6 .
\end{align*}
Here $b$ can be any of $W,w,u,h$ with up to one derivative.
The product bound allows $H^{-1}\partial_x$ on $U_H$.
The commutator proof of \eqref{ls:hsrc} applies to the enlarged masks.
For an undifferentiated field $b$ from this list and a pass at $J$
or above $cJ$ with $c>0$ fixed, we also have
\begin{equation}\label{ls:upper:pair}
 \left(\sum_H A_H(\partial_x^d b_{\gtrsim J})^2\right)^{1/2}
       \lesssim\ep^3 J^{3/2+d-s},\qquad d=0,1 .
\end{equation}
Indeed sum the high suprema with $d$ derivatives by \eqref{ls:initial:Y}
and take the instantaneous upper square sum before time integration.
Bounded $J$ use the preceding product estimate. Further bounded-mass
filters may depend on the scales by the translation supremum at each
$H$. In particular two translated pairs in an averaged spatial first
norm can be estimated separately in $\|\cdot\|_{\rm av}$ and then
summed by Cauchy in $H$.

\subsubsection*{The cubic source}
By the transport equation \eqref{ls:early-transport}, before
applying $\Theta(D)$ the source of $(E_N,J_N+uE_N)$ is
\[
 u_x E_N+U_n N^s(mG_\lambda-[m,u]\partial_x W_\lambda)
            +U_m N^s(nG_\lambda-[n,u]\partial_x W_\lambda).
\]
To express the logarithmic density in these variables,
\eqref{eq:lf-branches} gives
$h=\sum_\alpha d_\alpha(D)W_\alpha$ with $d_\alpha(q)=\alpha/A(q)$.
The quadratic coefficient inside the first parenthesis, divided by
$i$, on $(q,\alpha),(r,\beta)$ is the sum of the projection
commutator, the $A$ commutator and the quadratic potential,
\begin{equation}\label{ls:early-mask}
\begin{aligned}
 B_m(q,r)={}&-r[m(q+r)-m(r)]\mathbf1_{\beta=\lambda}\\
 &-\tfrac{\lambda}{2}r[A(q+r)-A(r)]d_\beta(r)m(q+r)\\
 &-\tfrac14(q+r)L_{q+r}(1-L_qL_r)d_\alpha(q)d_\beta(r)m(q+r).
\end{aligned}
\end{equation}
Indeed the quadratic potential in $G_\lambda$ is
$-\partial_x L(h^2-(Lh)^2)/4$. With third slot $(t,\gamma)$ the
cubic source divided by $iN^{2s}$ is the labeled symmetrization of
\begin{equation}\label{ls:early-upperraw}
 q\mathbf1_{\beta=\gamma=\lambda}m(r)n(t)
 +\mathbf1_{\gamma=\lambda}\big(n(t)B_m(q,r)+m(t)B_n(q,r)\big).
\end{equation}
As in \eqref{ls:early-current}, a zero of the phase on the
zero-output plane requires a zero of the source. At $(x,-x,0)$
with equal labels on the two nonzero slots, the symmetrized
sum in \eqref{ls:early-upperraw} vanishes. A zero exterior input is excluded. The differentiated
advector term and the two commutators vanish. In the potential
the mask factor after adding both insertions is
$m(x)n(-x)+n(x)m(-x)$, even in $x$. The remaining factor is odd
under interchange of the two nonzero slots. This uses no reality
condition on the symbols.

\subsubsection*{Division on the output plane}
Localize the symmetrized coefficient by smooth dyads. On the strip
$|p|\le P_*$ in total frequency, an exterior slot has size $N$, so
the two largest brackets are comparable, say of size $H\gtrsim N$.
The third has bracket $J\lesssim H$. After permutation write the
variables and coordinates as
\[
 x,y,k,\qquad X=x/H,\quad K'=k/J,\quad p=x+y+k,\quad y=p-x-k.
\]
Denote the localized coefficient by $B$ and the temporal phase by
$\Phi=\lambda_1 F(x)+\lambda_2 F(y)+\mu F(k)$. A superscript zero
means restriction to $p=0$ with $x,k$ fixed. The shift of $y$ is
absorbed by a fixed enlargement.

With the required fixed derivatives in $X,K',p$ one has
$|B|\lesssim(H/N)J$. For $H\gg N$ the exterior is $k$ at $J\sim N$.
The interior sum is $p-k$, independent of $X$, and individual
interior projections at $N$ vanish. Thus the cost is at most $CH$.
For $H\sim N\sim J$ the same bound follows directly since the
projected interior sum is large. For $H\sim N\gg J$ a differentiated
small input costs $CJ$. For a small advector against a large input,
write the mask difference as $q\int_0^1m'(r+tq)\dd t$, gaining $J/N$.
The high $A$ difference costs $O(H^{-2})$ by subtracting $a$.
The last row of \eqref{ls:early-mask} has a differentiated elliptic inverse.
These arguments hold throughout the segment to $p=0$.

To cancel the filtered source we need
\begin{equation}\label{ls:early-filtered}
 \Theta(p)B-\Phi C+pJ_{\rm corr}=0,\qquad
 \Phi^0 C^0=B^0 .
\end{equation}
The quotient $C^0=B^0/\Phi^0$ costs $C(H/N)J^2$ with scaled derivatives.
Indeed for $H\gg J$ opposite upper labels give a gap of order $H$.
For equal upper labels,
\[
 \Phi^0/k=\mu A(k)-\lambda_1\int_0^1 F'(x+tk)\dd t .
\]
For matching signs its magnitude is comparable to $J^{-2}$ since
$F'<a$ on the high segment. Subtract $a$ from both speeds for the
derivative bounds. The other sign gives a fixed gap. On the bounded
ball divide $B^0$ by $k$ by a segment using the zero just proved.
For $H\sim J$ all three frequencies are large. Equal labels give
a gap $\gtrsim H^{-1}$ by the subadditive lower bound
$v(A(v)-A(2v))$ at the smallest magnitude $v$, and derivatives cost
$O(H^{-1})$ after removing the linear part. Mixed labels give the
singleton times a positive sum of speeds, up to sign.

For $0<\gamma<1$ choose a real even cutoff $\theta$ equal to one near
zero and supported in $|p|<c\gamma$ inside the plateau of $\Theta$.
The constant $c$ is small and fixed. For the density and flux use
$N^{2s}$ times the respective symbols
\[
 C=\theta(p)C^0,\qquad
 J_{\rm corr}=\theta(p)\left(\frac{\Phi-\Phi^0}{p}C^0
                                    -\frac{B-B^0}{p}\right)-\frac{\Theta(p)-\theta(p)}{p}B.
\]
These solve \eqref{ls:early-filtered}. The first divided difference
is a high secant, the second a segment average of $\partial_pB$.
The last quotient vanishes near zero. Both symbols retain the bound
for $C^0$ up to a polynomial loss in $\gamma^{-1}$. In the raw
numerator a measured exterior singleton of label $\lambda$ occurs
in each term. On the plane the quotient retains this union of
supports by continuity. In the extension that singleton moves by
at most $c\gamma$, and the exterior term uses the raw singleton.
One can select the slot by telescoping smooth enlarged cutoffs,
with the same type of loss. The volume estimates use the
unpartitioned symbol if no slot is to be selected. Fourier inversion in the
three displayed coordinates and extraction of $H^s$ from each upper
give \eqref{ls:upper:kernel}. For the density invert $C^0$ in $X,K'$
before the convolution by $\theta(D)$. The same estimate holds
for the first absolute moment in the translation dual to $X$.
Ten scaled derivatives of each original mask suffice for these
inversions and segment divisions. Summing \eqref{ls:upper:kernel} in
$N\lesssim H$ costs $C_sJ^2$. With two upper energies and the
spare supremum $C\ep J^{1/2-s}$ the cubic masses therefore sum to
$O(\ep^3)$. The quadratic and transport bounds follow from the
energy square sum and bounded secant kernels on upper bands.

\subsubsection*{Nonlinear derivative of the cubic density}
Insert fixed enlarged projections equal to one on the three supports
before differentiating. The upper projections may be chosen independently
of $N,J$ at each $H$. In the following costs we include the factor
$J^2$ after summation in $N$. An upper remainder $R_H$ costs
$C\ep^6 J^{7/2-s}$ after Cauchy in $H$, by pairing the remaining
upper with the $J$ field using \eqref{ls:upper:pair}.

Keep the transport on the third slot together with the two
upper transports. Inside the fixed outer convolution write the
translated product as $U_z V v_b$ with $U_z=U_H(x-z/H)$,
$V$ the other upper at $x$, and
$v_b=(\widetilde P_J W_\mu)(x-b/J)$. For the third projection
write its equation with $u\partial_x$ on the left. Its commutator
will be estimated separately. The three transports together give
\begin{align*}
 &-\partial_x(uU_zVv_b)+u_x U_zVv_b\\
 &\quad-(u(x-z/H)-u(x))(\partial_x U_z)V v_b
       -(u(x-b/J)-u(x))U_z V\partial_xv_b .
\end{align*}
The total derivative lands on the fixed outer convolution.
The differences give first moments in the two scaled coordinates
and a translated derivative of $u$ by a segment. They pay the
derivatives of the measured fields. Use \eqref{ls:prod} on $u$ or its
derivative against one upper, and \eqref{ls:upper:pair} on the
normalized $J$ slot against the other. The cost is
$C\ep^6 J^{7/2-s}$.

For the third-slot commutator with advector below $cJ$ the
differentiated wave is at $J$. The first kernel moment pays that
derivative, with a derivative transferred to the advector.
For advector above $cJ$ put the high decay on the advector and
use \eqref{ls:prod} on the differentiated wave. This works in
both terms of the commutator. In each case pair against the two
uppers as before. The ball needs only \eqref{ls:prod} on both
slots. For the remaining quadratic terms the operators
$u(A-a)h_x$ and $\partial_x L(h^2-(Lh)^2)$ cost no derivatives.
For $(A-a)(u h_x)$ the output contributes $O(J^{-2})$ on
an annulus, paying the possible derivative on a child above
$cJ$ in \eqref{ls:upper:pair}. At least one child exceeds $cJ$
on a $J$ annulus and the other permits one derivative by
\eqref{ls:prod}. These bounds also cost $C\ep^6 J^{7/2-s}$.
All pairings use fixed shifts before integration.

For the cubic part only the potential contributes. Its outer derivative
acts on $L$, so the symbol has bounded kernel mass. Keep a marked child
above $cJ$ in supremum $C\ep J^{1/2-s}$, pair a second with one
upper and use a trial supremum and an upper energy on the two remaining
fields. On the ball omit the marking. This gives $C\ep^6J^{5/2-s}$.
The same bound follows for higher orders by two upper energies and
$\|\widetilde P_JG_{\mu,\ge4}\|_\infty\lesssim\ep^4J^{1/2-s}$
from \eqref{ls:tame}. All these dyadic sums converge.

\subsubsection*{The original higher source}
It remains to bound $U_nN^s m(D)G_{\lambda,\ge3}$ and its interchange
before the fixed convolution. For homogeneous degrees $d=3,4$ the
potential has bounded-mass multipliers on singletons and sums, including
$\partial_xL$ on the output. Telescope at a largest child of bracket
$H\gtrsim N$ and assign it weight $H^s$. Pair it and $U_n$ with two
distinct other children, using trial suprema on any remaining fields.
The projection on the insertion gives only a common translation of
its children. With $A_N,A'_H$ denoting the two product bounds, the
cost is
\[
 C\ep^{d-3}\sum_N\sum_{H\gtrsim N}(N/H)^s A_N(b_1)A'_H(b_2)
                   \lesssim\ep^{d+3}
\]
by dyadic convolution and Cauchy. The smooth restrictions on
$b_1,b_2$ are absorbed by the shift suprema. The remaining analytic
tail has instantaneous $H^s$ norm $O(\ep^5)$ by the elliptic
series and pairs with the exterior energy square sum. This proves
\eqref{ls:upper:est}. All cancellations may first be performed on
individual charts for smooth solutions, with passage to distributions
by the preceding absolute bounds.

The bilinear version also gives the law for a smooth joint mask on
the two upper frequencies. Insert enlarged cutoffs, expand the mask
in a Fourier series in $\xi/N,\eta/N$, and apply the preceding proof
to each separated term. The losses are bounded by
$C\la{j}^{10}\la{l}^{10}$ at mode $(j,l)$, so uniform derivative
bounds through order thirty on the joint mask suffice for summation.
\end{proof}

\begin{corollary}[Enlargement of the output filter]\label{ls:growingfilter}
Replace the outer filter by $\Theta_L(b)=\Theta(b/L)$ for
$1\le L\le cN$, with $c$ sufficiently small. The estimates of
Lemma~\ref{ls:upper:law} hold uniformly, keeping the cubic density
and its fixed cutoff unchanged.
\end{corollary}
\begin{proof}
Relative to the previous current we add $(\Theta_L-\Theta)$
times the raw quadratic law including its transport flux.
Cancel its new cubic source with the additional flux multiplier
$-(\Theta_L-\Theta)B/b$, with the frequency weight restored.
All remaining new sources are bounded outer convolutions of
the original higher source estimated before filtering. The
derivative on the total in the cubic density still acts on
the fixed cutoff.

For the new flux split $|b|\sim D$ dyadically from a fixed
positive size to $P_*L$. In the earlier variables take $p=b$
and use $p/D$ instead of $p$. An exterior singleton still has
size $N$ and the two largest brackets remain comparable, since
$P_*L$ is a sufficiently small fraction of $N$. The raw numerator
still costs $C(H/N)J$ with these scaled derivatives. For
$H\gg N$ the interior sum $p-k$ is at the measurement scale
on its mask, with $D\lesssim N$. For $H\sim N\gg J$ a
large differentiated input against a small advector still uses
the mask difference on the high segment, now with
$D/H\lesssim1$. For three comparable inputs the estimate
follows directly. Thus the weighted kernel costs at most
$C(N/H)^{2s-1}J/D$ on each piece. This sums and preserves the
measured singleton, completing the proof.
\end{proof}

\subsection{Compact currents through degree six}\label{ls:8}\label{ls:sec:compact}
To pair a compact current with the upper current of
\eqref{ls:upper:est}, the error in \eqref{ls:curr} must also gain
two powers of $\ep$ after time averaging. In particular we change the
quadratic density used to measure an inflection band. One can measure
both branches together because their two velocities lie strictly
between $-a$ and $a$.

For $d$ unbarred slots let $b=\sum k_i$, $\Phi_d=\sum\sigma_i F(k_i)$.
A coefficient is understood to be averaged over all simultaneous
permutations of frequencies and labels, with no factorial in the
multilinear integral. Write $\operatorname{Sym}$ for this averaging.
A superscript zero denotes restriction to $b=0$. If the source in
degree $d$ is $i B_d$, the calculation in \eqref{ls:early-current}
for a density correction $C_d$ and a flux correction $J_d$ gives
\begin{equation}\label{ls:early-dlaw}
 B_d\ \longmapsto\ B_d-\Phi_d C_d+bJ_d,\qquad
 B_d^0\ \longmapsto\ B_d^0-\Phi_d^0 C_d^0 .
\end{equation}
Thus a flux cannot change the restriction to $b=0$. We choose the
diagonal of the original density to agree near the exceptional
frequencies with a linear combination of conserved quantities.
Higher sources result only from nonlinear substitutions into densities.
Spatial reflection of symbols below means reversal of all spatial
frequencies, keeping branch labels unchanged.

\begin{lemma}[Compact currents with a sixth-order source bound]\label{ls:compact6}
Let the quadratic density and flux have real symmetric coefficients
$a_\lambda(k,l)$ and $\lambda d_F(k,-l)a_\lambda(k,l)$ on
$w_\lambda,w_\lambda$, and zero mixed terms. Assume smooth compact
support and reflection symmetry. Suppose the diagonals
$b_\lambda(k)=a_\lambda(k,-k)$ satisfy, for common real constants,
\begin{align}
 b_\lambda(k)&=c_0\lambda A(k) &&\text{near }0,\nonumber\\
 b_\lambda(k)&=c_H A(k)^2+c_M\lambda A(k)&&\text{near }\pm K .
 \label{ls:diag}
\end{align}
There exist corrections of degrees three and four to the density
and of degrees three through six to the flux such that
\begin{equation}\label{ls:compact6mass}
 \sup_t\|(e,j)(t)\|_1\lesssim\ep^2,\qquad
 \av\|\partial_t e+\partial_xj\|_1\lesssim\ep^6 .
\end{equation}
Here $T\ge\ep^{-4}$. On largest inhomogeneous bracket $M$, the cubic
kernels cost $CM^{3/2}$ and the kernels of degrees $4\le d\le6$
cost at most $CM^{5/2}$. The fourth density has compact frequency support.
Bounds are uniform on fixed boxes with common exceptional neighborhoods
and bounded finite symbol seminorms. With these hypotheses one may also
take the supremum over the coefficients inside the time average.
\end{lemma}

The low measurement $\sum_\lambda\lambda|\sqrt A\,\chi_0 w_\lambda|^2$
has $c_0=1$ and $c_H=c_M=0$. The inflection measurement
$\sum_\lambda|A\chi_+ w_\lambda|^2$ on a positive signed patch has
$c_H=1/2$ and $c_M=c_0=0$. Indeed its real unbarred coefficient
uses the average of the two possible orders of the reflected masks.
For $|m w_\mu|^2$ with a single real Fourier mask away from $0,\pm K$
all three constants are zero. This includes a signed patch about $2K$.

\begin{proof}
Use the cubic construction of Subsection~\ref{ls:3} with the present $a_\lambda$.
The axis cancellation depends only on the even diagonal. The proof
there applies on the full bounded support since $A>a$ on every
compact interval. In particular the cubic coefficient on the plane
is $C_3^0=B_3^0/\Phi_3^0$ with the smooth extension across the axes.
The strip extension may be arbitrarily thin. If the quadratic symbol
marks a singleton, in the sense that its first slot belongs to a
specified set for its branch, every cubic summand retains such a slot
up to the width of the strip. Each raw numerator contains the marked
exterior slot. Outside the indicated support the quotient vanishes
wherever the phase is nonzero, hence throughout the exterior by continuity.

\subsubsection*{The low identity}
The integrated quadratic momentum $\mathcal M=\int nu\dd x$ has
diagonal $\lambda A(k)$. Direct differentiation gives
\begin{equation}\label{ls:early-momentum}
 (nu)_t+\partial_x\left(\frac{u^2}2+nu^2
       +a^2(n-\log(1+n))+e^\phi-1-\phi-\frac{\phi_x^2}2\right)=0 .
\end{equation}
Integrating \eqref{ls:early-momentum} shows that each homogeneous
part of the integrated time derivative vanishes.
This is an identity on arbitrary small smooth states, so polarization
gives the symmetric symbol identity on the plane. In the derivative
of the integrated quadratic density the exterior singleton evaluates
the diagonal. On sufficiently small inputs this is the momentum
calculation multiplied by $c_0$. Consequently $B_3^0$ vanishes near
the origin. The quotient vanishes there by continuity, and its
extension vanishes on a smaller full box. Hence $B_4^0=0$ on a
neighborhood of the origin, including the contributions from merging
two small slots in the cubic correction.

\subsubsection*{Four inputs at the inflections}
Write $\mathcal H$ for the conserved energy used in
\eqref{ls:low-energy}, and $h_d$
for its integrated homogeneous coefficients in the $w$ variables.
The quadratic diagonal is $A^2$ on each branch, with mixed terms
canceling. For example the quartic coefficient on the plane is
\[
 24 h_4=2a^2+\prod_{i=1}^4 L_{k_i}
       (L_{k_1+k_2}+L_{k_1+k_3}+L_{k_1+k_4}-1).
\]
Indeed the cubic part of the potential is
$L((Ln)L((Ln)^2)/2-(Ln)^3/6)$, and the corresponding integrated
quartic is its pairing with $n/4$. The pressure adds $a^2 n^4/12$.

Subtract the degree-two and degree-three parts of
$c_H\mathcal H+c_M\mathcal M$ from the integrated density through
degree three, obtaining $E'_2+E'_3$. This has zero cubic derivative.
Its quadratic diagonal $d_\lambda=b_\lambda-c_H A^2-c_M\lambda A$
vanishes near both inflections. Take a real even $\psi$ supported
there and equal to one on smaller neighborhoods. With $e=k+l$ put
\[
 q_{\lambda;\mu\nu}(k,l)
      =\psi(k)\psi(l)\frac{e M_{\lambda\mu\nu}(k,l)}
                                     {\mu F(k)+\nu F(l)-\lambda F(e)} .
\]
The ratio is smooth. Near $e=\pm2K$ use $0<F(2K)<2F(K)$.
Near zero output with unequal labels the gap approaches $2F(K)$
in modulus. For equal labels factor the denominator as
$e(\mu d_F(k,-l)-\lambda A(e))$ and use $F'(K)<V$. These arguments
allow fixed smooth neighborhoods and a smooth value at $e=0$.

Let $Q$ denote this bilinear operator and put $z=w-Q(w,w)$.
On two inner inflection inputs the quadratic coefficient in
$(\partial_t+i\lambda F)z_\lambda$ is zero by the sign of the
quotient. Write
\[
 \sum_\lambda\int d_\lambda(e)\widehat z_\lambda(e)
                    \widehat z_\lambda(-e)\frac{\dd e}{2\pi}
        =E'_2+P_3+P_4 .
\]
On a triad with two inner inflection slots its cubic derivative
vanishes. Either the exterior weight is zero or both children are
in the region of cancellation. Hence $\Phi_3(P_3-E'_3)=0$ at
the level of coefficients on this plane. Nonzero phases are dense
by the triad classification, so $P_3=E'_3$ even at zero third
frequency. On four inner inflection inputs the quartic derivative
vanishes as well. A raw exterior slot carries zero weight, and
against an exterior $Q$ the quadratic substitution is zero.
Every quadratic substitution into $P_3$ leaves two unchanged
inflection slots, so its coefficient may be replaced by that of
$E'_3$. Restoring the conserved terms gives the exact identity
\begin{align}
 B_4^0&=\Phi_4^0(c_H h_4+p_4),\nonumber\\
 p_4&=\operatorname{Sym}\sum_{\lambda}
   d_\lambda(k_1+k_2)q_{\lambda;\sigma_1\sigma_2}(k_1,k_2)
                        q_{\lambda;\sigma_3\sigma_4}(k_3,k_4).
 \label{ls:fourfold}
\end{align}
In particular the weights at the merged frequencies near $0,\pm2K$
remain in the square. The computation uses the square once and
requires no division at a four-wave resonance.

\subsubsection*{Corrections and residuals}
For three inflection slots and a fourth near $\pm3K$,
$F(K)<F(3K)<3F(K)$ separates the temporal sums at the centers.
Choose $C_4$ on the four-inflection boxes by smoothly extending
$c_Hh_4+p_4$ and on the latter boxes by $B_4/\Phi_4$.
Multiply by disjoint symmetric reflection-invariant cutoffs equal
to one on smaller boxes. Thus $R_4=B_4-\Phi_4 C_4$ vanishes on the
plane near these centers and near the all-low box. For $d=5,6$
put $R_d=B_d$ using all lower densities already chosen. Then
$R_d^0$ vanishes on the small all-low box by the momentum identity,
since the nonlinear substitutions into higher densities vanish
there. Choose the final radii small enough to include all mergers
through degree six.

Choose $20r<K$ so small that the exceptional boxes just described
can be taken of radius $12r$, and the radius-$r$ low and inflection
cutoffs lie inside the plateaux of Subsection~\ref{ls:3}. For each $d$ let $Z_d$
be a symmetric smooth cutoff equal to one on the corresponding
boxes of radius $5r$, supported within the boxes of radius $8r$.
For $d=5,6$ only the all-low box is needed. With $\zeta$ real even,
one near zero and supported on $|b|\le r$, solve
\eqref{ls:early-dlaw} only away from $b=0$ and on the boxes
where $R_d^0$ vanishes. This gives
\begin{equation}\label{ls:early-compactflux}
 J_d=-\frac{(1-\zeta(b))R_d+\zeta(b) Z_d R_d}{b}.
\end{equation}
For the second quotient in \eqref{ls:early-compactflux} move one
variable to the plane along a
segment of length at most $r$. The zero there makes the quotient
smooth. The residual is $i\zeta(b)(1-Z_d)R_d$.
Each symbol before the division has ordinary derivatives of fixed
orders bounded by $CM$ on maximum bracket $M$. Only one differentiated
flux was inserted. The same bounds hold after division by the segment
argument. For a sharper kernel estimate, use the substitution rule of
Subsection~\ref{ls:1}. On the effective box the old cubic density costs
$CM^{3/2}$ by Subsection~\ref{ls:3}, and the quadratic and quartic densities
have compact support. Each substitution therefore costs at most
$CM^{5/2}$. The term $\Phi_4 C_4$ has compact support.
Division by $b$ off the strip adds bounded kernel mass by summing
dyads of $(1-\zeta(b))/b$. The other divided term has all inputs
in a fixed box, where the segment argument applies. The same
bounds hold for the residual before taking its time norm. A largest energy and a second energy, with all remaining
factors in supremum, give the instantaneous $L^1$ bounds.

Use a smooth decomposition into low and inflection passes within
$r$ of their centers, with inner plateaux of radius $r/2$, and
the regular remainder. By Subsections~\ref{ls:3} and~\ref{ls:6} there are common
supremum majorants $U_R,U_F$ for regular and inflection slots with
\[
 [U_R]_2+[U_R]_4\lesssim_r\ep^2,\qquad
 [U_F]_2\lesssim_r\ep^{3/2},\qquad
 \mathcal P(\text{low},\text{inflection})\lesssim_r\ep^3 .
\]
On the high tail include $\sum_{M\gg1}M^{\omega_s}\|w_M\|_\infty$
in $U_R$. Indeed $5/2<\omega_s<s-4/3$.
Thus a largest regular slot in a supremum pays the kernel
cost through degree five. At degree six use a largest energy
and a second energy, with trial suprema on the rest. This
uses the $M^{5/2}$ kernel estimate against $M^{-s}$ and thus leaves the summable power $5/2-s$ and costs $\ep^6$.

For $d=4$ two regular inputs give two such suprema and two energies.
With just one regular input, three lows or three inflection inputs
would put the tuple inside $Z_4=1$ by the small total. Use the
low--inflection pair and the regular slot paired with the remaining
energy, each of cost $O(\ep^3)$. With no regular slots the only
remaining possibility is two lows and two inflection inputs, so
use the product twice. For $d=5$ take one regular supremum, two
energies and two trial suprema if a regular input occurs. Otherwise
there are at least two inflection inputs by the small total and the
all-low exclusion. Their two second time norms with two energies
and one trial supremum suffice. In degree six the instantaneous
trial suffices. On each large maximum take the decaying supremum
or a largest energy. In the bounded translated estimates a common
kernel majorant is available before taking the time average.
Indeed integration by parts through order six in the four variables
gives $C\la{z}^{-6}$ with the decomposition masks fixed on the
fields. Integrate this majorant after using the spacetime estimates
for each translation. The other cases already use common time
majorants. Finally the tail uses $\bb_{\ge6},\bb_{\ge5},\bb_{\ge4}$
respectively in the quadratic, cubic and quartic density, each
bounded in $H^{s-1}$ by the corresponding power of $\ep$.
In the cubic the worst summation is $\sum M^{5/2-s}$.
This proves \eqref{ls:compact6mass}.
\end{proof}

\subsection{Separated velocities with an upper wave}\label{ls:9}\label{ls:sec:transverse}
We combine the two source bounds \eqref{ls:upper:est} and
\eqref{ls:compact6mass}. The main term of \eqref{ls:early-halfline}
then controls the squared product multiplied by the velocity
difference. We first use a fixed gap on compact bands, then
allow a gap of order $P^{-2}$ on the high tail.

Here and below, a gap between bands refers to the signed velocities
$\sigma F'(k)$ at every pair of points of the indicated supports,
including the stated enlargements. The product norm $\mathcal P$
uses the supremum in a fixed spatial displacement after integration.
We retain $T\ge\ep^{-4}$.

\begin{proposition}[Products of waves with separated velocities]\label{ls:transverse}
Let $f_N=N^s m_N(D)W_\lambda$ on a family of sufficiently large
signed dyads with uniformly smooth rescaled masks. For a fixed
smooth pass $g=m(D)w_\mu$ on a compact regular band, assume a
positive fixed gap from the upper family. Then
\begin{equation}\label{ls:transcomp}
       \left(\sum_N\mathcal P(f_N,g)^2\right)^{1/2}\lesssim\ep^4 .
\end{equation}
The same conclusion holds for sufficiently small fixed passes at
zero or either inflection, for either label. The lower pass may
also be taken on $W_\mu$.

For $P$ sufficiently large take instead a smooth pass on
a small fixed relative patch at scale $P$, with uniform bounds
in $k/P$. If $\mu=\lambda$, require all upper moduli to exceed
all lower moduli by a fixed ratio $1+c$. For opposite labels
no ratio is needed. Then
\begin{equation}\label{ls:transband}
       \left(\sum_N\mathcal P(f_N,g)^2\right)^{1/2}
                    \lesssim_c\ep^4 P^{-\beta_s}.
\end{equation}
The lower pass is common to the sum. Further bounded-mass
convolutions may depend on $N$ on either factor, including
restrictions to a unit subinterval.
\end{proposition}

\begin{proof}
The compact estimate is used in the proof for growing frequencies.
We prove \eqref{ls:transcomp} first. Subdivide into signed patches so small that the speed oscillations
are small compared with the relevant gap. We specify the quantitative
choice below. Use real smooth measuring masks and pass to the
specified masks by convolution at the end. On each patch choose
nested masks $m_j$, $j=0,1,\ldots$, inside a fixed slightly larger
patch, the initial plateau containing the desired support. The
$j$th support lies inside the next plateau with margin $\gtrsim2^{-j}$
in the corresponding coordinate, ordinary for the compact
measurement and rescaled by $N$ on the upper patch. Use bounded
masks with derivatives of order $d$ costing $C_d2^{dj}$.
For instance one can place the successive transitions in disjoint
annular intervals of geometrically decreasing widths inside the
outer patch. Write $C_j$ for constants bounded by $C2^{Cj}$.

Let $X_j$ be the left side with the $j$th masks on both fields,
including the square sum over all measured lower labels.
Use the three measurements following Lemma~\ref{ls:compact6}.
In all cases the leading terms are formed on the actual
projected fields, with factors $\sqrt A$ or $A$ already on the
measured fields at the exceptional points. The reflected fields
are their complex conjugates.

Use Lemma~\ref{ls:upper:law} on the upper mass, keeping $\Theta$ equal
to one on the difference sets of the lower patches. These sets have
uniformly bounded length about zero.
In the cubic extensions on both sides restrict the total to
$|b|<c_1 2^{-j}$ with $c_1$ sufficiently small. In the flux outside
this strip keep the raw numerator divided by the total, with its
original filter. Thus the cubic terms retain a singleton on the next
plateau with its original label, possibly reflected. In the compact
case this narrowing does not change the on-plane cubic coefficient
or the on-plane quartic production. Indeed every insertion in the
cubic at total zero evaluates it on its plane. Hence the neighborhoods
of cancellation in Lemma~\ref{ls:compact6} can be fixed independently
of $j$. All finite derivative losses are of size $C_j$.

\subsubsection*{The signed interaction}
Pair the two currents by \eqref{ls:early-halfline}.
At each upper $N$ take the absolute value of the signed average of
the spatial flux difference, then the translation supremum, and
sum in $N$. The result is bounded by
\[
 C_j(\ep^4/T+\ep^8)\lesssim C_j\ep^8
\]
by \eqref{ls:upper:est} and \eqref{ls:compact6mass}.
Here the summations on the upper densities use their common-time
bound, since the lower law is the same throughout the sum.
Remove $\Theta$ from the leading pairing by its plateau before
taking absolute values. For the low measurement the leading
coefficients after orientation are $V-\mu v_*$ for signed upper
speed $v_*$. For the two inflection branches the upper speed is
on the same side of both lower speeds. For a regular measurement
use the prescribed sign of separation.

Take the initial compact widths small and the upper threshold
large in comparison with the fixed gaps.
In all cases use fixed enlargements of the outermost patches
for the secant multipliers, keeping the level masks on the
fields. Each error is bounded by a small multiple of the
corresponding squared product by Cauchy for the two translated
pairs. If the lower law has two labels, the sum of their
separate suprema costs at most twice the supremum of their
positive sum. Thus absorption is independent of $j$.

\subsubsection*{The other terms in the determinant}
In a lower cubic against the upper leading terms pair its marked
singleton with one upper by $X_{j+1}$. Use the larger companion in
supremum and pair the smaller with the second upper by \eqref{ls:prod}.
At a large maximum $H$ both unmarked slots are comparable to $H$
since the mark and the total are bounded. The kernel of cost
$C_j H^{3/2}$ against the spare thus gives a summable coefficient
$C_j H^{2-s}$ of $\ep^4 X_{j+1}$.

For an upper cubic against the lower leading law give the marked
singleton its \emph{original} $N^s$ weight even if it is the
smallest slot. Give a second large slot the weight $H^s$.
The coefficient in \eqref{ls:upper:kernel} now costs
$C_j(N/H)^{s-1} J^2$. Pair the marked field with one lower by
$X_{j+1}$ and the second weighted field with the other lower
by \eqref{ls:prod}. If the marked field is large, $H\sim N$
and the spare pays $J^{1/2-s}$ in supremum. Otherwise
$J\sim N$ and the spare pays $H^{1/2-s}$. In either case the
remaining weight sums by Cauchy and dyadic convolution with
$(N/H)^{s-1}$ on $N\lesssim H$. The transport flux has the same
placement with $u$ as spare. No speed gap on the unmarked fields
is required.

For two cubic corrections use the original upper weights, two
unrestricted products and two spare suprema. A largest unmarked lower slot can be reserved to pay the cubic
kernel, and the upper spare pays its own $J^2$.
For the higher compact corrections against two upper waves,
reserve a largest lower spare to pay the kernel power at most
$5/2$, use two unrestricted products and at least one more spare.
An additional upper cubic or transport spare only improves the
estimate. All dyadic Cauchy estimates allow the translations
to vary with the indices by taking the product bounds at the
individual upper scales first.

Combining the estimates yields
\begin{equation}\label{ls:early-nested}
 X_j^2\lesssim C_j\big(\ep^8+\ep^4 X_{j+1}\big).
\end{equation}
Set $Z_j=\max(1,\ep^{-4}X_j)$. By \eqref{ls:early-nested},
$Z_j\le C2^{Cj}Z_{j+1}^{1/2}$. Iterating,
\begin{equation}\label{ls:early-iterate}
 \log Z_0\le\sum_{j=0}^{m-1}2^{-j}\log(C2^{Cj})
             +2^{-m}\log Z_m .
\end{equation}
The series converges. For fixed $\ep$, the energy and Bernstein
estimates give $\log Z_m=O_\ep(1+m)$, so $2^{-m}\log Z_m\to0$.

On a compact lower pass the logarithmic correction in $W_\mu$
costs $O(\ep^4)$ by the unrestricted product with one child and
the trial supremum on a spare, summing the analytic tail.

\subsubsection*{A second restart in the spatial square norm}
Using only \eqref{ls:transcomp}, we now put the source in
$L^2_x$ in place of $L^1_x$. This improves the exponent $4/3-s$
in \eqref{ls:initial:Y} to $1-s$ before we prove
\eqref{ls:transband}. For every sufficiently large $P$
we claim that for either field $V=w_\sigma$ or $W_\sigma$,
\begin{equation}\label{ls:strong:Y}
 Y(P_P V)\le Y_4(P_P V)\lesssim\ep^2 P^{1-s},\qquad
 Y_4(V_{\rm reg})\lesssim\ep^2.
\end{equation}
The estimate for a fixed regular compact pass $V_{\rm reg}$ is
recalled from \eqref{ls:initial:Y}. In the notation of Subsection~\ref{ls:5} let $(R_P)_*$ be the
sum of parameter suprema with scaled derivatives through order
four. We now have
\begin{equation}\label{ls:secondforcing}
                      \|(R_P)_*\|_{\rm av}\lesssim P^{1-s}\ep^5 .
\end{equation}

To see this, \eqref{ls:transcomp} against an exceptional pass
near $0,\pm K$ applies also at a single weighted raw upper
$H^s w_H$ on any sufficiently large relative patch. The
linear conversion uses bounded kernel multipliers. In the
quadratic conversion $e^h-1-h$ projected at $H$, take a largest
child at $A\gtrsim H$ against its sibling by \eqref{ls:prod},
at cost $C A^{-s}\ep^3$ in normalized spacetime second norm.
Sum in $A$ and use the exceptional trial supremum. Higher
degrees of the conversion use the instantaneous cubic
$H^s$ bound. The exceptional gap holds for either upper label.

On the brackets of \eqref{ls:rawkernel}, take $d=3,4$.
The normalized spacetime second norm of a product of the $d$
translated raw inputs costs
\[
 C^d H^{-s}\ep^{d+2}\prod_{i=2}^d J_i^{4/3-s},
             \qquad J_2=J,\quad J_3=L .
\]
If there is an exceptional input take its product against the
upper just proved and the remaining trial suprema; its bracket
is bounded. Otherwise use two regular fourth norms from
Subsection~\ref{ls:6} and the $H$ energy, with any spare in trial supremum.
All translations are fixed before integration. At $d\ge5$ use
one largest energy and the remaining trial suprema, giving
$C^d H^{-s}\ep^d\prod_{i=2}^d J_i^{1/2-s}$. This also covers
bounded $H$, excluded at the first two degrees for large $P$.
Now \eqref{ls:rawkernel} sums, since $2+4/3-s<0$. As in
Subsection~\ref{ls:5} use one more scaled derivative for the parameter
supremum. This proves \eqref{ls:secondforcing}.

Expand the amplitude on a slightly enlarged parameter interval
in Fourier series in $\xi/P$. The coefficient norms satisfy
\eqref{ls:secondforcing} with summable mode weights by two
integrations by parts. Each output mode is unitary on spectral
second norm. By the equal-time bound and time Cauchy,
\[
         T^{-1}\int_I\|\calI_t(R_P)\|_{L^2_\xi}\dd t
                   \lesssim P^{1-s}\ep^5 .
\]
Partition $I$ by increments $E=\ep P^{-s}$ of the unnormalized
integral on the left, allowing a final shorter piece. Their
number is at most $1+C T P\ep^4$. On each piece apply the
homogeneous bound to the restart datum and, by Minkowski,
to each source vector on its forward subinterval. The
unnormalized fourth norm of $z=f-Q$ then costs $C P^{3/4}E$
after equal-time absorption. Summing fourth powers yields
\[
     Y_4(z)\lesssim P^{3/4}E(T^{-1}+P\ep^4)^{1/4}
                         \lesssim\ep^2P^{1-s}.
\]
The correction and conversion each cost $C\ep^2P^{1/2-s}$
in supremum. This proves \eqref{ls:strong:Y}. In particular for an undifferentiated growing pass or complement
above $cJ$, \eqref{ls:upper:pair} now holds with $J^{1-s}$ in
place of $J^{3/2-s}$. For each upper index take its energy and
the common lower spatial supremum, sum the squared upper
energies at the actual time, then use \eqref{ls:strong:Y} on the
lower and sum its dyads. Fixed shifts on either input are
immaterial. Only the linear
estimate used this partition. All current estimates continue
to use the prescribed intervals.

\subsubsection*{Two filtered laws on the high tail}
For \eqref{ls:transband} use the filtered upper law on both
sides. Split the family into $N\ge c_0P$ and $N<c_0P$, with
$c_0>0$ fixed small so only opposite labels occur in the latter.
In the first family take $L_*=c_1P$ in
Corollary~\ref{ls:growingfilter} on both sides, choosing $c_1$
small enough, and increasing the threshold for $P$. In the second
family take $L_*=1$. The lower current is common within each sum.
Write $y=1,\ z=1$ for the two losses
in \eqref{ls:strong:Y}. Use a single weighted wave
$G=P^s m_P(D) W_\mu$ on a small fixed relative patch with a
plateau containing the desired relative pass. Choose this patch
small enough for the ratio separation to persist when required.
Subdivide the upper family into small fixed relative patches with
bounded multiplicity also. Suppress the patch indices.

Choose a nonnegative even Schwartz function $K_0$ of integral one
with Fourier support strictly inside the plateau of $\Theta$,
for example a normalized square of a real even function of small
Fourier support. Replace $K_0$ by $K(x)=L_* K_0(L_*x)$.
Convolve the densities, fluxes and sources of both
laws with $K$. Since $K*\check\Theta_{L_*}=K$, the leading densities
are simply $K*|f_N|^2$ and $K*|G|^2$. Write $L=K*K$ and
\[
 A_N(u)=\av\int |f_N(t,x)|^2 |G(t,x-u)|^2\dd x,\qquad
 X_N=\sup_u(L*A_N)(u).
\]
The average of the integrated product of the two leading densities
at displacement $u$ is exactly $(L*A_N)(u)$.

The central signed speeds have absolute difference
$d_N\gtrsim_c P^{-2}$ by $F''(r)\sim r^{-3}$ on the large positive
tail for equal labels, and by a fixed gap otherwise. At relative
aperture $\tau$, the secant errors on the respective pairs cost
$O(\tau N^{-2}),O(\tau P^{-2})$ in kernel mass by scaling on fixed
enlargements. For an error in one secant, apply Cauchy to the two
translated copies of the same wave, with positive measure including
$L$. Each resulting square changes only the displacement in
$L*A_N$. Thus the error is bounded by its kernel mass times $X_N$.
For $\tau$ sufficiently small compared to the gap constants these
errors cost at most $d_N X_N/2$, using the full fixed gap for
opposite labels. This comparison uses the averaged product
throughout.

By \eqref{ls:early-halfline} the sum in $N$ of the absolute signed averages of
the flux differences, taking a separate shift supremum per index,
is $O(\ep^4/T+\ep^8)$ by \eqref{ls:upper:est}. Indeed the $P$ law is
common, so its source is tested against the sum of the instantaneous
upper masses. It remains to bound the nonleading terms in the
determinant. On the $N$ side we have two weighted waves at
$H\gtrsim N$, and on the $P$ side two at $R\gtrsim P$. A leading
side has $H=N$ or $R=P$. A cubic correction adds a spare at
bracket $J$, with coefficient $J^2$ and geometric weight
$(N/H)^{2s-1}$ or $(P/R)^{2s-1}$ from \eqref{ls:upper:kernel}.
The transport flux permits all spare brackets at cost one
and keeps the leading scales.

\begin{itemize}
\item With one regular spare, use it in $Y_4$, the $N$-side
waves in energy and the $P$-side waves in $Y,Y_4$. The bound
before the geometric sums is $C\ep^8 R^{y+z}$ with summable
spare factor $J^{2+z-s}$ on the tail.
\item With one spare near zero or an inflection apply
\eqref{ls:transcomp}, already proved, to it and one weighted
$N$-side wave, at cost $C\ep^4$ in square sum over $H$.
Use the other such wave in energy, and take the two $P$-side
waves in $Y$ and trial supremum. This costs
$C\ep^8 R^{y+1/2}$, with bounded spare bracket.
\item With two cubic terms take both spares in trial supremum,
the $N$-side waves in energy and the $P$-side waves both in $Y$.
This costs $C\ep^8 R^{2y}$ with each spare power
$2+1/2-s$ summable.
\end{itemize}
These estimates allow all fixed shifts after inversion. At fixed
$H$ sum the geometric weights over $N$. For the two energies use
the instantaneous square sum in $H$ before taking time norms of
the other factors, which have common enlarged passes at fixed
$R,J$. For the exceptional pair apply Cauchy in time, the scale
sum and the normalized shift measures. On the first side the
translation supremum is taken after integration for each $H$.
On the other one uses the same instantaneous energy sum.
Finally sum in $R$ using $2s-1>y+z$. Thus, absorbing the secant
errors before weakening the gap, we have
\[
   \sum_N X_N\lesssim_c\ep^8 P^{y+z}
       \begin{cases}
        P^2 & (N\ge c_0P),\\
        1 & (N<c_0P).
       \end{cases}
\]
Here the summation is restricted to the family in the indicated row.

Write the desired pass on $W_\mu$ as $P^{-s}K_P*G$,
$|K_P(u)|\lesssim P\la{Pu}^{-3}$. Its square is bounded by
$CP^{-2s}(|K_P|*|G|^2)$. Since $L\gtrsim L_*$ on an interval
of radius $c'/L_*$ around zero, the integral of $A_N$ over any
interval of this length is at most $C X_N/L_*$. Summing the
suprema of $|K_P|$ on successive such intervals costs $O(P)$
by the displayed decay, as $L_*\le P$. Therefore
$\sup_u(|K_P|*A_N)(u)\lesssim(P/L_*)X_N$. On the first family
this loses only a constant. On the second family the loss $P$
is more than compensated by the fixed gap. Thus
\[
 \left(\sum_N\mathcal P(f_N,g)^2\right)^{1/2}
 \lesssim_c\ep^4 P^{2-s}.
\]
For $w_\mu$ use the linear
multiplier $\mu A^{-1}$ and the projected correction
$(e^h-1-h)/2$. The quadratic term has a child above $cP$
in $Y$ and the other in trial supremum, giving
$C\ep^3P^{y-s}$ in $Y$. Higher terms cost
$C\ep^3P^{1/2-s}$ in supremum. Together with the instantaneous
upper energy square sum these suffice. Any further bounded-mass
filters follow by Minkowski and the translation supremum.

This proves \eqref{ls:transband}.
\end{proof}

\subsection{A strict gain in the compact source}\label{ls:10}\label{ls:sec:strict}
The time average in \eqref{ls:compact6mass} costs $\ep^6$.
To improve the product of two separated compact waves beyond
$\ep^4$, we need a strict gain on this source. We use the
preliminary product estimate \eqref{ls:earlycompact} below for the
quartic terms with a velocity gap. When the velocities nearly agree,
the symmetry of the quartic symbol gives the gain instead.

In this subsection a regular frequency stays a fixed positive distance
from $0,\pm K$. Constants may depend on that distance. We allow a
measurement radius $B\ge2$ and regular masks supported through $B$,
with derivative bounds polynomial in $B$. A narrow regular mask may
in addition have derivatives increasing as $C_d 2^{dj}$ at level
$j$ of Subsection~\ref{ls:9}. All estimates below then allow a factor
$C_j B^C$. For the low and inflection measurements retain fixed
outer supports and inner plateaux. Use $T\ge\ep^{-4}$.

\subsubsection*{A preliminary separated estimate}
For two regular waves at a signed velocity gap $\gtrsim B^{-C_0}$,
for a regular wave against a sufficiently small low or inflection pass,
and for a low against an inflection pass, we have
\begin{equation}\label{ls:earlycompact}
                   \mathcal P(f,g)\lesssim C_j B^C\ep^{13/4}.
\end{equation}
For the exceptional cases take the apertures after the regular
margin. The absolute regular velocity has a fixed gap from both
$V$ and $v(K)$ even at arbitrarily large modulus.
On the low and inflection measurements use the two-label currents
of Subsection~\ref{ls:8}. On each regular measurement use one label.
Subdivide the regular bands into sufficiently narrow intervals
relative to the gap. Polynomially many suffice. Their cubic
extensions can be chosen with inverse polynomial strip width.

Here and in the sequel the bounds in Lemma~\ref{ls:compact6} cost at
most a polynomial in $B$. In a cubic on the plane the exterior
measured slot has size at most $B$. With one input near zero and
two large ones use the speed gap after canceling the axis, as in
the division following \eqref{ls:early-current}.
Away from the axes the smallest magnitude is at most
$CB$, so the subadditivity estimate gives an inverse polynomial
gap. For a low or inflection measurement use the original fixed
divisions. Outside the extension strip the numerator forces both
the measured slot and the opposite sum into the fixed or growing
measurement range. At a raw maximum $M$ much larger than $B$ the
symbol of the cubic still costs only $C_j B^C$ through any needed
fixed derivative. Higher sources cost at most $C_jB^C M$ before
kernel inversion. As in Subsection~\ref{ls:8} their kernel cost is at most
$C_j B^C M^{5/2}$ using the old density first. The additional
quartic density below has bounded support, and the new output
division acts by convolution on the total alone. All exceptional boxes of Subsection~\ref{ls:8} can be
fixed, including when the cubic extension strip narrows, since
the on-plane density is unchanged and a pure low merger remains
in a full low zero box.

Pair the two currents as in Subsection~\ref{ls:9}. Endpoints and sources cost
$O(C_jB^C\ep^8)$. In a cubic against a leading pair take the marked
product at cost $C_jB^C\ep^3$. This follows from a regular second
norm and energy, or the low--inflection bound of Subsection~\ref{ls:3}.
A further slot is bounded away from zero. Indeed either the second
leading slot is nonzero, or the nonzero cubic mark requires a
nonzero companion by the total strip or the original projected
pair sum. Take this slot in $Y_2$ at cost $C_j B^C\ep^{3/2}$,
another in energy and a spare supremum. With six slots use one
nonzero slot in $Y_2$, two energies and three suprema. The quartic
correction of a nonzero measurement vanishes on an all-small box,
including the flux, since its quadratic measurement vanishes there.
Seven or more slots use the trial directly. At a large raw maximum
beyond $CB$ in a correction, two inputs are comparably large by
the total bound in that correction. Keep at least one of these
in a decaying norm. In the cubic term with a marked product the
unbounded slots are unmarked. These placements sum the kernel
bounds of Subsection~\ref{ls:8}. Thus the determinant errors cost
$O(C_j B^C\ep^{13/2})$ and secant absorption proves
\eqref{ls:earlycompact}. The nonzero orientation for two exceptional
measurements follows from $V-\mu\lambda v(K)>0$.

\begin{lemma}[A strict gain for the compact current]\label{ls:strictsource}
For some $\nu>0$ the currents of Subsection~\ref{ls:8} admit further changes
at degree four and above giving
\begin{equation}\label{ls:strongsource}
 \sup_t\|(e,j_{\rm flux})(t)\|_1\lesssim C_j B^C\ep^2,\qquad
 \av\|\partial_t e+\partial_x j_{\rm flux}\|_1
                         \lesssim C_j B^C\ep^{6+\nu}.
\end{equation}
The only additional kernel loss beyond $C_j B^C$ and the powers of
$M$ in that subsection is a factor at most $\ep^{-1/4}$ on the quartic
flux. The quadratic and marked cubic terms are unchanged.
\end{lemma}

\begin{proof}
Let $R=\ep^{-\kappa}$, for a fixed small $\kappa>0$ independent
of $B$ and $j$. Start with the smooth quartic residual of Subsection~\ref{ls:8}
after removing $i$. It is symmetric and odd under reflection.
It vanishes on the full exceptional boxes where $Z_4=1$.

Take an outer radius $r$ sufficiently small inside these boxes
and the all-low boxes for higher degrees. For total frequency
sufficiently small, three slots within $2r$ of the low center or
three within $2r$ of the inflection centers force a fourth slot
inside the corresponding cancellation region. Choose $r'\ll r$
so that all frequencies outside the $r$ neighborhoods have a
velocity magnitude gap from both $2r'$ neighborhoods. Use smooth
partitions with these margins. In the region where all four
frequencies are outside the $r'$ neighborhoods, remove on a fixed
bounded set the configurations with all four labels equal and
three spatial signs against one. On the plane their phase is
separated from zero by strict subadditivity. Use a smooth cutoff
equal to one for these configurations through $10(1+K)$ near the
plane, with support in a small enlargement still avoiding the
axes and inflections. Add to the density the corresponding part
of the residual divided by $\Phi_4$ directly on this support.
The cutoff can be made symmetric and invariant under reflection.
The new nonlinear substitutions retain at least three unchanged
regular slots. At degrees five and six they cost at most
$C_jB^C\ep^7$ by two regular second norms, two energies and the
remaining suprema. For two large children of a bounded inserted
sum the derivative is on that sum. Higher terms use the trial.

Write $G$ for the remaining quartic coefficient. We want to retain
only the part with $|b|\lesssim R^{-6}$. For a fixed even smooth
pass $\chi$ about zero, the flux correction in \eqref{ls:early-dlaw}
is determined by
\[
 G+b\left(-\frac{1-\chi(R^6b)}{b}G\right)=\chi(R^6b)G.
\] This flux costs $O(R^6)$ as a convolution acting on the output,
by dyadic summation of the inverse total away from zero.
Keep the last $\chi(R^6b)$ outside all input kernel estimates.
In each large dyad $M\gtrsim R$ the quartic proof in Subsection~\ref{ls:8}
gains at least $M^{-2}$ against the kernel
$C_j B^C M^3$ by placing both comparable regular slots
in $Y$ (the total is small), since $3+2-2s<-2$.
This yields $C_jB^CR^{-2}\ep^6$.

Consider inputs through $R$, allowing fixed enlargements.
If one lies within $2r'$ of an exceptional center and at least
two are outside the $r$ neighborhoods, use
\eqref{ls:earlycompact} on an exceptional and one outside input.
A regular second norm and the last energy give total cost
$C_j B^C R^C\ep^{25/4}$. With just one outside, the remaining
three must contain both a low and an inflection input unless
the original residual vanishes. Apply \eqref{ls:earlycompact} to
these two and keep the outside regular input in $Y_2$.
With none outside, two low--inflection pairs suffice.

For the remaining regular slots partition each monotone branch
in velocity intervals of width $R^{-6}$, keeping spatial signs
separate. On each inverse image the frequency length is at most
$C R^{-3}$ since $|F''|\gtrsim R^{-3}$ away from the exceptional
neighborhoods through $CR$. Smooth velocity masks in these
coordinates have uniformly bounded kernel masses. Indeed the
curvature is comparable on a cell to its value at the center,
and scaling by $R^{-6}/|F''|$ gives bounded derivatives on
the enlarged cell by the explicit tail expansion and the fixed
compact gap. The restriction through $CR$ is smooth at scale $R$.
If the velocity centers have spread greater than a large multiple
of $R^{-6}$, use \eqref{ls:earlycompact} on a separated pair, and
a regular second norm and energy. Even allowing polynomial costs
for all boxes the bound is $C_jB^CR^C\ep^{25/4}$.

\paragraph{Nearly equal velocities.}
At smaller spread each cell has boundedly many partners on each
monotone branch. The labels coincide and the moduli lie in at most
two clusters of diameter $O(R^{-3})$, one below $K$ and one above.
Keep only boxes meeting $|b|\lesssim R^{-6}$. Three spatial signs
against one were removed on the bounded set. For largest modulus
above $10(1+K)$ that pattern is impossible. A second member of
the large cluster would leave two positive moduli bounded below
unaccounted for, and in its absence the three smaller moduli sum
to at most $3K$. With two signs of each kind the signs balance
within each cluster, since distinct clusters are a fixed distance
apart. The tuple is therefore within $O(R^{-3})$ of an exactly
paired tuple, where $G$ vanishes by oddness and symmetry.
Its first and higher ordinary derivatives are $O(C_jB^C R)$.
Hence on the rescaled box $G$ and its derivatives through order
three cost $C_j B^C R^{-2}$, including smooth cutoffs.
This also bounds the kernel mass before the final convolution.
Use energies on two actual cells and uniform regular majorants on
the other two. Cauchy in the energy indices at the actual time
and bounded partner multiplicity give $C_j B^C R^{-2}\ep^6$
without paying the number of cells.

In degree five two regular inputs, or a regular and an inflection
input, give at least power $13/2$ by two second time norms.
Four low companions force the fifth into the all-low zero box
by taking the partition and strip sufficiently small inside it.
With only exceptional inputs that do not vanish there must be a
low and an inflection slot, since five inflection inputs have
nonzero total. Use \eqref{ls:earlycompact}, an energy and two
suprema. In degree six a nonzero slot outside the zero box gives
at least power $13/2$ by $Y_2$. Use the large input decay as in
Subsection~\ref{ls:8}. The remaining analytic tail starts at degree seven.
These estimates use only fixed powers of $R$ independent of $B$.
Choose $\kappa$ small enough that $6\kappa<1/4$ and the losses
$R^C$ consume less than $1/8$ of a power of $\ep$. This gives
\eqref{ls:strongsource}, for instance with
$\nu=\min(2\kappa,1/8)$. The additional flux has instantaneous
first norm $O(C_jB^C R^6\ep^4)$, as required.
\end{proof}

\subsection{Separated compact measurements on longer intervals}\label{ls:11}
\label{ls:sec:compactpairs}
The source improvement in \eqref{ls:strongsource} enters
\eqref{ls:early-halfline} multiplied by a mass of size $O(\ep^2)$.
The endpoint term must also improve on $\ep^8$. This explains
the longer interval denominator,
\[
 T\ge\ep^{-5}\quad\Longrightarrow\quad
 \frac{\ep^4}{T}+\ep^2\ep^{6+\nu}
 \le\ep^9+\ep^{8+\nu}.
\] We distinguish the
measurement radius $B$ from the auxiliary radius $R$ in Subsection~\ref{ls:10}.

\begin{proposition}[Strict gain for separated compact waves]\label{ls:compgain}
Assume $T\ge\ep^{-5}$. For some $\omega>0$,
\begin{equation}\label{ls:early-long-product}
                       \mathcal P(f,g)\lesssim B^C\ep^{4+\omega}
\end{equation}
in each of the following cases, for smooth passes of the raw fields
$w_\lambda$ through $B\ge2$, with polynomial seminorms.
\begin{enumerate}
\item Both passes stay a fixed distance from $0,\pm K$ and their
signed velocities are separated by at least $c B^{-C_0}$.
\item One pass stays a fixed distance from all $jK$, $|j|\le8$.
The other lies sufficiently close to zero or to an inflection,
with aperture chosen after that distance.
\end{enumerate}
In the second case either exceptional label may be selected.
\end{proposition}

\begin{proof}
Use the nested interaction of Subsection~\ref{ls:9} on both measurements
with the currents of Lemma~\ref{ls:strictsource}. Subdivide into
patches of width a sufficiently small fraction of the gap,
with polynomial count. Use the fixed low or two-branch
inflection law when needed. In the second case the velocity
gap is fixed. Choose nested enlargements still having the stated
separations, and the cubic strips sufficiently narrow that the
next measuring masks contain the respective marked singletons.
Constants may cost $C2^{Cj} B^C$ at level $j$. Secant absorption
uses only the outermost patches, and the source and endpoint
terms cost
\[
 C2^{Cj}B^C\big(\ep^4/T+\ep^{8+\nu}\big).
\]

We record the support information needed for the higher terms.
A cubic of a regular measurement has, besides its mark, a
nonzero slot, since the other two sum near the reflected band
or exactly into the reflected band in the raw off-strip term.
For a measurement separated from the multiples of $K$, one of
these other slots must itself be regular. Otherwise that sum
would be close to a multiple of $K$. The same measurement has
no four-inflection or three-inflection correction in Subsection~\ref{ls:8}.
Indeed its diagonal vanishes on the folds and at all possible
merged pairs there, and the numerator on the other boxes has
no marked input or marked pair sum. This follows on the whole
boxes by their fixed small sizes. Its quartic flux has at least
two regular slots. In fact insertion into the leading pair or
the marked cubic leaves two disjoint groups whose sums are on
the enlarged and reflected bands. Each group must contain a
regular slot. The argument applies before the flux division
on the small strip and directly to the numerator off it.
Continuity preserves the support on the plane. The extra
three-against-one division of Subsection~\ref{ls:10} has four regular slots
and its differentiated density retains three. The same group
argument applies at degrees five and six to substitutions in
the original quadratic and cubic. Choose all exceptional
apertures smaller than the resulting fixed margins. In a
quartic of a general regular measurement there is at least
one slot away from zero, by the all-low vanishing in Subsection~\ref{ls:8}.

Let $X_j$ denote the measured product or the square sum over
the two exceptional labels followed by a square root. At fixed
time a nonzero slot has trial supremum $O(\ep)$ and by Subsection~\ref{ls:6}
its $Y_4$ norm is $O(\ep^{5/4})$, by interpolation with $Y_2$.
A regular slot has $Y_4$ norm $O(\ep^2)$. In a cubic against
a leading pair use the marked product at level $j+1$.
The remaining triple has normalized spacetime second norm
$O(C_j B^C\ep^{17/4})$ as follows.
\begin{itemize}
\item For two regular measurements use the remaining leading
slot and a nonzero companion in fourth norms, and one energy.
\item For a cubic from the measurement separated from multiples
of $K$ use its regular companion with the remaining exceptional
slot in \eqref{ls:earlycompact}, and one trial supremum.
\item For an exceptional cubic use the first placement when a
companion is nonzero. If both are sufficiently low use
\eqref{ls:earlycompact} on one of them and the remaining regular
leading wave, with the other in supremum.
\end{itemize}
Here a slot called nonzero can always be restricted outside a
sufficiently small fixed origin neighborhood by a smooth cutoff.

For six inputs first consider two regular measurements.
Two cubics have two regular marks and another nonzero slot.
A quartic against a leading pair has the same placement.
Use two regular fourth norms, the nonzero second time norm,
two energies and one trial supremum. The power is $17/2$.
In the second case of the proposition a quartic from the
measurement away from the multiples of $K$ against the two
exceptional leading slots has two regular slots. Use two
pairs from \eqref{ls:earlycompact} and two suprema, again giving
$17/2$. For two cubics or the reverse quartic placement use
the available two regular slots in fourth norms if there is
another nonzero slot. Otherwise take two pairs against
sufficiently low slots.

At seven inputs use a regular and a distinct nonzero slot in
$Y_2$, two energies and the remaining suprema. They are present
in a cubic times a quartic even if a regular measurement at
$2K$ has a pure inflection quartic. In a leading pair against
a quintic use the pair itself if regular, and otherwise the
two regular entries of the quintic. At eight inputs one
nonzero slot in $Y_2$ suffices. Indeed two quartics include
one from a regular measurement, a cubic against a quintic
includes a regular mark or regular entries of the quintic,
and a sextic against a leading exceptional pair comes from
the measurement separated from the multiples. At nine or
more inputs the trial suffices. These estimates give at least
$17/2$ before the additional loss $\ep^{-1/4}$ of a single
quartic flux. There is only one flux in each product.

For unbounded raw maxima $M\gg B$ in any one law, the fixed
bound $O(B)$ on its total forces two comparable large inputs
in that law. In each such law retain at least one decaying
norm on those inputs, paying its kernel cost at most $M^{5/2}$ by \eqref{ls:strong:Y} or the trial. In the
five-input estimate the mark and leading pair are bounded
by the enlarged $B$, so the two large slots are companions.
In six-input estimates involving two pairs, if a third nonzero
slot is available use the fourth-norm placement instead.
Otherwise two regular large slots paired with exceptional
inputs can be taken with a decaying product bound. In detail,
on a large dyad $H$ convert $w_\mu$ to $\mu A^{-1}W_\mu$ and
apply \eqref{ls:transcomp} with the weight removed. The correction
has normalized spacetime second norm $O(\ep^3 H^{-s})$ by
expanding its quadratic part at a largest child and using
\eqref{ls:prod}, and by the trial for higher terms. Multiplication
by the exceptional supremum thus gives $O(\ep^4 H^{-s})$ for
the product error as well. When summing, a smooth large
annulus and a common lower ball on the remaining inputs
are sufficient. With two distinct large maxima the norms
can be assigned in the two laws separately, since each has
two large entries and in the six-entry two-cubic case they
are unmarked companions. All these summations permit fixed
independent translations.

The resulting recurrence, absorbing the gap into the polynomial,
is
\[
 X_j^2\le C2^{Cj}B^C
       \big(\ep^{8+\min(\nu,1/4)}+\ep^{17/4} X_{j+1}\big).
\]
Set $\omega=\min(\nu,1/4)/2$. After normalizing by
$\ep^{4+\omega}$ the linear term has coefficient
$\ep^{1/4-\omega}\le1$. The logarithmic iteration \eqref{ls:early-iterate} therefore
gives \eqref{ls:early-long-product}. The exponent
on $B$ remains finite since $\sum_j2^{-j}<\infty$.
\end{proof}

\subsection{Returning to the initial size on regular bands}\label{ls:12}\label{ls:sec:restart}
The proof on the full interval must allow growth of the high Sobolev
norm. On a compact regular band we can nonetheless use the initial
size on each interval of length at most $L_0=\delta^{-4}$.
In this subsection all time averages have denominator $L_0$.
In \eqref{ls:block} with $p=4$ and $d=L_0$, the two terms have
the desired size if the restart norm is $O(\delta)$ and the source
is $O(\delta^4)$. Indeed
\begin{equation}\label{ls:early-scale-restart}
 \delta L_0^{-1/4}=\delta^2,\qquad
 \delta^4 L_0^{1/2}=\delta^2.
\end{equation}
The conserved estimate \eqref{ls:low-energy} controls the first
term. We estimate the second by separating the inputs of the
cubic source according to their sizes.

\begin{proposition}[Recovery of the initial scale on regular bands]\label{ls:datareg}
For any fixed smooth compact regular pass $m$ and either branch,
\begin{equation}\label{ls:early-restart}
 Y_4(mw_\sigma)+Y_4(mW_\sigma)\lesssim_m\delta^2.
\end{equation}
On a sufficiently small fixed patch about any of $\pm p,\pm q$
use the phase \eqref{ls:early-compact-phase} and the correction
$z=P w_\sigma-Q$ of \eqref{ls:early-division}, allowing $P$ to include the multiplier $\sigma A$.
Then its exact transformed equation there has
\begin{equation}\label{ls:dataregsource}
  \sup_t\|z\|_2\lesssim\delta,\qquad
  Y_4(z)\lesssim\delta^2,\qquad Z_*(R)\lesssim\delta^4 .
\end{equation}
No cubic subtraction is used on these four patches.
\end{proposition}
\begin{proof}
Let $m_B$ be a smooth plateau on
$1/B\le |k|\le B$, $||k|-K|\ge1/B$, supported with twice
the upper radius and half the excluded radii, with polynomial
derivative bounds. Put
\[
 M_B=1+\delta^{-2}\max_{\sigma} Y(m_B w_\sigma).
\]
For fixed large $C_0$ and sufficiently small $\kappa_1>0$ we prove
\begin{equation}\label{ls:datastep}
 M_B\le C B^C M_{C_0B}^{1/3},
               \qquad B_{\min}\le B\le\delta^{-\kappa_1}.
\end{equation}
Use separate narrow physical passes, soft cutoffs and parameter
plateaux as in Subsection~\ref{ls:4}, now through $2B$. All costs are polynomial
in $B$. In particular the curvature has an inverse polynomial gap
and $V-v(\xi)$ has gap $\gtrsim B^{-2}$. On large opposing
arguments use the reciprocal expansion of Subsection~\ref{ls:4} beyond
a large fixed multiple of $B$. The equal-time and two-time
perturbations are absorbed for small $\kappa_1$. For each
projected output $o$ the quadratic coefficient is bounded by
$CB^C$, vanishing outside $|o|\le CB$. By Cauchy on the two
Fourier inputs and \eqref{ls:low-energy}, $\|\widehat Q\|_\infty
\lesssim B^C\delta^2$, giving the same bound up to polynomial
constants in $L^2_x$ and $L^\infty_x$. The restart norm is
$O(B^C\delta)$ uniformly.

The cubic part of \eqref{ls:early-source} before the oscillatory exponential has actual
output $o$ on the physical patch enlarged by at most two soft
shifts. Choose these widths with polynomial costs so that
$c/B\le |o|\le CB$ and the patch still avoids both inflections
by $c/B$. This is a statement about the amplitude, with no
spectral support assumption on the exponential. Split the
inputs into those above $D_0 B$ and the complementary ones
through $2D_0 B$, for $D_0$ a sufficiently large fixed constant.

\subsubsection*{Three large inputs}
If all three are above $D_0 B$, the largest of their moduli
exceeds $3/2$ times the smallest. Indeed one spatial sign is
opposite the two others and its modulus equals the sum of the
other two up to $CB$. Make a smooth finite selection of the
separated pair with slack at ratio $4/3$. Write $H$ and $J$ for their
respective dyadic brackets. Subdivide both into fixed
relative patches with the stated gap. Proposition~\ref{ls:transverse}
gives $C H^{-s}\ep^4 J^{-\beta_s}$ on the raw pair for either
choice of labels. For the upper conversion use the instantaneous
error $O(H^{-s}\ep^2)$ against $O(\ep^2 J^{3/2-s})$ in $Y$.
The $J$ sum is bounded by $C H^{-s}\ep^4$. Each undivided
cubic coefficient, with parameter derivatives, has kernel mass
$\lesssim B^C H^{5/2}$ by two ordinary input derivatives, volume
and at most one differentiated raw slot. Keep the third input
in energy. Thus the contribution to $Z_*$ is at most
\[
 C B^C\sum_H(1+\log H)^C H^{5/2-s}\delta\ep^4
                    \lesssim B^C\delta^4 .
\]
This argument does not divide by a three-input temporal phase.

\subsubsection*{Two large inputs}
Suppose the maximum exceeds $D_1B$, with $D_1\gg D_0$, but
a slot $j$ is bounded by $2D_0B$. The remaining inputs $k,l$
are comparable in modulus to $H\gg B$. For opposite branch
signs on $k,l$ use the preceding product, which needs no
ratio separation in this case. For the same sign $\lambda$
we first sum the large derivatives. On the two large arguments
of the quadratic correction, for projected total $o$,
\[
 Q_{\lambda\lambda}(k,o-k)=Q_\infty(o)+O(B^C/H),\qquad
 Q_{-\lambda,\lambda}(k,o-k)=O(B^C/H).
\]
The bounds include fixed derivatives in $k/H$ and ordinary
derivatives in $o$. The common-label denominator tends to
$\lambda a o-\sigma F(o)$ with inverse polynomial gap, and
the opposite-label denominator has size $H$. The limiting
vertex is independent of the spatial sign of $k$.

For branch $\mu$ on $j$ the two differentiated large substitutions
in $-Q(\bb,w)-Q(w,\bb)$ have, up to a common factor, the sum
\begin{align*}
 &\sum_{\tau=\pm1}(k+j)Q_{\tau\lambda}(k+j,l)
                               \,2 M_{\tau\mu\lambda}(j,k)\\
 {}+{}&\sum_{\tau=\pm1}(l+j)Q_{\tau\lambda}(l+j,k)
                               \,2 M_{\tau\mu\lambda}(j,l).
\end{align*}
By \eqref{ls:early-vertex},
$2 M_{\lambda\mu\lambda}(j,k)=\mu A(j)+O(B^C H^{-2})$.
The potentially large derivatives combine using $o=k+l+j$,
\[
 [(k+j)+(l+j)]Q_\infty(o)\mu A(j)
   =(o+j)Q_\infty(o)\mu A(j)=O(B^C).
\]
The merger of the large inputs already has derivative $o-j$.
The other terms in Subsection~\ref{ls:2} have no large derivative here.
Thus the combined kernel in coordinates $o,j,k/H$ has mass
$O(B^C)$ per $H$ including parameter derivatives. The paired
substitutions must be added before splitting into asymmetric
patches.

With $j$ on the next regular plateau use $Y$ of that field and
sum the other two energies at the actual time by Cauchy and
bounded overlap. The translated lower supremum is bounded by
the same function of time for every $H$. This gives at most
$CB^C \delta^4 M_{C_0 B}$. With $j$ low or near an inflection,
use \eqref{ls:transcomp} against one upper and keep the other in
energy. In converting the upper to the raw field against an
exceptional input, expand $h-n$ to quadratic degree and use
\eqref{ls:prod} on the two children at a largest child scale.
This gives $CH^{-s}\ep^3$ in the normalized spacetime second
norm, also valid on the tail by the trial. The exceptional
supremum supplies another $\ep$. Summing in $H$ is now harmless.

\subsubsection*{Bounded slots and closure}
On inputs bounded by $D_1B$ use $C_0$ large enough for a
regular input to lie on the next plateau, or restrict all
inputs within $O(1/(C_0B))$ of exceptional centers.
The first case uses that regular $Y$ and two energies. For a
low and an inflection slot use \eqref{ls:earlycompact} and the
last energy. The cost is $\lesssim B^C\delta\ep^{13/4}
\lesssim B^C\delta^4$. Three lows and three inflection slots
summing near a single inflection are excluded. For the remaining
three-inflection case use the external-parameter subtraction
at $\pm3K$ from Subsection~\ref{ls:4}. Its instantaneous restoration cost is
$O(B^C\ep^3)$. This case is absent at the four specified targets.

Each quartic source has at least one input of modulus $\gtrsim B^{-1}$.
For the extra subtraction this follows also after a substitution
or multiplication by the differentiated phase, since at least two
inflection inputs remain. By Subsections~\ref{ls:4}--\ref{ls:6} this slot has
$Y\lesssim B^C\ep^{3/2}$. For clarity, in the regular recursion
\eqref{ls:rec} one may start at $CB$ by choosing the terminal
exponent $\kappa_1$ smaller than half the exponent available
there in the $\delta$ variable. The number of steps is still
$\gtrsim\log(1/\delta)$, and the product of polynomial constants
is polynomial in $B$. The other slots use two energies and a spare
supremum. For maximum bracket $H\gg B$ the actual output of the amplitude
has size $O(B)$ before the exponential. Hence a second input
is comparable to $H$. This remains true for an insertion in the
three-inflection correction or multiplication by a soft phase
derivative. Use the largest slot in $Y$ by \eqref{ls:initial:Y}
and the second in energy with its trial decay. With one more
energy and a spare supremum, the volume and single derivative
bound gives at most
\[
 C B^C H^3 (\ep^2 H^{4/3-s})(\ep H^{-s})\ep^2
          = C B^C\ep^5 H^{13/3-2s}
\]
per dyad by the two-slot selection in Subsection~\ref{ls:1}. The exponent
is at most $-11/3$. Including $H\lesssim B$, the result is
at most $CB^C\ep^{9/2}\lesssim B^C\delta^4$.
Higher terms use the
instantaneous bounds of Subsections~\ref{ls:2} and~\ref{ls:4}. Each estimate tolerates
the additional parameter derivative before taking suprema.

The corrected source therefore costs $CB^C\delta^4 M_{C_0B}$.
Use \eqref{ls:block} with $d=L_0 M_{C_0 B}^{-4/3}$. By \eqref{ls:early-scale-restart},
the homogeneous and forced terms satisfy
\[
 \delta d^{-1/4}=\delta^2 M_{C_0B}^{1/3},\qquad
 \delta^4 M_{C_0B}d^{1/2}=\delta^2 M_{C_0B}^{1/3}.
\]
This proves \eqref{ls:datastep}. Iterating from any fixed $B$ gives a
uniform bound as in Subsection~\ref{ls:4}. Applying \eqref{ls:block}
with $p=4$, $d=L_0$ and the improved source bound as in
Subsection~\ref{ls:6} gives the $Y_4$ estimate $O(\delta^2)$ on
each fixed regular pass.
By \eqref{ls:early-convert}, the conversion on that pass
uses $\|h-n\|_1\lesssim\delta^2$, giving \eqref{ls:early-restart}.
The preceding source bound on a fixed patch about $\pm p,\pm q$
is the exact one for $z$, proving \eqref{ls:dataregsource}.
\end{proof}

Thus on every interval of length at most $L_0$ the compact waves
near $\pm p,\pm q$ in \eqref{ls:early-match} satisfy
\eqref{ls:early-restart}--\eqref{ls:dataregsource} with the original
$\delta$. We next use these bounds in the estimates for transfer
to high frequencies on the longer intervals of length at most $T_*$.
\section{Energy transfer at high frequencies and the two signed sources}\label{sec:signed-sources}

The averaged source bound in \eqref{ls:upper:est} is $O(\ep^6)$.
On the time scale of \eqref{ls:target} this gives only
$T_*\ep^6=\delta^{-6\eta}$. We isolate the two terms in
\eqref{ls:mid-two-sources} that must be integrated with their signs.
Proposition~\ref{ls:tail-law} will bound the remaining source
in the same averaged norm by $O(C_j\ep^{8+\nu_2})$.

\subsection{Compact synthesis and the order of the square sums}\label{ls:13}
\label{ls:sec:synthesis}

The first difficulty occurs at the velocity $v(p)=a$.
To use \eqref{ls:dataregsource} near $p$ and $q$ on successively
narrower frequency intervals, we form one profile on the whole
patch and restrict its spectral variable. This allows a separate
maximizing time on each interval, as in the definition of $E_J$.

Use a block $I$ of denominator $\gamma^{-4}$, with either
$\gamma=\delta$ or $\gamma=\ep$. The latter blocks are shorter.
On either type of block take $P=\rho$ or $P=\sigma A\rho$ in
Subsection~\ref{ls:2} with $\rho$ a smooth real pass on a sufficiently small
signed patch about $p$ or $q$ or their negatives. Let $\Pi$ be
the spectral enlargement there. Keep the same parent $\rho$ and
phase on all subintervals of the frequency patch. With this phase
the time derivative of the adjoint profile contains only the
transformed source $R$ of Subsection~\ref{ls:2}. More precisely, set
\begin{align}
 S_t c(X)&=\int e^{i\varphi(t,X,k)}\Pi(k)c(k)\frac{\dd k}{2\pi},
 &\varphi(t,X,k)&=Xk-t\sigma F(k)-\Psi(t,X,k),\nonumber\\
 \alpha(t)&=S_t^*z(t),&
 \dot\alpha(t,k)&=\Pi(k)\int e^{-i\varphi(t,X,k)}R(t,X,k)\dd X .
 \label{ls:adjoint}
\end{align}
The spectral $L^2$ space uses $\dd k/(2\pi)$.
A change of time origin is absorbed in the data. Put $G_*(t,X)$
equal to the sum of the suprema of the amplitude and its first
four parameter derivatives as in Subsection~\ref{ls:2}. By
Proposition~\ref{ls:datareg} or Subsections~\ref{ls:4} and~\ref{ls:6} at trial size,
\begin{equation}\label{ls:synbase}
 \sup_I\|z\|_2\lesssim\gamma,\qquad
 Y_4(z)\lesssim\gamma^2,\qquad [\|G_*\|_1]_2\lesssim\gamma^4.
\end{equation}
In the trial-size argument no triple of exceptional centers can
sum to the physical patch, including its soft shifts. The same
conclusion holds on other fixed regular patches avoiding all
these triple sums.

\begin{lemma}[Separate time suprema for the spectral masks]\label{ls:profile}
For measurable spectral masks $m_i$ with $\sum_i |m_i|^2\le1$
and $V_i=S_t(m_i\alpha(t))$,
\begin{equation}\label{ls:mid-profile-sum}
 \left(\sum_i\sup_I\|m_i\alpha(t)\|_2^2\right)^{1/2}
 +\left(\sum_i\sup_I\|V_i(t)\|_2^2\right)^{1/2}
 +\gamma^{-1}\left(\sum_iY_4(V_i)^2\right)^{1/2}
     \lesssim\gamma .
\end{equation}
Masks are fixed in time. The first two suprema can be taken
separately for every $i$.
\end{lemma}
\begin{proof}
The free estimate of Subsection~\ref{ls:2} gives
$\sup_I\|S_t c\|_2+\|S_t c\|_{L^4_t L^\infty_X}\le C\|c\|_2$
with ordinary time measure. For the increments on an interval
$J\subset I$ use the adjoint estimate to get
\[
 \|\alpha(\sup J)-\alpha(\inf J)\|_2
                 \lesssim\|g\|_{L^{4/3}(J)},\qquad g(t)=\|G_*(t)\|_1 .
\]
Indeed after an extra cutoff equal to one on $\operatorname{supp}\Pi$,
expand only the amplitude $R$ in a Fourier series on a larger fixed
parameter interval. The spatial first norm of each coefficient
is at most $C\la{n}^{-2}g(t)$ by two integrations, and each mode
modulates the adjoint output unitarily. By \eqref{ls:synbase},
$\|g\|_{4/3}\lesssim (\gamma^{-4})^{3/4}\gamma^4=\gamma$.

For a nontrivial interval bisect the probability measure obtained
by averaging normalized length with normalized $g^{4/3}\dd t$,
omitting a zero summand and renormalizing. Let $I^\pm_{jk}$
be the right and left children, respectively, of a level-$j$ cell.
Use half-open intervals, closing the last endpoint. Write $a_{jk}$
for the increment on the left child. Then at every time
\begin{equation}\label{ls:steps}
 \alpha(t)=\alpha(\inf I)+\sum_{j\ge0}\sum_{k<2^j}
        \mathbf1_{I^+_{jk}}(t)a_{jk},\qquad
 \left(\sum_k\|a_{jk}\|_2^2\right)^{1/2}\lesssim 2^{-j/4}\gamma ,
\end{equation}
where $0\le k$. In fact each increment is $O(2^{-3j/4}\gamma)$
and the remainder on the cell containing $t$ tends uniformly to
zero by the same estimate. The mask condition and \eqref{ls:steps} give
\[
 \left(\sum_{i,k}\|m_i a_{jk}\|_2^2\right)^{1/2}
 \le\left(\sum_k\|a_{jk}\|_2^2\right)^{1/2}
 \lesssim 2^{-j/4}\gamma .
\] For fixed $i$ the time cells on the right are disjoint,
so the fourth norm and time supremum of the synthesis are
bounded by the square sum of the corresponding data norms
after applying the homogeneous estimate on each child.
Sum in $j$ outside both square sums and include the initial term.
Normalizing the fourth norm supplies a factor $\gamma$,
which proves \eqref{ls:mid-profile-sum}.
\end{proof}

\subsubsection*{Fixed masks in physical space}
For smooth $d$ supported where $\rho=1$ compare $V_d=S_t(d\alpha(t))$
to $U_d=d(D)w_\sigma$ or $d(D)W_\sigma$, according to the choice
of $P$. In both cases
\begin{equation}\label{ls:compareone}
                    \sup_t\|V_d-U_d\|_1\lesssim_d\gamma^2 .
\end{equation}
Indeed the kernel in the comparison with $d(D)z$ is
\[
 \int e^{i(X-Y)k}d(k)\Pi(k)^2
       \left(e^{-i(\Psi(t,X,k)-\Psi(t,Y,k))}-1\right)
                 \frac{\dd k}{2\pi}.
\]
Interpolate the increment from zero, retaining the explicit
factor $(X-Y)v_\mu(t,Y+\theta(X-Y))$ from the spatial derivative,
with the smooth coefficient $b_\mu(k)$ of Subsection~\ref{ls:4}. The first
phase derivative in the interpolation has magnitude at least
$|X-Y|/2$. Four integrations by parts for large displacement
give a majorant
\[
 C_d |r|\la{r}^{-4}\sum_\mu\int_0^1
                    |v_\mu(t,X-\theta r)|\dd\theta,\qquad r=X-Y .
\]
Use two energies, one on the translated $z$. The quadratic
correction uses its bounded kernel and two energies.
The logarithmic correction uses $\|h-n\|_1\lesssim\gamma^2$.

On trial-size blocks we also have the pointwise majorization
\begin{equation}\label{ls:compareprod}
 |V_d-U_d|(t,X)\le\sum_i\int |A_i(t,X-y)C_i(t,X-z)|
                                               \dd\mu_i(y,z),
\end{equation}
with positive measures of summable masses, $Y_4(A_i)\lesssim\ep^2$
and $C_i$ fields admitting the unrestricted estimate \eqref{ls:prod}
against the weighted upper family. Here $d$ is fixed and all bounds
may depend polynomially on finitely many derivatives of $d$.
For the kernel difference take $z$ and the explicit soft field.
For $Q$ and the quadratic logarithm at least one child is regular
since the small output patch with its soft shifts misses all
sums of two exceptional centers. Use \eqref{ls:strong:Y} on that
child, with the common majorant at large frequencies, and use
the other as $C_i$. The analytic logarithm tail is $n$ times a
field of trial supremum $O(\ep^2)$. These arguments use no
inverse comparison for a narrow spectral mask.

\subsubsection*{An equal-time bound}
For a smooth subpass $m$ of width $b_1\lesssim1$ with uniformly
bounded scaled derivatives, both $S_t(m\alpha)$ and
$S_t(m\dot\alpha)$ have pointwise majorants
\begin{equation}\label{ls:cellkern}
 K_{b_1}*|z|,\quad K_{b_1}*G_*,\qquad
 K_{b_1}(r)=C b_1(1+b_1|r|)^{-3}.
\end{equation}
Use three integrations by parts at fixed time in the rescaled
parameter as above, now without interpolating the difference.
The positive-order derivatives of the perturbation are
$O(\ep b_1|r|)$ in this coordinate, uniformly down to arbitrarily
small widths. A Fourier mode in that coordinate costs a fixed
polynomial in its index. Thus products with one profile derivative
have a common majorant of averaged spatial first norm
$O(\gamma^6)$ for all cells of comparable width, by
\eqref{ls:synbase}, Cauchy and convolution. This estimate uses the
continuous derivative in \eqref{ls:adjoint}. The decomposition
\eqref{ls:steps} was used only for norms.

\subsection{The upper source paired with its own band}\label{ls:14}\label{ls:sec:paired}
For now take blocks of denominator $\ep^{-4}$.
For the signed integrals in Subsection~\ref{ls:15} we need the
product of the upper source and a translate of its own band.
The factor $N^{1-s}$ in \eqref{ls:secondforcing} becomes $N$
when the upper input is measured in $H^s$. Accordingly, on a
signed upper band $N_1\le N\le\ep^{-1}$ use
Subsection~\ref{ls:5} with the parent mask $\sigma A\rho_N$, where $\rho_N$
is a fixed relative plateau on the desired patch. Use
\eqref{ls:adjoint} with the upper phase, replacing $z,R$ by
\[
                   Z=N^s(f-Q),\qquad G=N^sR .
\]
In this subsection $Z$ denotes a field and $G_*$ is the sum of
suprema through four derivatives $N\partial_\xi$. The desired
upper estimate uses the product before applying a spatial norm.

\begin{lemma}[Source estimate on a translated upper band]\label{ls:paired}
For $s\ge4$, uniformly in a fixed displacement,
\begin{equation}\label{ls:pairedsrc}
 \sup_z\av\int |Z(t,X+z)|\,G_*(t,X)\dd X\lesssim N\ep^6 .
\end{equation}
The comparison for any smooth fixed relative mask $d$ on the
plateau of $\rho_N$ satisfies
\begin{equation}\label{ls:uppercompare}
       \|N^s d(D)W_\sigma-S_t(d\alpha(t))\|_{\rm av}\lesssim_d\ep^3 .
\end{equation}
In addition \eqref{ls:cellkern} holds with $Z,G_*$ on the right
for smooth cells of any width $b_1\lesssim N$ with the corresponding
scaled derivative bounds.
\end{lemma}
\begin{proof}
Write $D_J=J^{1-s}$ for an inhomogeneous dyad. Against a raw
$w_J$ use the bound $\ep^3D_J$ for the translated product with
a weighted linear upper, by \eqref{ls:prod}, \eqref{ls:strong:Y}
and instantaneous energy. This includes fixed bounded $J$
with a change of constant. A ball of any radius costs $C\ep^3$
and a high complement above $cJ$ costs $C_c\ep^3D_J$ by summation.
The bounds are for each upper, with no square sum needed here.

The correction $N^sQ$ has instantaneous energy norm $O(\ep^2)$
and normalized spacetime second norm $O(\ep^3)$.
For the first use the kernel costs $c_J$ in \eqref{ls:phaseb} with
$J^{1/2-s}$ on the smaller slot. For the second use the
translated product with the weighted larger child and sum
$c_JD_J$. Indeed $c_J\lesssim J^2$ in both cases of \eqref{ls:phaseb}, and
\[
 \sum_{J\lesssim N}c_J D_J+
                 \sum_{J\lesssim \lambda_0 N}J^2D_J\lesssim1 .
\]
For two much larger opposing inputs the second estimate uses
$N^{s+2}\sum_{H\gg N}H^{-s}D_H\lesssim1$ and the energy
estimate is easier. The logarithmic conversion has the same
bounds by taking a largest child in the quadratic and using
the trial for higher orders. Consequently $Z$ has instantaneous
energy norm $O(\ep)$ and its translated product with a raw
$J$ input also costs $C\ep^3D_J$. For the correction part of
this last assertion, use its instantaneous energy and the
trial supremum of the $J$ input.

For a homogeneous flux of degree $d\ge2$ projected at $J$,
mark one child above $cJ/d$ by telescoping. On the unit ball
take any child. For any weighted raw upper $U_H$ one has,
also with independent fixed translations,
\begin{equation}\label{ls:twopairs}
 \av\int |Z|\,|U_H|\,|\nn_{J,d}|\dd X
                       \lesssim C_s^d \ep^{d+4} D_J .
\end{equation}
Indeed pair the marked child and one other child separately
against the weighted fields and use trial suprema on the
rest. The polynomial loss in $d$ and the analytic kernel costs
are absorbed in $C_s^d$. A projection of the whole group
only translates its children together. Nonlinear fluxes at $J$
also admit the one-pair bound $O(\ep^3D_J)$ against $Z$, either
by the trial quadratic $H^s$ bound or by the same expansion.

For the source, apply \eqref{ls:secondforcing} with the parent
mask $\sigma A\rho_N$. Its scaled derivatives have the
same bounds as in Subsection~\ref{ls:5}. Thus
Cauchy gives \eqref{ls:pairedsrc} with the weight restored,
\[
 \sup_z\av\int |Z(t,X+z)|G_*(t,X)\dd X
 \le \sup_t\|Z(t)\|_2\,\|G_*\|_{\rm av}
 \lesssim \ep\cdot N\ep^5 .
\]

For the equal-time kernel at width $b_1$ all positive-order
derivatives of the phase perturbation in the cell coordinate
are bounded by $C\ep b_1|X-Y|$. This follows by differentiating
the coefficient of Subsection~\ref{ls:5} and summing
$\sum_{J\lesssim \lambda_0 N}J^2\|w_J\|_\infty\lesssim\ep$.
Thus the proof of \eqref{ls:cellkern} applies. In particular
any such synthesized upper has translated product of cost
$C\ep^3D_J$ against a raw $J$ pass. For a mask of width comparable
to $N$ interpolate the equal-time kernel increment as in Subsection~\ref{ls:13}.
On soft dyad $J$ this inserts $CNJ^2|X-Y|$ and an explicit
soft field, with four integrations by parts in the scaled
variable at large displacement. More precisely inverse Fourier
transformation in the soft frequency after its dyadic rescaling
adds an integrable majorant in the corresponding translation.
Mixed derivatives of the coefficient obey the same bounds
by \eqref{ls:phasea}. The displacement integral of
$N(1+N|r|)^{-4}N|r|$ is bounded. Pair the soft field with $Z$
and sum $J^2D_J$. Together with the two correction bounds
above this proves \eqref{ls:uppercompare}. This last comparison
is made only on a full relative mask.
\end{proof}

\subsection{The square of the velocity difference}\label{ls:15}\label{ls:sec:mismatch}
The gap hypothesis of \eqref{ls:transcomp} fails for upper waves
with a same-branch companion near $p$, since $v(k)\to a=v(p)$ as
$|k|\to\infty$. The factor that vanishes at this crossing will be
available in the quartic source of Lemma~\ref{ls:auxlaw}. We
therefore retain $v(k)-v(l)$ inside the bilinear expression. Both terms must have the same
relative translation. In the next statement $\tau_y g(X)=g(X+y)$.

\begin{proposition}[The velocity difference at a matched pair]\label{ls:absolute}
Let $g$ be a fixed smooth pass of $W_\lambda$ near $p$ or $-p$.
Take $f_N=N^s m_N(D)W_\lambda$ on signed upper dyads with
uniformly smooth relative masks as in Subsection~\ref{ls:9}. For $T\ge\ep^{-4}$,
\begin{equation}\label{ls:absvel}
 \sum_N\sup_y\av\left\|
     (v(D)f_N)\tau_y g-f_N\tau_y(v(D)g)\right\|_2^2
                        \lesssim \ep^8 .
\end{equation}
The two inputs may have independent spatial signs.
\end{proposition}

\begin{proof}
It suffices to use a finite set of dyads with a separate fixed
shift $y_N$ for each. Partition the interval into blocks of
denominator $\ep^{-4}$, starting at the left endpoint. It suffices
to prove the result with this denominator on each block, since
their number is at most $2T\ep^4$. Work on one block.
Use the variables $x,h$ for the upper pair and $y,z$ for the
compact pair, conjugating the second of each pair. Upon expansion
the coefficient in the square is
\begin{equation}\label{ls:dprod}
 D_0D_1=(v(x)-v(y))(v(h)-v(z)).
\end{equation}
First replace the two compact entries in each of the four separated
products by the syntheses of Subsection~\ref{ls:13} with $P=\lambda A\rho$.
Only fixed smooth masks are used at this step. The total error
is $O(\ep^8)$ by \eqref{ls:compareprod}. Indeed pair the unrestricted
child with one upper by \eqref{ls:prod}, take the other upper in
energy and the two remaining compact factors in fourth norms.
For the sum over $N$ use Cauchy on the spacetime integrals with
the two common compact suprema on the side containing the
single upper energy. The latter square sum is taken at the
actual time. The shift translates the entire compact synthesis,
including the phase coefficients. It is never placed on its
spectral datum.

\subsubsection*{Two signed current estimates}
We give the estimates used before any velocity division. A pair
of syntheses in one band has a common phase $\varphi$ and
possibly different masks $m,n$ on the continuous profile
$\alpha$. Use a sesquilinear integral with oscillatory factor
$\exp(i\varphi(t,X,k)-i\varphi(t,X,l))$, amplitudes
$\Pi(k)m(k)\alpha(t,k)$ and $\overline{\Pi(l)n(l)\alpha(t,l)}$
and spectral measures as in \eqref{ls:adjoint}. To cancel the
derivatives of the exponential in the current law, factor $k-l$
out of the spatial derivative of the phase difference and $-(k-l)$
out of its time derivative. This gives the density and flux coefficients
\[
 P_c=1-d_{\Psi_X}(k,l),\qquad
 Q_c=\lambda d_F(k,l)+d_{\Psi_t}(k,l),
\]
where divided differences are in the parameter. Since
$\partial_tP_c+\partial_X Q_c=0$ and the phase difference has
derivatives $-(k-l)Q_c,(k-l)P_c$ in time and space, respectively,
the source consists precisely of the two density terms with a
profile derivative on one slot. The identities follow first on
smooth inputs and then in distributions by the kernel bounds.
All masks are time independent. The two bands may have different
phases. We use smooth cells of comparable width within each band,
and the two masks in one product can belong to different cells.
A bounded number of occurrences of each cell is allowed in the
tuple sum at a given scale. In particular one may repeat a cell
in both slots.

Write $s_H=d_F(x,h)$ and $s_C=d_F(y,z)$. Denote by
$\mathcal J(A)$ the normalized space-time integral of the four
waves with coefficient $A$ in the spectral variables. The compact
waves are always translated together. The following two bounds
are sums of absolute values of \emph{signed} integrals. All cells
have bounded rescaled smooth seminorms. Extra Fourier modes in the
rescaled coordinates are allowed with a polynomial cost.
\begin{enumerate}
\item If both pairs are synthesized, at one $N$, and at a fixed
velocity diameter $\rho_1$ with upper widths comparable to
$\min(N,\rho_1N^3)$ and compact widths comparable to $\rho_1$,
then
\begin{equation}\label{ls:doubleest}
       \sum_{\rm tuples}|\mathcal J(s_H-s_C)|\lesssim N\ep^8 .
\end{equation}
\item If the uppers are the physical waves, keep the original
upper masks smooth on the relative scale. For any fixed common
pair of compact cells and common mask modes, with the uppers
allowed to depend on $N$,
\begin{equation}\label{ls:hybridest}
       \sum_N|\mathcal J(s_H-s_C)|\lesssim\ep^8 .
\end{equation}
Here $\mathcal J$ uses ordinary Fourier variables on the upper
pair. Neither estimate imposes the spatial plane relation
$x-h+y-z=0$ on the spectral parameters.
\end{enumerate}

For \eqref{ls:doubleest} apply the half-line identity of Subsection~\ref{ls:3}.
The sums of spatial first norms of densities at each time are
$O(\ep^2)$ on either band. In fact expand $P_c$ in the two
scaled coordinates, use equal-time boundedness of synthesis
on each factor and sum their data squares by bounded incidence.
The coefficients are uniformly summable since the primitive
derivatives have uniform scaled secant bounds. For example on
the upper patch the soft $J$ contribution to either nonfree
coefficient is a multiplier of size $CJ^2$ on a soft input
or its nonlinear flux, by \eqref{ls:phasea} and the segment formula.
Its derivatives in both cell variables obey the same estimate,
also when the two cells are distinct. The corresponding compact
coefficients have bounded cost. All coefficient expansions here
are made after the conservation identity has been differentiated.

Each upper source has a common instantaneous spatial first norm
majorant
\[
 C\int (K_b*G_*)(X)(K_b*|Z|)(X)\dd X,\qquad
                     b=\min(N,\rho_1N^3).
\]
Indeed expand $P_c$ and apply Lemma~\ref{ls:paired} on the two
cells, using sufficient derivatives to compensate for the
polynomial mode losses. Its average is $O(N\ep^6)$ by
\eqref{ls:pairedsrc} and integration in the two fixed kernel
translations. On the compact band use \eqref{ls:cellkern} to get
a common majorant of average $O(\ep^6)$. In the source terms
sum the opposite masses before taking the time average.
The endpoints cost $O(\ep^4\ep^4)$. To remove a nonfree coefficient
keep one explicit soft field. Pair that field with one synthesized
upper by the last kernel estimate of Subsection~\ref{ls:14} and \eqref{ls:prod},
at cost $C\ep^3D_J$ for the upper soft dyad $J$, or $C\ep^3$
for the compact coefficient. The nonlinear soft flux admits
the same bounds. Keep the other upper in energy and use two
compact fourth norms, summing their product over cells by
Lemma~\ref{ls:profile} and bounded incidence. The soft sum
$\sum J^2 D_J$ converges. A second nonfree coefficient needs
only its supremum after the expansion. This proves
\eqref{ls:doubleest} since the common branch sign has modulus one.

For \eqref{ls:hybridest} use Lemma~\ref{ls:upper:law} for the physical
upper pair, with conjugation incorporated by reflecting the
second mask. The upper masses at each time and the averaged
first norms of the upper sources already sum with the required
powers. The compact first norms are common across $N$ even with
the separate shifts. Compact nonfree terms against the upper
quadratic are treated as above, this time with \eqref{ls:prod}
summed in upper squares and common compact fourth norms.
An upper transport or cubic correction uses its spare in a
translated product with one weighted upper, the other upper
in energy and both compact fourth norms. The sum costs
$C\ep^8$ by the geometric upper factor in \eqref{ls:upper:kernel}
and $\sum J^2D_J<\infty$. This also permits a bounded extra
compact nonfree coefficient.

Finally the leading upper law is filtered by $\Theta$. Move
its convolution onto the compact product. At displacement $r$
in its kernel, suppressing the two compact primitive increments
gives precisely $\Theta$ on the compact spectral difference,
hence one. To bound the error interpolate each increment.
The inserted spatial derivative of the primitive is a translated
soft field multiplied by a bounded spectral coefficient and $r$.
The remaining interpolated increments have parameter derivatives
bounded by $C_j\ep |r|$, hence their exponentials have Fourier
coefficients summable with a fixed polynomial loss in $|r|$.
After expansion, use the same soft-field estimate. All displacement
moments needed here are those of $\check\Theta$, independently
of $y_N$. This proves \eqref{ls:hybridest} without a physical support
assumption on the compact waves.

\subsubsection*{Division at a fixed velocity scale}
Suppose the diameter of the four velocities is comparable to $r$,
and each cell has oscillation at most $\tau r$ for a sufficiently
small fixed $\tau$. On the upper patch use either a full
relative cell with this property or the widths specified in
\eqref{ls:doubleest}. The compact cells have width comparable to $r$.
We claim that a smooth coefficient of size $r^2$ with the same
scaled derivative bounds costs at most $r$ times the right hand
side of \eqref{ls:doubleest} or \eqref{ls:hybridest}, respectively.

Indeed either the two free secants differ by at least $cr$ or
there is a perfect matching between the two upper and the two
compact slots with both cross gaps at least $cr$. To see this,
the secant of $F$ on either signed patch is a convex combination
of the two endpoint velocities with both weights bounded below
by $\min|F''|/(2\max|F''|)$ on that patch. This follows by
integrating the derivative on the intervening segment. The ratio
is uniformly positive on each relative upper patch and each
fixed compact patch considered here. If both matchings fail
at a small threshold, one short edge from each matching gives
three velocities within twice that threshold of each other.
The fourth is separated by a fixed fraction of $r$. The convex
weights then separate the two secants. Choose the threshold
first and then $\tau$ to preserve these alternatives on smooth
enlargements.

In the first case divide by $s_H-s_C$. The quotient costs $O(r)$
in the scaled variables, since every positive derivative of a
secant there costs $O(r)$ by the segment formula and
$F''(x)=O(N^{-3})$ with its differentiated expansion.
Apply Fourier series on the four rescaled intervals, absorbing
the polynomial mode costs by taking sufficiently many derivatives.
In the second case first estimate the space-time second norm
squared of each matched pair. Repeat that pair in the four slots,
now with a conjugate copy of each wave. The corresponding
secant gap is $\gtrsim r$ throughout the two repeated patches.
Expand $r/(s_H-s_C)$ as above. This bounds the sum of the actual
nonnegative squared norms by $C/r$ times the appropriate signed
bound. For the original tuple first expand the given coefficient
divided by $r^2$ into modes, then use Cauchy in space-time and
over tuples on those matched pairs. This gives the same cost
$O(r)$ after restoring $r^2$. In the hybrid case the compact
Fourier modes are common at fixed $r$, and one takes the supremum
of the summable coefficient bounds over the participating $N$.
For a choice of matching depending on $N$, group the finitely
many alternatives first. This avoids taking a supremum of
a free compact estimate over a different family at each $N$.

\subsubsection*{The scales}
Take a dyadic $D\sim\ep^{-1/2}$ and
$w_N=C_1\max(D^{-2},N^{-2})$ with a large fixed $C_1$.
Separate the bottom compact region by the product of smooth
cutoffs at this scale in $|v(y)-a|$ and $|v(z)-a|$.
Telescope the complementary part by increasing this width in
factors of four. The resulting $r$ belong to one geometric sequence
since $N$ and $D$ are dyadic. On each shell the maximum compact
detuning from $a$ is comparable to $r$, and both upper velocities
are within a small fraction of $r$ of $a$ by the choice of $C_1$.
Use a bounded number of compact cells of width comparable to
$\tau r$ at that $r$. The diameter is comparable to $r$ and
\eqref{ls:dprod} costs $r^2$ with all fixed scaled derivatives.
Apply \eqref{ls:hybridest} and the division just proved, then
sum $C r\ep^8$ over the common sequence.

On the bottom with $N>D$, $w_N=C_1D^{-2}$. Expand each
difference about $a$. The normalized upper multipliers
$(v-a)/w_N$ are uniformly smooth on the relative patches and
the normalized compact multipliers are bounded on the spectral
cutoffs. Use the instantaneous squared upper energies and two
common compact second time norms from Lemma~\ref{ls:profile}.
The total cost is $C D^{-4}\ep^6\lesssim\ep^8$.

For $N\le D$ on this bottom, again subtract $a$ separately and
keep $w_N^2$ outside. Only now replace the two uppers by
Subsection~\ref{ls:14}'s common synthesis using \eqref{ls:uppercompare}.
The relative upper multipliers still have uniform derivatives.
The error on this $N$ is at most $C w_N^2\ep^8$ by its normalized
second norm, the other upper energy and two compact fourth
norms. These errors sum. Both pairs are now spectral. Decompose
by smooth dyadic shells of the diameter, for example by the
square root of the sum of the six squared velocity differences,
down to diameter $\ep^2$. At diameter $r\lesssim w_N$ partition
in velocity cells of width $\tau r$ on each signed patch.
The lengths of the inverse images of the velocity cells are
comparable to $r$ on the compact patch and to $\min(N,rN^3)$ on
the upper patch, up to the fixed aperture constants. The inverse
images have bounded rescaled
derivatives as in Subsection~\ref{ls:10}. Each cell has boundedly many
partners since all velocities differ by $O(r)$.
The earlier compact cutoff still has bounded rescaled derivatives.
Thus \eqref{ls:dprod} costs $O(r^2)$ also here. By \eqref{ls:doubleest}
and the division argument the nonbottom sum costs at most
\[
 C\ep^8\sum_{N_1\le N\le D} N\sum_{r\lesssim w_N}r
             \lesssim \ep^8\sum_{N\ge N_1}N^{-1}\lesssim\ep^8
\]
on dyads. For diameter at most $C\ep^2$ use the same cells at
$r=\ep^2$ without division. The coefficient costs $C\ep^4$.
Two upper energies and two compact fourth norms, summing by
bounded incidence and \eqref{ls:mid-profile-sum}, give $C\ep^{10}$
per $N$, summable over the $O(1+|\log\ep|)$ dyads.
Take independent suprema over the original displacements on
each finite family and pass to the increasing limit. This proves
\eqref{ls:absvel}.
\end{proof}

\subsection{Division of the upper quartic}\label{ls:16}\label{ls:sec:division}

We extend the physical law of Lemma~\ref{ls:upper:law} for a mass,
so $n(k)=\overline{m(-k)}$ there. We use two versions of the
extension. The first, used to improve separated products, permits
an absolute estimate on the source. In the second, used to estimate
the actual change of energy, we shall retain two signed terms.
The absolute bound \eqref{ls:auxbound} improves the separated
products in Proposition~\ref{ls:strictupper}. We use those products
in the second law, Proposition~\ref{ls:tail-law}.

Let $b=\sum k_i$ be the output frequency and $\Phi=\sum\sigma_i F(k_i)$.
Use symmetric unbarred coefficients, with the common $N^{2s}$ removed.
Adding symbols $C,J$ to the density and flux at degree $d$
contributes $-i\Phi C$ from the free evolution and $ibJ$ from
the spatial derivative. Thus at this degree
\begin{equation}\label{ls:mid-division}
 iB\ \longmapsto\ i(B-\Phi C+bJ),\qquad
 (B-\Phi C+bJ)|_{b=0}=B^0-\Phi^0 C^0,
\end{equation}
where the superscript zero denotes restriction to the plane $b=0$.
We must first divide on that plane. The flux then corrects the
difference off the plane. We use nested measurements as in Subsection~\ref{ls:9}, allowing
constants $C_j\le C2^{Cj}$ at level $j$. Both
signs of the upper frequency may occur in the mass. All uses of
the symmetry below refer to a mass, or its real polarization.

\subsubsection*{The uncut numerator}
Write the quartic part of the source after Subsection~\ref{ls:7} as
$i\Theta(b)B_N$. This notation requires no division at a zero
of $\Theta$. The smaller output cutoff of the cubic density
is supported where $\Theta=1$. For clarity, let $\mathcal V_r$
denote insertion of the homogeneous term of degree $r$ in the
$W$ equation divided by $i$. On a density coefficient this
means summing over its slots, replacing the chosen slot by the
sum of $r$ frequencies with its output label, multiplying by
the corresponding equation vertex, summing the output label,
and averaging over all permutations of the new labeled arguments.
The equation used here is
\[
 W_{\sigma,t}+i\sigma F(D)W_\sigma=-u\partial_x W_\sigma+G_\sigma .
\]
In particular the transport vertex in the ordered inputs $(t,k)$
is $-k$ with the label of $k$ retained and arbitrary label of $t$.
With $C_2$ the unfiltered measured square and $C_3$ the correction
of Subsection~\ref{ls:7}, the exact convention is
\[
 B_N=\mathcal V_3 C_2+\mathcal V_2 C_3 .
\]
The cubic transport flux has no fourth degree part, since
$u=W_++W_-$. We keep the transport in $\mathcal V_2$ until after
the sum over slots.

The cancellation needed before division in \eqref{ls:mid-division} is
\begin{equation}\label{ls:pairzero}
 B_N^0(x,-x,y,-y)=0
 \quad\text{if the labels agree within each displayed pair.}
\end{equation}
Indeed the diagonal quadratic coefficient on the plane is the even
part of $|m|^2$ on the measured label. Inserting any equation vertex
on the plane uses the old coefficient only on its plane. The vertices
are real and odd under simultaneous frequency reversal after removal
of $i$, since every elliptic multiplier before the derivative is
real and even. Thus the symmetrized cubic numerator on the plane is
odd, including for a complex mask. The cubic flux disappears there.
Division by the odd phase makes $C_3^0$ even, first at nonzero
phase and then by continuity. Consequently $B_N^0$ is odd, whereas
the tuple in \eqref{ls:pairzero} is unchanged up to a labeled permutation.
This proof applies before any ordering or further subdivision.

\subsubsection*{A bound that persists under insertion}
Order the brackets on the fixed strip $|b|\le P_*$ as
$H\sim H'\ge M\ge J_4\ge\cdots\ge J_d\ge1$, with $H\gtrsim N$.
In fact a group meeting the measurement has a child of this size,
and $N$ is sufficiently large compared to $P_*$. Write
\[
 k_1=x,\qquad k_2=b-x-\sum_{i=3}^d k_i .
\]
Use ordinary derivatives in $(b,x,k_3,\ldots,k_d)$ except that
for $H\gg M$ we use $x/H$ in place of $x$. The separation constant
can be taken arbitrarily large depending on the maximal degree eight.
Bounds on a symbol in these coordinates include its derivatives
through any prescribed fixed order, with constants adjusted for that
order. Take smooth masks with the corresponding finite seminorms.

Suppose an extended density of degree at least three has bound
$C_j(H/N) M^r$ in these coordinates on its own arguments, also
on overlapping charts. The corresponding bound for any insertion
through degree eight is
\begin{equation}\label{ls:increment}
                C_j(H/N) M^{r+1}
\end{equation}
on the new arguments, provided the quadratic transports are summed.
For this assertion the density is a smooth symbol on the whole
strip, zero off its supports. On a box of size $O(M)$ it satisfies
the ordinary bound $C_j(M/N) M^r$, by applying the estimate at
the actual smaller brackets. When $H\lesssim M$ this suffices
since a derivative in the equation costs at most $O(M)$.

For $H\gg M$ a sum containing both large entries is independent of
$x$ and of size $O(M)$. A sum containing only one remains of size
comparable to $H$. If the two large entries merge in the insertion,
the box bound times $O(H)$ proves \eqref{ls:increment}. In the other
case the two large entries survive. The elliptic vertices contain
only bounded multipliers on sums, with the derivative on the outer
inverse. The same estimates hold under scaled differentiation
by the preceding description of sums. In the quadratic commutator
a large differentiated $k$ with a small advector $t$ gives the
factor
\[
 k\big(A(k+t)-A(k)\big)=kt\int_0^1 A'(k+\theta t)\dd\theta
\]
of size at most $CM$ also with derivatives. A small differentiated
argument is already acceptable. For the two large transports by
the same $t$, their sum up to sign and a common multiplicity is
\[
             x(C_1-C_2)+(x+k_2)C_2 ,
\]
where here $C_i$ means the old density with $t$ added to argument
$i$. Indeed the advector coefficient is independent of the label
of the advected slot, so the two multiplicities in symmetrization
are identical. The segment between evaluations transfers $t$ at
fixed $b$ and fixed other arguments. It stays in the two-large
region. An extra derivative in $x/H$ therefore gives $O(M/H)$
times the old bound, also after any prescribed derivatives.
The second coefficient has $|x+k_2|\lesssim M$. This proves
\eqref{ls:increment}. New raw masks are imposed only after adding
the two shifts. For future use the same argument applies to a
density supported at bounded lower brackets with uniform scaled
bounds there.

Subsection~\ref{ls:7} gives $r=2$ for the cubic density by its pre-inversion
bound, using the sum of the extensions across chart boundaries.
The cubic elliptic insertion into the measured quadratic has
bounded ordinary and scaled derivatives since every moving upper
mask then has $N\sim H$. Hence
\begin{equation}\label{ls:undivided}
                         |B_N|\lesssim C_j(H/N)M^3
\end{equation}
in the derivative convention just specified.

\subsubsection*{Summing three transports}
We need the stronger bound
\begin{equation}\label{ls:tripletrans}
                 |B_N|\lesssim C_j(H/N)M^2 J_4
\end{equation}
in the same derivative convention. By \eqref{ls:undivided} it suffices
to consider $M\gg J_4$, with $M$ also large compared with $P_*$.
Write the inputs as $x_1,x_2,x_3,t$ in decreasing bracket order.
The estimates here precede all further localizations of the individual slots.

For the full cubic density on a triad $(X,b-X-Z,Z)$ with
brackets $L\sim L'\ge R$, Subsection~\ref{ls:7} gives
\[
 |\partial_{X/L}^i\partial_{Z/R}^k\partial_b^l C_3|
       \lesssim C_j(L/N)R^2 .
\]
Indeed patch the projected extensions with smooth relative cutoffs
on the raw brackets and a common total cutoff. In overlaps the
smallest slot is shared unless all scales are comparable. Changing
the large coordinate costs at most a bounded factor, since
$R/L\lesssim1$. The estimate holds on the entire strip,
including where a summand vanishes off its measurement.

When $t$ advects, sum the transports on all three other slots.
Up to sign and common multiplicity their contribution is
\[
 (b-t)C^{(1)}+x_2(C^{(2)}-C^{(1)})+x_3(C^{(3)}-C^{(1)}),
\]
where $C^{(i)}$ is the cubic density with $t$ added to $x_i$.
The label of each advected slot is unchanged. At fixed $b$
the two differences transfer $t$ along segments of length
$O(J_4)$. The first costs $O(J_4/H)$ times the cubic bound
and the second $O(J_4/M)$ times that bound. Indeed transferring
between the two largest differentiates only the large coordinate,
and the other transfer differentiates at most one additional
coordinate at scale $M$. The segment proof includes derivatives
in $b,x_3,t$ and the indicated transfer variable, since the
segments preserve all three scales and a derivative of the
prefactor $t$ costs one. These contributions obey \eqref{ls:tripletrans}.
A derivative on $t$ costs $O(J_4)$, as do the commutators
involving $t$ by the same segment bound as for \eqref{ls:increment}.

If $t$ is untouched, the old smallest bracket is at most $C J_4$.
When the top two merge, the old maximum is $O(M)$, so even an
$O(H)$ derivative costs in all $O(C_j(H/N) M J_4^2)$.
For $H\lesssim M$ this estimate covers every such insertion.
For $H\gg M$ with the upper pair surviving, combine its two
transports by $x_3$ as in \eqref{ls:increment}. The remaining
cost is $O(M)$ times the old bound, again sufficient. The
elliptic insertions have bounded cost in the same coordinates.
This proves \eqref{ls:tripletrans}.

\subsubsection*{Classification on the plane}
We test for both phase cancellation and agreement of group velocities,
as in the space--time resonance analysis of Germain, Masmoudi and
Shatah \cite{GMS}. Here we use the translated product estimates when
velocities separate, so no spatial moment of the data is needed.

Choose a fixed threshold $B_*$ sufficiently far into the convex
positive tail and large compared with $P_*$. Split both smaller entries by smooth cutoffs into
compact ones of modulus at most $2B_*$ and large ones of modulus
at least $B_*$. Take the lower threshold for the measured dyads
large after these choices. By \eqref{ls:mid-division}, choosing $C_4^0$ leaves the
source $R^0=B_N^0-\Phi^0 C_4^0$.
The two special regions to be retained, including reflections and
permutations, have upper labels $\lambda,\lambda$ and the following
compact pairs:
\begin{align}
 & (p,\lambda),\ (-p,\lambda) &&\text{(matched)},\label{ls:matchregion}\\
 & (p,\lambda),\ (q,-\lambda) &&\text{(opposite)}.\label{ls:oppregion}
\end{align}
These specify neighborhoods of the indicated points. The widths can
be made as small as desired before fixing the upper threshold.

With two compact frequencies and different upper labels divide by the
full phase, of order $H$. For equal upper labels the limiting
phase on the plane is the sum of the two compact contributions
$\mu F(y)-\lambda ay$, with error $O_{B_*}(H^{-2})$.
A compact velocity agrees with the limiting upper velocity only
on the same label at modulus $p$. If one such entry occurs, the
only zeros of the limiting phase are \eqref{ls:matchregion} and
\eqref{ls:oppregion}. Indeed $F(t)-at$ has its strict maximum on
$t>0$ at $p$, and $F(t)+at$ is strictly increasing there.
By compactness, away from the two regions we can divide with a
fixed gap or leave two compact entries each separated by a fixed
velocity gap from the uppers. Use smooth overlapping patches with
the smaller neighborhoods covered by the retained masks. On
\eqref{ls:matchregion}, in variables $x,-x-y+z,y,-z$, the full
numerator has a factor $e=y-z$ by \eqref{ls:pairzero} and a segment
at fixed $x,z$. Divide out this factor before multiplying by the
retained mask, keeping $e$ explicit in the source.

With three large entries divide when the compact modulus is near
$p$. If the three large labels coincide, the phase is within
$O(1/B_*)$ of the compact contribution above and is bounded away
from zero. If one label differs the uncanceled linear part at
that large frequency dominates the bounded compact contribution
near $p$. Elsewhere retain the term with the compact velocity
separated from both large upper velocities. In this latter case
the largest modulus exceeds the third by a fixed ratio. Indeed
when the third is much larger than the compact bound the largest
equals the sum of the other two large moduli up to $O(B_*)$.
For a bounded multiple of $B_*$ use the large lower threshold for $N$.

\subsubsection*{The four large frequencies}
Put $g(t)=F(t)-at$ for $t>0$. On the tail, $g,-g',g''$ are
positive, comparable to $t^{-1},t^{-2},t^{-3}$ respectively,
and have derivatives of order $n$ bounded by their own size
times $C_n t^{-n}$. This follows by expansion at infinity.
An average of any of these positive functions at affine arguments
in the tail controls its own ordinary derivatives when the slopes
are bounded. For scaled derivatives the same holds when each
moving argument has modulus comparable to $H$ and slope $O(H)$.
The reciprocal then costs just the inverse of the average by
the product rule.

All four-large terms will be divided. One exceptional label leaves
a linear term of magnitude twice $a$ times its modulus, dominating
all the tails. With two labels of each kind divide by the sum of
a same-label pair. The numerator vanishes there by \eqref{ls:pairzero}
and the phase quotient is up to sign a sum of two positive secants
of $F$, uniformly bounded below. When $H\gg M$ and upper labels
agree, take the sum of the smaller pair, moving one smaller and
one large entry. When the upper labels differ in this separated
case use the full gap of order $H$ instead.

For identical labels and $H\lesssim M$, three spatial signs against
one give an absolute gap at least $c/M$ since the sum of three
positive values of $g$ minus its value at the sum of the arguments
dominates the two largest values. With two signs against two,
write the magnitudes on the two sides as
$(u,u+d+t)$ and $(u+d,u+t)$. Apply the two successive segment
divisions by $d,t$ to the full numerator, using its zeros on both
axes. The phase after the same division is up to sign
\[
            \int_0^1\int_0^1 F''(u+\theta d+\tau t)\dd\theta\dd\tau .
\]
All arguments lie in the convex tail between the corner moduli.
The inverse costs at most $CM^3$ including derivatives, by the
positive average observation. On the segments for the numerator
use \eqref{ls:undivided} on the entire box of size $O(M)$, including
any smaller internal scales.

For identical labels and $H\gg M$ the smaller two frequencies
of the same spatial sign give a sum of tail values of modulus
at least $c/M$ against an upper difference $O(M/H^2)$.
For opposite signs divide first by their sum, using
\eqref{ls:pairzero}. The remaining phase is the difference of an
upper and a lower secant of $g$ on positive moduli. The latter has
modulus at least $cM^{-2}$ and dominates the former of size
$O(H^{-2})$. This domination persists in the derivative estimates
in the sense that each term and each derivative are bounded by a
constant times the dominating term. In both separated cases the
transfer segments for the numerator keep the large pair large.
This proves, with the patch cutoffs applied after removal of axes,
\begin{equation}\label{ls:divided}
                        |C_4^0|\lesssim C_j(H/N)M^6
\end{equation}
in the same derivative convention.

\subsubsection*{Tangential derivatives before division}
The kernel sums will use the sharper bound
\begin{equation}\label{ls:fourthsize}
                 |C_4^0|\lesssim C_j(H/N) M^2 J_4^2 .
\end{equation}
When $J_4\ll M$, use \eqref{ls:tripletrans}. With the fourth entry
compact the divisions have a fixed or growing gap. On four large
inputs take the direct quotient. With equal labels the fourth
tail term has magnitude $\gtrsim1/J_4$, and the other terms
together cost $O(1/M)$. This bound for the latter terms persists
under scaled transfer since only the two largest entries move.
For one differing label use the linear gap. For two of each
kind the same-label pair containing the fourth has sum of
modulus $\gtrsim M$. In the scaled chart the pair sum is
unchanged if the upper labels agree and has size comparable
to $H$ otherwise. Thus the reciprocal costs at most $C J_4$,
as required.

Suppose now $J_4\sim M$ is large. We suppress $C_j(H/N)$.
By \eqref{ls:undivided} a reciprocal costing at most $M$ is
admissible, so only two divisions require attention.
In both we take derivatives \emph{on the plane} before
introducing the chart cutoffs.

\paragraph{Four comparable moduli and two exchange axes.}
On the whole rectangle the four moduli stay comparable to $M$,
as each is between the extreme corners. Every plane derivative
of order at least two of the full numerator costs $O(M)$.
Indeed after merging two slots let $R$ denote the bracket of their
sum. The old triad has two slots comparable to $M$ and smallest
bracket comparable to $R$. An ordinary tangential derivative of
order $i$ of its cubic density costs $O(R^{2-i})$ by the two
scaled coordinates of Subsection~\ref{ls:7}. Each derivative acts at scale
$M$ or $R$, and the total is fixed. The quadratic vertex at order
$i$ costs $O(M R^{-i})$ since its multipliers see only the raw
entries and the merged sum. This includes $R=O(1)$. The cubic
elliptic insertion into the quadratic has bounded derivatives,
by the outer inverse and the measured singleton. The product
rule proves the assertion, even as a merged sum crosses zero.
Use the double segment integral of the mixed derivative in
$d,t$. Further derivatives still use at least two plane
derivatives. Multiplying by the reciprocal curvature average
of cost $M^3$ proves the bound $M^4$.

\paragraph{Separated upper pair and one exchange axis.}
Here $H\gg M$, the labels agree and the two smaller entries
have opposite spatial signs. In dividing by their sum keep
one smaller argument and one upper fixed. Move the other
smaller slot and the other upper at fixed total. The smaller
moduli along the segment stay comparable to $M$. We claim a
bound $O(M^2)$ for this one derivative of the numerator,
including further ordinary derivatives and the scaled upper
transfer.

For merger of the two uppers or the two smaller entries, let $R$
be the bracket of their sum, at most $CM$. The remaining two
entries have size $L$, respectively $M$ or $H$. Restoring the common
factor, the cubic costs $C_j(L/N)R^2$, and the vertex costs
$O(H)$ or $O(M)$ respectively. An ordinary plane derivative
saves a factor $R^{-1}$ in either, since the moving raw inputs
have scale at least $M$. Scaled transfer fixes the sum and
preserves these bounds. For a mixed merger the effective
scales are $H,H,M$. With both smaller variables scaled by $M$,
the two transports by a given smaller advector together cost
$O(M^3)$ by the transport identity used to prove \eqref{ls:increment}. The normalized
shift is $O(M/H)$ with all these derivatives. The commutator
and other mixed terms have the same bound directly, since
the merged sum remains large and the commutator difference
has the integral representation in Subsection~\ref{ls:16}. An ordinary
derivative in the specified smaller variable thus saves $M$.
The elliptic insertion in the quadratic is bounded as before.
This proves the claim. The reciprocal difference of secants
costs $O(M^2)$, yielding $O(M^4)$ here as well. This completes
\eqref{ls:fourthsize}.

\subsubsection*{Extension to nonzero output}
Use a smooth partition on the plane as above and project by moving
the second largest slot, keeping $x$ and the smaller slots fixed.
More precisely take a smooth partition of unity on the raw strip
selecting a large slot to move, then use the entire plane construction
at its projection. Thus no derivative of an ordering discontinuity
occurs. To keep the residual $\Theta(b)R^0$ in \eqref{ls:mid-division}
we solve
\[
 bJ_4^{\rm corr}=\Theta(b)(B_N^0-\Phi^0 C_4^0-B_N)+\Phi C_4 .
\]
In each such chart this gives
\[
 C_4=\Theta(b)C_4^0,\qquad
 J_4^{\rm corr}=\Theta(b)\left(
        \frac{\Phi-\Phi^0}{b}C_4^0-\frac{B_N-B_N^0}{b}\right).
\]
The first secant is a bounded average of velocities and the second
uses one derivative of \eqref{ls:tripletrans}. The remaining source
is precisely $i\Theta(b)R^0$ with the convention on $N^{2s}$.
For either special region insert an additional even cutoff
$\psi(b)$ equal to one near zero on a sufficiently small fixed
strip. Add $-\Theta(b)(1-\psi(b))R^0/b$ for that part to the flux.
The bounds \eqref{ls:divided} and \eqref{ls:fourthsize} persist, and \eqref{ls:tripletrans} holds
for the retained amplitudes, including the coefficient of $e$.
In both special regions $H\sim N$: a measured group on the plane
can contain neither zero nor two large entries since then its
frequency is bounded. It must contain exactly one, implying the
comparison. This support assertion also holds for the segment
extracting $e$. Off the plane the factor $e$ is still the literal
difference of the two compact frequencies. All extensions can
be symmetrized and averaged with their conjugate reflections to
give real laws.

\subsection{The auxiliary upper law}\label{ls:17}\label{ls:sec:auxiliary}
The factor $e=y-z$ retained in \eqref{ls:matchregion} measures
separation in frequency. To use the velocity estimate
\eqref{ls:absvel}, we will express $e$ in terms of two velocity
differences and a total derivative. First we bound the kernels
of the other terms in \eqref{ls:mid-division}, including those
produced by differentiating the quartic correction.

\subsubsection*{Inverting the symbols}
After assigning weight $H^s$ to each of the two largest inputs,
the factor $H/N$ in \eqref{ls:fourthsize} leaves the weight
\[
 D_{NH}=C_jN^{2s}H^{-2s}(H/N)=C_j(N/H)^{2s-1},
\]
where $j$ is the enlargement level.
Order the remaining brackets as $M\ge J=J_4\ge J_5\ge\cdots$.
All bounds are on fixed raw dyads. The general volume bound
in the coordinates of Subsection~\ref{ls:16} is $C M^2\prod_{i=4}^d J_i$,
since the total has bounded length and the first coordinate has
length $O(M)$ or is scaled. For $H\gg M$ save a factor $M$ in
this volume. We use the kernel inequality
\[
 \|\check m\|_1\lesssim_{d,k}
     \Big(\sum_{|\alpha|\le k}\|\partial^\alpha m\|_2^2\Big)^{1/2},
      \qquad k>d/2 ,
\]
after linear changes of coordinates, which preserve absolute
kernel mass. From \eqref{ls:fourthsize} the divided quartic has bound
\begin{equation}\label{ls:quartkern}
                      C D_{NH} M^3 J^{5/2}.
\end{equation}
This includes its flux. The retained quartic has bounded $J$ and
costs $C D_{NH} M^3$ by \eqref{ls:tripletrans}, including the coefficient
of $e$ on the matched region. We first improve the latter bound
when the third bracket grows, then treat differentiation of
the divided quartic.

\subsubsection*{Three large inputs}
For the retained quartic with three large entries one has
\begin{equation}\label{ls:threebig}
                      C D_{NH} M^2 .
\end{equation}
It suffices to consider $M$ much larger than the fixed compact
thresholds. In the proof of \eqref{ls:tripletrans} use $x_1/H,x_3/M$
together with the total $b$ and the compact argument $t$. Any group
containing a nonempty proper subset of the three large entries
equals one such entry up to sign and a bounded shift. Its derivatives
are bounded by its scale. In particular $x_1+x_2=b-t-x_3$ is
independent of the first coordinate. A group with all or none of
the large inputs is independent of both scaled coordinates.

When $t$ advects, the two transfers in Subsection~\ref{ls:16} have lengths
$O(1/H)$ and $O(1/M)$ in these coordinates. Their derivatives in
the new coordinates obey the same bounds, since on the segments
all three scales persist and Subsection~\ref{ls:7} permits the two scaled
derivatives of the old triad. The coefficient $b-t$ is fixed.
When $t$ is differentiated, it already costs a constant. With $t$
untouched the old triad consists of a pair and $t$. Merging the
top two gives a pair of size $M$, paying for the derivative $H$
through the leading factor $M/N$ of the old bound. With $H\gg M$
and the top pair surviving, their transfer by $x_3$ and its
derivative in $x_3/M$ cost $O(M/H)$ in the top coordinate.
The same group description gives the scaled bounds on the
commutator and elliptic terms. Thus the $C_j(H/N)M^2$ bound
persists in these coordinates. Relative patches, projection
to total zero and the compact cutoff selecting the retained
piece preserve it. The volume is now bounded, proving
\eqref{ls:threebig}.

\subsubsection*{The kernel at the two exchange differences}
We shall use the stronger estimate
\begin{equation}\label{ls:oldfour}
       C_j(H/N)M^2 J^2\log^2(2M)
\end{equation}
for the kernel of the \emph{density} before the Sobolev weights.
Here $J=J_4$. If $H\gg M$ it holds also after the transfer
derivative $H(\partial_1-\partial_2)$. If $M\gg J$ it holds
without the logarithm and also with $M(\partial_3-\partial_2)$.
When $H\sim M\gg J$, any one of the three large entries
may serve as the compensating slot in the latter estimate.

Work first on the plane. We estimate on boxes with each independent
coordinate scaled by its own width. Derivatives in these coordinates
give the kernel estimate without a volume loss. Pullback under
a linear substitution pushes the inverse Fourier measure forward by
the transpose map. This also covers a redundant variable. Thus
the extension by projection, multiplication by the bounded total
cutoff and smooth dyadic selection of the moving slot preserve
the bounds. The chart cutoffs have bounded scaled derivatives in
the raw variables. In particular these operations are performed
after using the plane zeros. In the proof write $C$ for a
constant including $C_j H/N$.

\paragraph{All four moduli comparable.}
Suppose first that $H\sim M\sim J$ is large. With three
spatial signs against one, all nonempty proper sums have size
comparable to $M$. The numerator costs $CM^3$ with scaled
derivatives. Direct division costs at most one further power of $M$
by Subsection~\ref{ls:16}, using removal of the common linear part for
identical labels.

With two signs of each kind use
$(u,u+d+t,-u-d,-u-t)$ and inhomogeneous dyads
$D\sim\la d$, $T\sim\la t$. All four moduli remain comparable
to $M$ on replacing $d,t$ by $\theta d,\tau t$ with
$0\le\theta,\tau\le1$, by convexity of the interval containing
the corners. A merger with sum $\pm d$ contributes a term $B'$
to the numerator with
\[
 |(M\partial_u)^i\partial_d^l\partial_t^k B'|
      \lesssim C M\la d^{2-l} M^{-k}.
\]
Indeed only the merged slot can have small bracket $\la d$,
and that slot is independent of $u,t$. Apply the two scaled
triad derivatives of Subsection~\ref{ls:7} and the vertex bound $M$ on
these scales. A merger with sum $\pm t$ interchanges the roles.
For a same-sign merger use $CM^{3-l-k}$. The cubic electric
insertion in the quadratic uses multipliers on individual slots,
a triple and at most one interior pair, by expansion of the
screened equation through degree three. More precisely, the
Taylor terms in the logarithmic density variable satisfy
\[
 \phi_2=L(h^2-(Lh)^2)/2,\qquad
 \phi_3=L(h^3/6-(Lh)\phi_2-(Lh)^3/6).
\]
The only cubic force in $W_\sigma$ is $-\partial_x\phi_3/2$. The triple has size
comparable to $M$. If the pair is small use its corresponding
scale as above, with a bounded vertex in place of $M$.
Consequently, on the full rectangle, for $l,k\ge1$,
\[
 |(M\partial_u)^i\partial_d^l\partial_t^k B_N^0|
       \lesssim C M\la d^{1-l}\la t^{1-k}.
\]
For example $\la d\la t^{k-1}\lesssim M^k$ in the first case.

For identical labels use the double segment division of
Subsection~\ref{ls:16}. An additional $l$ derivatives in $d$ give the factor
$\theta^l$, and $\theta^l\la{\theta d}^{-l}\le\la d^{-l}$.
The same holds in $t$. Hence dividing the numerator by $dt$
costs $CM$ including derivatives in $u/M,d/D,t/T$. The reciprocal
curvature average costs $O(M^3)$ with these derivatives. For
two labels of each kind with a like-label pair of sum $d$,
the same merger estimates give
\[
 |(M\partial_u)^i\partial_d^{1+l}\partial_t^k B_N^0|
       \lesssim C M^2\la d^{-l}\la t^{-k},\qquad l,k\ge0.
\]
Use the single segment and the bounded inverse of the sum of
the two secants. The case of $t$ is identical. All other mixed
cases have direct gap of order $M$, with the corresponding scaled
derivatives. Sum over $O(\log^2(2M))$ boxes.

\paragraph{Two separated pairs of scales.}
Suppose $H\gg M\sim J$. For bounded $M$ use Subsection~\ref{ls:16}.
For large $M$ with the smaller signs equal, all pairs have sums
of scale $H$ or $M$. Use the scaled bound $CM^3$ for the numerator
and direct division at cost at most $M$. For the numerator, merging
the largest two gives the cubic factor $C_j(M/N)M^2$ against
a derivative $H$, and merging the smallest two gives $CM^2$
against $M$. In a mixed merger combine the upper transports
as in \eqref{ls:increment}, preserving the relative shift $O(M/H)$
under scaled differentiation in both smaller slots.

For opposite smaller signs write the entries
$(x,-x-d,y,d-y)$ and use $x/H,y/M,d/D$ with $D\sim\la d$.
On the segment to $d=0$ all four scales persist. Merging
within a pair gives $CM\la d^2$ with these scaled derivatives
by the same cubic factors with $\la d^2$ in place of $M^2$.
Mixed mergers still cost $CM^3$ even with $d$ scaled by $M$, since
their old triad has scales $H,H,M$ and the transport difference
remains on those scales. The electric insertion obeys these
bounds by the same group description. Thus $\partial_d^{1+l}$
costs $CM^2\la d^{-l}$ also with the other two scaled
derivatives. When labels agree within both pairs use the single
segment division and the reciprocal difference or sum of
secants of cost at most $O(M^2)$. Otherwise use the linear
gap $H$ for unlike top labels and $M$ for unlike lower labels
with equal top labels. In the latter case first combine the top
linear terms. Sum over $O(\log(2M))$ choices of $D$.

\paragraph{Three large entries.}
When $M\gg J$, use $x_1/H,x_3/M,t/J$ with $t$ the smallest slot.
The argument for \eqref{ls:threebig} gives the numerator bound
$CM^2 J$. Indeed any sum involving one or two of the first
three is up to sign a single large argument plus a shift
of size $O(J)$, and $x_1+x_2=-x_3-t$. The two transfers by $t$
now have lengths $O(J/H)$ and $O(J/M)$ including scaled derivatives.
A derivative on $t$ costs $J$. When $t$ is untouched, merging the
top two costs $C_j(M/N)J^2 H$, and the remaining mergers cost
at most $CM J^2$ by the upper transport difference or comparability
of $H$ and $M$. This suffices since $J\le M$. For bounded $t$ the
divided part has fixed or growing gap. For large $J$ the direct
inverse costs at most $J$ by Subsection~\ref{ls:16}, with these scaled derivatives.
For identical labels use the dominance of the smallest tail after
removing the common linear part. A mixed linear imbalance of
order $M$ when $H\gg M$ is independent of $x_1/H$, and one of
order $J$ depends only on $t$. This proves \eqref{ls:oldfour}, including
the transfer derivatives.

\subsubsection*{The fifth production}
After a quadratic insertion in the quartic density we claim the
kernel bound, with weights,
\begin{equation}\label{ls:finefive}
       C D_{NH} M^2 J^3\log^2(2M).
\end{equation}
For old brackets $h\sim h'\ge m\ge l$, disjointness gives
$h\lesssim H$, $m\lesssim M$, $l\lesssim J$. Upon pulling
back \eqref{ls:oldfour}, the sums in $h,m,l$ are geometric from
the factor $hm^2l^2$. Keep the raw masks outside each grouped
transport identity. The commutator with small advector $q$ on
a large $k$ costs $O(\la q)$ in kernel mass by the segment for
$A'$ on a relative enlargement at $k$. Other vertices, apart
from their explicit derivatives, have bounded kernel mass by
linear pullback.

For $J\sim M$ we can pay a derivative of size $M$. When
$H\gg M$, merging the largest two leaves $h\lesssim M$ and
pays even $H$. If both survive combine the two transports as
in \eqref{ls:increment}. At each point on the segment pull back
the old transfer derivative in \eqref{ls:oldfour}, with factor
$O(M/H)$. The sum of the two upper frequencies costs $M$ in
kernel mass since it equals the bounded total less the smaller
slots.

When $J\ll M$ and two of the first three merge, $m,l\lesssim J$.
If $H\lesssim M$ this costs $C_j(H/N) M J^4$ before weighting,
which suffices. For $H\gg M$ merging the largest two again
leaves $h\lesssim M$, and the two upper transports by the
third slot have shift $O(M/H)$ with $m,l\lesssim J$ on the
whole segment. Logarithmic factors are understood here.

In the remaining terms the old scales are $H,H,M,l$ with
$l\lesssim J$. A derivative on a small slot costs at most $J$.
For a small advector $q$, sum the three transports once more.
With $C^{(i)}$ denoting the old density with $q$ added to
argument $i$, their sum up to a common factor is
\[
 (b-x_4-x_5)C^{(1)}
 +x_2(C^{(2)}-C^{(1)})+x_3(C^{(3)}-C^{(1)}).
\]
The advected label is preserved. In a symmetric old
density of degree $r$, the coefficient of each ordered pair
is $r(r-1)!/(r+1)!=1/(r+1)$ before identifying coincident
labels, so the three placements have equal multiplicity. Pull back the transfer derivatives along
the two segments as above, with factors $O(J/H)$ and $O(J/M)$
respectively. All three terms thus cost at most
$C_j(H/N)J M^2 J^2$. The weight $(N/H)^{2s}$ gives
\eqref{ls:finefive}. Insertions in lower densities are electric,
with bounded vertex kernel and at most $C_j(h/N)m^2$ for the
old cubic. They satisfy the same estimate.

\subsubsection*{Higher productions and summation}
For degrees six through eight we use
\begin{equation}\label{ls:prodkern}
           C D_{NH} M^3 J^{5/2}\prod_{i=5}^d J_i^{1/2}.
\end{equation}
An insertion in a density of degree at most four is now
elliptic, with its derivative on the exterior inverse. Thus no
power $M$ is lost in the insertion. Indeed, on the scaled
transfer each sum containing one upper entry has size comparable
with $H$, and sums containing both are independent of the transfer.
Use \eqref{ls:fourthsize} in the form $m^2 l^2$ and the
same disjoint-group comparison. The lower densities cost less.
This gives \eqref{ls:prodkern} after the volume bound.

We explain a convention on sums. For fixed raw scales the sum over
$N\lesssim H$ of $D_{NH}$ is $O(C_j)$. All unknown shifts may be
integrated with respect to a measure of mass at most one after
extracting the stated bounds. The measure may vary with $H,N$.
For two translated products, apply Cauchy on the disjoint union
over scales and translations with weights $D_{NH}$. Each squared
integral is bounded by its own translation supremum at fixed $H$,
then summed over $H$. Enlarged upper passes can be fixed for each
$H$. With two single upper energies and lower suprema, use the
square sum at the actual time before taking the time norms of the
lower factors. For one product and one upper energy the second
Cauchy factor uses this last argument, with the remaining lower
suprema squared. Thus no product translation is maximized separately
at each time.

\begin{lemma}[Absolute bound for the corrected upper current]\label{ls:auxlaw}
For $T\ge\ep^{-4}$ the mass law of Subsection~\ref{ls:7} admits quartic
corrections for which
\begin{equation}\label{ls:auxbound}
 \sup_t\sum_N\|(e_N,j_N)(t)\|_1\lesssim C_j\ep^2,\qquad
 \sum_N\av\|\partial_t e_N+\partial_x j_N\|_1\lesssim C_j\ep^7 .
\end{equation}
The nonquadratic masses and fluxes in the first estimate cost
$C_j\ep^3$. With individual suprema on $J$ the mass bounds become
$C_j E_J^2$ and $C_j\ep E_J^2$, respectively.
\end{lemma}

\begin{proof}
On the matched patches of Subsection~\ref{ls:16} the true arguments are
$x,-h,y,-z$ with $h=x+e-b$ and $e=y-z$. Put
\[
 D_h=\int_0^1 F''(x+t(e-b))\dd t,\qquad
 D_c=\int_0^1 F''(z+te)\dd t .
\]
The compact curvature is separated from zero and dominates the
upper curvature, so $|D_c+D_h|\gtrsim1$. The identity
\begin{equation}\label{ls:mid-compact-diff}
 e=\frac{(v(y)-v(x))-(v(z)-v(h))+bD_h}{D_c+D_h}
\end{equation}
follows by expanding the differences. If $i e A_4$ denotes the
retained source with its output cutoffs and weights, cancel
the $b$ term of \eqref{ls:mid-compact-diff} by adding
$-A_4D_h/(D_c+D_h)$ to its flux. This changes no mass. The remaining
two terms each have a difference of velocities. Invert the smooth
coefficient first, keeping the two translated inputs of that
difference the same in its two summands. Proposition~\ref{ls:absolute}
gives $\ep^4$ on that pair and \eqref{ls:upper:pair} gives $\ep^3$
on the other pair, yielding the power $\ep^7$ in \eqref{ls:auxbound}. All lower brackets here are bounded.
The opposite patches have a fixed gap on the $q$ entry. Every
other retained quartic also has a compact entry with fixed gap.
Use \eqref{ls:transcomp} on it and \eqref{ls:upper:pair} on the remaining
pair. When $M$ is large its decay $M^{3/2-s}$ pays \eqref{ls:threebig}. This proves the quartic source bound.

At degrees five through eight reserve the third bracket $M$ in
trial supremum. Pair the two weighted fields against the next
two entries by the refinement of \eqref{ls:upper:pair} following
the proof of \eqref{ls:strong:Y},
with a factor $J_i^{1-s}$ on each growing bracket, and take
trial suprema on any others. By \eqref{ls:finefive} the cost at
degree five at fixed $M$ is at most
\[
 C_j\ep^7\log^2(2M) M^{5/2-s}
      \sum_{J_4\le M} J_4^{4-s}\sum_{J_5\le J_4}J_5^{1-s}.
\]
Even a logarithm from the $J_4$ sum is harmless.
At higher degrees \eqref{ls:prodkern} gives
$C_j\ep^{d+2}M^{7/2-s}$ since $5/2+1-s<0$.
These powers of $M$ are strictly negative.
Above degree eight retain the analytic
elliptic remainder in a density of degree $k=2,3,4$ as one field
of $H^s$ size $O(\ep^{10-k})$, by \eqref{ls:analytic:high}. Indeed an insertion
of degree $r$ gives total degree $k-1+r$. Two effective upper
energies and spare suprema give $O(C_j\ep^9)$ after summation:
the only large kernel costs on the spares are $M^2$ for the cubic
and $M^3 J_4^{5/2}$ for the quartic, paid as above.
The same instantaneous argument with no insertion bounds the
density and flux, including the additional quartic flux just used.
The cubic transport flux uses the supremum of $u$.

For individual endpoint times it remains to compare the $W$
envelope to $E_J$. In the expansion of $\log(1+n)-n$ of degree
$r\ge2$, telescope the product of low passes at a largest input
bracket $H$. The output has $N\le C r H$. Assign the largest
slot its weighted individual energy and the others their Fourier
first norms at that time, each $O_s(\ep)$. The dyadic convolution
kernel $(N/H)^s\mathbf1_{N\le CrH}$ has first norm $O_s(r^s)$.
Summing the choices of largest input and then the series gives
$O_s(\ep E_J)$ in the square sum of individual suprema. The linear
map from $U$ to the linear part of $W$ is bounded on each band.
This proves the last assertion.
\end{proof}

\subsection{A strict gain at separated upper velocities}\label{ls:18}\label{ls:sec:strictupper}
To improve \eqref{ls:transcomp}, pair the two corrected currents.
The mass bound $O(\ep^2)$ times the source in \eqref{ls:auxbound}
costs $O(\ep^9)$, while pairing with \eqref{ls:strongsource}
costs $O(\ep^{8+\nu})$ up to the mask constants. A strict gain
over $\ep^8$ is then possible if the endpoints also have this gain.
This explains the longer denominator below.

\begin{proposition}[Improved product bound at separated velocities]\label{ls:strictupper}
For $T\ge\ep^{-5}$ there exists $\nu_1>0$ such that the right side
of \eqref{ls:transcomp} can be replaced by $C\ep^{4+\nu_1}$ with the
same fixed gaps. For a regular lower pass of modulus between a
sufficiently large fixed threshold and $B$, with upper moduli
$\ge C_* B$ for a sufficiently large $C_*$, the bound is
$CB^C\ep^{4+\nu_1}$. Here the masks on a unit cover have fixed
seminorms or seminorms polynomial in $B$.
\end{proposition}

\begin{proof}
Take the signed interaction of Lemmas~\ref{ls:auxlaw}
and \ref{ls:strictsource} on small patches just once, including
the two-label choices at zero and the inflections. Use the fixed
outer filter on the upper law equal to one on the differences
of the measured lower patches. For growing lower frequencies
use unit patches, hence the same filter. For the coarse
bound restrict a larger relative pass in \eqref{ls:transband} by
a bounded convolution on the measured lower slot. Endpoint and source
terms after summing the separate absolute signed averages cost
at most
\[
              CB^C(\ep^4/T+\ep^{8+\nu}+\ep^9).
\]
Here and below take $B$ fixed in the first assertion. The signed
leading terms, after removal of the filter, have the required sign
and absorb the errors of their two secants as in Subsection~\ref{ls:9}. In the
growing case a lower modulus $P$ gives gap at least $cP^{-2}$,
and the errors cost $O(P^{-3})$ and $O(N^{-2})$ on the respective
patches. Fix $C_*$ and the lower threshold sufficiently large.
The bound on the inverse gap and the number of patches are
polynomial in $B$.

We give the determinant estimates prior to the possible
$\ep^{-1/4}$ loss on the compact quartic flux. We refer to the
fields other than the two weighted upper fields as raw slots.
Here a regular raw slot has a $Y_4$ estimate from \eqref{ls:strong:Y}.
Use smooth splits taking the exceptional intervals about $0,\pm K$
sufficiently small for \eqref{ls:transcomp} against either upper label.
For one weighted upper and two raw slots the normalized spacetime
second norm, in the upper square sum, costs $C\ep^5$. Indeed,
with regular slots take both fourth norms and the upper energy.
With an exception pair it by \eqref{ls:transcomp} and use a trial
supremum on the other. An unbounded regular slot of bracket $M$
gives $M^{1-s}$ from \eqref{ls:strong:Y}
or $M^{1/2-s}$ from the trial supremum. In particular even after
a coefficient $M^2$ the power is at most $3-s$.

For an upper cubic against two leading lower entries, take the
measured singleton of Subsection~\ref{ls:7} against one such entry using
\eqref{ls:transcomp} or \eqref{ls:transband}. The other three factors
use the preceding $O(\ep^5)$ bound. This gives $O(\ep^9)$ also
when the measured lower speed is near the opposite upper speed:
only the marked upper must have the original label. If the mark
is at the third bracket $M\sim N$, give it its original $N^s$
and a large companion $H^s$ as in Subsection~\ref{ls:9}. The coefficient
$(N/H)^{s-1}M^2$ is paid by dyadic convolution and decay on the
remaining spare at $H$. Otherwise use the decay at $M$ directly.
For the transport flux the mark is already present and the spare
is $u$. For a lower cubic against the leading uppers take its lower
mark against one of the original uppers and apply the same argument
to the remaining three fields. The two unmarked slots are comparable
at a maximum much larger than $B$, since the total is bounded by
$O(B)$ and the mark lies below $CB$. The cubic kernel at that
maximum costs at most its $3/2$ power times $CB^C$.

For four regular raw slots use four $Y_4$ norms and two upper
energies. For an upper quartic \eqref{ls:quartkern} costs
$M^3 J_4^{5/2}$. On the $M$ spare use
\begin{equation}\label{ls:fourinter}
 Y_4\lesssim \min(\ep^2 M^{1-s},\ep M^{1/2-s})
             \le\ep^{7/4} M^{7/8-s}
\end{equation}
by \eqref{ls:strong:Y} and Bernstein. The two remaining
frequency powers are $3+7/8-s$ and $7/2-s$, both negative.
This costs $\ep^{39/4}$ before any compact flux loss.
For a lower quartic the largest
slot pays the power at most $5/2$ in Lemma~\ref{ls:compact6} by
the same estimate. For two cubics both spares pay the respective
powers $2$ and $3/2$.
With an exceptional slot,
use it against either upper by \eqref{ls:transcomp}, another slot
by \eqref{ls:upper:pair} and take two spare suprema. This also costs
$\ep^9$. For an upper quartic reserve the largest upper spare
and use the smaller one in a product or supremum. Their powers
are at most $3+1/2-s$ and $5/2+1-s$, respectively, by the refinement
of \eqref{ls:upper:pair} following the proof of \eqref{ls:strong:Y}. If the
largest spare is the exception both spare brackets are bounded. For a lower
quartic reserve a largest slot, using the comparable second one
if needed in the unrestricted product. For two cubics the lower
mark is bounded by $CB$, and both unmarked slots are large if
their maximum is much larger than $B$. If the exception is the
mark use one of those two in the second pair. Otherwise use the
mark in that pair. This reserves a largest spare from each group
whenever its kernel needs decay. The transport flux in place of
the upper cubic has no growing kernel.

With five or more raw slots use two unrestricted products and
take all other raw slots in supremum, avoiding one largest spare
for each unbounded group. The powers in \eqref{ls:quartkern} and
the power at most $5/2$ of the largest lower-law bracket from
Subsection~\ref{ls:8} are summable with these suprema. These terms again
cost at most $CB^C\ep^9$. All estimates use the summation
convention following \eqref{ls:prodkern}, independently on the two
kernels. Including the extra flux loss, the square is therefore
bounded by $CB^C\ep^{8+\min(\nu,3/4)}$. Decreasing the positive
gain if needed gives the assertion for measured $w$.

Finally the logarithmic correction on replacing a lower $w$ by
$W$ has a quadratic term covered by the bound for one upper and
two raw slots. In orders three and above take one unrestricted
pair and at least two trial suprema, summing the convergent
series. The output multiplier on any such correction only
translates all children together. This proves the proposition.
\end{proof}

\subsection{The upper energy law with two signed sources}\label{ls:19}\label{ls:sec:energyupper}

The estimate \eqref{ls:auxbound} alone would cost
$T_*\ep^7=\delta^{1-7\eta}$ in \eqref{ls:target}. To obtain an
error $o(\delta^2)$ we retain the signed integrals on
\eqref{ls:matchregion} and \eqref{ls:oppregion} and use
Proposition~\ref{ls:strictupper} on the other quartic terms.
Set $D_0\sim\ep^{-\kappa_0}$ for some fixed small $\kappa_0>0$.
Among the energy estimates in this section, only the following one
requires this moving lower threshold.
Use the time denominator $T_*$ on $J$.

\begin{proposition}[The matched and opposite sources]
For $N\gtrsim D_0$\label{ls:tail-law} the upper masses have corrections through degree
five, with the mass estimates of Lemma~\ref{ls:auxlaw}, such that
\begin{equation}\label{ls:mid-two-sources}
 \partial_t e_N+\partial_x j_N=S_{N,\rm m}+S_{N,\rm o}+R_N,
 \qquad
 \sum_N\av\|R_N\|_1\lesssim C_j\ep^{8+\nu_2}
\end{equation}
for some $\nu_2>0$ independent of $\eta$. The two displayed sources
are precisely the retained terms in \eqref{ls:matchregion} and
\eqref{ls:oppregion} of Subsection~\ref{ls:16}, on small fixed output strips.
The matched source carries $i(y-z)$ and the opposite source has
compact moduli near $p,q$ with opposite labels. Their coefficients
after removing these stated factors and weighting the two uppers
have bounded derivatives $O(C_j)$ in the scaled transfer coordinate
and ordinary remaining coordinates.
\end{proposition}

\begin{proof}
Return to the law of Subsection~\ref{ls:16} before the flux adjustment of
Subsection~\ref{ls:17}. For a retained quartet with two separated compact waves
use Proposition~\ref{ls:strictupper} twice. With three large frequencies
choose smooth relative passes preserving the ratio gap between
the largest and third and the fixed velocity gap between
the second and fourth. The gaps persist under the plane extension
by the choices of thresholds in Subsection~\ref{ls:16}. At fixed $M$ these
passes may be selected independently of $N$, with boundedly
many families in $H$ since the ratio is automatic for $H\gg M$.
Use a common relative pass of the third
slot over the upper square sum, applying \eqref{ls:transband} to
the largest and third and Proposition~\ref{ls:strictupper} to the
other pair. For the first pair interpolate
\eqref{ls:transband} with the refinement of \eqref{ls:upper:pair}
following the proof of \eqref{ls:strong:Y} on the same summed norm.
This gives
\begin{equation}\label{ls:mixedrelative}
 C_j\ep^{4-\tau} M^{2-s-\tau},\qquad 0\le\tau\le 1.
\end{equation}
Both inputs of this interpolation hold with any denominator
$T\ge\ep^{-4}$. Thus \eqref{ls:mixedrelative} itself is available
also with $L_0$, as used in Subsections~\ref{ls:44} and~\ref{ls:45}. The strict gain
on the other pair in this subsection uses $T_*$.
With $\tau=\min(1/4,\nu_1/2)$, \eqref{ls:threebig} thus costs
$C_j\ep^{8+\nu_1-\tau} M^{4-s-\tau}$, summable on dyads.
Only the two stated quartics remain.

Take $B=\ep^{-\beta}$ with $\beta$ positive and sufficiently
small compared to $\kappa_0$. At degree five with $M>B$
pair $M$ with an upper by \eqref{ls:upper:pair}, keeping
$M^{1-s}$ by the identical proof with \eqref{ls:strong:Y}.
If the other two lower slots are regular, use their fourth norms
and the other upper energy. Otherwise use \eqref{ls:transcomp} on
an exception and a spare supremum. By \eqref{ls:finefive}
the sum at fixed $M$ is bounded by
\[
 C_j\ep^8\log^2(2M) M^{3-s}
        \sum_{J_4\le M}J_4^{4-s}\sum_{J_5\le J_4}J_5^{1-s}.
\]
A bounded exceptional slot incurs no growing cost, and
a trial supremum only improves the indicated decay.
For degrees six through eight
apply Lemma~\ref{ls:auxlaw}'s placement at $M>B$, giving
$C_j\ep^{d+2} M^{7/2-s}$. The saving $B^{-\gamma_s}$
is available throughout, even allowing fixed logarithmic factors.

For $M\le B$ allow $C_j B^C$. At degree five with an exception,
take two exceptional pairs and a spare if two exceptions are
available. With one, take one such pair, the other upper in energy
and two regular fourth norms. Both give $\ep^9$. With regular
slots use one transverse product against an upper, two regular
fourth norms and an upper energy. A lower frequency above a large
fixed threshold permits the transverse estimate on relative patches
because $B\ll D_0$. Below it we have a fixed gap unless all three
lower moduli are close to $p$ and all five labels coincide:
if the upper labels differ choose the separated partner first.
At degree six take four regular fourth norms with two energies
or one exceptional pair, one unrestricted pair and two trial
suprema. From degree seven the previous unrestricted estimate
already suffices.

It remains to treat the quintic patch of three compact moduli near
$p$ with all labels equal. Take a smooth cutoff $\chi$ on a fixed
small enlargement of that patch. There are exactly two large
entries and they have size comparable with $N$, by the measured
group argument of Subsection~\ref{ls:16} applied to the insertion. On the plane
the phase, up to its overall sign, is within a small fixed error
of an odd multiple of $F(p)-ap$. Thus on a small fixed output strip
it has a uniform gap. Write $iB_5$ for the full quintic source before
this last division, with the common weight suppressed. With $\psi_5$
supported in this strip and one near zero use the density and flux
\[
          \chi\psi_5 B_5/\Phi,\qquad
                  -\chi(1-\psi_5)B_5/b .
\]
These remove exactly $i\chi B_5$. The phase has bounded scaled
transfer derivatives there because the two large linear parts
combine to a bounded sum independent of the transfer. The new
density satisfies the hypothesis of \eqref{ls:increment} with
bounded remaining brackets and exponent zero. Even a quadratic
insertion costs only $M$ before volume after the leading factor,
so its higher productions have
\eqref{ls:prodkern} and use the degree-six and higher arguments just
given. The analytic remainder starting at total degree nine is
handled as in Subsection~\ref{ls:17}, now also allowing $k=5$. The added
masses and fluxes are bounded by two upper energies and three
trial suprema.

Choosing $\beta$ so that the finitely many $B^C\ep^9$ costs
are strictly better than $\ep^8$ proves the assertion. In
particular, for $8\eta<(1-\eta)\nu_2$,
\[
             T_*\ep^{8+\nu_2}=o(\delta^2).
\]
This last estimate allows separate upper endpoints anywhere in
$J$ for the absolute error. It does not apply to the two signed
sources, for which a separate argument is needed.
\end{proof}

Thus in \eqref{ls:mid-two-sources} only $S_{N,\rm m}$ and
$S_{N,\rm o}$ remain to be estimated on the upper tail.
In Sections~\ref{sec:opposite} and~\ref{sec:tail-conclusion} we
pair the opposite source with the current near $q$ and prove
\eqref{ls:signedtail1}--\eqref{ls:signedtail2} for the matched
source. We turn first to the frequencies below $D_0$, where
the remainder bound in \eqref{ls:mid-two-sources} is unavailable.
\section{A weak first moment in frequency}\label{sec:weak-moment}

The moderate frequencies in \eqref{ls:target} require an estimate
at the initial scale even when the high Sobolev norm has grown
to $\ep$. We seek the bound of Proposition~\ref{ls:weakmoment},
\[
 N^2\|\chi_N(D)w(t)\|_2^2\lesssim\delta^2
 \qquad\text{uniformly in }N,t .
\]
Each $N$ will have its own compact correction. This is why we
first estimate one dyad at a time.
Throughout this section we use the original variables $w_\sigma$
and the denominator $\mathfrak T$ on a prefix, retaining the
original $\ep$ in all trial estimates.

\subsection{Compensation on a single large window}\label{ls:20}\label{ls:sec:window}

Consider the quadratic form with a smooth real even diagonal
$D_\sigma$ on each branch, in the normalization of Subsection~\ref{ls:8}.
The Hamiltonian multiplier in the $w_\sigma$ equation is
$-i\sigma k/(2A(k))$. Differentiating the measured square gives
two copies, so we use the weight
\[
                b_\sigma(k)=\sigma kD_\sigma(k)/A(k).
\]
Take the integrated cubic correction canceling its cubic derivative
where the triad phase is nonzero. Denote the resulting fourth degree
production by $iR$, on the frequency plane. We derive an identity
on the time resonance assuming that no intermediate triad has zero
phase. A further smooth quartic correction changes $R$ by a multiple
of that phase of degree four, hence does not affect the identity.

The equations for $n,u$ have Hamiltonian operator with off-diagonal
entries $-\partial_x$ and zero diagonal, by the variations in
Subsection~\ref{ls:1}. The linear change to $w$ gives diagonal multipliers
$-i\sigma k/(2A(k))$. Write $h_3,h_4$ for the symmetric Hamiltonian
coefficients. With $\alpha_i=\sigma_i A(k_i)$ one has
\[
 6h_3=\alpha_1\alpha_2+\alpha_1\alpha_3+\alpha_2\alpha_3
                  -a^2-L_{k_1}L_{k_2}L_{k_3}.
\]
Indeed the cubic terms are $nu^2/2-a^2n^3/6-(Ln)^3/6$ after
integration, using the quadratic potential $-L((Ln)^2)/2$
in the variation. The fourth coefficient was computed in Subsection~\ref{ls:8}.

On a triad the cubic derivative of the measured square after
removing $i$ is $h_3\sum b_{\sigma_i}(k_i)$: the two choices
of the differentiated slot cancel the two in the Hamiltonian
operator and the three choices of the exterior frequency cancel
the derivative multiplicity of $h_3$. The cubic correction is
therefore $h_3 b_{\rm tri}/\Phi_3$, with $b_{\rm tri}$ the indicated
sum. The same computation gives the direct fourth degree production
$h_4\sum b_{\sigma_i}(k_i)$. For a pairing $ij|lm$ set
$K'=k_i+k_j$, with one orientation for each unordered pairing,
and write
\[
 h=h_3(i,j,(-K',\tau)),\quad
 h'=h_3(l,m,(K',\tau)),\quad
 d=\sigma_i F(k_i)+\sigma_j F(k_j)-\tau F(K').
\]
Use $d',b',b$ for the other phase and the two triad sums,
with $b$ on the first triad. Differentiation of the cubic
correction yields for the two orientations together
\[
       \frac34\frac{\tau K'}{A(K')}hh'
                 \left(\frac b d-\frac{b'}{d'}\right).
\]
Indeed there are three differentiated slots, three choices in
the quadratic equation vertex, the factor $1/2$ in the operator
and six possible choices of the inserted pair. The derivative
at $K'$ enters with a minus sign and the derivative at $-K'$
with a plus. At resonance $d'=-d$, and the internal contributions
cancel in $b+b'$. Hence there
\begin{equation}\label{ls:scattering}
 R=\left(\sum_i b_{\sigma_i}(k_i)\right)\mathcal S,\qquad
 \mathcal S=h_4+\frac34\sum_{ij|lm,\tau}
                        \frac{\tau K' h h'}{A(K')d}.
\end{equation}
We use this formula only on that surface.

\subsubsection*{A one-sided choice}
By \eqref{ls:scattering}, we can change the resonant source by
changing the sum of the four weights. For a pair near $x,-x$
and another near $y,-y$ on the plus branch, the coefficient of
the small exchange $e$ in that sum is $b_+'(y)-b_+'(x)$.
We therefore seek equal derivatives at equal velocities.
Let $y_0(x)\in(p,K)$ solve $v(y_0(x))=v(x)$ on a sufficiently
large positive tail. The expansion
\[
 y_0(x)=p+c_a x^{-2}+O_a(x^{-4}),\qquad
                    c_a=-1/(2a F''(p))>0
\]
holds with differentiated bounds by the implicit equation in
$x^{-2}$. In particular $y_0'<0$ and $y_0''>0$ there.
For a large dyad $N$ take $m\ge0$ smooth, supported in $(1/4,4)$,
equal to one on $[1/2,2]$, and set $b_N(x)=xN^2m(x/N)/A(x)$.
We want the compact derivative prescribed by \eqref{ls:matchder}
to integrate to zero, so its primitive is compactly supported.
Changing variables from $y$ to $x$ gives the constraint
$\int b_H'(x)(-y_0'(x))\dd x=0$ on the high weight.
Choose a much smaller but sufficiently large fixed number $J_0$
and a nonzero nonnegative smooth bump $h$ supported in $(J_0,2J_0)$.
For functions compactly supported on the tail put
\[
 I(b)=\int b'(x)(-y_0'(x))\dd x=\int b(x)y_0''(x)\dd x,\qquad
 b_H=b_N-\frac{I(b_N)}{I(h)}h .
\]
Then $I(h)>0$, $I(b_N)=O_a(1)$ and $I(b_H)=0$.
Define a compact function $b_L$ by prescribing
\begin{equation}\label{ls:matchder}
                b_L'(y_0(x))=b_H'(x)
\end{equation}
on the tail and zero derivative elsewhere, integrating from below
$p$. Its derivative has integral zero by change of variables. Thus
\[
 \operatorname{supp} b_L\subset
 [p+c_1N^{-2},p+C_1J_0^{-2}],\qquad
             \|\partial^j b_L\|_\infty\lesssim_{a,J_0,j}N^{2j}
                 \quad(j\ge0).
\]
The moving part of the derivative has height $O(N^2)$ on length
$O(N^{-2})$, with the corresponding rescaled derivative bounds by
the expansion of $y_0$. The other part has fixed support and bounds.
Using the definition of $b_\sigma$, take on the positive axis
\[
             D_+=D_-=A(x)(b_H+b_L)(x)/x
\]
and extend evenly. Its component at $N$ is the original nonnegative
window. Both other components have bounded size independent of $N$,
so their integrated contribution costs at most $C_{a,J_0}\delta^2$
by \eqref{ls:low-energy}. Their signs are immaterial. We take $J_0$
after all bounded geometric thresholds in Subsection~\ref{ls:22}, and $N$
sufficiently larger still. All constants below may depend on $J_0$.

\subsubsection*{The cancellation at a crossing}
Use the common plus label first. In midpoint coordinates the four
entries are $x-e/2,-x-e/2,y+e/2,-y+e/2$, with $x$ large and $y$
near $p$. Put
\[
 S_e(t)=\int_{-1/2}^{1/2}v(t+\theta e)\dd\theta,\qquad
                \Phi_4=e(S_e(y)-S_e(x)).
\]
For sufficiently small fixed $|e|$ the nontrivial time resonance
is the smooth even curve $y=y_e(x)=y_0(x)+O(e^2)$ by the strict
compact curvature. For $e\ne0$ the pair sums on these patches are
nonzero, and no intermediate triad has zero phase by the triad
gap in Subsection~\ref{ls:3}. Moreover $\mathcal S$ extends smoothly along
this curve to $e=0$. For the pair with sum $\pm e$ cancel that
factor in $K'/d$, since the secant on the tail differs from either
signed value of $A(e)$ by a fixed amount. For a mixed pair with
large sum, the common-label divisor tends up to sign to $F(p)-ap$
at the central crossing as $x\to\infty$, and the opposite internal
label gives a divisor of order $x$. All formulas here have at most
polynomial growth in the largest frequency.

Writing $b_+=b_H+b_L$ on the positive axis, the sum multiplying
$\mathcal S$ on this curve is
\[
 e\int_{-1/2}^{1/2}
    \big(b_+'(y_e(x)+\theta e)-b_+'(x+\theta e)\big)\dd\theta .
\]
The integral vanishes at zero by \eqref{ls:matchder} and is even.
Thus $R$ restricted to the curve vanishes to third order. On the
whole patch $R$ vanishes at $e=0$ by odd symmetry and permutation,
as in \eqref{ls:pairzero}. Divide by $e$ first, then subtract the
value of $R/e$ at $y_e(x)$ and divide the difference by
$S_e(y)-S_e(x)$ using compact curvature. The remaining value
of $R/e$ on the curve is divisible by $e^2$. This gives smooth
coefficients
\begin{equation}\label{ls:cubvan}
                     R=\Phi_4 C+e^3 R_* .
\end{equation}
For bounds use these segment divisions directly on $R$, including
the last two derivatives along the curve. There is no need for a
growth bound on $\mathcal S$ beyond its smoothness at each crossing.
The same proof with the branch signs reversed uses $-\Phi_4$ and
$-b_+$. Smooth patch cutoffs are inserted after the divisions.

\subsection{A second velocity difference on one pair}\label{ls:21}\label{ls:sec:second}
In \eqref{ls:cubvan} a correction removes $\Phi_4 C$. For
$e^3R_*$ we need a gain over the product
$\ep^4\cdot\ep^4$ of two estimates of type \eqref{ls:absvel}.
Modulo a further multiple of $\Phi_4$, we will place two
velocity factors on one pair and one on the other.

We first explain the conversion of upper estimates to unweighted
passes $f_M$ of $w_\lambda$ at large modulus comparable with $M$.
Throughout, changes of mask of bounded convolution mass on a
single slot cost that mass, by the translation supremum.
For such an upper pass the difference from the corresponding
pass of $\lambda A^{-1}W_\lambda$ is a pass of a constant multiple
of $e^h-1-h$, $h=\log(1+n)$. Its energy is $O(M^{-s}\ep^2)$.
Against a bounded regular lower pass its product therefore costs
$O(M^{-s}\ep^4)$, using $Y\le Y_4$. Against a regular relative pass at $P$
on the tail use instead $Y\lesssim P^{3/2-s}\ep^2$. Against an
exceptional pass use the normalized spacetime second bound
$O(M^{-s}\ep^3)$ on the correction itself, times a trial supremum.
To see that bound, in degree $r\ge2$ telescope the inputs to $h^r$
at largest bracket $H\gtrsim M/r$. Pair that slot with another
by \eqref{ls:upper:pair} and use $r-2$ trial suprema. The output
projection is a common convolution. Sum $H^{-s}$ on this range
and absorb polynomial factors in $r$ by convergence of the series.
Bounded $H$ for which the upper estimate is unavailable can be
treated by taking the threshold for $M$ so large that $r\ge3$,
and one energy with
$r-1$ suprema suffice for the latter spacetime second bound
with the polynomial $r^s$ loss. This gives the raw versions of
\eqref{ls:transcomp} and \eqref{ls:transband} with the additional $M^{-s}$.

On a common-label upper and compact patch of the crossing let
$\mathcal P_a$ denote the same translated norm with bilinear
symbol $a(k,l)$ on the two waves, with output $k+l$. Use
$D(k,l)=v(k)-v(l)$. For a raw compact pass $g$ near either sign of
$p$ we have
\begin{equation}\label{ls:rawD}
                \mathcal P_D(f_M,g)\lesssim M^{-s}\ep^4 .
\end{equation}
Indeed convert the upper as above and the compact $W$ to $w$
by placing one child of the logarithm against the weighted upper
by \eqref{ls:upper:pair}, with at least one spare trial supremum.
The velocity multipliers on the passes have bounded kernel mass.
For the leading terms apply \eqref{ls:absvel} with the fixed inverse
$A$ multipliers on the two inputs. Both entries of each difference
must have the same translations in its two summands.

\begin{lemma}[A second velocity factor near a crossing]\label{ls:doubleD}
Let $\chi$ be smooth, compactly supported and one near zero.
For $0<d\le1$,
\[
 \mathcal P_{D^2\chi(D/d)}(f_M,g)\lesssim d\,\mathcal P_D(f_M,g).
\]
On $M\le B$ the complementary part of $D^2$ costs
$CB^C d^{-C}\ep^{4+\omega}$ when $T\ge\ep^{-5}$, for the gain
of Proposition~\ref{ls:compgain}.
\end{lemma}
\begin{proof}
At fixed output $u=k+l$ extend the symbol $D\chi(D/d)$ by
multiplying by smooth plateaux on the two inputs. On these
enlargements $|\partial_k D(k,u-k)|=|v'(k)+v'(u-k)|\gtrsim1$
with fixed sign, by the compact curvature. The $k$ support has
length $O(d)$ and derivatives of order $r$ cost $O_r(d^{1-r})$.
Fourier inversion in $k$ alone gives on the passes
\[
 D(k,u-k)\chi(D(k,u-k)/d)=\int a_z(u)e^{izk}\dd z,\qquad
 \sup_u|a_z(u)|\lesssim d^2(1+d|z|)^{-2}.
\]
Use Plancherel on the output multiplier and keep the remaining
$D$ inside the pair. Each modulation only adds a fixed translation.
Integrating in $z$ gives the claim without any derivatives in $u$.
On the complement resolve into rectangles of side $c d$, with
enlargements retaining a velocity gap $\gtrsim d$. All counts and
smooth kernel costs are polynomial in $B/d$. Apply the regular
case of Proposition~\ref{ls:compgain} with radius $CB/d$.
\end{proof}

\subsubsection*{From the cubic zero to two paired differences}
Now write the same four inputs in endpoint coordinates
$x,-x-e,y,-y+e$ with $e$ as in Subsection~\ref{ls:20}. Set
\[
 \begin{split}
 D_t&=v(x+te)-v(y-te),\qquad A_0=(D_0+D_1)/2,\\
 U&=\int_0^1(v'(x+te)+v'(y-te))\dd t,\qquad
 s_H-s_C=\int_0^1 D_t\dd t ,
 \end{split}
\]
where $s_H,s_C$ are the secants of $F$ on the respective pairs.
Since $D_1-D_0=eU$, one power of $e$ can be replaced by
$(D_1-D_0)/U$ where $U\ne0$. To put the other two powers on
different pairs, use the error of the trapezoidal rule.
Twice integrating by parts and using $A_0^2-D_0D_1=(D_1-D_0)^2/4$ give
\begin{align*}
 (s_H-s_C)A_0&=D_0D_1+e^2 K_0,\\
 K_0&=\frac{U^2}4-\frac{A_0}2\int_0^1 t(1-t)
                  \big(v''(x+te)-v''(y-te)\big)\dd t .
\end{align*}
On the enlarged patch $K_0$ is bounded below, with limiting central
value $F''(p)^2/4$, and $U$ is bounded away from zero. Since
$\Phi_4=e(s_C-s_H)$ for the plus branch, \eqref{ls:cubvan} becomes
\begin{equation}\label{ls:trapezoid}
 R=\Phi_4(C-A_0 R_*/K_0)-
        (D_0D_1^2-D_0^2D_1)\frac{R_*}{UK_0}.
\end{equation}
For the other label change the sign of the term added to $C$.
Thus only a smooth correction is needed. The estimate of the
remainder can be made after removing its smooth multiplier, by
\eqref{ls:rawD} and Lemma~\ref{ls:doubleD} in the two pairs. On the
plane a smooth multiplier in three independent variables translates
three slots independently, the fourth being left in place. These
translations are common to all summands within each difference.

For later reference suppose the original numerator has ordinary
derivative bounds $C N^C M$ on these enlarged patches at upper scale
$M$, for the window indexed by $N$. The same bounds then hold for
the two coefficients in \eqref{ls:trapezoid} by Subsection~\ref{ls:20}. The kernel
mass on one dyad is at most $C N^C M^3$ by three-dimensional
inversion. For $M>B$ estimate the second difference by expanding
just one copy of $D$, using bounded one-slot kernels and
\eqref{ls:rawD}. For $M\le B$ use Lemma~\ref{ls:doubleD}. Provided
$N\le B$, the total averaged absolute value of the spatial
integrals of the remainders is at most
\begin{equation}\label{ls:crosscost}
 C\ep^8\big(N^C B^{-2}+B^C d+B^C d^{-C}\ep^\omega\big).
\end{equation}
In particular there is no $d$-dependent quartic correction to be
differentiated later.

\subsection{The window production at fourth order}\label{ls:22}\label{ls:sec:window-production}
The estimate \eqref{ls:crosscost} controls the quartic remainder
at the crossing. We now construct the corrections on the rest
of the frequency plane, keeping track of which inputs remain
in regular bands after one substitution. These are the inputs
needed for the quintic estimate in Subsection~\ref{ls:23}.

Use $N$ for the window index and $M$ for the largest actual bracket.
The energy here is a spatial integral. All frequency identities in
this subsection are on the plane of zero total frequency.

\subsubsection*{A singleton in the enlarged windows}
Let $E_2$ be the quadratic energy of Subsection~\ref{ls:20} and take $E_3$
by the cubic division there. We call an entry marked if it lies in
the enlarged support of either large window or the one-sided compact
weight, including the reflections. The compact enlargement still has
modulus $\ge p+c_1N^{-2}/2$. The high enlargements have fixed relative
margins. Choose the high thresholds above $100(1+K)$. All derivative
costs for these cutoffs are polynomial in $N$.

The symmetrized cubic production has a measured exterior singleton.
Its quotient has ordinary derivatives bounded by $CN^C$, even for
arbitrarily large children summing to a measured output. Indeed the
differentiated output is measured in the raw equation \eqref{ls:flux}.
Away from fixed small axes, a same-label divisor is bounded below
by $c/N$ in modulus: the smaller positive length $r$ in the
subadditivity comparison is at most $CN$, and
$r(A(r)-A(2r))\gtrsim N^{-1}$. A differing label gives a signed
singleton times a sum of positive speeds. Within $cN^{-2}$
of an axis the two remaining moduli lie in the enlarged measured
bands, since one is measured and they differ by at most $cN^{-2}$.
Choose $c$ below the one-sided clearance constant.
Compare the labels of the two inputs away from zero.
If both are $\lambda$, the numerator vanishes at the axis by
reflection and exchange, for either label $\mu$ of the small input.
Indeed on $(k,-k-r,r)$ the phase is
$r(\mu A(r)-\lambda d_F(k+r,k))$, and the expression in
parentheses has a fixed gap from zero. Cancel the axis factor
before dividing. If the two labels away from zero differ, divide
directly. Between this narrow strip
and the fixed small axis neighborhood, a nonzero small input
of modulus $r$ has $r\gtrsim N^{-2}$. The other two inputs
stay in fixed neighborhoods away from zero. The phase is
bounded below in magnitude by a constant times $r$ or by a
fixed constant according to their labels. Reciprocal derivatives
therefore cost at most polynomial powers of $N$, as allowed here. These divisions are on
the symmetric numerator before localization. The quotient retains
a measured singleton by continuity.

To retain a mark also at degree four, let $\psi$ vanish on a
neighborhood of the measurement supports, equal to one off their
enlargements. Choose a plateau $\chi$ on the supports separated
from $\operatorname{supp}\psi$ by at least $c N^{-2}$. Form
\[
 Q_{\lambda;\mu\nu}(k,l)=\chi(k+l)\psi(k)\psi(l)
       \frac{(k+l)M_{\lambda\mu\nu}(k,l)}
            {\mu F(k)+\nu F(l)-\lambda F(k+l)} .
\]
On the support both children have modulus at least $c N^{-2}$,
since otherwise the other is in the zero set of $\psi$. Thus the
same phase bounds give polynomial seminorms, with no dependence
on the size of canceling large children. Write
$E_2(w-Q)=E_2+P_3+P_4$ and use the energy
\[
                           E_2+E_3+P_4 .
\]
On a triad with two children in the interior of $\{\psi=1\}$,
$P_3=E_3$: the only possible measured exterior is the third entry,
and the quadratic equation for $w-Q$ cancels the production on
these two children. Use uniqueness off the axes and continuity.
On four entries in this one set the quartic derivative of
$E_2(w-Q)$ vanishes. It has either an unmeasured singleton in the
quadratic pairing or the zero quadratic residual on two such inputs.
Moreover every insertion into $P_3$ leaves two unchanged entries
there, so it gives the same contribution as in $E_3$. This proves
the singleton assertion for the quartic derivative after adding
$P_4$, using nested smooth margins. The square contributes a phase
multiple and does not affect \eqref{ls:scattering}.

Each of $E_2,E_3,P_4$ has two nonempty groups whose sums are in
opposite measurement windows. A substitution keeps the children
in their parent's group. Through degree eight each group contains
at least one entry separated by a fixed distance from every $jK$,
$|j|\le8$: otherwise the group sum is close to an integer multiple
of $K$ of index at most 64. The compact window lies strictly between
zero and $K$, and the large ones lie above $100(1+K)$. We call
such an entry protected. Use the group assertion on the support
of the whole symbol, with smooth enlarged windows when separating
terms. The uncut quartic production $iR$ satisfies the ordinary
bounds $CN^C M$ on $O(M)$ boxes, by one flux insertion in $E_3$,
a measured direct insertion in $E_2$, and the phase on $P_4$.
Odd symmetry holds as in \eqref{ls:pairzero}.

\subsubsection*{Bounded configurations and the role of pressure}
Reserve the common-label crossing of Subsection~\ref{ls:20} on a fixed small
patch about the compact moduli $p$ with the large pair sufficiently
far out. The large-frequency treatment below fixes a threshold
independent of $J_0,N$. On the remaining bounded set, take $J_0$
so large that only a compact singleton can be marked. We first
classify exact resonances at a mark of modulus $p$ for which the
four entries cannot be split into two pairs of distinct signed
velocities. Three velocities must then agree, since otherwise one
can pair the most frequent value with different values and complete
the pairing. Since $v>0$, the triple has a common label.

If the triple includes the mark, its members all have modulus $p$.
If the triple has a single modulus $r$ even without the mark, the
sum condition gives $r=p$ or $3r=p$ (or $3p$ for the fourth
modulus when the triple contains the mark). The unequal case is
excluded by strict subadditivity. In the equal case the signs
balance and zero phase forces all labels equal. Here use the
two exchange divisions of Subsection~\ref{ls:16} on the full symmetric
coefficient, now with strictly negative compact curvature.

In the remaining case the triple has moduli $p<r<K<R_1$ at equal
velocity. Two occurrences of $R_1$ would give a sum of modulus
$r$ or at least $2R_1-r>p$. Thus we must have two copies of $r$
of like sign and $R_1=2r\pm p$ of opposite sign. The quantity
$2g(t)-g(2t\pm p)$ increases from $t=p$ to $t=r$:
its derivative is $2(v(t)-v(2t\pm p))$, positive until equality
by the two monotonicity intervals of $v$. Its initial value is
at least $g(p)$. In the minus case this gives
$2F(r)-F(R_1)>F(p)$. In the plus case it gives only
$2F(r)-F(R_1)>g(p)-ap>-F(p)$. We must therefore allow
\[
      R_1=2r+p,\qquad 2F(r)-F(R_1)=F(p),\qquad v(r)=v(R_1)
\]
with the fourth label opposite. For fixed $a$ there is at most
one such $r$, by strict decrease of the velocity difference once
$2r+p$ is on the increasing branch and $r<K$.

Choose the bounded threshold to contain this tuple if present.
Near it only the fourth leg can be marked after increasing $J_0$.
After reflection and choice of overall sign write the phase as
\[
 \Psi=F(z_1)+F(z_2)-F(z_1+z_2+y)-F(y).
\]
At $(r,r,p)$ it vanishes and its two $z$ derivatives vanish.
The $z$ Hessian is $F''(r)I-F''(R_1)\mathbf1\mathbf1^t<0$ and
$\partial_y\Psi<0$. Taylor expansion at $y=p$, followed by
integration in $y$, gives
\[
 \Psi\le-c_a\big((z_1-r)^2+(z_2-r)^2+y-p\big),\qquad y\ge p
\]
on a fixed neighborhood. The enlarged mark has $y-p\gtrsim N^{-2}$.
Divide on that support with a smooth phase cutoff at a sufficiently
small multiple of $N^{-2}$. This is the only bounded-region
division requiring the one-sided clearance. Its cost is polynomial
in $N$.

Away from these neighborhoods use a fixed phase division or two
disjoint velocity gaps by compactness, first at the limiting mark
and then for the entire sufficiently narrow window. In applying
Proposition~\ref{ls:compgain}, two exceptional entries (near $0,\pm K$)
leave the mark and a second protected entry by the spatial sum.
Three exceptions are impossible. With one exception pair it with
the mark if the two other velocities differ. If those two agree,
their velocity differs from that at the mark by the triple
classification, and at least one of the two is protected by the
sum. Use that entry against the exception. For precision, two
entries here cannot both be near any of the finitely many multiples
$|j|\le8$ without forcing the mark near an integer multiple as well.
Choose the gaps and distances on the exact exceptional sets first,
then take sufficiently small exceptional neighborhoods and cover
the remaining regular set. The two products cost at most
$C N^C\ep^{8+2\omega}$ after inversion of the regular amplitudes.

\subsubsection*{Large configurations}
Use the smooth compact and large partition of Subsection~\ref{ls:16}, with
$B_*$ also above $100(1+K)$. The two largest entries have modulus
comparable to $M$. In place of a fixed measured upper threshold
require $M$ larger than a sufficiently large constant depending
on $B_*$ and the fixed compact patches, taking $J_0$ larger still.
All four-large terms may be divided as in Subsection~\ref{ls:16}, with ordinary
derivatives only. In the two-against-two exchange use the curvature
average over the entire positive rectangle, with minimum $cM^{-3}$
even for unequal corners. Thus the divided coefficient costs at
most $C N^C M^4$. With three large entries and one compact entry
near either sign of $p$, use the phase division there. Elsewhere
pair the compact entry against the second largest and the third
against the largest, retaining the fixed ratio. With two compact
entries use the same divisions and separated pairs as in Subsection~\ref{ls:16},
except on \eqref{ls:matchregion} and \eqref{ls:oppregion}. On the former
use \eqref{ls:trapezoid} and \eqref{ls:crosscost}.

On the latter write $H,J$ for the two positive upper moduli and
$y,z$ for the compact inputs near the two indicated signed centers.
Then $|H-J|=|y+z|\gtrsim1$. Insert
\[
       1=\frac{(v(H)-v(y))-(v(J)-v(y))}{v(H)-v(J)} .
\]
The reciprocal costs $CM^3$ in ordinary derivatives, by factoring
$H-J$ and using the positive average of $v'$ on the comparable
tail. Pair the selected numerator by \eqref{ls:rawD} and the other
upper against $z$ at a fixed gap. This step uses evenness of $v$,
with the actual signs on the waves.

Through $M\le B$ all separated pairs in these arguments use
Proposition~\ref{ls:compgain} with polynomial losses. A fixed ratio
on the tail provides a gap at least $c B^{-2}$, and any exceptional
compact slot is paired with a protected upper. Thus at least one
pair gains $\ep^\omega$ over the fourth power. Above $B$ use
the raw versions of Subsection~\ref{ls:9} proved in Subsection~\ref{ls:21} on each
separated pair, recovering $M^{-s}$ on each of the two largest
entries. For the third
frequency in a ratio pair use a fixed relative patch with
decay $P^{-\beta_s}$ at bracket $P$. Inversion of the
remaining symbol on the three independent plane coordinates costs
at most $CN^C M^{4+3/2}$ including the reciprocal above. The
dyadic sum beyond $B$ consequently costs at most
$CN^C B^{-1/2}\ep^8$. The bounds hold for any choices of translated
inputs in the inverted kernels.

These constructions use smooth patches with fixed margins or
dyadic relative margins. No cutoff of width $M^{-3}$ is needed
in a quartic correction. The quotient of the symmetric production
retains its group support by continuity from nonzero phase.
When a segment division is used on the crossing instead, all four
entries are protected there. This also holds on the four-$p$
or four-large exchange patches. Thus after a single substitution
into the added quartic we still have two protected entries, either
from the two groups or from the unaffected slots on those patches.

\subsection{The weak first moment}\label{ls:23}\label{ls:sec:weakmoment}

\begin{proposition}[Uniform control of one frequency window at a time]\label{ls:weakmoment}
For $\eta>0$ sufficiently small, on the enlarged trial one has
\begin{equation}\label{ls:weakone}
 \sup_t\sup_{N\ge1} N\|\chi_N(D)w(t)\|_2\lesssim\delta .
\end{equation}
Consequently $\sup_t\|U(t)\|_{H^r}\lesssim_r\delta$
for every fixed $r<1$, in particular
$\sup_t\|U(t)\|_\infty\lesssim\delta$.
\end{proposition}
Here the moment is in frequency. We make no assumption on spatial
moments and do not infer a square-summable endpoint $H^1$ estimate.

\begin{proof}
Take $N$ above the fixed thresholds of the preceding construction
and $N\le\ep^{-\kappa}$ with $\kappa$ to be chosen. Complete the
integrated quadratic energy by the corrections in Subsection~\ref{ls:22}.
We describe one further correction and estimate all remaining
terms on the same prefix with denominator $\mathfrak T$.

\subsubsection*{One bounded quintic division}
In the quintic production with a very low or inflection entry select
a protected partner and leave a second protected slot. This is
possible by the two groups or the protected crossing patches of
Subsection~\ref{ls:22}. The exceptional neighborhoods are chosen after these
fixed clearances. For five regular inputs on bounded sets with
zero sum and zero phase, some pair has different signed velocities.
Indeed equality would force all labels equal and at most two
positive moduli. For two distinct moduli $r,t$ the net signed
counts $n_r,n_t$ would satisfy
\[
              n_r r+n_t t=n_r F(r)+n_t F(t)=0 .
\]
The determinant is nonzero since $A$ is strictly decreasing.
Both counts must vanish, impossible with five entries. A single
modulus is excluded by the same parity. Thus in this bounded
regular part divide by the phase on a neighborhood of the set
where all velocities coincide, leaving a pair with a fixed gap.
This is a smooth quintic addition supported on regular inputs.

On sufficiently large regular configurations a gap $\gtrsim M^{-4}$
always occurs. Otherwise all labels agree, all large moduli are
comparable to $M$ and agree to $O(M^{-1})$ by the tail estimates
on $a-v$ and $v'$, and every other modulus equals $p+O(M^{-2})$.
Here one first separates the two inverse branches of $v$ around
the value $a$. The high signed count must balance by the sum
condition. An odd number of remaining moduli near $p$ cannot then
sum with the $O(M^{-1})$ imbalance to zero. The fixed threshold
for this argument is taken before choosing the bounded quintic
cutoff, with an overlap.

\subsubsection*{Costs through a moving maximum}
For $M\le B$ polynomial costs in $B$ are allowed. Take smooth
rectangles of inverse polynomial size for a gap just obtained,
and fixed enlargements for the protected and exceptional slots.
In the quintic use Proposition~\ref{ls:compgain} on the indicated
pair, a regular $Y$ bound, one energy and a trial supremum. This
gives $CB^C\ep^{8+\omega}$. At degree six with an exceptional
entry use one such protected pair, one energy and three suprema.
The pair and the energy supply the two spatial second norms.
Use Cauchy against one in the normalized time integral.
With all entries regular use four fourth norms and two energies.
A substitution into the quintic correction leaves four untouched
regular entries so the latter estimate always applies to its
sextic. At degree seven use two regular second time norms, two
energies and three suprema. At degree eight one regular second
time norm, two energies and five suprema suffice. These last
orders cost $CB^C\ep^9$. The regular slots follow from the same
groups: the derivative is a single substitution into a density,
not a chain of substitutions into a source. All kernel claims
above use ordinary derivatives and three or more independent
plane variables as appropriate. The symbol partitions and their
counts on $M\le B$ are polynomial since $N\le B$.

\subsubsection*{Large inputs}
On a dyadic maximum $M>B$ the two largest moduli are comparable.
By Subsection~\ref{ls:22} the quartic corrections have ordinary derivatives
of size at most $CN^C M^4$ on the full box of size $O(M)$,
also at smaller effective brackets. The new quintic correction
is supported on a fixed bounded box with derivative costs $CN^C$.
Inserting any homogeneous flux vertex through degree eight costs
at most one extra factor $M$ by \eqref{ls:flux}, also for ordinary
derivatives. Localize all slots to their own inhomogeneous dyads,
with smaller brackets $J_3,\ldots,J_k$. In degree $5\le k\le8$
the kernel mass is at most
\[
                    CN^C M^{5+1/2}\prod_{i=3}^k J_i^{1/2}.
\]
Indeed eliminate the second largest frequency on the plane.
The volume is at most $CM\prod_{i=3}^k J_i$. Smooth dyadic
cutoffs have bounded ordinary derivatives. The substitution
of a sum adds no variable and the bounds of Subsection~\ref{ls:22} already
include the crossing divisions. The smaller factors are
summable with any of the placements below. A trial supremum,
energy or regular fourth or second time norm has decay at
least $J_i^{3/2-s}$ on a growing bracket. Exceptional passes
are bounded in frequency.

With five regular entries use the two largest in energy and the
others in $Y,Y_4,Y_4$, costing $C\ep^8 M^{-2s}$ before the
kernel. With an exception use
a largest against it by the raw estimate of Subsection~\ref{ls:21}, the
second largest in $Y$, an energy and a supremum. This costs
$C\ep^8 M^{1-2s}$ by \eqref{ls:strong:Y}. For $k=6,7,8$ with an
exception take the largest against it as just described, the
second largest in energy and trial suprema on the remaining
$k-3$ slots. The cost is $C\ep^{k+2} M^{-2s}$ before the
kernel, by Cauchy against one in normalized time. Otherwise
put both largest in energy. At six use two remaining slots in
$Y$ and two trial suprema; at seven and eight use one remaining
slot in $Y$ and trial suprema on the rest. This gives
$C\ep^8 M^{-2s}$ at six and $C\ep^{k+1} M^{-2s}$ at the
higher orders. Summed regular $Y$ bounds allow the whole
remaining range of brackets. The powers after kernel inversion
are at most $13/2-2s$ at five and $11/2-2s$ thereafter,
both at most $-2\gamma_s$. Thus the sum costs at most $CN^C B^{-\gamma_s}\ep^8$.

In total degree at least nine keep the nonlinear remainder in an
energy of degree $k\le5$ as one $H^{s-1}$ input of size
$O(\ep^{10-k})$, by the analytic flux bound. The maximum
effective bracket $M$ of that energy costs at most
$CN^C M^{4+(k-1)/2}$ including kernel inversion. Use the two largest effective arguments in energy,
gaining $M^{1-2s}$ by comparability on the plane even with a
differentiated analytic remainder. Use suprema on the rest.
This gives $CN^C\ep^9$ after summation.
With no insertion the same calculation bounds all corrections
at an endpoint by $CN^C\ep^3$. All integrated identities follow
first on the smooth trial by truncating the absolutely convergent
sums, with convergence of the differentiated sums on each compact
time interval by higher regularity.

\subsubsection*{Choice of sizes}
Write $\mathcal E_N$ for the resulting corrected energy. After
decreasing $\omega$ if necessary, the estimates here and
\eqref{ls:crosscost} give
\begin{equation}\label{ls:mid-window-cost}
 \av |\dot{\mathcal E}_N|\lesssim
       \ep^8(B^Cd^{-C}\ep^\omega+B^Cd+N^CB^{-\gamma_s}).
\end{equation}
Take $d=\ep^\gamma$, then $B=\ep^{-\beta}$, choosing $\gamma$
small compared to $\omega$ and all polynomial exponents,
then $\beta$ small compared to $\gamma$, then $\kappa$ small
compared to $\beta$. The parenthesis is $O(\ep^\tau)$ for some
fixed $\tau>0$, and we can require $CN^C\ep^3\lesssim\ep^{5/2}$.
Finally take $\eta$ sufficiently small that
\[
 (1-\eta)(8+\tau)>8,\qquad (1-\eta)5/2>2,\qquad
                   (1-\eta)(1+\kappa(s-1))>1 .
\]
These three inequalities control, respectively, the integral
in \eqref{ls:mid-window-cost}, the endpoint corrections and the
large frequencies. In fact,
\[
 \mathfrak T\ep^{8+\tau}
 =\delta^2(1+\log(1/\delta))\,
    \delta^{(1-\eta)(8+\tau)-8}=o(\delta^2),
 \qquad \ep^{5/2}=o(\delta^2).
\] Initially the quadratic window
costs $O(\delta^2)$ by the data bound. At later times the two
compensators cost $O(\delta^2)$ by conservation, so the positive
window gives \eqref{ls:weakone} on this range. Lower bounded dyads
use conservation alone. Above $\ep^{-\kappa}$ the trial gives
$N\|\chi_N(D)w\|_2\lesssim\ep N^{1-s}\lesssim\delta$.
The constants permit fixed changes of the window plateau to
cover the support of $\chi_N$. By \eqref{ls:weakone} and the
bounded linear change from $w$ to $U$,
\[
 \sup_t\|U(t)\|_{H^r}^2
 \lesssim \sum_{N\ge1} N^{2r}\sup_t\|\chi_N(D)w(t)\|_2^2
 \lesssim\delta^2\sum_{N\ge1}N^{-2(1-r)}
 \lesssim_r\delta^2,\qquad r<1 .
\]
The sums are dyadic. Choosing $1/2<r<1$ and using Sobolev
embedding proves the supremum bound.
\end{proof}

This proves the $H^r$ bound for $0\le r<1$ in
Theorem~\ref{thm:lifespan} on every trial interval.
For the next step we use \eqref{ls:weakone} itself, which keeps
the factor $N^{-1}$ on the parent band in \eqref{ls:mparent}.
\section{Mass, momentum and the local pressure inequality}\label{sec:pressure}

For a moderate carrier we seek the relative increment
\eqref{ls:modinc} of Proposition~\ref{ls:moderateinc}. The
factor on the right must be the squared parent bound, so
that the increments can be summed with the weights $N^{2s}$.
Here we combine the mass and momentum laws to derive the local
pressure inequality \eqref{ls:pressureineq}. Section~\ref{sec:moderate-increment}
estimates the force in that inequality and closes the iteration.

\subsection{Mass and momentum on a moderate carrier}\label{ls:24}\label{ls:sec:moderate}

Return to a subinterval $J$ with denominator $T_*$ and set
$\ell=(|J|+L_0)/T_*$. A partition from its left endpoint into
blocks of denominator $L_0$ has total weight at most $\ell\le
1+\delta^2$. We use the weak moment on the original prefix.
Consider a large carrier $N$ below a fixed multiple of
$\ep^{-\kappa_0}$, with $\kappa_0$ chosen sufficiently small.
Take the plus label at positive frequency. Conjugation covers the
other spatial sign. Reflection of space together with reversal
of $u$ interchanges the two labels and reverses frequency, so the
same bounds suffice on the other label.

Fix a small relative aperture $\alpha$. For the raw $w_+$ on the
parent band choose $m$ so that
\begin{equation}\label{ls:mparent}
 \sup_{t\in J}
 \big\|\mathbf 1_{[N-2\alpha N,N+2\alpha N]}(D)\,w_+(t)\big\|_{L^2_x}
 \le m,\qquad
 \delta N^{-s-1}\le m\le C_0\delta/N .
\end{equation}
Such a choice follows from \eqref{ls:weakone}. We use smooth masks
$0\le m_j\le1$ supported on $|k-N|\le\alpha(1-2^{-j-1})N$,
with $m_0=1$ for $|k-N|\le\alpha N/4$. Take $m_{j+1}=1$
through the support of $m_j$ enlarged by half
the increment. Any fixed number of intermediate plateaux can be
inserted, with relative gaps $h\gtrsim_\alpha 2^{-j}$ and
derivatives of order $r$ in $k/N$ costing $C_r 2^{rj}$.
Only levels with $2^j$ bounded by a fixed power of
$1+|\log\ep|$ will be used. Each construction starts anew at
level $j$. Constants $C_j$ can grow as $C2^{Cj}$, and $C_N$
denotes a fixed polynomial in $N$. We will repeatedly use that
for fixed $\nu>0$ and any finite list of positive $r,C$,
\[
             C_j N^C\ep^{r+\nu}=o(\delta^r)
\]
after reducing $\kappa_0$ and then $\eta$. Indeed it suffices that
$(1-\eta)(\nu-C\kappa_0)>r\eta$. All such reductions are made
before choosing the size of the data.

Write $f_j=m_j(D)w_+$. Pairing the mass and momentum laws gives
the time average of the squared $L^2_x$ norm of the derivative
of the translated product, with coefficient $F''(N)\sim N^{-3}$,
and a sixth power with coefficient of order $N^3$, by
\eqref{ls:freeaction} and \eqref{ls:selfdiag}.
The endpoint contribution in \eqref{ls:action} has size at most
\[
 \frac{Nm^4}{T_*}=Nm^4\delta^6
 \lesssim\frac{\delta^8m^2}{N}
 \qquad\text{by }\eqref{ls:mparent}.
\]
We use this last scale to normalize both quantities. Set
\begin{align}
 \mathcal D(f)^2&=\sup_u\av\|\partial_X(f\,\tau_u\bar f)\|_2^2,
 & \mathcal P_6(f)&=\av\int |f|^6\dd X,\nonumber\\
 A_N&=\delta^8m^2/N,&
 R_j&=1+\frac{N^{-3}\mathcal D(f_j)^2+N^3\mathcal P_6(f_j)}{A_N}.
 \label{ls:moderateR}
\end{align}
In particular $\mathcal D(f_{j+1})\le R_{j+1}^{1/2}\delta^4Nm$
and $\mathcal P_6(f_{j+1})^{1/2}\le R_{j+1}^{1/2}\delta^4m/N^2$.
We first derive the local currents whose interaction generates
the two terms in \eqref{ls:moderateR}.

\subsubsection*{Leading and cubic terms}
For $i=0,1$ use quadratic densities
\[
       e_2^0=|f_j|^2,\qquad e_2^1=\Re(\bar f_j D f_j),
              \qquad D=-i\partial_X .
\]
Their quadratic fluxes $j_2^i$ have the additional secant
$d_F(\xi,\zeta)$ on a positive input and the conjugate of another
positive input. There is no total frequency filter on this pair.
In symmetric unbarred notation the integrated diagonals on the
plus branch are $|k|^i m_j(|k|)^2/2$ and the other branch has
zero weight.

Write $iB_3$ for the cubic production and $b$ for total frequency.
By \eqref{ls:mid-division} we need
\begin{equation}\label{ls:mid-cubic-law}
                      B_3-\Phi_3 C_3+bJ_3=0 .
\end{equation}
Use the plane quotient and discrepancy flux of Subsection~\ref{ls:8}.
Take the output strip of the density of width $c\min(1,hN)$
and choose an enlarged measured singleton as in Subsection~\ref{ls:9}.
Both the measured singleton and the sum of its two companions
have moduli comparable with $N$ and opposite spatial signs.
The singleton retains its plus label. Outside the strip the
flux uses the original measured numerator. These assertions also
follow by continuity through the plane axes and displacement by
less than the margin in the extension.

Make one further choice near the second harmonic triads
$(k,k,-2k)$ and their reflections, with the two carriers labeled
plus and either label on the harmonic. There take
\begin{equation}\label{ls:secondext}
                  C_3=B_3/\Phi_3,\qquad J_3=0 .
\end{equation}
Indeed the gap for two comparable positive carriers of the same
sign against their sum is $\gtrsim N^{-1}$ on the plane, and
the other harmonic label gives order $N$. Interpolate the two
solutions of the cubic identity with one smooth cutoff on
$|b|\le c\min(hN,N^{-1})$, equal to one near the triads.
The raw numerator has the required mark. All seminorms cost
$C_j C_N$ at bounded multiples of $N$. At arbitrary maximum
$M\gg N$, ordinary derivatives of the cubic coefficients cost
at most $C_j C_N$. Indeed the measured singleton and the
output of its complementary pair are of size comparable to $N$,
so the raw vertex derivative costs $O(N)$ regardless of $M$.
On the plane the two large entries are comparable with $M$.
With differing labels the phase has size comparable to $M$.
With equal labels the phase divided by the measured frequency
is a difference or sum of $A$ at that frequency and a large
secant. The difference has magnitude at least $cN^{-2}$ since
$A>a$ and the large secant is below $a$. All ordinary derivatives
of positive order of the phase are bounded. In the flux use
the difference of the phase and its plane value before division
by $b$, as in Subsection~\ref{ls:3}, so the absolute size of the phase away
from zero is not paid. All remaining operations cost at most
$C_j C_N$.

\subsubsection*{A relative flux at the two forced harmonics}
Fix $k$ on the carrier patch and denote by a star the linear
combination of order one minus $k$ times order zero. At both
$(k,k,-2k)$ and $(k,-k,0)$, with the carrier labels plus, we have
\begin{equation}\label{ls:meanflux}
                         J_3^*-v(k)C_3^*=0 .
\end{equation}
At the second harmonic the relative momentum factor in $B_3^*$
vanishes, and \eqref{ls:secondext} gives the result. At the mean
vary the frequencies as $(k+b,-k,0)$ with fixed last label
$\tau$. The constant input acts on the high slot by the purely
imaginary multiplier $-i d_\tau(\xi)$,
$d_\tau(\xi)=2\xi M_{+,\tau,+}(0,\xi)$ real and odd. After
adding the two insertions the relative numerator is, up to
a fixed factor,
\[
  \frac b2 m_j(k+b)m_j(k)\big(d_\tau(k+b)-d_\tau(k)\big).
\]
It vanishes to second order. The phase at zero vanishes and
its derivative along this variation is $v(k)$. Differentiating
\eqref{ls:mid-cubic-law} proves \eqref{ls:meanflux}. Varying only the
zero frequency would instead differentiate the phase at speed
$\tau V$.

\subsection{The matched force in the physical currents}\label{ls:25}\label{ls:sec:force}
The compact compensation in \eqref{ls:matchder} was chosen
separately for each frequency window. In the physical mass
and momentum of Subsection~\ref{ls:24} there is no compact
weight to cancel the first derivative on the resonant curve.
By \eqref{ls:scattering}, the surviving term is determined by
the derivative of the measured weight and the value of
$\mathcal S$ at the crossing.

Let $\mathcal S_0(x)$ be the scattering factor of
\eqref{ls:scattering} on the plus crossing at $e=0,\ y=y_0(x)$,
defined by continuity. For the level-$j$ mask put
\begin{equation}\label{ls:mid-matched-slope}
 b_i(x)=\frac{x^{1+i}m_j(x)^2}{2A(x)},\qquad
                         C_i(x)=-b_i'(x)\mathcal S_0(x).
\end{equation}
On $x\sim N$, the derivatives of $C_i$ in $x/N$ cost $C_j N^i$.
To verify boundedness of $\mathcal S_0$ with these derivatives,
in \eqref{ls:scattering} the pair of opposite uppers uses the regular
limit $1/(v(x)-\tau V)$ of $K'/d$. On the two mixed pairings the
negative internal label gives a denominator of order $x$. For
the positive label the two vertices on either pairing equal
$a A(y_0)/3+O(x^{-2})$, and the denominators are
$\pm(F(y_0)-ay_0)+O(x^{-2})$. In the latter estimate subtract the
values of $F(t)-at$ at high points a bounded distance apart.
Thus the two potentially growing terms have opposite linear
coefficients and their sum is bounded. All expansions are smooth
in $1/x$ after removal of the indicated linear terms.

\begin{proposition}[Mass and momentum laws with the matched force]\label{ls:moderatelaw}
The two currents of Subsection~\ref{ls:24} admit further density and flux
corrections of degree four and a flux correction of degree five
such that
\begin{equation}\label{ls:forceerr}
 \partial_t e^i+\partial_X j^i=\mathcal F^i+\mathcal R^i,\qquad
              \av\|\mathcal R^i\|_1\lesssim C_j C_N\ep^{8+\nu}
\end{equation}
for some fixed $\nu>0$. On each ordering with entries
$x_1,-x_2,y_1,-y_2$, the $x$'s positive and large, the $y$'s near
$p$ and all labels plus, the symmetric symbol of $\mathcal F^i$ is
\begin{equation}\label{ls:forceformula}
 i_{\rm im}\theta(b)(y_1-y_2)
 C_i((x_1+x_2)/2)\tau(x_1)\tau(x_2)\chi(y_1)\chi(y_2).
\end{equation}
Here $i_{\rm im}=\sqrt{-1}$, $\theta$ is a fixed small even output
cutoff, $\chi$ a fixed smooth cutoff about $p$, and $\tau$ an
intermediate plateau through $m_j$, inside the next enlargement.
The cutoffs equal one near the corresponding crossing on the
measured support. The formula includes all permutations with the
usual symmetric integration convention. The density corrections
have instantaneous first norms $O(C_j C_N\ep^3)$.
\end{proposition}

\begin{proof}
Let $R$ be the actual quartic production after removal of the
imaginary unit. It has two slots of modulus at least $cN$, since
the singleton and complementary sum each retain a large child.
The total output has size $O(\alpha N)$ for a sufficiently small
choice of the cubic extension strip. Ordinary derivatives at
maximum bracket $M$ cost $C_j C_N M$, allowing one further
derivative from a substitution. On the plane $R^0$ is odd under
simultaneous reversal by the mass diagonal calculation, for both
values of the order $i$.

\subsubsection*{Removing the slope on the plane}
At the matched crossing take midpoint $x=(x_1+x_2)/2$,
$e=y_1-y_2$. There is no compact weight in the quadratic diagonal.
Equation \eqref{ls:scattering} gives on $y=y_e(x)$
\[
                  R^0/e=C_i(x)+O(e^2).
\]
Indeed the diagonal sum is
$b_i(x-e/2)-b_i(x+e/2)=-e b_i'(x)+O(e^3)$,
which explains the sign in \eqref{ls:mid-matched-slope}.
The quotient of the production by $e$ on this curve is even by
reflection and permutation. The all-minus crossing has zero
slope by the zero measured weight there. The product of the two
identical $\tau$ factors in \eqref{ls:forceformula} at $x\mp e/2$
is even in $e$, and at $e=0$ equals one wherever $C_i\ne0$.
Consequently, after subtracting $e C_i(x)\tau(x_1)\tau(x_2)$
on the plus patch, the segment argument of \eqref{ls:cubvan}
and the trapezoid identity give
\[
 R^0=e C_i(x)\tau(x_1)\tau(x_2)+\Phi_4^0 Q_4+eD_0D_1 Z_4
\]
with the endpoint differences of Subsection~\ref{ls:21}. Use the same formula
without the first term for the other common label. The coefficient
bounds are $C_j C_N M$ by the segment formulas. Apply the common
compact cutoffs only after this division. A high cutoff on the
crossing is one throughout the measured region. The part from
the subtracted model can be restricted to two large entries
comparable to $N$, since the midpoint is measured and $|e|$
is bounded. In particular all terms retain at least two entries
of size $\gtrsim N$. This argument is needed even when a compact
shift is larger than the width of the transition of $m_j$.

\subsubsection*{Extension and flux}
The other quartic charts are the large configurations of
Subsection~\ref{ls:22}. There are always two large slots. Use the full
exchange division on the four-large region with common label,
equal to that division on a neighborhood of the self diagonal.
Let $R^0=\Phi_4^0 Q_4+R_{\rm keep}^0$ now denote the resulting
sum. The largest coefficient cost of $Q_4$ is $C_j C_N M^4$,
using one inverse curvature power $M^3$. Extend by moving a
largest argument as in Subsection~\ref{ls:16} with a smooth partition.
On the crossing use the literal $e,D_0,D_1$ and the actual high
midpoint for the undivided terms. Use smooth enlarged supports
preserving the fixed gaps and ratios elsewhere. With $R_{\rm keep}$
this extension, take density and flux
\[
           \theta(b)Q_4,\qquad
          \frac{\theta(b)R_{\rm keep}+\Phi_4\theta(b)Q_4-R}{b}.
\]
This numerator vanishes at $b=0$; use a segment there. Outside
the small strip divide the original term directly. The compact
difference in \eqref{ls:forceformula} is unchanged.

Only for the error $eD_0D_1 Z_4$ use the secants $D_h,D_c$
of Subsection~\ref{ls:17} on the two actual intervals. Add to the flux
\[
         -\theta(b)\frac{D_h}{D_h+D_c}D_0D_1 Z_4
\]
with the patch cutoffs understood. The residual is now proportional
to $D_0D_1^2-D_0^2D_1$ by \eqref{ls:mid-compact-diff}.
The change has zero value and first derivatives at co-moving
frequencies. In particular it will not affect the diagonal
calculations below. No velocity cutoff enters the flux.
In estimating the quartic flux quotient use
\[
 \theta\,\frac{(\Phi_4-\Phi_4^0)Q_4+
  (R_{\rm keep}-R_{\rm keep}^0)-(R-R^0)}{b}
       -(1-\theta)R/b
\]
in each projection chart, keeping the chart mask outside.
The divided phase difference is a bounded secant with bounded
ordinary derivatives. Both other divided differences cost
$C_j C_N M$ by a segment, since away from the compact crossing
the retained numerator is projected unchanged with smooth
cutoffs, and on the crossing the literal velocity errors have
bounded derivatives multiplying the coefficient of size at most
$C_j C_N M$. The extra flux above has the same bound on this
patch. Thus the ordinary derivative cost of the quartic flux,
as of the density, is at most $C_j C_N M^4$.
Every coefficient is extended on enlarged supports with two large
entries. For the segment at small $b$ these supports move by only
a small fixed amount.

\subsubsection*{Two restrictions on the quartic support}
At raw maximum $M\gg N$ both quartic corrections have support
of volume at most $C_N M^2$ inside the box of size $CM$.
Besides $|b|\lesssim N$, at least one nonempty proper subsum
of the four entries has size at most $CN$. Indeed each term in
the original production comes by insertion into a quadratic or
cubic density with a measured singleton. On substitution this
slot becomes either an unchanged singleton or a proper group.
On the plane the direct quotient has this support by continuity
from nonzero phase, including both exchange axes. Here it is
the support of the quotient itself that matters. The segment
formula used to bound its derivatives need not preserve this
support along the segment. On any patch
where the crossing division modifies the quotient a compact
slot is already available. Moving one argument to the plane
changes the subsum by $O(N)$, and the discrepancy flux uses
the union of these supports. This proves the claim since the
total and any such subsum are independent coordinates with
a unit minor, and the number of subsums is fixed.

By ordinary derivatives and the square root of that volume the
quartic density and flux have kernel masses at most
$C_j C_N M^5$ each. These bounds are
valid on a full low-pass box of size $CM$ by the same argument
at smaller maxima or by summing dyads. The cubic coefficients
of Subsection~\ref{ls:24} already satisfy the density bound. By the
substitution rule of Subsection~\ref{ls:1} each production through degree
eight now costs at most $C_j C_N M^6$ on a raw maximum $M$,
before or after retaining a fixed small output strip.
A quotient by $b$ outside a fixed neighborhood of zero costs
bounded kernel mass by the dyadic estimate of Subsection~\ref{ls:8}. Thus
the same bound holds for the quintic flux below.

\subsubsection*{Bounds for the source}
Use the pair estimates of Subsections~\ref{ls:21}--\ref{ls:22} on the actual four
arguments of the strip after absolute kernel inversion. The
two large scales in the ordered maxima are comparable since the
total output here is small. On the opposite patch the reciprocal
velocity difference in Subsection~\ref{ls:22} uses the actual upper moduli:
their difference in absolute value remains bounded below by taking
the output strip much narrower than $p+q$. The squared difference
in Lemma~\ref{ls:doubleD} is used only on the matched error. Thus
Cauchy on the two products works even with the absolute value
inside the spatial integral. The cost at $M>B$ is still
$C_j C_N B^{-1/2}\ep^8$, since the kernel here costs at most
$C_j C_N M^{5+4/2}$ against $M^{-2s}$ with relative
passes and no further count. At $M\le B$ the cost is
$C_j(B^C d+B^C d^{-C}\ep^\omega)\ep^8$, taking $B\ge N$.
All parameters are auxiliary as in Subsection~\ref{ls:23}.

At degree five send the output outside $|b|<p/10$ to a flux
by smooth division by $b$, retaining a smaller plateau at zero.
This restriction is important since $\alpha N$ need not be
small compared with $p$. There are at least two large entries
after every substitution through degree eight. Five regular
inputs on the small strip have some velocity gap $\gtrsim M^{-4}$
by the odd count of Subsection~\ref{ls:23}: if all velocities were closer,
the balanced large entries would leave an odd compact sum of
modulus at least $p/2$ up to $O(M^{-1})$. Increase the carrier
threshold to cover the bounded transition. With an exception
take it against one large entry and keep another regular entry.
The bounded-maximum estimates of Subsection~\ref{ls:23} now apply, including
the sextic with one protected pair, one energy and three suprema.
The two large children guarantee protected slots and regular
time norms at orders seven and eight. At $M>B$ the kernel costs
at most $C_j C_N M^6$ by the preceding argument.
Both largest inputs have comparable size since $B$ is taken much
larger than $N$. Use the large-maximum
placements of Subsection~\ref{ls:23}. At five the resulting power is at most
$6+3/2-2s$. At six through eight the exceptional pairing
or the two largest energies give $M^{-2s}$ before inversion,
so the worst power is $6-2s$. These provide a gain
$B^{-\gamma_s}$ throughout.
The analytic tail and endpoints use effective
inputs as in Subsection~\ref{ls:23}, with kernel cost at most $C_j C_N M^6$
on the densities. For $M\gg N$ two effective arguments are
comparable to $M$ by the total restriction. Use both in energy,
gaining $M^{1-2s}$ even with one differentiated analytic flux.
The rest costs a polynomial in $N$. The quintic flux
is never differentiated in these estimates. Choosing the small
parameters in the order of Subsection~\ref{ls:23} and taking $\kappa_0$
sufficiently small proves \eqref{ls:forceerr}.
\end{proof}

\subsection{The sign and size of the self pressure}\label{ls:26}\label{ls:sec:self}
The sign of the sixth power in \eqref{ls:moderateR} is determined
by the quartic current of one copy paired with the quadratic
current of the other. On the diagonal the latter has momentum
$k$ times its mass and flux $v(k)$ times its density. Thus in
the determinant \eqref{ls:action} we need the relative flux
of the starred current from \eqref{ls:meanflux}.

Fix a positive measured carrier $k\sim N$. In the quartic part
of a current, substitute $w_+=d e^{i\theta}+\bar d e^{-i\theta}$,
$w_-=0$, with $\theta=kX-F(k)t$. Denote by $[\cdot]_{\rm diag}$
the coefficient of $|d|^4$ at harmonic zero. This convention
includes all six orderings. We claim that
\begin{equation}\label{ls:selfdiag}
 [j_4^1-kj_4^0-v(k)(e_4^1-k e_4^0)]_{\rm diag}
      =\tfrac12 m_j(k)^2 G_k,\qquad
             G_k=\tfrac43 a^3 k^3+O_a(k).
\end{equation}

\subsubsection*{A derivative of the quartic production}
Keep the star combination of Subsection~\ref{ls:24} fixed at $k$. Temporarily
distinguish every input amplitude, even for repeated frequencies,
and extract their product with all multiplicities. Write $m=m_j$.
The quadratic star density on two distinct plus tones $x$ and $z$
of opposite spatial signs has coefficient
\[
 E(x,z)=m(|x|)m(|z|)((|x|+|z|)/2-k);
\]
it is zero for other input pairs. The quadratic equation derivative
on a pair $l$,$t$ has coefficient $-iU_\sigma(l,t)$ with
$U_\sigma(l,t)=2(l+t)M_{\sigma++}(l,t)$, changing the input
labels on $M$ when appropriate. Thus a row of the cubic production
after removal of $i$ is $-U_+$ times $E$ on the singleton and
the complementary sum. Write $B,C,J$ for the cubic star production
with $i$ removed, density and flux, so \eqref{ls:mid-cubic-law} gives $B-\Phi C+bJ=0$.

Let $B_4$ be the quartic star production before correction with
$i$ removed. Take $(k+b,-k,k,-k)$, varying only the first input.
Here $\Phi_4(0)=0$, $\Phi_4'(0)=v(k)$, and the retained source
vanishes on a neighborhood by the full exchange division.
Differentiating the quartic law gives
\begin{equation}\label{ls:pressurejet}
                      J_4-v(k) C_4=-B_4'(0).
\end{equation}
The same identity holds on $(k+b,-k,y,-y)$ at the matched
crossing: the retained force contains the literal compact
difference and the mismatch error has zero first jet.
Every pair merger contributes $(U_\sigma C)'(0)$ to the right.
A direct substitution of the cubic flux uses its own vertex
and the leading $E$.

\subsubsection*{The three contributions at equal high moduli}
For the self quartet divide by $2!2!=4$ only after summing.
The ordered cubic flux at $(k,k,-k)$ on the plus label is
$P_3=2h_4(k,-k,k,-k)/A(k)$ by Hamiltonian variation.
Its four singleton placements, before division by four, give
$6P_3m(k)^2(-k+k+k+k)/2$.
Indeed $E$ vanishes at zero displacement, and the derivatives
of its linear factor in these four placements are
$1/2,1/2,-1/2,1/2$, respectively.

Of the opposite-sign mergers, only the two involving $k+b$
have nonzero vertex derivative, each $2M_{\sigma++}(k,-k)$.
To evaluate the remaining $C$ on the plane use
$(k,-k-t,t_\sigma)$ with the two high labels plus.
Only the row of singleton $-k-t$ contributes to $B'(0)$
in this variation, giving $-2kM_{+,\sigma,+}(0,k)m(k)^2$.
The phase derivative is $\sigma V-v(k)$. Hence
\[
 C(k,-k,0_\sigma)=
        2kM_{+,\sigma,+}(0,k)m(k)^2/(v(k)-\sigma V).
\]
For the merger of the positives the remaining triad is
$(2k+b,-k,-k)$ with harmonic label $\sigma$. By
\eqref{ls:secondext}, $C=B/\Phi$ vanishes at $b=0$ and has derivative
\[
           \frac{2kM_{+,\sigma,+}(2k,-k)m(k)^2}{2F(k)-\sigma F(2k)}.
\]
Both negative singletons have pair derivative $m(k)^2/2$.
Multiply by $4kM_{\sigma++}(k,k)$. For the merger of the negatives,
the two positive singletons have opposite pair derivatives and
their contributions cancel.
Consequently, after division by four, \eqref{ls:pressurejet}
gives \eqref{ls:selfdiag} with
\begin{align*}
 c_{0,\sigma}&=\frac{2M_{\sigma++}(k,-k)}{v(k)-\sigma V},
 &c_{2,\sigma}&=\frac{2k M_{\sigma++}(k,k)}{2F(k)-\sigma F(2k)},\\
 G_k&=3k P_3+2k\sum_{\sigma=\pm1}\big(
       M_{+,\sigma,+}(0,k)c_{0,\sigma}
             +M_{+,\sigma,+}(2k,-k)c_{2,\sigma}\big).
\end{align*}
As a check on the normalization, write $h(k,l,\sigma)$ for
$h_3$ with the two plus inputs and the last label $\sigma$ at
$-k-l$. Then $M_{\sigma++}(k,l)=3\sigma h(k,l,\sigma)/(2A(k+l))$.
Applying the same identity also to the outer vertices gives
\[
 \frac{A(k)G_k}{6k}=h_4+\frac34\sum_{\sigma=\pm1}\sigma
 \left(\frac{h(k,k,\sigma)^2}{A(2k)(A(k)-\sigma A(2k))}
     +\frac{2h(k,-k,\sigma)^2}{V(v(k)-\sigma V)}\right).
\]
In particular the zero intermediate frequency occurs twice.
The first term in the original formula for $G_k$ has four choices of variation in the Hamiltonian,
three placements in the fundamental and the factor $k/(2A(k))$.
Both quadratic interactions have two orders. This expression
already suffices for the asymptotic: $c_{0,\sigma}$ are bounded,
$c_{2,-}=O_a(1)$, and
\[
 A(k)-A(2k)=3/(8ak^2)+O_a(k^{-4}),
\]
\[
 M_{+++}(k,k)=a/2+O_a(k^{-2}),\quad M_{+++}(2k,-k)=a/2+O_a(k^{-2}).
\]
Thus $c_{2,+}=\tfrac43 a^2 k^2+O_a(1)$ and its contribution gives
the asserted $G_k$ in \eqref{ls:selfdiag}. All errors allow scaled
derivatives by the analytic expansions in $1/k$. In particular,
\[
 F''(k)G_k
 =\left(\frac{1}{ak^3}+O_a(k^{-5})\right)
  \left(\tfrac43a^3 k^3+O_a(k)\right)
 \longrightarrow \tfrac43a^2>0.
\]

\subsection{The translated determinant through order five}\label{ls:27}\label{ls:sec:det}
To recover the product derivative in \eqref{ls:moderateR}, we use
the localized mass--momentum pairing of Ifrim and Tataru
\cite[\S5]{ITMorawetz}, adapted to general dispersion in
\cite[\S6]{ITGeneral}. We pair the mass of one copy with the
momentum of a translate. Taking
a spatial primitive of the mass allows the flux derivative in
\eqref{ls:forceerr} to act on that primitive. Adding the same
pairing with the copies exchanged produces the relative flux
computed in \eqref{ls:selfdiag}.

Write $A,B$ on currents for two copies of the solution, the
second translated by a constant $u$. These letters as subscripts
do not indicate the dispersion multiplier or a frequency bound.
Define left and right primitives $P_-g(X)=\int_{-\infty}^X g$,
$P_+g(X)=\int_X^\infty g$. Write $S^i=\mathcal F^i+\mathcal R^i$.
For
\[
 \mathcal I=\int\big((P_- e_A^0)e_B^1+(P_- e_B^0)e_A^1\big)\dd X
\]
direct differentiation gives
\begin{align}
 \dot{\mathcal I}&=\int\mathcal L\dd X+
     \int\big((P_-e_A^0)S_B^1+(P_+e_B^1)S_A^0+
                                      (A\leftrightarrow B)\big)\dd X,
 \label{ls:action}\\
 \mathcal L&=e_B^0j_A^1-e_B^1j_A^0+e_A^0j_B^1-e_A^1j_B^0.\nonumber
\end{align}
The right primitive comes from Fubini. All fluxes are integrable
by their kernel bounds. In particular integration by parts via
smooth cutoffs is legitimate. The same determinant results on
replacing the superscript one by the star combination in both
copies.

The first norms of the two densities are $O(m^2)$ and $O(Nm^2)$,
respectively, by \eqref{ls:mparent}, including the higher corrections
by reduction of $\kappa_0,\eta$. The leading momentum uses the
actual multiplier $k m_j(k)$ on the parent, with no derivative
loss on the mask. Hence the two endpoints divided by $T_*$ cost
$CNm^4\delta^6\lesssim A_N$. By \eqref{ls:forceerr} the error sources
in \eqref{ls:action} contribute at most $C_j A_N\ep^{\nu'}$ for a
fixed $\nu'>0$ after reduction of the parameters. Denote by
$\mathcal U_j$ the supremum in $u$ of the sum of absolute values
of the four signed averages in \eqref{ls:action} with $S^i$ replaced
by $\mathcal F^i$. The absolute value here is outside the entire
space-time integral for each of the four terms.

\subsubsection*{The free contribution}
On the plane $k-l+t-n=0$, with positive moduli in the factors
$f_A(k)\overline{f_A(l)} f_B(t)\overline{f_B(n)}$ in Fourier
notation ($f=f_j$), the free coefficient is
\begin{align*}
 &\tfrac12(k+l-t-n)(d_F(k,l)-d_F(t,n))\\
 &\hspace{8mm}=(k-n)(l-t)\int_0^1\!\!\int_0^1
                 F''(n+\theta(t-n)+r(k-n))\dd\theta\dd r .
\end{align*}
Indeed $k-n=l-t$ so the two segments in the secants are translates.
The constant value $F''(N)$ of the integral at the center yields
$F''(N)\|\partial_X(f\,\tau_u\bar f)\|_2^2$ after spatial integration.
Subtract this constant and extend the integral on the parent using
smooth plateaux in coordinates $(k-N)/(\alpha N)$ and likewise
for the other inputs. The remaining kernel has mass at most
$C\alpha N^{-3}$ with $C$ independent of $\alpha,j$, by the
tail derivative bounds. The two factors outside the integral
still differentiate products, with the same translations in
both terms of each derivative. Thus
\begin{equation}\label{ls:freeaction}
 \left|\av\int\mathcal L_4\dd X
     -F''(N)\av\|\partial_X(f\,\tau_u\bar f)\|_2^2\right|
                  \le C\alpha N^{-3}\mathcal D(f)^2 .
\end{equation}
Here $\mathcal L_r$ denotes the homogeneous term of degree $r$.

\subsubsection*{Division of the fifth degree term}
Keep the assignment of slots to copies fixed. With the leading
pair $x,-l$ in one copy, the other contributes the cubic multiplier
\[
                J_3^1-d J_3^0-s(C_3^1-d C_3^0),\qquad
                 d=(x+l)/2,\quad s=d_F(x,l),
\]
multiplied by the leading masks. Partition this complete symbol
by the marked cubic singleton $z$ of label plus, after summing
the cubic insertions. Write $c=x-l+z$ and the two other inputs
as $t,-c-t$ with labels $\mu,\nu$. Then $|c|\sim N$ with
the sign of $z$, and
\[
             \Phi_5=F(c)+\mu F(t)+\nu F(-c-t)+O(\alpha^2/N).
\]
The error is the second difference on the carrier interval,
using odd reflection if $z<0$, and is bounded by
$C(\alpha N)^2 N^{-3}$.

Choose a small fixed radius for a soft input, much smaller than
$p$. If neither remaining input is soft the triad has gap
$\gtrsim N^{-1}$ by the triad comparison of Subsection~\ref{ls:22}, including
two arbitrarily large children. Thus divide directly for small
enough fixed $\alpha$. If $t$ is soft and $\nu=-$, the gap is
of order $N$. Interchange the two remaining inputs if the other
is soft. In the last case $t$ is soft and $\nu=+$. Let $D_5$ be the
complete localized coefficient above and put $\Delta=x-l$,
$z_0=l$ for $z>0$, $z_0=-x$ for $z<0$. We claim
\begin{equation}\label{ls:fiveroot}
                   D_5=\Phi_5 L+(z-z_0)L_2 .
\end{equation}
Indeed at $t=0,z=z_0$ the cubic entries are $l,-x,0$
up to permutation, of total $b=l-x$ and phase $s b$.
Before multiplication by the masks and partition the cubic
identity gives $bD_5=-(B_3^1-d B_3^0)$. The zero singleton
has vanishing mask. For either high singleton the other two
entries merge to the opposite member of $l,-x$, so the
relative quadratic weight is $(l+x)/2-d=0$. Thus $D_5$
vanishes there for all $x,l$, including $b=0$ by continuity.
The subsequent smooth localization preserves this zero.

Write $h=z-z_0$. By segments $D_5=h Q_0+tL_0'$,
first varying $z$ at $t=0$ and then varying $t$.
Since $d_F(z_0+\Delta,z_0)=s$ for either sign,
\begin{align*}
 \Phi_5&=\Delta h P_0+t E_0,\\
 P_0&=-\int_0^1\!\!\int_0^1 F''(z_0+\theta h+r\Delta)
                                  \dd r\dd\theta,\qquad
 E_0=\mu A(t)-\int_0^1 v(c+\theta t)\dd\theta .
\end{align*}
Here $|P_0|\lesssim N^{-3}$, and $E_0$ stays away from
zero by the soft speed gap. This proves \eqref{ls:fiveroot}
with $L=L_0'/E_0$ and $L_2=Q_0-\Delta P_0 L$.
All coefficient seminorms cost at most $C_j C_N$ on the
enlarged chart. Use nested soft cutoffs with direct division
outside this chart.
Restore smooth plateaux on the three individually marked entries
inside $m_{j+1}=1$ and on the soft input after the divisions.
This multiplies the whole identity by a function equal to one
on the original support. The fourth large frequency need only
have size comparable to $N$.

The undivided difference differentiates a product of a marked
positive and a marked negative input. By translation kernels the
cost of that pair is $\mathcal D(f_{j+1})$. Pair the soft input
against one of the two remaining high entries by
Proposition~\ref{ls:compgain} and use a trial supremum on the other.
Thus the total cost after averaging is at most
\begin{equation}\label{ls:mid-fifth-cost}
 C_j C_N \ep^{5+\omega}\mathcal D(f_{j+1})
                  \lesssim C_j A_N R_{j+1}^{1/2},
\end{equation}
by \eqref{ls:mparent} and the strict gain. The translation of an
entire copy is kept outside every segment operation.

Add an integrated quintic endpoint $P$ to $\mathcal I$ with
coefficient $L/i$ on the divided terms, where $L$ denotes the
coefficient of $\Phi_5$ in the decomposition, so the
linear derivative cancels $\Phi_5 L$. Average with the conjugate
reflection. Its ordinary seminorms on maximum $M$ are bounded
by $C_j C_N M$, since outside the soft chart the inverse phase costs
only polynomial powers of $N$. Thus the kernel on four independent
variables costs $C_j C_N M^3$ and the endpoint divided by $T_*$
is $O(C_j C_N\ep^5\delta^6)$ by the high decay of a largest
energy. In degrees six through ten the nonlinear substitutions in
$P$ cost at most $C_j C_N M^4$ in kernel mass. Pull back
the old kernel on its plane as in Subsection~\ref{ls:1} and apply the
one differentiated flux vertex. There are at least four
large slots of modulus $\gtrsim N$: three measured entries
and the opposite sum each require a large constituent. At
least two measured singletons survive a single insertion.

\subsubsection*{Effect at the self diagonal}
Write $\mathcal L_6^{\rm eff}$ for the sextic including the
quadratic insertions in $P$. Take the soft cutoff well below $p$. On either diagonal
used below and in Subsection~\ref{ls:28} a merger producing a soft slot
must have sum zero, since the moduli are $k$ and possibly
$y_0(k)$ near $p$. The inserted derivative then vanishes.
Thus all nonzero merged terms on those diagonals use direct
division outside the soft chart. At six plus entries of modulus $k$
in the high patch, a merged argument is zero or $\pm2k$, so cannot
be one of the three measurements. At zero the derivative in
\eqref{ls:flux} vanishes, and at the second harmonic the undivided
coefficient vanishes by \eqref{ls:meanflux} with $d=k,s=v(k)$.
The latter phase is nonzero. Hence the induced sextic is zero at
this diagonal, separately for each assignment to the two copies.

\subsection{Two diagonals of the sextic determinant}\label{ls:28}\label{ls:sec:diagonals}

At degree six two configurations require their coefficients
on the diagonal. Six high frequencies give the positive term
in \eqref{ls:moderateR}. With four high and two compact inputs
we use \eqref{ls:mixedidentity} to gain one inverse power of $N$.
The assignment of arguments to the two copies matters. Throughout
this calculation symmetrize within each copy and take zero harmonic
coefficients with all multiplicities. Equivalently use independent
amplitudes in the copies, and compare coefficients of their
monomials and their conjugates. A spatial translation can then be
applied to one whole copy.

\subsubsection*{Six high inputs}
With common modulus $k$, each copy must have balanced signs because
its output has size at most $C\alpha N$. This excludes a product
of two cubic currents. For the quadratic against quartic, use
the star combination with the same $k$ in both copies. At quadratic
order the starred density and flux vanish, and the order-zero flux
is $v(k)$ times the mass. By \eqref{ls:selfdiag} and the last part of
Subsection~\ref{ls:27}, the coefficient with four entries on $A$ and two on $B$
is $m_j(k)^4G_k/2$, and likewise on interchanging copies.

We extend this value by a nonnegative expression for every translation.
To retain the factor $m_j(k)^4$ also where the mask varies,
split $G_k/N^3$ into $c m_j(k)^2$ and a positive remainder.
Choose a fixed parent cutoff $\chi$ equal to one through the
measurement, and $c>0$ such that $G_k/N^3\ge2c$ throughout its
support. With $f=f_j$ put
\[
      g=\left(\chi(k)\sqrt{G_k/N^3-cm_j(k)^2}\right)(D)w_+ .
\]
The expression under the root need only be defined on the parent.
Subtract from $\mathcal L_6^{\rm eff}$ the model
\begin{equation}\label{ls:positiveextension}
 \tfrac12 N^3 |f_A|^2|f_B|^2
       \big(c|f_A|^2+|g_A|^2+c|f_B|^2+|g_B|^2\big).
\end{equation}
It agrees on the indicated diagonal, including in the transition
of the mask. At zero translation it dominates $cN^3|f|^6$.
The root has bounded seminorms up to $C_j$ in the relative
coordinate, and the model vanishes on any configuration having
a compact input.

\subsubsection*{Four high and two compact inputs}
Let $y=y_0(k)$, so $v(y)=v(k)=v_*$. We compute the coefficient on
the two balanced high pairs and one balanced compact pair, all plus.
Take the compact slots on
one copy first, factoring out the other copy's leading mass.
All four tones on the first copy are distinct. For
$(k+b,-k,y,-y)$ the direct cubic flux contributions to
\eqref{ls:pressurejet} cancel between the high singletons by
reflection. The compact merger has zero vertex. The high merger
leaves no measurement.

Pair the remaining mergers by reflection at zero. For $t=\pm y$,
$x=k+t$, write
\[
 U(b)=2(x+b)M_{\sigma++}(k+b,t),\quad
 D(b)=F(k+b)+F(t)-\sigma F(x+b),\quad r(b)=U(b)/D(b).
\]
The mergers $(k+b,t)$ and $(-k,-t)$ have vertex and detuning
$(U(b),D(b))$ and $(-U(0),-D(0))$, respectively.
Both detunings are nonzero. In the following identity write
$U,D,r$ for either merger with its own values. The phase of the
remaining triad is $\Phi=F(k+b)-F(k)-D$. The contribution of
the quintic endpoint under this merger is $r(J-v_* C)$ at zero.
Indeed its fifth phase is $-D(0)$ and it uses direct division
since the compact input is away from the soft axis. The
endpoint and the quadratic equation derivative supply factors
$1/i$ and $-i$ respectively. Differentiating the cubic law gives
\[
             (UC)' + r(J-v_* C)=-(r B)' \qquad (b=0),
\]
since $B(0)=-D(0)C(0)$. This removes any dependence on the
extension off the plane.

In the sum of $rB$ the high singleton rows cancel to first order.
Their pair factors are $b m_j(k+b)m_j(k)/2$, their vertices at
zero are opposite and the two values of $r$ coincide there.
The compact singleton has zero weight. The remaining rows occur
only for $\sigma=+$, and their sum is
\[
 m_j(x+b)m_j(x)(t+b/2)\big(r(b)U(0)-r(0)U(b)\big)
\]
in the notation of the first merger. The bracket vanishes at zero
and its derivative there is $-r(0)^2 D'(0)=r(0)^2(v(x)-v_*)$.
Thus the effective coefficient with the other mass factored out
is
\[
       -\sum_{t=\pm y}m_j(k+t)^2\,t\,r_t(0)^2(v(k+t)-v_*).
\]
Here $r_t$ denotes the plus response above. This is the negative
free determinant on the forced sidebands and the unaltered pair.

Now suppose the two compact slots are on different copies. Each
triple consists of $k,-k,t$, with opposite $t$ on the other copy.
Let $H$ denote the vector of the two densities and two fluxes at
cubic order on a triple. Let $W$ in this calculation denote the
quadratic current on the same triple after replacing one pair
by the response $U/D$, summed over all mergers. A zero merger
leaves no measured pair and only the plus sidebands contribute.
For either current
\[
 F(t)H_e-tH_j=B,\qquad F(t)W_e-tW_j=-B,
\]
using the corresponding cubic production $B$. The first equation is
the cubic law. In the second, subtracting the two true output
phases by the free secant leaves $D$, canceling the denominator of
the response. Hence both combined fluxes are $F(t)/t$ times
their densities. By bilinearity of the determinant of Subsection~\ref{ls:27},
$\mathcal L(H_++W_+,H_-+W_-)=0$, with subscripts for the sign
of $t$. The two cross terms are exactly the contributions of the
quintic endpoint by the same direct division and sign calculation.
Thus the effective sextic is $-\mathcal L(W_+,W_-)$.

Equivalently, if $w_1$ denotes the fundamental tones with
independent amplitudes on the two copies and $w_2$ the quadratic
response on nonzero harmonics, we have in either assignment
\begin{equation}\label{ls:mixedidentity}
 [\mathcal L_6^{\rm eff}(w_1)]_{4H,2C,0}
  =-[\mathcal L_4(\lambda w_1+\lambda^2w_2)]_{\lambda^6,4H,2C,0}.
\end{equation}
The indices indicate four high and two compact tones at zero total.
Only the sidebands $k\pm y$ pass the high measurement in $w_2$.
Each response costs $O(N)$ since the plus divisor tends up to
sign to $F(p)-ap>0$. Both frequency differences in the free
determinant are bounded by $2y$, and the curvature is $O(N^{-3})$.
Thus the cost is $C_j/N$, including fixed derivatives in $k/N$
along $y=y_0(k)$ by the differentiated expansions. Two unshifted
factors $m_j(k)$ remain. The shifted mask values in this
coefficient are scalar functions of $k$.

Extend this coefficient separately for each assignment from one
of its high moduli, restoring plateaux on all four actual high
slots inside $m_{j+1}=1$, and fixed compact plateaux about the
two compact signs. Use the same permutation multiplicities in
the extension as in the coefficient extraction, dividing by
the number of identical placements when returning to symmetric
symbols. The resulting model vanishes on the six-high diagonal.
The relative kernel costs $C_j/N$. With three high sixth norms,
one high energy and two compact fourth norms at data size from
Subsection~\ref{ls:12}, its averaged absolute integral costs at most
\begin{equation}\label{ls:mixedcost}
        \frac{C_j}{N}\mathcal P_6(f_{j+1})^{1/2}m\delta^4
                      \le C_j A_N R_{j+1}^{1/2}/N^2 .
\end{equation}
The compact fourth norms hold on $J$ by summing the fourth
powers over blocks of denominator $L_0$. The estimate is uniform
under the independent translations of both copies.

\subsection{The local pressure inequality}\label{ls:29}\label{ls:sec:localpressure}
The two positive terms in \eqref{ls:moderateR} now come from
\eqref{ls:freeaction} and \eqref{ls:positiveextension}. By
\eqref{ls:mid-fifth-cost} and \eqref{ls:mixedcost}, the quintic
and mixed errors cost at most $C_j A_N R_{j+1}^{1/2}$.
We keep the four force integrals in \eqref{ls:action} together
in $\mathcal U_j$, taking absolute values after integration.

\begin{proposition}[Pressure bound in terms of the signed force]\label{ls:localpressure}
On the moderate range and levels of Subsection~\ref{ls:24},
\begin{equation}\label{ls:pressureineq}
 R_j\lesssim C_j(1+R_{j+1}^{1/2})+\mathcal U_j/A_N .
\end{equation}
The estimate holds also on subintervals of $J$ with the same
parent bound and denominator, with the quantities on both sides
computed on that subinterval.
\end{proposition}
\begin{proof}
We estimate the terms still present in \eqref{ls:action} after the
quintic correction of Subsection~\ref{ls:27}. We keep the whole copy assignment
outside all kernel inversions. In particular no derivative estimate
on a symbol translated by the parameter $u$ is used.

\subsubsection*{Terms beyond the sextic and the unbounded tail}
Each product of local terms has at least two entries of modulus
$\gtrsim N$ from each copy. Consider first products of two current
coefficients at respective maxima $M_1,M_2$. Use Subsection~\ref{ls:25} on each copy separately.
The kernel costs $C_j C_N M_i^5$ through degree four
and $C_j C_N M_i^6$ for the quintic flux before translation.
The unfiltered quadratic
has total $O(N)$ by the two parent masks. Each substitution
preserves the total and density extensions have their own
narrower strips. The flux outside each strip uses the original
numerator so retains the total restriction. In each factor with
$M_i$ much larger than $N$, the output support gives two largest
entries of comparable modulus. Use two large regular fourth norms
in each copy, taking those two when $M_i\gg N$. Use two remaining
entries in energy and any further ones in trial supremum. At total
degree $r\ge6$ this initially gives $\ep^{r+4}$.
Through degree four in each copy the unbounded maxima have
powers at most $5+2-2s$. In a quintic flux at an unbounded
maximum instead use \eqref{ls:fourinter} on the two largest.
This gives $6+7/4-2s$ and costs a factor $\ep^{-1/2}$.
Only one flux occurs and a quintic flux requires $r\ge7$.
For the nonlinear derivative of the single
quintic endpoint use the kernel $C_j C_N M^4$ of Subsection~\ref{ls:27},
four regular fourth norms including two largest at a large maximum,
and the same remaining placements. The analytic tail above order
ten uses a flux remainder of order at least seven in $H^{s-1}$
in the five-slot endpoint kernel, two energies on the comparable largest effective arguments
when the maximum is much larger than $N$,
and suprema on the others. Thus all terms of degree at least seven
have cost at most $C_j C_N\ep^{21/2}$. For the sextic with maximum above
$B=\ep^{-\beta}\gg N$ the cost is
$C_j C_N B^{-\gamma_s}\ep^{10}$. A common smooth cutoff of the sextic
to a box through $B$ can be the product of six low passes; its
complement telescopes on one large slot, preserving the separate
kernel estimates.

\subsubsection*{Subtract both diagonal models before taking absolute values}
On the box sum the entire sextic for each assignment and subtract
\eqref{ls:positiveextension} and the model of \eqref{ls:mixedidentity}.
Both have bounded multiples of $N$ as upper support. At least
four inputs have modulus $\gtrsim N$, and at least one has plus
label in the measurement or its enlargement. Indeed a product
of degrees two and four has the leading pair, a product of two
cubics has a mark in each, and the induced sextic retains at
least two marks. Smooth selection of an enlarged mark on this
union is possible by telescoping \emph{after} summation.

If the signed velocities coincide, all labels are plus and there
are at most two possible moduli, the high one $k$ and $y_0(k)$.
The spatial sum forces the large signs to balance, and then the
compact ones to balance. These are exactly the two diagonals of
Subsection~\ref{ls:28}. The remaining coefficient vanishes on them. Since
the grouping matters here, the statement is for the coefficient
symmetrized inside each copy. In particular it holds when the two
compact entries are assigned to different copies.

Take $d=\ep^\gamma$ with $\beta$ much smaller than $\gamma$.
At velocity spread at least $d$, one can pair a large input
against another entry with gap $\gtrsim d$ by considering the two
extreme velocities. If there is an exceptional slot take it against
a large input at a fixed gap. The large modulus is above $100K$
by increasing the carrier threshold. Resolve the regular gaps
on boxes of side $c d$ with suitable plateaux. Apply
Proposition~\ref{ls:compgain}, two further large fourth norms, an
energy and a trial supremum. The cost including all choices is
\[
                      C_j B^C d^{-C}\ep^{10+\omega}.
\]
Here and below all derivatives apart from the external translation
cost only fixed polynomials, by the smooth divisions already made.

On the remaining region the velocities have diameter $O(d)$.
Use a smooth grid in velocity of width $d$, so each slot has
boundedly many possible neighbors after the first cell is fixed.
The high frequencies are within $CB^3d$ in modulus of the measured
one by the lower bound on $F''$ there. The other entries are
within $Cd$ of its compact partner. Indeed the measured speed
is at distance $\gtrsim B^{-2}$ from $a$, and the two inverse
branches are regular here with derivatives $O(B^3),O(1)$.
Choose $B^3 d\ll1$ so all signs balance as for exact coincidence.
Replacing the large moduli by the same measured one and the
compact moduli by its partner gives a point on the spatial
plane where the coefficient vanishes.

On each occupied tuple of such cells the kernel after restriction
has mass at most $C_j B^C d$. To see this, extend the pre-partition
coefficient by eliminating one variable on the plane. The distance
to the balanced point gives the bound for the value. Each positive
derivative in rescaled interval coordinates gains at least one
interval length, at most $CB^3d$. For the cell cutoffs and the
smooth diameter partition use the scale $d/|v'|$ on each monotone
branch, with uniform rescaled derivatives by the tail expansion
and compact curvature. These bounds hold on the product of the
enlarged cells meeting the plane, and inversion gives the stated
mass. In particular the partition is not differentiated in the
comparison with the balanced point.

Use two large entries in energy and the other four in fourth
norms. Sum the two restricted energies by Cauchy at each time:
their cell supports have bounded overlap and boundedly many
neighbors. The four other slots use common spatial suprema on
the original smooth regular bands, since the cell kernels have
bounded mass and translations preserve these suprema. Large
dyads may be summed by \eqref{ls:strong:Y}. Thus there is no factor
equal to the number of cells, and the total cost here is
$C_j B^C d\,\ep^{10}$.

Choose $\gamma$ small compared with the long-product gain,
then $\beta$ small compared with $\gamma$, then $\kappa_0,\eta$
small compared with the remaining strict powers. All absolute
errors just obtained are bounded by $C_j A_N\ep^{\nu'}$ for
some $\nu'>0$ using the floor in \eqref{ls:mparent}. This also
justifies absorbing fixed powers of logarithms at the allowed
levels.

\subsubsection*{Conclusion}
Use \eqref{ls:action} with the endpoint correction $P$.
At arbitrary translation discard the nonnegative expression
\eqref{ls:positiveextension}. At zero translation keep its lower
bound $cN^3\mathcal P_6(f_j)$ after integration. Add the latter
inequality to the supremum of the former. The free term from
\eqref{ls:freeaction} controls $N^{-3}\mathcal D(f_j)^2$
since $F''(N)\gtrsim N^{-3}$, and the two errors
$C\alpha N^{-3}\mathcal D(f_j)^2$ can be absorbed by choosing
the fixed aperture sufficiently small. No factor $C_j$ enters
the absorption. The remaining terms are \eqref{ls:mixedcost},
the quintic error \eqref{ls:mid-fifth-cost}, the endpoints of
Subsection~\ref{ls:27} and the signed primitive tests. Thus
\[
 N^{-3}\mathcal D(f_j)^2+N^3\mathcal P_6(f_j)
 \lesssim C_j A_N(1+R_{j+1}^{1/2})+\mathcal U_j .
\]
Dividing by $A_N$ and using \eqref{ls:moderateR} proves
\eqref{ls:pressureineq}.
\end{proof}

To use \eqref{ls:pressureineq} it remains to bound
$\mathcal U_j/A_N$ by a power of $R_{j+1}$ strictly below one,
up to the level constants. In Section~\ref{sec:moderate-increment}
we obtain the exponent $3/4$ in \eqref{ls:pressure-recurrence}.
\section{The relative mass increment at moderate frequencies}\label{sec:moderate-increment}

The force \eqref{ls:forceformula} enters both the pressure
inequality \eqref{ls:pressureineq} and the mass law \eqref{ls:forceerr}. We must therefore integrate it against both
a translated primitive and the constant $1$. In either test we
keep the factor $y_1-y_2$ until the integration in space.
We first reconstruct the four waves on their full frequency
intervals and then separate them by velocity. The two bounds
in \eqref{ls:unweightedforce} give the recurrence
\eqref{ls:pressure-recurrence} and the relative increment
\eqref{ls:modinc}, respectively.

\subsection{Two real potentials in the moderate profile}\label{ls:30}\label{ls:sec:two}

Restart the primitives on blocks $I$ of denominator $L_0$ from
the left endpoint of $J$. Choose real positive-axis passes $P,P^+$
with $P=1$ through $\tau$ in \eqref{ls:forceformula} and $P^+=1$
through $P$, inside $m_{j+1}=1$ with the intermediate margins
of Subsection~\ref{ls:24}. Take the same upper phase on the whole parent.
Use Subsection~\ref{ls:2} with $\sigma=+$, $P_N=P$, a fixed soft radius much
smaller than $p$, and
\[
            b_\mu(\xi)=2\xi M_{+,\mu,+}(0,\xi)/(v(\xi)-\mu V).
\]
This fixed soft version has scaled bounds $O(N)$. Choose $\Pi$
across a fixed enlargement of the parent. It is one through the
physical outputs with their soft shifts. Use $S_t$ as in
\eqref{ls:adjoint}. Its equal-time $L^2$ bound is absolute
by Subsection~\ref{ls:2}, since the scaled derivatives of the spatial phase
perturbation are bounded by $C\ep N|X-Y|$.

Take also the common compact synthesis $S_{C,t}$ of Subsection~\ref{ls:13}
about positive $p$ on the same label, with raw parent equal to
one through a real cutoff $d_C$, itself one on the compact force
patch and all paired compact moduli. Denote its datum by $\alpha_C$.
Two cubic terms will remain after division. In one, the two
additional waves lie in the upper band. In the other they lie
near the compact partner $p$. We keep their squared moduli as
real potentials. With $Q$ from Subsection~\ref{ls:2} on the upper
branch and a physical cubic correction $H_3$ specified below, put
\begin{equation}\label{ls:moderate-potentials}
 \begin{split}
 Z&=P(D)w_+-Q-H_3,\qquad \alpha_U(t)=S_t^* Z(t),\\
 \rho_U&=|P^+(D)w_+|^2,\qquad
 V_C=|S_{C,t}(d_C\alpha_C)|^2 .
 \end{split}
\end{equation}
The fields $Z,\rho_U$ are independent of the block origin.

\begin{proposition}[Self-interaction and the compact potential]\label{ls:two}
One can choose $H_3$ so that $\sup_J\|Z\|_2\lesssim C_j m$ and,
inside each block,
\begin{align}
 \dot\alpha_U(\xi)&=-iG_\xi S_t^*(\rho_U Z)(\xi)
             -iH_\xi^{\rm cross} S_t^*(V_C Z)(\xi)+D_{\rm err}(\xi),
                                                       \label{ls:twoeq}\\
 H_\xi^{\rm cross}&=12\xi\mathcal S_0(\xi)/A(\xi),\qquad
       \av_J\|D_{\rm err}\|_2\lesssim C_j C_N\ep^{5+\nu}.
 \label{ls:twoerr}
\end{align}
The two coefficients are real with scaled bounds $O(N^3)$ and
$O(N)$ respectively. Only the error averaged with $dt/T_*$ over
$J$ is estimated.
\end{proposition}

\begin{proof}
Use the exact amplitude $R$ of Subsection~\ref{ls:2} in \eqref{ls:adjoint}.
For dependence on a smooth external spectral parameter expand
only the amplitude in Fourier series on the enlarged parent.
Scaled derivatives give a summable series of physical norm bounds
since each mode on the spectral output is unitary. This permits
absolute convolution majorants common to all blocks.

\subsubsection*{Nonresonant cubics}
Write $o$ for the actual spatial output. Every original cubic
has $o$ on the high pass or its fixed soft enlargement. Its
kernel mass on maximum bracket $M$ costs at most $C_j C_N M^5$,
including fixed scaled parameter derivatives. Indeed in $Q$ the
soft-axis numerator vanishes for matching large labels by the
choice of $b_\mu$ and symmetrization. The triad estimates of
Subsection~\ref{ls:22} thus give polynomial bounds in $N$ on ordinary
derivatives also for arbitrarily large canceling children.
There is at most one inserted derivative, with other coefficients
on individual entries, sums or smooth secants. Volume in three
variables fits the stated allowance.

Take $B=\ep^{-\beta}\gg N$ and $d=\ep^\gamma\ll B^{-6}$ with
the order of choices of Subsection~\ref{ls:29}. Above $B$ take two large
canceling inputs in $Y$ and one energy, at cost
$C_j C_N M^{5+2-2s}\ep^5$ by \eqref{ls:strong:Y}. Through $B$ pair an exception
against a large protected input, or two regular entries with
gap $\gtrsim d$, by Proposition~\ref{ls:compgain}. The remaining
supremum gives $C_j B^C d^{-C}\ep^{5+\omega}$ including the
rectangular subdivisions.

When all velocities agree to $O(d)$, the labels agree, the
large moduli agree to $O(B^3d)$, and the others are within
$O(d)$ of their compact velocity partners. At least one is
large by the output support. Consider $\sum\mu_i F(k_i)-F(o)$.
\begin{itemize}
\item With three large inputs, equal spatial signs give a gap
$\gtrsim N^{-1}$ by subadditivity. Mixed signs require two
positive and one negative.
\item With two large inputs both are positive. On the plus
branch the phase is up to sign $F(y)-ay+O(N^{-1})$ at a
compact modulus $y$ near $p$, with fixed gap.
\item With one large input it is positive. Two compact signs
alike give a fixed gap on the plus branch by $F(p)-ap>0$.
\end{itemize}
Throughout, a common minus label gives a gap of order $N$.
Make these divisions on fixed enlarged patches before the
$d$ partition. Their gaps hold through small relative enlargements
of the high patches and fixed compact enlargements. On them no
input is soft. A soft pair sum in $b_\mu\theta\nn_{\mu,2} f$
would leave a measured plus singleton and two opposite spatial
signs of comparable moduli, excluded in the divided cases.
Thus these cubic amplitudes are independent of $\xi$. For a
term $-iB_3$ use the coefficient $B_3/(\sum\mu_i F(k_i)-F(o))$
in $H_3$ with smooth cutoffs equal to one on the smaller patches.
Subtracting $H_3$ cancels it by the linear derivative, leaving
phase-gradient and nonlinear terms of degree at least four.
The physical norms of $H_3$ in $L^1,L^2,L^\infty$ are at most
$C_j C_N\ep^3$ by bounded support through $O(N)$ and the trial.
Since $\|Q\|_2\lesssim C_j C_N\ep^2$, the floor in
\eqref{ls:mparent} gives the bound for $Z$.

\subsubsection*{Diagonal coefficients}
Compare first with $\rho_U P(D)w_+$ and
$|d_C(D)w_+|^2P(D)w_+$. On fixed enlargements of the two remaining
configurations replace $\xi$ by $o$ in amplitudes before making
the fine velocity partition. Write the difference as $(\xi-o)$
times a smooth secant. Under the adjoint integral the factor
becomes $\Psi_X$ by spatial integration by parts, giving a soft
field of degree one. In these products the comparison
is needed only where the signs and nearly equal velocities put
$o$ in an enlarged high interval. On the rest apply the separated
bounds to the product before the adjoint.

At $(k,k,-k)$ the collected coefficient divided by $-i$ is
$P(k)G_k$. At $(k,y_0(k),-y_0(k))$ it is
$P(k)12k\mathcal S_0(k)/A(k)$. To verify this for three distinct
tones, the direct cubic gives $12kP(k)h_4/A(k)$. For a nonzero
merger of $l,t$ to $z=l+t$ with remaining input $r$, the two
substitutions into $Q$ contribute after division by $-i$
\[
                -4z\sum_\tau Q_{\tau,+}(z,r)M_{\tau++}(l,t).
\]
Here the first two indices of $Q$ are the input labels.
Its denominator is $-(F(l)+F(t)-\tau F(z))$ and its numerator
$kP(k)M_{+,\tau,+}(z,r)$. Using $M_{\tau\mu\nu}=3\tau h_3/(2A(z))$
for output $z$ gives the coefficient $9kP(k)/A(k)$ on the
corresponding summands of \eqref{ls:scattering} before the $3/4$.
At zero merger the differentiated insertion vanishes by smoothness.
Instead the nonlinear phase derivative contributes
\[
                   2P(k)\sum_\tau b_\tau(k)M_{\tau++}(l,-l),
\]
the same expression with $z/(F(l)+F(t)-\tau F(z))$ replaced
by $1/(v(k)-\tau V)$ since $v(l)=v(k)$. For the repeated
tone divide the full permutation count by two, giving Subsection~\ref{ls:26}.
The two candidate products have the indicated cutoff values by
the plateau choices.

\subsubsection*{Ordinary output orthogonality}
The difference of the remaining cubic amplitudes is now independent
of the external parameter and vanishes on the corresponding
diagonal. On velocity cells of width $d$ as in Subsection~\ref{ls:29} its
rescaled derivatives cost $C_j B^C d$. On the self patch the
ordinary output differs from a positive high modulus by
$O(B^3d)$, by the two positive and one negative signs. On the
mixed patch the compact entries cancel to $O(d)$. Choose one
positive high slot and index by its velocity grid. At each
index the other two cells have boundedly many possibilities.
The high frequency centers for successive velocity cells are
separated by at least $c d$ by boundedness of $v'$. Thus the
ordinary output intervals have overlap at most $CB^3$, with
no inverse power of $d$. Apply Plancherel to the physical sum
before the common adjoint, square summing the chosen high
energies at each time. The other slots use common regular $Y$
bounds by uniform convolution mass of their smooth passes.
This gives $C_j B^C d\,\ep^5$. The overlap is used only on
ordinary physical cubic products.

\subsubsection*{Remaining terms}
A quartic substitution or phase increment has a large input by
the output and soft shifts. Through $B$ pair an exception against
a large input by Proposition~\ref{ls:compgain} and use two trial
suprema. Otherwise use two regular $Y$ norms, an energy and a
supremum. The power is at least six. At degree five one large
$Y$ suffices with one energy and the other suprema. Above $B$
two comparable large inputs in $Y$ suffice against kernel costs
$C_j C_N M^4$. Indeed $H_3$ is supported on a box
of size $O(N)$ and a substitution costs only one derivative by
Subsection~\ref{ls:1}. In the other terms of Subsection~\ref{ls:2} each derivative on
a flux costs $O(M)$ and $Q$ has bounded ordinary derivatives
up to $C_j C_N$ on canceling high pairs. The gauge coefficients
on the soft bands, with the required parameter derivatives,
cost $C_N$. Thus even one full derivative and the square root
of volume in five variables fit this bound. At degree at least six retain
the analytic flux remainder as one $H^{s-1}$ input in the
original operators and take a largest energy.

In these products the correction to $P(D)w_+$ costs
$C_j C_N\ep^2$ in energy against two fourth norms. The compact
equal-time comparison in Subsection~\ref{ls:13} has the same energy error
at fixed mask against one compact and one large regular second
time norm. For the remaining compact synthesis use its fourth
norm on each block. The resulting errors cost $C_j C_N\ep^6$
with the time average outside the spatial $L^2$ norm. All long
product estimates above use physical fields common to the blocks,
with translation majorants independent of their origins.
Summing with denominator $T_*$ and choosing the exponents as
above proves \eqref{ls:twoerr}.
\end{proof}

\subsection{Reconstruction before the velocity partition}\label{ls:31}\label{ls:sec:forcecompare}

We transfer \eqref{ls:forceformula} to the variables of
\eqref{ls:moderate-potentials} on each block. Making this
comparison on the full parents allows us to pay the error
once, before summing over velocity gaps.
The two positive inputs use $S_t$ and $S_{C,t}$ applied to
$\alpha_U$ and $\alpha_C$, with conjugations for the two negative
inputs. In particular $y_1-y_2$ is the literal spectral difference.
The external filter $\theta(D)$ is still applied to the physical
output of this new product. Denote the result by $\mathcal F^i_S$.
No fine spectral subdivision is made in this comparison.

\begin{lemma}[Reconstruction of the matched force]
With the parameter choices above\label{ls:forcecompare} and some $\nu>0$,
\begin{equation}\label{ls:force-reconstruction}
              \av_J\|\mathcal F^i-\mathcal F^i_S\|_1
                       \lesssim C_j C_N\ep^{8+\nu}.
\end{equation}
\end{lemma}
\begin{proof}
First separate the smooth amplitude on the fixed high and compact
parents in Fourier series, inserting fixed or intermediate masks
on the inputs. Its scaled derivative bounds and the cutoffs on
the upper arguments give $C_j N^i$ times a summably decreasing
sequence, even after any fixed polynomial mode losses below.
The difference of compact frequencies itself separates into two
terms involving only bounded-frequency multipliers. The common
outer filter is kept on the products in this argument.

For a separated multiplier $b$ the upper reconstruction
$S_t(b\alpha_U)$ equals its ordinary measured input plus the
projected corrections $-Q,-H_3$ and the equal-time kernel increment
on $Z$. The compact comparison uses just its $Q$ and the
corresponding increment. The increment has the majorant of
Subsection~\ref{ls:13} with one explicit translated soft field. On the upper
parent the same interpolation gives a displacement majorant
$C_j C_N |r|\la r^{-4}$ multiplying that field, by four
integrations on the fixed parent in a rescaled frequency.
The bound is uniform in the block origin. All spectral masks
under consideration lie where the corresponding physical parent
and the adjoint cutoff equal one.

For each error $E$ thus obtained,
\begin{equation}\label{ls:twoerrors}
 \sup_t\|E(t)\|_2\lesssim C_j C_N\ep^2,\qquad
 \left(\av_J\|E(t)\|_2^4\right)^{1/4}+Y_4(E)
                           \lesssim C_j C_N\ep^3 .
\end{equation}
For $Q$, at least one child is regular: a sum of two exceptional
centers cannot lie in the small compact patch around $p$ or the
large output. Take this child in $Y_4$ and the other in energy
or in supremum. At a maximum much larger than the output, both
children are large and their decay pays the quadratic kernel.
For $H_3$ the fixed divided patches contain only regular slots.
For the increment take the regular parent in $Y_4$ and the
explicit soft field in energy or supremum. This also applies
to the corrected parent by the estimates just proved. These
majorants give the estimates across $J$ without summing individual
block translation suprema.

In terms with two or more errors put two errors in the fourth
time norm of their spatial energies in \eqref{ls:twoerrors}, and
the remaining factors in $Y_4$. The power is at least ten:
the two instantaneous energy bounds alone would give only eight.
With just one $H_3$ take four regular fourth norms and two
energies. In an increment acting on $Q$ use the three unaltered
passes and one regular child in fourth norms, and two energies.
An increment on $H_3$ has one more spare. For an increment on
the linear parent take the explicit soft slot against a large
slot by Proposition~\ref{ls:compgain}, two regular fourth norms and
one energy. The time-independent kernel majorant permits that
long estimate with fixed displacements.

For a single $Q$ the three companions are ordinary physical
waves. Restrict first to the output strip of the filter, chosen
inside $|b|<p/10$, using a slightly wider plateau if needed.
At least two inputs are large. With no exceptional slot the
five-input argument of Subsection~\ref{ls:25} gives a velocity gap
$\gtrsim M^{-4}$ at maximum $M$. With an exception take a large
protected slot against it. Up to $B$ use the long product,
two further regular fourth norms and an energy. This gives
$C_j B^C\ep^{9+\omega}$. For $M>B$ the two large canceling
children are regular; three fourth norms including both large
children and two energies suffice. The kernel at most
$C_j C_N M^5$ leaves a gain $B^{-1/2}$ or better against the
two large decays for $s\ge4$. This proves the estimate
after the same hierarchy of choices.
\end{proof}

Only now transfer $\theta(D)$ to the testing primitive by duality.
Divide the force of order $i$ by $N^i$ and the opposite primitive
by $N^{1-i}$. The resulting weight has supremum $O(m^2)$.
Thus \eqref{ls:force-reconstruction} costs at most
$C_j C_N m^2\ep^{8+\nu}$, strictly smaller than $A_N$ after
the parameter reductions. For testing the mass source against
one, the error is likewise strictly smaller than $m^2\delta^6$.

\subsubsection*{Block budgets}
For $R=R_{j+1}$ define
\begin{align*}
 R_I&=1+\frac{\av_I\|\partial_X\rho_U\|_2^2}{\delta^8 N^2 m^2}
       +\frac{\av_I(\|P w_+\|_6^6+\|P^+w_+\|_6^6)}
                     {\delta^8 N^{-4}m^2},\\
 D_I&=\frac{\av_I\|D_{\rm err}\|_2}{m\delta^4},
 & L_I&=1+D_I+R_I^{3/4}.
\end{align*}
Here both averages use $L_0$. We have
\begin{align}
 \sum_I\frac{L_0}{T_*}R_I&\lesssim C_j R,&
 \sum_I\frac{L_0}{T_*}D_I&\lesssim C_j\ep^{\nu'},\nonumber\\
 \sum_I\frac{L_0}{T_*}L_I&\lesssim C_j
       \big(\ell+\ep^{\nu'}+\ell^{1/4}R^{3/4}\big).\label{ls:budgets}
\end{align}
Indeed sum the physical derivative squares before using the
convolution on the two inputs under $m_{j+1}$, then apply
$\mathcal D(f_{j+1})$ with the supremum taken after integration
over $J$. The sum of the separate block suprema would not follow.
The sixth norms use the same plateau, and \eqref{ls:twoerr} and
\eqref{ls:mparent} give the second inequality. The last follows
by weighted H\"older. On each block we will use in particular
\begin{equation}\label{ls:selfbudget}
 \|\partial_X\rho_U\|_{\rm av}\le R_I^{1/2}\delta^4Nm,\qquad
       (\av_I\|Z\|_4^4)^{1/2}\lesssim C_j R_I^{1/4}\delta^2 m/N .
\end{equation}
For the second bound use $\|P w_+\|_4^4\le
\|P w_+\|_2\|P w_+\|_6^3$ followed by time Cauchy. The correction
costs $C_j C_N\ep^2$ in instantaneous spatial fourth norm by
energy and supremum, acceptable after squaring by the floor in
\eqref{ls:mparent}.

\subsection{A separated pair with one evolving upper datum}\label{ls:32}\label{ls:sec:frozen}

All estimates in this subsection use a single block $I$, denominator
$L_0$, and the two syntheses of Subsection~\ref{ls:30}. Write
$U=S_t(u\alpha_U)$ and $g=S_{C,t}(w\alpha_C)$ for spectral passes
$u,w$. A velocity window of width comparable to $r$ corresponds
to frequency width $rN^3$ on the upper band and $r$ near $p$,
since $v'\sim N^{-3}$ and $-v'\sim1$, respectively.
The upper parent has width comparable to $N$, so we use
\begin{equation}\label{ls:velocity-width}
       \delta^2\le r\lesssim 1,\qquad b_r=\min(N,rN^3).
\end{equation}
Take smooth velocity windows of width a fixed small multiple of
$r$. The frequency widths $b_r$ and $r$ refer to the ambient intervals,
including when they run past a parent endpoint. On a capped
scale use the whole upper parent if its velocity excursion is
small enough. Derivatives in the interval coordinates are bounded
with the usual $C_j$ allowance. Modes in these coordinates are
allowed with polynomial losses. Write $\mathcal P_I$ for the
translated product norm with the block denominator.

\begin{lemma}[A product estimate at a fixed velocity gap]\label{ls:onepair}
If the two velocity windows have separation comparable to $d$,
with $r\lesssim d$ and widths small compared to $d$, then
\begin{equation}\label{ls:separated-pair}
               \mathcal P_I(U,g)\lesssim
                   C_j m\delta^3\sqrt{(N+L_I)/d}.
\end{equation}
The compact window may have width up to a small multiple of $d$
independently of $r$.
\end{lemma}

\subsubsection*{The two upper source terms}
Use the pair identity of Subsection~\ref{ls:15} with spectral variables
$x,h$ on the upper and $y,z$ on the compact band. Denote its
density and flux multipliers by $P_U,Q_U$ and $P_C,Q_C$, using
the appropriate phases. The free flux multipliers are
$s_U=d_F(x,h)$ and $s_C=d_F(y,z)$. The nonfree parts of these
four coefficients are fixed soft fields or their nonlinear
fluxes with bounded symbol costs, by taking parameter secants
of $b_\mu$. These bounds hold for all fixed orders of scaled
derivatives. No smallness of the primitive itself is used.
We allow two distinct upper windows with centers within $Cr$
in velocity. For a scalar multiplier $b(x,h)$ write $[b]_U$
for the upper sesquilinear integral, including both masks.
The kernels of \eqref{ls:cellkern} now use the frequency
width $b_r$ of \eqref{ls:velocity-width}.
Indeed the positive derivatives of the phase perturbation
between $X,Y$ in the window coordinate are bounded by
$C\ep b_r |X-Y|$, since $b_r\le N$. In particular
\[
                  |U(X)|\lesssim C_j(K_{b_r}*|Z|)(X).
\]

For either pair $(c,A)=(G,\rho_U),(H^{\rm cross},V_C)$ in
\eqref{ls:twoeq} split $A(Y)=A(X)+(A(Y)-A(X))$ in each adjoint.
The common term in the source is
$A[-i(c(x)-c(h))P_U]_U$. The derivative of the oscillation
in $X$ gives $i(x-h)P_U$. Thus the changes to flux and
source respectively are
\begin{equation}\label{ls:potflux}
                    A[d_c]_U,\qquad A_X[d_c]_U.
\end{equation}
There is also the difference term from each slot. In particular
\eqref{ls:potflux} contains no derivative of $P_U$. For the first
difference term an absolute spatial integral bound, after
separation, is a summable combination of
\begin{equation}\label{ls:commkernel}
 C_j n_c\int |U_2(X)|K_{b_r}(X-Y)
                      |Z(Y)|\,|A(Y)-A(X)|\dd Y\dd X ,
\end{equation}
where $n_c=N^3,N$ respectively and $U_2$ is the companion with
a possible additional mode. To see this expand $P_U$ and
$c/n_c$ in the original coordinates without differentiating
the exponential. Bound the first-slot integral in its spectral
parameter by the equal-time kernel. The other slot remains
synthesized. The second difference has the exchanged estimate.

For the self potential integrate $\partial_X\rho_U$ on the
segment, keeping the displacement and segment parameter fixed
in H\"older's inequality. By \eqref{ls:selfbudget} the averaged
first norm for the two differences and the added self source
is at most
\begin{align}
 C_j(N^3/b_r+N^2)\|\partial_X\rho_U\|_{\rm av}
                         (\av_I\|Z\|_4^4)^{1/2}
 &\lesssim C_j m^2\delta^4 R_I^{3/4}
                   (\delta^2/r+N^2\delta^2). \label{ls:commself}
\end{align}
Here $d_G$ costs $O(N^2)$ and the kernel first moment costs
$O(1/b_r)$. The final parenthesis sums over dyadic $r$ with
a uniform bound. For now leave the cross term unsubtracted.
Its averaged first norm is bounded by $C_j N m^2\delta^4$,
by the two upper energies and $Y_2(S_{C,t}(d_C\alpha_C))
\lesssim\delta^2$. The remainder $D_{\rm err}$ contributes
at most $C_j m^2\delta^4 D_I$ by equal-time boundedness.

\subsubsection*{Replacing the flux coefficients}
Test the upper law against the compact primitive as in Subsection~\ref{ls:15},
allowing any fixed translation of the entire compact law.
Upon replacing the multiplier $Q_U P_C-P_U Q_C$ by $s_U-s_C$
and removing the additional fluxes in \eqref{ls:potflux}, the
error on a single cell is bounded by
\begin{equation}\label{ls:fluxreplace}
 C_j C_N\ep^4 (m+m^2)\, B_1 B_2 .
\end{equation}
Here $B_i$ bounds the compact testing fourth time norm, including
the modes used in expanding the coefficients. For free compact
data $c_i$ on the two windows take $B_i=C\delta\|c_i\|_2$
by Subsection~\ref{ls:13}. For evolving data at a fixed scale the $B_i$
on either side sum in squares to $O(\delta^4)$ for bounded
incidence. This last assertion can be applied mode by mode
before summing their rapidly decreasing coefficients.

Indeed a linear soft field paired with the upper has translated
norm at most $C_j C_N\ep^4$. Use the common kernel on $Z$ and
Proposition~\ref{ls:transverse} on the linear part. In converting
the upper from $W$ to $w$, pair one quadratic child against the
soft field by \eqref{ls:prod} for a large child or the regular
supremum and soft energy for a bounded regular child. At least
one child is large. The other child uses the trial supremum.
The cubic tail has energy $O(\ep^3)$ against a soft supremum.
For $Q$ use a regular child in $Y_2$ against one energy and
the same soft supremum. The cubic correction has sufficient
instantaneous energy. A nonlinear soft flux against the linear
upper admits the same bound by pairing one child against the
upper by \eqref{ls:prod} and using a trial supremum on another.
At large child brackets use the summable regular $Y_2$ bounds
against upper energy. Analytic tails of degree at least three
need only the trial suprema. These arguments permit arbitrary
fixed kernel displacements. Take the companion upper in energy
and the two testing fourth norms. A second nonfree coefficient
uses its supremum. For the additional fluxes take two upper
energies and two further fourth norms from the potential,
at cost $C_j C_N\ep^4$ for that pair. This proves
\eqref{ls:fluxreplace}. In particular its coefficient satisfies
\[
 C_j C_N\ep^4(m+m^2)\lesssim C_j \ep^{\nu'}m^2\delta^2
\]
by the floor and the parameter choices. We may pay a logarithmic
number of scales with this margin.

\begin{proof}[Proof of Lemma~\ref{ls:onepair}]
Let $g^c=S_{C,t}(wc)$ with $c$ independent of time, $A=\|c\|_2$.
Repeat the upper window on both upper slots and the compact
window on both compact slots. The compact source vanishes.
Use the multiplier $d/(s_U-s_C)$ in the half-line identity
by smooth separation. Its rescaled derivatives are bounded
since the intervals are separated and variations of the free
secants, with derivatives, are $O(d)$ on the rectangles.
Each Fourier mode gives a law with modulated spectral masks.
The main integral after the replacement is exactly $d$ times
the squared product integral.

On any subinterval $I'\subset I$ the endpoints cost
$C_j m^2 A^2/L_0$. The upper sources estimated above multiply
a compact primitive bounded by $C A^2$ and can use the whole
block positive bounds. With \eqref{ls:fluxreplace} this gives
\begin{equation}\label{ls:freeone}
 d\int_{I'}\|U\,\tau_z g^c\|_2^2\frac{\dd t}{L_0}
       \lesssim C_j (N+L_I)m^2\delta^4 A^2 .
\end{equation}
Use \eqref{ls:steps} for the testing compact datum only. The
right children at a fixed level are disjoint. Apply
\eqref{ls:freeone} on them, sum the squared data norms of the
left increments, and take the square root before summing
levels. This costs $C\delta\sum_{n\ge0}2^{-n/4}$ in place of
$A$, together with $O(\delta)$ for the initial term.
Convergence follows also at each time in compact spectral
energy and hence in the physical supremum. The upper datum,
its potentials and all phases were unchanged throughout.
\end{proof}

\subsection{Summing repeated pairs over all separations}\label{ls:33}\label{ls:sec:repeated}

At gap $d\sim r$ the factor $d^{-1/2}$ in
\eqref{ls:separated-pair} disappears on squaring and multiplying
by $r$. A separate bound at every scale would still cost the
number of dyadic scales. We sum the squared products before
estimating the common compact datum.

Use dyadic $r\gtrsim\delta^2$ up to a fixed constant.
At each $r$ take pairs of windows as in Lemma~\ref{ls:onepair},
with gap comparable to $r$ on enlargements, and bounded overlap
on each side counting repetitions at this scale. Denote the
resulting waves by $U_{ri},g_{ri}$. They have the same parents
within each band. In particular one compact datum suffices for
the entire family. Upper masks need not be restrictions of a
single symbol.

\begin{proposition}[Square summation over the velocity gaps]\label{ls:repeated}
For arbitrary fixed spatial shifts $z_{ri}$,
\begin{equation}\label{ls:repsq}
  \sum_{r,i}r\int_I\|U_{ri}\,\tau_{z_{ri}}g_{ri}\|_2^2
             \frac{\dd t}{L_0}
       \lesssim C_j L_I m^2\delta^6 .
\end{equation}
One may also take the separate translation suprema on the left.
\end{proposition}

\subsubsection*{A summable bound for the cross differences}
We first bound \eqref{ls:commkernel} for the compact potential
on a single upper pair at scale $r$, including distinct windows
as in Subsection~\ref{ls:32}. In units of $C_j m^2\delta^4$ the bounds for
the averaged first norms will have sum over $r$ at most
$C(1+\sqrt{L_I})$, uniformly in the pair at each scale.

Set $\vartheta=(\delta/\sqrt r)^{1/2}$ and
$q_*=\vartheta r\ge\delta^2$, taking the bottom at $\delta^2$
up to fixed factors. Split only the synthesized companion
$U_2$ on a velocity grid of mesh a small multiple of $q_*$.
There are $O(\vartheta^{-1})$ intersecting cells. The original
mask retains its scaled bounds on the finer intervals.
Keep the original width $b_r$ in the adjoint kernel.

For each center $\nu$ cut the compact potential wave to velocities
within $C_0q_*$ of $\nu$ with a smooth cutoff, $C_0$ large.
Telescope its squared modulus outwards using differences of
squared moduli at successive dyadic radii up to the whole parent.
On the innermost piece integrate the derivative along the
displacement segment. The factor $i(y-z)P_C$ costs $O(q_*)$
in separated coefficients, since the two compact phases are
the same and the compact velocity map has nonzero derivative.
The two compact fourth norms sum in products over centers
to $O(\delta^4)$ by bounded overlap and Lemma~\ref{ls:profile}.
Use the two upper energies for each center. The kernel first
moment gives relative cost $O(Nq_*/b_r)\lesssim\vartheta$
since $r$ is bounded.

For each outer difference at radius $d\gtrsim q_*$ one compact
factor has gap comparable to $d$ from the companion cell.
Indeed expand the difference with one difference mask, subdividing
that slot a bounded number of times for the relative widths in
Lemma~\ref{ls:onepair}. Use this lemma at mesh $q_*$ for the separated
pair and energy times $Y_2$ for the other pair, at cost
$C_jm\delta^2$ for the latter. Choose between the two values of
the potential and its segment derivative, which now costs $O(d)$.
All displacements and segment parameters are fixed before
taking norms. Summing by the number of centers bounds the
outer cost by a constant times
\begin{equation}\label{ls:farcomm}
 \vartheta^{-1}N\delta\sqrt{N+L_I}
             \sum_{d\gtrsim q_*} d^{-1/2}\min(1,d/b_r).
\end{equation}
The sum is $O(1/\sqrt{b_r})$, and $O(1/b_r)$ if $b_r\ge1$
since the radii are bounded. For $b_r=rN^3$ this gives
$O((1+\sqrt{L_I})\vartheta)$, since
$\vartheta^{-1}\delta/\sqrt r=\vartheta$.
For $b_r=N$ it gives $O(\sqrt{N+L_I}\,\delta^{1/2}r^{1/4})$.
Both bounds sum in $r$ with cost $O(1+\sqrt{L_I})$ since
$\delta N\lesssim1$. This proves the difference estimate.
The new cross source in \eqref{ls:potflux}
has $d_c$ of order one and a common scalar with
\begin{equation}\label{ls:crossscalar}
                     \av_I\|\partial_X V_C\|_\infty\lesssim\delta^4
\end{equation}
by the two compact fourth norms and the same phase derivative.
We sum this term by restricted spectral energies instead.

\begin{proof}[Proof of Proposition~\ref{ls:repeated}]
Use the frozen compact datum $c$ of Subsection~\ref{ls:32} on an arbitrary
$I'\subset I$, now subtracting both potentials. We claim that
the left side with this replacement and time restriction is at
most $C_j L_I m^2\delta^4\|c\|_2^2$. For the two difference
terms and the self derivative use the per-cell estimates above
and \eqref{ls:commself}. They multiply the squared compact data
norm on the corresponding interval. Sum these squares at each
$r$, then the summable costs in $r$. The flux replacements use
\eqref{ls:fluxreplace} and the same compact sum, with a spare power.

For endpoints, $D_{\rm err}$ and \eqref{ls:crossscalar} argue at
the actual time of evaluation. For any spectral upper input $f$
we have
\[
 \sum_{r,i}\|\mathbf1_{U,ri}f\|_2^2
             \|\mathbf1_{C,ri}c\|_2^2\lesssim\|f\|_2^2\|c\|_2^2 ,
\]
where the indicators refer to the enlarged intervals. A pair
of spectral points fixes $r$ up to bounded factors and has
bounded multiplicity at that scale. Cauchy gives the product
bound for two different upper inputs, also after the mode
expansions of the inverse gap and density. Apply this to two
copies of $\alpha_U$, or one copy and $D_{\rm err}$, before
integrating in time. The endpoint denominator is still $L_0$.
The claimed bound follows from \eqref{ls:crossscalar} and the
definition of $D_I$. All costs are uniform in the shifts since
the translated compact primitive has unchanged supremum.

Finally perform the transfer of \eqref{ls:steps} in the direct
sum of the weighted product spaces. Disjoint right children at
each level again give a sum of squared increment norms. This
proves \eqref{ls:repsq}. Independent shifts can approach their
separate suprema on any finite subcollection, proving the
last assertion.
\end{proof}

\subsection{The signed force and the smaller triple}\label{ls:34}\label{ls:sec:signed}

Test the synthesized force after the filter transfer against
a smooth bounded weight $B(t,X)$. The applications are $B=1$
and the translated normalized primitive in Subsection~\ref{ls:31}. Write
$M_B=\sup_{I,X}|B|$. In this subsection the force is divided
by $N^i$. The coefficient of its four spectral slots is
$i_{\rm im} e\,\mathfrak a$, $e=y-z$, with $\mathfrak a$ smooth on the two parent
rectangles and scaled bounds $C_j$. A finite permutation sum
is understood. We claim that on $I$ the cost in absolute value
of the \emph{signed integral} is
\begin{equation}\label{ls:signedclaim}
 C_j M_B L_I m^2\delta^6
\end{equation}
apart from the terms explicitly differentiating $B$ below.

\subsubsection*{Partition before the identity}
Use cells of four-velocity diameter comparable to $r$ with
windows as in Subsection~\ref{ls:33}. A smooth dyadic partition is obtained
from the sum of squared pairwise differences, followed by a
grid of sufficiently small fixed relative mesh in velocity.
Each window has bounded incidence in the tuples at its scale.
All scaled derivatives of these cutoffs are bounded, including
on the cap where the variation and positive scaled derivatives
of $v$ on the upper are $O(N^{-2})$. At the bottom of diameter
$O(\delta^2)$ the coefficient gains $\delta^2$ including in
its scaled seminorms. Use two upper energies and the two
compact fourth norms summed by Lemma~\ref{ls:profile}. This gives
\eqref{ls:signedclaim}. When two disjoint cross pairs have gaps
comparable to $r$, expand $e\mathfrak a/r$ in smooth modes and apply
Cauchy over cells, space and time with \eqref{ls:repsq} on each
pair. This too gives \eqref{ls:signedclaim}.

We specify one modification to the partition for an isolated
compact slot. First take the pieces
\begin{equation}\label{ls:evenann}
 \chi_0((y-z)/r)
   \lambda((v(x)-v(z))/r)\lambda((v(h)-v(z))/r)
\end{equation}
and their exchanges $y\leftrightarrow z$. Here $\chi_0$ is an
even smooth dyadic partition function on $1/2<|u|<2$,
$\lambda$ is one near zero and supported on a sufficiently
small fixed neighborhood of zero. Start at $r\sim\delta^2$
and cover all relevant larger differences. Choose the
neighborhood so small that the two orientations have disjoint
supports, by the compact curvature. These pieces have
$|s_U-s_C|\gtrsim r$ by the convex weights in Subsection~\ref{ls:15}.
Apply the ordinary partition to the remainder. Except for
bounded multiples of the bottom scale, whenever the compact
slot $y$ is differentiated on that remainder, at least one
upper is separated from $z$ by a fixed fraction of the diameter.
Indeed otherwise the two upper velocities lie very close to
$v(z)$, the diameter is comparable to $|y-z|$, and the sum
in \eqref{ls:evenann} equals one. The exchanged assertion also
holds. Make the grid mesh small enough for the gaps to persist.
Smooth subdivisions of \eqref{ls:evenann} into cells can always
be recombined. In particular no small asymmetric cutoff on $y$
will be kept when using its odd kernel.

On the remaining cells where the two disjoint gaps are
unavailable, one slot is isolated and the other three are
close by the argument of Subsection~\ref{ls:15}. Thus the free secant
gap is comparable to $r$. Apply the signed identity also on
\eqref{ls:evenann}. Denote the full cell multiplier, with all
masks, by
\[
             i_{\rm im}e\,\mathfrak a_r/(s_U-s_C).
\]
Apply this by separation in the four spectral slots of the
two laws. Keep $e$ available for exact recombination.
Write $E_U,J_U,T_U$ for the density, flux and source of the
upper pair including both subtractions of Subsection~\ref{ls:32}, and
$E_C,J_C,T_C$ for the compact pair, now with the evolving
datum. Let $\mathcal I$ denote the left spatial primitive.
The free flux difference supplies the factor $s_U-s_C$.
The spatial primitive accounts for $i_{\rm im}e$. Indeed,
\begin{equation}\label{ls:weighted-pair-identity}
\begin{aligned}
 \partial_t\int B E_U\mathcal I E_C\dd X
   ={}&\int B(J_U E_C-E_U J_C)\dd X\\
      &+\int B(T_U\mathcal I E_C+E_U\mathcal I T_C)\dd X\\
      &+\int (B_t E_U+B_X J_U)\mathcal I E_C\dd X .
\end{aligned}
\end{equation}
The multiplier above acts on every term. This follows by
integration by parts for the separated factors and summation.
One may truncate in space first, since fluxes and densities
are integrable with bounded opposite primitives. Replacing the
first line by its free term gives the desired force on the
cell with errors bounded by \eqref{ls:fluxreplace} times $M_B$.
The last line of \eqref{ls:weighted-pair-identity} vanishes
for $B=1$. For the translated primitive it is estimated in
Subsections~\ref{ls:36}--\ref{ls:37}.

In either compact primitive the multiplier $i_{\rm im}e$
cancels the spatial integration since the derivative of the oscillation
is $i_{\rm im}eP_C$ times that oscillation. Thus after cancellation
the compact factor uses the ordinary wave pair, or the pair with
one profile derivative, times the remaining coefficient
$\mathfrak a_r/(s_U-s_C)$. This is valid across $e=0$. For smooth data
the integrated expression vanishes at the left endpoint at
infinity by nonstationary phase, since at fixed time the
parameter derivatives of $\Psi$ grow at most as
$O_t(1+\sqrt{|X|})$ by spatial Cauchy. General compact spectral
data follow by $L^2$ approximation and uniform bounds for
the primitives. In particular on two windows of lengths
$l_1,l_2$ the resulting supremum costs at most
$C_j\sqrt{l_1l_2}/r$ times the two restricted spectral norms.
This bound follows directly from spectral Cauchy after
separation of the remaining multiplier.

\subsubsection*{Endpoint and upper source sums}
For \eqref{ls:commself} and the cross differences use the estimates
on the original cells, multiplying by the compact primitive.
Its supremum summed over cells at a fixed $r$ is $O(C_j\delta^2)$
even taking individual time suprema, by the preceding bound and
Lemma~\ref{ls:profile}. This gives \eqref{ls:signedclaim}. Do not
subdivide the upper kernels in these terms.

At the endpoints, in the $D_{\rm err}$ term and in the common
cross derivative term, use restricted spectral energies at each
time. We explain the summation for any four such inputs.
Where two disjoint large gaps occur, the product of the four
restricted norms sums to at most a constant times the product
of the full norms, by the same two-pair Cauchy argument as in
Subsection~\ref{ls:33}. Else, after differentiation of the identity,
partition the three close velocities at their own diameter
$d\lesssim r$ down to a bottom $d\sim\delta^2$. Use windows
at scale $d$ on the triple, keeping the isolated slot at scale
$r$. The four-variable cutoffs have bounded derivatives in these
coordinates, and the divided multiplier after cancellation
costs $C_j/r$. The two compact lengths are $O(r),O(d)$ if a
compact slot is isolated and both $O(d)$ if an upper is
isolated. Consequently the primitive gains at least
$\sqrt{d/r}$ in either case.

For a fixed dyadic ratio $d/r$, one cross pair in the triple
has gap comparable to $d$ and the complementary cross pair has
gap comparable to $r$. At the bottom use any cross pair of the
triple. In each pair the two spectral points determine the two
scales up to bounded multiplicity, since $d/r$ is fixed and
the bottom is a single scale. At least one fine point in each
pair fixes the location of the triple to $O(d)$, and the
isolated slot has boundedly many possible coarse cells.
Cauchy on the two pairs therefore applies with uniform cost.
Summing $\sqrt{d/r}$ over the ratios proves the product bound.
No inverse Jacobian for the upper velocity map enters this
count. Taking the two upper inputs to be $\alpha_U$ or one
$\alpha_U$ and one $D_{\rm err}$, we now divide endpoints by
$L_0$ and integrate the source estimates with
\eqref{ls:crossscalar} and $D_I$. Their sum satisfies
\eqref{ls:signedclaim}.

\subsubsection*{Compact differentiation away from the isolated slot}
Consider a derivative on $y$. Write $Z_C$ for the compact
physical parent in \eqref{ls:adjoint} and $G_*(t,Y)$ for the
starred bound on its source. By \eqref{ls:synbase},
\[
 \|\dot\alpha_C(t)\|_\infty\lesssim\|G_*(t)\|_1,\qquad
            [\|G_*\|_1]_2\lesssim\delta^4,\qquad
                 Y_2(Z_C)\lesssim\delta^2.
\]
The differentiated interval has length $O(r)$, absorbing the
inverse $r$ in the primitive. When $z$ separates from one
upper at scale $r$, use \eqref{ls:repsq} on that pair and sum
the other upper energies in squares at the actual time.
Thus at this scale the cost, omitting $C_j M_B$, is
\[
          \delta^4\cdot m\cdot\sqrt{L_I}m\delta^3/\sqrt r
             =\sqrt{L_I}m^2\delta^6(\delta/\sqrt r).
\]
This sums from the bottom. At bounded multiples of the bottom
where no such gap is available, bound the remaining compact
wave by $C K_r*|Z_C|$ and sum the upper energy products at
each time. This costs $C_j M_B m^2\delta^6$ per scale, a bound
also valid on any single scale without a gap. For the exchanged
piece of \eqref{ls:evenann} the remaining slot is separated.
We treat the derivative on the isolated slot of \eqref{ls:evenann}
next. Complex conjugation gives the other orientation.

\subsection{The odd kernel of the isolated compact derivative}\label{ls:35}
\label{ls:sec:odd}

When the derivative falls on the isolated compact slot, a bound
uniform in the scale $r$ need not be summable. We use the odd
part of the inverse gap before taking absolute values.
Keep the even annulus of \eqref{ls:evenann}. With $u=y-z$,
\[
     s_U-s_C=-\tfrac12 F''(z)u+(s_U-v(z))+O(u^2).
\]
In the inverse gap replace $s_U$ first by $v(z)$ and then the
inverse by $-2/(F''(z)u)$. The second change costs $O(1)$
instead of $O(1/r)$ with scaled derivatives. Thus the last
single-scale argument of Subsection~\ref{ls:34} gives a summable extra $r$.
For the first change subdivide the triple $x,h,z$ at diameter
$d$ as there. The relative cost is $O(d/r)$ since $s_U-v(z)$
has size $O(d)$ with derivatives in the new coordinates.
Here $y$ still has width $O(r)$ and its integral still absorbs
the inverse $r$. At fixed $d,r$ there are boundedly many
choices for that coarse interval per fine triple. A remaining
cross pair has gap comparable to $d$ above the bottom. The
preceding compact derivative argument thus applies with total
relative cost bounded by
\[
             \sum_{d\gtrsim\delta^2}
                   \frac{\delta}{\sqrt d}\sum_{r\gtrsim d}d/r
                           \lesssim 1 ,
\]
using the elementary estimate at the bottom. This uses only
the separated pair estimate at one scale at a time.

Return to the original triple at scale $r$ for the leading term.
Insert the full compact adjoint source of \eqref{ls:adjoint}
with integration variable $Y$. Localize $z$ to length $O(r)$
about $z_i$ and the two upper slots to widths comparable to
$b_r$ with bounded incidence. Freeze the smooth amplitude of
the differentiated slot at $z_i$, including its fixed masks,
plateaux and source, leaving the phase and $\chi_0(u/r)/u$
unchanged. The error has a factor $C_j rG_*(t,Y)$ by one
parameter derivative. For clarity, separate all fixed smooth
coefficients first on the parent rectangles. For the error
one may then expand the annular multiplier, with its factor
$1/r$ extracted, on the $y,z$ cells, and use the absolute
$y$ integral of length $O(r)$ against this error. The remaining
$z$ wave is at $X$ and bounded by $C\|Z_C\|_\infty$ by
\eqref{ls:cellkern}. The upper energies sum at fixed time, so
the error is summable as above. Extend the compact phase
smoothly a fixed distance beyond the masks. Finitely many
large annuli that would leave this extension can use the
single-scale estimate. No mask at scale $r$ in $y$ remains
in the leading integral.

Write $\varphi$ for the compact phase. The remaining $u$
kernel is
\begin{equation}\label{ls:odd-kernel}
 B_r(X,Y,z)=\int \chi_0(u/r)
    e^{i(\varphi(X,z+u)-\varphi(Y,z+u)-\varphi(X,z)+\varphi(Y,z))}
                                                    \frac{\dd u}{u}.
\end{equation}
For every fixed $k$, \eqref{ls:odd-kernel} satisfies
\begin{equation}\label{ls:oddw}
 |\partial_z^k B_r(X,Y,z)|\lesssim_k w(r|X-Y|),\qquad
 w(t)=\min(t,t^{-3}),\quad w(0)=0.
\end{equation}
Indeed the temporal dispersive terms cancel. For small argument
subtract one from the exponential by oddness. The phase and
each fixed parameter derivative are $O_k(r|X-Y|)$ by integration
of the mixed derivative. For large argument the phase derivative
in $u/r$ has magnitude at least $c r|X-Y|$, and higher derivatives
cost at most $C_k r|X-Y|$. After the $z$ derivatives integrate by
parts $k+3$ times. The residual oscillation on the conjugated
$z$ slot is $e^{-i\varphi(Y,z)}$. In particular this wave
evaluates at $Y$.

Expand the remaining coefficients in cell coordinates, keeping
the factor $w$ in \eqref{ls:oddw}. The expansion has arbitrarily
summable mode bounds uniform in $X,Y$ since the frozen source
is bounded separately by $G_*(t,Y)$. At each time we must bound,
up to $C_j M_B$ and summable modes,
\begin{equation}\label{ls:oddint}
 \int G_*(t,Y)\sum_r\int w(r|X-Y|)
    \sum_i |U_{ri}(X)\widetilde U_{ri}(X) g_{ri}(Y)|\dd X\dd Y .
\end{equation}

\subsubsection*{A local square bound}
On either parent let $T_i=S_t m_i S_t^*$ at fixed time using
the synthesis on that parent, and take bounded-overlap smooth
windows of common frequency width comparable to $b$. The parent
size is $B_0=N$ or $1$, $b\lesssim B_0$. For fixed $k$,
\begin{equation}\label{ls:localsq}
 \left(\sum_i |T_i f(X)|^2\right)^{1/2}
       \lesssim_k \sqrt b\,\|(1+b|X-\cdot|)^{-k} f\|_2.
\end{equation}
Near $X$, within $1/b$, use spectral Cauchy on each window,
bounded overlap and the equal-time adjoint bound. On an annulus
$|X-D|\sim2^l/b$, $l\ge0$, integrate by parts $M$ times in
the kernel parameter. The quotient of the parameter derivative
of the phase difference by $X-D$ is close to one with bounded
derivatives in the parent coordinate. After extracting
$(b(X-D))^{-M}$, the terms have differentiated masks with
bounded scaled derivatives and coefficients smooth on the full
parent. Indeed every $b\partial_\xi$ on a parent coefficient
costs $O(b/B_0)$. Expand only the latter coefficients in Fourier
series on the parent. If a derivative hits the parent cutoff
$\Pi^2$, include the differentiated cutoff in the amplitude
and use an adjoint with a wider smooth cutoff equal to one on
$\operatorname{supp}\Pi$. The phase estimates hold on this
fixed enlargement. No division by a cutoff is needed.
The mode coefficients depend on $X,D$
but are common to the windows. For fixed $X$ absorb these and
the distance factor into $f(D)$ before applying the same adjoint
bound, at cost $C_M2^{-lM}$ times the summable mode weights.
Sum with $M>k+1$. This proves \eqref{ls:localsq} and permits
normalized mask modes with polynomial costs.

\subsubsection*{One estimate through the cap}
For fixed $Y$ and any widths $b=b_r\gtrsim r$ as above,
\begin{equation}\label{ls:oddsum}
 \sum_r\left\| w(r|X-Y|)^{1/2}
         (T_{ri} f(X))_i\right\|_{L_X^2\ell_i^4}^2
                       \lesssim \|f\|_2^2 .
\end{equation}
To see this split $f$ into $f_l$ on $l\le|D-Y|<2l$, $l$
dyadic. When $rl\le1$, \eqref{ls:localsq} integrated in $X$
gives a weighted $L^2_X\ell^2$ norm bound
$C(rl+r/b)^{1/2}\|f_l\|_2$, using $w\le r(|X-D|+2l)$.
The individual kernel bound gives an $L^2_X\ell^\infty$
bound $C\min(1,\sqrt{bl})\|f_l\|_2$ by Young's inequality.
Interpolating gives $C(rl)^{1/4}\|f_l\|_2$, by considering
$bl\le1$ and $bl\ge1$. If $rl>1$, on $|X-Y|\ge l/2$ the
weight gives $C(rl)^{-3/2}$ in norm. Else $|X-D|\ge l/2$
and \eqref{ls:localsq} gives the same gain because $bl\gtrsim rl$.
The sequence of bounds in $\log_2(rl)$ is summable.
Discrete Young and orthogonality of the $f_l$ prove
\eqref{ls:oddsum}. The argument needs no fixed ratio $b_r/r$.

Apply H\"older in the cell index in \eqref{ls:oddint} with exponents
$4,4,2$. The compact square function at $Y$ is bounded by
$C\|Z_C\|_\infty$ by \eqref{ls:localsq}. For the upper pair use
Cauchy in $X,r$ and \eqref{ls:oddsum} on the same physical parent
$Z$ at all scales. The bound is
$C_j m^2\|G_*(t)\|_1\|Z_C(t)\|_\infty$. Its average costs
$C_jm^2\delta^6$ by \eqref{ls:synbase}. This completes
\eqref{ls:signedclaim} apart from the last line of \eqref{ls:weighted-pair-identity}. In particular the unweighted synthesized force is
already controlled on each block.

\subsection{Two products for differentiating the exterior weight}\label{ls:36}
\label{ls:sec:twoproducts}

To differentiate $B$ in \eqref{ls:weighted-pair-identity} we
must compare the flux of a synthesized pair with that of a
physical pair. On the upper parent the secant varies at rate
$O(N^{-3})$. We will use this factor on the difference of
two frequencies in a mixed product.
Return to the whole interval $J$ with denominator $T_*$ and
$R=R_{j+1}$. In this subsection write $h$ for a raw measured
positive pass of $w_+$, with a smooth multiplier on the
support of $m_j$ including that mask. Allow fixed modes on the
full parent. Take a synthesized upper wave $U$ on any cell of
scale $r$ as in \eqref{ls:velocity-width}, assembled with the block phases.
Write $U^{[x]}$ for insertion of the frequency in the synthesis
integral. For $1\le p<\infty$ put
$\|f\|_{p,2}=(\av_J\|f(t)\|_2^p)^{1/p}$. We claim
\begin{align}
 \|U\bar h\|_{4,2}
       &\lesssim C_j R^{1/4}\delta^2m/N,\label{ls:mixedfour}\\
 N^{-3}\|U^{[x]}\bar h-U\overline{Dh}\|_{2,2}
       &\lesssim C_j R^{1/2}\delta^4m/N^2 .\label{ls:mixedder}
\end{align}
Any fixed translations of the two factors are allowed, identical
on the two occurrences of each factor. At fixed $r$ each
spatial norm on the left admits a common time majorant over the
cells with the indicated time bound. All estimates allow a
polynomial cost in the mode indices.

For any linear pass $f$ within the plateau of the next mask,
with kernel cost $C_j$, we have
\[
 (\av_J\|f\|_4^8)^{1/4}
 \le\sup_J\|f\|_2^{1/2}(\av_J\|f\|_6^6)^{1/4}
 \lesssim C_j R^{1/4}\delta^2m/N .
\]
The bound also holds for $Z$, since $Q,H_3$ have instantaneous
second and supremum norms $O(C_j C_N\ep^2)$ and
$C_j C_N\ep^4$ fits the right side by \eqref{ls:mparent}.
Young's inequality with the common kernel $K_{b_r}$ and
H\"older give \eqref{ls:mixedfour}. We can use raw passes in
both slots.

In the adjoint at $Y$, integration by parts replaces $x$ by
$D$ on $Z$ plus multiplication by $\Psi_Y(Y,x)$. Indeed
$i\partial_Y e^{-i\varphi(Y,x)}=(x-\Psi_Y)e^{-i\varphi(Y,x)}$.
The phase term contributes $O(C_j C_N\ep^{5+\omega})$ before
normalization by pairing the explicit soft input against $h$
by Proposition~\ref{ls:compgain} and using the supremum of $Z$.
Here and below a kernel depending on the phase is bounded at
equal times before applying the long product to the physical
fields. The majorant is independent of the current block.
For the linear part of $Z$ the difference at a fixed kernel
displacement is precisely $D$ on a translated raw product.
Applying the two broad masks to $f_{j+1}$ and integrating
their translations gives a bound $C_j\mathcal D(f_{j+1})$
before normalization. The two derivative placements stay
together under every kernel. For $H_3$ all three inputs are
regular. Use $h$ and one input in fourth time norms, one energy
and one trial supremum. The cost $C_j C_N\ep^6$ suffices
including the output derivative.

\subsubsection*{The quadratic correction at a compact shift}
Write $k,l$ for its children and $k'$ for the frequency of
$h$. Its output $k+l$ has modulus comparable to $N$. Choose
$B_0=\ep^{-\beta}$ with a sufficiently small fixed $\beta$
and $\kappa_0$ much smaller. For maximum $M>B_0$ the two
children are comparable and large. Take their two fourth
norms and $h$ in energy. The quadratic kernel costs at most
$C_j C_N M^5$ including the output derivative, so the bound is
$C_j C_N B_0^{-1/2}\ep^5$ or better. Through $B_0$, at velocity
diameter $\gtrsim B_0^{-5}$, use a separated pair containing
a large entry and the remaining supremum. A possible exceptional
child is paired with a large entry. The fixed physical fields
permit Proposition~\ref{ls:compgain} with total cost
$C_j B_0^C\ep^{5+\omega}$ after subdivision.

At smaller diameter the labels are plus and a large child has
modulus within $O(N^3 B_0^{-5})$ of $k'$, by the high curvature
and the velocity of $k'$. Both children cannot be large, since
their sum would be near zero or twice the carrier in modulus.
Thus, up to exchange, $k$ is positive near $k'$ and $l$ lies
near one of $\pm p$. Before making the small-gap subdivision
take smooth cutoffs to this configuration with $k$ inside the
plateau of $m_{j+1}$, equal to one through an intermediate
enlargement of the measurement. This covers the small diameter
since $N^3 B_0^{-5}\ll 2^{-j}N$. On the omitted portion in
this chart the velocity gap is at least $c2^{-j}N^{-2}$
or the earlier separated estimates apply. Use the cutoffs on
the retained chart without a fine partition.

Here $Q$ has kernel mass $C_j N$ by the fixed nonzero limiting
divisor at the compact shift, the absence of soft subtractions
and smoothness in $k/N,l$. Split $k+l-k'=(k-k')+l$.
The first part has the linear derivative bound times
$C_j N\ep$ by the spare supremum. For the second part take
\eqref{ls:mixedfour} on the $k,k'$ pair and use
Proposition~\ref{ls:datareg} on the compact child, summed on
blocks with total weight at most two. After normalization
this costs
\[
       C_j N^{-2}\delta^2 R^{1/4}\delta^2m/N
                 \lesssim C_j R^{1/2}\delta^4m/N^2 .
\]
The strict errors above fit by the floor. For the common
time majorant take the spatial $L^2$ norm of the combined
physical difference at fixed displacement, then integrate
against the common positive kernel. Fourier series acting on
$h$ use its full parent, independently of the velocity cell.
All physical multipliers in the proof are fixed across blocks.
Minkowski and the uniform translated bounds therefore prove
the majorant assertion as well as \eqref{ls:mixedder}.

\subsection{The exterior derivative and the moderate increment}\label{ls:37}
\label{ls:sec:moderateresult}

Take $B$ to be either primitive of the translated density
$e^{1-i}/N^{1-i}$, filtered by $\theta$ as in Subsection~\ref{ls:31}.
It has $M_B\lesssim C_jm^2$. With a common sign depending on
the primitive, $B_X$ gives the filtered density and $B_t$ the
negative filtered flux plus the corresponding source primitive
with its proper orientation. We estimate the last line of the
identity \eqref{ls:weighted-pair-identity}, still in normalized units.

On each signed cell the compact primitive after cancellation
is bounded by $A_{rc}(t)$, a summable combination of products
of compact suprema divided by $r$. At each scale and on each
block,
\begin{align}
 \sum_c\sup_I A_{rc}&\lesssim C_j\delta^2,&
 \sum_c [A_{rc}]_{4,I}
     &\lesssim C_j\delta^2(\delta^2/r)^{1/2}. \label{ls:compactprimitive}
\end{align}
The first estimate uses spectral Cauchy on intervals of lengths
$O(r)$ and Lemma~\ref{ls:profile}. The sum of second time norms is
bounded by $C_j\delta^4/r$ by the two individual fourth norms
of that lemma. Interpolation gives the second estimate.
The subscript $I$ uses denominator $L_0$. It follows in particular
that the sum at the actual time has the second bound in fourth
norm on $J$ with denominator $T_*$, by summing the fourth powers
of the block bounds with weights $L_0/T_*$.

\subsubsection*{Leading difference}
With just the free coefficients the multiplier contains
\[
                   d_F(x,h)-d_F(l,k),
\]
where $x,h$ are the synthesized frequencies and $l,k$ are the
positive moduli of the physical pair in the exterior weight.
The latter pair has opposite signs and a common displacement,
including the convolution from the filter. Align each synthesized
frequency with the physical slot of opposite spatial sign,
exchanging $l,k$ in the symmetric secant if needed. By integration
of the two partial derivatives the difference is a sum of
$(x-l)/N^3$ and $(h-k)/N^3$ times coefficients smooth on the
full relative rectangle with uniformly bounded scaled derivatives.
Expand these broad coefficients separately from the cell masks.
Use \eqref{ls:mixedder} and \eqref{ls:mixedfour} on the two pairs.
The common time majorants permit first summing the compact
suprema in \eqref{ls:compactprimitive} and then applying H\"older
on $J$. The result per scale is
\[
 C_j (R^{1/2}\delta^4m/N^2)(R^{1/4}\delta^2m/N)
                    \delta^2(\delta^2/r)^{1/2}.
\]
Integrate the common displacement against the filter kernel.
The scale sum is geometric. Restoring the factor $N$ gives
$C_j A_N R^{3/4}/N$.

\subsubsection*{Terms with a strict gain}
For these terms use the first bound of \eqref{ls:compactprimitive},
paying a logarithmic count of scales. We record the estimates
before its factor $C_j\delta^2$ and before restoring $N$.
We can afford $C_j C_N\ep^{8+\nu}$ with any fixed $\nu>0$
by \eqref{ls:mparent}. All upper syntheses have a common majorant
$C_j K_{b_r}*|Z|$ with $Y_4\lesssim C_j C_N\ep^2$, by the raw
regular bound and the instantaneous corrections. Each positive
kernel is used with fixed displacements before the average.
The following bounds suppress $C_j C_N$.

\begin{itemize}
\item The primitive of $\mathcal R^{1-i}$ has averaged supremum
$O(\ep^{8+\nu})$. For $\mathcal F^{1-i}$ use the exact identity
\eqref{ls:mid-compact-diff},
\[
 y-z=\frac{(v(y)-v(x))-(v(z)-v(h))+bD_h}{D_c+D_h},
                 \qquad b=x-h+y-z ,
\]
now on the physical quartet. For a mismatch use \eqref{ls:rawD}
on its pair and \eqref{ls:prod} on the other, giving $\ep^7$
in averaged spatial first norm. Take the two synthesized upper
energies against its primitive, giving at most $\ep^9$.
The $b$ cancels the primitive, leaving a local quartic with
bounded kernel cost. Both orientations give this cancellation
up to sign, by decay of the local expression at both ends.
Use four regular fourth norms and two energies for the resulting
six waves, giving $\ep^{10}$.

\item A nonfree upper coefficient against the physical quadratic
inserts a soft field or projected nonlinear flux. For the linear
field use Proposition~\ref{ls:compgain} on a physical measured input
against the soft field, then the two synthesized fourth norms
and the other physical energy. This costs $\ep^{9+\omega}$.
For the projected nonlinear flux use its instantaneous spatial
first norm $O(\ep^2)$ by two energies and the analytic expansion,
with all four upper waves in fourth time norms of spatial suprema.
The fluxes \eqref{ls:potflux} add two regular waves, so four fourth
norms and two energies again give $\ep^{10}$.

\item For the physical cubic in the exterior density or flux
keep the transferred filter on its total output before taking
absolute values. There are two large slots by the measured
singleton and the output restriction. A common velocity to
within $c M^{-4}$ at maximum $M$ would force all large moduli
within $O(c/M)$ and each compact modulus near $p$. Three large
entries have an odd sum in units of the common modulus. With
two, the compact entry cannot be canceled on $|b|<p/10$.
Hence there is a separated pair containing a large entry.
Through $B_0$ use Proposition~\ref{ls:compgain} there, the remaining
raw energy and two synthesized fourth norms, at cost
$B_0^C\ep^{9+\omega}$. Beyond $B_0$ take three fourth norms
including both large physical slots and two energies.
The cost is at most $B_0^{-\gamma_s}\ep^8$, since the cubic kernel
costs at most $C_N M^5$ by the total restriction of Subsection~\ref{ls:29} and the two large decays give
$M^{2-2s}$. An additional bounded phase coefficient is harmless.

\item At degree four or five in the physical correction, the
small output and the two large slots allow four regular fourth
norms including the two synthesized waves, two energies and
any spare supremum. At an unbounded maximum the two comparable
large entries absorb $C_N M^5$ at degree four. At degree five
use \eqref{ls:fourinter} on these two entries against $C_N M^6$
as in Subsection~\ref{ls:29}. This gives at most $\ep^{19/2}$.
Any extra potential factors use suprema.
\end{itemize}
These bounds prove that the remaining weight terms cost
$O(C_j A_N\ep^{\nu'})$ in original units after the usual parameter
reductions. In particular no time norm of a supremum over
independent translated derivatives has been used.

\subsubsection*{Iteration}
Combining \eqref{ls:signedclaim} with \eqref{ls:budgets}, the weight
calculation and \eqref{ls:force-reconstruction} gives
\begin{align}
 \mathcal U_j&\lesssim C_j N m^4\delta^6
        (\ell+\ep^{\nu'}+\ell^{1/4}R^{3/4})
        +C_j A_N(R^{3/4}/N+\ep^{\nu'}),\nonumber\\
 \left|\av_J\int\mathcal F^0\dd X\right|
     &\lesssim C_j m^2\delta^6
        (\ell+\ep^{\nu'}+\ell^{1/4}R^{3/4}).\label{ls:unweightedforce}
\end{align}
The second line uses $B=1$ with no exterior derivative.
Since $Nm^4\delta^6\lesssim A_N$ by the upper bound in
\eqref{ls:mparent}, Proposition~\ref{ls:localpressure} gives
\begin{equation}\label{ls:pressure-recurrence}
                   R_j\le C 2^{Cj} R_{j+1}^{3/4}
\end{equation}
using $\ell\le2$. Only a fixed number of smooth expansions and
estimates is used at each level. Their derivative orders are
fixed independently of $j$. No mask from a previous level is
iterated inside a coefficient. By instantaneous Bernstein and
the floor, $R_j\lesssim\ep^{-C_s}$ uniformly in $j$. Taking
logarithms in \eqref{ls:pressure-recurrence} and iterating to
$\lceil\log(1+|\log\ep|)/\log(4/3)\rceil+2$ bounds $R_0,R_1$
by an absolute constant depending on the fixed parameters,
since $\sum (1+j)(3/4)^j$ converges. These levels satisfy the
polylogarithmic restriction of Subsection~\ref{ls:24}.

\begin{proposition}[Relative mass increment on moderate bands]\label{ls:moderateinc}
On the trial, for the moderate carriers and fixed initial masks
of Subsection~\ref{ls:24}, with the same parent bound for all prefixes,
\begin{equation}\label{ls:modinc}
 \sup_{t\in J}\left|\|f_0(t)\|_2^2-\|f_0(t_0)\|_2^2\right|
       \lesssim_s(\ell^{1/4}+\ep^{\nu_0})m^2
\end{equation}
for some $\nu_0>0$. The assertion holds for both signs and labels.
\end{proposition}
\begin{proof}
Integrate \eqref{ls:forceerr} for $i=j=0$ on the prefix ending
at $t$. The flux integrates out by the spatial kernel estimates.
The higher density endpoints cost $C_N\ep^3$ and the absolute
source $C_N T_*\ep^{8+\nu}$, both $O(\ep^{\nu_0}m^2)$ by
the floor. Use \eqref{ls:unweightedforce} with bounded $R_1$,
retaining the duration gain. All positive averages on prefixes
use the same denominator and parent bound. The symmetries of
Subsection~\ref{ls:24} give the other cases.
\end{proof}

For a bounded-overlap cover by relative windows through any
fixed multiple of $\ep^{-\kappa_0}$ choose $m$ to be the larger
of its floor and the supremum of the parent norm on $J$.
Finite overlap and the choice of floor in \eqref{ls:mparent} give
\[
 \sum_{\text{moderate windows}} N^{2s}m^2
 \lesssim_s E_J^2+\delta^2\sum_{N\ {\rm dyadic}}N^{-2}
 \lesssim_s E_J^2 .
\]
Multiplying \eqref{ls:modinc} by $N^{2s}$ and summing therefore
costs at most $C_s(\ell^{1/4}+\ep^{\nu_0})E_J^2$ in
\eqref{ls:target}. With the fixed low frequencies covered by
\eqref{ls:low-energy}, only the unrestricted upper tail remains.
\section{The opposite compact frequency and the two signed estimates}\label{sec:opposite}

To control the two sources in \eqref{ls:mid-two-sources}, we use
the velocity gap at $q$ in the opposite interaction. Pairing the
upper current with a compact current near $q$ by
\eqref{ls:early-halfline} reduces the problem to two estimates
for the matched source. Proposition~\ref{ls:tailimp} shows that
these two estimates suffice for \eqref{ls:target}.

\subsection{A compact current at the opposite partner}\label{ls:38}\label{ls:sec:qlaw}

We first construct the compact current with an integrable source.
Recall from \eqref{ls:early-match} and \eqref{ls:early-curvature} that
\begin{equation}\label{ls:opposite-gap}
                F(q)+aq=F(p)-ap,\qquad 0<q<p,\quad v(q)>a .
\end{equation}
Use narrow nested measurements $g_j=m_j(D)w_\mu$ at positive
$q$ as in Subsection~\ref{ls:9}, with the reflected measurements understood.
Take $2^j$ bounded by a fixed power of $1+|\log\ep|$.
Here and in Section~\ref{sec:tail-conclusion}, $m_j$ denotes
these measurements. Use the denominator $T_*$
on $J$.

\begin{lemma}[The current at the opposite compact frequency]\label{ls:qsource}
There are real currents through degree five such that
\begin{align}
 \partial_t e_{q,j}+\partial_X j_{q,j}&=S_{q,j},&
 \sup_J\|(e_{q,j},j_{q,j})\|_1&\lesssim C_j\delta^2,\nonumber\\
 e_{q,j,2}&=|g_j|^2,&
 j_{q,j,2}&=\mu T_{d_F}(g_j,\bar g_j),\nonumber\\
                 \av_J\|S_{q,j}\|_1&\lesssim C_j\ep^{8+\nu_q}
                                  \label{ls:qstrict}
\end{align}
for some $\nu_q>0$. The secant uses conjugate coordinates.
Each cubic has a singleton of the measured label on the next
plateau, possibly reflected, with complementary sum near the
opposite spatial frequency. Every higher correction has two
nonempty groups with sums near $q,-q$.
\end{lemma}

\begin{proof}
Use the marked cubic construction of Subsection~\ref{ls:9}, with the
density extension restricted to $|b|\le c2^{-j}$ in total
frequency. Outside this strip the discrepancy flux retains the
original mark and pair sum. Inside it the displacement stays
within the next plateau. The ordinary symbol derivatives cost
$C_j$ at arbitrary maximum bracket $M$ by the compact triad
argument of Subsection~\ref{ls:3}. Add the quartic square of Subsection~\ref{ls:22},
excluding fixed neighborhoods of both signs of $q$ on the two
children. The plateau for its output lies strictly inside the
exclusion. The on-plane diagonal here is the even extension
of $m_j^2/2$ on the measured label. The same uniqueness and
substitution argument gives a raw singleton near a sign of
$q$ in the quartic production on the plane, possibly on either
label. Off the plane only the two groups are asserted: extend
the square in a sufficiently small fixed strip with both groups
retained. Substitutions in the preceding densities preserve
the groups.

\subsubsection*{Resonances in a bounded region}
At a marked modulus exactly $q$, zero total and zero phase,
either all four moduli are $q$ with one common label or there
is a matching into two pairs of unequal signed velocities.
Indeed failure of a matching requires a triple of equal
velocities by ordering the four numbers. The triple has common
label since $v>0$. If it includes the mark, it has three
moduli $q$ by $v(q)>a$. A fourth modulus $3q$ is excluded by
strict subadditivity and at modulus $q$ the phase determines
its label. If the complementary triple has just one modulus
$t$, it must have $t=q$ or $3t=q$, with the latter excluded
in the same way.

Otherwise its two moduli are $p<t<K<R$ with $v(t)=v(R)$.
To give spatial sum of modulus $q$ the two smaller copies must
oppose the larger, $R=2t\pm q$. For $G(l)=F(l)-al$,
\[
                         2G(t)-G(R)>G(p).
\]
In fact $2G(l)-G(2l\pm q)$ already exceeds $G(p)$ at $p$,
and its derivative $2(v(l)-v(2l\pm q))$ is positive from
$p$ up to $t$. Before the second argument reaches $K$ use
strict decrease, and afterwards the difference decreases
to zero at $t$. Consequently $2F(t)-F(R)>G(p)-aq=F(q)$,
which precludes resonance.

Take the entire symmetric odd quartic numerator on the common
$q$ exchange chart before cutting into singleton choices.
It vanishes on both exchange axes. Divide by their product and
the nonvanishing curvature average near $q$. Elsewhere on
bounded sets use compactness, taking either a fixed phase gap
for division or two separated pairs. These choices persist on
sufficiently small enlargements and measurement neighborhoods.
At each order through eight, each group has an input separated
from all $lK$, $|l|\le8$, by a fixed positive distance, since
its sum is near $\pm q$. Call such an input protected and take
the exceptional apertures sufficiently small thereafter. With
two exceptional inputs match them to the two protected entries.
With one, match it to the singleton if the other two velocities
are separated. If those coincide at resonance they differ
from the singleton velocity by the triple exclusion, and at
least one is protected by the complementary sum. Match that
one to the exception instead. These choices apply on a finite
cover. Thus every retained bounded piece admits two uses of
Proposition~\ref{ls:compgain}.

\subsubsection*{Actual large arguments}
Use a partition into singleton choices on the unbounded part
and extend by eliminating a largest entry onto the plane,
retaining the actual singleton on a small fixed strip. On this
strip there are two gaps $\gtrsim M^{-3}$ even without phase
restriction. The two largest entries are comparable to $M$
and both separate from the singleton. If no such matching
exists, a triple of velocities within $O(c M^{-3})$ must
include the two large entries and exclude the singleton.
Their moduli differ by at most $C c$ by curvature. Like spatial
signs force the third modulus near twice either, inconsistent
with the same velocity restriction for small $c$. Opposite
signs force it very close to $q$, also impossible. Thus the
gaps can be selected after extension on the actual inputs.
No shrinking velocity gap has been transported by a fixed
frequency shift.

For all the extensions use the discrepancy flux as in
Subsection~\ref{ls:25}. Keep the original grouped numerator away from
the small strip. Near zero use the segment formula. Small
fixed enlargements preserve the group property, by inserting
a union of smooth group cutoffs where necessary. The quartic
numerator and flux cost $C_j M$ in ordinary derivatives,
including the linear derivative of the square, and all new
quartic divisions apart from the square have bounded support.

Through $B=\ep^{-\beta}$ use the two strict products, with
polynomial subdivisions at the preceding gaps, at cost
$C_j B^C\ep^{8+2\omega}$. For an exceptional fourth entry
on the unbounded part use the two large protected partners,
one against that entry and one against $q$. Above $B$ use
the following placements, each with two factors $M^{-s}$
from the two largest raw waves.
\begin{itemize}
\item With three large waves the largest and third have a
fixed ratio gap since the largest balances the other two up
to a bounded summand. Use \eqref{ls:transband} on a fixed relative
patch of the third wave and \eqref{ls:transcomp} on the second
against the singleton. Raw upper passes are allowed by the
conversion argument of Subsection~\ref{ls:21}.
\item With two large waves use two fixed gaps unless the other
compact input is near $\pm p$ with the same label as both large
waves. In that last case their moduli differ by at least a
fixed constant since $q<p$ and the strip is small. Insert
\begin{equation}\label{ls:opposite-quotient}
              1=\frac{(v(x)-v(y))-(v(h)-v(y))}
                           {v(x)-v(h)}
\end{equation}
with $x,h$ the upper moduli and $y$ the compact partner near
$p$ in modulus. The reciprocal costs $C M^3$ in ordinary
derivatives by the segment formula on $v$ and the lower bound
on $|x-h|$. Apply \eqref{ls:rawD} on the numerator pair and
\eqref{ls:transcomp} on the other.
\end{itemize}
The estimates concern absolute spatial first norms after
kernel separation, preserving the same shifts within a
difference. Even $C_j M^{2+4/2+3}$ for kernel and reciprocal,
with logarithmic counts, leaves $O(C_j B^{-1/2}\ep^8)$.

\subsubsection*{Higher productions}
At degree five divide on bounded regular charts about the
equal-velocity set on the plane. The phase cannot vanish
there. The labels coincide and there are at most two moduli.
Zero total and phase would force the signed counts to balance
separately by strict decrease of $F(l)/l$ for $l>0$, impossible
at odd cardinality. Exceptional entries cannot occur on the
equal-velocity set because of the two protected slots. Cut
the division off within bounded regular enlargements and
transfer the discrepancy to flux. For the bounded remainder
use a fixed gap on a small strip, sending any larger totals
to flux by division by total. At unbounded maxima the same
odd-count argument as in Subsection~\ref{ls:25} gives a gap $\gtrsim M^{-4}$
on the strip. Namely, smaller spread forces the large moduli
within $O(M^{-1})$ and all other moduli near $p$. The large
signs must balance, leaving an odd compact sum.

Through $B$, pair an exceptional input with a protected one
and keep the other protected input in $Y_2$, or take a regular
separated pair with another regular $Y_2$. One energy and a
supremum give $C_j B^C\ep^{8+\omega}$. At six use one strict
exceptional pair, an energy and three spare suprema, or four
regular fourth norms and two energies. At seven use the two
protected $Y_2$ norms, two energies and three suprema, and
at eight one regular time norm suffices. All group cutoffs
here have fixed margins after a finite number of extensions.

Beyond $B$ at five use \eqref{ls:transcomp} on a largest against
an exception with the other largest in $Y_2$, one energy and
a supremum. With all regular inputs use both largest in fourth
norms, one more in $Y_2$ and two energies. At six and seven take the two largest in $Y_2$, two energies
and spare suprema. At eight one largest in $Y_2$, the other in
energy, one further energy and trial suprema suffice, giving
$\ep^9 M^{1-2s}$ before kernel costs. At each maximum the two largest are comparable by
the total restriction. Ordinary symbol costs are bounded by
$C_j M^2$ before volume: only one substitution in a density
is made, with the new phase divisions on bounded arguments.
Thus $C_j M^{2+d/2}$ at degree $d\le8$ is absorbed by the
two large decays, with a strict tail saving. At degree at least
nine group the analytic remainders as in Subsection~\ref{ls:23} with one
effective $H^{s-1}$ input. The same kernel costs give the
instantaneous current bounds by using two energies and trial
suprema on corrections of degree at least three. The leading
terms use conservation. Choosing $\beta$ sufficiently small
and then reducing $\eta$ proves \eqref{ls:qstrict}.
\end{proof}

\subsection{Products with the opposite current}\label{ls:39}\label{ls:sec:qproducts}

Use $E=E_J$ from Subsection~\ref{ls:1}. The envelope defined similarly
using $W$ is $O_s(E)$, and the envelope of
$W_\lambda-\lambda A w_\lambda$ is $O_s(\ep E)$. To see this
telescope a power $n^d$ in the logarithm by differences of
smooth low passes at a largest input $H$. Put one difference
in energy at its own supremum and all other inputs in Fourier
first norm $C_s\ep$ at the actual time. Output $N$ requires
$N\lesssim dH$. The convolution weight $(N/H)^s$ on these
dyadic indices has sum $O_s(d^s)$. The $d$ placements and
this polynomial loss sum for $d\ge2$. The same argument with
a fixed time gives the instantaneous conversion estimate.

The opposite source will require a product of a weighted
upper wave and the compact measurement $g_j$ in \eqref{ls:qstrict}.
Each upper measurement may be translated independently. We
therefore take its translation supremum before summing in $N$.

Recall the cutoff $D_0\sim\ep^{-\kappa_0}$ from
Subsection~\ref{ls:19}. Take upper measurements
\[
    U_{N,j}=N^s m_{N,j}(D)W_\lambda,\qquad N\ge D_0,
\]
on a fixed finite number of relative windows per dyad,
on both signs and labels, with nested masks as in Subsection~\ref{ls:9}.
Their initial plateaux cover the region above $C D_0$ with
bounded overlap. Take the lower masks in Subsection~\ref{ls:38} one on
the $q$ patches retained in the opposite terms, making the
latter sufficiently small at the outset. Include both lower
labels. Put
\begin{equation}\label{ls:opposite-products}
          X_j^2=\sum_{N,\mathrm{windows},\lambda,\mu}
                         \mathcal P(U_{N,j},g_j)^2 .
\end{equation}
Reflections are included in the convention. All product norms
in this subsection have denominator $T_*$. In leading estimates
we keep $E$ and use $E\ge\delta$. We do not use $E\lesssim\ep$.

\subsubsection*{Two inputs summing near the opposite partner}
To estimate \eqref{ls:opposite-products} by the two currents,
we also need the products generated by the lower corrections.
Let $T_2$ denote the unmarked pair of a cubic lower current
with its two spatial frequencies summing near a sign of $q$.
After separating the singleton and allowing the kernels of
Subsection~\ref{ls:38}, we have for weighted upper waves $U_H$ on any fixed
enlargements, $H\gtrsim D_0$,
\begin{equation}\label{ls:qtwoslot}
                \left(\sum_H\mathcal P(U_H,T_2)^2\right)^{1/2}
                         \lesssim C_j E\delta^4 .
\end{equation}
This includes taking individual translations of the two inputs
in separated modes, with the frequency restrictions made
before separation. It holds also for the quadratic correction
to $W_\mu$ on a $q$ pass.

Indeed an exceptional input is paired against the upper by
Proposition~\ref{ls:strictupper}, with the other input in trial
supremum, costing $C_j\ep^{5+\nu_1}$. At bounded regular
frequencies put both in $Y_4$ by Proposition~\ref{ls:datareg}
on the blocks, at cost $C\delta^4$, and use the upper envelope.
At large maximum $M$ both inputs have comparable size, opposite
spatial signs and moduli differing by at least $q/2$. Their
signed velocity gap is $\gtrsim M^{-3}$. Through
$B=\ep^{-\beta}$ partition into boxes of width $cM^{-3}$
and apply Proposition~\ref{ls:compgain} to the two inputs.
Bernstein on the product gives an $L^2_t L^\infty_X$ cost
$C_j B^C\ep^{4+\omega}$ including all kernel and subdivision
losses, which suffices against the envelope. Above $B$ take
both decaying fourth norms, with power $M^{2-2s}$ against even
$C_j M^3$ in kernel cost. Indeed the cubic at fixed total
has bounded mark, with the compact cubic bound of Subsection~\ref{ls:3},
and even one power for the coefficient and the square root
of volume in three variables suffice. Choose $\beta$ small and then
$\eta$ small enough for both gains. The calculations are
uniform in each fixed displacement, so the energy supremum
on $U_H$ may precede these integrations.

For the cubic logarithm use a strict exceptional product with
two spares, or two regular fourth norms, a trial supremum
and an upper energy. The unbounded regular fourth norms can be
summed directly in the latter estimate before projection.
For degree at least four use \eqref{ls:prod} with the full density
by its large-bracket summation and keep three or more trial
suprema. The same bound as \eqref{ls:qtwoslot} therefore applies
to the entire conversion on a $q$ pass.

\subsubsection*{Flux corrections in the two-law test}
Test the physical laws of Proposition~\ref{ls:tail-law} and
Lemma~\ref{ls:qsource}, with arbitrary fixed relative displacement
for each upper index. In the integrated flux difference, the
sum of the averaged absolute contributions other than the
quadratic against quadratic is bounded by
\begin{equation}\label{ls:qrestore}
                 C_j(E\delta^4 X_{j+1}+E^2\delta^8).
\end{equation}
We detail the placements. Upper correction kernels have two
large waves and place $H^s$ on each unless otherwise specified.
For quartics, \eqref{ls:quartkern} summed with unweighted spares
costs a constant times $C_j\ep^2$ after the geometric $N/H$
sum: the third bracket $M$ gives $M^{3+1/2-s}$ or better,
and the last bracket gives $J_4^{3-s}$. The extra quintic of
Subsection~\ref{ls:19} has bounded lower arguments. The cubic uses the
kernel of Subsection~\ref{ls:7}. Every spare below on the upper side
includes these summable frequency weights.

\begin{itemize}
\item For a lower cubic against the leading upper use the
marked product at level $j+1$ and \eqref{ls:qtwoslot} on the
other pair of lower inputs against the other upper. The
singleton can be passed from $g_{j+1}$ by the marked support
and its label. Against the leading lower, an upper cubic
uses the measured singleton of Subsection~\ref{ls:9} at its original
weight $N^s$, the second weighted upper against $q$ by
Proposition~\ref{ls:strictupper}, and one trial spare. The latter
two placements cost $C_j\ep^{5+\nu_1}\lesssim C_j E\delta^4$.
If the mark is the smallest, the reallocated kernel costs
$C_j(N/H)^{s-1}J_3^2$ with $J_3\sim N$ and the spare at
$H$ absorbs $J_3^2$. Otherwise use the spare at $J_3$.
These sums use Cauchy and dyadic convolution as in Subsection~\ref{ls:9}.
The upper transport term has the same bound. For upper
quartic and quintic corrections use the two strict $q$
products and at least two trial spares.

\item For a lower cubic against any upper correction, pair
its mark with one weighted upper by the strict $q$ estimate
and use \eqref{ls:qtwoslot} on the other weighted upper.
An upper spare gives the additional $\ep$ needed since
$\ep^{5+\nu_1}\lesssim E\delta^4$.

\item Against two leading upper waves a lower quartic with
two exceptions uses two strict exceptional products and two
suprema. With one exception use one such product, two regular
fourth norms, a spare supremum and an upper energy. At a
large lower maximum the two largest remain regular and
absorb the lower kernel. At bounded regular frequencies use
four data-size fourth norms and two upper energies, giving
$C_j E^2\delta^8$. At large maximum $M$ with all inputs
regular, use the two-group property. In a singleton grouping
pair the singleton against a largest slot. In a two-by-two
grouping take the pair containing a largest slot, with sum
near $\pm q$. Both choices give a gap $\gtrsim M^{-3}$.
Through $B$ apply the strict product and Bernstein as in
\eqref{ls:qtwoslot}, with the other two fourth norms and the
upper energies. Above $B$ four regular fourth norms suffice:
the lower quartic kernel costs at most $C_j M^3$:
its symbol and ordinary derivatives cost $C_j M$ by Subsection~\ref{ls:38},
and the four-variable volume contributes at most $C M^2$
after taking its square root. The decay on the two largest
fourth norms therefore leaves $M^{3+2-2s}$,
so a gain $B^{-1/2}$ suffices. A lower quintic has an additional spare, using two
strict products if two or more exceptions occur, one strict
product and two regular fourth norms for one exception, and
four fourth norms otherwise. At unbounded maxima in the
exceptional estimates take the two large remaining regular
slots in decaying norms or trial suprema. The latter give
$M^{1-2s}$ for the pair, also sufficient.

\item An upper correction against a lower quartic or quintic
adds a spare in the preceding placements and admits the same
kernel summations. For two strict products take the two
largest weighted upper entries against the respective
exceptions. In the all-regular terms any spare loss from
using trial-size fourth norms instead of data-size ones
is then paid by the additional power of $\ep$.
\end{itemize}

In all terms the dyadic square summations of translated
products are made after spacetime integration, with a
supremum over fixed shifts for each upper. A projection
on the total output gives a common displacement on that
law. In energy-only sums the lower pair's spatial supremum
is invariant under that common shift, and the internal
shifts belong to the lower kernel alone. Equivalently use
the individual upper energy suprema in $E$ before summing.
The finite number of smooth partitions and the mode costs
of the marked cutoffs are absorbed into $C_j$.
This proves \eqref{ls:qrestore}.

\subsection{Reduction of the tail to two signed tests}\label{ls:40}\label{ls:sec:tailred}

Let $S_{N,j,\rm m},S_{N,j,\rm o}$ denote the matched and opposite
parts of Proposition~\ref{ls:tail-law} at level $j$. Keep the
relative cover, all label choices and both signs of Subsection~\ref{ls:39}.
Write $B_{q,j}$ for a left or right primitive of $e_{q,j}$.
There are two uses of the upper energy law, each requiring a
different integral of the \emph{matched} source.

\smallskip
\noindent\emph{The mass of each upper band.}
In $E=E_J$ the time supremum precedes the frequency sum.
For each upper measurement choose an endpoint $t_N$ and integrate
the mass law on $J_N=[t_0,t_N]$, also allowing the empty interval.
The contribution of the matched source must be bounded uniformly
in these choices.

\smallskip
\noindent\emph{The product with the opposite wave.}
To bound $X_j$ in \eqref{ls:opposite-products}, pair the upper law
with the translated primitive of \eqref{ls:qstrict}. Now the time
interval is $J$ for every measurement, but the translation $z$
can vary from one measurement to the next. The bound
$\|B_{q,j}\|_\infty\lesssim C_j\delta^2$ explains the two
additional powers of $\delta$ in this test.

In this order the required estimates are
\begin{align}
 \sum_N\sup_{J_N}\left|\frac1{T_*}\int_{J_N}\!\!\int
                       S_{N,0,\rm m}\dd X\dd t\right|
    &\lesssim(\ell+o(1)) E^2\delta^6, \label{ls:signedtail1}\\
 \sum_N\sup_z\left|\av_J\int S_{N,j,\rm m}\,\tau_z B_{q,j}\dd X\right|
    &\lesssim C_j E^2\delta^8 .\label{ls:signedtail2}
\end{align}
Both sums include all windows and both time integrals use
denominator $T_*$. We take absolute values after integration
in space and time. The proof uses \eqref{ls:signedtail2} first,
to control $S_{N,j,\rm o}$, and then \eqref{ls:signedtail1}
to recover the individual mass suprema.

\begin{proposition}[From the two signed estimates to relative growth]\label{ls:tailimp}
Subject to \eqref{ls:signedtail1}--\eqref{ls:signedtail2} and the
preceding estimates, the trial satisfies \eqref{ls:target}.
\end{proposition}
\begin{proof}
First we prove
\begin{equation}\label{ls:oppositeabs}
 \sum_N\av_J\|S_{N,j,\rm o}\|_1
   \lesssim C_j\big(\ep^{8+\nu}
        +E\delta^2\ell^{1/4}(X_{j+1}+E\delta^4)\big).
\end{equation}
On the opposite patch the two actual large brackets $H$
are comparable to $N$. When $H$ exceeds a sufficiently large
constant times $D_0$ either of the two can be passed through
a bounded number of next-level plateaux. Pair one with the
$q$ pass at cost $C_j(X_{j+1}+E\delta^4)$ in square sum
using the conversion at \eqref{ls:qtwoslot}. Take the other
weighted upper against the $p$ pass with
\[
        Y_{2,J}(W_{\lambda,p})
          \le (|J|/T_*)^{1/4}Y_{4,J}(W_{\lambda,p})
          \lesssim\delta^2\ell^{1/4}
\]
by Proposition~\ref{ls:datareg} on the blocks and $\ell\le2$.
Use its individual upper energy supremum and sum by Cauchy.
The normalized kernel bounds of Proposition~\ref{ls:tail-law}
suffice.

When $H\sim D_0$ no lower index of the unknown product is
needed. Write $x,-h$ for the two high frequencies and $y,z$
for the two compact ones after possible reflection. The total
strip is chosen so small that $|x-h|=|b-y-z|\gtrsim p+q$.
Use \eqref{ls:opposite-quotient} with $y$ the $p$ input.
In coordinates $b,x/H,y,z$ the reciprocal of $v(x)-v(h)$
costs $C H^3$ including scaled derivatives: $x-h$ is independent
of $x$ in these coordinates and the secant of $v$ is comparable
to $H^{-3}$ with relative derivative bounds. Its insertion
therefore costs at most $C_j D_0^3$ in kernel mass. Use
\eqref{ls:absvel} on the numerator pair and
Proposition~\ref{ls:strictupper} at the fixed $q$ gap on the
other, both in $W$. The same displacement must occur in both
summands of each velocity difference. This gives
$C_j D_0^3\ep^{8+\nu_1}$, a strict gain after requiring
$3\kappa_0<\nu_1$. There are boundedly many such dyads.
This proves \eqref{ls:oppositeabs}.

\subsubsection*{The opposite product}
Apply the half-line identity of Subsection~\ref{ls:3} to the upper energy
law and the $q$ law. The upper mass and flux first norms at any
time sum to $C_j E^2$. In fact the nonleading terms sum even
at separate evaluation times to $C_j\ep E^2$: take both upper
energies at their individual suprema and all spare factors in
trial suprema, summing the weights as in Subsection~\ref{ls:39}. The lower
mass is bounded by $C_j\delta^2$. Hence endpoints cost
$C_j E^2\delta^8$. The lower source costs $C_j E^2\ep^{8+\nu_q}$
and the strict upper errors cost $C_j\delta^2\ep^{8+\nu_2}$.
Use \eqref{ls:signedtail2} on the matched source, and
\eqref{ls:oppositeabs} multiplied by $C_j\delta^2$ on the other.
These costs, together with \eqref{ls:qrestore}, are bounded by
\[
                    C_j(E^2\delta^8+E\delta^4 X_{j+1}).
\]

In the quadratic flux pairing the upper total filter equals
one at the lower difference frequencies, so it disappears on
integration in space. By \eqref{ls:opposite-gap}, the signed speed gap at the
centers is bounded below by $v(q)-a>0$. Replace the two secants by
$\lambda a,\mu v(q)$, choosing the sign of the identity for
each pair. On the upper relative rectangle this replacement
has kernel cost $O(D_0^{-2})$, and on the lower rectangle
$O(\text{aperture})$. For this use fixed enlarged rectangles
with the actual measurements on the waves. Thus the error
is a small multiple of $X_j^2$ independently of $j$, by
Cauchy on the two translated products. After absorption,
\begin{equation}\label{ls:opposite-recurrence}
              X_j^2\le C2^{Cj}(E^2\delta^8+E\delta^4 X_{j+1}).
\end{equation}
At all levels $X_j\lesssim\ep^2$ by the instantaneous upper
square sum and the common Fourier first norm bound on the
lower, valid even with independent shifts. Iterating \eqref{ls:opposite-recurrence}
on $\log\max(1,X_j/(E\delta^4))$ with factor $1/2$ as in
Subsection~\ref{ls:37} yields $X_0+X_1\lesssim E\delta^4$.

\subsubsection*{Returning to individual mass suprema}
Integrate the upper laws at level zero over independent
prefixes. The total filter is one at zero frequency.
The signed estimate \eqref{ls:signedtail1} and the absolute
bound \eqref{ls:oppositeabs} with $X_1$ suffice on these
prefixes. The strict errors after multiplication by $T_*$
are $o(E^2)$ since $E\ge\delta$, choosing $\eta$ after
the strict gains. Using the separate endpoint estimate gives
\begin{equation}\label{ls:tail-mass}
 \sum_N\sup_{t\in J}\|U_{N,0}(t)\|_2^2
     \lesssim_s X(t_0)^2+(\ell^{1/4}+o(1)) E^2 .
\end{equation}
In \eqref{ls:tail-mass} pass back to the original fields using
Subsection~\ref{ls:39} and
invertibility of the linear branch change. Cover the lower
boundary and moderate bands by Proposition~\ref{ls:moderateinc}
and the remaining fixed frequencies by \eqref{ls:low-energy}.
This is \eqref{ls:target}. In particular a bound in
\eqref{ls:signedtail1} with only a common endpoint would not
justify the preceding supremum estimate.
\end{proof}
\section{The high-frequency tail and the uniform lower bound}\label{sec:tail-conclusion}

To finish the proof of Theorem~\ref{thm:lifespan}, we verify
the two hypotheses of Proposition~\ref{ls:tailimp}. In
\eqref{ls:signedtail1} the terminal time may depend on the
frequency band. In \eqref{ls:signedtail2} all bands use the same
time interval, but the translation of the primitive may depend
on the band.

For the inner range we first construct an upper profile in
Subsections~\ref{ls:41}--\ref{ls:42}. Subsection~\ref{ls:43}
separates the two ranges by velocity. We sum the inner and
exterior contributions in Subsections~\ref{ls:44} and~\ref{ls:45},
and treat derivatives and translations of $B_{q,j}$ in
Subsection~\ref{ls:46}.

\subsection{The growing phase on the inner part of the tail}\label{ls:41}
\label{ls:sec:tailphase}

The matched coefficient contains the compact frequency difference
$y-z$. Near $p$ the compact velocities can approach the upper
velocity to within $O(N^{-2})$. We will use this small difference
in \eqref{ls:signedtail1}--\eqref{ls:signedtail2}, so we need
one upper profile that works for all the velocity windows on a
given band.
For $D_0\lesssim N\le\delta^{-1}$ take the upper construction
of Subsections~\ref{ls:5} and~\ref{ls:14} with branch $\sigma$ and real parent
$P(l)=\sigma A(l)\rho_N(l)$, with $\rho_N$ a broad smooth
plateau. All repeated tests on this parent use the same phase.
Write
\[
       U=N^sP(D)w_\sigma,\qquad Z=U-N^s Q.
\]
Here $Q$ is the unweighted quadratic correction in
\eqref{ls:early-division}. Let $m_N$ be the sum of the individual
energy suprema of weighted $w,W$ on fixed enlarged neighboring
bands, including all labels, plus $\delta N^{-1/2}$. Then
\begin{equation}\label{ls:inner-energies}
       \sum_N m_N^2\lesssim E^2,\qquad
       \sup_J\|Z\|_2\lesssim m_N,\qquad m_N\lesssim\ep .
\end{equation}
Indeed $\ep^2\lesssim\delta N^{-1/2}$ on this range.
All the equal-time kernel and correction estimates in Subsection~\ref{ls:14}
extend to this range on $I$ and $J$. They used the symbol
bounds of Subsection~\ref{ls:5} and translated products with denominator at
least $\ep^{-4}$. These uses of the phase require only equal-time bounds.

\begin{proposition}[The corrected profile on the inner bands]\label{ls:tailprofile}
There are a real quadratic function $R_2(t,X)$ and a cubic
correction $C_{\rm in}$ with
$\sup_J\|C_{\rm in}\|_2\lesssim\ep^2$ and
$\|C_{\rm in}\|_{\rm av}\lesssim\ep^4$ on both time ranges.
Set $Z_1=Z+C_{\rm in}$. With $\Psi$ replaced by $\Psi+\xi R_2$
and $S_t$ the resulting synthesis on each block, the datum
$\alpha_N=S_t^* Z_1$ satisfies
\begin{align}
 \dot\alpha_N&=i\xi S_t^*(VZ_1)+D_N+S_t^*(E_N(\cdot,\xi)),\label{ls:tailprof}\\
 \int_I\|D_N(t)\|_2\dd t&\lesssim m_N,\qquad
 \sup_u\av_J\int|\tau_u Z_1|(E_N)_*\dd X\lesssim\ep^{6+\nu}.
 \label{ls:tailproferr}
\end{align}
Here $(E_N)_*$ is the scaled amplitude supremum of Subsection~\ref{ls:14}.
The real $V$ is a summable series of products of a synthesized
compact wave near positive $p$ and the conjugate of another
on the same branch, with a common phase. The first kernel estimate in \eqref{ls:cellkern} holds with
$Z_1$. The second applies to $S_t(m S_t^* E_N)$ with
$(E_N)_*$ on the right, for each window $m$. It is only
the estimate for the last summand of \eqref{ls:tailprof}.
We treat the potential and $D_N$ separately.
The local estimate \eqref{ls:localsq} and fixed comparison
\eqref{ls:uppercompare} hold for the new phase.
In \eqref{ls:tailproferr} the first estimate controls the
integral on one block $I$, whereas the paired estimate is
averaged over $J$ with denominator $T_*$.
\end{proposition}

\subsubsection*{Products on one upper band}
Against a lower raw pass at bracket $P_1$ use the unrestricted
bound $C\ep^3 P_1^{1-s}$ on $Z$ or a weighted
raw upper. For large $P_1$ use \eqref{ls:strong:Y} on the
lower pass and instantaneous energy on the upper. Bounded
passes use Subsection~\ref{ls:14}. At fixed compact separation use $C\ep^4$ on a
block and $C\ep^{4+\nu_1'}$ on $J$. On a regular growing
pass $1\ll P_1\le C\lambda_0 N$ use
$C\ep^4 P_1^{-\beta_s}$ per fixed relative patch on either time range,
and through $B=\ep^{-\beta}\ll D_0$ use instead
$CB^C\ep^{4+\nu_1'}$ on $J$. For the relative estimate the
upper is comparable to $N$ and hence has fixed ratio
separation, choosing the fixed soft fraction small enough for the indicated enlargements. The inequalities hold for either spatial sign.

Here is the verification of the strict versions. For $W$
use Proposition~\ref{ls:strictupper}. On a weighted raw upper
the quadratic logarithm conversion against a regular pass
uses two regular fourth norms with one high energy, or a
coarse exceptional product on the unweighted child and a
trial supremum on the given pass. If the given pass is itself
exceptional use the coarse product there. In the latter
application the high child's label may differ but the gap
persists. This reasoning also applies to $N^sQ$, with
$\sum c_J J^{1-s}<\infty$ by \eqref{ls:strong:Y} and \eqref{ls:phaseb}, using $J$ here for the
smaller bracket. When both children have size $H\gg N$
the extra cost $N^2(N/H)^s$ is absorbed by the unweighted
child's decay. The coarse estimates on raw children here
are exactly those of Subsection~\ref{ls:21}. For higher logarithm terms
take the third-order energy against a regular second time
norm, or a product against an exceptional and at least two
spares, telescoping at a largest child. These bounds cost
$O(\ep^5)$ and prove the strict versions, decreasing $\nu_1'$
if needed. For the coarse product on $Z$ one can directly
use the instantaneous $O(\ep^2)$ correction energy against
a regular time norm or the $O(\ep^3)$ spacetime correction
against an exceptional supremum.

\subsubsection*{A cubic with one compact partner}
Use the amplitude $N^sR$ of Subsection~\ref{ls:2}. At degree three let
$H\gtrsim N$ be its largest raw bracket and $J',L$ the next
two in decreasing order. We first consider $J'\gtrsim B$
with $B=\ep^{-\beta}\ll D_0$. All splits have smooth overlaps.
When $L$ is comparable to $H$, apply \eqref{ls:rawkernel} and two
unrestricted products, one against the weighted largest input
and one against the translated parent. The sum costs
\[
 C\ep^6\sum_{H\gtrsim N}(N/H)^s H
       \sum_{J'\sim L\sim H}(J')^{3-s} L^{1-s}
      \lesssim\ep^6 N^{5-2s}.
\]
For $L\ll H$ above the fixed compact threshold apply the
relative product of Subsection~\ref{ls:9} on $H$ and $L$, and the unrestricted
product against $J'$. The raw upper conversion is as in
Subsection~\ref{ls:21}. This costs at most
\[
 C\ep^7\sum_{H\gtrsim N}(N/H)^s H
        \sum_{J'\gtrsim B}(J')^{3-s}\sum_L L^{2-s}
       \lesssim N\ep^7 B^{3-s}.
\]
The same bound holds for bounded $L$ except on small patches at
$\pm p$ by the fixed gap at the largest input. We can use
either large label in that estimate. Both bounds have strict
gain over $\ep^6$ by $D_0\lesssim N\le\delta^{-1}$ and the
eventual choice of $\eta$.

Write $R_c(\xi)$ for the remaining \emph{unweighted} cubic of
this range, with two large inputs $x,y$ and one compact $k$ near
either sign of $p$. The literal physical total $e=x+y+k$ belongs
to a connected signed enlargement of the parent by Subsection~\ref{ls:5}.
On these boxes the phase
\[
 \Phi=\lambda F(x)+\mu F(y)+\nu F(k)-\sigma F(e)
\]
is bounded away from zero. Indeed if $\lambda=\mu=\sigma$
the phase differs from $\nu F(k)-\sigma ak$ by $O(B^{-1}+N^{-1})$.
If both large labels differ from $\sigma$, the linear imbalance
has size comparable to $N$. With one differing label it has the
size of that input. The reciprocal on enlarged boxes has bounded
kernel mass. For $H\gg N$ use $e/N,x/H,k$ with $y=e-x-k$.
Otherwise use the two large inputs at their respective scales
and $k$. Cancel the matching linear parts before differentiating.
In particular a linear imbalance on just the smaller large
input has zero derivative in the larger one in the latter
coordinates.

Set
\[
 C_{\rm in}=N^s R_c(e)/(i\Phi),\qquad Z_1=Z+C_{\rm in} ,
\]
where evaluation and division are of symbols. The kernel costs
of $R_c(e)$ and $(R_c(\xi)-R_c(e))/(\xi-e)$ are $O(H(J')^2)$
and $O(H(J')^2/N)$ respectively, also with scaled parameter
derivatives. Expand in the external parameter divided by $N$
on a smooth enlarged interval. The mode coefficients obey
\eqref{ls:rawkernel} with arbitrary fixed polynomial decay by
integration by parts. Evaluating a mode at $e$ translates the
whole output. In the difference quotient use the derivative on
the segment, which gives the same translation property and a
factor at most the mode number divided by $N$.

Taking the largest energy and two suprema, or the largest
energy and two regular fourth norms, gives
\[
 \sup_J\|C_{\rm in}\|_2\lesssim N\ep^3 B^{5/2-s}\lesssim\ep^2,\qquad
 \|C_{\rm in}\|_{\rm av}\lesssim N\ep^5 B^{3-s}\lesssim\ep^4
\]
on both time ranges. In particular $Z_1$ obeys the same energy bound $C m_N$.
For clarity, for a lower pass $g_P$ the increments in the
translated products satisfy
\[
 \mathcal P(C_{\rm in},g_P)\lesssim
 \begin{cases}
       \ep^5 &\text{on bounded brackets, including exceptions},\\
       \min(\ep^5 P^{1/2-s},\ep^4 P^{1-s})
          &\text{on growing regular brackets}.
 \end{cases}
\]
Indeed the first choice uses the averaged bound with Bernstein
on the lower field. The second uses instantaneous energy with
\eqref{ls:strong:Y}. The bounds hold with either denominator,
also for fixed translations and bounded kernel masses.
This proves all the preceding product bounds with $Z_1$ as
testing parent, including the strict ones on $J$ through $B$
after reducing $\nu_1'$ below one. It also allows the later
interpolation on a single growing pass in Subsection~\ref{ls:44} and the
strict product at the opposite compact frequency in Subsection~\ref{ls:46}.

Use the final phase $\Psi'=\Psi+\xi R_2$ with $R_2$ constructed
in Subsection~\ref{ls:42}. The linear derivative on $C_{\rm in}$ contributes
$-i\Phi C_{\rm in}$ and $i\sigma(\xi-e)d_F(\xi,e)C_{\rm in}$ under the adjoint.
Integration by parts replaces $\xi-e$ by $\Psi'_X$. Including
the difference from freezing the cubic, the remaining terms
apart from substitutions into $C_{\rm in}$ are therefore
\begin{equation}\label{ls:physicalcubic}
 i(\Psi'_t+\sigma\Psi'_X d_F(\xi,D))C_{\rm in}
   +N^s\Psi'_X\,\frac{R_c(\xi)-R_c(e)}{\xi-e}
   -i\xi V C_{\rm in} .
\end{equation}
In the first term the secant acts on $C_{\rm in}$ before multiplication
by the phase derivative. In the second the quotient is at
symbol level. The last term transfers the principal potential
from $Z$ to $Z_1$. The computation on the original $Z$ is unchanged.

The paired cost of \eqref{ls:physicalcubic} and the new insertions
is at most
\begin{equation}\label{ls:cubicpaircost}
             C N^2\ep^8 B^{3-s}.
\end{equation}
Indeed on a soft bracket $P$ the linear gradients cost $CNP^2$
before estimating the soft input $g_P$. Pair it with the translated
$Z_1$ by the unrestricted product bound proved above,
$\mathcal P(Z_1,g_P)\lesssim\ep^3 P^{1-s}$, including the
bounded exceptional brackets. Keep the weighted largest input
in energy and take the two fourth norms on $J',k$ by
\eqref{ls:strong:Y}. With denominator $T_*$, spatial Cauchy
and time H\"older with exponents $2,\infty,4,4$ give at most
\[
 C N\ep^8\sum_{H\gtrsim N}(N/H)^s H
       \sum_{J'\gtrsim B}(J')^{3-s}\sum_P P^{3-s}
       \lesssim N^2\ep^8 B^{3-s}.
\]
All displacements are fixed before taking the product norm.
For a projected nonlinear flux use instead its tame supremum
$C\ep^2 P^{1/2-s}$, both upper energies and the same two
fourth norms. The first derivatives of $R_2$ and the value of $V$ cost
$O(\ep^2)$ in supremum by Subsection~\ref{ls:42} and the fixed compact
spectral supports and energy bounds in Subsection~\ref{ls:13}.
For instance the term with $V$ costs at most
$C N\ep^2 \sup_J\|Z_1\|_2\, \|C_{\rm in}\|_{\rm av}$
on the entire $J$, even if the synthesis used for $V$ is
chosen anew on each block. Here retain
$\|C_{\rm in}\|_{\rm av}\lesssim N\ep^5 B^{3-s}$
before using the energy bound $C\ep$ on $Z_1$.
The resulting cost is $C N^2\ep^8 B^{3-s}$. The term with the difference
quotient saves an additional $1/N$.

For a nonlinear insertion at total degree $r$ let the new brackets
be $K_1\ge K_2\ge\cdots$. The single substitution gives
$K_1\gtrsim H/r$ and $K_2\gtrsim J'/r$ by disjointness.
The flux derivative costs at most $CH$ and its undifferentiated
kernel at most $C^r$. Use the three-entry placements of
Subsection~\ref{ls:42} with the translated $Z_1$. For $K_1$ above the
upper threshold they give
\[
       C^r\ep^{r+4}(N/K_1)^s\prod_{i=2}^r K_i^{1-s}
\]
before the coefficient. Indeed take three regular fourth
norms, or an exceptional product with two regular fourth
norms, or two exceptional products and a spare supremum.
Use trial suprema on other inputs. Sum $H^2(J')^2$ first
through $CrK_1,CrK_2$, then sum $K_1^{2-s}$ above $cN/r$
and $K_2^{3-s}$ above $cB/r$. Polynomial degree costs are
absorbed by the analytic series. When $K_1$ is bounded,
$r\gtrsim N$ and the trial alone suffices as in Subsection~\ref{ls:42}.
This proves \eqref{ls:cubicpaircost}, strictly better than
$\ep^6$ since $2\eta<(1-\eta)\beta(s-3)$ can be imposed.
All paired estimates are uniform in a fixed translation
and permit one more parameter derivative before taking suprema.

\subsubsection*{Which cubic terms require a phase}
We are left with $J'\lesssim B$. Both lower inputs and their
sum lie on the soft plateau and $H\sim N$. By \eqref{ls:rawkernel}
the cost in the coefficient is at most $CN(J')^2$. If either
lower wave separates from either upper by the fixed compact
gap or the growing gap above, make that pairing first. The
bound on $J$ is $C N B^C\ep^{7+\nu_1'}$. This includes differing
high labels and all exceptional inputs. Since $N\le\delta^{-1}$
this gives \eqref{ls:tailproferr} with a positive margin by taking
$\beta$ small and then $\eta$ small. The only remaining inputs
are one high on label $\sigma$ and two bounded waves on label
$\sigma$ near $\pm p$. Use smooth reflected cutoffs with fixed
margins for this restriction.

\subsubsection*{The surviving coefficient}
For the computation write $j,k$ for the bounded inputs,
$l$ for the large one, $u_j=\mu A(j)$, $u_k=\nu A(k)$ and
\[
          B_\mu(j)=\frac{\mu A(j)}{\sigma a-\mu A(j)} .
\]
We display both lower labels to track the algebra. Temporarily
suppress the weight $N^s$. On the bounded slots the following
expansions hold with fixed scaled derivatives:
\begin{align*}
 2M_{\sigma\mu\sigma}(j,l)&=u_j+O(N^{-2}),&
 2M_{\sigma\mu,-\sigma}(j,l)&=-\sigma a+O(N^{-2}),\\
 2Q_{\mu,\sigma}(j,l)&=-B_\mu(j)lP'(l)+O(N^{-1}),&
 2Q_{\mu,-\sigma}(j,l)&=P(l)/2+O(N^{-1}),\\
 b_\mu(j,\xi)&=\xi B_\mu(j)+O(N^{-1}),&
 C_\mu(\xi;j,l)&=\xi u_j+O(N^{-1}),\\
 D_\mu(\xi;j,l)&=u_j+O(N^{-2}).
\end{align*}
For the matching $Q$ the doubled numerator is
$(l+j)u_j(P(l+j)-P(l))+O(|j|/N)$ by the soft subtraction
in Subsection~\ref{ls:5}. Divide by $j(\mu A(j)-\sigma d_F(l+j,l))$.
For the opposite label divide by $-2\sigma a l+O(1)$.
The last lines follow by Taylor expansion of the high
secant and the segment formula. In particular a bounded
shift in $P(l)$ or $lP'(l)$ costs $O(N^{-1})$.

Only in a linear prefactor may $l$ be exchanged for $\xi$.
Write $l-\xi=(l+j+k-\xi)-(j+k)$. Integration by parts in the
adjoint changes the first difference into the negative phase
gradient, treated below. Terms with bounded coefficients on the
three matched inputs go into $D_N$: two compact $Y_2$ bounds
of size $C\delta^2$ by Proposition~\ref{ls:datareg} and the
energy $m_N$ give averaged spatial second norm $C m_N\delta^4$.
Expand smooth amplitude dependence on the scaled external
parameter before applying the equal-time adjoint bound.

Dividing the principal terms by $i\xi$, averaging in the two
lower slots and suppressing the common high input, the direct
pressure cubic contributes $-\sigma aP(l)/2$ from the three
placements in $a^2 n^3/3$. The electric cubic is lower order
by the output inverse. In the two substitutions in $Q$, a
derivative on a lower group is bounded. On the large argument
the contribution before lower symmetrization is
\[
                -B_\mu(j)lP'(l)u_k+\sigma a P(l)/2.
\]
The second term uses $2M_{-\sigma,\nu,\sigma}=\sigma a+O(N^{-2})$
and cancels the pressure. The first cancels the contribution
$u_k B_\mu(j)lP'(l)$ of $-iT_C(v,Q)$. The two remaining terms
are $-ib\theta_R\nn f$ and $i(bv)T_D(v,f)$. Restoring the
weight yields $i\xi\mathcal V U$ with
\[
 \mathcal V=
     \left(\sum_\mu B_\mu(D)w_\mu\right)u
                -\sum_\lambda B_\lambda(D)\nn_{\lambda,2}.
\]
In this formula both raw entries, including those in $u$ and
$\nn_{\lambda,2}$, are restricted to the two reflected patches
on the common label. The multipliers on their sums are smooth
on a fixed compact set.

\subsection{Removing the two equal spatial signs}\label{ls:42}\label{ls:sec:tailerror}

To obtain the potential in \eqref{ls:tailprof} we must retain
products of a positive compact wave and a conjugate wave.
The other products can be incorporated into the phase because
their oscillation along the limiting velocity $\sigma a$ is
bounded away from zero.
Split $\mathcal V=V_{\rm sum}+V_{\rm diff}$ according to equal
and opposite spatial signs of the two compact inputs. Each part
is real by reflection. For the first part the phase along
$\partial_t+\sigma a\partial_X$ satisfies
\begin{equation}\label{ls:equal-sign-gap}
 \Omega=\sigma(F(j)+F(k)-a(j+k)),\qquad
 |\Omega|\gtrsim 1 ,
\end{equation}
since at $j=k=\pm p$ its modulus is $2(F(p)-ap)>0$.
By \eqref{ls:equal-sign-gap} we may divide the coefficient
of $V_{\rm sum}$ by $i\Omega$ to define $R_2$. The result
is real by oddness of $\Omega$ under joint reflection.
Direct differentiation gives
\begin{equation}\label{ls:phaseconv}
       (\partial_t+\sigma a\partial_X)R_2=-V_{\rm sum}+E_3 ,
\end{equation}
where $E_3$ inserts a projected nonlinear derivative in one of
the two compact slots. The instantaneous suprema of $R_2$ and
its first space and time derivatives cost $C\ep^2$.

With $\Psi+\xi R_2$ the calculation of Subsection~\ref{ls:2} adds to the
weighted amplitude, under the new adjoint,
\begin{equation}\label{ls:addedphase}
 i\xi\left((R_2)_t Z+(R_2)_X
     \left\{\sigma d_F(\xi,D)Z+
        \sum_\mu T_{D_\mu(\xi)}(v_\mu,U)\right\}\right).
\end{equation}
Indeed the first spatial integration by parts acts on $Z$ and
gives the free secant. The second acts on the difference of
the two $C_\mu$ amplitudes on the linear wave $U$, producing
the displayed $D_\mu$ term. Both replacements use the extra
gradient $\xi(R_2)_X$. By \eqref{ls:phaseconv} the order $N$
equal-sign term cancels on replacing $U$ by $Z$. The secant
error $d_F(\xi,D)-a$ is of size $O(N^{-2})$ on the enlarged
upper rectangle. On $U$ it goes into $D_N$ as in Subsection~\ref{ls:41},
and the $Q$ contribution is estimated below.

For $V_{\rm diff}$ reflect the negative input, expand on the
two fixed compact patches and replace the two raw inputs by
their compact syntheses from Subsection~\ref{ls:13} on the block. Use
$P=\rho$ there with a common phase and parent. Take the real
part of the resulting sum to define $V$. All mode constants
are summable with any prescribed polynomial losses. By
Lemma~\ref{ls:profile} and the common phase,
\[
          \av_I(\|V\|_\infty+\|V_X\|_\infty)\lesssim\delta^4.
\]
The same lemma applies to every bounded-overlap subdivision
of these factors. The compact inputs here belong to the upper
equation, regardless of the data used later for testing.

\subsubsection*{Remainders with at least three other entries}
We complete the proof of Proposition~\ref{ls:tailprofile}. For the
paired estimate use the weighted largest input of the amplitude
and the translated $Z_1$ as the two upper entries. Here
\eqref{ls:addedphase} is applied only to the original $Z$.
The changes for $C_{\rm in}$ are exactly those in
\eqref{ls:physicalcubic} and its nonlinear insertion estimate. When there are
three further entries, proceed as follows.
\begin{itemize}
\item For three regular inputs take their fourth time norms
and the two upper energies. This gives $\ep^8$, with decay
$J^{1-s}$ on each growing regular bracket $J$.
\item With one exceptional input take the coarse translated
product against an upper, two regular fourth norms and one
upper energy, giving $\ep^9$. With two or three exceptions
use two coarse products and a spare supremum, also $\ep^9$.
\end{itemize}
A fixed regular synthesis may use its block fourth norms
summed on $J$. For further entries take trial suprema. The
products in these placements are of physical fields with
fixed shifts, and only the norms of the other entries may
depend on the block. In particular a single exceptional input
is never required to have a regular time norm.

For the original amplitude at degree $d\ge4$, these
placements give, before applying \eqref{ls:rawkernel},
\[
        C^d\ep^{d+4}(N/H)^s\prod_{i=2}^d J_i^{1-s}
\]
in the bracket notation of Subsection~\ref{ls:5}. Here a growing regular
spare uses \eqref{ls:strong:Y} or its trial supremum and
exceptional brackets are bounded. When $H$ is below the upper
threshold we have $d\gtrsim N$. Increase the threshold on $N$
so this requires $d\ge7$. The trial alone then gives
$\ep^{d+1}$ in place of $\ep^{d+4}$, sufficient for the sum.
Apply \eqref{ls:rawkernel} and sum $H^{1-s}$ above $cN/d$.
Both smaller powers $J^{3-s},L^{3-s}$ sum, giving at most
$C N\ep^8$ for all of the original higher amplitude, with
one extra parameter derivative allowed.

For the changes to the phase and compact inputs we record
the additional estimates.
\begin{enumerate}
\item Exchanging $l$ with $\xi$ in the principal coefficient
inserts a phase gradient. Two compact regular entries are
already present. The new soft bracket costs $CNJ^2$, paid by
the same placements. The gradient of $R_2$ itself contributes
two regular entries instead.
\item In \eqref{ls:addedphase} the $E_3$ term has a projected
nonlinear flux at bounded output with one fixed regular
companion. Its derivative is on that output. The last
$D_\mu$ term costs a constant per soft dyad in addition to
the two fixed compact entries of $(R_2)_X$ and the exterior
$N$. Replacing $U$ by $Z$ in the principal term or its
secant error uses the two regular compact slots and the
smaller child of $Q$. These are exactly the preceding
three-entry placements.
\item For the comparison defining $V$ use the fixed-mask
kernel of Subsection~\ref{ls:13} with one explicit soft field, one regular
corrected compact field and one other regular companion.
In the quadratic compact correction at least one child is
regular since the output is close to $p$. The transition to
the synthesized companion can be telescoped one input at a
time. Two large canceling children pay the compact quadratic
kernel by their decays. No derivative of a narrow compact
cutoff is involved.
\end{enumerate}
In the terms with a $Q$ correction its smaller bracket $J$
costs $CJ^2$, paid by the decays above. With two opposing
arguments $H\gg N$, the cost of $Q$ is $CN^2$ by Subsection~\ref{ls:5}, replacing
the $CJ^2$ just used. Thus sum $N^2(N/H)^s H^{1-s}$
by \eqref{ls:strong:Y}, obtaining $O(N^{3-s})$ before the
common exterior $N$. For a projected flux with many children the spare
trial suprema sum by analyticity. All bounds hold with one
extra scaled parameter derivative before taking suprema by
the fundamental theorem of calculus. The factor
$N\ep^8$ is strictly smaller than $\ep^6$ by a power on
$N\le\delta^{-1}$.

The mixed derivative of the phase in the equal-time kernel
changes by $O(\ep^2)$. This preserves \eqref{ls:cellkern} and
\eqref{ls:localsq}, and the increment for a fixed relative
mask costs at most $C\ep^2\sup_J\|Z\|_2$ by the displacement
moment of the kernel at width $N$. Thus the proof of
\eqref{ls:uppercompare} still applies, uniformly across the
block restarts. The additional input $C_{\rm in}$ in $Z_1$ costs at most
$O(\ep^4)$ in that comparison by its averaged second norm and
the fixed-mask equal-time bound. The physical parent $Z_1$
is independent of the cell and of all block restarts. Together with the estimates of Subsection~\ref{ls:41}
this proves Proposition~\ref{ls:tailprofile}.

\subsection{Comparison and separation of the two tail ranges}\label{ls:43}
\label{ls:sec:tailcompare}

We now address \eqref{ls:signedtail1} and \eqref{ls:signedtail2}.
In the former use $B_N=1$ and independent prefixes. In the
latter transfer the total filter of the matched term to the
translated $B_{q,j}$, writing $B_N$ for the resulting weight.
More generally a smooth dependence on total $b$ is expanded
on the fixed strip together with the high transfer coordinate
$x/N$ and the two compact variables. Each total mode gives a
fixed convolution on the weight with summable costs including
any prescribed finite number of moments. For a constant weight
it just gives the value of the symbol at zero total. The other
high slot $-h=b-x-y+z$ can be given a smooth plateau on the
opposite signed parent, since $h\sim N$ on this strip. Both
high masks can thus be placed on a common relative parent
after a bounded subdivision. These operations are on the
original physical frequencies. Suppress summable mode factors
and $C_j$ below and write $M_B=1$ or $\delta^2$ for the weight
bound.

The resulting integral has two weighted high $W$ slots and
two compact $W$ slots on the same branch, with literal factor
$y-z$. Use Subsection~\ref{ls:13} with $P=\sigma A\rho$ at positive $p$
and its conjugate at negative $p$. Replace the two compact
passes on their fixed masks before any velocity partition.
This costs $O(M_B\ep^{8+\nu})$ summed in $N$ on $J$ in
averaged absolute integral, as follows.
\begin{itemize}
\item The kernel increment has an explicit soft input. Use
\eqref{ls:transcomp} against one weighted upper, the other upper
in energy, and the translated compact parent and the other
compact wave in fourth norms. This gives $\ep^9$.
\item In a quadratic correction or logarithm at least one
child is regular, and bounded children cannot both have
modulus near $p$. Use a fixed separated product with an upper
on an exception or a regular separated child, keeping the
other child regular. At large child brackets through $B$
use \eqref{ls:transband}, since $B\ll D_0$, paying polynomial
counts. Both estimates give order nine before these losses.
Above $B$ use \eqref{ls:upper:pair} on one large child and a
decaying fourth norm on the other, with the companion compact
fourth norm and the other high energy. This gives
$O(B^{-1}\ep^8)$ or better including the quadratic kernel,
since the two large decays give $M^{3/2-s+1-s}$ by \eqref{ls:strong:Y} at maximum
$M$.
\item In the cubic logarithm one input is regular by the
exceptional lattice exclusion at $p$. Use its fourth norm,
an unrestricted product on a second input and an upper, a
trial spare, the other upper energy and the companion compact
fourth norm. Higher logarithm terms use one unrestricted
product, three or more spare suprema, one compact second time
norm and the other upper energy.
\end{itemize}
For the upper sum use Cauchy with the summed product and the
instantaneous upper square sum. The compact passes are common
at a fixed mode, including when the companion was already
synthesized in the telescoping comparison. The extra compact
frequency multiplier is a fixed mask in this step. Thus
$y-z$ is now the literal spectral difference. No spatial
plane relation is asserted for the four new variables.

\subsubsection*{The two ranges}
On $|k|\sim N$, $|v(k)-a|\lesssim N^{-2}$. Thus a compact
detuning much larger than $N^{-2}$ gives a gap from the whole
upper parent. We stop resolving velocities at $\delta^2$, so
we round
\begin{equation}\label{ls:tail-width}
             w_N=C_1\max(N^{-2},\delta^2)
\end{equation}
upwards on a common dyadic grid, with $C_1$ sufficiently large. The inner cutoff
is the product of two smooth cutoffs to $|v-a|\lesssim w_N$
on the compact spectra, one through $w_N$. Telescope its
complement by differences of such products at consecutive
larger dyadic scales. On each exterior shell $r\gtrsim w_N$
the maximum of the two compact detunings from $a$ is comparable
to $r$. The velocity excursion on the upper parent and the
enlargements needed for its physical correction terms is
smaller than any prescribed small fixed fraction of $r$ by
the choice of $C_1$. The compact masks at a fixed exterior
scale are common to the participating upper indices.
We use signed velocities with the common label suppressed,
inserting its sign in the free gap in every identity.

For $N\le\delta^{-1}$ on the inner cutoff replace the two
upper passes by Proposition~\ref{ls:tailprofile} on their full
relative masks. On the compact spectra $y-z$ costs $O(N^{-2})$
by subtracting $p$ on each slot and using compact curvature.
Two compact fourth norms, the comparison in \eqref{ls:uppercompare}
and one upper energy give $C_j M_B N^{-2}\ep^8$ per index.
This is strict in sum since $N\gtrsim D_0$. With all four
slots synthesized use the diameter partition of Subsection~\ref{ls:34}
through $r\lesssim w_N$. The extra compact cutoff is smooth
on the cell scales. For $N>\delta^{-1}$ the inner cutoff
itself is bottom and the uppers remain physical.

On all bottom pieces the factor $y-z$ is $O(\delta^2)$ with
the same scaled bounds. On a block use the two compact fourth
norms and two upper energies. Sum any bottom cell indices by
the individual compact fourth norms in square sum and bounded
incidence, or use the full compact passes centered at $p$
on the physical bottom. Thus the total bottom cost on $J$ is
\begin{equation}\label{ls:bottom-cost}
                       C_j M_B\ell E^2\delta^6 .
\end{equation}
In the rest of the inner proof write $Z$ for the corrected
physical parent $Z_1$ of Proposition~\ref{ls:tailprofile}, including
when applying the kernel bounds from Subsections~\ref{ls:32}--\ref{ls:35}.
On every exterior shell the two uppers will remain physical.
In particular a comparison on infinitely many relative masks
at a constant cost per dyad is never used.

For clarity the strict errors incurred so far are negligible
in the target units. After choosing $\kappa_0$ for Subsection~\ref{ls:40},
take $\beta\ll\kappa_0$ for the tail and then $\eta$ so small
that each term $\ep^{8+\nu}$ is $o(\delta^8)$, and
$\ep^{6+\nu}=o(\delta^6)$ in the paired bound. These choices
are compatible since the strict powers at fixed $s$ were
obtained independently of $\eta$, allowing it to decrease.

\subsection{Summable costs on the inner shells}\label{ls:44}\label{ls:sec:inner}

For $D_0\lesssim N\le\delta^{-1}$ the inner cutoff in
\eqref{ls:tail-width} may contain many dyadic scales above
$\delta^2$. Fix such an $N$ and use Proposition~\ref{ls:tailprofile}.
Write
$m=m_N$ and use denominator $L_0$ on $I$. We establish the
block bound, apart from explicit differentiation of $B_N$,
\begin{equation}\label{ls:innercost}
 C_j M_B K_{NI}m^2\delta^6,\qquad
 \sum_{N,I}\frac{L_0}{T_*}m_N^2 K_{NI}
                   \lesssim\ell E^2+o(\delta^2).
\end{equation}
The square sum in \eqref{ls:inner-energies} permits a cost
proportional to $m_N^2$. The remaining factor $K_{NI}\ge1$
will consist of positive bounds independent of the choice
of subinterval in $I$. We give the modifications
to Subsections~\ref{ls:32}--\ref{ls:35} explicitly, since a per-scale constant in
this sum could cost a logarithm.

\subsubsection*{Definition of the block bounds}
Take dyadic kernel widths $b\sim\min(N,rN^3)$ for all
$\delta^2\lesssim r\lesssim w_N$, including fixed enlargements.
Write $K_b$ for the kernels of \eqref{ls:cellkern}, and
$L_\delta=1+|\log\delta|$. Up to fixed constants put
\begin{align}
 K_{NI}=1
 &+\frac{1}{m^2\delta^4}\sum_b\av_I\int
               (K_b*|Z|)(K_b*(E_N)_*)\dd X \nonumber\\
 &+L_\delta\frac{\ep^{19/4}\delta^2+m^2(\delta^6+\ep^2\delta^4)}
                            {m^2\delta^4}. \label{ls:innerbudget}
\end{align}
For the second term sum first in $I$ for each width, then
integrate the displacements against \eqref{ls:tailproferr}.
Both kernels are independent of the block and of the window
center. Thus after weighting by $m^2$ the total contribution
is $O(L_\delta^2\delta^{-4}\ep^{6+\nu})=o(\delta^2)$.
For the last term use $L_\delta^2\ep^{19/4}/\delta^2=o(\delta^2)$
and $\sum m_N^2\lesssim E^2$. This proves the sum assertion
in \eqref{ls:innercost}. Rounding a width to the neighboring
dyadic value increases the positive kernel by at most a fixed
factor. Polynomial mode costs are extracted before using this
definition.

Use the compact band of the force with fixed spectral datum
of norm $A_0$ for a repeated test, and put $A_0=C\delta$ for
the evolving inputs after the transfer. At a fixed scale the
compact fourth norms sum in squares with square root
$O(\delta A_0)$, the individual energy suprema similarly
with $O(A_0)$. For the upper source the $E_N$ term is bounded
in averaged spatial first norm on each cell by the corresponding
summand in the first line of \eqref{ls:innerbudget} before division,
by Fourier separation of $P_U$ and the equal-time kernel.
Multiply by the testing compact squared energies at this scale,
then sum the widths. The variation term $D_N$ on $I$ has time
integral of its spectral norm $O(m)$. It is treated with the
endpoint contributions by the spectral summations of
Subsections~\ref{ls:33}--\ref{ls:34}.

\subsubsection*{Flux errors}
For nonfree coefficients use the divided differences of the
phase derivatives as in Subsection~\ref{ls:15}. On a soft bracket $P_1$
their ordinary linear and projected nonlinear terms cost
$C P_1^2$ in scaled kernel mass by \eqref{ls:phasea}. For the compact phase
the cost is bounded. We verify the last line of
\eqref{ls:innerbudget} as a bound for all the following errors
after multiplication by $A_0^2$ and restoration of $m^2\delta^4$.
\begin{itemize}
\item A linear exception or a growing regular bracket against
any upper cell uses the coarse products of Subsection~\ref{ls:41} on the
block. The common upper kernel applies first. Use the interpolated estimate \eqref{ls:mixedrelative} with $\tau=1/4$
at large $P_1$, summing $P_1^{4-s-1/4}$. On $Z$ this follows
by the two estimates of Subsection~\ref{ls:41} on the same pass. A projected
nonlinear flux against the upper costs $C\ep^4$ after summing
the coefficients. Indeed pair a child above $cP_1/d$ in
degree $d$ by the unrestricted product and take at least one
trial spare, as in \eqref{ls:twopairs}. With the other upper
energy and two compact fourth norms these errors cost at most
$C\ep^{19/4}\delta^2 A_0^2$ per scale.
\item The linear time and space derivatives of $R_2$ are
quadratic in two fixed regular inputs. These and the extra
potential flux below give $C m^2\delta^6 A_0^2$ by four
fourth norms and two energies. The nonlinear part of $(R_2)_t$
has a projected nonlinear derivative of supremum $O(\ep^2)$
and one regular input of $Y_2$ size $C\delta^2$, costing
$C m^2\ep^2\delta^4 A_0^2$. Extra bounded coefficients can
be kept in supremum.
\end{itemize}
The sole remaining error is a bounded regular linear spare.
At a single scale use its $Y_2$ norm $C\delta^2$, two compact
fourth norms and two upper energies. This gives
$C m^2\delta^4 A_0^2$ for that scale. We improve it below
before summing.

\subsubsection*{Order of the repeated tests}
For one separated pair at gap $d\gtrsim r$ apply Subsection~\ref{ls:32}
with the preceding costs and the unsubtracted real potential
at cost $C N m^2\delta^4$ in averaged source first norm.
After transfer this gives
\[
       \mathcal P_I(U_{ri},g)\lesssim
                    C m\delta^3\sqrt{(N+K_{NI})/d}.
\]
Here $g$ may be a factor of $V$ with its own compact parent.
The compact testing data alone are frozen. This argument
also works on the finer scales of the commutator proof down
to the bottom since the budget includes their widths.

Subtract the common value $V(X)$ in \eqref{ls:tailprof}.
Now $c(\xi)=-\xi$ in \eqref{ls:potflux}, giving $-V$ times
the upper product in flux and $-V_X$ times that product
in the source. Apply Subsection~\ref{ls:33} to the difference term,
with $K_{NI}$ in place of $L_I$. The compact factors of
$V$ have a common phase, bounded square sums on subdivisions
and the single-pair estimate just obtained. Thus
\eqref{ls:farcomm} and the close part give a summable relative
cost $C(1+\sqrt{K_{NI}})$ in units $m^2\delta^4$.
Here $r\lesssim C_1N^{-2}$ and $b_r\sim rN^3$ with
constants depending on $C_1$, so \eqref{ls:farcomm} is bounded
by $C(1+\sqrt{K_{NI}})(\delta/\sqrt r)^{1/2}$ even at the top.
The finer companion mesh $q_*=\delta^{1/2}r^{3/4}$ stays
between the bottom scale and $r$ up to fixed factors.
The common scalar $V_X$ has averaged supremum $O(\delta^4)$.

After this subtraction repeat the free test at one scale with
the crude regular-spare bound. The resulting product norm in
the square sum over that scale is
\[
                  C\sqrt{K_{NI}}\,m\delta^2 A_0/\sqrt r .
\]
Indeed the source estimates per cell multiply the restricted
compact mass squares, and endpoints, variation and $V_X$ use
the upper and compact energies. The assertion for actual data
follows by \eqref{ls:steps}. In the remaining regular-spare
flux error at least one cross pair has gap comparable to $r$.
Use this last product estimate on it, the companion upper
energy, the other compact fourth norms in square sum and the
spare fourth norm $C\delta^2$. This gives
\[
         C\sqrt{K_{NI}}\,m^2\delta^4 A_0^2\,\delta/\sqrt r,
\]
now summable. All fixed translations in the estimate translate
the entire compact law and its coefficients.

The proof of Proposition~\ref{ls:repeated} now gives
\eqref{ls:repsq} with $K_{NI}$ in place of $L_I$, since every
cost has been summed before the disjoint time transfer.
For signed cells use Subsections~\ref{ls:34}--\ref{ls:35}. The smaller-triple
estimate applies to the endpoint, $D_N$ and $V_X$ terms,
while the differences and paired error retain their original
widths. For the isolated differentiated compact frequency
the extra inner cutoff is constant one on the support of
\eqref{ls:evenann} at $r\ll w_N$: the upper excursion is much
smaller than $w_N$. The bounded number of transition scales
can use the single-scale absolute compact derivative estimate.
Thus the odd integral is unchanged where its cancellation
is needed. The common physical parent in \eqref{ls:oddsum} is
$Z$, of energy at most $C m$. This proves \eqref{ls:innercost}
except for the differentiated weight. Each test uses only
positive bounds on $I$ even if the actual time integral ends
inside the block.

\subsection{Exterior shells with physical upper waves}\label{ls:45}\label{ls:sec:outer}

Outside the cutoff of \eqref{ls:tail-width}, a compact detuning
of size $r$ separates that input from the whole upper parent.
We can therefore keep the upper waves in physical space.
Apart from differentiation or displacement of the weight, we
claim the following bound after summing the upper indices,
\begin{equation}\label{ls:exterior-cost}
               C_j M_B E^2\delta^6
               \qquad\text{on each block } I .
\end{equation}
We prove this on each block including separate restrictions
to subintervals for each upper index. The stronger auxiliary
law \eqref{ls:auxbound} is useful here since it holds already
with denominator $L_0\ge\ep^{-4}$, and
\[
                  L_\delta\ep^7=o(E^2\delta^4).
\]
It is used only to test the two physical upper slots in
the matched integral, after the comparison of Subsection~\ref{ls:43}.

Use the physical pair and its corrections of Lemma~\ref{ls:auxlaw},
polarizing in the two upper masks. In detail, a complex
one-sided mask in a diagonal mass gives the on-plane even
extension of its squared modulus divided by two. The unique
on-plane cubic by division and continuity has the required
reflection symmetry, so the quartic vanishes on the pairing
axes as before. Real currents follow by conjugate averaging.
Applying the diagonal construction to the four polarization
combinations gives the law for a product with different
masks. No estimate on derivatives of the data is used.
In particular we may expand a coefficient depending on the
two upper and two compact spectral variables on the original
relative upper rectangle and on compact cells at scale $r$.
Upper modes are then common over all $r$ at a fixed $N$,
and compact modes common over all participating $N$ at a
fixed $r$. The remaining scalar coefficients have uniform
summable bounds including mode costs. This applies to the
normalized reciprocal $r/(s_U-s_C)$ whenever the gap is at
least $cr$, since positive scaled derivatives of the upper
secant cost $C N^{-2}\lesssim r$. Include the branch signs
in the secants here.

At scale $r$ the compact intervals have width a small fixed
multiple of $r$, with boundedly many possibilities near the
two detunings. A separated compact window has detuning
comparable to $r$ from $a$. In using additional upper
passes at $H\gtrsim N$ in the corrections, a detuning of
this size still gives a gap of at least $cr$ on the common
label and a fixed gap on the other label. Increase $C_1$ in
Subsection~\ref{ls:43} for the finite number of fixed enlargements below.

\subsubsection*{Flux comparisons}
Take a free compact input of norm $A_0$ as in Subsection~\ref{ls:44},
or $A_0=C\delta$ for the actual waves. The endpoint upper
mass bounds use the envelope $E$, even at different times.
The source uses \eqref{ls:auxbound} against the compact primitive
of size $C A_0^2$. For the following comparisons omit the
weight or use its supremum. Its displacement will be treated
in the next subsection.

In the leading term the physical filter $\Theta$ must be
removed. Move its convolution to the compact product as in
Subsection~\ref{ls:15}. Omitting the compact phase increments gives
exactly one since $\Theta$ is one on all the compact differences.
An interpolated increment leaves a soft wave and polynomial
moments of the filter displacement. The leading nonfree compact
coefficients also insert one soft field or its nonlinear flux.
Use \eqref{ls:transcomp} or the child expansion of Subsection~\ref{ls:44}
against one physical upper. With the other upper energy and
the two compact fourth norms the cost per scale after summing
upper waves is $C\ep^5\delta^2 A_0^2$. For this summation the
soft and compact inputs have common masks at fixed mode, and
relative shifts may be arbitrary by the translated product
bound. Expansion of the increments costs a summable sequence
times a fixed polynomial in the displacement. On a nonleading
upper term the original filter may be left in its kernel.

For the upper cubic correction, including transport, use
\eqref{ls:upper:kernel} with spare bracket $P_1$. A linear
exception has the same cost as above. For a growing regular
spare through $C\sqrt H$ first fix $P_1$ and take the upper
square sum over $H\gtrsim P_1^2$ with the same lower pass.
This permits \eqref{ls:mixedrelative} with
$\tau=1/4$ against $P_1^2$ using both labels. The power is
$4-s-1/4$, giving cost $C\ep^{19/4}\delta^2 A_0^2$.
The spare can be in $W$ by Subsection~\ref{ls:9}. Above $c\sqrt H$
use $Y_4\lesssim\ep^2 P_1^{1-s}$, both upper energies at
their instantaneous trial bound in square sum and both compact
fourth norms. Since $H\gtrsim D_0$, summing $P_1^{3-s}$
costs at most $C D_0^{-1/2}$ for $s\ge4$. The result is bounded by
$C D_0^{-1/2}\ep^4\delta^2 A_0^2$. For the upper quartic use
\eqref{ls:upper:pair} on the smaller spare, the larger spare in
supremum and the other upper in energy. In \eqref{ls:quartkern}
the larger spare gives $M^{3+1/2-s}$ and the smaller gives
$J_4^{7/2-s}$ by the improvement in Subsection~\ref{ls:9}. This costs at most $C\ep^5\delta^2 A_0^2$ again.
The geometric sum in $N/H$ precedes the upper square sum as
in Subsection~\ref{ls:17}. These costs over all scales fit
$C E^2\delta^4 A_0^2$ since
\[
 L_\delta (\ep^{19/4}+D_0^{-1/2}\ep^4)\delta^2=o(\delta^6).
\]
Indeed choose $\eta$ last so that $(1-\eta)19/4>4$
and $(1-\eta)\kappa_0/2>4\eta$. Both strict margins
absorb the logarithm.

For the bounded regular spare in the upper cubic take its
$Y_2$ norm $C\delta^2$ by Proposition~\ref{ls:datareg} and
the upper energies in the envelope. The result is
$C E^2\delta^4 A_0^2$ at a single scale. These estimates
also hold for the preliminary applications to enlarged high
passes. In those applications treat their own regular spares
by this same crude estimate.

\subsubsection*{Repeated pairs}
For fixed $r$ repeat a separated physical upper and compact
pair, with frozen compact input $c$ and a compact window
at detuning comparable to $r$. Use the normalized inverse
gap in the preceding identity. The free term after filter
removal is $r$ times the nonnegative product integral.
The preceding estimates and the endpoint bound give
\[
  \left(\sum_{N,\mathrm{windows}}
  \int_{I_N}\|U_N\,\tau_{z_N}g_r^c\|_2^2\frac{\dd t}{L_0}
        \right)^{1/2}\lesssim C_j E\delta^2 A_0/\sqrt r.
\]
Here $I_N$ is an arbitrary subinterval of $I$ and $U_N$ is a
physical weighted upper pass. Only indices participating at
this scale are counted. The assertion holds also for the fixed
enlarged upper passes at $H$ in the cubic corrections.
Indeed when the spare is bounded, the cubic has a singleton
in the measured band and bounded total frequency. Thus
$H\sim N$, with only bounded multiplicity. Apply the
single-scale proof first to the enlarged passes, whether or
not they belong to the original cover. The condition
$r\gtrsim C_1\max(H^{-2},\delta^2)$ persists with a fixed
loss in the implicit constant, allowed in the choice of $C_1$.
This preliminary estimate uses the crude bound on its own
bounded regular spare. One may take the full block for this
positive estimate. The same
bound holds with $A_0=C\delta$ by \eqref{ls:steps}.

Return to the regular-spare error. Pair one separated compact
factor with a large physical factor at $H$ by this bound.
Use the other upper in energy and the spare and compact
companion in fourth norms. There is always such a separated
compact factor by the exterior detuning. Cauchy in $H$ with
the geometric $N/H$ sum gives
\[
       C_j E^2\delta^4 A_0^2\,\delta/\sqrt r ,
\]
summable over $r$. Now repeat all separated pairs simultaneously
with fixed compact input. At each $N$ the separated compact
intervals have bounded overlap over $r$ by their detunings.
Consequently the endpoints sum at cost $C_j E^2\delta^4 A_0^2$
using individual upper suprema and squared restricted compact
data. The sources can pay the logarithmic count directly.
All flux errors have just been summed. Thus \eqref{ls:steps}
gives
\begin{equation}\label{ls:outerpairs}
       \sum_{N,r,i} r\,\mathcal P_I(U_{N,i},g_{ri})^2
                  \lesssim C_j E^2\delta^6
\end{equation}
on the separated cells with boundedly many choices per scale.
The free transfer intersects each observation interval with
the relevant time restriction. It uses the original positive
block bounds. For arbitrary smooth modes with uniform rescaled
seminorms first expand into the common modes specified above
and apply the triangle inequality. There is no sum of
independent estimates for different compact data over $N$.

\subsubsection*{Signed cells}
Cells with two separated compact factors use \eqref{ls:outerpairs}
twice and $|e|\lesssim r$. Else the closer compact velocity
is within a small fraction of $r$ of $a$. The convex weights
of Subsection~\ref{ls:15} give the secant gap. Use the signed identity
of Subsection~\ref{ls:34} with the polarized physical law. For endpoints
where the closer compact wave has detuning $d\lesssim r$,
subdivide it dyadically down to $w_N$ with a bottom of that
width. The compact primitive gains $\sqrt{d/r}$ by the two
lengths. At each fixed ratio the separated window restrictions
and the other compact restrictions sum in squares over $r$
for each $N$ by their detunings, including the single bottom
at that ratio. Use Lemma~\ref{ls:profile} for these compact
suprema and the fixed high modes with the envelope. Thus the
endpoint bound is $C_j E^2\delta^6$. Upper sources can pay
the scale count. Flux replacements were treated above with
the supremum of the weight.

For a compact derivative on $y$, if $z$ is separated at
scale $r$, use the single-scale product, one other upper
energy and \eqref{ls:synbase}. The cost after summing upper
indices is $C_j E^2\delta^6\,\delta/\sqrt r$.
Here the filter on the physical leading density simply
translates both upper waves. For a density correction take
instead its first norm and the compact factors bounded by
$C\|G_*\|_1\|Z_C\|_\infty$ after canceling the primitive
and integrating $y$. The extra factor $\ep$ in the nonleading
masses pays for all scales. These estimates also apply on the
exchanged chart.

Where $y$ alone is isolated take even annuli as in
\eqref{ls:evenann}, with triple cutoff $\lambda((v(z)-a)/r)$.
They are inserted in the exterior complement before forming
its ordinary shells, starting at a sufficiently large constant
times $w_N$. On these annuli the inner cutoff vanishes by
the $y$ detuning, and the remaining partition has $z$ separated
or lies on boundedly many transition scales at each $N$.
On transition scales use the single-scale absolute argument
of Subsection~\ref{ls:34} with the individual upper mass bounds summed
in $N$. In the inverse secant the curvature approximation
of Subsection~\ref{ls:35} now has relative errors
\[
                O(r),\qquad O(N^{-2}/r),\qquad O(|v(z)-a|/r).
\]
Indeed first replace $s_U$ by $a$, then $a$ by $v(z)$ and
use Taylor expansion on the compact secant, suppressing the
common label. The bounds hold with scaled derivatives at
the indicated scales. The first two errors sum geometrically
at each $N$ against the individual upper suprema. For the
last subdivide in $z$ at detuning $d$ down to $w_N$.
On the bottom use $O(w_N/r)$ as for the second error.
Above it use the one-scale product at $d$ with common compact
masks over the participating $N$. The double sum costs
$\sum_{r\gtrsim d\gtrsim\delta^2}(d/r)\delta/\sqrt d\lesssim1$.

Freezing the $y$ amplitude and source as in Subsection~\ref{ls:35}
gives the odd kernel \eqref{ls:odd-kernel}, which satisfies
\eqref{ls:oddw}. Its $z$ wave at $Y$
costs $C\|Z_C\|_\infty$ by \eqref{ls:cellkern}. The upper leading
density has a common majorant for all $r$ at fixed mode and
$N$, namely the absolute filter kernel on the product of
the two fixed upper passes in absolute value. Therefore use
$\sum_r w(r|X-Y|)\lesssim1$ before integrating that majorant
in $X$ and summing in $N$. The result is bounded at time
$t$ by $C_j E^2\|G_*(t)\|_1\|Z_C(t)\|_\infty$. Its average
is at most $C_j E^2\delta^6$. This proves \eqref{ls:exterior-cost} with the weight in
supremum. We still have to estimate its derivative and
displacement.

\subsection{The translated weight and conclusion of the proof}\label{ls:46}
\label{ls:sec:combination}

The constant weight in \eqref{ls:signedtail1} has zero
derivative and is invariant under translation. For the
translated primitive in \eqref{ls:signedtail2}, two terms remain.
Keep the convolution and translation in $B_N$, allowing both to
depend on the upper index. The first term comes from the last
line of \eqref{ls:weighted-pair-identity} and has the form
\begin{equation}\label{ls:weightlast}
          ((B_N)_t E_U+(B_N)_X J_U)\mathcal I E_C
\end{equation}
with the divided multiplier of Subsection~\ref{ls:34} and
either upper law. For the second, removing $\Theta$
in the exterior terms of Subsection~\ref{ls:45} replaces $B_N(X)$ by
$B_N(X+u)$ in some terms. Use
\begin{equation}\label{ls:weight-displacement}
             B_N(X+u)-B_N(X)=u\int_0^1(B_N)_X(X+\theta u)\dd\theta .
\end{equation}
All required moments of $\check\Theta$ are finite. In the
part involving only the compact phase increment the weight
itself was kept in supremum.

In \eqref{ls:weightlast} the spatial derivative gives the
translated filtered $q$ density up to orientation. The time
derivative gives the negative flux with the same orientation
and a primitive of $S_{q,j}$. The latter has averaged supremum
at most $C_j\ep^{8+\nu_q}$ on $J$ by \eqref{ls:qstrict}.
The compact primitive factor after cancellation has supremum
summed over cells at a fixed scale at most $C_j\delta^2$ at
every time by \eqref{ls:compactprimitive}. For the displacement
in \eqref{ls:weight-displacement} use the instantaneous suprema $C\delta$ of the
two compact waves, by their spectral energies on a fixed
compact set, and the bounded multiplier $e/(s_U-s_C)$.
For a spectral mode this applies also after translation.
These bounds allow logarithmic counts in $r$ and on the
finite inner range of $N$ whenever a strict power is gained.

\subsubsection*{Local terms from the opposite current}
For each inner $N,r$ first sum the compact suprema at the
actual time. The remaining upper density and flux factors
admit the common majorant $C(K_{b_r}*|Z|)^2$ up to polynomial
mode costs. Indeed the deformed coefficients have bounded
suprema with the requisite scaled derivatives by \eqref{ls:phasea} and
Subsection~\ref{ls:42}, and the added flux has bounded coefficient $V$.
Use the two displacement integrations after estimating the
physical products over $J$. The coefficients of the $q$ law
are fixed over $J$ as well. We need a strict gain over
$\ep^8$ before the compact supremum factor.
\begin{itemize}
\item With two leading $q$ waves use Subsection~\ref{ls:41} on each
product at the fixed gap with either upper sign, giving
$C_j\ep^{8+2\nu_1'}$. For a $q$ cubic take a strict product
on its mark, an unrestricted product on a second input and
a spare supremum. The bound is $C_j\ep^{8+\nu_1'}$ with
summable kernels. If the complementary inputs are unbounded
they are both large, so the unrestricted decay and the spare
decay absorb the kernel.
\item For a $q$ quartic or quintic use the estimates of
Subsection~\ref{ls:39} with the individual upper trial energies. Four
regular fourth norms and two upper energies already cost
$O(\ep^{10})$. With one exception use its fixed-gap product,
two regular fourth norms, an energy and a spare. With two or
more use two fixed-gap products and spares. At a large lower
maximum take the two comparable largest regular waves in
decaying norms, as in Subsection~\ref{ls:39}. Thus all these costs are
strict without use of the unknown $X_j$.
\end{itemize}
The source primitive against the two upper factors can use
their instantaneous energies, since it is already strict.
The number of inner dyads and widths is $O(L_\delta^2)$
in total. None of these arguments uses the strict product
on an individual short block.

On the exterior use the identical placements with the physical
upper waves and Proposition~\ref{ls:strictupper} on the two
leading products. For the leading upper density or flux the
translations from the fixed filter are common to the two
uppers, and the free secant can be expanded on the full
parent. For corrections the two upper slots are taken at
their actual comparable scale $H$. Use the same products
there with the enlarged passes of both labels and the
summable spare weights of Subsection~\ref{ls:39}. The upper sum uses
Cauchy on translated products or the two upper energies at
the actual time. The latter sum costs $C\ep^2$, since in
this weighted test the time interval is common and the
remaining lower suprema are invariant under a common
translation. Any internal displacements of the lower
$q$ law are from its own kernel. This proves the same
strict cost in the entire upper sum per exterior scale.
It also covers the segment integral of the translated
density in the filter displacement. Thus with $\eta$ chosen
last both deferred terms are $o(C_j\delta^{10})$, which
suffices since $E\ge\delta$.

\subsubsection*{Summation and choice of parameters}
Sum \eqref{ls:innercost} and \eqref{ls:exterior-cost} with
weights $L_0/T_*$, whose sum is at most $\ell$.
Add \eqref{ls:bottom-cost}, the fixed-mask comparisons of
Subsection~\ref{ls:43}, and the bounds just proved for
\eqref{ls:weightlast} and \eqref{ls:weight-displacement}.
Using $E\ge\delta$ gives the following costs,
\[
 \begin{aligned}
 B_N=1\qquad &C\delta^6\big(\ell E^2+o(\delta^2)\big)
                  \lesssim(\ell+o(1))E^2\delta^6,\\
 \text{translated primitive}\qquad &C_j E^2\delta^8 .
 \end{aligned}
\]
The first estimate is uniform for separate time endpoints
because only the upper mass suprema and positive block
bounds were used in handling such endpoints. Absolute values
are taken after time integration of each signed term.
This yields \eqref{ls:signedtail1}--\eqref{ls:signedtail2}.

For fixed $a,s$, first choose the gaps, finite enlargements and preliminary
strict gains. Make the moderate subdivision choices of
Subsection~\ref{ls:29}, then take $\kappa_0$ small enough for the finite
moderate losses and $3\kappa_0<\nu_1$. Take the separate
tail $\beta$ sufficiently small compared with $\kappa_0$
and the fixed gains of Subsections~\ref{ls:11} and~\ref{ls:18}. Finally take
$\eta$ smaller than required by each strict comparison.
For example, substituting $B=\ep^{-\beta}$, $\ep=\delta^{1-\eta}$
and $N\le\delta^{-1}$ gives the following three estimates,
the last of which controls the extra term in \eqref{ls:cubicpaircost}.
\[
 \begin{aligned}
 B^{-\gamma_s}\ep^8=o(\delta^8)
    &\quad\text{if}\quad (1-\eta)\beta\gamma_s>8\eta,\\
 N B^{-\gamma_s}\ep^7=o(\delta^6)
    &\quad\text{if}\quad (1-\eta)\beta\gamma_s>7\eta,\\
 N^2\ep^8 B^{3-s}=o(\delta^6)
    &\quad\text{if}\quad (1-\eta)\beta(s-3)>8\eta .
 \end{aligned}
\]
A fixed polynomial in
$L_\delta$ preserves each strict gain by decreasing it.
All leading terms in the pressure iteration and the opposite
interaction have constants $C2^{Cj}$ before iteration,
and the two iterations use only polylogarithmic levels.

\begin{proof}[Proof of Theorem~\ref{thm:lifespan}]
The two signed estimates \eqref{ls:signedtail1} and
\eqref{ls:signedtail2} give the upper mass bound \eqref{ls:tail-mass}
in Proposition~\ref{ls:tailimp}. For the moderate bands use
\eqref{ls:modinc} of Proposition~\ref{ls:moderateinc}, and for
the fixed low bands use \eqref{ls:low-energy}. The implications are
\[
 \begin{gathered}
 \underbrace{\eqref{ls:low-energy}}_{\text{low}},\qquad
 \underbrace{\eqref{ls:modinc}}_{\text{moderate}},\qquad
 \underbrace{\eqref{ls:signedtail1},\ \eqref{ls:signedtail2}}_{\text{upper tail}}
 \\[2pt]
 \xRightarrow{\ \text{Proposition~\ref{ls:tailimp}}\ }
 \eqref{ls:target}
 \xRightarrow{\ \text{Proposition~\ref{ls:red}}\ }
 \mathcal T_s(\delta)\ge b\,\mathcal L(\delta).
 \end{gathered}
\]
Indeed, the remainder in \eqref{ls:target} is uniform in the
trial solution and $J$. With $T_*=\delta^{-6}$, iteration on
intervals of length $c_0T_*$ in Proposition~\ref{ls:red} gives
\[
 \sup_{t\le A T_*} X(t)\lesssim_{A,a,s}\delta,\qquad
 \sup_{t\le b\mathcal L(\delta)} X(t)
       \lesssim_{a,s}\delta^{1-\eta/2}
\]
for each fixed $A>0$ and sufficiently small $\delta$.
This proves both high norm estimates with $\theta=\eta/2$,
as well as positivity and persistence as in Proposition~\ref{ls:red}.
Proposition~\ref{ls:weakmoment} gives the $H^r$ bound for $0\le r<1$
on the entire interval by \eqref{ls:weakone}. As in
Proposition~\ref{ls:red}, these bounds pass to $H^s$ data by
approximation.
\end{proof}
\endgroup
\addtocontents{toc}{\protect\proofcontents{thm:breaking}{Compressive instability}}
\section{A carrier with a contracting acoustic ray}\label{sec:pump}

From here on, $c$ denotes the ion sound speed and $a$ the amplitude
of the packet. We use $\|(n,u)\|_s$ as in Section~\ref{sec:intro}
for the product Sobolev norm. In estimates on individual fields and
frequency components, $\|\cdot\|_2$ denotes the spatial $L^2$ norm.

Theorem~\ref{thm:conditional} reduces Theorem~\ref{thm:breaking} to
three estimates. The first two concern a smooth reference solution
and its characteristics. The third controls the difference between
the two solutions on each interval $[0,t]\subset[0,T]$ on which the
perturbed solution is smooth and $\sup_{0\le\tau\le t}A(\tau)\le\eta_0$.

\begin{center}
\small
\begin{tabularx}{\linewidth}{@{}cXlr@{}}
\toprule
Section & Step in the proof of Theorem~\ref{thm:breaking} & Estimate & Start p.\\
\midrule
\ref{sec:pump} & Contraction of neighboring right-going rays & \eqref{eq:pump-jac} & \pageref{sec:pump}\\
\ref{sec:compression} & Breakdown by Riccati comparison under (A1)--(A3) & \eqref{eq:break-deadline} & \pageref{sec:compression}\\
\ref{sec:compact} & Control of the constrained carrier and mean modes & \eqref{eq:cm-long} & \pageref{sec:compact}\\
\ref{sec:comparison} & Exterior energy estimate across the frequency cutoff & \eqref{eq:ext-diff} & \pageref{sec:comparison}\\
\ref{sec:unseeded-propagation} & Exact reference solution for (A1) and (A2) & \eqref{eq:un-exact} & \pageref{sec:unseeded-propagation}\\
\ref{sec:constrained-comparison} & Weighted $L^2$ estimate for the perturbation & \eqref{eq:physical-prefix-loss} & \pageref{sec:constrained-comparison}\\
\ref{sec:conclusion} & Verification of (A3) and the upper bound on $T_{\max}$ & \eqref{eq:finish-d}, \eqref{eq:finish-bound} & \pageref{sec:conclusion}\\
\bottomrule
\end{tabularx}
\end{center}

The first step in proving Theorem~\ref{thm:breaking} is to construct a
small wave packet that brings neighboring right-going characteristics
exponentially close. The initial slopes satisfy
$\|\partial_x R_\pm(0)\|_\infty\lesssim_{c,s}\delta$, so the compression
must accumulate over time. For a smooth reference solution
$(\rho_0,u_0)$ of \eqref{eq:ep}, differentiate the characteristic
equation in the initial position $\alpha$ to obtain
\begin{equation}\label{eq:packet-target}
 \begin{aligned}
 \dot X_0(t,\alpha)&=c+u_0(t,X_0(t,\alpha)),&
 X_0(0,\alpha)&=\alpha,\\
 J_0(t,\alpha)&=\partial_\alpha X_0(t,\alpha),&
 \partial_t\log J_0(t,\alpha)&=\partial_xu_0(t,X_0(t,\alpha)).
 \end{aligned}
\end{equation}
Thus $J_0$ measures the separation of the rays per unit initial
separation. By \eqref{eq:packet-target}, even a small negative average
of $\partial_xu_0$ can make $J_0$ very small. In the proof of
Theorem~\ref{thm:conditional}, the quadratic coefficient in the
Riccati equation \eqref{eq:ray-riccati} for a perturbation of the
reference is comparable to $J_0^{-2}$ along the perturbed ray.

We seek a packet of amplitude $a$ and width $a^{-1}$ for which,
on a fixed interval of initial labels,
\begin{equation}\label{eq:packet-goal}
 \begin{aligned}
 \|(\rho_0(0)-1,u_0(0))\|_s&\lesssim\sqrt a,&
 J_0(t,\alpha)&\sim e^{-\lambda t},\\
 \lambda&=\lambda_0a^3,\quad \lambda_0>0,&
 0\le t\le T&=\frac{B}{\lambda}\log\frac1a .
 \end{aligned}
\end{equation}
Indeed, for fixed $B>0$, \eqref{eq:packet-goal} gives
\begin{equation}\label{eq:packet-gain}
 J_0(T,\alpha)\sim a^B,\qquad
 \int_0^T J_0(t,\alpha)^{-2}\,dt
       \sim \frac{a^{-2B}-1}{2\lambda}.
\end{equation}
By \eqref{eq:packet-gain}, a slope perturbation of size
$\lambda a^{2B}$ already gives an order-one product with this
integral. Theorem~\ref{thm:conditional} takes a sufficiently large
fixed multiple of that slope. The time in \eqref{eq:packet-goal}
then accounts for the exponent in Theorem~\ref{thm:breaking},
\[
 a\sim\delta^2
 \quad\Longrightarrow\quad
 T\sim a^{-3}\log(1/a)\sim\delta^{-6}\log(1/\delta).
\]

Here we construct an approximate solution $(\rho_B,u_B)$ and derive
\eqref{eq:packet-goal} for its rays. Theorem~\ref{thm:exact-reference}
transfers the contraction to the exact solution with the same initial
data. The additional perturbation of $R_+$ is introduced in
Section~\ref{sec:compression} and estimated in
Section~\ref{sec:constrained-comparison}.

\subsection{Choice of the carrier frequency and speed}

By \eqref{eq:lf-branches}, a packet centered at $p>0$ on the positive
branch travels to leading order at speed $F'(p)$. Along a ray of
speed $c$, the displacement relative to its envelope, measured in
units of the packet width, is $a(c-F'(p))t$. To keep the ray in the
packet on the time scale \eqref{eq:packet-goal}, we take the
frequency $p$ of \eqref{ls:early-match}. In the present notation
\begin{equation}\label{eq:packet-speed}
 F'(p)=c,\qquad
 F(k)=kA(k),\quad A(k)=\sqrt{c^2+L_k},\quad L_k=(1+k^2)^{-1}.
\end{equation}
The phase speed will enter the harmonic equations. Writing $P=A(p)$,
we obtain
\begin{equation}\label{eq:packet-root}
 F'(p)=\frac{c^2+L_p^2}{P}=c
 \quad\Longleftrightarrow\quad
 L_p^3+2c^2L_p-c^2=0 .
\end{equation}
The polynomial is strictly increasing and changes sign between $0$
and $1/2$. Thus $p>1$ is unique. To evaluate the signs of the
coefficients below, eliminate $c^2$ using \eqref{eq:packet-root}.
With $r=p^2-1>0$ this gives
\begin{equation}\label{eq:packet-r}
 L_p=\frac1{r+2},\qquad c^2r(r+2)^2=1,\qquad
 P=c(r+1),\qquad cP=c^2+L_p^2 .
\end{equation}
In particular $P>c$. The phase crosses the ray even though the envelope
travels with it.

The first harmonic has zero angular mean. Its square generates a mean
velocity of order $a^2$. A variation on the scale $a^{-1}$ then
gives a velocity gradient of order $a^3$, as required in
\eqref{eq:packet-goal}. We allow the envelope speed to vary by
$O(a^2)$ to balance this mean velocity. The first dispersive
correction is also quadratic,
\begin{equation}\label{eq:packet-curvature}
 \begin{aligned}
 F(p+a\xi)&=F(p)+ca\xi+d_2a^2\xi^2+O(a^3|\xi|^3),\\
 d_2&=\tfrac12F''(p)
 =-\frac{\sqrt r(3r+2)}{2(r+1)^{3/2}(r+2)^2}<0 ,
 \end{aligned}
\end{equation}
by \eqref{eq:packet-r}. We therefore look for a stationary envelope
in the coordinates
\begin{equation}\label{eq:packet-vars}
 \begin{aligned}
 V&=c+\nu a^2,& z&=x-Vt,& y&=az,\\
 \Omega&=F(p)-Vp+\omega a^2,&
 \theta&=pz-\Omega t=px-(F(p)+\omega a^2)t .
 \end{aligned}
\end{equation}
The envelope equation will fix $\omega$. We leave $\nu$ free until
we compute the mean velocity of the characteristics.

\subsection{The equations for the harmonics}

Let $U=(n,u)^{\mathsf T}$ as in Section~\ref{sec:intro}. Since
$\partial_x=p\partial_\theta+a\partial_y$ and
$\partial_t=-V\partial_x-\Omega\partial_\theta$ on a profile,
\eqref{eq:ep} becomes
\begin{equation}\label{eq:packet-local}
 \begin{aligned}
 0&=-\Omega\partial_\theta U+
 (p\partial_\theta+a\partial_y)(\mathcal F-VU),\\
 0&=-(p\partial_\theta+a\partial_y)^2\phi+e^\phi-1-n,\\
 \mathcal F&=\binom{u+nu}{u^2/2+c^2\log(1+n)+\phi}.
 \end{aligned}
\end{equation}
We seek real profiles, periodic in $\theta$ and decaying in $y$.
For $g=\sum_{\ell\in\mathbb Z}g_\ell(y)e^{\mathrm i\ell\theta}$ write
$[g]_\ell=g_\ell$. The action of $D=-\mathrm i\partial_x$ is
\[
 [Dg]_\ell=(\ell p+aD_y)g_\ell,\qquad D_y=-\mathrm i\partial_y .
\]
This accounts for the frequency $k_\ell=\ell p+aD_y$ in each
multiplier. In the coefficient equations we use the formal expansion
\begin{equation}\label{eq:packet-symbol}
 M(k_\ell)g_\ell
 =\sum_{d\ge0}a^d\frac{M^{(d)}(\ell p)}{d!}D_y^d g_\ell .
\end{equation}
The residuals will be estimated directly in \eqref{eq:packet-local}.

The elliptic equation first yields
\begin{equation}\label{eq:packet-ell}
 \phi_\ell=L_{k_\ell}n_\ell-
       L_{k_\ell}[e^\phi-1-\phi]_\ell .
\end{equation}
Separating this linear part from the flux gives
\begin{equation}\label{eq:packet-flux}
 \mathcal F_\ell=
 \begin{pmatrix}0&1\\ A(k_\ell)^2&0\end{pmatrix} [U]_\ell+Q_\ell,\qquad
 Q_\ell=
 \binom{[nu]_\ell}
 { [u^2/2+c^2(\log(1+n)-n)]_\ell+\phi_\ell-L_{k_\ell}n_\ell } .
\end{equation}
Here we use the density coefficient as the amplitude. Since $h=n+O(n^2)$, the matrix in \eqref{eq:packet-flux} is the
one in \eqref{eq:lf-linear}. Its right eigenvectors with this
normalization and their dual rows are
\[
 r_\sigma(k)=\binom{1}{\sigma A(k)},\qquad
 l_\sigma(k)=\tfrac12(1,\sigma/A(k)),\qquad
 l_\sigma r_{\sigma'}=\mathbf1_{\sigma=\sigma'} .
\]
Thus $b_{\sigma,\ell}=l_\sigma(k_\ell)[U]_\ell$ is the
$\ell$th harmonic of the density variable $w_\sigma$ in
\eqref{ls:early-convert}, and
$[U]_\ell=\sum_\sigma r_\sigma(k_\ell)b_{\sigma,\ell}$.
For $\ell\ne0$ divide the first row of \eqref{eq:packet-local} by
$\mathrm i\ell$. For $\ell=0$, decay in $y$ gives
$[\mathcal F-VU]_0=0$. Applying $l_\sigma$ to \eqref{eq:packet-flux}
in these two equations yields
\begin{equation}\label{eq:packet-rows}
 \begin{cases}
 \displaystyle
 \left(\frac{\sigma F(k_\ell)-Vk_\ell}{\ell}-\Omega\right)b_{\sigma,\ell}
 +\frac{k_\ell}{\ell}\,l_\sigma(k_\ell)Q_\ell=0,
       &\ell\ne0,\\[6pt]
 \big(\sigma A(k_0)-V\big)b_{\sigma,0}+l_\sigma(k_0)Q_0=0,
       &\ell=0 .
 \end{cases}
\end{equation}
At $a=0$ the two diagonal coefficients are, respectively,
\begin{equation}\label{eq:packet-divisors}
 p\big(\sigma A(\ell p)-P\big),\qquad \sigma A(0)-c .
\end{equation}
Since $A(0)>c$ and $A$ decreases strictly on $(0,\infty)$, the only
zeros in \eqref{eq:packet-divisors} are $(\sigma,\ell)=(+,1),(+,-1)$.
All other coefficients are bounded away from zero uniformly in $\ell$.

\subsection{The mean, the second harmonic and the envelope}

We compute the NLS coefficient at the frequency \eqref{eq:packet-speed}
to determine whether a localized stationary envelope is possible.
For the wave packet expansion at a general nonzero carrier frequency,
see Liu and Pu \cite{LP}.
By \eqref{eq:packet-divisors} and \eqref{eq:packet-ell} the degree-one
terms must have the form
\begin{equation}\label{eq:packet-first}
 \begin{pmatrix}n\\u\\\phi\end{pmatrix}
 =a\begin{pmatrix}1\\P\\L_p\end{pmatrix}
    (f(y)e^{\mathrm i\theta}+\overline{f(y)}e^{-\mathrm i\theta})
       +O(a^2).
\end{equation}
The square of the parenthesis has harmonics $0,2,-2$, with respective
coefficients $2|f|^2,f^2,\overline f^{\,2}$. Hence we write
\begin{equation}\label{eq:packet-quadratic}
 \begin{aligned}
 [(n,u,\phi)]_0&=a^2|f|^2(m,W,m-L_p^2)+O(a^3),\\
 [(n,u,\phi)]_2&=a^2 f^2(N_2,U_2,\Phi_2)+O(a^3).
 \end{aligned}
\end{equation}
The mean potential follows from \eqref{eq:packet-ell} since
$L_0=1$ and $[\phi^2/2]_0=a^2 L_p^2|f|^2+O(a^3)$.

The mean travels with the envelope. Substituting
\eqref{eq:packet-first}--\eqref{eq:packet-quadratic} in
$[\mathcal F-VU]_0=0$ and using \eqref{eq:packet-r} gives
\begin{equation}\label{eq:packet-mean}
 \begin{aligned}
 -cm+W+2P&=0,\\
 -cW+(1+c^2)m+P^2-c^2-L_p^2&=0,
 \end{aligned}
 \qquad
 \begin{aligned}
 m&=-2cP-L_p+L_p^2\\
  &=-P(P+c),\\
 W&=cm-2P .
 \end{aligned}
\end{equation}
At the second harmonic the leading speed is the phase speed
$V+\Omega/p=P+O(a^2)$. The same substitution in
\eqref{eq:packet-local} gives
\begin{equation}\label{eq:packet-second}
 \begin{aligned}
 -PN_2+U_2+P&=0,\\
 -PU_2+c^2N_2+\Phi_2+\tfrac12(P^2-c^2)&=0,\\
 \Phi_2&=L_{2p}(N_2-L_p^2/2).
 \end{aligned}
\end{equation}
In particular,
\[
 U_2=P(N_2-1),\qquad
 N_2=\frac{P^2+L_p/2-L_{2p}L_p^2/2}{L_p-L_{2p}},
 \qquad L_p-L_{2p}>0 .
\]

We now compute the coefficient of $a^3|f|^2f$ in $Q_1$.
The pairs of angular indices are $(0,1)$ and $(2,-1)$ and their
permutations. The three permutations of $(1,1,-1)$ contribute to the
cubic terms. By \eqref{eq:packet-flux}--\eqref{eq:packet-second},
the individual coefficients are
\begin{equation}\label{eq:packet-cubic}
 \begin{aligned}
 nu &\quad\longmapsto\quad W+U_2+P(m+N_2),\\
 u^2/2 &\quad\longmapsto\quad P(W+U_2),\\
 c^2\big(\log(1+n)-n\big)
    &\quad\longmapsto\quad c^2(1-m-N_2),\\
 \phi-L(D)n
    &\quad\longmapsto\quad
       -L_p\big[L_p(m-L_p^2+\Phi_2)+L_p^3/2\big].
 \end{aligned}
\end{equation}
In the last line the two terms inside the brackets come from
$\phi^2/2$ and $\phi^3/6$ in \eqref{eq:packet-ell}.
The nonlinear term in the $(+,1)$ equation of \eqref{eq:packet-rows}
therefore has leading part $a^3\Gamma |f|^2 f$, where the row
$p\,l_+(p)=p(P,1)/(2P)$ applied to \eqref{eq:packet-cubic} gives
\begin{equation}\label{eq:gamma}
 \begin{aligned}
 \frac{\Gamma}{p}
 &=\frac{2P(W+U_2)+L_p(m+N_2)+c^2-L_p^2(m+\Phi_2)+L_p^4/2}{2P}\\
 &=\frac{c[3(r+2)^3-8]}{12r(r+2)^2}>0 .
 \end{aligned}
\end{equation}

For the linear term, \eqref{eq:packet-curvature}--\eqref{eq:packet-vars}
give
\[
 F(k_1)-Vk_1-\Omega
 =a^2(d_2D_y^2-\omega)
  +a^3\big(F'''(p)D_y^3/6-\nu D_y\big)+O(a^4).
\]
Since $b_{+,1}=af+O(a^2)$, the $(+,1)$ equation of
\eqref{eq:packet-rows} at order $a^3$ is the stationary focusing
nonlinear Schr\"odinger equation
\begin{equation}\label{eq:packet-stationary}
 d_2 f''+\omega f-\Gamma|f|^2 f=0,\qquad
 d_2<0,\quad\Gamma>0 .
\end{equation}
The detuning $\nu$ does not enter this equation. To select a positive
even solution of \eqref{eq:packet-stationary} with $f(0)=1$, multiply by $2f'$
and use decay at infinity. We obtain
\begin{equation}\label{eq:bright}
 \begin{aligned}
 d_2(f')^2+\omega f^2-\tfrac12\Gamma f^4&=0,&
 \omega&=\Gamma/2,\\
 (f')^2&=\mu^2 f^2(1-f^2),&
 \mu&=\sqrt{-\omega/d_2},\qquad
 f(y)=\operatorname{sech}(\mu y).
 \end{aligned}
\end{equation}
The signs in \eqref{eq:gamma} and \eqref{eq:packet-curvature}
permit this localized solution. In \eqref{eq:packet-vars}, the
normalization $f(0)=1$ fixes the frequency correction $\omega$
by \eqref{eq:bright}. We will choose the speed correction $\nu$
to keep a right-going ray on the decreasing side of $f$.

\subsection{Construction to any fixed order}

To compare the packet with a solution of \eqref{eq:ep}, we use the
exact decaying potential for its density. Thus the only error to be
estimated is the pair
\begin{equation}\label{eq:packet-residual}
 \mathcal R(U)=\partial_t U+\partial_x\mathcal F(n,u,\phi),
 \qquad -\phi_{xx}+e^\phi=1+n .
\end{equation}
A pointwise error of order $a^K$ localized on the scale $a^{-1}$
costs $a^{K-1/2}$ in $L^2_x$, since $dx=dy/a$ at fixed $t$.

\begin{proposition}[Finite-order localized profiles]\label{prop:profiles}
Fix $c>0$, $\nu\in\mathbb R$ and an integer $K\ge4$.
There are smooth real profiles, periodic in $\theta$ and exponentially
decaying in $y$, with leading terms
\eqref{eq:packet-first}--\eqref{eq:packet-quadratic} and
\eqref{eq:bright}. Their evaluation in \eqref{eq:packet-vars}
satisfies, for each fixed $s\ge0$,
\begin{equation}\label{eq:packet-order}
 \sup_t\|U(t)\|_s\lesssim_{K,s}\sqrt a,\qquad
 \sup_t\|\mathcal R(U)(t)\|_s\lesssim_{K,s}a^{K-1/2}.
\end{equation}
\end{proposition}

\begin{proof}
\emph{Powers of the amplitude.}
The two exceptional modes in \eqref{eq:packet-divisors} start at
order $a$. The other modes are forced by quadratic products.
Moreover, the product of two first harmonics has zero projection
on $\ell=\pm1$. By \eqref{eq:packet-ell} we can therefore factor out
the first possible powers,
\begin{equation}\label{eq:packet-normalize}
 \begin{aligned}
 b_{\sigma,\ell}&=
 \begin{cases}
 aH_\ell,&\sigma=+,\ |\ell|=1,\\
 a^2G_{\sigma,\ell},&\text{otherwise},
 \end{cases}\\
 \phi_\ell-L_{k_\ell}n_\ell&=
 \begin{cases}
 a^3\psi_\ell,&|\ell|=1,\\
 a^2\psi_\ell,&|\ell|\ne1 .
 \end{cases}
 \end{aligned}
\end{equation}
In \eqref{eq:packet-rows} divide the two exceptional equations by
$a^3$ and all others by $a^2$. Divide \eqref{eq:packet-ell} by the
corresponding power in the second line of \eqref{eq:packet-normalize}.
There are no negative powers left. Indeed for $|\ell|=1$,
\begin{equation}\label{eq:packet-linear-series}
 \begin{aligned}
 \frac1{a^2}\left(\frac{F(k_\ell)-Vk_\ell}{\ell}-\Omega\right)
 &=d_2D_y^2-\omega-\frac{\nu a}{\ell}D_y\\
 &\quad+\sum_{d\ge1}a^d
 \frac{F^{(d+2)}(\ell p)}{\ell(d+2)!}D_y^{d+2}.
 \end{aligned}
\end{equation}
Here the constant and linear terms before division cancel by
\eqref{eq:packet-speed} and \eqref{eq:packet-vars}.

\emph{The equations at degree $j$.}
Write the normalized unknowns as
$\mathcal U=(H,G,\psi)=\sum_{j\ge0}a^j\mathcal U_j$.
The component of $\mathcal U_0$ at $(+,1)$ is $f$.
At degree zero, for a given $H$, the other equations are solved in
the order
\begin{equation}\label{eq:packet-elimination}
 \big(\psi_\ell\big)_{|\ell|\ne1}
 \quad\longrightarrow\quad G
 \quad\longrightarrow\quad \big(\psi_\ell\big)_{|\ell|=1}.
\end{equation}
In fact the first equations use $[\phi^2/2]_\ell$ at degree two.
The second use \eqref{eq:packet-divisors} and the quadratic flux,
and the last use $[\phi^2/2+\phi^3/6]_{\pm1}$ at degree three.
Equations \eqref{eq:packet-mean}--\eqref{eq:packet-cubic} are precisely
these substitutions. The remaining equation, multiplied by $-1$,
is \eqref{eq:packet-stationary}.

For $j\ge1$, the terms containing $\mathcal U_j$ are the
linearization of the degree-zero equations. Indeed for a product,
\[
 [a^j]\prod_{i=1}^q g_i
 =\sum_{i=1}^q ([a^j]g_i)\prod_{k\ne i}([a^0]g_k)
   +\sum_{\substack{j_1+\cdots+j_q=j\\0\le j_i<j}}
                    \prod_{i=1}^q([a^{j_i}]g_i),
\]
where $[a^j]$ denotes the coefficient of $a^j$.
After \eqref{eq:packet-elimination}, the new coefficient
$f_j=[a^j]H_1$ satisfies
\begin{equation}\label{eq:packet-linearized}
 \begin{aligned}
 \mathcal L_+\Re f_j&=\Re g_j,&
 \mathcal L_+&=d_2\partial_y^2+\omega-3\Gamma f^2,\\
 \mathcal L_-\Im f_j&=\Im g_j,&
 \mathcal L_-&=d_2\partial_y^2+\omega-\Gamma f^2 .
 \end{aligned}
\end{equation}
Here $g_j$ depends only on $\mathcal U_0,\ldots,\mathcal U_{j-1}$.
The coefficients $3$ and $1$ follow from
$D(|f|^2f)[v]=3f^2\Re v+\mathrm i f^2\Im v$ at real $f$.

\emph{Translation and phase.}
The kernels of \eqref{eq:packet-linearized} come from translating
$f$ and multiplying it by a constant phase. To fix both choices,
impose reality and invariance under $(y,\theta)\mapsto(-y,-\theta)$,
\begin{equation}\label{eq:packet-reversal}
 g_{-\ell}(y)=\overline{g_\ell(y)},\qquad
 g_\ell(-y)=\overline{g_\ell(y)}\qquad(y\in\mathbb R).
\end{equation}
These relations are preserved by \eqref{eq:packet-ell} and
\eqref{eq:packet-rows}. Indeed $D_y$ commutes with
$g(y)\mapsto\overline{g(-y)}$, while conjugation and
$\ell\mapsto-\ell$ change the signs of $k_\ell$ and $\ell$
together. Thus $\Re f_j$ is even and $\Im f_j$ is odd.
Differentiating \eqref{eq:packet-stationary} gives
\begin{equation}\label{eq:packet-kernels}
 \ker_{L^2}\mathcal L_+=\mathbb R f',\qquad
 \ker_{L^2}\mathcal L_-=\mathbb R f,\qquad
 \sigma_{\rm ess}(\mathcal L_\pm)=[\omega,\infty)
\end{equation}
on real functions. The Wronskian of two decaying solutions is zero,
and the potentials differ from $\omega$ by exponentially decaying
functions. Since $f'$ is odd and $f$ is even, \eqref{eq:packet-kernels}
gives unique inverses on the required subspaces. Exponential decay
follows by writing
\[
 (d_2\partial_y^2+\omega)^{-1}g
 =\frac{1}{2\mu|d_2|}\,e^{-\mu|\cdot|}*g
\]
and moving the decaying potentials to the right in
\eqref{eq:packet-linearized}. Back substitution in
\eqref{eq:packet-elimination} uses no derivatives of $f_j$.
This completes the recursion. At each degree only finitely many
angular harmonics occur.

\emph{Physical error.}
Truncate the reconstructed $(n,u,\phi)$ through degree $K-1$.
The coefficients of both equations in \eqref{eq:packet-local}
vanish through that degree. For each fixed integer $q\ge0$,
\[
 \left|\partial_x^q
   \binom{\partial_t U+\partial_x\mathcal F}
         {-\partial_x^2\phi+e^\phi-1-n}\right|
 \lesssim_{K,q}a^K e^{-\eta|y|},\qquad \eta>0 ,
\]
by Taylor's formula and $\partial_x=p\partial_\theta+a\partial_y$.
At fixed $t$,
\begin{equation}\label{eq:packet-scale}
 \|a^j g(a(x-Vt))e^{\mathrm i\ell\theta}\|_2
     =a^{j-1/2}\|g\|_2 .
\end{equation}
If $\phi^{[K-1]}$ denotes the truncated potential and $\phi$ the
exact one, subtraction of the elliptic equations gives
\begin{equation}\label{eq:packet-ell-error}
 \begin{aligned}
 (-\partial_x^2+q_K)(\phi-\phi^{[K-1]})
    &=-\big(-\partial_x^2\phi^{[K-1]}+e^{\phi^{[K-1]}}-1-n\big),\\
 q_K&=\int_0^1 e^{(1-\xi)\phi^{[K-1]}+\xi\phi}\,d\xi .
 \end{aligned}
\end{equation}
For every fixed integer $q\ge1$, $\|q_K-1\|_{H^q}=O_q(\sqrt a)$
by \eqref{eq:packet-scale} and the small elliptic inverse in
Section~\ref{sec:lifespan}. Perturbing $1-\partial_x^2$ in
\eqref{eq:packet-ell-error} yields
$\|\phi-\phi^{[K-1]}\|_{H^{q+2}}\lesssim_{K,q}a^{K-1/2}$.
Taking $q\ge s$ proves \eqref{eq:packet-order} for
the residual \eqref{eq:packet-residual}.
\end{proof}

\subsection{An exponentially small residual}

On the modulation interval $t=O(a^{-2})$ used for the NLS
approximations in \cite{LP,LLP}, the exponent in
\eqref{eq:packet-goal} satisfies $\lambda t=O(a)$. To obtain
\eqref{eq:packet-gain} we must reach $\lambda T=B\log(1/a)$. The iteration in the proof of
Theorem~\ref{thm:exact-reference} costs a factor $\exp(o(1/a))$.
A bound of the form \eqref{eq:packet-order} at a fixed $K$ does not
control this factor. We therefore estimate the dependence on $K$
before choosing the truncation order.

\begin{proposition}[Exponentially accurate preparation]\label{prop:gevrey}
Fix $c>0$ and $\nu\in\mathbb R$. There are $b,\kappa>0$ such that
for all sufficiently small $a>0$ the expansion in
Proposition~\ref{prop:profiles}, truncated at degree
$J=\lfloor\kappa/a\rfloor$ in the physical fields, gives
$U_B=(n_B,u_B)^{\mathsf T}$, $\rho_B=1+n_B$, with
\begin{equation}\label{eq:packet-exp}
 \sup_t\|U_B(t)\|_s\lesssim_s\sqrt a,\qquad
 \sup_t\|\mathcal R(U_B)(t)\|_s\lesssim_s e^{-b/a}
 \qquad(s\ge0\ \text{fixed}).
\end{equation}
The degree-$j$ profiles are bounded by $(Cj)^j$ on a fixed complex
strip in $y$, with exponential decay in $|\Re y|$ and an exponential
weight on angular harmonics. For each fixed $q$ the tail after
degree $q$ is $O_q(a^{q+1})$ with these weights on a smaller strip.
\end{proposition}

\begin{proof}
\emph{Analyticity and spatial decay.}
By \eqref{eq:bright} the first poles of $f$ have
$|\Im y|=\pi/(2\mu)$, and $f(y)=O(e^{-\mu|y|})$ on the real line.
Choose
\[
 0<\tau_0<\pi/(2\mu),\qquad 0<\eta<\mu,\qquad \gamma>0 .
\]
To estimate products in both variables, use the sum of the weighted
Fourier coefficients,
\begin{equation}\label{eq:packet-strip}
 |g|_\tau=\sum_{\ell\in\mathbb Z}e^{\gamma|\ell|}
   \sup_{|\Im y|\le\tau} e^{\eta|\Re y|}|g_\ell(y)|,\qquad
 0\le\tau\le\tau_0 .
\end{equation}
We sum the component norms for vectors. Convolution in $\ell$ and
Cauchy's formula on circles of radius $v$ give
\begin{equation}\label{eq:packet-cauchy}
 |g h|_\tau\le |g|_\tau |h|_\tau,\qquad
 |\partial_y^d g|_{\tau-v}
 \le e^{\eta v}\frac{d!}{v^d}|g|_\tau,\qquad 0<v\le\tau .
\end{equation}

\emph{The inverse at degree zero.}
In \eqref{eq:packet-elimination} only the nonzero numbers in
\eqref{eq:packet-divisors} and the identity have to be inverted.
All other operations are projections or multiplications by constants
and products of the leading profiles. Thus the algebraic elimination
and back substitution are bounded in \eqref{eq:packet-strip}
uniformly in $\tau$. For the remaining equations we claim
\begin{equation}\label{eq:packet-inverse}
 |\mathcal L_\pm^{-1}g|_\tau+
 |\partial_y\mathcal L_\pm^{-1}g|_\tau\lesssim |g|_\tau
\end{equation}
on the respective parity subspaces of \eqref{eq:packet-linearized}.

Write $\mathcal L_\pm=d_2\partial_y^2+V_\pm(y)$. On $y\ge0$ the
decaying solutions $v_\pm$ and the solutions $w_\pm$ satisfying the
boundary condition at $0$ are fixed by
\[
 \begin{array}{c|cc}
 &v_\pm &(w_\pm(0),w_\pm'(0))\\ \hline
 \mathcal L_+&f'&(1,0)\\
 \mathcal L_-&f &(0,1)
 \end{array}
 \qquad
 \begin{aligned}
 (w_+v_+'-w_+'v_+)(0)&=f''(0)\ne0,\\
 (w_-v_-'-w_-'v_-)(0)&=-f(0)\ne0 .
 \end{aligned}
\]
The constant coefficient propagator grows at most as $C e^{\mu y}$.
Variation of constants and $V_\pm-\omega\in L^1(0,\infty)$ yield
\[
 |w_\pm(y)|+|w_\pm'(y)|\lesssim e^{\mu y},\qquad
 |v_\pm(y)|+|v_\pm'(y)|\lesssim e^{-\mu y}.
\]
The half-line Green kernel, a constant multiple of
$w_\pm(\min(y,y'))v_\pm(\max(y,y'))$, and its first $y$ derivative
are consequently bounded by $C e^{-\mu|y-y'|}$. Since
\[
 \sup_y\int_{\mathbb R}e^{\eta(|y|-|y'|)-\mu|y-y'|}\,dy'
 \le\frac{2}{\mu-\eta},
\]
parity extension proves \eqref{eq:packet-inverse} at $\tau=0$.
For $v=\mathcal L_\pm^{-1}g$, continue the equation along $y=x+\mathrm i t$
with $x$ fixed,
\[
 \frac{d}{dt}\binom{v}{v'}(x+\mathrm i t)
 =\mathrm i
 \binom{v'}{d_2^{-1}(g-V_\pm v)}(x+\mathrm i t).
\]
The weight $e^{\eta|x|}$ is constant and $V_\pm$ are bounded for
$|t|\le\tau_0$. Gronwall's inequality gives
\eqref{eq:packet-inverse}. Real and imaginary parts on the real axis
are extended analytically by using $g(y)$ and
$\overline{g(\bar y)}$.

\emph{Derivatives at a given power of $a$.}
First count only the powers of $a$ in the normalized equations,
before substituting the series for $\mathcal U$. In
\eqref{eq:packet-symbol} the multipliers $A,A^{-1},L$ are holomorphic
and uniformly bounded on disks of a fixed radius about all $\ell p$.
The same holds, for $\ell\ne0$, for $F(k)/\ell$ and $k/\ell$ on
the disk about $\ell p$. Thus for any one of these symbols
\begin{equation}\label{eq:packet-taylor}
 \frac{|M^{(d)}(\ell p)|}{d!}\le C^{d+1},\qquad
 [a^d]M(k_\ell)=\frac{M^{(d)}(\ell p)}{d!}D_y^d .
\end{equation}
Each derivative in \eqref{eq:packet-taylor} costs one power of $a$.
The powers divided out in \eqref{eq:packet-normalize} are already
present in the nonlinear terms. In particular,
\[
 [e^{\mathrm i\theta}e^{\mathrm i\theta}]_{\pm1}
 =[e^{\mathrm i\theta}e^{-\mathrm i\theta}]_{\pm1}
 =[e^{-\mathrm i\theta}e^{-\mathrm i\theta}]_{\pm1}=0,
\]
and a slow derivative leaves these angular indices unchanged.
It follows that a nonlinear term at explicit degree $d$ contains at
most $d+3$ factors from $\mathcal U$ and at most $d$ derivatives
in total, counting multiplier derivatives on products before using
the product rule.

Only \eqref{eq:packet-linear-series} can give $d+2$ derivatives.
Those terms occur directly in the two equations inverted in
\eqref{eq:packet-linearized}. On each of their parity subspaces,
\begin{equation}\label{eq:packet-recovery}
 \mathcal L_\pm^{-1}\partial_y^2 g
 =d_2^{-1}\big(g-\mathcal L_\pm^{-1}(V_\pm g)\big),\qquad
 |\mathcal L_\pm^{-1}\partial_y^2 g|_\tau\lesssim |g|_\tau .
\end{equation}
Apply \eqref{eq:packet-recovery} to the real or imaginary component
of the appropriate multiple of $D_y^d H_\ell$. Thus a term of
explicit degree $d$ costs at most $d$ derivatives after inversion,
including the back substitution in \eqref{eq:packet-elimination}.

For completeness, the sum of the absolute coefficient bounds at
explicit degree $d$ is at most $C^{d+1}$ before applying
\eqref{eq:packet-cauchy}. For a product of $k\le d+3$ factors there
are at most $C_0^k$ choices in \eqref{eq:packet-normalize} and at most
$C_0(k+1)$ multiplier positions. For $M$ such positions the number
of distributions of $d'\le d+2$ derivatives is
\[
 \#\{(d_1,\ldots,d_M)\in\mathbb N_0^M:\textstyle\sum d_i=d'\}
 =\binom{d'+M-1}{M-1}\le 2^{d'+M-1}.
\]
Use \eqref{eq:packet-taylor} at these positions, the Taylor
coefficients of $\log(1+n)$ and $e^\phi$ at zero, and
\eqref{eq:packet-cauchy} for each angular convolution.

\emph{Bounds for the coefficients.}
Fix the number $J$ of steps. To pay for one derivative at each
increase of degree, take
\begin{equation}\label{eq:packet-width}
 v=\frac{\tau_0}{2(J+1)},\qquad \tau_j=\tau_0-jv\ge\tau_0/2
 \quad(0\le j\le J).
\end{equation}
At index $j$, a term of explicit degree $d\ge1$ uses indices
$i_1+\cdots+i_k=j-d$. Each input is available on a strip of width
at least $\tau_{j-d}=\tau_j+dv$. By
\eqref{eq:packet-cauchy} and \eqref{eq:packet-recovery}, reserving
width $v$ for each derivative in the successive multipliers costs
at most $[C(J+1)]^d$. At $d=0$, all linear terms are included in
the inverse. The remainder is at most cubic and contains at least
two factors of positive index.

To sum these bounds, divide by the derivative cost and put
\[
 z_j=\frac{|\mathcal U_j|_{\tau_j}}{(J+1)^j}\quad(1\le j\le J),
 \qquad Z(t)=\sum_{j=1}^J z_j t^j .
\]
Since $(J+1)^d\prod_{r=1}^k(J+1)^{i_r}=(J+1)^j$,
increasing $C$ to include $1+|\mathcal U_0|_{\tau_0}$ gives
\begin{equation}\label{eq:packet-majorant}
 z_j\le [t^j]\left\{ C(Z^2+Z^3)
     +\sum_{d\ge1} C^{d+1}t^d(1+Z)^{d+3}\right\}.
\end{equation}
Only $z_i$ with $i<j$ occur on the right. Summing the geometric
series gives the scalar equation
\[
 Y=C(Y^2+Y^3)+\frac{C^2t(1+Y)^4}{1-Ct(1+Y)},\qquad Y(0)=0 .
\]
The derivative of the left side minus the right side with respect
to $Y$ at $(0,0)$ equals $1$. The analytic implicit function theorem
and induction in \eqref{eq:packet-majorant} yield
\[
 0\le z_j\le[t^j]Y(t)\le C_1^{j+1},
 \qquad C_1\ \text{independent of }J .
\]
For the fixed leading profile \eqref{eq:bright}, the recursion
under \eqref{eq:packet-reversal} is unique.
Taking $J=j$ in \eqref{eq:packet-width} therefore proves
\begin{equation}\label{eq:packet-growth}
 |\mathcal U_j|_{\tau_0/2}\le(Cj)^j,\qquad j\ge1 .
\end{equation}
Reconstructing the physical fields in \eqref{eq:packet-normalize}
on the strip of width $\tau_0/4$ costs at most $C^{d+1}d!$
for a multiplier of degree $d$. By \eqref{eq:packet-growth} and
$d!\max(1,j)^j\le k^k$ when $d+j\le k$, we get
\begin{equation}\label{eq:packet-physical-growth}
 \big|[a^k](n,u,\phi)\big|_{\tau_0/4}\le(Ck)^k,\qquad k\ge1.
\end{equation}

\emph{Choice of the truncation order.}
Write $(U^{[J]},\phi^{[J]})$ for the physical polynomials through
degree $J$, and replace $a$ by a complex parameter $\zeta$ with
$y,\theta$ fixed. On $|\zeta|\le r_J=(C_2 J)^{-1}$, with $C_2>2C$,
\eqref{eq:packet-physical-growth} implies
\[
 \big|(U^{[J]},\phi^{[J]})(\zeta)\big|_{\tau_0/4}
 \le|\zeta|\sum_{k=1}^J Ck(C/C_2)^{k-1}\lesssim|\zeta| .
\]
On smaller spatial and angular strips this holds with any fixed
number of derivatives. Insert these polynomials into the two local
equations \eqref{eq:packet-local}, with $V,\Omega$ evaluated at
$\zeta$. Denote the resulting pair of residuals by $\mathcal R_J$.
The local equations have no negative powers of $\zeta$, so truncation
does not affect coefficients through $J$. Thus on the smaller strips,
\[
 \sup_{|\zeta|\le r_J}|\mathcal R_J(\zeta)|\lesssim1,\qquad
 [\zeta^k]\mathcal R_J=0\quad(0\le k\le J).
\]
Cauchy's estimate now gives
\begin{equation}\label{eq:packet-trunc}
 |\mathcal R_J(a)|\lesssim\sum_{k>J}(a/r_J)^k
 \lesssim 2^{-J}
 \quad\text{if}\quad
 J=\lfloor\kappa/a\rfloor,\qquad C_2\kappa<\tfrac12 .
\end{equation}
After another fixed reduction of the strips, \eqref{eq:packet-trunc}
holds with any fixed number of derivatives. By
\eqref{eq:packet-scale} and
\eqref{eq:packet-ell-error}, the physical cost, including replacement
of the potential by the exact one, is bounded by
$C_s a^{-1/2}2^{-J}\lesssim_s e^{-b/a}$ for any fixed
$0<b<\kappa\log 2$. This proves \eqref{eq:packet-exp}.
Finally, for $q<k\le J$,
\[
 a^k(Ck)^k\le a^{q+1}(Ck)^{q+1}(C\kappa)^{k-q-1}.
\]
Sum over $k$ using $C\kappa<1$ to obtain the fixed-order remainder.
\end{proof}

\subsection{The mean velocity along a characteristic}

We now choose $\nu$ in \eqref{eq:packet-vars}. For a characteristic
of sign $\sigma$, the velocity in the moving frame is
\begin{equation}\label{eq:packet-ray}
 \dot z=\sigma c-V+u_B(t,Vt+z),\qquad z=X_\sigma-Vt .
\end{equation}
In view of \eqref{eq:packet-mean}, the angular average of $u_B$ at
fixed $y$ is $a^2W f(y)^2+O(a^3)$, with $W<0$. A ray spends more
time in phases where it moves with the carrier. We must therefore
compute the average \emph{along the ray}.

First freeze $y$. Over one period the phase speed
$C_{\rm ph}=V+\Omega/p=P+O(a^2)$ exceeds the ray speed, by
\eqref{eq:packet-r}. The time for the wave to gain one wavelength
on the ray and the resulting mean laboratory velocity are
\begin{equation}\label{eq:packet-period}
 \begin{aligned}
 \Delta t&=\frac{2\pi}{p}
    \left\langle(C_{\rm ph}-\sigma c-u_B)^{-1}\right\rangle_\theta,\\
 \frac{\Delta X_\sigma}{\Delta t}
 &=C_{\rm ph}-\frac{2\pi}{p\,\Delta t}
 =\sigma c+\langle u_B\rangle_\theta
    +\frac{\langle u_B^2\rangle_\theta}{P-\sigma c}+O(a^3),
 \end{aligned}
\end{equation}
where $\langle g\rangle_\theta=(2\pi)^{-1}\int_0^{2\pi}g\,d\theta$.
Here $\langle u_B\rangle_\theta=O(a^2)$, and
\eqref{eq:packet-first} gives
$\langle u_B^2\rangle_\theta=2a^2P^2 f^2+O(a^3)$.
This suggests the coefficient $W+2P^2/(P-\sigma c)$.
We next derive it for the varying envelope, with the derivatives
needed in \eqref{eq:packet-target}.

\emph{Elimination of the oscillations.}
A velocity error at the carrier frequency retains its order after
one $z$ derivative. To resolve a strain of order $a^3$ we remove
the oscillatory terms through order three. Write $u^{(j)}$ for the coefficient of $a^j$ in the velocity.
Proposition~\ref{prop:gevrey} gives
\begin{equation}\label{eq:packet-velocity}
 \begin{aligned}
 u_B(t,Vt+z)&=\sum_{j=1}^3 a^j u^{(j)}(az,pz-\Omega t)+O_{W_z^{2,\infty}}(a^4),\\
 u^{(1)}(y,\theta)&=2Pf(y)\cos\theta,\qquad
 \langle u^{(2)}\rangle_\theta=W f(y)^2 .
 \end{aligned}
\end{equation}
For each sign separately we seek a change of position such that the
new velocity through order three depends only on the slow position,
\begin{equation}\label{eq:packet-chart}
 \begin{aligned}
 z&=\mathcal X_\sigma(t,Z)=Z+\chi(Y,\vartheta),&
 Y&=aZ,\qquad \vartheta=pZ-\Omega t,\\
 \chi&=\sum_{j=1}^3 a^j\chi_j(Y,\vartheta),&
 \langle\chi_j\rangle_\vartheta&=0,\\
 \dot Z&=\sigma c-V+v(Y)+O(a^4),&
 v(Y)&=\sum_{j=1}^3 a^j v_j(Y).
 \end{aligned}
\end{equation}
We suppress $\sigma$ on the correctors. Substitution into
\eqref{eq:packet-ray} uses the identity
\[
 \Omega-p(\sigma c-V)=p(P-\sigma c)+\omega a^2 .
\]
Thus, through degree three, the equation for $\chi,v$ is
\begin{equation}\label{eq:packet-change}
 \begin{aligned}
 -p(P-\sigma c)\partial_\vartheta\chi+v
  ={}&u_B(t,Vt+Z+\chi)+\omega a^2\partial_\vartheta\chi\\
    &-a(\sigma c-V)\partial_Y\chi
       -v(p\partial_\vartheta+a\partial_Y)\chi .
 \end{aligned}
\end{equation}
Let $g_j$ be the coefficient of $a^j$ on the right after expanding
\eqref{eq:packet-velocity} at $(Y,\vartheta)$ with increments
$(a\chi,p\chi)$. It involves only lower-order correctors. Taking
the mean and the nonzero Fourier coefficients gives
\begin{equation}\label{eq:packet-corrector}
 v_j=\langle g_j\rangle_\vartheta,\qquad
 [\chi_j]_\ell=-\frac{[g_j]_\ell}{\mathrm i\ell p(P-\sigma c)}
 \quad(\ell\ne0).
\end{equation}
In particular,
\[
 g_1=2Pf(Y)\cos\vartheta,\qquad v_1=0,\qquad
 \chi_1=-\frac{2Pf(Y)}{p(P-\sigma c)}\sin\vartheta .
\]
At second order \eqref{eq:packet-change} yields
\begin{equation}\label{eq:packet-drift}
 \begin{aligned}
 g_2&=u^{(2)}+p\chi_1\partial_\vartheta u^{(1)}
            -(\sigma c-c)\partial_Y\chi_1,\\
 v_2&=W f^2+\frac{4P^2 f^2}{P-\sigma c}
                         \langle\sin^2\vartheta\rangle_\vartheta
     =\underbrace{\left(W+\frac{2P^2}{P-\sigma c}\right)}_{D_\sigma}
                             f^2 .
 \end{aligned}
\end{equation}
Since $\langle\partial_Y\chi_1\rangle_\vartheta=0$, this is exactly
the coefficient predicted by \eqref{eq:packet-period}.
Substitution of \eqref{eq:packet-r} and \eqref{eq:packet-mean} gives
\begin{equation}\label{eq:packet-signs}
 D_+=\frac{c(r+1)(2r+3)}{r(r+2)},\qquad
 D_-=-\frac{c(r+1)(2r+1)}{r(r+2)},\qquad 0<|D_-|<D_+ .
\end{equation}
Thus the oscillatory term in \eqref{eq:packet-drift} reverses the
sign of the mean velocity correction for the positive family.

For the last step of \eqref{eq:packet-corrector}, the forcing is
\[
 \begin{aligned}
 g_3={}&u^{(3)}+p\chi_1\partial_\vartheta u^{(2)}
       +p\chi_2\partial_\vartheta u^{(1)}+\chi_1\partial_Y u^{(1)}
       +\tfrac12p^2\chi_1^2\partial_\vartheta^2u^{(1)}\\
     &+(\omega-pv_2)\partial_\vartheta\chi_1
                    -(\sigma c-c)\partial_Y\chi_2 .
 \end{aligned}
\]
The gap $P-c>0$ in \eqref{eq:packet-r} bounds the divisors away
from zero. The functions $\chi_j,v_j$ therefore have bounded
derivatives of every fixed order. In particular
$\partial_Z\mathcal X_\sigma=1+O(a)$ and
$\partial_Z^2\mathcal X_\sigma=O(a)$ uniformly in time.
Solving \eqref{eq:packet-ray} for the actual velocity in
\eqref{eq:packet-chart} gives
\begin{equation}\label{eq:packet-averaged}
 \begin{aligned}
 \widetilde v_\sigma(t,Z)
 &=\frac{\sigma c-V+u_B(t,Vt+\mathcal X_\sigma)
                    -\partial_t\mathcal X_\sigma}
          {\partial_Z\mathcal X_\sigma}\\
 &=\sigma c-V+a^2D_\sigma f(aZ)^2+a^3v_3(aZ)
                              +O_{W_Z^{2,\infty}}(a^4).
 \end{aligned}
\end{equation}
Indeed the first three coefficients of the defect vanish by
\eqref{eq:packet-change}--\eqref{eq:packet-corrector}. Taylor's
formula in \eqref{eq:packet-velocity} gives the stated remainder
after up to two $Z$ derivatives. The same estimate holds with
$u_B$ replaced by any $u_0$ with
$\|u_0-u_B\|_{W^{2,\infty}}\lesssim a^4$, using the same change
of position.

\subsection{Contraction of the right-going characteristics}

For $\sigma=+$ the constant term $c-V=-\nu a^2$ in
\eqref{eq:packet-averaged} has the same order as the mean drift.
Thus in $Y=aZ$ we have
\begin{equation}\label{eq:ray-avg}
 \dot Y=a^3\big[D_+ f(Y)^2-\nu\big]+E(t,Y),\qquad
 |E|+|\partial_YE|\lesssim a^4,\quad
 |\partial_Y^2E|\lesssim a^3 .
\end{equation}
In fact $E=a^4v_3(Y)+a\,O_{W_Z^{2,\infty}}(a^4)|_{Z=Y/a}$,
and each $Y$ derivative of the latter remainder costs $a^{-1}$.

We want the leading right-hand side of \eqref{eq:ray-avg} to vanish
where its derivative is most negative. By \eqref{eq:bright},
for $Y>0$ and $q=f(Y)^2$,
\[
 -(f^2)'(Y)=2\mu q\sqrt{1-q},\qquad
 \frac{d}{dq}\big(q^2(1-q)\big)=q(2-3q).
\]
Hence there is a unique $y_*>0$ with $f(y_*)^2=2/3$.
The location and rate of contraction fix the remaining parameters,
\begin{equation}\label{eq:packet-rate}
 \nu=D_+ f(y_*)^2=\frac{2D_+}{3},\qquad
 \lambda_0=-D_+(f^2)'(y_*)=\frac{4\mu D_+}{3\sqrt3},\qquad
 \lambda=\lambda_0a^3 .
\end{equation}
For later use in \eqref{eq:principal}, \eqref{eq:packet-signs} and
\eqref{eq:packet-averaged} give the global bound for both signs,
\[
 \partial_Z\widetilde v_\sigma
   =a^3D_\sigma(f^2)'(aZ)+O(a^4),\qquad
 \max_{\sigma=\pm1}\|\partial_Z\widetilde v_\sigma\|_\infty
   \le\lambda+Ca^4 .
\]

\begin{proposition}[Contraction of neighboring rays]\label{prop:packet-contraction}
Let $B>0$ be fixed and take $V,\lambda,T$ from
\eqref{eq:packet-vars}, \eqref{eq:packet-rate} and \eqref{eq:packet-goal}.
Suppose a smooth pair $(\rho_0,u_0)$ satisfies
\begin{equation}\label{eq:packet-close}
 \sup_{0\le t\le T}\|(\rho_0-\rho_B,u_0-u_B)(t)\|_{W^{2,\infty}}
 \lesssim a^4 .
\end{equation}
There are a center $\alpha_0=\alpha_0(a)$ and a radius $d_0>0$
independent of $a$ such that, for $|\alpha-\alpha_0|<d_0$ and $0\le t\le T$,
\begin{equation}\label{eq:pump-jac}
 \log J_0(t,\alpha)=-\lambda t+O(1+a^4t),\qquad
 J_0(t,\alpha)\sim e^{-\lambda t}.
\end{equation}
On this interval of labels,
\begin{equation}\label{eq:packet-label}
 \left|\partial_\alpha\log
 \left(\sqrt{\rho_0(t,X_0(t,\alpha))}\,J_0(t,\alpha)\right)\right|
 \lesssim a .
\end{equation}
\end{proposition}

\begin{proof}
Choose a fixed interval $I$ about $y_*$ so small that
$D_+(f^2)'(Y)\le-\lambda_0/2$ for $Y\in I$. By \eqref{eq:packet-rate}, the right side of
\eqref{eq:ray-avg} points into $I$ at both endpoints for small $a$.
At $t=0$ take $\alpha_0=\mathcal X_+(0,y_*/a)$. Since
$\partial_Z\mathcal X_+=1+O(a)$, for any fixed $d_0>0$,
\[
 |\alpha-\alpha_0|<d_0
 \quad\Longrightarrow\quad |Y(0)-y_*|\le2ad_0,\quad Y(0)\in I
\]
for all sufficiently small $a$. From \eqref{eq:ray-avg} we obtain,
with the differential inequality understood almost everywhere,
\begin{equation}\label{eq:packet-trap}
 \begin{aligned}
 \frac{d}{dt}|Y-y_*|&\le-\tfrac12\lambda |Y-y_*|+Ca^4,\\
 |Y(t)-y_*|&\le e^{-\lambda t/2}|Y(0)-y_*|+Ca .
 \end{aligned}
\end{equation}
In particular $Y(t)\in I$ and $|Y(t)-y_*|\lesssim a$ for the
selected labels.

The physical trajectory is $X_0(t,\alpha)=Vt+\mathcal X_+(t,Z(t))$.
The variational equation for $Y(t)$ and the endpoint derivatives of
the coordinate change give the exact identity
\begin{equation}\label{eq:packet-variation}
 \begin{aligned}
 \log J_0(t,\alpha)
 &=\log\frac{\partial_Z\mathcal X_+(t,Z(t))}
                  {\partial_Z\mathcal X_+(0,Z(0))}\\
 &\quad+\int_0^t\!
   \left[a^3D_+(f^2)'(Y(\tau))+\partial_YE(\tau,Y(\tau))\right]d\tau .
 \end{aligned}
\end{equation}
The first term is $O(a)$. By \eqref{eq:packet-trap} the integrand is
$-\lambda+O(a^4)$, and $a^4T=O_B(a\log(1/a))$. This proves
\eqref{eq:pump-jac}.

To differentiate \eqref{eq:packet-variation} in the initial label,
use
\[
 \partial_\alpha Y(t)
 =\frac{aJ_0(t,\alpha)}{\partial_Z\mathcal X_+(t,Z(t))}
 \lesssim a e^{-\lambda t},\qquad
 \big|a^3D_+(f^2)''+\partial_Y^2E\big|\lesssim a^3 .
\]
Since $\partial_Z^2\mathcal X_+=O(a)$, we obtain
\[
 |\partial_\alpha\log J_0(t,\alpha)|
 \lesssim a+a^4\int_0^t e^{-\lambda\tau}\,d\tau\lesssim a .
\]
By \eqref{eq:packet-close} and Proposition~\ref{prop:gevrey},
$\rho_0=1+O(a)$ and $\partial_x\rho_0=O(a)$. Thus
$\partial_\alpha\log\sqrt{\rho_0(t,X_0)}
 =(\partial_x\rho_0/(2\rho_0))(t,X_0)J_0=O(a)$,
which proves \eqref{eq:packet-label}.
\end{proof}

For the exact solution with the prepared data,
Theorem~\ref{thm:exact-reference} gives
\[
 \sup_{0\le t\le T}
 \|(\rho_0-\rho_B,u_0-u_B)(t)\|_{W^{2,\infty}}
 \lesssim e^{-b'/a}=o(a^4).
\]
Hence \eqref{eq:packet-close} holds and
Proposition~\ref{prop:packet-contraction} applies. The spatial
decay in Proposition~\ref{prop:gevrey} also gives
\[
 \left|\partial_x(u_0-c\log\rho_0)(t,x)\right|
 \lesssim a\langle a(x-Vt)\rangle^{-2}+e^{-b'/a}.
\]
Together with \eqref{eq:packet-exp}, \eqref{eq:pump-jac} and
\eqref{eq:packet-label}, these are the first two hypotheses of
Theorem~\ref{thm:conditional}. The reference remains smooth on
$[0,T]$. The next section uses its contraction to force breakdown
for a second solution with a small perturbation in $R_+$.
\section{From contraction to breakdown}\label{sec:compression}

The reference solution $(\rho_0,u_0,\phi_0)$ of
Theorem~\ref{thm:exact-reference} stays smooth on $[0,T]$.
To prove Theorem~\ref{thm:breaking}, we perturb its initial
$R_+=u+c\log\rho$ near $\alpha_0$, leaving $R_-$ unchanged.
The perturbation vanishes at $\alpha_0$. Contraction amplifies
its small negative slope by a factor $J_0^{-2}$, and nonlinear
steepening forces breakdown before $T$.

For fixed $B>0$, put
\begin{equation}\label{eq:break-time}
 r(t)=e^{-\lambda t},\qquad j=a^B,\qquad
 T=\lambda^{-1}\log(1/j),\qquad \lambda\sim a^3 .
\end{equation}
By \eqref{eq:pump-jac} and \eqref{eq:packet-gain}, for $\alpha$
near $\alpha_0$ the right-going characteristics of the reference satisfy
\begin{equation}\label{eq:break-gain}
 J_0(t,\alpha)\sim r(t),\qquad
 \int_0^T\frac{dt}{J_0(t,\alpha)^2}
 \sim\int_0^T\frac{dt}{r(t)^2}
 =\frac{j^{-2}-1}{2\lambda}.
\end{equation}

\emph{Amplification of the slope.}
To isolate the effect of the reference flow, drop the forcing in
the right-going equation \eqref{eq:break-transport} and replace
$u_1+c$ by $u_0+c$. For the initial perturbation
$w(0,x)=w_+(0,x)$ in \eqref{eq:break-seed}, this gives the linear model
\[
 \big(\partial_t+(u_0+c)\partial_x\big)w
 +\tfrac12 R_{0,+,x}w=0,\qquad
 w(0,\alpha_0)=0,\qquad w_x(0,\alpha_0)<0 .
\]
Along $X_0=X_0(t,\alpha)$, \eqref{eq:packet-target} and
\eqref{eq:break-invariants} give the integrating factor and hence the solution,
\[
 \begin{aligned}
 \frac{d}{dt}\log\!\left(\sqrt{\rho_0(t,X_0)}\,J_0(t,\alpha)\right)
 &=\big(u_{0,x}-\tfrac12 R_{0,-,x}\big)(t,X_0)
 =\tfrac12 R_{0,+,x}(t,X_0),\\
 w(t,X_0(t,\alpha))
 &=\left(\frac{\rho_0(0,\alpha)}{\rho_0(t,X_0(t,\alpha))}\right)^{1/2}
   \frac{w(0,\alpha)}{J_0(t,\alpha)} .
 \end{aligned}
\]
One factor $J_0^{-1}$ comes from the growth of the amplitude at
neighboring labels. A second comes from
$\partial_\alpha[w(t,X_0)]=J_0w_x(t,X_0)$.
At $\alpha=\alpha_0$ all terms in which $\partial_\alpha$ falls on
the coefficient of $w(0,\alpha)$ vanish. Hence
\begin{equation}\label{eq:break-amplification}
 \frac{w_x(t,X_0(t,\alpha_0))}{w_x(0,\alpha_0)}
 =\left(\frac{\rho_0(0,\alpha_0)}
              {\rho_0(t,X_0(t,\alpha_0))}\right)^{1/2}
   \frac{1}{J_0(t,\alpha_0)^2}
 \sim e^{2\lambda t}.
\end{equation}
For the initial slope of size $K\lambda j^2$ in
\eqref{eq:break-scales}--\eqref{eq:break-initial-slope}, the
linear model in \eqref{eq:break-amplification} gives a finite
slope of size $K\lambda$ at $T$. We next keep the quadratic
term in the slope equation.

\emph{Nonlinear steepening.}
For the two solutions put $g_{i,+}=-\rho_i^{-1/2}\partial_x R_{i,+}$.
Along the perturbed characteristic $X_1$ from $\alpha_0$,
the excess compression $\Delta g=(g_{1,+}-g_{0,+})(t,X_1(t))$
satisfies \eqref{eq:break-dg},
\[
 (\Delta g)'=\tfrac12\sqrt{\rho_1}\,(\Delta g)^2
       +\sqrt{\rho_1}\,g_{0,+}\Delta g+G .
\]
Choosing $Y'/Y=-\tfrac12\sqrt{\rho_1}\,g_{0,+}$ as in
\eqref{eq:break-true-weight} cancels the linear term and gives
\[
 b_1=Y^2\Delta g,\qquad
 b_1'=\kappa b_1^2+Y^2G,\qquad
 \kappa=\frac{\sqrt{\rho_1(t,X_1(t))}}{2Y^2}.
\]
At fixed $\Delta g(0)=g_{\rm seed}=K\lambda j^2$, a width $N^{-1}$
gives amplitude $E=g_{\rm seed}/N$. Since $G$ contains no derivatives
of the perturbation, the weighted $L^2$ estimate
\eqref{eq:conditional-weight} allows us to control $G$ and keep $X_1$
in the region of contraction.

For $t<\min\{T,T_{\max}\}$, \eqref{eq:break-label},
\eqref{eq:break-drift} and \eqref{eq:break-ratio}--\eqref{eq:break-forcing} give
\[
 \begin{aligned}
 X_1(t)&=X_0(t,\zeta(t)),&
 |\zeta(t)-\alpha_0|&\lesssim K/N,\\
 Y(t)&\sim J_0(t,\zeta(t))\sim r(t),&
 \int_0^t Y^2|G|\,d\tau&\lesssim \frac{E}{\lambda}
 =o(g_{\rm seed}).
 \end{aligned}
\]
Thus $\kappa\sim J_0^{-2}$, with $\kappa\ge k_0r^{-2}$ uniformly
in $K$ by \eqref{eq:break-kappa}. Since
$b_1(0)=\rho_0(0,\alpha_0)g_{\rm seed}\ge g_{\rm seed}/2$,
the integrated error costs at most half of $b_1(0)$.
By \eqref{eq:break-comparison},
\[
 0<\frac{1}{b_1(t)}
 \le \frac{2}{b_1(0)}-\int_0^t\kappa(\tau)\,d\tau
 \le \frac{4}{g_{\rm seed}}-k_0\int_0^t r(\tau)^{-2}\,d\tau .
\]
The effect of the contraction is now explicit. By \eqref{eq:break-time}
and \eqref{eq:break-gain},
\begin{equation}\label{eq:break-gain-comparison}
 g_{\rm seed}T=Kj^2\log(1/j)\longrightarrow0,\qquad
 g_{\rm seed}\int_0^T r(t)^{-2}\,dt=\frac K2(1-j^2).
\end{equation}
For $k_0K>8$ and $a$ sufficiently small, the upper bound for
$1/b_1(t)$ becomes negative before $T$. Thus $T_{\max}<T$ by
\eqref{eq:break-deadline}, even if the first singularity occurs on
another characteristic.

Theorem~\ref{thm:conditional} below reduces the proof of
Theorem~\ref{thm:breaking} to estimates for the two solutions. Proposition~\ref{prop:packet-contraction} and
Theorem~\ref{thm:exact-reference} give the bounds on the reference.
Sections~\ref{sec:comparison} and \ref{sec:constrained-comparison}
give the weighted $L^2$ bound \eqref{eq:conditional-weight} for the
difference of the solutions. This bound involves no derivatives of
the perturbation and is needed only on the intervals specified in
\textup{(A3)} of Theorem~\ref{thm:conditional}.

\subsection{The slope equation along the perturbed characteristic}

Use the subscripts $0$ and $1$ for the reference and the perturbed
solution of \eqref{eq:ep}, respectively. The two combinations in
Section~\ref{sec:intro} diagonalize the transport part of
\eqref{eq:lf-log}. Indeed, with $i=0,1$,
\begin{equation}\label{eq:break-invariants}
 \begin{aligned}
 R_{i,\pm}&=u_i\pm c\log\rho_i,&
 D_{i,\pm}&=\partial_t+(u_i\pm c)\partial_x,\\
 D_{i,\pm} R_{i,\pm}&=-\phi_{i,x},&
 D_{i,\pm}\log\rho_i&=-\partial_x R_{i,\mp}.
 \end{aligned}
\end{equation}
Differentiating the first transport equation introduces the opposite
slope since $2u_{i,x}=\partial_x R_{i,+}+\partial_x R_{i,-}$. The
second equation shows how to cancel it. Suppressing $i$, we obtain
\[
 \begin{aligned}
 D_\pm R_{\pm,x}
 &=-\tfrac12(R_{\pm,x}+R_{\mp,x})R_{\pm,x}-\phi_{xx},\\
 D_\pm(-\rho^{-\theta}R_{\pm,x})
 &=\rho^{-\theta}\big[
 \tfrac12 R_{\pm,x}^2+(\tfrac12-\theta)R_{\mp,x}R_{\pm,x}
 +\phi_{xx}\big].
 \end{aligned}
\]
The choice $\theta=1/2$ cancels the opposite slope. This is the
integrating factor argument of Lax \cite{Lax} in the form used for
\eqref{eq:ep} by Bae, Choi and Kwon \cite{BCK}. Tadmor and Wei
\cite{TW} use the same normalization for the different Poisson law
$-\phi_{xx}=\rho$. We take compression to be positive,
\begin{equation}\label{eq:break-slope}
 m_i=\sqrt{\rho_i},\qquad g_{i,\pm}=-\frac{R_{i,\pm,x}}{m_i},
 \qquad D_{i,\pm}g_{i,\pm}
 =\frac{m_i}{2}g_{i,\pm}^2+\frac{e^{\phi_i}-\rho_i}{m_i}.
\end{equation}

We compare the slopes at the \emph{same spatial point}. Let $X_0,J_0$
be as in \eqref{eq:packet-target} and let $X_1$ be the perturbed
right-going characteristic,
\[
 \dot X_1=c+u_1(t,X_1),\qquad X_1(0)=\alpha_0.
\]
The differences of the two invariants determine both the difference
of the speeds and the ratio of the densities,
\begin{equation}\label{eq:break-difference}
 \begin{aligned}
 w_\pm&=R_{1,\pm}-R_{0,\pm},& v&=u_1-u_0=\tfrac12(w_++w_-),\\
 \Delta\phi&=\phi_1-\phi_0,&
 \log(\rho_1/\rho_0)&=(w_+-w_-)/(2c).
 \end{aligned}
\end{equation}
Since $D_{1,+}-D_{0,+}=v\partial_x$, the difference
$\Delta g(t)=(g_{1,+}-g_{0,+})(t,X_1(t))$ satisfies, by
\eqref{eq:break-slope},
\begin{equation}\label{eq:break-dg}
 \begin{aligned}
 (\Delta g)'&=\tfrac12 m_1(\Delta g)^2+m_1g_{0,+}\Delta g+G,\\
 G&=\tfrac12(m_1-m_0)g_{0,+}^2-v\partial_xg_{0,+}\\
 &\hspace{1.5em}+\frac{e^{\phi_1}-\rho_1}{m_1}
                -\frac{e^{\phi_0}-\rho_0}{m_0}.
 \end{aligned}
\end{equation}
Here and in equations along $X_1$, the fields on the right are
evaluated at $(t,X_1(t))$. In particular, the only differentiated
slope in $G$ is that of the reference.

To cancel the linear term in \eqref{eq:break-dg}, we first compute
the integrating factor on a reference characteristic. By
\eqref{eq:packet-target} and \eqref{eq:break-invariants},
\[
 \frac{d}{dt}\log J_0=u_{0,x}(t,X_0),\qquad
 \frac{d}{dt}\log m_0(t,X_0)=-\tfrac12 R_{0,-,x}(t,X_0).
\]
Adding cancels the opposite slope again. Thus
\begin{equation}\label{eq:break-reference-weight}
 \begin{aligned}
 Y_0(t,\alpha)&=m_0(t,X_0(t,\alpha))J_0(t,\alpha),\\
 \partial_t\log Y_0(t,\alpha)
 &=\tfrac12 R_{0,+,x}(t,X_0)
 =-\tfrac12(m_0g_{0,+})(t,X_0).
 \end{aligned}
\end{equation}
For \eqref{eq:break-dg} we need the corresponding weight along $X_1$
with $m_1$ in place of $m_0$. Choose
\begin{equation}\label{eq:break-true-weight}
 \frac{Y'}{Y}=-\tfrac12(m_1g_{0,+})(t,X_1),\qquad
 Y(0)=Y_0(0,\alpha_0)=m_0(0,\alpha_0).
\end{equation}
Then $(Y^2)'=-m_1g_{0,+}Y^2$, so \eqref{eq:break-dg} becomes
\begin{equation}\label{eq:ray-riccati}
 b_1=Y^2\Delta g,\qquad b_1'=\kappa b_1^2+Y^2G,\qquad
 \kappa=\frac{m_1(t,X_1)}{2Y^2}.
\end{equation}
The comparison of $Y$ with $Y_0$ will account for the factor
$J_0^{-2}$ in \eqref{eq:break-gain}.

\subsection{The size of the perturbation and the conditional theorem}

To choose the initial slope, first set $G=0$ in
\eqref{eq:ray-riccati} and suppose $Y\sim r$, $m_1\sim1$ on
$[0,T]$. For $b_1(0)>0$, as long as $b_1$ is finite,
\[
 \frac1{b_1(t)}=\frac1{b_1(0)}-\int_0^t\kappa(\tau)\,d\tau,
 \qquad
 \int_0^T\kappa(t)\,dt\sim(\lambda j^2)^{-1}
\]
by \eqref{eq:break-gain}. Thus the reciprocal must reach zero before
$T$ if $b_1(0)$ is a sufficiently large multiple of $\lambda j^2$.
At fixed slope, narrowing the perturbation decreases its amplitude
and $L^2$ norm. For $K,D>0$ we therefore take
\begin{equation}\label{eq:break-scales}
 g_{\rm seed}=K\lambda j^2,\qquad N=a^{-D},\qquad
 E=\frac{g_{\rm seed}}{N}.
\end{equation}
Here $N^{-1}$ is the width. To change the slope while keeping the two
states equal at $\alpha_0$, fix a real $H\in C_c^\infty(\mathbb R)$
with $H(0)=0$, $H'(0)=-1$, and prescribe
\begin{equation}\label{eq:break-seed}
 w_-(0,x)=0,\qquad
 w_+(0,x)=m_0(0,\alpha_0) E H\big(N(x-\alpha_0)\big).
\end{equation}
The factor $m_0(0,\alpha_0)$ cancels the denominator in
\eqref{eq:break-slope}. Indeed, \eqref{eq:break-difference} and
\eqref{eq:break-true-weight} give
\begin{equation}\label{eq:break-initial-slope}
 \begin{aligned}
 m_1(0,\alpha_0)&=m_0(0,\alpha_0),&
 w_{+,x}(0,\alpha_0)&=-m_0(0,\alpha_0)g_{\rm seed},\\
 \Delta g(0)&=g_{\rm seed},&
 b_1(0)&=\rho_0(0,\alpha_0)g_{\rm seed}.
 \end{aligned}
\end{equation}

To estimate $G$ we need the amplitudes in \eqref{eq:break-difference}
along $X_1$. By subtraction in \eqref{eq:break-invariants},
\begin{equation}\label{eq:break-transport}
 D_{1,\pm}w_\pm+\tfrac12 R_{0,\pm,x}w_\pm
 =-\Delta\phi_x-\tfrac12 R_{0,\pm,x}w_\mp .
\end{equation}
The homogeneous right-going equation on the reference flow explains
the time weight we will use. For initial values supported in the
interval of labels of \eqref{eq:break-gain},
\[
 \begin{aligned}
 D_{0,+}w+\tfrac12 R_{0,+,x}w=0
 &\quad\Longrightarrow\quad
 Y_0(t,\alpha)w(t,X_0)=Y_0(0,\alpha)w(0,\alpha),\\
 \|w(t)\|_{L^2}^2
 &=\int_{\mathbb R}
 \frac{\rho_0(0,\alpha)}{\rho_0(t,X_0)}
 \frac{|w(0,\alpha)|^2}{J_0(t,\alpha)}\,d\alpha
 \sim r(t)^{-1}\|w(0)\|_{L^2}^2
 \end{aligned}
\]
by \eqref{eq:break-reference-weight}, provided $\rho_0\sim1$.
We allow faster growth $r^{-\beta}$ in $L^2$ while keeping the
following time integral bounded by a multiple of $\lambda^{-1}$,
\begin{equation}\label{eq:break-beta}
 \tfrac12<\beta<1,\qquad
 \int_0^T r(t)^{1-\beta}\,dt
 =\frac{1-j^{1-\beta}}{(1-\beta)\lambda}
 \le\frac1{(1-\beta)\lambda}.
\end{equation}
The last bound will control the forcing in \eqref{eq:break-transport}
after multiplication by $Y_0$.

For the physical difference write
\begin{equation}\label{eq:break-norms}
 e=(\rho_1-\rho_0,v),\qquad
 d(t)=\|e(t)\|_{L^2},\qquad A(t)=\|e(t)\|_{L^\infty}.
\end{equation}
We use $n_i=\rho_i-1$ and the norm $\|(n_i,u_i)\|_s$ of
Section~\ref{sec:intro}. All spatial norms are on $\mathbb R$.

\begin{theorem}[Conditional breakdown from a contracting reference]
\label{thm:conditional}
Fix $c>0$, $s>5/2$, an integer $m\ge\max\{5,s\}$,
$\tfrac12<\beta<1$ and $P,L\ge0$. Use the parameters in
\eqref{eq:break-time} and \eqref{eq:break-scales}.
Assume that \textup{(A1)}--\textup{(A3)} below hold for every
sufficiently large fixed $D$, then every sufficiently large fixed
$B$ depending on $D,m$, and finally all sufficiently small $a>0$.
Thus $P,L,\beta$ are fixed before $D,B,K$. Comparison constants
may depend on $B,D,m,c$. The constant $C_s$ in \textup{(C1)}
is independent of $\delta$. We suppress its dependence on $c$,
the fixed auxiliary parameters $m,\beta,P,L,D,B,K$ and the
constants in the reference bounds.
\begin{enumerate}[label=\textup{(A\arabic*)},leftmargin=3em,
                  labelsep=.55em,itemsep=.45em,topsep=.4em]
\item \textup{Smooth reference solution.}
There is a smooth exact solution $(\rho_0,u_0,\phi_0)$ of
\eqref{eq:ep} on $[0,T]$ with far field $(1,0,0)$. For some
$V=c+O(a^2)$ and $b>0$ it satisfies
\begin{equation}\label{eq:break-reference}
 \begin{aligned}
 \|(n_0,u_0)(0)\|_m&\le C\sqrt a,\qquad
 \sup_{0\le t\le T}\|(n_0,u_0)(t)\|_{W^{2,\infty}}\le Ca,\\
 |R_{0,-,x}(t,x)|&\le Ca\langle a(x-Vt)\rangle^{-2}+Ce^{-b/a}.
 \end{aligned}
\end{equation}

\item \textup{Contraction of the right-going characteristics.}
There exist $\alpha_0\in\mathbb R$ and $d_0>0$ such that for
$|\alpha-\alpha_0|<d_0$ and $0\le t\le T$,
\begin{equation}\label{eq:break-tube}
 C^{-1}r(t)\le J_0(t,\alpha)\le Cr(t),\qquad
 |\partial_\alpha\log Y_0(t,\alpha)|\le Ca^{-L}.
\end{equation}
The reference solution, $\lambda$ and $\alpha_0$ may depend on $a$
and are independent of $K$. The constants in \textup{(A1)} and
\textup{(A2)} and the radius $d_0$ are uniform in $a,K$.

\item \textup{Weighted estimate for the perturbation.}
For each fixed $K>0$, let $(\rho_1,u_1,\phi_1)$ be the exact solution
of \eqref{eq:ep} with initial data \eqref{eq:break-seed}.
With $d,A$ as in \eqref{eq:break-norms}, assume that
\begin{equation}\label{eq:conditional-weight}
 d(t)\le C_{B,D,m,K}\,a^{-P}E N^{-1/2}r(t)^{-\beta}
\end{equation}
whenever $0\le t\le T$, the perturbed solution is smooth on $[0,t]$
and $\sup_{0\le\tau\le t}A(\tau)\le\eta_0$.
Here $\eta_0>0$ is fixed sufficiently small. The smallness threshold
for $a$ in \textup{(A3)} may depend on $K$.
\end{enumerate}

\noindent
Then for every sufficiently small $\delta>0$, the parameters can be
chosen so that the perturbed solution $(\rho_1,u_1,\phi_1)$
in \textup{(A3)}, with maximal classical time $T_{\max}$,
has the following properties.
\begin{enumerate}[label=\textup{(C\arabic*)},leftmargin=3em,
                  labelsep=.55em,itemsep=.45em,topsep=.4em]
\item \textup{Small initial data and finite lifespan.}
The initial data are smooth, $\rho_1(0,x)>0$ for all $x$, and
\begin{equation}\label{eq:break-conclusion}
 \|(n_1,u_1)(0)\|_s\le\delta,\qquad
 0<T_{\max}<T\le C_s\delta^{-6}\log(1/\delta).
\end{equation}

\item \textup{Pointwise bounds.}
On $[0,T_{\max})$, the density $\rho_1$ stays uniformly close to
one and bounded away from zero, and the velocity $u_1$ stays bounded.

\item \textup{Compressive gradient blow-up.}
For at least one $\sigma\in\{+,-\}$,
\[
 \liminf_{t\uparrow T_{\max}}\inf_{x\in\mathbb R}
          \partial_x R_{1,\sigma}(t,x)=-\infty .
\]

\item \textup{Sobolev norm growth.}
The perturbed solution satisfies
\[
 \limsup_{t\uparrow T_{\max}}\|(n_1,u_1)(t)\|_s=\infty .
\]
In particular, for every $M>\|(n_1,u_1)(0)\|_s$ there is a time
$t_M\in(0,T_{\max})$ such that $\|(n_1,u_1)(t_M)\|_s=M$.
\end{enumerate}
\end{theorem}

\emph{Application to Theorem~\ref{thm:breaking}.}
For \textup{(A1)}, Theorem~\ref{thm:exact-reference} constructs the
exact reference solution on $[0,T]$, and \eqref{eq:un-exact} transfers
the bounds of Proposition~\ref{prop:gevrey} to this solution.
By Sobolev embedding, \eqref{eq:un-exact} also implies
\eqref{eq:packet-close}, so Proposition~\ref{prop:packet-contraction}
gives \textup{(A2)} with $L=0$ by
\eqref{eq:pump-jac}--\eqref{eq:packet-label}.
For \textup{(A3)}, Section~\ref{sec:sc-prefix} proves
\eqref{eq:physical-prefix-loss}. With the choices
\eqref{eq:finish-order}--\eqref{eq:finish-B}, we absorb the two
error terms by \eqref{eq:ex-tail} and \eqref{eq:nonlin-absorption}
to obtain \eqref{eq:finish-d} on each $[0,T']\subset[0,T]$ where the
perturbed solution is smooth and $\sup_{t\le T'}A(t)\le\eta_0$.
The solution in Theorem~\ref{thm:breaking} is this perturbed solution
$(\rho,u,\phi)=(\rho_1,u_1,\phi_1)$. With $a\sim\delta^2$ as in
Section~\ref{sec:conclusion}, \textup{(C1)} gives smooth data with
$\rho_{\rm in}>0$, $\|(\rho_{\rm in}-1,u_{\rm in})\|_s\le\delta$
and $T_{\max}<T\lesssim_{c,s}\delta^{-6}\log(1/\delta)$.
By \textup{(C2)}, $\rho$ and $u$ remain bounded and $\rho$ stays
bounded away from zero. For at least one sign, \textup{(C3)} and
\eqref{eq:break-invariants} give $\partial_x(u\pm c\log\rho)\to-\infty$
along a sequence with $t\uparrow T_{\max}$. Finally, by \textup{(C4)}
and continuity, $\|(\rho-1,u)(t)\|_s$ attains every value above
its initial value before $T_{\max}$.

\begin{proof}[Proof of Theorem~\ref{thm:conditional}]
We choose $D,B$ to make
the data small and to control the errors along $X_1$. With
$P,L,\beta$ fixed, take
\begin{equation}\label{eq:conditional-seed-budget}
 \begin{gathered}
 D>\max\{2P+10,L,3\},\qquad
 3+2B-(m-\tfrac32)D>\tfrac12,\\
 \kappa_B:=3+(2-\beta)B+\tfrac32D-P>0 .
 \end{gathered}
\end{equation}
The stronger condition on $\kappa_B$ in
\eqref{eq:nonlin-parameters} will be used to prove
\eqref{eq:conditional-weight}. Here we fix $K$ and let $a\downarrow0$.
We will choose $K$ using only the reference bounds and the fixed
neighborhood of the equilibrium.

At $t=0$, \eqref{eq:break-difference} and \eqref{eq:break-seed} give
\[
 v=\tfrac12 w_+,\qquad n_1-n_0=(1+n_0)(e^{w_+/(2c)}-1),\qquad
 \|\partial_x^k w_+\|_{L^2}
 =m_0(0,\alpha_0)E N^{k-1/2}\|H^{(k)}\|_{L^2}.
\]
By \eqref{eq:break-reference}, the Sobolev product and composition
estimates, and \eqref{eq:conditional-seed-budget},
\begin{equation}\label{eq:break-cost}
 \begin{aligned}
 d(0)&\sim E N^{-1/2},\qquad A(0)\lesssim E,\\
 \|e(0)\|_m&\lesssim E N^{m-1/2}
 \lesssim_K a^{3+2B-(m-3/2)D}=o(\sqrt a).
 \end{aligned}
\end{equation}
To pass from \eqref{eq:break-cost} to breakdown, we will prove
\[
 \kappa(t)\gtrsim r(t)^{-2},\qquad
 \int_0^t Y(\tau)^2|G(\tau)|\,d\tau=o(g_{\rm seed})
\]
on every smooth interval $[0,t]\subset[0,T]$. The second bound
allows us to use the reciprocal argument for \eqref{eq:ray-riccati}
even when $G$ changes sign.

\subsection{Pointwise bounds from the physical \texorpdfstring{$L^2$}{L2} norm}

We need a bound for $A$ in terms of $d$ that remains valid even
when a negative derivative becomes large. First work on any smooth
interval $[0,t]\subset[0,T]$ with $A\le\eta_0$. By
\eqref{eq:break-reference} and the maximum principle in \eqref{eq:ep},
\begin{equation}\label{eq:break-pointwise}
 \begin{aligned}
 \tfrac12\le\rho_i\le 2,\qquad
 \inf_x\log\rho_i&\le\phi_i\le\sup_x\log\rho_i,\\
 \|\phi_{i,xx}\|_{L^\infty}&=\|e^{\phi_i}-\rho_i\|_{L^\infty}\lesssim1,
 \qquad i=0,1 .
 \end{aligned}
\end{equation}
Since $NE=g_{\rm seed}$, equations \eqref{eq:break-seed} and
\eqref{eq:break-reference} give
$\|g_{1,\pm}(0)\|_{L^\infty}\lesssim a+g_{\rm seed}$.
By \eqref{eq:break-slope} and \eqref{eq:break-pointwise},
\[
 D_{1,\pm}g_{1,\pm}\ge c_1g_{1,\pm}^2-C,\qquad c_1>0 .
\]
The right side is positive at any sufficiently negative constant.
Comparison along both families gives
\begin{equation}\label{eq:break-onesided}
 g_{1,\pm}\ge-C
 \quad\Longrightarrow\quad R_{1,\pm,x}\le C
 \quad\Longrightarrow\quad \partial_xw_\pm\le C .
\end{equation}

To see why one side suffices, take $f_x\le C$, $C>0$.
If $f(x)=\varepsilon M$ with $M>0$ and $\varepsilon=\pm1$, then
\[
 \varepsilon f(x-\varepsilon y)\ge M-Cy\ge M/2
 \quad(0\le y\le M/(2C)),\qquad
 \|f\|_{L^2}^2\ge\frac{M^3}{8C}.
\]
Applying this to $w_\pm$ and using \eqref{eq:break-difference}
and \eqref{eq:break-norms}, we obtain
\begin{equation}\label{eq:break-amplitude}
 A(t)^3\lesssim\sum_\pm\|w_\pm(t)\|_{L^\infty}^3
 \lesssim\sum_\pm\|w_\pm(t)\|_{L^2}^2\lesssim d(t)^2 .
\end{equation}
In particular, \eqref{eq:break-amplitude} is available in the proof
of \eqref{eq:nonlin-absorption} before using
\eqref{eq:conditional-weight}.

Now \eqref{eq:conditional-weight}, \eqref{eq:break-scales} and
$r(t)\ge j$ imply
\begin{equation}\label{eq:break-small}
 \begin{aligned}
 d_*(t):=\sup_{0\le\tau\le t}d(\tau)
 &\lesssim_{B,D,m,K}a^{-P}E N^{-1/2}r(t)^{-\beta}\\
 &\lesssim_{B,D,m,K} a^{3+(2-\beta)B+3D/2-P}=a^{\kappa_B}.
 \end{aligned}
\end{equation}
By \eqref{eq:conditional-seed-budget} and \eqref{eq:break-amplitude},
$\sup_{\tau\le t}A(\tau)\lesssim_{B,D,m,K} a^{2\kappa_B/3}<\eta_0/2$.
Starting with \eqref{eq:break-cost}, continuity proves these estimates
on every smooth $[0,t]\subset[0,T]$. In the rest of the proof all
time integrals involving the perturbed solution are taken on such
intervals.

We also need the force difference in \eqref{eq:break-transport}.
Subtracting the Poisson equations gives
\[
 -\partial_x^2\Delta\phi
 +\left(\int_0^1e^{\phi_0+\theta\Delta\phi}\,d\theta\right)
 \Delta\phi=\rho_1-\rho_0.
\]
By \eqref{eq:break-pointwise}, the coefficient in parentheses lies
between $1/2$ and $2$. Testing against $\Delta\phi$ and then using
the equation to estimate $\partial_x^2\Delta\phi$, we find
\begin{equation}\label{eq:break-elliptic}
 \begin{aligned}
 \|\Delta\phi_x\|_{L^2}^2+\tfrac12\|\Delta\phi\|_{L^2}^2
 &\le d(t)\|\Delta\phi\|_{L^2},\\
 \|\Delta\phi\|_{W^{1,\infty}}\lesssim\|\Delta\phi\|_{H^2}
 &\lesssim d(t).
 \end{aligned}
\end{equation}

\subsection{The flux across a left-going characteristic}

To estimate $w_+$ on $X_1$, we need $w_-$ there by
\eqref{eq:break-transport}. On any left-going characteristic
$\dot X_-=u_1(t,X_-)-c$, the same equation gives
\begin{equation}\label{eq:break-minus}
 \frac{d}{dt}w_-(t,X_-)+\tfrac12 R_{0,-,x}w_-
 =-\Delta\phi_x-\tfrac12 R_{0,-,x}w_+ .
\end{equation}
The ray crosses the packet since $\frac{d}{dt}(X_--Vt)\le-c$
for small $a$. Changing variables to $a(X_--Vt)$ in
\eqref{eq:break-reference}, for $k=1,2$ we have
\begin{equation}\label{eq:break-crossing}
 \int_0^t |R_{0,-,x}(\tau,X_-(\tau))|^k\,d\tau
 \lesssim a^{k-1}\int_{\mathbb R}\langle y\rangle^{-2k}\,dy
       +T e^{-kb/a}\lesssim a^{k-1}.
\end{equation}
With $k=1$, \eqref{eq:break-crossing} bounds the integrating factor
in \eqref{eq:break-minus} above and away from zero. Using $w_-(0)=0$,
\eqref{eq:break-elliptic} and Cauchy--Schwarz with $k=2$ gives
\begin{equation}\label{eq:break-need-trace}
 |w_-(t,X_-(t))|\lesssim t\,d_*(t)
 +\sqrt a\left(\int_0^t|w_+(\tau,X_-(\tau))|^2\,d\tau\right)^{1/2}.
\end{equation}

The last integral in \eqref{eq:break-need-trace} is a trace on a
curve. To recover it from the spatial $L^2$ norm, we integrate an
energy balance over $x>X_-(t)$. The two speeds relative to this
boundary are $2c$ and $0$ for the perturbed solution. Thus the
quadratic part of the boundary flux will select $w_+$.

\emph{The relative energy.}
Write $U_i=(\rho_i,u_i)$ in the conservation law, so $U_1-U_0=e$.
Separating the force in \eqref{eq:ep} gives
\[
 \partial_t U_i+\partial_x F_I(U_i)=S_i,\qquad
 F_I(U)=\binom{\rho u}{u^2/2+c^2\log\rho},\qquad
 S_i=\binom{0}{-\phi_{i,x}} .
\]
The kinetic and internal energies give the entropy pair
\begin{equation}\label{eq:break-entropy}
 \begin{aligned}
 \eta(U)&=\rho u^2/2+c^2(\rho\log\rho-\rho+1),\\
 q(U)&=u(\rho u^2/2+c^2\rho\log\rho),\\
 q'&=\eta'F_I',\qquad
 \eta''=\begin{pmatrix}c^2/\rho&u\\u&\rho\end{pmatrix},\qquad
 \eta''F_I'=(\eta''F_I')^{\mathsf T}.
 \end{aligned}
\end{equation}
To obtain a density quadratic in $e$ we use the relative entropy
construction of Dafermos \cite{Dafermos} and DiPerna \cite{DiPerna}.
Subtracting the constant and linear terms in $\eta$ and using
$q'=\eta'F_I'$ for the flux gives
\begin{equation}\label{eq:break-relative}
 \begin{aligned}
 \eta_{\rm rel}&=\eta(U_1)-\eta(U_0)-\eta'(U_0)e,\\
 q_{\rm rel}&=q(U_1)-q(U_0)-\eta'(U_0)\big(F_I(U_1)-F_I(U_0)\big).
 \end{aligned}
\end{equation}
Let $H_0=\eta''(U_0)$. Differentiation in \eqref{eq:break-relative}
first gives
\[
 \begin{aligned}
 \partial_t\eta_{\rm rel}+\partial_x q_{\rm rel}
 &=(\eta'(U_1)-\eta'(U_0))S_1
   -(H_0e)\cdot\partial_t U_0\\
 &\quad -(H_0\partial_xU_0)\cdot(F_I(U_1)-F_I(U_0)).
 \end{aligned}
\]
Substitute $\partial_tU_0=S_0-F_I'(U_0)\partial_xU_0$ and use the
symmetry in \eqref{eq:break-entropy}. We obtain
\begin{equation}\label{eq:break-balance}
 \begin{aligned}
 \partial_t\eta_{\rm rel}+\partial_x q_{\rm rel}&=\mathfrak r,\\
 \mathfrak r
 &=(\eta'(U_1)-\eta'(U_0))(S_1-S_0)\\
 &\quad +\big(\eta'(U_1)-\eta'(U_0)-e^{\mathsf T}H_0\big)S_0\\
 &\quad -(H_0\partial_xU_0)\cdot
       \big(F_I(U_1)-F_I(U_0)-F_I'(U_0)e\big).
 \end{aligned}
\end{equation}
Here gradients are rows. By \eqref{eq:break-pointwise} and
$\|\phi_{0,x}\|_{L^\infty}^2\lesssim
\|\phi_0\|_{L^\infty}\|\phi_{0,xx}\|_{L^\infty}$, the reference
source is bounded. Taylor's formula, \eqref{eq:break-reference}
and \eqref{eq:break-elliptic} yield
\begin{equation}\label{eq:break-source}
 \begin{aligned}
 |\eta_{\rm rel}|+|q_{\rm rel}|&\lesssim |e|^2,\\
 |\mathfrak r|&\lesssim |e|\,|\Delta\phi_x|+|e|^2,\qquad
 \|\mathfrak r(t)\|_{L^1}\lesssim d(t)^2.
 \end{aligned}
\end{equation}

\emph{The boundary term.}
The linearizations of \eqref{eq:break-difference} diagonalize
$F_I'(U_0)$. Indeed, for $\sigma=\pm1$,
\[
 z_\sigma=v+\sigma c\frac{\rho_1-\rho_0}{\rho_0}
       =w_\sigma+O(|e|^2),\qquad
 (\sigma c/\rho_0,1)F_I'(U_0)
 =(u_0+\sigma c)(\sigma c/\rho_0,1).
\]
Differentiating $q'=\eta'F_I'$ in \eqref{eq:break-entropy} cancels
the term $\eta'(U_0)F_I''(U_0)$ in the expansion of $q_{\rm rel}$.
Thus \eqref{eq:break-relative} gives
\[
 \begin{aligned}
 \binom{\eta_{\rm rel}}{q_{\rm rel}}
 &=\frac12\binom{e^{\mathsf T}H_0e}{e^{\mathsf T}H_0F_I'(U_0)e}
       +O(|e|^3)\\
 &=\frac{\rho_0}{4}\sum_{\sigma=\pm1}
 \left(1+\frac{\sigma u_0}{c}\right)z_\sigma^2
       \binom{1}{u_0+\sigma c}+O(|e|^3).
 \end{aligned}
\]
On $X_-$ we have $\dot X_-=u_0-c+v$. The term $v\eta_{\rm rel}$
is cubic and the $\sigma=-1$ term cancels to second order. Hence
\begin{equation}\label{eq:break-boundary}
 \begin{aligned}
 q_{\rm rel}-\dot X_-\eta_{\rm rel}
 &=\tfrac12\rho_0(c+u_0)w_+^2+O(|e|^3)\\
 &\ge c_2|w_+|^2-CA(t)^3,\qquad c_2>0 .
 \end{aligned}
\end{equation}
To check the boundary orientation, integrate \eqref{eq:break-balance}
to the right of the ray,
\[
 \begin{aligned}
 I(t)&=\int_{X_-(t)}^\infty\eta_{\rm rel}(t,x)\,dx,\\
 I'(t)&=(q_{\rm rel}-\dot X_-\eta_{\rm rel})(t,X_-(t))
             +\int_{X_-(t)}^\infty\mathfrak r(t,x)\,dx.
 \end{aligned}
\]
The bounds \eqref{eq:break-source} justify passage to the half-line
by cutoffs and give $|I(t)|\lesssim d(t)^2$. Integrating
\eqref{eq:break-boundary} and applying \eqref{eq:break-amplitude},
we obtain the desired trace, uniformly in $X_-$,
\begin{equation}\label{eq:raytrace}
 \begin{aligned}
 \int_0^t|w_+(\tau,X_-(\tau))|^2\,d\tau
 &\lesssim |I(t)|+|I(0)|+
 \int_0^t\big(A(\tau)^3+d(\tau)^2\big)\,d\tau\\
 &\lesssim(1+t)d_*(t)^2 .
 \end{aligned}
\end{equation}
Every point at time $t$ lies on such a ray. Substituting
\eqref{eq:raytrace} into \eqref{eq:break-need-trace} proves
\begin{equation}\label{eq:oppositeamp}
 \|w_-(t)\|_{L^\infty}\lesssim Q(t)d_*(t),\qquad
 Q(t)=t+\sqrt{a(1+t)} .
\end{equation}

\subsection{Comparison along the perturbed right-going characteristic}

To use \eqref{eq:break-tube} at $X_1(t)$ we must find the initial
label of the reference characteristic passing through that point.
Define $\zeta(t)$ by
\begin{equation}\label{eq:break-label}
 X_0(t,\zeta(t))=X_1(t),\qquad
 \zeta(0)=\alpha_0,\qquad
 \zeta'(t)=\frac{v(t,X_1(t))}{J_0(t,\zeta(t))}.
\end{equation}
The last identity follows by differentiation. The inverse exists
since $J_0>0$ by \eqref{eq:packet-target} and the velocity is bounded.
Along $X_1$, equations \eqref{eq:break-reference-weight} and
\eqref{eq:break-label} give
\begin{equation}\label{eq:break-weight-shift}
 \frac{d}{dt}\log Y_0(t,\zeta(t))
 =\tfrac12 R_{0,+,x}(t,X_1)
 +\zeta'(t)\,\partial_\alpha\log Y_0(t,\zeta(t)).
\end{equation}
The first term cancels the diagonal term in \eqref{eq:break-transport}.
In the next calculation $Y_0$ and its label derivative are evaluated
at $(t,\zeta(t))$, and the fields at $(t,X_1(t))$. We have
\begin{equation}\label{eq:break-weighted-w}
 (Y_0w_+)'=-Y_0\big(\Delta\phi_x+\tfrac12 R_{0,+,x}w_-\big)
       +\zeta'\partial_\alpha\log Y_0\, (Y_0w_+).
\end{equation}

By \eqref{eq:break-reference} and \eqref{eq:break-tube},
$Y_0\sim r$ while $|\zeta-\alpha_0|<d_0$. This suggests the
following bounds on an interval starting at zero,
\begin{equation}\label{eq:break-bootstrap}
 |\zeta(t)-\alpha_0|<d_0,\qquad
 r(t)|w_\pm(t,X_1(t))|\le E .
\end{equation}
Both hold strictly at $t=0$ by \eqref{eq:break-seed}. Under
\eqref{eq:break-bootstrap}, \eqref{eq:break-difference} gives
$|v|\le E/r$. Hence, by \eqref{eq:break-label},
\eqref{eq:break-gain} and \eqref{eq:break-scales},
\begin{equation}\label{eq:break-drift}
 \begin{aligned}
 |\zeta(t)-\alpha_0|
 &\le\int_0^t|\zeta'|\,d\tau
 \lesssim E\int_0^T r^{-2}\,d\tau
 \lesssim \frac{E}{\lambda j^2}=\frac K N,\\
 \int_0^t|\zeta'\partial_\alpha\log Y_0|\,d\tau
 &\lesssim a^{-L}\frac K N=o(1).
 \end{aligned}
\end{equation}
Here $D>L$ by \eqref{eq:conditional-seed-budget}. Thus the label
stays within $d_0/2$ of $\alpha_0$ for small $a$, and the last
coefficient in \eqref{eq:break-weighted-w} has small time integral.

It remains to estimate the other two terms in
\eqref{eq:break-weighted-w}. From \eqref{eq:break-time},
$Q(T)\lesssim_B a^{-3}\log(1/a)$. By \eqref{eq:oppositeamp} and
\eqref{eq:break-small},
\begin{equation}\label{eq:break-small-minus}
 \frac{r(t)\|w_-(t)\|_{L^\infty}}{E}
 \lesssim_{B,D,m,K} a^{-P}N^{-1/2}Q(T)r(t)^{1-\beta}
 \lesssim_{B,D,m,K} a^{D/2-P-3}\log(1/a)=o(1).
\end{equation}
For the right-going family we retain $r^{1-\beta}$ in the
integral. Equations \eqref{eq:break-elliptic}, \eqref{eq:break-reference}
and \eqref{eq:oppositeamp} give
\[
 \begin{aligned}
 &\int_0^t Y_0\big(|\Delta\phi_x|+\tfrac12|R_{0,+,x}w_-|\big)\,d\tau\\
 &\qquad\lesssim (1+aQ(T))\int_0^t r(\tau)d_*(\tau)\,d\tau\\
 &\qquad\lesssim_{B,D,m,K}
 E a^{-P}N^{-1/2}(1+aQ(T))\int_0^T r(\tau)^{1-\beta}\,d\tau .
 \end{aligned}
\]
By \eqref{eq:break-beta}, the last bound divided by $E$ is at most
a fixed multiple of
\begin{equation}\label{eq:conditional-ray-loss}
 a^{-P}N^{-1/2}\frac{1+aQ(T)}{(1-\beta)\lambda}
 \lesssim_{B,\beta} a^{D/2-P-5}\log(1/a)=o(1).
\end{equation}
This is where $D>2P+10$ in \eqref{eq:conditional-seed-budget}
is used. Since $w_+(0,\alpha_0)=0$, integrating
\eqref{eq:break-weighted-w} with \eqref{eq:break-drift} and
\eqref{eq:conditional-ray-loss} yields
\[
 r(t)|w_+(t,X_1(t))|\lesssim |Y_0w_+|(t)\le e^{o(1)}o(E)=o(E).
\]
Together with \eqref{eq:break-small-minus} and
\eqref{eq:break-drift}, this improves \eqref{eq:break-bootstrap}
and proves it throughout every smooth interval under consideration.

By \eqref{eq:break-small}, $d(t)\lesssim E/r(t)$ since $D/2>P$
and $\beta<1$. Thus \eqref{eq:break-difference},
\eqref{eq:break-bootstrap} and \eqref{eq:break-elliptic} give
\begin{equation}\label{eq:break-on-ray}
 \big(|v|+|\rho_1-\rho_0|+|m_1-m_0|+|\Delta\phi|\big)(t,X_1(t))
 \lesssim E/r(t).
\end{equation}

\subsection{The Riccati inequality and the time of breakdown}

We return to \eqref{eq:ray-riccati}. The exact integrating factor
$Y$ there is evaluated on the perturbed ray. Subtracting
\eqref{eq:break-weight-shift} from \eqref{eq:break-true-weight}
compares it with the reference weight at the same point,
\[
 \frac{d}{dt}\log\frac{Y(t)}{Y_0(t,\zeta(t))}
 =-\tfrac12(m_1-m_0)g_{0,+}-\zeta'\partial_\alpha\log Y_0 .
\]
The initial ratio is one. Since \eqref{eq:break-reference} gives
$|g_{0,+}|+|\partial_xg_{0,+}|\lesssim a$, we obtain from
\eqref{eq:break-on-ray} and \eqref{eq:break-drift}
\begin{equation}\label{eq:break-ratio}
 \begin{aligned}
 \left|\log\frac{Y(t)}{Y_0(t,\zeta(t))}\right|
 &\lesssim aE\int_0^T r(\tau)^{-1}\,d\tau +\frac{K a^{-L}}{N}\\
 &\lesssim \frac{aE}{\lambda j}+\frac{K a^{-L}}{N}
 =\frac K N(aj+a^{-L})=o(1).
 \end{aligned}
\end{equation}
In particular, \eqref{eq:break-tube}, \eqref{eq:break-pointwise}
and \eqref{eq:break-ratio} imply
\begin{equation}\label{eq:break-kappa}
 Y(t)\sim r(t),\qquad
 \kappa(t)=\frac{m_1(t,X_1)}{2Y(t)^2}\ge k_0r(t)^{-2}.
\end{equation}
Indeed \eqref{eq:break-ratio} gives $Y\le2Y_0$ for small $a$ at
fixed $K$. Thus $k_0>0$ can be chosen independently of $K$.

In \eqref{eq:break-dg}, the Poisson equation has already expressed
the force derivative in terms of the density and potential. Hence
\eqref{eq:break-on-ray} gives
\[
 |G|\lesssim a^2|m_1-m_0|+a|v|+|\rho_1-\rho_0|+|\Delta\phi|
 \lesssim E/r .
\]
By \eqref{eq:break-kappa}, \eqref{eq:break-scales} and $D>3$,
\begin{equation}\label{eq:break-forcing}
 \int_0^t Y(\tau)^2 |G(\tau)|\,d\tau
 \lesssim E\int_0^T r(\tau)\,d\tau
 \le\frac{E}{\lambda}
 =\frac{g_{\rm seed}}{N\lambda}
 \lesssim a^{D-3}g_{\rm seed}=o(g_{\rm seed}).
\end{equation}
We have $b_1(0)\ge g_{\rm seed}/2$ by
\eqref{eq:break-initial-slope}. The error in
\eqref{eq:break-forcing} can have either sign, so we integrate
\eqref{eq:ray-riccati} before taking a reciprocal. This gives
\begin{equation}\label{eq:break-comparison}
 b_1(t)\ge Z(t):=\tfrac12 b_1(0)+\int_0^t\kappa(\tau)b_1(\tau)^2\,d\tau
 >0,\qquad Z'\ge\kappa Z^2.
\end{equation}
Consequently \eqref{eq:break-comparison} and \eqref{eq:break-kappa}
imply
\[
 0<\frac1{Z(t)}
 \le\frac2{b_1(0)}-\int_0^t\kappa(\tau)\,d\tau
 \le\frac4{K\lambda j^2}-\frac{k_0}{2\lambda}(e^{2\lambda t}-1).
\]
Choose $K$ with $k_0K>8$, then take $a$ so small that
$j^2+8/(k_0K)<1$. For all $t<\min\{T,T_{\max}\}$ we have
\begin{equation}\label{eq:break-deadline}
 e^{2\lambda t}<1+\frac8{k_0Kj^2}<j^{-2}=e^{2\lambda T}.
\end{equation}
Taking the supremum in \eqref{eq:break-deadline} proves
\[
 T_{\max}\le\frac1{2\lambda}\log\left(1+\frac8{k_0Kj^2}\right)<T .
\]
This argument permits loss of regularity on another characteristic
before the indicated time.

\subsection{Continuation and the physical Sobolev norm}

It remains to identify the quantity that becomes unbounded.
By \eqref{eq:break-reference}, \eqref{eq:break-amplitude} and
\eqref{eq:break-small},
\begin{equation}\label{eq:break-near}
 \sup_{0\le t<T_{\max}}\|(n_1,u_1)(t)\|_{L^\infty}
 \lesssim_{B,D,m,K} a+a^{2\kappa_B/3}=o(1).
\end{equation}
In this neighborhood the symmetric system in
Section~\ref{sec:lifespan} gives a continuation criterion involving
only first derivatives. Indeed, for $W=(c\log\rho_1,u_1)^{\mathsf T}$,
\eqref{eq:lf-log} reads
\[
 \partial_tW+
 \begin{pmatrix}u_1&c\\c&u_1\end{pmatrix}\partial_xW
 =\binom{0}{-\phi_{1,x}},\qquad
 (1-\partial_x^2)\phi_1=n_1-(e^{\phi_1}-1-\phi_1).
\]
By \eqref{eq:break-pointwise} and \eqref{eq:break-near},
$\|\phi_1\|_{L^\infty}=o(1)$. Tame composition and absorption give
\begin{equation}\label{eq:break-high-phi}
 \begin{aligned}
 \|\phi_1\|_{H^{m+1}}
 &\le\|n_1\|_{H^{m-1}}+
 C_m\|\phi_1\|_{L^\infty}\|\phi_1\|_{H^{m-1}}\\
 &\le C_{c,m}\|W\|_{H^{m-1}}+\tfrac12\|\phi_1\|_{H^{m+1}} .
 \end{aligned}
\end{equation}
For $1\le k\le m$ the commutator is bounded by
\[
 \|[\partial_x^k,u_1]\partial_xW\|_{L^2}
 \lesssim_m\|u_{1,x}\|_{L^\infty}\|W\|_{H^k}
 +\|u_1\|_{H^k}\|\partial_xW\|_{L^\infty}.
\]
Integration by parts in the symmetric system and
\eqref{eq:break-high-phi} therefore give
\begin{equation}\label{eq:break-continue}
 \frac{d}{dt}\|W\|_{H^m}^2
 \le C_{c,m}\big(1+\|\partial_xW\|_{L^\infty}\big)\|W\|_{H^m}^2.
\end{equation}
On bounded $H^m$ sets satisfying \eqref{eq:break-near}, the
elliptic linearization $-\partial_x^2+e^{\phi_1}$ has a bounded
inverse from $H^{m-1}$ to $H^{m+1}$ by coercivity and the equation.
The local theory of Section~\ref{sec:lifespan} \cite{Kato,IT}
therefore gives continuation under a uniform $H^m$ bound.
Integrating \eqref{eq:break-continue} gives
\[
 \|W(t)\|_{H^m}\le\|W(0)\|_{H^m}
 \exp\left(C_{c,m}t+
 C_{c,m}\int_0^t\|\partial_xW(\tau)\|_{L^\infty}\,d\tau\right).
\]
Since $T_{\max}<\infty$, the integral must diverge as
$t\uparrow T_{\max}$.
Now $2u_{1,x}=R_{1,+,x}+R_{1,-,x}$ and
$2c(\log\rho_1)_x=R_{1,+,x}-R_{1,-,x}$. The upper bounds in
\eqref{eq:break-onesided} and Sobolev embedding give
\[
 \begin{aligned}
 \limsup_{t\uparrow T_{\max}}\max_{\pm}\sup_x(-R_{1,\pm,x}(t,x))
 &=\infty,\\
 \max_{\pm}\|R_{1,\pm,x}(t)\|_{L^\infty}
 &\lesssim_{c,s}\|(n_1,u_1)(t)\|_s .
 \end{aligned}
\]
This proves compressive breakdown and the stated norm divergence.
Continuity in $H^s$ gives passage through each intermediate size.

Finally, with the auxiliary parameters fixed,
\eqref{eq:break-reference} and \eqref{eq:break-cost} give
$\|(n_1,u_1)(0)\|_s\le C'\sqrt a$. Taking
$a=(\delta/(2C'))^2$ in \eqref{eq:break-time} proves
\eqref{eq:break-conclusion},
\[
 \|(n_1,u_1)(0)\|_s\le\delta,\qquad
 0<T_{\max}<\frac B\lambda\log(1/a)
 \le C_s\delta^{-6}\log(1/\delta).
 \qedhere
\]
\end{proof}
\section{The stationary carrier and its acoustic means}\label{sec:compact}

To prove Theorem~\ref{thm:breaking} by Theorem~\ref{thm:conditional}
we need two comparisons on the time interval in \eqref{eq:break-time}.
First, we must show that the exact reference follows the packet.
Second, we must bound the effect of perturbing its initial $R_+$.
The required estimates are
\begin{equation}\label{eq:cm-goals}
 \begin{aligned}
 \sup_{0\le t\le T}\|(\rho_0-\rho_B,u_0-u_B)(t)\|_m
     &\le e^{-b'/a},\\
 \sup_{0\le t\le T'} e^{-\beta\lambda t}
       \|(\rho_1-\rho_0,u_1-u_0)(t)\|_{L^2}
     &\lesssim a^{-P}E N^{-1/2}.
 \end{aligned}
\end{equation}
The first line gives \eqref{eq:break-reference} and, by
Proposition~\ref{prop:packet-contraction}, \eqref{eq:break-tube}.
The second gives \eqref{eq:conditional-weight} on the intervals
$[0,T']$ specified in \textup{(A3)} of Theorem~\ref{thm:conditional}.

The two estimates require different bounds on the linearized flow.
In the first line of \eqref{eq:cm-goals}, the residual
$O(e^{-b/a})$ in \eqref{eq:packet-exp} permits a loss
$\exp(o(1/a))$. This allows us to restart on short intervals
with arbitrary initial errors. In the second line we must fix
the power $P$ \emph{before} the compression parameter $B$. Direct
integration of an $O(a^3)$ growth rate could cost
\[
 \exp(Ca^3T)=a^{-CB/\lambda_0},\qquad \lambda=\lambda_0a^3.
\]
To avoid this dependence on $B$, we estimate the evolution over the
full interval after separating translation and phase.

Here we derive a stationary linear system for the carrier and the
two acoustic branches near zero frequency. For arbitrary initial
errors, Proposition~\ref{prop:unseeded-block} in
Section~\ref{sec:unseeded-block} gives the short-time estimate
used in \eqref{eq:ref-block-compact} and
Theorem~\ref{thm:exact-reference}. For the full interval,
Proposition~\ref{prop:compact-frozen} gives the energy estimate
extended to the physical coefficients in
Proposition~\ref{prop:seeded-model}. Proposition~\ref{prop:compact-transfer}
specifies how to combine it with the exterior estimate of
Section~\ref{sec:comparison}. Section~\ref{sec:global-extraction}
verifies the required inequalities and obtains
\eqref{eq:physical-prefix-loss}.

\subsection{The interaction between the carrier and the means}

We first locate the frequencies that must be kept together. Use
$z,y,V,\theta,\Omega$ from \eqref{eq:packet-vars} and the dispersion
relation in \eqref{eq:lf-branches}. In the frame of the envelope,
the frequency on branch $j=\pm1$ is $R_j(k)=jF(k)-Vk$. Removing
the phase of the fundamental at each of $\pm p$ gives, for
$\iota=\pm1$,
\begin{equation}\label{eq:cm-phases}
 \begin{aligned}
 K_\iota(x)&=R_+(\iota p+x)-\iota\Omega
  =-\iota\omega a^2-\nu a^2x+\iota d_2x^2+O(|x|^3),\\
 R_j(l)&=(jA_0-c)l+O(a^2|l|+|l|^3),\qquad A_0=A(0).
 \end{aligned}
\end{equation}
Here $x$ denotes a frequency offset, and $l$ is the frequency of a
mean. The first line uses $F'(\pm p)=c$ in
\eqref{eq:packet-curvature}. The second uses $A'(0)=0$.
A mean is the slowly varying zeroth harmonic in
\eqref{eq:packet-quadratic}. Multiplication by the fundamental in
\eqref{eq:packet-first} shifts $k$ by $\pm p+a\zeta$, where
$\zeta$ is an envelope frequency. The leading interactions therefore
include the paths
\[
 (+,\iota p+x)\ \longrightarrow\ (j,l)\
 \longrightarrow\ (+,\iota' p+x'),\qquad j,\iota,\iota'=\pm1 .
\]
We call the frequencies near $\pm p$ on the positive branch the
carrier or hard frequencies, and those near zero on either branch
the mean or soft frequencies.

For $x=O(a)$ the first line of \eqref{eq:cm-phases} has size $O(a^2)$.
We therefore use slow time $\tau=a^2t$ and position $y=az$.
The physical time in \eqref{eq:break-time} and its slow counterpart
are related by
\begin{equation}\label{eq:cm-scales}
 \begin{gathered}
 B_{\rm slow}=B/\lambda_0,\qquad
 T=\frac{B}{\lambda}\log(1/a)=B_{\rm slow}a^{-3}\log(1/a),\\
 S=a^2T=B_{\rm slow}a^{-1}\log(1/a),\qquad r(T)=a^B .
 \end{gathered}
\end{equation}
Constants subscripted by $B$ may depend on the fixed ratio
$B/\lambda_0$.
To include many envelope frequencies in a shrinking physical interval,
let $\chi$ be real, even, smooth, equal to one on $[-1,1]$ and zero
outside $[-2,2]$. Put
\begin{equation}\label{eq:cm-cut}
 R=a^{-\xi},\quad d=aR,\quad 0<\xi<1/9,\qquad
 P_R=\chi(D_y/R),\quad P(l)=\chi(l/d).
\end{equation}
Thus $a\ll d\ll1$ and $P(a\eta)=\chi(\eta/R)$ is the symbol of $P_R$.
Below $P(l)$ denotes this cutoff in physical frequency, whereas
$P=A(p)$ is the phase speed in Section~\ref{sec:pump}.

\emph{The branch normalization.}
In \eqref{eq:packet-local} eliminate $\phi$ using the Poisson
equation. For a density variation $\dot n$ we have
\[
 (-\partial_z^2+e^\phi)\dot\phi=\dot n,\qquad
 \dot\phi=(-\partial_z^2+e^\phi)^{-1}\dot n .
\]
The dots here denote variations. Exchanging the two components of
the differentiated flux makes it symmetric. With
$\mathsf S=\left(\begin{smallmatrix}0&1\\1&0\end{smallmatrix}\right)$,
the linearized equation in $z$ is
\begin{equation}\label{eq:cm-hessian}
 \partial_t\binom{\dot n}{\dot u}
 =-\mathsf S\partial_z K_V\binom{\dot n}{\dot u},\qquad
 K_V=\begin{pmatrix}
 c^2/\rho+(-\partial_z^2+e^\phi)^{-1}&u-V\\
 u-V&\rho
 \end{pmatrix}.
\end{equation}
The Poisson operator $-\mathsf S\partial_z$ is independent of the
state. The columns $r_j$ and rows $l_j$ following \eqref{eq:packet-flux}
diagonalize the evolution at rest. Their normalization in the
symmetric form follows from
\[
 l_i(k)\mathsf S l_j(k)^{\mathsf T}
 =\frac{j}{2A(k)}\mathbf 1_{i=j}.
\]
In particular the factor $|k|$ in the Poisson operator can be
removed near $\pm p$. The weight $|k|^{-1/2}$ would be singular at
zero, so we stop its growth at $|k|\sim d$. Choose a smooth positive
even $w_d$ with
\begin{equation}\label{eq:cm-weight}
 \begin{aligned}
 w_d(k)&=|k|^{-1/2} &&\text{near }\pm p,\\
 w_d(k)&\sim(d+|k|)^{-1/2} &&\text{near }0,\\
 |\partial_k^m w_d^{\pm1}(k)|
 &\lesssim_m(d+|k|)^{-m}w_d^{\pm1}(k)
 &&\text{on compact frequency intervals}.
 \end{aligned}
\end{equation}
We may take $w_d=d^{-1/2}$ on $|k|\le8d$ and $w_d=1$ for large $|k|$.
With $D_z=-\mathrm i\partial_z$ the corresponding branch variables are
\begin{equation}\label{eq:cm-coordinates}
 \begin{aligned}
 c_d(k)&=\sqrt{2A(k)}\,w_d(k),&
 g_j&=\tfrac12c_d(D_z)(\dot n+j A(D_z)^{-1}\dot u),\\
 \binom{\widehat{\dot n}}{\widehat{\dot u}}(k)
 &=\sum_j\frac{r_j(k)}{c_d(k)}\widehat g_j(k),&
 J_j(k)&=-\mathrm i jk\,w_d(k)^2 .
 \end{aligned}
\end{equation}
Indeed the Poisson symbol in these variables is
$-\mathrm i k\,c_d^2 l_i\mathsf S l_j^{\mathsf T}
=J_j(k)\mathbf 1_{i=j}$. At the constant state the corresponding
Hessian entry is $(A(k)-jV)/w_d(k)^2$, giving
$J_j(k)(A(k)-jV)/w_d(k)^2=-\mathrm i R_j(k)$.
By \eqref{eq:cm-weight}, $J_+(\iota p+x)=-\mathrm i\iota$
on the carrier bands.

\emph{The first variation.}
In \eqref{eq:cm-hessian} vary $(n,u)$ at rest in the direction
$(n_1,Pn_1)$ of \eqref{eq:packet-first}. Since $\delta e^\phi=L(D_z)n_1$ at rest,
differentiating the identity
$(-\partial_z^2+e^\phi)(-\partial_z^2+e^\phi)^{-1}=I$ gives
\begin{equation}\label{eq:cm-first}
 K_1=\begin{pmatrix}
 -c^2n_1-L(D_z)\big(L(D_z)n_1\big)L(D_z)&Pn_1\\
 Pn_1&n_1
 \end{pmatrix}.
\end{equation}
The middle factor in the product is multiplication by $L(D_z)n_1$.
For input $(\alpha,k')$ and output $(\sigma,k)$ take the two
columns in \eqref{eq:cm-coordinates}. On removing
$\widehat n_1(k-k')$, their pairing with \eqref{eq:cm-first}
at the fundamental $L_{k-k'}=L_p$ is
\begin{equation}\label{eq:compact-vertex}
 \frac{-c^2-L_kL_{k'}L_p+
 P\big(\sigma A(k)+\alpha A(k')\big)+\sigma\alpha A(k)A(k')}
 {c_d(k)c_d(k')}.
\end{equation}
The exact entry has $L_{k-k'}$ in place of $L_p$. For
$k-k'=\iota p+a\zeta$,
$|L_{k-k'}-L_p|\lesssim a|\zeta|$, which costs one Fourier
moment of the envelope.

\emph{The coefficient at the centers.}
At $k=\iota p$, $k'=0$, $\sigma=+1$, $\alpha=j$, the numerator
of \eqref{eq:compact-vertex} is
$L_p-L_p^2+2PjA_0$. The same two coefficients occur in the mean
equations \eqref{eq:packet-mean}. In fact, with $m,W$ from those
equations,
\begin{equation}\label{eq:cm-Q}
 Q=\begin{pmatrix}c^2+1&-c\\-c&1\end{pmatrix},\qquad
 h=\binom{L_p-L_p^2}{2P},\qquad Q\binom{m}{W}=-h .
\end{equation}
Here $Q$ is \eqref{eq:cm-hessian} at rest, $k=0$, $V=c$.
As a check on the normalization, the frequency on a constant state
satisfies
\[
 \left.\nabla_{(\rho,u)}
 \left[p\left(u+\sqrt{c^2+\rho/(p^2+\rho)}\right)\right]\right|_{(1,0)}
 =\frac p{2P}h^{\mathsf T}.
\]
Removing $w_d(0)^{-1}$ from the mixed entry gives
\begin{equation}\label{eq:cm-b}
 b_j^0=\frac{\sqrt p\,h^{\mathsf T}r_j(0)}{2\sqrt{P A_0}},
 \qquad b_j=\sqrt2\,b_j^0,\qquad
 D_j=A_0-jc>0,\qquad v_j=jD_j .
\end{equation}
The two conjugate carrier entries are equal. Their component along
$(1,1)/\sqrt2$ is $b_j$ and that along $(1,-1)/\sqrt2$ vanishes.
Thus only the real part of the envelope couples to the means in the
Hessian. The rotation $J_H(u,v)=(-v,u)$ sends this range to its
orthogonal complement. In particular, for the central coupling
$C_0 M=(\sum_j b_jM_j,0)$ we have $C_0^*J_HC_0=0$.

To compute the effect of solving the mean equations, observe that
\eqref{eq:cm-Q} and \eqref{eq:cm-b} give
\[
 r_i(0)^{\mathsf T}Qr_j(0)=2A_0D_j\mathbf1_{i=j},\qquad
 Q^{-1}=\sum_j\frac{r_j(0)r_j(0)^{\mathsf T}}{2A_0D_j}.
\]
Consequently the total coefficient to be recovered from the two
mean branches is
\begin{equation}\label{eq:cm-static}
 \sum_j\frac{b_j^2}{D_j}=\frac pP h^{\mathsf T}Q^{-1}h .
\end{equation}
In the evolution we keep the part of the interaction with cutoff
$P_R$ and remove its complement by division by a frequency difference.
Section~\ref{sec:shortblock-return} shows how the two coefficients
add to \eqref{eq:cm-static} even in the transition of the cutoff.

\subsection{Eliminating the coupling outside the mean band}
\label{sec:shortblock-return}

The mean frequency in \eqref{eq:cm-phases} vanishes at $l=0$.
For the interaction from the carrier to the mean, the frequency
difference in the rotating frame is
\begin{equation}\label{eq:cm-divisor}
 D_j(l,x;\iota)=R_j(l)-K_\iota(x),\qquad
 \frac{D_j(l,x;\iota)}{l}=v_j+O_C(d+a^2/d)
\end{equation}
when $|x|\le Cd$, $d\le|l|\le Cd$. We distinguish the divisor
$D_j(l,x;\iota)$ from the constant $D_j$ in \eqref{eq:cm-b}.
Since $v_j\ne0$, we can divide on the support of $1-P(l)$ in
these intervals. We retain $P(l)$ in both directions of the
interaction.

For $k=\iota p+x$ write the exact entry in \eqref{eq:compact-vertex}
as $b_{\iota j}(x,l)/w_d(l)$ after removing the fundamental
Fourier kernel. By \eqref{eq:cm-first},
\begin{equation}\label{eq:cm-mixed}
 b_{\iota j}(x,l)=
 \frac{-c^2-L_kL_l L_{k-l}+P(A(k)+jA(l))+jA(k)A(l)}
      {2\sqrt{A(k)A(l)}\,w_d(k)},\qquad
 b_{\iota j}(0,0)=b_j^0 .
\end{equation}
In particular both signs of the carrier have the same central value.

\emph{Localization in the two variables.}
The estimates will also be used with a localized input and a
localized observation. Let $q(y)=\langle y\rangle^{-2}$.
For an operator $\mathcal A$ in $y$ with Fourier kernel $K_a$,
\[
 \widehat{\mathcal A h}(\eta)=\int K_a(\eta,\zeta)
        \widehat h(\zeta)\,d\mu(\zeta),\qquad
 d\mu(\zeta)=\frac{d\zeta}{2\pi},
\]
multiplication by $q^{-1}=1+y^2$ on the output or input replaces
the kernel by $(1-\partial_\eta^2)K_a$ or
$(1-\partial_\zeta^2)K_a$, respectively. Schur's inequality gives
the following test for a two-sided localized bound,
\begin{equation}\label{eq:cm-schur}
 \begin{aligned}
 &\max_{0\le i,j\le2}\left(
 \sup_\eta\int|\partial_\eta^i\partial_\zeta^j K_a(\eta,\zeta)|\,d\zeta
 +\sup_\zeta\int|\partial_\eta^i\partial_\zeta^j K_a(\eta,\zeta)|\,d\eta
 \right)\le M_K\\
 &\hspace{6em}\Longrightarrow\qquad
 \|q^{-1}\mathcal A q^{-1}\|_{L^2\to L^2}\lesssim M_K .
 \end{aligned}
\end{equation}
For example, the centered Fourier kernel of two successive
multiplications by $f$ with an intermediate multiplier has the form
\begin{equation}\label{eq:cm-convolution}
 \int \widehat f(\eta_o-\zeta)
    b(\eta_o,\zeta,\eta_i)\widehat f(\zeta-\eta_i)\,d\mu(\zeta).
\end{equation}
If $b$ and its indicated derivatives are bounded by $M$, the
left side of \eqref{eq:cm-schur} is at most
$C M\big(\sum_{i=0}^2\|\partial^i\widehat f\|_{L^1}\big)^2$.
Polynomial factors in the two shifts are allowed since $f$ in
\eqref{eq:bright} is Schwartz. In a product of normalized kernels the
intermediate weight ratios cancel. For a path of $J$ shifts,
\[
 \left|\sum_{\ell=1}^J\zeta_\ell\right|\ge R
 \quad\Longrightarrow\quad
 \max_\ell|\zeta_\ell|\ge R/J .
\]
With all Fourier moments bounded, the corresponding tail in
\eqref{eq:cm-schur} is $O_{N,J}(R^{-N})$ for every fixed $N$.
This argument requires a large displacement from the nominal center.

\emph{The change of variables.}
Write $A_{\rm free}$ for the free generator and $A_1$ for the
degree-one generator from \eqref{eq:cm-mixed}, including the factor
$a$ and the envelope. The retained part $A_{\rm ret}$ has the mean
cutoff $P(l)$ in either direction. To remove $A_1-A_{\rm ret}$
by a change $G\mapsto e^NG$, the linear terms must satisfy
\[
 \dot N+[N,A_{\rm free}]=-(A_1-A_{\rm ret}),\qquad
 [N,A]=NA-AN .
\]
For a matrix entry with angular factor $e^{-\mathrm i h\Omega t}$,
the left side is $\mathrm i\Delta N$. Hence
\begin{equation}\label{eq:cm-homological}
 \Delta=R_{\sigma_o}(k_o)-R_{\sigma_i}(k_i)-h\Omega,\qquad
 N=\frac{\mathrm i(1-P(l))}{\Delta} A_1 .
\end{equation}
Here $o,i$ denote output and input. We extend the divided entry by
zero on $|l|\le d$. By expansion through degree two,
\begin{equation}\label{eq:cm-commutator}
 \begin{aligned}
 &(\partial_t e^N)e^{-N}+e^N(A_{\rm free}+A_1)e^{-N}\\
 &\quad=A_{\rm free}+A_{\rm ret}
   +[N,A_1]+\tfrac12[N,\dot N+[N,A_{\rm free}]]+\cdots\\
 &\quad=A_{\rm free}+A_{\rm ret}
   +\tfrac12[N,A_1+A_{\rm ret}]+\cdots .
 \end{aligned}
\end{equation}
The omitted terms have degree at least three in the fundamental.
The next lemma computes the quadratic term when the two exterior
frequencies are independent.

\begin{lemma}[Return through a mean or a carrier frequency]
\label{lem:shortblock-return}
Fix $C>2$. Insert smooth cutoffs in $x/d,l/d$ supported in
$|x|,|l|\le Cd$, identical in the two carrier bands. Take fixed
cutoff profiles in these rescaled variables. Use the real
profile $f$ in \eqref{eq:packet-first}. In the carrier-to-carrier
entry of the half-commutator in \eqref{eq:cm-commutator}, remove
$a^2$, the output Poisson factor, the cutoffs and the two profile
kernels. For an intermediate mean $(j,l)$, the remaining factor is
\begin{equation}\label{eq:shortblock-hard}
 -\frac j2(1-P(l)^2)b_{\iota_o j}(x_o,l)b_{\iota_i j}(x_i,l)
 \left(\frac{l}{D_j(l,x_o;\iota_o)}
       +\frac{l}{D_j(l,x_i;\iota_i)}\right).
\end{equation}
After restoring the profiles and cutoffs, replacing this factor by
\begin{equation}\label{eq:cm-complement}
 -(1-P(l)^2)\frac{(b_j^0)^2}{D_j}
\end{equation}
costs $O_C(d+a^2/d)$ in the localized norm of \eqref{eq:cm-schur}.

In the mean-to-mean entry, remove
$a^2 l_o w_d(l_o)/w_d(l_i)$. The sum over the two intermediate
carrier bands has localized norm $O_C(1+a^2/d^2)$.
Consequently the full mean-to-mean entry is $O_C(a^2d)$ in
the coordinates \eqref{eq:cm-coordinates}.
\end{lemma}

\begin{proof}
The estimates on the coefficients are uniform under any fixed number
of $a\partial_x,a\partial_l$ derivatives. Indeed, put $x=dX,l=dL$.
On $|X|\le C$, $1\le |L|\le C$, \eqref{eq:cm-phases} gives
\[
 \frac{R_j(dL)}{dL}=v_j+O_C(d^2+a^2),\qquad
 \frac{K_\iota(dX)}{dL}=O_C(d+a^2/d)
\]
with the same bounds for differentiated remainders in $X,L$.
Since $a/d\le1$, \eqref{eq:cm-divisor} and \eqref{eq:cm-mixed} imply
\begin{equation}\label{eq:cm-freeze}
 \frac{l}{D_j(l,x;\iota)}=\frac1{v_j}+O_C(d+a^2/d),\qquad
 b_{\iota j}(x,l)=b_j^0+O_C(d).
\end{equation}
The second estimate holds also at $|l|<d$.

For the two orientations of \eqref{eq:cm-homological} the divisors
are $-D_j(l,x;\iota)$ from mean to carrier and $D_j(l,x;\iota)$
in the reverse direction. In these same directions the entries
of $A_1$, omitting the profile and $a$, are
\[
 (-\mathrm i\iota)\frac{b_{\iota j}(x,l)}{w_d(l)},\qquad
 (-\mathrm i j l w_d(l)^2)\frac{b_{\iota j}(x,l)}{w_d(l)}
\]
by \eqref{eq:cm-coordinates}. For a carrier output and input, the
common intermediate frequency is $l$. Thus
\[
 (1-P(l))(1+P(l))=1-P(l)^2,\qquad
 \frac{-\mathrm i j l w_d(l)^2}{w_d(l)^2}=-\mathrm i j l .
\]
The first product in the commutator divides at $x_o$ and the second
at $x_i$. Combining their signs gives \eqref{eq:shortblock-hard}.
Since $j/v_j=1/D_j$, \eqref{eq:cm-freeze} gives
\eqref{eq:cm-complement} with the stated error.

For a mean output and input, the intermediate frequency is
$\iota p+x$. After the stated factor is removed the coefficient is
\begin{equation}\label{eq:cm-reverse}
 \begin{aligned}
 -\frac{\mathrm i j_o}2
 \sum_{\iota=\pm1}\iota\,
 &b_{\iota j_o}(x,l_o)b_{\iota j_i}(x,l_i)\\
 {}\times&\left(
 \frac{(1-P(l_o))(1+P(l_i))}{D_{j_o}(l_o,x;\iota)}
 +\frac{(1+P(l_o))(1-P(l_i))}{D_{j_i}(l_i,x;\iota)}
 \right).
 \end{aligned}
\end{equation}
Reality of $f$ and the common cutoffs give the same centered profile
product for both signs. Replacing the two $b$'s by $b_{j_o}^0,b_{j_i}^0$
and the two divisors by $v_{j_o}l_o,v_{j_i}l_i$ makes the expression
in \eqref{eq:cm-reverse} proportional to $\sum_\iota\iota=0$.
Each reciprocal occurs with its own cutoff $1-P(l)$, so the error
in \eqref{eq:cm-freeze} costs at most
\[
 C\,\frac{d+a^2/d}{d}=C(1+a^2/d^2).
\]
This also covers $|l_o|<d$ when only the input is divided.
By \eqref{eq:cm-weight},
$|l_o|w_d(l_o)/w_d(l_i)\lesssim_C d$.

In the variables $x=a\eta$, $l=a\zeta$ the differentiated
coefficients just estimated are those in \eqref{eq:cm-convolution}.
Applying \eqref{eq:cm-schur} proves both operator bounds.
Widening an intermediate cutoff whose plateau extends a fixed
multiple of $d$ beyond the exterior supports changes the result
by $O_N(R^{-N})$, by the Fourier tail estimate above.
\end{proof}

In the positive carrier energy below the sign of
\eqref{eq:cm-complement} is reversed. Passing from the two equal
entries to the real component gives $2(b_j^0)^2=b_j^2$. Thus the
two contributions through branch $j$ have the sum
\begin{equation}\label{eq:cm-sum}
 \frac{b_j^2}{D_j}\big(fP_R^2f+f(I-P_R^2)f\big)
 =\frac{b_j^2}{D_j}f^2 .
\end{equation}
Here $f$ denotes multiplication. The first term will follow by
solving the retained mean equation. Both cutoffs in
\eqref{eq:cm-sum} act between the two factors of $f$.

\subsection{The stationary system on the compression interval}
\label{sec:frozen-coordinates}

We now freeze the interaction coefficients at $0,\pm p$, keeping
the dependence on $y$ of the envelope. To determine the relative
sizes of the unknowns, follow \eqref{eq:packet-first} and
\eqref{eq:packet-quadratic}. In the coordinates \eqref{eq:cm-coordinates}
write the parts at $+p,-p$ and at zero as
\begin{equation}\label{eq:cm-amplitudes}
 \begin{aligned}
 g_+\big|_{+p}&=a e^{\mathrm i\theta}H(y),&
 g_+\big|_{-p}&=a e^{-\mathrm i\theta}\overline{H(y)},\\
 U=(u,v)&=\sqrt2(\Re H,\Im H),&
 g_j\big|_0&=a^2[w_d(aD_y)M_j](y).
 \end{aligned}
\end{equation}
The restrictions denote the components in disjoint frequency bands.
In the model $u,v$ are the two real components of the carrier
perturbation. The factor $\sqrt2$ makes the real coordinates an
isometry on the conjugate pair. Since $dz=dy/a$, \eqref{eq:cm-weight}
and \eqref{eq:cm-amplitudes} give
\begin{equation}\label{eq:cm-norm}
 \begin{aligned}
 \left(\sum_{\iota=\pm1}\|g_+\big|_{\iota p}\|_{L^2_z}^2\right)^{1/2}
 &=\sqrt a\,\|U\|_{L^2_y},\\
 \|g_j\big|_0\|_{L^2_z}
 &=a^{3/2}\|w_d(aD_y)M_j\|_{L^2_y}
 \sim\sqrt a\,\eta_a\|M_j\|_{L^2_y},\qquad
 \eta_a=\frac a{\sqrt d}=\sqrt{\frac aR}.
 \end{aligned}
\end{equation}
The last comparison holds for $|\eta|\lesssim R$. We also use these
coordinates after the change of variables in
\eqref{eq:cm-homological}.

\emph{The carrier equation.}
On the positive carrier the Poisson factor is $-\mathrm i$.
By \eqref{eq:cm-phases},
\[
 -\frac{\iota K_\iota(a\eta)}{a^2}
 =\omega+D_b\eta^2+O\big(a(|\eta|+|\eta|^3)\big),
 \qquad D_b=-d_2=-\tfrac12 F''(p)>0.
\]
We change the signs of both the carrier Hessian and its Poisson
factor to make the free energy positive. Multiplication by
$\mathrm i$ then acts as $J_H(u,v)=(-v,u)$. The stationary
equation \eqref{eq:packet-stationary} and its linearization
\eqref{eq:packet-linearized} give the profile and the two operators
\begin{equation}\label{eq:cm-profile}
 \begin{aligned}
 f(y)&=\sqrt{2\omega/\Gamma}\,
            \operatorname{sech}\big(\sqrt{\omega/D_b}\,y\big),\\
 L_-&=-D_b\partial_y^2+\omega-\Gamma f^2,\qquad
 L_+=-D_b\partial_y^2+\omega-3\Gamma f^2 .
 \end{aligned}
\end{equation}
Thus $L_\pm=\mathcal L_\pm$ of \eqref{eq:packet-linearized}.
For the estimates we let $D_b,\omega,\Gamma$ be arbitrary positive
constants. In the application $\Gamma$ is given by \eqref{eq:gamma}
and $\omega=\Gamma/2$ by \eqref{eq:bright}.

\emph{The mean equation.}
On a mean branch the Poisson factor in \eqref{eq:cm-coordinates}
is $-\mathrm i j l w_d(l)^2$. One factor $w_d(l)$ cancels the
denominator in \eqref{eq:cm-mixed}, and the other cancels the one
in \eqref{eq:cm-amplitudes}. Since $l=a\eta$ and $\tau=a^2t$,
the mean equation contains $-j a^{-1}\partial_y$.
With the signs fixed above, \eqref{eq:cm-b} gives the maps
\begin{equation}\label{eq:cm-B}
 \begin{aligned}
 D&=\operatorname{diag}(D_j),&
 BM&=\left(-f\sum_j b_jP_R M_j,0\right),&
 (B^*U)_j&=-b_jP_R(fu).
 \end{aligned}
\end{equation}
Here $B$ acting on a mean denotes the coupling operator. Write
$L_{\rm pre}$ for the carrier operator before solving for the
retained means. The equations are
\begin{equation}\label{eq:cm-pre}
 U_\tau=J_H(L_{\rm pre}U+BM),\qquad
 (M_j)_\tau=-j a^{-1}\partial_y(DM-B^*U)_j .
\end{equation}
For $U$ held fixed, the stationary $L^2$ solution of the second
equation is $M=D^{-1}B^*U$. From \eqref{eq:cm-B},
\[
 BD^{-1}B^*U=\left(\sum_j\frac{b_j^2}{D_j}fP_R^2(fu),\,0\right).
\]
This is the retained term in \eqref{eq:cm-sum}. Adding the
complementary term gives \eqref{eq:cm-static} times $f^2$ in
the real component. Including the second harmonic as computed in
Lemma~\ref{lem:fixedgap-return} gives
\begin{equation}\label{eq:cm-elim}
 L_{\rm pre}+BD^{-1}B^*=\operatorname{diag}(L_+,L_-),\qquad
 W=M-D^{-1}B^*U .
\end{equation}
Thus $W$ measures the deviation from the stationary mean.
Inserting \eqref{eq:cm-elim} into \eqref{eq:cm-pre} gives
\begin{equation}\label{eq:compact-frozen}
 \begin{aligned}
 u_\tau&=-L_-v,\qquad
 v_\tau=L_+u-f\sum_j b_jP_RW_j,\\
 (\partial_\tau+a^{-1}v_j\partial_y)W_j
 &=-e_j P_R(fu_\tau),\qquad e_j=-b_j/D_j .
 \end{aligned}
\end{equation}
The estimates for \eqref{eq:compact-frozen} hold for any fixed real
$b_j,e_j$ and nonzero real $v_j$.

\emph{The directions to be removed.}
By \eqref{eq:packet-kernels}, $L_+ f'=L_- f=0$. Hence
$(f',0)$ and $(0,f)$ are stationary carrier perturbations with
$W=0$. Also $\partial_\tau\langle f,u\rangle=-\langle L_-f,v\rangle=0$.
To measure the motion modulo translation and phase, set
\begin{equation}\label{eq:cm-perp}
 U^\perp=\left(u-\frac{\langle u,f'\rangle}{\|f'\|_2^2}f',
               v-\frac{\langle v,f\rangle}{\|f\|_2^2}f\right).
\end{equation}
In this subsection inner products and $\|\cdot\|_2$ are in $L^2_y$.

\begin{proposition}[Uniform estimate on the compression interval]
\label{prop:compact-frozen}
Suppose $\langle f,u(0)\rangle=0$ and the initial $W_j$ have Fourier
support in $|\eta|\le C_0R$ for a fixed $C_0>0$. For sufficiently small $a$,
solutions of \eqref{eq:compact-frozen} satisfy
\begin{equation}\label{eq:cm-long}
 \begin{aligned}
 &\sup_{0\le\tau\le S}
 \left(\|U^\perp(\tau)\|_{H^1}+\eta_a\sum_j\|W_j(\tau)\|_{H^1}\right)\\
 &\qquad\le C_B\left(\|U^\perp(0)\|_{H^1}
                    +\eta_a\sum_j\|W_j(0)\|_{H^1}\right)
 \end{aligned}
\end{equation}
with $S$ from \eqref{eq:cm-scales}. The same bound holds on every
shorter interval. An integrable forcing in this quotient space
preserving the constraint and the mean band adds its integrated
norm to the initial norm on the right.
\end{proposition}

\begin{proof}
\emph{Coercivity.}
We first recall the constrained coercivity argument for the cubic
NLS ground state (cf.\ Weinstein \cite{Weinstein}). We then correct
the resulting quadratic form to account for the acoustic means.
Since $f>0$ and $f'$ has one zero, Sturm oscillation and
\eqref{eq:packet-kernels} imply that $L_-$ has no negative
eigenvalue and $L_+$ has exactly one. To remove the negative
direction, differentiate \eqref{eq:cm-profile} in $\omega$ at fixed
$D_b,\Gamma$. On the even subspace,
\begin{equation}\label{eq:cm-mass}
 \begin{aligned}
 L_+\partial_\omega f&=-f,\qquad
 \|f\|_2^2=\frac{4\sqrt{D_b\omega}}{\Gamma},\\
 \langle f,L_+^{-1}f\rangle
 &=-\tfrac12\partial_\omega\|f\|_2^2
 =-\frac{\sqrt{D_b}}{\Gamma\sqrt\omega}<0 .
 \end{aligned}
\end{equation}
The form of $L_+$ is therefore nonnegative on
$\{u:\langle L_+u,L_+^{-1}f\rangle=\langle u,f\rangle=0\}$.
A null vector of this restricted form satisfies $L_+u=\gamma f$.
Pairing with $L_+^{-1}f$ in \eqref{eq:cm-mass} gives $\gamma=0$,
so $u$ is a multiple of $f'$. The gap above these kernels follows
from \eqref{eq:packet-kernels} and compactness of multiplication by
$f^2$ from $H^1$ to $L^2$. Indeed, a normalized $H^1$ sequence
on the constrained complement with form tending to zero would have
weak limit zero. Its potential terms would tend to zero, whereas
the free form bounds its $H^1$ norm from below. Consequently,
\begin{equation}\label{eq:cm-energy}
 E=\langle L_+u,u\rangle+\langle L_-v,v\rangle
 \sim\|U^\perp\|_{H^1}^2,\qquad \langle f,u\rangle=0 .
\end{equation}

\emph{The correction to the energy.}
The forcing in the mean equation of \eqref{eq:compact-frozen}
contains two derivatives of $v$. Since $L_- f=0$, one derivative
can be put on the mean,
\begin{equation}\label{eq:cm-current}
 fu_\tau=-fL_-v=D_b(fv_{yy}-f_{yy}v)=\partial_yJ,\qquad
 J=D_b(fv_y-f_yv).
\end{equation}
The expression for $J$ vanishes on the phase direction. In
particular $\|q^{-1}J\|_2\lesssim\|U^\perp\|_{H^1}$.
Using \eqref{eq:compact-frozen} in \eqref{eq:cm-energy} gives
\[
 \begin{aligned}
 E'&=2\sum_j b_j\langle fu_\tau,P_RW_j\rangle
   =-2\sum_j b_j\langle P_RJ,\partial_yW_j\rangle,\\
 \partial_yW_j&=-\frac a{v_j}
       \big((W_j)_\tau+e_j\partial_yP_RJ\big).
 \end{aligned}
\]
The term $\langle P_RJ,\partial_yP_RJ\rangle$ is zero. Integrating
the remaining term by parts in time suggests the correction
\begin{equation}\label{eq:cm-correct}
 \begin{aligned}
 E_*&=E-2a\sum_j\frac{b_j}{v_j}\langle P_RJ,W_j\rangle,\\
 E_*'&=-2a\sum_j\frac{b_j}{v_j}\langle P_R\partial_\tau J,W_j\rangle .
 \end{aligned}
\end{equation}
The factor $a$ in \eqref{eq:cm-correct} comes from the speed of
the means. We next use that speed once more to bound the time
spent near the envelope.

\emph{Local estimates for the means.}
For $T_j(\tau)h(y)=h(y-v_j\tau/a)$, a change of variables gives
\begin{equation}\label{eq:cm-free}
 \int_{\mathbb R}\|qT_j(\tau)h\|_2^2\,d\tau
 =\frac a{|v_j|}\|q\|_2^2\|h\|_2^2 .
\end{equation}
With $0\le\tau\le S$, extend a source $g$ by zero outside this
interval. For the causal integral, change variables from $s$ to
$y'=y-v_j(\tau-s)/a$. Its kernel after Fourier transform in
$\tau$ at frequency $\zeta$ is
\[
 \frac a{|v_j|}\mathbf1_{\{v_j(y-y')\ge0\}}\,
 e^{-\mathrm i\zeta a(y-y')/v_j} .
\]
Multiplying by $q(y)q(y')$ gives Hilbert--Schmidt norm at most
$a\|q\|_2^2/|v_j|$. Plancherel in time and the dual of
\eqref{eq:cm-free} on $[0,\tau]$ yield, respectively,
\begin{equation}\label{eq:cm-retarded}
 \begin{aligned}
 \left\|q\int_0^\tau T_j(\tau-s)g(s)\,ds\right\|_{L^2_{\tau,y}}
 &\lesssim a\|q^{-1}g\|_{L^2_{\tau,y}},\\
 \sup_{\tau\le S}\left\|\int_0^\tau T_j(\tau-s)g(s)\,ds\right\|_2
 &\lesssim \sqrt a\|q^{-1}g\|_{L^2_{\tau,y}}.
 \end{aligned}
\end{equation}
For the cutoff in \eqref{eq:cm-cut}, let $\check\chi$ be the inverse
Fourier transform of $\chi$. The kernel of $\partial_y^kP_R$ is
$R^{k+1}\check\chi^{(k)}(Ry)$. Since
$q(y)^{\pm1}q(y')^{\mp1}\lesssim\langle y-y'\rangle^2$, Young's
inequality gives
\begin{equation}\label{eq:cm-weighted-bernstein}
 \|q^{\pm1}\partial_y^kP_R h\|_2
 \lesssim_k R^k\|q^{\pm1}h\|_2,\qquad k\ge0 .
\end{equation}
By \eqref{eq:compact-frozen}, the support of $\widehat W_j$ stays
in $|\eta|\le\max(C_0,2)R$. Taking a wider cutoff equal to one
there gives \eqref{eq:cm-weighted-bernstein} for $W_j$ itself.

By \eqref{eq:cm-current}, the source in the mean equation of
\eqref{eq:compact-frozen} is $-e_j\partial_yP_RJ$.
To apply \eqref{eq:cm-retarded}, write
\[
 V_*=\sup_{\tau\le S}\|U^\perp(\tau)\|_{H^1},\qquad
 Z=\sum_j\|W_j(0)\|_{H^1},\qquad
 Y=\sum_j\|qW_j\|_{L^2_{\tau,y}} .
\]
Then $\|q^{-1}\partial_y^{k+1}P_RJ\|_{L^2_{\tau,y}}
\lesssim R^{k+1}\sqrt S\,V_*$ by \eqref{eq:cm-weighted-bernstein}.
Combining \eqref{eq:cm-free} and \eqref{eq:cm-retarded} gives
\begin{equation}\label{eq:cm-means}
 \begin{aligned}
 Y&\lesssim \sqrt a\, Z+aR\sqrt S\,V_*,\\
 \sup_{\tau\le S}\sum_j\|W_j(\tau)\|_{H^k}
 &\lesssim Z+\sqrt{aS}\,R^{1+k} V_*,
 \qquad k=0,1 .
 \end{aligned}
\end{equation}

\emph{Closing the energy estimate.}
In \eqref{eq:cm-correct} move the derivative of $v_\tau$ to the
mean. By \eqref{eq:cm-current},
\[
 \langle P_R\partial_\tau J,W_j\rangle
 =-D_b\langle v_\tau, f\partial_yP_RW_j+2f_yP_RW_j\rangle .
\]
The first part $L_+u$ of $v_\tau$ is bounded in $H^{-1}$ by
$C V_*$, since $L_+ f'=0$. For the other part we use
$\|fP_RW_j\|_2\lesssim\|qW_j\|_2$. The test on the right has
$H^k$ norm at most $CR^{1+k}\|qW_j\|_2$ for $k=0,1$, by
\eqref{eq:cm-weighted-bernstein}. Thus
\begin{equation}\label{eq:cm-increment}
 \begin{aligned}
 \sup_{\tau\le S}|E-E_*|
 &\lesssim a V_*\sup_{\tau\le S}\sum_j\|W_j(\tau)\|_2,\\
 \int_0^S|E_*'|\,d\tau
 &\lesssim aR^2\sqrt S\,V_*Y+aR Y^2 .
 \end{aligned}
\end{equation}
Substituting \eqref{eq:cm-means} into \eqref{eq:cm-increment},
using \eqref{eq:cm-energy} and writing $Z_*=\eta_a Z$, we obtain
\begin{equation}\label{eq:cm-close}
 \begin{aligned}
 V_*^2\lesssim{}& E(0)+
 \big(\sqrt{aR}+aR^{5/2}\sqrt S\big)V_*Z_*+aR^2 Z_*^2\\
 &+\big(a^{3/2}R\sqrt S+a^2R^3S+a^3R^3S\big)V_*^2 .
 \end{aligned}
\end{equation}
For example, by \eqref{eq:cm-scales} and \eqref{eq:cm-cut},
\[
 aR^{5/2}\sqrt S=O_B\big(a^{(1-5\xi)/2}\sqrt{\log(1/a)}\big),
 \qquad
 a^2R^3S=B_{\rm slow}a^{1-3\xi}\log(1/a).
\]
Both tend to zero. Absorbing the last line of \eqref{eq:cm-close}
and returning to \eqref{eq:cm-means} gives
\[
 V_*\lesssim_B E(0)^{1/2}+Z_*,\qquad
 \eta_a\sup_{\tau\le S}\sum_j\|W_j(\tau)\|_{H^1}
 \lesssim Z_*+aR^{3/2}\sqrt S\,V_* .
\]
Since $aR^{3/2}\sqrt S=o(1)$, this proves \eqref{eq:cm-long}
for smooth data on every initial subinterval.

For fixed $a,R$ the free Schr\"odinger and transport groups act
on $H^1$. The potentials in \eqref{eq:cm-profile} are smooth
bounded multipliers there, and \eqref{eq:cm-current} writes the
remaining forcing as a bounded map into $H^1$ after filtering.
The constraint is preserved and the kernel directions in
\eqref{eq:cm-perp} are stationary. Density and Duhamel's formula
on the quotient prove the assertion for general data and forcing.
\end{proof}

\subsection{Propagation away from the carrier frequencies}

The energy estimate above keeps waves moving with the packet.
For a wave with nonzero relative group velocity, the localization
of the coefficients gives a different estimate. Its time of passage
through an interval of length $a^{-1}$ is of order $a^{-1}$
when the velocity is bounded away from zero. To measure this passage
write $q_a(z)=q(az)$ and use the free evolution
$e^{-\mathrm i tR_j(D_z)}$ from \eqref{eq:cm-phases}.

\begin{lemma}[Fixed transverse slope]\label{lem:compact-slope}
Let $\psi$ be a smooth compactly supported cutoff. For $j=+1$
assume its support has fixed positive distance from $\{-p,p\}$.
For $j=-1$ there is no such restriction. For small $a$,
$|R_j'|\ge c_*>0$ on the support. Set
$T_\psi(t)=e^{-\mathrm i tR_j(D_z)}\psi(D_z)$. Then
\begin{equation}\label{eq:cm-transverse}
 \begin{aligned}
 \|q_aT_\psi(t)h\|_{L^2_{t,z}}&\lesssim a^{-1/2}\|h\|_2,\\
 \sup_{t\ge0}\left\|\int_0^t T_\psi(t-s)q_a g(s)\,ds\right\|_2
 &\lesssim a^{-1/2}\|g\|_{L^2_{t,z}},\\
 \left\|q_a\int_0^t T_\psi(t-s)q_a g(s)\,ds\right\|_{L^2_{t,z}}
 &\lesssim a^{-1}\|g\|_{L^2_{t,z}} .
 \end{aligned}
\end{equation}
Here $t\ge0$. The bounds are uniform on finite intervals and under multiplication
of $\psi$ by $1-\chi(k/d)$. They hold also with a factor
$e^{-\epsilon t}$ in the forward group for $\epsilon\ge0$.
\end{lemma}

\begin{proof}
By \eqref{eq:packet-root} and \eqref{eq:packet-curvature},
\[
 F'(k)=\frac{c^2+L_k^2}{\sqrt{c^2+L_k}}>0,\qquad
 F'(k)=c\ \Longleftrightarrow\ k=\pm p,\qquad
 F''(\pm p)=\pm2d_2\ne0 .
\]
The slope assertion follows by compactness from $R_j'=jF'-V$.
For $\psi$ supported on one monotone interval, time Plancherel
with $\zeta=R_j(k)$ gives at fixed $z$
\[
 \int_{\mathbb R}|T_\psi(t)h(z)|^2\,dt
 =\int\frac{|\psi(k)\widehat h(k)|^2}{|R_j'(k)|}\,d\mu(k).
\]
A finite partition and $\|q_a\|_2^2=a^{-1}\|q\|_2^2$ give the
first estimate in \eqref{eq:cm-transverse}. The second follows by
duality, restricting the source to $[0,t]$.

For the third estimate, the time transform of the retarded integral
reduces the problem to the spatial kernel
\begin{equation}\label{eq:cm-pole}
 \sup_{\zeta,z}\left|
 \int e^{\mathrm i kz}\frac{\psi(k)}{\zeta-R_j(k)+\mathrm i0}
                  \,d\mu(k)\right|\lesssim1 .
\end{equation}
Localize to a slightly larger interval of monotonicity. If
$\zeta=R_j(k_0)$ there, put
\[
 b(k,k_0)=\frac{R_j(k)-R_j(k_0)}{k-k_0}
 =\int_0^1 R_j'(k_0+\theta(k-k_0))\,d\theta .
\]
Since $|b|\ge c_*/2$ on the enlarged interval, we have
\[
 \frac{\psi(k)}{\zeta-R_j(k)+\mathrm i0}
 =-\frac{\psi(k)}{b(k,k_0)}\,\operatorname{pv}\frac1{k-k_0}
 -\mathrm i\pi\frac{\psi(k_0)}{|R_j'(k_0)|}\delta_{k_0}.
\]
The inverse transform of the principal value is bounded and that
of $\psi/b$ has uniformly bounded $L^1$ norm. When $\zeta$ lies
outside the enlarged image the denominator stays separated from
zero on the support. This proves \eqref{eq:cm-pole}.
For the subtracted bump $\psi(k)\chi(k/d)$, set $k=d\eta$.
The new phase
\[
 \frac{R_j(d\eta)-R_j(0)}d
\]
has the same slope bound with uniform higher derivatives. The
Jacobian $d$ cancels the scale of the denominator in
\eqref{eq:cm-pole}. Multiplication by $q_a$ in both variables now
gives Hilbert--Schmidt norm $O(\|q_a\|_2^2)=O(a^{-1})$.
Time Plancherel finishes \eqref{eq:cm-transverse}. Positive damping
amounts to Poisson averaging in $\zeta$ in \eqref{eq:cm-pole},
which preserves the bound.
\end{proof}

\subsection{Combining the three frequency ranges}

We specify what has to be proved for the physical evolution to
give the second bound in \eqref{eq:cm-goals}. On the same interval
$[0,t]$, $t\le T$, use the weight
$\Lambda(s)=e^{-\beta\lambda s}$ of \eqref{eq:conditional-weight}.
Let $C,H,Z_t$ denote the weighted suprema of the critical component
modulo its symmetry directions, the exterior high frequencies and
the compact transverse frequencies, respectively. Let $Y_t$ measure
the last component locally in spacetime. For example, for transverse
variable $G_T$,
\[
 Z_t=\sup_{0\le s\le t}\|\Lambda(s)G_T(s)\|_2,\qquad
 Y_t=\|\Lambda q_aG_T\|_{L^2([0,t]\times\mathbb R)} .
\]
The particular operators extracting these quantities are constructed
in Section~\ref{sec:global-extraction}. The following implication
uses only inequalities among the four norms.

To see the coefficients in these inequalities, suppose the localized
source acting on the transverse component is of size
$a^2H+\gamma_I C$ at each time, with $\gamma_I$ the bound in
\eqref{eq:physical-two-way-bounds}. The last two estimates of
\eqref{eq:cm-transverse} give contributions to $Y_t,Z_t$ bounded by
\[
 a^{-1}\sqrt T\,(a^2H+\gamma_I C),\qquad
 a^{-1/2}\sqrt T\,(a^2H+\gamma_I C),
\]
respectively. In the reverse direction, a bounded critical group
costs $\gamma_I\sqrt T\,Y_t$ by Cauchy--Schwarz.
For an error bounded by $K a^{3+\kappa}$ per unit physical time,
$\kappa>0$, the integrated factor is small. Accordingly set
\begin{equation}\label{eq:cm-feedback}
 \begin{gathered}
 X=C+H+Z_t,\qquad L=\log(1/a),\qquad T=B_{\rm slow}a^{-3}L,\\
 \gamma_I=K a^3/\sqrt d,\qquad
 \varepsilon=KTa^{3+\kappa}=KB_{\rm slow}a^\kappa L .
 \end{gathered}
\end{equation}
Here $K$ is a fixed coefficient bound. Let $D_0$ measure the initial
data and the prescribed sources, with the same weights.

\begin{proposition}[Conditional physical transfer]\label{prop:compact-transfer}
Suppose the nonnegative quantities above satisfy, on each $[0,t]$,
\begin{equation}\label{eq:compact-transfer}
 \begin{aligned}
 Y_t&\lesssim a^{-1/2}(D_0+\varepsilon X)
        +a\sqrt T H+(\gamma_I/a)\sqrt T C,\\
 Z_t&\lesssim D_0+\varepsilon X+a^{3/2}\sqrt T H
        +(\gamma_I/\sqrt a)\sqrt T C,\\
 C&\lesssim D_0+\varepsilon X+\gamma_I\sqrt T Y_t,\\
 H^2&\lesssim D_0^2+aZ_t^2+a^3Y_t^2+\varepsilon X^2
 \end{aligned}
\end{equation}
with constants independent of $a$. For all sufficiently small $a$,
\begin{equation}\label{eq:cm-transfer-bound}
 C+H\lesssim_B D_0,\qquad Z_t\lesssim_B(1+\sqrt L)D_0 .
\end{equation}
\end{proposition}

\begin{proof}
Insert the first line of \eqref{eq:compact-transfer} into the third.
By \eqref{eq:cm-feedback} and $d=aR$, the three coefficients of
$D_0+\varepsilon X,H,C$ in $\gamma_I\sqrt T Y_t$ are bounded by
fixed multiples of
\begin{equation}\label{eq:cm-products}
 \begin{aligned}
 \gamma_I\sqrt{T/a}&=K\sqrt{B_{\rm slow}aL/R},&
 \gamma_I aT&=KB_{\rm slow}\sqrt{a/R}\,L,&
 \gamma_I^2 T/a&=K^2B_{\rm slow}aL/R .
 \end{aligned}
\end{equation}
All three are $o(1)$. The second line of \eqref{eq:compact-transfer}
has $a^{3/2}\sqrt T=\sqrt{B_{\rm slow}L}$. Thus \eqref{eq:cm-products} gives
\begin{equation}\label{eq:cm-x}
 \begin{aligned}
 C&\lesssim_B D_0+\varepsilon X+o(1)H,\\
 Z_t&\lesssim_B D_0+\varepsilon X+\sqrt L H+o(1)C,\\
 X&\lesssim_B (1+\sqrt L)(D_0+C+H).
 \end{aligned}
\end{equation}
For the last line of \eqref{eq:compact-transfer}, squaring the
first and multiplying by $a^3$ gives
\[
 a^3Y_t^2\lesssim_B
 a^2(D_0+\varepsilon X)^2+a^2L H^2+(a^3L/R)C^2.
\]
By \eqref{eq:cm-x} and
$(a+\varepsilon)(1+L)=o(1)$ it follows that
\[
 C^2+H^2\lesssim_B D_0^2+o(1)(C^2+H^2).
\]
Absorption and \eqref{eq:cm-x} prove \eqref{eq:cm-transfer-bound}.
The argument also allows $a(1+\lambda T)Z_t^2$ in place of
$aZ_t^2$, since $a(1+\lambda T)(1+L)=o(1)$.
\end{proof}

\subsection{Arbitrary initial data on a short interval}\label{sec:unseeded-block}

For the first line of \eqref{eq:cm-goals}, the error at the end of
one interval is the initial datum for the next. We therefore need a
bound without the constraint or the projections in \eqref{eq:cm-perp}.
We must also compare the same physical norm at both ends.
By \eqref{eq:cm-norm} and \eqref{eq:cm-elim}, after removing the
factor $\sqrt a$ this norm is equivalent to
\begin{equation}\label{eq:cm-block-norm}
 \mathcal N(U,W)=\|U\|_{L^2_y}+\eta_a\sum_j\|W_j\|_{L^2_y},
 \qquad \eta_a=\sqrt{a/R}.
\end{equation}
Indeed $\eta_a\|D^{-1}B^*U\|_2\lesssim\eta_a\|U\|_2$ in the change
from $M$ to $W$ and in its inverse. We take an interval in slow time
of length at most
\begin{equation}\label{eq:cm-block-time}
 S_0=a^{-\sigma},\qquad 0<\sigma<\xi/5 .
\end{equation}
The restriction in \eqref{eq:cm-block-time} will allow the error
from the frequency cutoffs to be integrated over the interval.

\begin{proposition}[Unconstrained evolution on a short interval]
\label{prop:unseeded-block}
For $0\le S'\le S_0$ the evolution of \eqref{eq:compact-frozen}
in $(U,W)$ coordinates satisfies
\begin{equation}\label{eq:cm-block}
 \begin{aligned}
 &\sup_{0\le s\le S'}\mathcal N(U(s),W(s))\\
 &\qquad\le C\sqrt R(1+S')^{3/2}
 \left(\mathcal N(U(0),W(0))+
       \int_0^{S'}\mathcal N(F(s),G(s))\,ds\right).
 \end{aligned}
\end{equation}
Here $(F,G)$ is an additive source for the generator after
substitution for $u_\tau$. The data and sources may have arbitrary
mass, momentum, translation and phase components, with no restriction
on spatial position. The constant is independent of $a,S'$ and the
initial time.
\end{proposition}

\begin{proof}
\emph{The four directions at zero.}
First omit the coupling to $W$. In the notation of
\eqref{eq:cm-elim} let
$\mathcal L=\operatorname{diag}(L_+,L_-)$ and $A=J_H\mathcal L$.
The two zero modes in \eqref{eq:packet-kernels} have generalized
eigenvectors obtained by differentiating in $\omega$ and multiplying
by $y$. In fact \eqref{eq:cm-mass} and
$[L_-,y]=-2D_b\partial_y$ give
\begin{equation}\label{eq:cm-chains}
 \begin{aligned}
 g_f&=\partial_\omega f,& L_+g_f&=-f,&
 (g_f,0)&\ \xrightarrow{A}\ (0,-f)\ \xrightarrow{A}\ 0,\\
 g_p&=-yf/(2D_b),& L_-g_p&=f',&
 (0,g_p)&\ \xrightarrow{A}\ (-f',0)\ \xrightarrow{A}\ 0 .
 \end{aligned}
\end{equation}
The two pairings are
\begin{equation}\label{eq:cm-pairings}
 \langle g_f,f\rangle=\tfrac12\partial_\omega\|f\|_2^2>0,\qquad
 \langle g_p,f'\rangle=\frac{\|f\|_2^2}{4D_b}>0 .
\end{equation}
By parity and \eqref{eq:cm-pairings}, the span of the four vectors
in \eqref{eq:cm-chains} is nondegenerate for
$\langle J_H^{-1}\cdot,\cdot\rangle$. The complementary space for
this form is given by
\[
 u\perp f,g_p,\qquad v\perp f',g_f .
\]
It is invariant since $A^*J_H^{-1}+J_H^{-1}A=0$.
For example, writing $u=u^\perp+\gamma f'$, its condition
$\langle u,g_p\rangle=0$ gives
$|\gamma|\le\|u^\perp\|_2\|g_p\|_2/\langle f',g_p\rangle$.
The same argument with $g_f$ controls the projection of $v$ onto
$f$. It follows from \eqref{eq:cm-energy} that the conserved
quadratic form is equivalent to $\|U\|_{H^1}^2$ on the complement.

On the four-dimensional span, \eqref{eq:cm-chains} gives
$e^{sA}=I+sA$. The projections are bounded at all the orders below.
Thus the $H^1$ bound, duality using $A^*=-J_H^{-1}AJ_H$, and
interpolation give
\begin{equation}\label{eq:cm-bare}
 \begin{aligned}
 \|e^{sA}\|_{H^1\to H^1}+\|e^{sA}\|_{H^{-1}\to H^{-1}}
 &\lesssim1+|s|,\\
 \|e^{sA}\|_{L^2\to L^2}&\lesssim1+|s| .
 \end{aligned}
\end{equation}
The groups at these orders exist by bounded perturbation of the
free Schr\"odinger group.

\emph{The coupling in the physical norm.}
First take $F=G=0$. We now have only $v\in L^2$, so both derivatives
in $fL_-v$ must be transferred to a cutoff or a known coefficient.
Using
\[
 f v_{yy}=(fv)_{yy}-2(f_yv)_y+f_{yy}v
\]
in \eqref{eq:cm-weighted-bernstein} gives the two bounds
\begin{equation}\label{eq:cm-short-coupling}
 \|q^{-1}P_R(fL_-v)\|_2\lesssim R^2\|v\|_2,\qquad
 \|fP_R W_j\|_2\lesssim\|qW_j\|_2 .
\end{equation}
Put $U_*=\sup_{s\le S'}\|U(s)\|_2$,
$Z_0=\sum_j\|W_j(0)\|_2$, $Y=\sum_j\|qW_j\|_{L^2([0,S']\times\mathbb R)}$.
By \eqref{eq:cm-free}, \eqref{eq:cm-retarded} and
\eqref{eq:cm-short-coupling},
\begin{equation}\label{eq:cm-short-means}
 \begin{aligned}
 Y&\lesssim\sqrt a\,Z_0+aR^2\sqrt{S'}\,U_*,\\
 \sup_{s\le S'}\sum_j\|W_j(s)\|_2
 &\lesssim Z_0+\sqrt{aS'}\,R^2U_* .
 \end{aligned}
\end{equation}
Duhamel's formula with \eqref{eq:cm-bare} then yields
\[
 \begin{aligned}
 U_*&\lesssim(1+S')\big(\|U(0)\|_2+\sqrt{S'}\,Y\big)\\
 &\lesssim(1+S')\big(\|U(0)\|_2+\sqrt{aS'}\,Z_0+aR^2 S'U_*\big).
 \end{aligned}
\]
The coefficient of $U_*$ is $O(a^{1-2\xi-2\sigma})=o(1)$ by
\eqref{eq:cm-block-time}. In the norm \eqref{eq:cm-block-norm},
the two conversions are
\[
 \sqrt{aS'}\, Z_0=\sqrt{RS'}\,\eta_a Z_0,\qquad
 \eta_a\sqrt{aS'}\,R^2=aR^{3/2}\sqrt{S'}=o(1).
\]
Absorbing and using \eqref{eq:cm-short-means} proves
\eqref{eq:cm-block} for homogeneous data. By
\eqref{eq:cm-short-coupling} the couplings are bounded on $L^2$
for fixed $a,R$. Duhamel's formula on every translated subinterval
proves \eqref{eq:cm-block} with the indicated sources.
If the first equation includes $F_u$ and the last is left in the
form $-e_jP_R(fu_\tau)$, the additional mean source is
$-e_jP_R(fF_u)$ and its cost is $O(\eta_a\|F_u\|_2)$.
\end{proof}

\subsection{The second harmonic and the errors on a short interval}
\label{sec:fixedgap-return}

It remains to justify the carrier operator in \eqref{eq:cm-elim}.
Two successive shifts by $\pm p$ starting at $\iota p$ and
ending at a carrier frequency have only two possible intermediate
centers,
\[
 \iota p\longrightarrow 0\longrightarrow \pm p,\qquad
 \iota p\longrightarrow 2\iota p\longrightarrow\iota p .
\]
The first was treated in Lemma~\ref{lem:shortblock-return} and
\eqref{eq:cm-sum}. For the second, the gaps at $a=0$ are, up to
conjugation,
\begin{equation}\label{eq:cm-gap}
 j F(2p)-2F(p)=2p(jA(2p)-P),\qquad
 \min_{j=\pm1}|jF(2p)-2F(p)|=2p(P-A(2p))>0 .
\end{equation}
We can therefore divide on both branches at the second harmonic.

\begin{lemma}[Return through the second harmonic]\label{lem:fixedgap-return}
Use the fundamental, mean and second harmonic of
\eqref{eq:packet-first}--\eqref{eq:packet-second}. At the carrier
centers, the quadratic contribution through $2\iota p$ equals the
one obtained by differentiating the stationary second-harmonic
equations. After removing $a^2$, the error on $|k-\iota p|\le Cd$
is $O_C(d+a^2)$ in the localized norm of \eqref{eq:cm-schur}, with
the same exterior cutoffs and a wider intermediate plateau.
Together with the direct terms and the mean contribution in
\eqref{eq:cm-sum}, the two potential coefficients in the frequency
equation are $3\Gamma f^2$ and $\Gamma f^2$. In the positive energy
convention they give the operators in \eqref{eq:cm-profile}.
\end{lemma}

\begin{proof}
\emph{Stationary elimination.}
Write $\alpha$ for a constant complex amplitude in place of $f$
in \eqref{eq:packet-first}. The leading density and velocity
coefficients at harmonic one are $\alpha$ and $P\alpha$.
In \eqref{eq:packet-rows} the mean moves with the envelope and
the nonzero harmonics move with the phase. Thus the symmetric
flux gradient and the speeds at zero order in slow derivatives are
\[
 \begin{aligned}
 G_\ell&=\mathsf S\big([\mathcal F]_\ell-
      V_\ell[(n,u)^{\mathsf T}]_\ell\big),\\
 V_0&=V=c+\nu a^2,\qquad
 V_\ell=V+\Omega/p=P+\omega a^2/p\quad(\ell\ne0).
 \end{aligned}
\]
With $\phi$ determined by \eqref{eq:packet-ell}, the leading
Hessian at rest is
\[
 \mathcal K_\ell=
 \left.\begin{pmatrix}c^2+L_{\ell p}&-V_\ell\\-V_\ell&1\end{pmatrix}
 \right|_{a=0},\qquad
 \mathcal K_0=Q,\qquad \det\mathcal K_2=L_{2p}-L_p<0 .
\]
Substituting $\Phi_2$ from \eqref{eq:packet-second} gives, at degree
two,
\begin{equation}\label{eq:cm-static2}
 \begin{aligned}
 \binom{m}{W} |\alpha|^2&=-Q^{-1}h\,|\alpha|^2,\\
 \binom{N_2}{U_2}\alpha^2
 &=-\mathcal K_2^{-1}\binom{(P^2-c^2-L_{2p}L_p^2)/2}{P} \alpha^2 .
 \end{aligned}
\end{equation}
The negative second harmonic gives the conjugate row.

\emph{Comparison with the evolution.}
Write $H$ for the two rotating carrier components and $Z$ for both
branches at the second harmonic. At the centers, to leading order,
the free generator on $H$ vanishes, and that on $Z$ is
$A_Z=J_Z K_Z$ with $J_Z=-\mathrm i(2\iota p)\mathsf S$ in physical
coordinates. It is invertible by \eqref{eq:cm-gap}.
Before the change of sign in Section~\ref{sec:frozen-coordinates},
the carrier Poisson matrix is $J_H^{\rm phys}=-J_H$ in the real
coordinates. For $A_{HZ}=J_H^{\rm phys}K_{HZ}$ and
$A_{ZH}=J_ZK_{ZH}$ the first-order equation
\eqref{eq:cm-homological} gives
\[
 N_{HZ}=-A_{HZ}A_Z^{-1},\qquad N_{ZH}=A_Z^{-1}A_{ZH}.
\]
Neither entry is retained. Hence their contribution to
\eqref{eq:cm-commutator} is
\begin{equation}\label{eq:cm-schur2}
 \begin{aligned}
 \tfrac12(N_{HZ}A_{ZH}-A_{HZ}N_{ZH})
 &=-A_{HZ}A_Z^{-1}A_{ZH}\\
 &=-J_H^{\rm phys} K_{HZ}K_Z^{-1}K_{ZH}.
 \end{aligned}
\end{equation}
On the other hand, differentiating the equation for $Z$ in
\eqref{eq:cm-static2} yields, at the same order,
\[
 G_Z(H,Z(H))=0
 \quad\Longrightarrow\quad Z'(H)=-K_Z^{-1}K_{ZH}.
\]
Multiplying by $J_H^{\rm phys}K_{HZ}$ gives \eqref{eq:cm-schur2}, including
both branches. In particular the sign agrees with differentiation
of the reduced fundamental equation.

To compare away from the centers, let $\Delta_o,\Delta_i$ be the
two divisors of \eqref{eq:cm-homological} and orient both from the
carrier to the intermediate frequency. Their centered values
$\Delta_*$ are given by \eqref{eq:cm-gap}. On the shrinking bands,
\[
 \Delta_s=\Delta_*+O_C(d+a^2),\qquad
 \frac1{\Delta_s}-\frac1{\Delta_*}
 =\frac{\Delta_*-\Delta_s}{\Delta_s\Delta_*}=O_C(d+a^2),
 \quad s=o,i .
\]
The same bounds hold for the errors after fixed numbers of scaled
derivatives $a\partial_k$, since the denominators have a fixed
gap. Freezing the branch columns and the flux multipliers costs
$O_C(d)$ by smoothness away from zero. Replacing $A(\iota p+a\zeta)$
by $P$ costs $O(a|\zeta|)$. The kernel estimate
\eqref{eq:cm-schur} applied to \eqref{eq:cm-convolution} proves
the asserted error, including the $O_N(R^{-N})$ tail at the wider
intermediate cutoff.

\emph{The two potential coefficients.}
It remains to include the direct variation of the Hessian at the
prepared mean and second harmonic. By the chain rule, these terms
and the derivatives through \eqref{eq:cm-static2} give the derivative
of the reduced flux. For the mean, the two terms in
\eqref{eq:cm-sum} recover the entire derivative through the mean
row. Keeping the correction $\omega a^2/p$ in $V_1$ and using
\eqref{eq:packet-cubic}--\eqref{eq:gamma} at zero order in slow
derivatives gives
\begin{equation}\label{eq:cm-reduced}
 [a^3]\,r_+(p)^{\mathsf T}G_1
 =-\frac{\omega}{p}r_+(p)^{\mathsf T}\mathsf S r_+(p)\alpha
   +\frac{2P}{p}\Gamma |\alpha|^2\alpha
 =\frac{2P}{p}(-\omega\alpha+\Gamma|\alpha|^2\alpha).
\end{equation}
Indeed $r_+(p)^{\mathsf T}\mathsf S=(P,1)$ and the row used in
\eqref{eq:gamma} is $p(P,1)/(2P)$. For real $f$,
\[
 \left.\frac{d}{d\epsilon}\right|_{\epsilon=0}
 |f+\epsilon(u+\mathrm i v)|^2(f+\epsilon(u+\mathrm i v))
 =3f^2u+\mathrm i f^2v .
\]
Applying the common normalization $p/(2P)$ to \eqref{eq:cm-reduced}
gives $3\Gamma f^2$ and $\Gamma f^2$. Reversing the sign of the
carrier Hessian and including the free term in
\eqref{eq:cm-phases} gives \eqref{eq:cm-profile} and
\eqref{eq:cm-elim}.
\end{proof}

\emph{The error on each interval.}
We collect the errors in slow time in the norm
\eqref{eq:cm-block-norm}, using equal exterior cutoffs for the
physical and model operators. For $|x|,|l|\lesssim d$,
\eqref{eq:cm-mixed} and \eqref{eq:cm-freeze} give a coefficient
error $O(d+a)$, allowing one additional envelope moment.
In $(U,\eta_a M)$ the two coupling bounds in \eqref{eq:cm-pre} are
\[
 \eta_a^{-1}=\sqrt{R/a},\qquad
 \eta_a R/a=\sqrt{R/a}.
\]
The first uses the size of the mean input. The second uses the
derivative on a mean output. Freezing the mixed term and including
the order-two fundamental therefore cost, respectively,
\begin{equation}\label{eq:cm-mixed-cost}
 (d+a)\sqrt{R/a}\lesssim\sqrt a\,R^{3/2},\qquad
 a\sqrt{R/a}=\sqrt{aR}.
\end{equation}
For the free terms, dividing the remainders in \eqref{eq:cm-phases}
by $a^2$ gives $O(a(R^3+R))$. The errors from
Lemmas~\ref{lem:shortblock-return} and \ref{lem:fixedgap-return}
are $O(d+a^2/d)$ in the carrier and $O(d)$ in the means.
Finally, a smooth cutoff at scale $R$ satisfies
\[
 |\chi(\eta_o/R)-\chi(\eta_i/R)|
 \le\|\chi'\|_\infty |\eta_o-\eta_i|/R .
\]
Thus commuting the cutoff through the two profiles in
\eqref{eq:cm-convolution} costs $O(R^{-1})$ by
\eqref{eq:cm-schur}. Together with \eqref{eq:cm-mixed-cost}, these
terms are bounded per unit slow time by
\begin{equation}\label{eq:cm-generator-error}
 C\left(R^{-1}+aR^3+\sqrt a\,R^{3/2}\right).
\end{equation}
To integrate \eqref{eq:cm-generator-error} against
\eqref{eq:cm-block}, we check the three powers separately.
Using \eqref{eq:cm-block-time} and \eqref{eq:cm-cut},
\[
 \begin{aligned}
 &S_0\sqrt R(1+S_0)^{3/2}
    \left(R^{-1}+aR^3+\sqrt a\,R^{3/2}\right)\\
 &\qquad\lesssim
 a^{(\xi-5\sigma)/2}
 +a^{1-(7\xi+5\sigma)/2}
 +a^{1/2-2\xi-5\sigma/2}=o(1).
 \end{aligned}
\]
This proves absorption for the indicated interactions within the
shrinking bands. Section~\ref{sec:reference-propagation} estimates
the passage across their boundaries and combines the result with the
exterior energy to obtain \eqref{eq:ref-block-compact}.
By \eqref{eq:cm-scales} and \eqref{eq:cm-block-time}, the
accumulated cost of a factor $C\sqrt R(1+S_0)^{3/2}$ on every
interval is bounded by
\[
 \big(C\sqrt R(1+S_0)^{3/2}\big)^{\lceil S/S_0\rceil}
 \le\exp\!\big(O_B(a^{-1+\sigma}\log^2(1/a))\big)
 =\exp(o(1/a)).
\]
This is the loss allowed by the first line of \eqref{eq:cm-goals}.
For the second line, the carrier band has fixed physical width.
Lemma~\ref{lem:seeded-wide-return} instead keeps the exact free
frequency there and estimates the potential error from $H^1$ to $L^2$.
\section{Comparison for the physical evolution}\label{sec:comparison}

Section~\ref{sec:compact} estimates the carrier and the acoustic means.
To use these estimates in Theorem~\ref{thm:breaking}, we must control
the remaining frequencies in both comparisons of \eqref{eq:cm-goals}.
For the reference, Section~\ref{sec:reference-propagation} needs
a Sobolev estimate on each short interval. For the perturbed solution,
Section~\ref{sec:global-extraction} needs an $L^2$ estimate up to
breakdown, when derivatives of the perturbation may be large.

The rate allowed in the second estimate is fixed by
\eqref{eq:conditional-weight}. Put
\begin{equation}\label{eq:ex-rate}
 \lambda=\lambda_0a^3,\quad T=B\lambda^{-1}\log(1/a),\quad
 \Lambda(t)=e^{-\beta\lambda t},\quad \tfrac12<\beta<1 .
\end{equation}
Thus Proposition~\ref{prop:compact-transfer} is used with
$B_{\rm slow}=B/\lambda_0$ as in \eqref{eq:cm-scales}.
For a quadratic energy $E$,
\[
 (\Lambda^2 E)'=\Lambda^2(E'-2\beta\lambda E).
\]
We will bound the leading part of $E'$ by $(\lambda+O(a^4))E$.
The difference $(2\beta-1)\lambda$ must absorb the remaining exterior
terms. Terms at the cutoff will instead be estimated by the local
spacetime bound in \eqref{eq:cm-transverse}. We first explain why
the coefficient of $\lambda$ in the energy estimate is one.

\subsection{The weight given by the characteristics}

In $z=x-Vt$ let a dot on a field denote a variation at the exact
reference. Linearizing \eqref{eq:break-invariants} and \eqref{eq:ep}
gives, for $\sigma=\pm1$,
\begin{equation}\label{eq:ex-tangent}
 \begin{aligned}
 r_\sigma&=u_0+\sigma c\log\rho_0,&
 z_\sigma&=\dot u+\sigma c\dot\rho/\rho_0,\\
 \mathcal D_\sigma&=\partial_t+(u_0+\sigma c-V)\partial_z,&
 (-\partial_z^2+e^{\phi_0})\dot\phi&=\dot\rho,\\
 \mathcal D_\sigma z_\sigma
 &=-\tfrac12(r_\sigma)_z(z_\sigma+z_{-\sigma})-\partial_z\dot\phi .
 \end{aligned}
\end{equation}
For the diagonal calculation retain only
$-\tfrac12(r_\sigma)_z z_\sigma$ on the right in \eqref{eq:ex-tangent}. For any weight $\alpha_\sigma>0$, integration by
parts yields
\[
 \frac d{dt}\frac12\int\alpha_\sigma z_\sigma^2\,dz
 =\frac12\int\alpha_\sigma
 \big(\mathcal D_\sigma\log\alpha_\sigma
        -\sigma c\,\partial_z\log\rho_0\big)z_\sigma^2\,dz.
\]
The density term oscillates at the carrier frequency. We want the
expression in parentheses to involve only the strain in the
coordinates of \eqref{eq:packet-chart}.

Let $Q_\sigma=\partial_Z\mathcal X_\sigma$ and use a superscript
$E$ for composition with $\mathcal X_\sigma^{-1}$ in space.
Differentiating
$\partial_t\mathcal X_\sigma+Q_\sigma\widetilde v_\sigma
=(u_0+\sigma c-V)\circ\mathcal X_\sigma$ in $Z$ gives
\begin{equation}\label{eq:ex-chart}
 \begin{aligned}
 \mathcal D_\sigma\log Q_\sigma^E
 &=\partial_z u_0-g_\sigma,\qquad
 g_\sigma=(\partial_Z\widetilde v_\sigma)^E,\\
 \mathcal D_\sigma\log\rho_0
 &=-\partial_z u_0+\sigma c\,\partial_z\log\rho_0 .
 \end{aligned}
\end{equation}
Adding the rows of \eqref{eq:ex-chart} cancels $\partial_z u_0$.
Thus $\alpha_\sigma=\rho_0Q_\sigma^E/2$ gives
\begin{equation}\label{eq:principal}
 \left.\frac d{dt}\frac12\int\alpha_\sigma z_\sigma^2\,dz
 \right|_{\rm diagonal}
 =-\frac12\int\alpha_\sigma g_\sigma z_\sigma^2\,dz .
\end{equation}
By \eqref{eq:packet-signs}, \eqref{eq:packet-averaged} and
\eqref{eq:packet-rate}, for the prepared packet or an exact
reference satisfying \eqref{eq:packet-close},
\begin{equation}\label{eq:ex-strain}
 \max_\sigma\|g_\sigma\|_\infty
 \le a^3 D_+\|(f^2)'\|_\infty+Ca^4=\lambda+Ca^4 .
\end{equation}
Here $D_+$ is the drift coefficient in \eqref{eq:packet-signs}.
We now recover the other branch, the electric force and the cutoff
in \eqref{eq:principal}.

\subsection{The exterior energy and its frequency cutoff}
\label{sec:actual-exterior}

To diagonalize the constant part including the electric force,
use the multiplier $A$ of \eqref{eq:packet-speed}.
For the prepared state write
\begin{equation}\label{eq:ex-variables}
 \begin{aligned}
 h_B&=\log\rho_B,\qquad h=\dot\rho/\rho_B,\qquad v=\dot u,\\
 Z_j&=v+jA(D_z)h,\qquad R_j(k)=jkA(k)-Vk,\qquad j=\pm1,\\
 v&=(Z_++Z_-)/2,\qquad h=A(D_z)^{-1}(Z_+-Z_-)/2 .
 \end{aligned}
\end{equation}
For an exact reference use $\rho_0,u_0,\phi_0$ throughout.
In spatial multipliers we write $D=D_z$. The weights
$b_j=\rho_B Q_j^E=1+O(a)$ are twice the weights of
\eqref{eq:principal} at the preparation.

Take an even smooth cutoff $\chi_M$ obtained by dilation, zero on
$|k|\le M$ and one on $|k|\ge2M$. Pairing $-u_B\partial_z$ in
the energy with Fourier weight $w=\chi_M^2$ gives for a shift $l$
the factor
\begin{equation}\label{eq:ex-cut-diff}
 \mathrm i\big((k+l)w(k)-kw(k+l)\big)
 =-\mathrm i\big(k[w(k+l)-w(k)]-lw(k)\big).
\end{equation}
At $|k|\sim M$, the product $k w'(k)$ is of order one.
Thus a calculation with $w=1$ would miss an entire term of the
same order as the transport coefficient. We include the cutoff in
the energy before solving for its corrections.

\begin{proposition}[Physical exterior estimate]\label{prop:physical-exterior}
Use the preparation of Proposition~\ref{prop:gevrey} or an exact
reference exponentially close to it in the finitely many Sobolev
norms used below. Fix an integer $q\ge5$. For all sufficiently
large fixed $M=M(c,q)$ there are a real quadratic energy $E_M$
and a smooth Fourier multiplier $P_{\mathcal A}$ supported in
$M/2<|k|<3M$ with the following properties. Put
\[
 E_0=\sum_j\int b_j|\chi_M Z_j|^2\,dz,\qquad
 q_a(z)=(1+a^2z^2)^{-1}.
\]
Along the homogeneous physical tangent equation,
\begin{align}
 |E_M-E_0|&\le C_M a\big(\|\chi_M Z\|_2^2+\|P_{\mathcal A}Z\|_2^2\big)
                   +C_{M,q}a^q\|Z\|_2^2,\label{eq:ext-end}\\
 \left|E_M'+\sum_j\int b_j g_j|\chi_M Z_j|^2\,dz\right|
 &\le (C a^3/M+C_{M,q}a^4)\|\chi_M Z\|_2^2\nonumber\\
 &\quad+C_{M,q}a^3\|q_a P_{\mathcal A}Z\|_2^2
                     +C_{M,q}a^q\|Z\|_2^2 .\label{eq:ext-diff}
\end{align}
Here $C$ is independent of $M$ above a fixed threshold. For each
fixed $M$ the correction to the local form $\sum_j\int b_j|Z_j|^2$
is an operator of order at most minus one, with its spatial derivative
bounded on $L^2$. An additive $L^2$ tangent source $G$ adds
$C_M\|G\|_2\|Z\|_2$ to \eqref{eq:ext-diff}.
\end{proposition}

\begin{proof}
\emph{The terms left by the branch change.}
Put $L=(1-\partial_z^2)^{-1}$, $L_B=(-\partial_z^2+e^{\phi_B})^{-1}$.
Linearizing \eqref{eq:lf-log} in the moving frame gives
\[
 \begin{aligned}
 (\partial_t+(u_B-V)\partial_z)h&=-v_z-v(h_B)_z,\\
 (\partial_t+(u_B-V)\partial_z)v&=-c^2h_z-v(u_B)_z-\partial_z L_B(\rho_B h).
 \end{aligned}
\]
For an approximate solution the first line has in addition the
mass defect times $-h/\rho_B$, exponentially small by
\eqref{eq:packet-exp}. Since $A^2=c^2+L$, substitution in
\eqref{eq:ex-variables} yields, up to this error,
\begin{equation}\label{eq:ex-row}
 \begin{aligned}
 \partial_tZ_j
 &=-\mathrm iR_j(D)Z_j-u_B\partial_zZ_j
             -(u_B+jc h_B)_z v+\mathcal S_j,\\
 \mathcal S_j
 &=\partial_z[Lh-L_B(\rho_Bh)]-j(A-c)((h_B)_zv)
                         -j[A,u_B]\partial_z h .
 \end{aligned}
\end{equation}
All three terms of $\mathcal S_j$ vanish at $a=0$ and have order
at most $-1$ on the exterior. Indeed, for a bounded shift $l$,
\begin{equation}\label{eq:ex-orders}
 \begin{aligned}
 A(k)-c&=\frac{L_k}{A(k)+c}=O(\langle k\rangle^{-2}),\\
 k(A(k+l)-A(k))&=kl\int_0^1A'(k+sl)\,ds
                       =O_l(\langle k\rangle^{-2}),\\
 L_B&=L-L(e^{\phi_B}-1)L_B .
 \end{aligned}
\end{equation}
Differentiation in $k$ lowers these orders by one. Iterating the
last line through $q$ factors leaves a remainder bounded from
$L^2$ to $H^2$ by $C_q a^q$, since
$\|e^{\phi_B}-1\|_\infty\lesssim a$ and $L_B:L^2\to H^2$ is
uniformly bounded.

\emph{The energy equation in Fourier variables.}
Write $G_B$ for the generator in \eqref{eq:ex-row}. To obtain
\eqref{eq:ext-diff} with $E_M=\langle KZ,Z\rangle$ we must
estimate
\begin{equation}\label{eq:ex-target}
 \begin{aligned}
 K_0&=\chi_M\operatorname{diag}(b_j)\chi_M,\\
 \mathcal R(K)&=\partial_tK+G_B^*K+KG_B
                       +\chi_M\operatorname{diag}(b_jg_j)\chi_M .
 \end{aligned}
\end{equation}
In a term of degree $n$ and angular index $h_0$, set
$l=k_o-k_i=h_0p+a\zeta$, $k=(k_o+k_i)/2$. Its action at fixed $k_o$
has the form
\begin{equation}\label{eq:ex-symbol}
 a^n e^{-\mathrm i h_0\Omega t}
 \int\widehat m_{h_0}(\zeta,k)\widehat Z(k_i)\,d\mu(\zeta),
 \qquad d\mu(\zeta)=d\zeta/(2\pi).
\end{equation}
The hat on $m$ refers to $y=az$ only. For the successive shifts
$k_i\to k_i+l_2\to k_o=k_i+l_2+l_1$, the symbol of shift $l_2$
is evaluated at $k-l_1/2$ and that of shift $l_1$ at $k+l_2/2$.
We keep $h_0p$ exact and expand only
in $a\zeta$. Thus each new power of $a$ from a shift costs a
Fourier moment. Adjoint interchanges the branches and sends
$(h_0,\zeta)\mapsto(-h_0,-\zeta)$ with complex conjugation.

For clarity, the estimates justifying this expansion are
\begin{equation}\label{eq:ex-moments}
 \begin{aligned}
 \|\mathcal A\|_{2\to2}
 &\le a^n\int\sup_k|\widehat m_{h_0}(\zeta,k)|\,d\mu(\zeta),\\
 \int_{|a\zeta|>\epsilon}\langle\zeta\rangle^r
   \sup_k|\widehat m_{h_0}(\zeta,k)|\,d\mu(\zeta)
 &\lesssim_{\epsilon,N,r}a^N
 \end{aligned}
\end{equation}
for an order-zero term $\mathcal A$ of \eqref{eq:ex-symbol}.
The first follows by translation in Fourier space and Minkowski.
The second follows from the $r+N$ moments in
Proposition~\ref{prop:gevrey} and the finite expansion of
\eqref{eq:packet-chart}. Both apply to the Taylor remainders with
the corresponding symbol weights. We insert a smooth restriction
$|a\zeta|\le\epsilon$ before exterior division. In paired transport,
if $|l|\ge |k_i|/2$ then $|k_i|\le2|l|$. Otherwise the difference
in \eqref{eq:ex-cut-diff} gains a high-frequency derivative.
Thus the discarded shifts cost only additional moments in
\eqref{eq:ex-moments}.

\emph{Dividing the nonzero frequencies.}
Where all the retained translates of $\chi_M$ are one,
\eqref{eq:principal} cancels the diagonal part of
$\mathcal R(K_0)$ for the local transport with velocity $jc-V+u_B$.
The remaining diagonal terms have order $-1$ by \eqref{eq:ex-orders}
and $R_j(k)-(jc-V)k=O(\langle k\rangle^{-1})$.
The opposite-branch entries have order zero. In the transition,
\eqref{eq:ex-cut-diff} bounds all entries by symbols of order zero.

For a correction at degree $n$ we need the free derivative only at
$a=0$. In the notation of \eqref{eq:cm-homological}, put
\begin{equation}\label{eq:ex-divisor}
 \begin{aligned}
 R_j^*(k)&=jF(k)-ck,\qquad \Omega_*=F(p)-cp,\\
 \Delta_{\sigma\tau,h_0}(k)
 &=R_\sigma^*(k+h_0p/2)-R_\tau^*(k-h_0p/2)-h_0\Omega_* .
 \end{aligned}
\end{equation}
The free derivative of \eqref{eq:ex-symbol} multiplies its leading
symbol by $\mathrm i\Delta_{\sigma\tau,h_0}$. The remaining terms
have higher degree since $V-c,\Omega-\Omega_*=O(a^2)$ and the
$k$ terms of the common velocity cancel between the two arguments.
From $F(k)=ck+O(|k|^{-1})$ we have, for each retained $h_0$,
\begin{equation}\label{eq:ex-gaps}
 \begin{aligned}
 \Delta_{\sigma\sigma,h_0}(k)
 &=h_0(\sigma cp-F(p))+O_{h_0}(|k|^{-2}),&& h_0\ne0,\\
 |\Delta_{\sigma\tau,h_0}(k)|&\sim |k|,&&\sigma\ne\tau,\\
 \Delta_{\sigma\sigma,0}(k)&=0 .
 \end{aligned}
\end{equation}
Here $F(p)>cp$ by \eqref{eq:packet-r}. For $M$ large the first two
bounds hold on a fixed enlargement of the exterior supports, also
with the symbol bounds for derivatives of their reciprocals.

Let $B_n$ denote the degree-$n$ coefficient of
$\mathcal R(K_0+\cdots+K_{n-1})$, excluding $a^n$.
For each entry to be divided, \eqref{eq:ex-divisor} gives
\begin{equation}\label{eq:ex-division}
 B_n+\mathrm i\Delta_{\sigma\tau,h_0}[a^n]K_n=0,\qquad
 [a^n]K_n=-\frac{B_n}{\mathrm i\Delta_{\sigma\tau,h_0}} .
\end{equation}
The definitions apply to the symbols in \eqref{eq:ex-symbol}.
We extend the quotient smoothly by zero below the enlarged support.
Exchanging the arguments and reversing the angular index changes the
sign of $\Delta$, so each $K_n$ is self-adjoint. The entries used are
\begin{equation}\label{eq:ex-selection}
 \begin{array}{c|l|l}
 n&\text{entries divided in \eqref{eq:ex-division}}&
       \text{entries left in the derivative}\\ \hline
 1&\text{all, since }h_0=\pm1&\text{none}\\
 2&\sigma\ne\tau\ \text{or}\ h_0\ne0&\sigma=\tau,\ h_0=0\\
 3&\sigma\ne\tau&\sigma=\tau
 \end{array}
\end{equation}

\emph{The zero harmonic at degree two.}
For the exceptional entry in \eqref{eq:ex-selection}, freeze $y$.
A slow derivative of a degree-one term still has index $\pm1$,
and a slow derivative of a degree-two term first occurs at degree
three. The coefficients of $(n_B,u_B,\phi_B)$ at degree one are real
by \eqref{eq:packet-first}. The displacement $\chi_1$ in
\eqref{eq:packet-chart} has purely imaginary Fourier coefficients,
so $p\partial_\vartheta\chi_1$ and the first-order coefficient of
$b_j$ have real ones. The degree-two zero harmonics are real as well.
At these orders a flux derivative multiplies a real coefficient by
an imaginary number, and the elliptic multipliers are real. Hence in
the frozen angular Fourier matrix,
\[
 [a]G_B,\ [a^2]_{0}G_B\ \text{are purely imaginary},\qquad
 [a]K_0,\ [a^2]_{0}K_0,\ [a]K_1\ \text{are real}.
\]
For $K_1$ this follows from \eqref{eq:ex-division}.
The strain in \eqref{eq:ex-target} starts at degree three.
Since the two arguments of the zero harmonic coincide after freezing,
\begin{equation}\label{eq:ex-resonant}
 (B_2)_{\sigma\sigma,0}(y,k)
 \in\mathrm i\mathbb R\quad\text{by \eqref{eq:ex-target}},\qquad
 (B_2)_{\sigma\sigma,0}(y,k)\in\mathbb R
 \quad\text{by self-adjointness}.
\end{equation}
Thus \eqref{eq:ex-resonant} vanishes, including paths through the
cutoff transition, since only reality of the cutoff values was used.

\emph{Order of the remainder.}
We must check that the factor $k_i$ from the common transport
$-u_B\partial_z$ preserves the order of a correction. For an
incoming frequency $k_i$, a midpoint symbol $m_l$ of shift $l$
and a transport shift $\eta$, put $k=k_i+(l+\eta)/2$. Pairing the
two slots in \eqref{eq:ex-target} gives
\begin{equation}\label{eq:ex-midpoint}
 \mathrm i\widehat u_B(\eta)
 \Big[(l+\eta)m_l(k-\eta/2)
 -k_i\big\{m_l(k+\eta/2)-m_l(k-\eta/2)\big\}\Big].
\end{equation}
For bounded shifts and $m_l$ of order $r$, the second term uses
\begin{equation}\label{eq:ex-comm}
 k_i\{m_l(k+\eta/2)-m_l(k-\eta/2)\}
 =k_i\eta\int_{-1/2}^{1/2}m_l'(k+s\eta)\,ds
 =O_{l,\eta}(\langle k_i\rangle^r).
\end{equation}
The same calculation after $q$ derivatives in $k_i$ gives order
$r-q$ for any fixed $q$. For shifts comparable to or larger
than $|k_i|$, we use extra coefficient moments in
\eqref{eq:ex-midpoint}. A slow shift in the free derivative costs
$R_j'$ times an integrable moment. The detuning in $R_j$ is a common
velocity, so its terms proportional to the high frequency cancel
between the two slots. Thus common transport, slow
shifts and the order-zero rows preserve order $-1$ of the previous
corrections. By \eqref{eq:ex-gaps} division gains one order on
opposite branches. In the far exterior, induction in
\eqref{eq:ex-selection} now gives
\[
 K=K_0+K_1+K_2+K_3,\qquad
 \operatorname{ord} K_n\le-1\ (1\le n\le3),\qquad
 \operatorname{ord}[a^3]\mathcal R(K)\le-1 .
\]
In the last estimate only diagonal entries remain. Their constants
are independent of $M$ where all the cutoff factors are one.

Expand \eqref{eq:ex-target} through degree $q-1$. By
\eqref{eq:ex-comm} the terms of degree at least four have order
at most zero. Choose $M$ larger than the finitely many total shifts
and choose $P_{\mathcal A}$ equal to one on the transition and all
its translates in the retained paths. In the far exterior both
arguments have $\chi_M=1$, so \eqref{eq:ex-moments} gives
\[
 |\langle\mathcal R(K)_{\rm far}Z,Z\rangle|
 \le(Ca^3/M+C_{M,q}a^4)\|\chi_M Z\|_2^2 .
\]
On the transition, after removing $a^n$, the midpoint symbol has
compact $k$ support and rapid decay in $y$. Integration by parts
in $k$ gives the kernel bound
\begin{equation}\label{eq:ex-kernel}
 |K_{\rm tr}(z,z')|
 \le C_{M,N}\langle a(z+z')/2\rangle^{-N}
                  \langle z-z'\rangle^{-N}\quad(N\ge1).
\end{equation}
Schur's inequality applied to \eqref{eq:ex-kernel} yields
$\|q_a^{-1}K_{\rm tr}q_a^{-1}\|_{2\to2}\lesssim_M1$.
The two frequency cutoffs can be inserted with errors of size
$O_{M,q}(a^q)$ by \eqref{eq:ex-moments}. The transition terms in
the derivative start at degree three, whereas $K-K_0$ starts at
degree one. These are exactly \eqref{eq:ext-diff} and \eqref{eq:ext-end}.

For the exact reference its exponentially small difference from
the preparation enters the transport by \eqref{eq:ex-comm} and
integration by parts. The resolvent identity in \eqref{eq:ex-orders}
and Sobolev multiplication put the other errors in the same
$a^q$ remainder. Subtracting $\operatorname{diag}(b_j)$ from $K$
leaves the order $-1$ corrections and terms with a bounded-frequency
cutoff on at least one side of a smooth known multiplier. In
particular
\[
 \|\partial_z(K-\operatorname{diag}(b_j))\|_{2\to2}\lesssim_M1,
 \qquad 2|\Re\langle KZ,G\rangle|\lesssim_M\|Z\|_2\|G\|_2 .
\]
This proves the remaining assertions.
\end{proof}

\subsection{The Sobolev estimate on a short interval}

In \eqref{eq:cm-block-time} the physical duration is at most
$a^{-2}S_0$. Since $a^3a^{-2}S_0=o(1)$, a cubic energy rate
suffices here. This permits a different leading weight.
\begin{corollary}[Exterior Sobolev energy on a short interval]
\label{cor:exterior-sobolev}
For every fixed integer $m\ge0$ the physical tangent equation
with additive source $G$ admits a quadratic energy satisfying
\begin{equation}\label{eq:ex-high}
 \begin{aligned}
 |E_{M,m}-\|\chi_M Z\|_{H^m}^2|&\le C_{m,M}a\|Z\|_{H^m}^2,\\
 |E_{M,m}'|&\le C_{m,M}\big(a^3\|Z\|_{H^m}^2+
                                \|Z\|_{H^m}\|G\|_{H^m}\big).
 \end{aligned}
\end{equation}
\end{corollary}
\begin{proof}
In \eqref{eq:ex-target} take zero strain target and
$K_0=W(D)I$, $W(k)=\chi_M(k)^2\langle k\rangle^{2m}$.
By \eqref{eq:ex-cut-diff} and \eqref{eq:ex-comm},
\[
 |k[W(k+l)-W(k)]-lW(k)|\lesssim_{m,M,l}\langle k\rangle^{2m}.
\]
The same order is preserved upon division at degrees one and two
in \eqref{eq:ex-selection}. The argument in \eqref{eq:ex-resonant}
still applies since $W$ is real. For $K=K_0+K_1+K_2$, divide the
two arguments by $\langle k_o\rangle^m,\langle k_i\rangle^m$,
respectively. The inequality
\[
 \langle k\rangle^{2m}\lesssim_m
 \langle k_o\rangle^m\langle k_i\rangle^m\langle k_o-k_i\rangle^{2m}
\]
and \eqref{eq:ex-moments} give an $O(a)$ correction and an
$O(a^3)$ derivative in these variables. Polarization gives the
source term in \eqref{eq:ex-high}.
\end{proof}

For Section~\ref{sec:reference-propagation} one more term must be
estimated, the transport $-v_1\partial_zZ$ by the unknown velocity
difference. For $m>3/2$ we claim
\begin{equation}\label{eq:ex-unknown}
 \big|\langle KZ,v_1\partial_zZ\rangle+
       \langle v_1\partial_zZ,KZ\rangle\big|
 \lesssim_{m,M}\|v_1\|_{H^m}\|Z\|_{H^m}^2 .
\end{equation}
Let $J_m=\langle D\rangle^m$, $Y=J_mZ$, $T_m=J_m^{-1}KJ_m^{-1}$.
First,
\[
 \begin{aligned}
 |k|\,|\langle k+\eta\rangle^m-\langle k\rangle^m|
 &\lesssim_m|\eta|\langle k\rangle^m+|k|\langle\eta\rangle^m,\\
 \|[J_m,v_1]\partial_zZ\|_2
 &\lesssim_m\|v_1\|_{H^m}\|Z\|_{H^m},
 \end{aligned}
\]
using $\||k|\widehat w\|_1\lesssim_m\|w\|_{H^m}$. Pair the remaining
two transport terms acting on $Y$. For the input-frequency symbol
$t(l,k)$ of $T_m$, its order-zero bounds in \eqref{eq:ex-moments}
give a majorant $m_0(l)$ with bounded first moment, allowing also
the constant Fourier mass. Then
\[
 |k|\,|t(l,k+\eta)-t(l,k)|\lesssim|\eta|\,m_0(l)
\]
by \eqref{eq:ex-comm} if $|\eta|<|k|/2$, and by
$|k|\le2|\eta|$ otherwise. The other terms carry $\eta$ or $l$.
Young's inequality now proves \eqref{eq:ex-unknown}.

\subsection{Relating the cutoff term to the transverse estimate}

The term involving $P_{\mathcal A}$ in \eqref{eq:ext-diff} will
enter the last line of \eqref{eq:compact-transfer}. To measure it
in the same variables as the transverse equation, specialize
\eqref{eq:cm-coordinates} to $w_d=1$ on a neighborhood of this
annulus. The resulting constant-state change is
\[
 (\mathcal B e)_j=\frac{\sqrt{2A(D)}}2
                     (\dot\rho+jA(D)^{-1}\dot u),\qquad
 e=(\dot\rho,\dot u).
\]
In contrast, the differentiated energy uses
$Z(e)_j=\dot u+jA(D)(\dot\rho/\rho_0)$. We will compare these two
observations after removing the degree-one interactions on the
annulus.

Choose $\pi$ with compact frequency support away from the critical
bands and equal to one on a larger neighborhood of
$\operatorname{supp}P_{\mathcal A}$. The width will be fixed below.
For the fundamental entries in the $\mathcal B$ variables, let
$A_1$ denote the degree-one generator and take, by
\eqref{eq:cm-homological},
\begin{equation}\label{eq:ex-observation}
 N_o=\mathrm i A_1/\Delta,\qquad
 G_{\rm out}(e)=w_*\pi(D)e^{N_o}\mathcal B e,\qquad w_*=a^{-1}.
\end{equation}
Here $w_*$ is the constant value of the outer frequency weight in
Section~\ref{sec:global-extraction}. Insert smooth cutoffs in both
arguments of $N_o$ equal to one on the support of $\pi$ and its
neighbors under one fundamental shift. By \eqref{eq:ex-gaps},
on this larger compact set the divisors are separated from zero,
also for small $|a\zeta|$. Hence
\[
 \|N_o\|_{2\to2}\lesssim_M a,\qquad
 \pi(D)(\dot N_o+[N_o,A_{\rm free}]+A_1)=O_{M,Q}(a^Q)
\]
for any prescribed $Q$, after discarding the tails as in
\eqref{eq:ex-moments}. Thus even inputs outside $\operatorname{supp}\pi$
have their degree-one terms canceled. By \eqref{eq:cm-commutator}
and \eqref{eq:cm-schur} the remaining localized generator starts
at $O_M(a^2)$ before multiplication by $w_*$. Its free propagation
satisfies Lemma~\ref{lem:compact-slope}. We may include
\eqref{eq:ex-observation} as one component of the transverse
observation, with all further changes near the carrier supported
away from this annulus.

For any fixed $Q$, after increasing $M$ we have
\begin{equation}\label{eq:annular-observer}
 w_*\|q_aP_{\mathcal A}Z(e)\|_2
 \le C_M\|q_aG_{\rm out}(e)\|_2+C_{M,Q}a^Q\|e\|_2 .
\end{equation}
The same holds with $q_a=1$. Indeed, write $Z$ for the map
$e\mapsto Z(e)$ and consider
\[
 P_{\mathcal A}Z\mathcal B^{-1}e^{-N_o}.
\]
Expand $1/\rho_0$ and $e^{-N_o}$ to degree $J>Q+2$ using the
prepared harmonics. The global $L^2$ operator error is $O(a^{J+1})$
by the exponential approximation and \eqref{eq:ex-observation}.
After truncating slow tails, every retained input differs from the
output by at most $C_J(p+1)$. Take $\pi=1$ on that enlargement,
increasing $M$ so it stays in the constant-weight region.
If $\mathcal T_J$ denotes the finite expansion, then
\[
 \begin{aligned}
 w_*P_{\mathcal A}Z(e)
 &=\mathcal T_JG_{\rm out}(e)+O_{L^2}(a^Q\|e\|_2),\\
 \|q_a\mathcal T_J q_a^{-1}\|_{2\to2}&\lesssim_M1.
 \end{aligned}
\]
The second line follows from rapid kernel decay in $z-z'$ and
$q_a(z)/q_a(z')\lesssim\langle z-z'\rangle^2$. This proves
\eqref{eq:annular-observer} using only unweighted bounds on the
difference between exact and prepared coefficients.

\subsection{The nonlinear difference without differentiating the perturbation}

For the second line of \eqref{eq:cm-goals}, the exact difference
$e=(n,v)=(\rho_1-\rho_0,u_1-u_0)$ may have large derivatives.
Write $d(t)=\|e\|_2$, $A(t)=\|e\|_\infty$ as in
\eqref{eq:break-norms}. Let $L_0$ be the tangent generator at
$U_0=(\rho_0-1,u_0)$ in the $V$ frame. With $b=\phi_1-\phi_0$ and
$R_0=(-\partial_z^2+e^{\phi_0})^{-1}$, subtraction of
\eqref{eq:ep} gives
\begin{equation}\label{eq:nonlin-flux}
 \begin{aligned}
 e_t&=L_0e+S_e,\qquad S_e=-\partial_z\mathcal N(e),\\
 \mathcal N(e)&=\binom{nv}
 {v^2/2+c^2[\log(1+n/\rho_0)-n/\rho_0]+b-R_0n},\\
 b-R_0n&=-R_0[e^{\phi_0}(e^b-1-b)] .
 \end{aligned}
\end{equation}
As in \eqref{eq:break-elliptic}, $\|b\|_{H^2}\lesssim d$,
and the maximum principle in the difference equation gives
$\|b\|_\infty\lesssim A$. By positivity, for
$c_0=\inf e^{\phi_0}>0$,
$|R_0 h|\le(-\partial_z^2+c_0)^{-1}|h|$. Taylor's formula in
\eqref{eq:nonlin-flux} therefore yields
\begin{equation}\label{eq:ex-flux-sizes}
 \begin{aligned}
 \|\mathcal N(e)\|_1&\lesssim d^2,\qquad
 \|\mathcal N(e)\|_2+\|b-R_0n\|_{H^2}\lesssim A d,\\
 |\langle Ke,S_e\rangle|
 &=|\langle\partial_z(Ke),\mathcal N(e)\rangle|
 \lesssim\|\partial_z K\|_{2\to2} A d^2 .
 \end{aligned}
\end{equation}
This treats all the smoothing terms of
Proposition~\ref{prop:physical-exterior}, as well as compact
Fourier projections and smooth tests.

\emph{The local quadratic form.}
The leading multiplication operator does not have the derivative bound
in \eqref{eq:ex-flux-sizes}. We instead seek an entropy whose Hessian
reproduces that form. Use the energy pair $\eta_E,q_E$ in
\eqref{eq:break-entropy} and the momentum pair
\[
 \eta_P=\rho u,\qquad q_P=\rho u^2+c^2(\rho-1),\qquad
 q_P'=\eta_P'F_I'.
\]
For either pair take the relative density and flux in
\eqref{eq:break-relative}. At $(\rho_0,u_0)$ the two Hessians are
\[
 H_E=\begin{pmatrix}c^2/\rho_0&u_0\\u_0&\rho_0\end{pmatrix},
 \qquad H_P=\begin{pmatrix}0&1\\1&0\end{pmatrix}.
\]
Put $b_\Sigma=b_++b_-$, $b_\Delta=b_+-b_-$. Matching the $v^2$
and $nv$ coefficients gives
$h_E\rho_0=b_\Sigma$ and
$h_Eu_0+h_P=cb_\Delta/\rho_0$.
The coefficient of $n^2$ then agrees automatically. Thus
\begin{equation}\label{eq:physical-relative-weights}
 \frac{b_\Sigma}{\rho_0}\eta_{E,\rm rel}
 +\frac{c b_\Delta-u_0 b_\Sigma}{\rho_0}\eta_{P,\rm rel}
 =\tfrac12\sum_{j=\pm1} b_j(v+jcn/\rho_0)^2+O(|e|^3).
\end{equation}

For either weight $h=h_E,h_P$, \eqref{eq:break-balance} in the
moving coordinates reads
\[
 \frac d{dt}\int h\eta_{\rm rel}\,dz
 =\int\big[h\mathfrak r+h_t\eta_{\rm rel}
                 +h_z(q_{\rm rel}-V\eta_{\rm rel})\big]\,dz .
\]
The linearized energy derivative is its quadratic part. All the
remaining terms are bounded after integration by
\[
 C\left(\int|e|^3\,dz+d\|\partial_z(b-R_0n)\|_2
              +\||e|^2\|_2\|b_z\|_2\right)\lesssim A d^2
\]
by \eqref{eq:ex-flux-sizes}. Here $h_t,h_z$ and the coefficients
in \eqref{eq:break-balance} at the reference are bounded.

To match the quadratic Taylor term in
\eqref{eq:physical-relative-weights}, pull the form of
Proposition~\ref{prop:physical-exterior} back to $e=(n,v)$
using the variation of $\log\rho$ at $\rho_0$. Thus
\begin{equation}\label{eq:ex-pullback}
 \begin{gathered}
 Z_j(e)=v+j A(D)(n/\rho_0),\qquad
 \langle\mathbb K_H e,e\rangle=E_M(t,Z(e)),\\
 E(e)=\tfrac12 E_M(t,Z(e)),\qquad
 \mathcal L_H(e)=\left.\frac{d}{dt} E(e)\right|_{e_t=L_0e}.
 \end{gathered}
\end{equation}
The factor $1/2$ in \eqref{eq:ex-pullback} is the one in
\eqref{eq:physical-relative-weights}.
Replacing the local quadratic part by the left side of
\eqref{eq:physical-relative-weights} gives $E_{\rm rel}(e)$.
The replacement of $A(D)$ by $c$ in that part leaves an operator
of order $-2$ by \eqref{eq:ex-orders}. Hence
\begin{equation}\label{eq:ex-rel}
 |E_{\rm rel}(e)-E(e)|+
 |E_{\rm rel}(e)'-\mathcal L_H(e)|\lesssim_M A d^2 .
\end{equation}

\subsection{Removing the phase and translation directions}

The energy in \eqref{eq:ex-rel} is defined on the physical
difference. The interior estimate in Section~\ref{sec:center-coercivity}
will measure a representative with translation and phase removed.
We construct that representative here using only the exact reference.

The time and space derivatives of $U_0$ solve the tangent equation.
By \eqref{eq:packet-vars},
\[
 -\Omega^{-1}\partial_t=\partial_\theta,\qquad
 \partial_z+(p/\Omega)\partial_t=a\partial_y
\]
on the prepared profiles. Their $L^2_z$ sizes on the leading
harmonic in \eqref{eq:packet-first} are of orders $a^{1/2}$ and
$a^{3/2}$, respectively. We therefore take the exact columns
\begin{equation}\label{eq:ex-columns}
 P_1=-a^{-1/2}\Omega^{-1}\partial_t U_0,\qquad
 P_2=a^{-3/2}(\partial_z+(p/\Omega)\partial_t)U_0,\qquad
 P'=L_0P .
\end{equation}
Here $P=(P_1,P_2)$ and $\partial_t$ is taken at fixed $z$.
The leading columns are $2\sqrt a\,(1,A(p))^{\mathsf T}$ times
$-f(az)\sin\theta$ and $f'(az)\cos\theta$. If $H$ is a real even
smooth cutoff supported near $\pm p$ and equal to one there, then
scaling and oscillatory integration give
\[
 P^*H^2P=2(1+A(p)^2)
 \operatorname{diag}(\|f\|_2^2,\|f'\|_2^2)+o(1).
\]
The approximation of the time derivatives follows from the equation
and the high Sobolev approximation of the reference.

To find quantities constant along tangent solutions use the
Hamiltonian form $L_0=JK_0^{\rm phys}$ of \eqref{eq:cm-hessian},
$J=-\mathsf S\partial_z$. We need $J^{-1}$ only on the two known
columns. By the conservation laws,
\begin{equation}\label{eq:ex-actions}
 \begin{aligned}
 J^{-1}\partial_z U_0&=-\mathsf S U_0,&
 J^{-1}\partial_t U_0&=\mathsf S(\mathcal F(U_0,\phi_0)-VU_0),\\
 \ell&=(J^{-1}P)^*,& \ell'&=-\ell L_0,\qquad \ell P=0 .
 \end{aligned}
\end{equation}
We subtract the rest flux in the first line. The adjoint equation
follows from \eqref{eq:ex-columns} and symmetry of $K_0^{\rm phys}$.
The self-pairings vanish by skew symmetry. For the mixed pairing,
the right side of the first line for $\partial_tU_0$ is the gradient
of the moving Hamiltonian. In fact the electric part has
\[
 \frac{\delta}{\delta\rho}\int
 \big[\rho\phi-(e^\phi-1)-|\phi_z|^2/2\big]\,dz=\phi
\]
by stationarity in $\phi$. The remaining terms are the ion energy
minus $V\int(\rho-1)u\,dz$, up to a linear rest term. Pairing
the gradient with $\partial_z U_0$ differentiates a translation
invariant integral and gives zero.

On the support of $H$, $J^{-1}$ is bounded and invertible with
bounded inverse. Thus $\ell H^2\ell^*$ is also uniformly invertible.
To prescribe the two actions $\ell e$ and then remove the two
positions, choose
\begin{equation}\label{eq:ex-lift}
 \begin{aligned}
 G&=H^2\ell^*(\ell H^2\ell^*)^{-1},&
 \mu&=(P^*H^2P)^{-1}P^*H^2,\\
 \alpha&=\ell e,& c_*&=\mu(e-G\alpha),\\
 n&=Pc_*+G\alpha,& z&=e-n .
 \end{aligned}
\end{equation}
Here $n$ denotes the subtracted pair, and $z$ the remaining pair
when used as the argument of a form. By \eqref{eq:ex-actions},
\[
 \ell G=\mu P=I,\qquad \ell z=\mu z=0,\qquad
 |\alpha|+|c_*|+\|n\|_{H^2}+\|z\|_2\lesssim a^{-k}d(t)
\]
for a fixed $k$. The same type of polynomial bound holds for the
known rows, columns and their first time derivatives by
\eqref{eq:ex-columns}--\eqref{eq:ex-lift}.

For any prescribed $Q$, increasing $M$ gives
\begin{equation}
 \|\mathbb K_H P\|_{H^1}+\|\mathbb K_H G\|_{H^1}
 +\|\mathbb K_H(L_0G-G')\|_2
 +\|G_{\rm out}(P)\|_2+\|G_{\rm out}(G)\|_2\le C_{M,Q}a^Q .
 \label{eq:outer-columns}
\end{equation}
Indeed, truncate the prepared harmonics and the operators to a
degree $J>Q+k+4$. The columns $P$ have finitely many centers through
this degree, and $G,G'$ have compact frequency support. Applying
$L_0$ to $G$ adds only finitely many shifts by \eqref{eq:ex-orders}.
Every retained path in $\mathbb K_H$ or $G_{\rm out}$ requires an
exterior input. In the notation of \eqref{eq:ex-symbol},
\[
 |k_o-k_i|\le C_J(p+1),\qquad
 M/2>\max|k_{\rm center}|+2C_J(p+1)
\]
separates these paths from the known inputs after truncating slow
tails. Fixed derivatives cost fixed moments. The discarded terms
from \eqref{eq:ex-moments} remain $O(a^Q)$ after the factors
$a^{-3/2}$ and $w_*$. This proves \eqref{eq:outer-columns} in
unweighted norms, also for the exponentially small reference error.
Together with \eqref{eq:annular-observer} it permits replacing the
observation of $z$ by that of $e$ up to $O(a^Qd)$, after increasing
the initial accuracy.

\emph{The derivative after subtraction.}
Equations \eqref{eq:nonlin-flux}, \eqref{eq:ex-actions} and
\eqref{eq:ex-lift} give
\begin{equation}\label{eq:ex-proj}
 \begin{aligned}
 \alpha'&=\ell S_e,\qquad
 F^\circ=S_e+(L_0G-G')\alpha-G\alpha',\\
 z_t&=L_0z+F^\circ-Pc_*',\\
 c_*'&=(\mu'+\mu L_0)z+\mu F^\circ .
 \end{aligned}
\end{equation}
The last identity follows by differentiating $\mu z=0$.
Derivatives in $S_e$ fall on smooth tests by \eqref{eq:ex-flux-sizes},
so $|c_*'|+|\alpha'|\lesssim a^{-k}(d+Ad)$ for a fixed larger $k$.

We retain the nonlinear correction of \eqref{eq:ex-rel} on $e$ and
use the quadratic energy on $z$. This gives
\begin{equation}\label{eq:ex-polarized}
 \begin{aligned}
 \mathcal E_\perp&=E(z)+E_{\rm rel}(e)-E(e),\\
 \mathcal E_\perp'-\mathcal L_H(z)
 &=E_{\rm rel}(e)'-\mathcal L_H(e)-\langle\mathbb K_H n,S_e\rangle\\
 &\quad+\langle\mathbb K_H z,(L_0G-G')\alpha-G\alpha'-Pc_*'\rangle .
 \end{aligned}
\end{equation}
By \eqref{eq:ex-proj} and \eqref{eq:outer-columns} the last line
is $O_{M,Q}(a^Qd^2)$, increasing the accuracy to pay for $a^{-k}$.
The other pairing is bounded by
$\|\partial_z(\mathbb K_H n)\|_2\|\mathcal N(e)\|_2
\lesssim_M a^{-k}Ad^2$.
Thus \eqref{eq:ex-rel} and \eqref{eq:ex-polarized} prove
\begin{equation}\label{eq:nonlin-ext-proj}
 |\mathcal E_\perp'-\mathcal L_H(z)|
 \le C_M a^{-k} A d^2+C_{M,Q}a^Qd^2,\qquad
 |\mathcal E_\perp-E(z)|\lesssim_M A d^2 .
\end{equation}
Multiplying by $w_*^2=a^{-2}$ costs two fixed powers, independent
of the compression parameter $B$.

\subsection{The estimate sufficient for breakdown}

We finish the reduction to a weighted $L^2$ estimate.
Let $D_0=d(0)$ and $Y=\sup_{0\le t\le T'}\Lambda(t)d(t)$, with
$\Lambda$ as in \eqref{eq:ex-rate}. Suppose on every smooth
$[0,T']\subset[0,T]$ with $A\le\eta_0$ we have, for a fixed
$q_0\ge0$ independent of both $B$ and the exponent $Q$ in the
remainder,
\begin{equation}\label{eq:nonlin-boot}
 Y^2\le C_B a^{-q_0}D_0^2+
 C_B a^{-q_0}(1+T)^2\sup_{t\le T'}(A(t)+d(t))\,Y^2 .
\end{equation}
Section~\ref{sec:sc-prefix} proves this bound via
\eqref{eq:physical-prefix-loss}. The extra term there is absorbed
before the nonlinear one, since
\begin{equation}\label{eq:ex-tail}
 Q>q_0+10\quad\Longrightarrow\quad
 a^{Q-q_0}(1+T)^2\lesssim_B a^{Q-q_0-6}\log^2(1/a)=o(1).
\end{equation}

To see how to choose the initial perturbation, suppose provisionally
$Y\le a^{-P}D_0$. From \eqref{eq:break-cost},
\eqref{eq:break-scales} and $\Lambda\ge a^{\beta B}$,
\[
 \sup d\lesssim a^{-P-\beta B} E N^{-1/2}
 \lesssim_{B,D,K} a^{3+(2-\beta)B+3D/2-P}.
\]
By \eqref{eq:break-amplitude}, $\sup A\lesssim(\sup d)^{2/3}$
independently of the desired weighted bound. Comparing these powers
with the factor $a^{-q_0}(1+T)^2$ in \eqref{eq:nonlin-boot}
and imposing \eqref{eq:conditional-seed-budget} leads to
\begin{equation}\label{eq:nonlin-parameters}
 \begin{gathered}
 P>q_0/2+1,\qquad D>\max\{2P+10,L,3\},\\
 \kappa_B=3+(2-\beta)B+\tfrac32D-P,\qquad
 3+2B-(m-\tfrac32)D>\tfrac12,\qquad
 \tfrac23\kappa_B>q_0+6 .
 \end{gathered}
\end{equation}
Here $L$ is the exponent of \eqref{eq:break-tube}. Choose $D$
before $B$, then fix $K$ using \eqref{eq:break-kappa}. Under the
provisional bound and \eqref{eq:nonlin-parameters} the coefficient
of $Y^2$ on the right of \eqref{eq:nonlin-boot} is
\begin{equation}\label{eq:nonlin-absorption}
 O_{B,D,m,K}\big(a^{2\kappa_B/3-q_0-6}\log^2(1/a)\big)=o(1).
\end{equation}
Thus \eqref{eq:nonlin-absorption} gives
\[
 Y\le C_B a^{-q_0/2}D_0\le\tfrac12 a^{-P}D_0,\qquad
 \sup A\lesssim_{B,D,m,K}a^{2\kappa_B/3}<\eta_0/2 .
\]
At $T'=0$ we have $Y=D_0$. Continuity proves
\eqref{eq:conditional-weight} on every such interval once
\eqref{eq:nonlin-boot} is available.
\section{Propagation of the unseeded carrier and Sobolev amplification}
\label{sec:unseeded-propagation}

In the proof of Theorem~\ref{thm:breaking} we first need a smooth
exact reference satisfying \eqref{eq:break-reference} and
\eqref{eq:break-tube}. Section~\ref{sec:pump} supplies the prepared
packet and shows that the contraction persists under a
$W^{2,\infty}$ perturbation of size $O(a^4)$. We prove the first
line of \eqref{eq:cm-goals} by propagating its exponentially small
residual. No perturbation of the initial $R_+$ is made in this step.
The high-frequency construction in Section~\ref{sec:probe-transfer} uses
the resulting exact reference to prove Sobolev growth independently
of the breakdown argument.

\hypersetup{bookmarksdepth=3}
\subsection{The comparison with the prepared carrier}
\label{sec:reference-propagation}

Fix an integer $m\ge5$. The duration $T$ in \eqref{eq:ex-rate} is
longer than the interval in Proposition~\ref{prop:unseeded-block}.
In the notation of \eqref{eq:cm-cut} and \eqref{eq:cm-block-time},
we have
\begin{equation}\label{eq:un-time}
 \begin{aligned}
 R&=a^{-\xi},\quad d=aR,\quad S_0=a^{-\sigma},\quad
 0<\xi<1/9,\quad 0<\sigma<\xi/5,\\
 |I|&\le a^{-2}S_0,\qquad
 \left\lceil a^2T/S_0\right\rceil=O_B(a^{-1+\sigma}\log(1/a)).
 \end{aligned}
\end{equation}
We seek a bound with at most a fixed power of $a^{-1}$ per interval
$I$, uniform over the error at its left endpoint.

In the moving frame let $e=(\rho-\rho_B,u-u_B)$.
The exterior estimate \eqref{eq:ex-high} controls $H^m$.
At frequencies of order $d$, \eqref{eq:cm-norm} also requires
the factor $d^{-1/2}$. To measure both contributions in the same
variables at every restart, choose $w_d$ as in \eqref{eq:cm-weight},
equal to $d^{-1/2}$ on $|k|\le8d$ and one for large $|k|$, and put
\begin{equation}\label{eq:un-norm}
 X(t)=\|e(t)\|_{H^m}+\|w_d(D_z)e(t)\|_2,\quad
 X_0=X(\inf I),\quad X_*=\sup_{t\in I}X(t).
\end{equation}
We first estimate the compact frequencies in this norm. All
constants may depend on $c,m$ and fixed cutoffs.

\subsubsection{The compact frequencies on a short interval}
Apply \eqref{eq:cm-coordinates} to $e$. Denote the free generator by
$A_0=-\mathrm iR_j(D_z)$ on branch $j$ and the two terms of
degrees one and two in the linearized generator by $A_1,A_2$.
In $A_1$ use the polarization $(1,P)$ of
\eqref{eq:packet-first}, putting its order-two correction in $A_2$.
For outputs $|k|\le4M$, choose $M>10(1+p)$ sufficiently large for
\eqref{eq:ex-high}. Insert an even cutoff equal to one on
$|k|\le6M$ and zero on $|k|\ge8M$ on both arguments of the compact
generators. It equals one throughout every path of at most two
fundamental shifts reaching the observation region.

For degrees one and two restrict $k_o-k_i=h p+a\zeta$ smoothly
to $|a\zeta|\le d/100$. This only discards terms with
$|\zeta|\gtrsim R$, hence of size $O_N(a^N)$ for each fixed $N$
by \eqref{eq:cm-schur} and Proposition~\ref{prop:gevrey}.
Terms of higher degree are $O_M(a^3)$ on compact outputs. Indeed,
\[
 \sup_{|k|\le8M}|k|w_d(k)+\sup_k w_d(k)^{-1}\lesssim_M1 .
\]
The derivative in the flux acts on the output, so this bound applies
to the full input. The same estimate for the elliptic part follows
from \eqref{eq:ex-orders} by the Neumann series in the Fourier
$L^1$ algebra with any fixed number of moments.

By \eqref{eq:cm-coordinates} and \eqref{eq:compact-vertex} with
the exact $L_{k_o-k_i}$, an entry with one mean frequency $l$
has an additional small factor,
\begin{equation}\label{eq:un-vertex}
 \frac1{w_d(l)}+|l|w_d(l)\lesssim\sqrt{d+|l|},\qquad
 |A_1|\lesssim_M a\sqrt{d+|l|}.
\end{equation}
We have suppressed the common envelope kernel. The two terms on
the left correspond to a mean input and a mean output.
The bound holds after any fixed number of scaled derivatives
$a\partial_k$ by \eqref{eq:cm-weight}.

For $h=\pm1$, division uses the exact
$\Delta=R_j(k_o)-R_i(k_i)-h\Omega$ of \eqref{eq:cm-homological}.
To locate its small values, first take $a=0$, $k_o-k_i=hp$.
By \eqref{eq:packet-speed}, $F(k)/k$ is strictly decreasing on $k>0$.
Equation \eqref{ls:early-curvature} with $a$ there replaced by $c$
gives $F'(k)=(c^2+L_k^2)/A(k)>0$. Thus
\[
 \max(F(u),F(v))<F(u+v)<F(u)+F(v)\qquad(u,v>0).
\]
By oddness a signed three-frequency relation can vanish only on
an axis. The other frequency must be on the positive branch at
$\pm p$. With $a>0$, a mean frequency $l$ and carrier offset $x$
satisfy $|x-l|\le d/100$. By \eqref{eq:cm-phases}, up to orientation,
\begin{equation}\label{eq:un-gap}
 \Delta=(j_{\rm mean}A(0)-c)l+O(l^2+x^2+a^2),\qquad
 |\Delta|\gtrsim |l|\quad(d\le|l|\ll1).
\end{equation}
Indeed $x^2\lesssim l^2$ there. Outside these neighborhoods the
gap is fixed by compactness.

Retain the two orientations near each axis with the cutoff
$P(l)=\chi(l/d)$ of \eqref{eq:cm-cut}. Denote the resulting
operator by $A_c$. Its carrier offsets satisfy $|x|<2.1d$.
Equations \eqref{eq:un-vertex}--\eqref{eq:un-gap} give
\begin{equation}\label{eq:un-N}
 \begin{aligned}
 N_1&=\mathrm i(A_1-A_c)/\Delta,&
 \|N_1\|_{2\to2}&\lesssim_M a/\sqrt d,\\
 \dot N_1+[N_1,A_0]&=-(A_1-A_c),&
 B_2&=A_2+\tfrac12[N_1,A_1+A_c] .
 \end{aligned}
\end{equation}
The equation holds on the observation region and its enlargement.
To estimate the higher terms combine the derivative of the
exponential with the free commutator before taking norms,
\[
 (\partial_t e^{N_1})e^{-N_1}+e^{N_1}A_0e^{-N_1}-A_0
 =\int_0^1 e^{sN_1}\big(\dot N_1+[N_1,A_0]\big)e^{-sN_1}\,ds .
\]
Thus the quadratic term is as in \eqref{eq:cm-commutator}, and
the remaining terms have norm bounded by
\[
 C_M\big(a\|N_1\|^2+a^2\|N_1\|+a^3\big)\lesssim_M a^3/d .
\]
A derivative in a product with the untruncated flux is on a compact
output or an intermediate compact argument. A change of the outer
cutoffs cannot reach the observation region in two shifts.

\emph{The paths at degree two.}
On a common mean argument the divided and undivided entries of
\eqref{eq:un-N} have product bounded by
\begin{equation}\label{eq:un-pair}
 \frac{C_M a}{\sqrt{d+|l|}}\ C_M a\sqrt{d+|l|}\lesssim_M a^2 .
\end{equation}
For two mean endpoints the total angular shift is zero, so
$|l_o-l_i|\le d/50$ and the same estimate applies. If only the
divided entry touches the mean, the bound is
$C_Ma^2/\sqrt{d+|l|}$. The remaining endpoint must be near
$\pm2p$. By \eqref{eq:cm-gap}, the total divisor for this pair
is bounded away from zero. Remove both orientations by another
division. For these entries of $B_2$ in \eqref{eq:un-N} put
\[
 (N_2)_{ji}=\mathrm i(B_2)_{ji}/\Delta,\qquad
 \Delta=R_j(k_o)-R_i(k_i)-h\Omega,\quad h=\pm2,
\]
with smooth fixed cutoffs equal to one near these centers.
On the transition the mean frequency is separated from zero or a
slow Fourier shift lies in a discarded tail. Hence
\[
 \|N_2\|\lesssim_M a^2/\sqrt d,\qquad
 \|[N_2,A_1]\|\lesssim_M a^3/\sqrt d\lesssim_M a^3/d .
\]
On the divided support, for either external frequency $k$,
\[
 \big|a\partial_k(\Delta^{-1})\big|
 \lesssim_M \frac{a}{d+|l|}\,|\Delta^{-1}| .
\]
Consequently \eqref{eq:un-pair} holds after up to two derivatives
in each external slow frequency, as required by the weighted
Schur estimate \eqref{eq:cm-schur}.

For the branch variable $g$ of \eqref{eq:cm-coordinates} put
$G=e^{N_2}e^{N_1}g$ and denote the remaining compact term
of degree two by $B$. With the
cutoff on the output understood, the equation is
\begin{equation}\label{eq:ref-physical-reduction}
 \begin{aligned}
 (\partial_t-A_0)G&=A_c G+BG+\mathcal R+\mathcal S,\\
 \|q_a^{-1}Bq_a^{-1}\|_{2\to2}&\lesssim_M a^2,\qquad
 \|\mathcal R\|_2\lesssim_M a^3 X/d .
 \end{aligned}
\end{equation}
For small $X$, the nonlinear flux has norm $O_m(X^2)$ by
\eqref{eq:nonlin-flux}, also with the prepared background and
the residual treated separately. The source $\mathcal S$ includes
this flux after the compact output derivative and the error
\eqref{eq:packet-exp}. Allowing a fixed polynomial loss gives
\begin{equation}\label{eq:un-source}
 \int_I\|\mathcal S\|_2\,dt\le
 \mathcal S_I:=Ca^{-q}\int_I(e^{-b/a}+X^2)\,dt,\qquad
 \int_I\|\mathcal R\|_2\,dt\lesssim_M S_0 X_*/R .
\end{equation}
The bounds are uniform on subintervals, including those starting
with nonzero data.

\subsubsection{The boundaries of the shrinking bands}

At $0$ on both branches and at $\pm p$ on the positive branch
choose $\chi_c$ equal to one within $4d$ and zero beyond $6d$,
with a common offset profile. It is one at both ends
of $A_c$. To measure the terms entering $\chi_c G$ across its
boundary, let $G_T$ be a transverse observation of $G$ equal to
$G$ on the required part of $(1-\chi_c)G$ and on the exterior
transition. Use a smooth multiplier vanishing at distances below
$2.2d$ and equal to one above $3.8d$ within the input region.
This leaves a gap from the support of $A_c$. The localized forcing
$BG$ in \eqref{eq:ref-physical-reduction} is estimated on the entire
input.

Near $\pm p$ the relative group velocity vanishes simply by
\eqref{eq:packet-curvature}. Its zeros move by $O(a^2)$.
On each signed dyadic interval at distance $h\gtrsim d$ from
a zero $k_*$,
\[
 k=k_*+h\eta,\qquad
 \left|\partial_\eta
 \frac{R_+(k_*+h\eta)-R_+(k_*)}{h^2}\right|\sim1 .
\]
The proof of \eqref{eq:cm-pole} gives a kernel bound $O(h^{-1})$.
Summing in $h$ and using $\|q_a\|_2^2\lesssim a^{-1}$ gives the
retarded bound $C/(ad)$. Time Plancherel on the monotone pieces
gives the free and dual bounds $C/\sqrt{ad}$ since
$|R_j'|\gtrsim d$ and the multiplicity is bounded. Away from
these centers use Lemma~\ref{lem:compact-slope}, including its
cutout at the origin.

Put $\mathcal E=\mathcal S_I+C S_0X_*/R$. By
\eqref{eq:ref-physical-reduction}--\eqref{eq:un-source}, the
localized source has $L^2_{t,z}$ norm at most $Ca^2\sqrt{|I|}\,X_*$
after multiplication by $q_a^{-1}$. For $BG$ use the retarded
bound in the first line below and the dual homogeneous bound up to
each intermediate time in the second. The other sources use the
homogeneous bound and Minkowski's inequality. This gives
\begin{equation}\label{eq:un-transverse}
 \begin{aligned}
 \|q_aG_T\|_{L^2(I\times\mathbb R)}
 &\lesssim (ad)^{-1/2}(X_0+\mathcal E)
                      +(a/d)\sqrt{|I|}\,X_*,\\
 \sup_I\|G_T\|_2&\lesssim X_0+\mathcal E+\sqrt{S_0/R}\,X_* .
 \end{aligned}
\end{equation}
The smooth complementary cutoff acts boundedly after conjugation
by $q_a$, by \eqref{eq:cm-weighted-bernstein}. Using the first
line of \eqref{eq:un-transverse} for the return into the critical
region gives
\begin{equation}\label{eq:un-return}
 \begin{aligned}
 \int_I\|\chi_c B(1-\chi_c)G\|_2\,dt
 &\lesssim a^2\sqrt{|I|}\,\|q_aG_T\|_{L^2(I\times\mathbb R)}\\
 &\lesssim\sqrt{S_0/R}(X_0+\mathcal E)+(S_0/R)X_* .
 \end{aligned}
\end{equation}

It remains to estimate the part with two critical endpoints.
We list the contributions to $B$ in \eqref{eq:ref-physical-reduction}
after division by $a^2$. We refer to a frequency near $\pm p$ on
the positive branch as a carrier frequency.
\begin{equation}\label{eq:un-endpoints}
 \begin{array}{ll}
 \text{carrier to carrier}&
   \text{direct term and returns through }0,\ \pm 2p,\\
 \text{mean to mean}& O(d),\\
 \text{carrier to mean or mean to carrier}&
     O(\sqrt{aR})\quad\text{at the fundamental}.
 \end{array}
\end{equation}
The first line is \eqref{eq:cm-commutator} and
\eqref{eq:cm-reduced}, including the direct shift $\pm2p$.
For the second, the direct flux contains the output frequency.
The return through the positive branch is estimated in
Lemma~\ref{lem:shortblock-return}. Through the negative branch
at $\pm p$ the gap is fixed, and the two factors in
\eqref{eq:un-vertex} give $\sqrt d\,\sqrt d=d$. For the last line,
two fundamental shifts have even sum. Only the direct order-two
fundamental contributes, with the bound of \eqref{eq:cm-mixed-cost}.

At two endpoints of the same type write the cutoff as a function
of the slow offset $\eta$ from the center. Then
\[
 |\chi_c(\eta_o)-\chi_c(\eta_i)|
 \lesssim R^{-1}|\eta_o-\eta_i|
 \le R^{-1}(|\zeta_1|+|\zeta_2|).
\]
Equations \eqref{eq:un-pair} and \eqref{eq:cm-schur} give an
$O(R^{-1})$ error in commuting this cutoff, or an outer taper,
through the return, including $f^2$ and $fP_R^2f$.
The first-order pair is inside the plateau and the free Taylor
expansion is needed only on $\operatorname{supp}\chi_c$.
Thus \eqref{eq:un-endpoints} permits us to apply
\eqref{eq:compact-frozen} to the extracted variable with error
\eqref{eq:cm-generator-error} per unit slow time.

To return to physical units, use \eqref{eq:cm-norm} and
\eqref{eq:cm-block-norm}. On the extracted mean bands,
\[
 a w_d(aD_y)\sim\sqrt{a/R},\qquad W=M-D^{-1}B^*U,\qquad
 \|\chi_cG\|_2\sim\sqrt a\,\mathcal N(U,W).
\]
Here $B,D$ in the change of mean are the frozen operators of
\eqref{eq:cm-elim}. The map and its inverse are bounded in
$\mathcal N$. The factor $\sqrt a$ cancels in \eqref{eq:cm-block}
for both the data and the integrated source.

Let $G_{\rm low}$ denote the measured compact part of $G$, including
the transition to $\chi_M$. Combining \eqref{eq:un-source},
\eqref{eq:un-transverse}, \eqref{eq:un-return} and
\eqref{eq:cm-block}, we obtain
\begin{equation}\label{eq:ref-block-compact}
 \begin{aligned}
 P_*&=\sqrt R(1+S_0)^{3/2},\\
 \sup_I\|G_{\rm low}\|_2
 &\lesssim P_*(1+\sqrt{S_0/R})(X_0+\mathcal S_I)\\
 &\quad + C P_* S_0(R^{-1}+aR^3+\sqrt a\,R^{3/2})X_*\\
 &\le C'P_*(X_0+\mathcal S_I)+o(1)X_* .
 \end{aligned}
\end{equation}
Here the direct transverse contribution
$\sqrt{S_0/R}\,X_*$ is also bounded by $P_*S_0X_*/R$.
The last line follows from \eqref{eq:un-time} and the calculation
following \eqref{eq:cm-generator-error}.

\subsubsection{The exact solution with the prepared initial data}

\begin{theorem}[Exact carrier on the logarithmic interval]\label{thm:exact-reference}
Fix $c,B>0$ and a finite Sobolev order $m\ge5$. Choose the compressive detuning in
\eqref{eq:packet-rate}. For all sufficiently small $a$, the solution
of \eqref{eq:ep} with initial data $(\rho_B,u_B)(0)$ is smooth on
$[0,T]$ and, for some $b'>0$,
\begin{equation}\label{eq:un-exact}
 \sup_{0\le t\le T}\|(\rho_0-\rho_B,u_0-u_B)(t)\|_{H^m}
 \le e^{-b'/a},\qquad T=B\lambda^{-1}\log(1/a).
\end{equation}
In particular \eqref{eq:break-reference} and \eqref{eq:break-tube}
hold with constants independent of the perturbation. The exponent
$L$ is independent of $B$, and one may take $L=0$ by
\eqref{eq:packet-label}.
\end{theorem}
\begin{proof}
It suffices to prove \eqref{eq:un-exact} for integer $m$, by
$H^{\lceil m\rceil}\hookrightarrow H^m$. On a smooth interval
where $X$ in \eqref{eq:un-norm} is small, put
$h=\log\rho_0-\log\rho_B$, $v=u_0-u_B$, $Z_j=v+jA(D_z)h$.
The changes in \eqref{eq:un-N} and the second division are
bounded with bounded inverses. Their deviations from the identity
are $o(1)$ in the compact norm. The two cutoffs overlap, and
\[
 \rho_0-\rho_B=\rho_B h+O_{H^m}(X^2),\qquad
 X\sim\|G_{\rm low}\|_2+\|\chi_M Z\|_{H^m}.
\]
Indeed the compact change acts on the weighted physical difference,
and on the exterior the error in replacing $h$ by $\rho_0-\rho_B$
is $O((a+X)X)$ in $H^m$.

Subtracting the log equations gives the tangent system
\eqref{eq:ex-row} at the preparation, with the additional terms
\[
 -v\partial_z Z_j+G_j,\qquad
 \|G_j\|_{H^m}\lesssim_m X^2+e^{-b/a}.
\]
Here $\|[A(D_z),v]h_z\|_{H^m}\lesssim_m X^2$ since $A-c$ gains two
derivatives. For the force use the preceding expansion of the
density and the elliptic inverse in \eqref{eq:ex-tangent}. Terms
from the mass residual have bounded coefficients.
By Corollary~\ref{cor:exterior-sobolev} and \eqref{eq:ex-unknown},
\begin{equation}\label{eq:un-high}
 \begin{aligned}
 |E_{M,m}'|&\lesssim a^3X^2+X(X^2+e^{-b/a}),\\
 \sup_I\|\chi_M Z\|_{H^m}^2
 &\lesssim X_0^2+(a+aS_0)X_*^2+X_*\mathcal S_I .
 \end{aligned}
\end{equation}
In the second line we used $a^3|I|\le aS_0$ and both endpoint
errors in \eqref{eq:ex-high}.

Apply Young's inequality in \eqref{eq:un-high} and absorb its
small terms together with the last term of
\eqref{eq:ref-block-compact}. On the bootstrap $X\le e^{-b/(2a)}$,
\begin{equation}\label{eq:un-restart}
 \begin{aligned}
 X_*&\le CP_*(X_0+\mathcal S_I),\\
 \mathcal S_I&\le Ca^{-q}|I|(e^{-b/a}+e^{-b/(2a)}X_*),\\
 X_*&\le 2CP_*(X_0+Ca^{-q}|I|e^{-b/a}).
 \end{aligned}
\end{equation}
This includes every partial last interval. Since $X(0)=0$, the
number of iterations in \eqref{eq:un-time} and
$\log(2CP_*)=O(\log(1/a))$ give
\[
 \sup_{0\le s\le t}X(s)\le
 \exp\{-b/a+O_B(a^{-1+\sigma}\log^2(1/a))\}\le e^{-3b/(4a)}
\]
for every $t\le T$ in the bootstrap interval. Continuation in the positive
density neighborhood and persistence of smoothness extend
\eqref{eq:un-restart} to $T$, proving \eqref{eq:un-exact}.

Finally $H^m\hookrightarrow W^{2,\infty}$, so \eqref{eq:un-exact}
implies \eqref{eq:packet-close}. Proposition~\ref{prop:gevrey},
\eqref{eq:pump-jac} and \eqref{eq:packet-label} give the two
asserted bounds. The reference is chosen before the seed.
\end{proof}

\subsection{A high-frequency probe on an exact contracting reference}
\label{sec:probe-transfer}

The same contraction gives a separate proof of fixed-size Sobolev
growth. The change of variables $x=X(t,\alpha)$ contributes one
power of $J$, transport of the amplitude contributes $J^{-2}$ to
its square, and differentiation of the phase contributes
$J^{-2s}$. We compute the resulting factor $J^{-2s-1}$ on a fixed
smooth solution. In this subsection $N$ tends to infinity with
that solution and $T$ held fixed.
\begin{proposition}[Sobolev amplification on a fixed flow]\label{prop:probe-transfer}
Let $(\rho_0,u_0)$ be an exact smooth solution of \eqref{eq:ep} on $[0,T]$ with the stated far field, positive density bounded away from zero, and bounded perturbation Sobolev norms in every fixed order used below. Write $X(t,\alpha)$ for its plus ray, $J=X_\alpha$ and $m=\sqrt{\rho_0}$. Fix real $s>5/2$ and a real smooth compactly supported $b(\alpha)$. For every sufficiently large integer $N$ the initial Riemann perturbation
\[
 w_+(0,x)=N^{-s}b(x)\cos(Nx),\qquad w_-(0,x)=0
\]
launches a smooth exact solution on $[0,T]$. For each $t$ in this interval its velocity satisfies
\begin{equation}\label{eq:probe-limit}
 \lim_{N\to\infty}\|u_N(t)-u_0(t)\|_{H^s}^2
 =\frac18\int_\mathbb R |b(\alpha)|^2
 \frac{\rho_0(0,\alpha)}{\rho_0(t,X(t,\alpha))}\,
 J(t,\alpha)^{-2s-1}\,d\alpha .
\end{equation}
The velocity difference tends weakly to zero in $H^s$, and
\[
 \lim_{N\to\infty}\|(\rho_N-\rho_0,u_N-u_0)(0)\|_s^2
 =\tfrac18\int |b(\alpha)|^2
         \big(1+\rho_0(0,\alpha)^2/c^2\big)\,d\alpha .
\]
\end{proposition}
\begin{proof}
Use $D_{0,\pm},R_{0,\pm}$ from \eqref{eq:break-invariants}.
The label of the plus ray through $(t,x)$ has precisely the
required transported phase,
\begin{equation}\label{eq:un-phase}
 \theta(t,X(t,\alpha))=\alpha,\qquad
 D_{0,+}\theta=0,\quad \theta_x(t,X)=J^{-1},\quad
 D_{0,-}\theta=-2c\theta_x .
\end{equation}
All constants below may depend on the reference, $b$ and $T$.
On the transported support $J$ is bounded above and below by
positive constants.

The minus equation has a source of order $N^{-s}$ from the plus
wave. Since $D_{0,-}\theta$ stays away from zero, differentiating
a sine in that equation gains a factor $N$. Thus we seek
\[
 W_+=N^{-s}A\cos(N\theta),\qquad W_-=N^{-s-1}B\sin(N\theta).
\]
With the density and velocity
recovered by \eqref{eq:break-difference} and $\phi_{\rm app}$ their
exact elliptic potential, the residual is
\[
 \mathcal R_\pm=D_{0,\pm}W_\pm
 +\tfrac12(W_++W_-)\partial_x(R_{0,\pm}+W_\pm)
 +\partial_x(\phi_{\rm app}-\phi_0).
\]
By \eqref{eq:un-phase}, cancellation of the
$N^{-s}\cos(N\theta)$ terms in the first two summands requires
\[
 D_{0,+}A+\tfrac12R_{0,+,x}A=0,\qquad
 -2c\theta_x B+\tfrac12R_{0,-,x}A=0.
\]
Since $D_{0,+}\log m=-R_{0,-,x}/2$ and
$\partial_t\log J=u_{0,x}(t,X)$, we obtain
\begin{equation}\label{eq:un-probe}
 A(t,X)=\frac{b(\alpha)m(0,\alpha)}{m(t,X)J(t,\alpha)},
 \qquad B=\frac{R_{0,-,x}A}{4c\theta_x}.
\end{equation}

For any smooth amplitude $b_1$ supported there, use
\[
 b_1e^{\mathrm iN\theta}
 =\frac1{\mathrm iN}
 \left[\partial_x\left(\frac{b_1}{\theta_x}e^{\mathrm iN\theta}\right)
 -\partial_x\left(\frac{b_1}{\theta_x}\right)e^{\mathrm iN\theta}\right].
\]
The right side is $O_{H^{-1}}(N^{-1})$. The divided difference
of $e^\phi$ is uniformly positive since the densities are uniformly
bounded above and below. Testing the elliptic difference equation
by $\phi_{\rm app}-\phi_0$ yields
\begin{equation}\label{eq:un-defect}
 \begin{aligned}
 \rho_{\rm app}-\rho_0
 &=\rho_0(W_+-W_-)/(2c)+O_{L^2}(N^{-2s}),\\
 \|\phi_{\rm app}-\phi_0\|_{H^1}
 &\lesssim\|\rho_{\rm app}-\rho_0\|_{H^{-1}}\lesssim N^{-s-1},\\
 \|\mathcal R_\pm\|_2&\lesssim N^{-s-1}+N^{1-2s}.
 \end{aligned}
\end{equation}
The last term comes from $W_\pm$ transported by the perturbation.

\emph{Comparison with the exact solution.}
The exact difference $w$ satisfies
\[
 (\partial_t+(u_N\pm c)\partial_x)w_\pm
 =-\tfrac12(w_++w_-)R_{0,\pm,x}-\partial_x(\phi_N-\phi_0).
\]
While $\|w\|_{H^2}\le1$, the densities and their reciprocals
are bounded, as are the first derivatives of the states. The
elliptic difference with an $H^1$ source gives
$\|\phi_N-\phi_0\|_{H^3}\lesssim\|w\|_{H^2}$, since the divided
exponential and its first derivative are bounded. Thus
\begin{equation}\label{eq:un-probe-low}
 \frac d{dt}\|w\|_{H^2}\le C\|w\|_{H^2},\qquad
 \sup_{[0,T]}\|w\|_{H^2}\le C_T N^{2-s}=o(1).
\end{equation}
This closes the bootstrap and ensures smooth continuation to $T$.
For each integer $m_1>s$, the tame transport estimate with
\eqref{eq:un-probe-low} gives
\[
 \sup_{[0,T]}(\|w\|_{H^{m_1}}+\|W\|_{H^{m_1}})\lesssim N^{m_1-s}.
\]
Indeed $(1-\partial_x^2)\phi=(\rho-1)-(e^\phi-1-\phi)$ and tame
composition bound the force linearly in the high state norm by
induction in steps of two. For $W$ use \eqref{eq:un-probe} directly.

The $L^2$ energy estimate for $w-W$ uses $u_N\pm c$ as transport
speeds, the bounded gradients $\partial_x(R_{0,\pm}+W_\pm)$,
and elliptic coercivity. The initial discrepancy is the omitted
minus corrector. By \eqref{eq:un-defect},
\begin{equation}\label{eq:un-interpolation}
 \begin{aligned}
 \sup_{[0,T]}\|w-W\|_2
 &\lesssim N^{-s-1}+\int_0^T\|\mathcal R\|_2\,dt\lesssim N^{-s-1},\\
 \|w-W\|_{H^s}
 &\lesssim (N^{-s-1})^{1-s/m_1}(N^{m_1-s})^{s/m_1}
 =N^{-1+s/m_1}=o(1).
 \end{aligned}
\end{equation}

\emph{The fractional Sobolev norm.}
For $f_N=b_1e^{\mathrm iN\theta}$ with $b_1$ real, Plancherel gives
\[
 \begin{aligned}
 \int e^{\mathrm ihk/N}|\widehat f_N(k)|^2\,d\mu(k)
 &=\int f_N(x+h/N)\overline{f_N(x)}\,dx\\
 &\longrightarrow\int b_1^2e^{\mathrm ih\theta_x}\,dx .
 \end{aligned}
\]
For opposite phases the same integral tends to zero by integration
by parts, since $\theta_x>0$ on the support. The bound
$N^{-m_1}\|f_N\|_{H^{m_1}}\lesssim1$ makes the $2s$ moments
uniformly integrable. Hence
\begin{equation}\label{eq:un-moment}
 \lim_{N\to\infty}N^{-2s}\|b_1\cos(N\theta)\|_{H^s}^2
 =\tfrac12\int b_1^2|\theta_x|^{2s}\,dx .
\end{equation}
By \eqref{eq:un-interpolation}, $u_N-u_0=W_+/2+o_{H^s}(1)$.
Equations \eqref{eq:un-moment}, \eqref{eq:un-probe} and
\eqref{eq:un-phase} now give \eqref{eq:probe-limit} since
\[
 A^2\theta_x^{2s}\,dx
 =b^2\frac{\rho_0(0,\alpha)}{\rho_0(t,X)}J^{-2s-1}\,d\alpha .
\]
Boundedness in $H^s$ and convergence to zero in $L^2$ give weak
convergence in $H^s$. At $t=0$,
\[
 \left\|\rho_N-\rho_0-\frac{\rho_0}{2c}w_+\right\|_{H^s}
 \lesssim\|w_+\|_\infty\|w_+\|_{H^s}=o(1).
\]
Apply \eqref{eq:un-moment} to the two launch amplitudes.
\end{proof}

\begin{corollary}[Fixed-size passage from the reference alone]\label{cor:probe-growth}
For each fixed $c>0$, each real $s>5/2$, and each sufficiently small $\delta>0$ there are smooth data of norm at most $\delta$ in $H^s\times H^s$ that reach norm at least one by time $C_{c,s}\delta^{-6}\log(1/\delta)$ while still classical.
\end{corollary}
\begin{proof}
Choose $B(s+1/2)>1/2$ and take the reference of
Theorem~\ref{thm:exact-reference}. On the label interval in
\eqref{eq:break-tube}, $J(T,\alpha)\le C_B j$, $j=a^B$.
To cancel this factor in \eqref{eq:probe-limit}, take a real
smooth bump $b_0$ of unit $L^2$ norm supported in that interval and set
\[
 b=K_Bj^{s+1/2}b_0,\qquad
 \|b\|_2=K_Ba^{B(s+1/2)}=o(\sqrt a).
\]
By \eqref{eq:break-reference} the density ratio is bounded below.
Proposition~\ref{prop:probe-transfer} and weak convergence give
\[
 \lim_{N\to\infty}\|u_N(T)\|_{H^s}^2
 =\|u_0(T)\|_{H^s}^2+\lim_{N\to\infty}\|u_N(T)-u_0(T)\|_{H^s}^2
 \ge c_B K_B^2 .
\]
Choose $c_B K_B^2>4$. The limiting launch cost is $O(\sqrt a)$
including the reference. Fix $a$ a sufficiently small multiple
of $\delta^2$ and then take $N$ large enough for both inequalities
and continuation to $T$. Equation \eqref{eq:break-time} gives the
time bound. This argument uses only the unperturbed reference.
\end{proof}
\section{The constrained comparison on fixed carrier bands}\label{sec:constrained-comparison}

It remains to prove \eqref{eq:conditional-weight} for the
perturbation \eqref{eq:break-seed}. This is the third hypothesis
of Theorem~\ref{thm:conditional} and the last estimate needed for
Theorem~\ref{thm:breaking}. We work on an arbitrary interval
$[0,T']\subset[0,T]$ of smooth existence with $A\le\eta_0$.
To distinguish the norm $d(t)$ in \eqref{eq:break-norms} from
the frequency width $d=aR$, write
\begin{equation}\label{eq:sc-goal}
 \begin{aligned}
 D(t)&=\|e(t)\|_2,\qquad D_0=D(0),\qquad A(t)=\|e(t)\|_\infty,\\
 Y&=\sup_{t\le T'}\Lambda(t)D(t),\qquad
 s_*=\sup_{t\le T'}(A(t)+D(t)),\qquad \Lambda(t)=r(t)^\beta .
 \end{aligned}
\end{equation}
We seek \eqref{eq:nonlin-boot} with $q_0$ independent of $B$.
Indeed $D_0\sim EN^{-1/2}$ by \eqref{eq:break-cost}. The
iteration in \eqref{eq:un-restart} allowed a loss $\exp(o(1/a))$
against an exponentially small residual. Here the initial error
is only algebraically small.

The exact reference has two tangent solutions and two conserved
linear functionals, given by \eqref{eq:ex-columns} and
\eqref{eq:ex-actions}. We first separate the carrier and means
while preserving the Poisson operator. We then estimate the energy
on the subspace where both functionals vanish, modulo the two
tangent solutions. Finally we transfer that estimate to the
physical difference $e$ and recover the subtracted terms in
\eqref{eq:ex-lift}. The last step gives
\eqref{eq:physical-prefix-loss} without differentiating $e$ in
any of the error bounds.

\subsection{Canonical separation on centered frequency intervals}
\label{sec:extraction-progress}

The denominators in \eqref{eq:cm-divisor} can be small for
interactions of a mean and a carrier. We leave these frequencies
together and separate all the other angular centers at once.
Take a finite array $i=(m,\sigma)$, $|m|\le M$, $M\ge3$.
If $\eta$ is dual to $y$, the physical offset from $mp$ is $x=a\eta$.
To keep the gaps uniform on the whole slow Fourier line, extend
this offset by an odd smooth function $s_\gamma$ equal to $x$ for
$|x|\le2\gamma$, bounded by $3\gamma$ and vanishing only at zero.
Removing the angular time factor gives
\begin{equation}\label{eq:sc-array}
 \begin{gathered}
 k_i=mp+s_\gamma(x),\qquad
 \varphi_i=R_\sigma(k_i)-m\Omega,\qquad
 J_i=-\mathrm i\sigma k_iw_d(k_i)^2,\\
 (K_0)_i=(A(k_i)-\sigma V)w_d(k_i)^{-2}
             -\frac{m\Omega}{\sigma k_i w_d(k_i)^2},\qquad
 (A_0)_i=J_i(K_0)_i=-\mathrm i\varphi_i .
 \end{gathered}
\end{equation}
The last fraction is identically zero for $m=0$. As in
\eqref{eq:cm-coordinates}, take $w_d$ smooth, even, equal to
$|k|^{-1/2}$ on the critical hard intervals and uniformly positive
and bounded on the other fixed nonzero intervals. Near zero use
$w_d\sim(d^2+k^2)^{-1/4}$ with the corresponding derivative bounds.

At $x=a=0$,
\[
 \varphi_i=mp[\sigma A(mp)-A(p)]=0
 \quad\Longleftrightarrow\quad m=0\ \text{or}\ (m,\sigma)=(\pm1,+).
\]
Accordingly let $P$ project onto these four slots and $Z=I-P$ on
the direct sum of slow $L^2$ spaces. For some $g>0$, first fixing
$M$ and then taking $\gamma,a$ small, we have
\begin{equation}\label{eq:sc-gap}
 \sup_{P}|\varphi_i|<g/3,\qquad \inf_{Z}|\varphi_i|>3g .
\end{equation}
These projections are local to the angular calculation. The
physical pair of columns in \eqref{eq:ex-columns} will be denoted
by $P_e$ when the two constructions are compared.

\begin{proposition}[Separation of the fixed gaps]\label{prop:center-separation}
Suppose $K=K_0+H=K^*$ is bounded and stationary on the array
\eqref{eq:sc-array}, with $\|H\|\le Ca$. There is an invertible
$S=I+O(a)$ such that
\[
 SJS^*=J,\qquad PS^*KSZ=ZS^*KSP=0,\qquad
 \big\|[(S^{-1}JKS)|_Z]^{-1}\big\|\le C .
\]
For $q(y)=(1+y^2)^{-1}$ we also have
\[
 \|q^{-1}Hq^{-1}\|\le Ca
 \ \Longrightarrow\
 \|q^{-1}(S-I)q^{-1}\|+\|q^{-1}(S^{-1}-I)q^{-1}\|\lesssim a .
\]
In this case the inverse on $Z$ and its adjoint are uniformly
bounded with either one-sided weight $q^{\pm1}$. The result holds
with any fixed number of moments under the corresponding hypothesis.
\end{proposition}

\begin{proof}
In \eqref{eq:sc-array} each derivative of the soft weight in
$\eta$ costs $O(a/d)$ relative to its size. Thus $J,K_0$ and, by
\eqref{eq:sc-gap}, $G_z=(z-A_0)^{-1}$ for $|z|=g$ have bounded
slow derivatives of every fixed order. Two such derivatives give
boundedness on $q^{-1}$-weighted $L^2$ by Fourier differentiation
and on its dual by adjunction.

To deform $P$ with the same separation set $A=JK$ and use
\begin{equation}\label{eq:sc-riesz}
 Q=\frac1{2\pi\mathrm i}\oint_{|z|=g}(z-A)^{-1}\,dz,\qquad
 Q-P=\frac1{2\pi\mathrm i}\oint_{|z|=g}
       \sum_{n\ge1}(G_zJH)^nG_z\,dz .
\end{equation}
Every summand contains $H$. Thus $Q-P=O(a)$, with the two
localization weights if assumed. Since $AJ=-JA^*$,
\[
 (z-A)^{-1}J=J(z+A^*)^{-1},\qquad QJ=JQ^*
\]
by invariance of the enclosed cluster under $z\mapsto-\bar z$.

We want $SP=QS$ and $SJS^*=J$ simultaneously. The map which
carries the two ranges into the corresponding new ranges satisfies
\begin{equation}\label{eq:sc-rotation}
 \begin{aligned}
 W&=QP+(I-Q)(I-P),&W^\flat&=PQ+(I-P)(I-Q),\\
 WW^\flat&=W^\flat W=I-(P-Q)^2=:D,&
 WP&=QW,\qquad WJ=J(W^\flat)^* .
 \end{aligned}
\end{equation}
Here $D$ commutes with $P,Q$ and $DJ=JD^*$. Normalize using
the convergent power series at $I$. By \eqref{eq:sc-rotation},
\begin{equation}\label{eq:sc-S}
 S=WD^{-1/2},\qquad S^{-1}=W^\flat D^{-1/2},\qquad
 SP=QS,\qquad SJS^*=J .
\end{equation}
The series preserves the bounds from \eqref{eq:sc-riesz}. Therefore
\[
 A'=S^{-1}AS=JS^*KS,\qquad
 0=[A',P]=J[S^*KS,P].
\]
The zero set of each $J_i$ has measure zero, so $J$ is injective.
This proves the separation without dividing by the mean frequency.
On $Z$ use \eqref{eq:sc-gap} and the Neumann series for an $O(a)$
perturbation of the free inverse in either one-sided weighted norm.
The same proof applies to any prescribed finite number of moments.
\end{proof}

\emph{Application to the physical Hessian.}
Expand the ion coefficients in \eqref{eq:cm-hessian} and the
inverse $(-\partial_z^2+e^{\phi_B})^{-1}$ about the rest state.
For a truncation of degree $n$, enlarge the array by $n$ on each
side before compression. A term of degree $j$ satisfies
\[
 |m_o-m_i|\le j,\qquad
 \eta_o-\eta_i=\sum_\nu\zeta_\nu,\qquad
 \text{endpoint column}=\frac{r_\sigma(k)}{\sqrt{2A(k)}\,w_d(k)} .
\]
All paths leaving and returning to the array through degree $n$
are retained. The intermediate multipliers in \eqref{eq:sc-array}
are separated by convolutions with transforms of the slow profiles.
Reversing the paths proves self-adjointness. Only $w_d^{-1}$
occurs in the endpoint columns, so \eqref{eq:cm-schur} with two
derivatives at each end gives $\|q^{-1}Hq^{-1}\|\lesssim a$.
For both endpoints in a smaller fixed interval,
\[
 \text{an intermediate saturation changes the multiplier}
 \quad\Longrightarrow\quad
 \max_\nu|\zeta_\nu|\gtrsim_{n,\gamma}a^{-1}.
\]
Such terms are $O_N(a^N)$ for every fixed $N$ by
Proposition~\ref{prop:gevrey}. The commutator at an arbitrary
input cutoff is treated separately in Section~\ref{sec:sc-transfer}.

The first effect of this separation on a carrier returning through
$Z$ is quadratic. We keep both endpoint denominators in order to
preserve the adjoint relation.

\begin{lemma}[Quadratic fixed-gap return]\label{lem:fixedgap-kernel}
In Proposition~\ref{prop:center-separation} write
$H=a H_1+a^2 H_2+O(a^3)$, with localized operator remainders in
the physical canonical coordinates. For two hard critical slots
$o,i$, let $z$ range over $Z$, integrating its intermediate
frequency in each kernel product. The degree-two induced Hessian
kernel of $S^*KS$, apart from the original $H_2$, is
\begin{equation}\label{eq:fixedgap-kernel}
 -\frac{\mathrm i}{2}\sum_z
 H_{1,oz}J_z H_{1,zi}
 \left(\frac1{\varphi_z-\varphi_o}
             +\frac1{\varphi_z-\varphi_i}\right).
\end{equation}
At zero offsets and $a=0$ this is the frozen static return
$-\sum_z H_{1,oz}(K_{0,z})^{-1}H_{1,zi}$ with all profile
convolutions retained. For the physical fundamental $H_1$, the
difference from that frozen operator is localized $O(a)$ from
slow $H^1$ to $L^2$ on the smaller fixed carrier interval after the
factor $a^2$ has been removed.
\end{lemma}

\begin{proof}
By \eqref{eq:sc-rotation}--\eqref{eq:sc-S},
\[
 (2P-I)S(2P-I)=S^{-1},\qquad
 N=\log S=aN_1+a^2N_2+\cdots,\qquad PNP=ZNZ=0 .
\]
Expand in $H$ keeping $A_0$ at its given $a$. The off-diagonal
equation at first order and the diagonal equation at second order
in $e^{-N}Ae^N$ give
\begin{equation}\label{eq:sc-ad}
 \begin{aligned}
 [A_0,N_1]&=-(JH_1)_{\rm off},&
 (N_1)_{uv}&=\frac{-\mathrm i(JH_1)_{uv}}{\varphi_u-\varphi_v}
       \quad\text{across the gap},\\
 P(A')_2P&=P\big(JH_2+\tfrac12[(JH_1)_{\rm off},N_1]\big)P .
 \end{aligned}
\end{equation}
Factor out $J_o$ in \eqref{eq:sc-ad} to obtain
\eqref{eq:fixedgap-kernel}. At the centers
$\varphi_o=\varphi_i=0$ in the limit, and
$-\mathrm iJ_z/\varphi_z=-(K_{0,z})^{-1}$ by \eqref{eq:sc-array}.

All three slots have nonzero centers. For input offset $a\eta_i$
and shifts $\zeta_1,\zeta_2$, the mean value theorem applied to
the normalizations, divisors and smooth symbols gives
\begin{equation}\label{eq:sc-freeze}
 \frac{|\text{coefficient}-\text{frozen coefficient}|}
      {\langle\eta_i\rangle}
 \lesssim a(1+|\zeta_1|+|\zeta_2|).
\end{equation}
The $O(a^2)$ detuning is included. The same bound holds after
fixed slow endpoint derivatives. Apply \eqref{eq:cm-schur} to
\eqref{eq:sc-freeze} with the two profile moments. The denominator
is exactly the $H^1_y$ cost, also with output localization.
\end{proof}

\subsection{The symmetry directions and the two mixed terms}

The constrained energy needs two approximate null vectors of the
Hessian, whereas a conservation law gives an adjoint equation for
the generator. To pass from one to the other, let
$\|q^{-1}A^*b\|_2\le\varepsilon$ for a stationary covector $b$.
By \eqref{eq:sc-S},
\[
 b'=S^*b,\qquad p'=S^{-1}Jb=Jb',\qquad
 (A')^*b'=S^*A^*b=-S^*KS\,p'.
\]
Invert the complementary adjoint by
Proposition~\ref{prop:center-separation} and apply the last identity
to the $P$ part. It follows that
\begin{equation}\label{eq:centered-test}
 \|q^{-1}Zb'\|_2+\|q^{-1}Zp'\|_2+
 \|q^{-1}(S^*KS)_{PP}Pp'\|_2\le C\varepsilon .
\end{equation}
For the physical kernels this estimate holds with any fixed number
of slow derivatives on the tests. Indeed
$\langle\eta_o\rangle^j/\langle\eta_i\rangle^j
\lesssim_j\langle\eta_o-\eta_i\rangle^j$ costs only profile moments.

\emph{The two covectors.}
Take the prepared state $B=(n,u)^{\mathsf T}$ in the moving frame.
With $\mathsf S$ from \eqref{eq:cm-hessian}, let
$J_{\rm ph}=-\mathsf S\partial_z$,
$P_{\rm tr}=\int nu\,dz$ and $H_V$ be the moving Hamiltonian
in \eqref{eq:ex-actions}. The two gradients and the evolution are
\begin{equation}\label{eq:sc-tests}
 \begin{aligned}
 b_H&=\binom{u^2/2+c^2\log(1+n)+\phi-Vu}{(1+n)u-Vn},&
 b_{\rm tr}&=\binom{u}{n},\\
 B_t&=J_{\rm ph}b_H+r_B,& K_B&=H_V''(B).
 \end{aligned}
\end{equation}
Since $K_B B_z=\partial_z b_H$ and $J_{\rm ph}b_{\rm tr}=-B_z$,
differentiating \eqref{eq:sc-tests} gives
\begin{equation}\label{eq:sc-adjoint}
 (\partial_t-K_BJ_{\rm ph})b_H=K_Br_B,\qquad
 (\partial_t-K_BJ_{\rm ph})b_{\rm tr}=\mathsf S r_B .
\end{equation}
To use \eqref{eq:sc-adjoint} at accuracy $a^Q$, expand both sides
through degree $n$ in the reversible expansion of
Proposition~\ref{prop:gevrey}. Its formal residual vanishes through
that degree. The Taylor expansion of the potential and the Neumann
expansion of its derivative preserve these identities to that order.
The retained analytic profiles satisfy
\[
 |m|\le n,\qquad M>2n+2,\qquad
 \partial_t e^{-\mathrm i m\Omega t}=-\mathrm i m\Omega e^{-\mathrm i m\Omega t}.
\]
The choice of $M$ retains all intermediate harmonics. A smooth
restriction to $|a\eta|<\gamma$, equal to one on a smaller interval,
costs $O_N(a^N)$ with all fixed slow moments. The time derivative
combines with the free adjoint to give the stationary adjoint in
\eqref{eq:centered-test}. Transform covectors by the adjoint
endpoint columns. Increasing $n$ to cover the fixed normalization
and derivative losses gives $\varepsilon=O(a^Q)$ in
\eqref{eq:centered-test} for both tests. We compare them to the exact
covectors in Section~\ref{sec:sc-match}.

\emph{Why the two mixed cutoffs differ.}
In \eqref{eq:cm-cut} the mean has width $O(d)$, while the hard
interval now has fixed width. An extraction at the mean boundary
must leave the two off-diagonal Hessian entries adjoint. For a
hard-to-mean entry $C$ and real even cutoffs $P_s,P_h$, take $P_h=1$
on a fixed hard interval containing the mean transition in offset
coordinates. Use $P_sC$ and $C^*P_s$ in the model, with a wider
hard cutoff. Suppressing output Poisson factors, on this plateau
\begin{equation}\label{eq:sc-edge}
 P_s C-(P_s C)P_h=0,\qquad
 P_h C^*-(C^*P_s)P_s=C^*(I-P_s^2).
\end{equation}
The right side uses only transverse mean inputs if their observation
is one on this part of the interaction. Off the plateau, paths to
the mean transition require a fixed separated shift and cost
$O_N(a^N)$. The remaining hard boundary terms are estimated below.
As $P_s=1$ on $\operatorname{supp}P_R$, the Schur term retains
$P_R^2$ exactly.

We compute the required size of the remaining vertex at $|l|\sim d$.
Both Poisson multipliers have modulus comparable to one there.
By the physical-to-slow conversion of \eqref{eq:cm-norm}, a
localized bound $Ca^3/\sqrt d$ in both directions gives
\begin{equation}\label{eq:sc-edge-cost}
 a^{-2}\frac a{\sqrt d}\frac{a^3}{\sqrt d}=\frac aR,\qquad
 R\frac aR=a.
\end{equation}
Indeed a slow derivative costs at most $O(R)$ there up to rapidly
decreasing tails. Thus the change in the mixed Hessian $B_a$
is $O(a):L^2\to H^1$, and the corresponding change in
$B_a^*J_HL_aU$ is $O(a)\|U\|_{H^1}$ if
$L_a:H^1\to H^{-1}$ is bounded. Expanding the difference in
each factor of $B_a D_a^{-1}B_a^*$ and $B_a^*J_H B_a$ gives
$O(a/R)$ on localized $L^2$ whenever the two mixed entries and
mean inverse preserve the weighted spaces. We now prove the bound
used in \eqref{eq:sc-edge-cost}.

\subsection{Division at the mean frequency}

Work on a smaller fixed interval inside the array of
Proposition~\ref{prop:center-separation}. All estimates below
permit a remainder $O_Q(a^Q)$ for arbitrary fixed $Q$ by increasing
the number of retained degrees, angular centers and moments.

\begin{proposition}[Interior mixed edge and mean Hessian]\label{prop:interior-edge}
In the canonical $P$ block of Proposition~\ref{prop:center-separation}
divide the two mixed terms of degrees one and two outside the
retained filter $P(l)=\chi(l/d)$ of \eqref{eq:cm-cut}. Use the
demodulated frequencies and adjoint cutoffs in the two orientations.
With the two localization weights, the following bounds hold,
\[
 \begin{array}{ll}
 \text{mixed generator on }3d\le |l|\le6d & O(a^3/\sqrt d),\\
 \text{mixed remainder of degree }\ge3\text{ on }|l|\lesssim d
       & O(a^3/\sqrt d),\\
 \text{mean Hessian perturbation without the two }w_d^{-1}
       & O(a^2)\quad (|l|\lesssim d).
 \end{array}
\]
On a smaller fixed carrier interval the quadratic hard return
through the mean differs from the frozen complementary Schur term
by $O(a):H^1_y\to L^2_y$ per unit slow time, with localization.
The same bound holds for the higher hard terms.
\end{proposition}

\begin{proof}
\emph{The endpoint factors.}
Abbreviate $w_i=w_d(k_i)$. Expand \eqref{eq:sc-riesz} and
\eqref{eq:sc-S} through a fixed degree. The free factors are diagonal
and each insertion of $H$ contains $(w_iw_j)^{-1}$. Thus
\begin{equation}\label{eq:sc-end}
 \begin{aligned}
 (S-I)_{ij}&=\frac{J_i}{w_iw_j}\,(\text{bounded kernel}),&
 K_{0,i}J_i&=-\mathrm i\varphi_i,\\
 (S^*KS-K_0)_{ij}&=\frac1{w_iw_j}\,(\text{bounded kernel}),&
 J_i/w_i^2&=-\mathrm i\sigma k_i .
 \end{aligned}
\end{equation}
Indeed the adjoint reverses the exterior factors. At a free end
of $S^*K_0S$ use the first identity on the right, and at an
interior contraction use the second. These bounds hold under the
derivatives in \eqref{eq:cm-schur}. Cauchy products give the same
factorization for the tail of the series with the physical
coefficients truncated. In particular \eqref{eq:sc-end} does
not require division by $J_i$ on a mean output.

\emph{The two divisions.}
Write $A_1,A_2$ for the first two generator terms, including
their powers of $a$. Degree one shifts the angular label by one.
Thus $A_1$ is mixed and the commutator of two such terms joins
like endpoints. Write $P_R$ on a mixed entry for the cutoff on
its mean slot in either orientation. With $\Delta$ the outgoing
minus incoming frequency, \eqref{eq:cm-commutator} gives
\begin{equation}\label{eq:sc-divide}
 \begin{aligned}
 N_1&=\mathrm i(1-P_R)A_1/\Delta,\\
 \big(A_2+\tfrac12[N_1,A_1+P_RA_1]\big)_{\rm mix}
    &=(A_2)_{\rm mix},\qquad
 N_2=\mathrm i(1-P_R)(A_2)_{\rm mix}/\Delta .
 \end{aligned}
\end{equation}
Use symmetric wider cutoffs outside the interval. The intermediate
angular phases telescope. By \eqref{eq:un-gap}, for $x=l+a\zeta$,
\[
 |l|\ge d,\quad |a\zeta|\le d/100
 \quad\Longrightarrow\quad |\Delta|\sim |l|.
\]
Interchanging input and output changes the sign of $\Delta$.
Each $N_j$ is therefore $J$ times a self-adjoint operator, so
both exponentials in \eqref{eq:sc-divide} preserve $J$.

\emph{Products containing small divisors.}
For a fixed truncation below degree $n$ restrict each shift to
$|a\zeta|\le d/(100n)$. The discarded tails cost $O_Q(a^Q)$.
Along a path $b=d+|l|$ at any mean slot is comparable to the
same quantity at every other mean slot. Since
$|l|w_d(l)+w_d(l)^{-1}\lesssim\sqrt b$, \eqref{eq:sc-end} gives
\begin{equation}\label{eq:sc-count}
 \begin{array}{c|ccc}
  &\text{hard to hard}&\text{mixed}&\text{mean to mean}\\ \hline
 \text{undivided degree }j & C_j a^j&C_j a^j\sqrt b&C_j a^jb\\
 \text{divided degree }j=1,2 &\text{---}&C_j a^j/\sqrt b&\text{---}
 \end{array}
\end{equation}
These upper bounds apply also after factoring out the leftmost
$J_i$ and under scaled derivatives $a\partial_k$ on the divided
support. Combine the free commutator with its homological equation
first. Each remaining product has one undivided insertion.

Three fundamental factors have mixed endpoints and cost
$(a/\sqrt b)^2a\sqrt b$. A quadratic diagonal and a fundamental
division cost at most $Ca^3/\sqrt b$. A divided and an undivided
mixed term of total degree three join like endpoints and cost
$Ca^3$. At degree four, three divisions force one undivided
fundamental. With at most two divisions the same upper bound holds.
Thus \eqref{eq:sc-count} gives
\begin{equation}\label{eq:sc-higher}
 \begin{array}{c|cc}
 \text{degree}&\text{mixed}&\text{like endpoints}\\ \hline
 3&Ca^3/\sqrt b&Ca^3\\
 4&Ca^4/b&Ca^4/b\\
 j\ge5&C_j a^j/d^{(j-1)/2}&C_j a^j/d^{(j-1)/2}
 \end{array}
\end{equation}
The exponential tails are bounded by the corresponding geometric
series in $Ca/\sqrt d$ with one undivided factor. The leftmost
factor in \eqref{eq:sc-end} and sufficiently many profile moments
give the bound also for the Hessian and the discarded slow tails.
Since $d=aR\ge a$, \eqref{eq:sc-higher} gives the mixed bound
required in \eqref{eq:sc-edge-cost}, including the remainder
inside the retained band.

\emph{The mean Hessian.}
Removing the two inverse weights costs at most $C/d$.
The direct and fixed-gap quadratic terms already contain both
weights. For the return through the two fundamental centers,
use their cancellation in Lemma~\ref{lem:shortblock-return}.
Together with the last column of \eqref{eq:sc-higher}, this gives
\begin{equation}\label{eq:sc-mean}
 C\left[a^2(1+a^2/d^2)+a^3/d+a^4/d^2+a^5/d^3\right]\lesssim a^2 .
\end{equation}
This holds down to $l=0$. On the retained band the corresponding
perturbation of the mean generator is $O(a^{-1}Ra^2)=O(aR)$.

\emph{The hard return.}
On the divided support $d\le|l|\lesssim\gamma$,
$|x-l|\le d/100$, equations \eqref{eq:cm-phases} and
\eqref{eq:shortblock-hard} give
\begin{equation}\label{eq:sc-simple}
 \begin{aligned}
 |K_\iota(x)|&\lesssim a^2+x^2,\quad
 D_j(l,x;\iota)/l=jA(0)-c+O(|l|+a^2/|l|),\\
 |l|+a^2/|l|&\le a(|\eta_i|+|\zeta|)+a/R .
 \end{aligned}
\end{equation}
Here $a\eta_i$ is the hard input offset and $\zeta$ the shift
to the mean. The same remainder bound holds under slow derivatives
since $a\le|l|$ and $|x|\lesssim |l|$. Divide by
$\langle\eta_i\rangle$ as in \eqref{eq:sc-freeze} and apply
\eqref{eq:cm-schur}. This costs $O(a):H^1_y\to L^2_y$.
By \eqref{eq:sc-higher} the higher hard terms in slow time cost
\[
 a^{-2}O(a^3+a^4/d+a^5/d^2)=O(a).
\]
This proves the proposition.
\end{proof}

\subsection{The wide carrier potential and the stationary energy}\label{sec:seeded-wide-model}

The hard radius in slow frequency is now $\gamma/a$. Thus the
Taylor error $O(a|\eta|^3)$ in the kinetic energy need not be small
in $L^2$ operator norm. For \eqref{eq:cm-energy} we only need a
form bound. In \eqref{eq:cm-current} the kinetic operator is tested
after multiplication by $f$ and restriction to $|\eta|\lesssim R$.
This gives a second, stronger estimate.

\begin{lemma}[Two estimates on the fixed hard interval]\label{lem:seeded-wide-return}
With the normalization of Lemma~\ref{lem:shortblock-return} and
matching exterior cutoffs on $|k-\iota p|<\gamma$, the differences
between the two divided hard returns and their frozen terms are
$O(a):H^1_y\to L^2_y$ in slow time. These are the complementary
mean and the fixed-gap terms in \eqref{eq:cm-sum} and
\eqref{eq:cm-reduced}.

Let $T_a$ be the deviation of the positive hard kinetic operator
from its quadratic Taylor polynomial, divided by $a^2$, cut off
smoothly in $a\eta$ beyond a smaller fixed interval. Then
\begin{equation}\label{eq:sc-kinetic}
 |\langle T_a U,U\rangle|\lesssim(\gamma+a)\|U\|_{H^1}^2,\qquad
 \|P_R f T_a U\|_2\lesssim aR^2\|U\|_{H^1}.
\end{equation}
The return and filtered bounds allow $q^{-1}=1+y^2$ on both
slots after placing the input $H^1$ weight on its Fourier variable.
\end{lemma}
\begin{proof}
For \eqref{eq:shortblock-hard}, restrict $|a\zeta_i|,|a\zeta_o|$
smoothly to $d/50$ with a slightly wider plateau. The discarded
tails are $O_N(a^N)$ in the weighted estimates, extending the
reciprocal smoothly off the divided support. There
\[
 x_i=l+a\zeta_i,\quad x_o=l+a\zeta_o,\quad
 |x_i|\sim |l|\sim |x_o|,\quad d\le |l|\lesssim\gamma .
\]
Use \eqref{eq:sc-simple} and
$|K_\iota'(x)|\lesssim a^2+|x|$. In particular,
\[
 x^2/l=l+2a\zeta+a^2\zeta^2/l,\qquad
 (|l|+a^2/|l|)/\langle x_i/a\rangle\lesssim a\langle\zeta_i\rangle .
\]
Since $jA(0)-c\ne0$ and $a/|l|\le1$, inversion and the slow
derivatives needed for \eqref{eq:cm-schur} preserve this bound
up to fixed profile moments. For the second harmonic use Lemma~\ref{lem:fixedgap-kernel} and
\eqref{eq:sc-freeze}, with displacements
$O(|x_i|+a\sum|\zeta_i|+a^2)$.
This verifies both weighted estimates.

On the support of the fixed physical cutoff we have
$|a\eta|\lesssim\gamma$. Hence \eqref{eq:cm-phases} gives
\[
 \begin{aligned}
 |T_a(\eta)|&\lesssim a(|\eta|^3+|\eta|)
             \lesssim(\gamma+a)\langle\eta\rangle^2,\\
 |\eta_o|\lesssim R,\quad \eta=\eta_o-\zeta
 &\quad\Longrightarrow\quad
 \frac{|T_a(\eta)|}{\langle\eta\rangle}\lesssim aR^2\langle\zeta\rangle^2 .
 \end{aligned}
\]
The bounds extend by zero outside this cutoff.
Each derivative on the fixed cutoff contributes $a$. Derivatives
on the other factors obey the same bounds, with fixed additional
moments of $\widehat f$. This gives \eqref{eq:sc-kinetic}.
\end{proof}

\emph{The energy and the current.}
We formulate the estimates needed to repeat
\eqref{eq:cm-current}--\eqref{eq:cm-correct} with the physical
coefficients. Use $\tau=a^2t$ and
$S=a^2T=B_{\rm slow}a^{-1}\log(1/a)$ as in \eqref{eq:cm-scales},
absorbing $\lambda_0^{-1}$ into the fixed time constant.
The stationary subtraction $W=M-D_a^{-1}B_a^*U$ in
\eqref{eq:cm-elim} gives
\begin{equation}\label{eq:sc-system}
 \begin{aligned}
 U_\tau&=J_H(L_aU+B_aW),& C&=B_a^*U_\tau,\\
 (W_j)_\tau&=-j a^{-1}\partial_y(D_aW)_j-(D_a^{-1}C)_j,
 &j&=\pm1 .
 \end{aligned}
\end{equation}
Here $U=(u,v)$, $L_a=L_a^*$, and all mean slots are supported in
$|\eta|\le C_0R$. The kernel of $L_a$ contains the symmetry
positions. Let $\Pi$ project onto them, uniformly bounded on
$H^{-1}$ and $H^1$, with smooth range. In this estimate write
$U^\flat=(I-\Pi)U$ and $V=\|U^\flat\|_{H^1}$, denoting the
frame velocity by $V_{\rm frame}$. Assume on the constrained space
\begin{equation}\label{eq:sc-coercive}
 \begin{aligned}
 c_1 V^2-C_1a^2\|qW\|_2^2&\le E=\langle L_aU,U\rangle\le C_1 V^2,\\
 \|L_aU\|_{H^{-1}}&\le C V,\qquad \|B_aW\|_2\le C\|qW\|_2 .
 \end{aligned}
\end{equation}
By \eqref{eq:sc-mean} the natural size of the perturbation of
the mean coefficient is $a^2$. We require
\begin{equation}\label{eq:sc-D}
 D_{{\rm fr},j}=A(a\eta)-jV_{\rm frame},\qquad
 D_a=D_{\rm fr}+\Delta,\qquad \|q^{-1}\Delta q^{-1}\|\le Ca^2 ,
\end{equation}
with both slots of $\Delta$ supported on the mean band.
Extend the free multiplier smoothly on a slightly wider band by
cutting off its deviation from its value at zero. As
$|a\eta|\lesssim d$, the velocities $jD_{{\rm fr},j}(0)$ are
separated from zero and $D_{{\rm fr},j}^{-1}$ is uniformly bounded
also after conjugation by $q$ or $q^{-1}$.

The same current appears in the hard energy derivative and in
the equation for $W$. Guided by \eqref{eq:cm-current}, put
$Z=P_R(fv^\flat_y-f_yv^\flat)$ and require
\begin{equation}\label{eq:seeded-current-test}\begin{aligned}
 C_j&=b_j(D_y)\partial_y Z+F_j, \qquad
 (D_a^{-1}C)_j=\widetilde b_j(D_y)\partial_y Z+G_j,\\
 \|q^{-1}F\|_2+\|q^{-1}G\|_2&\le C(aR^2 V+aR\|qW\|_2).\end{aligned}
\end{equation}
Here $b_j,\widetilde b_j$ are real even multipliers with the same
uniform weighted convolution bounds as $D_{{\rm fr},j}^{-1}$.
All bounds are uniform in $a$. We assume smooth solutions, or
the corresponding well-posed stationary group on the quotient.

\begin{proposition}[Perturbed stationary quotient]\label{prop:seeded-model}
Under \eqref{eq:sc-system}--\eqref{eq:seeded-current-test} the
homogeneous group on the constrained quotient satisfies
\begin{equation}\label{eq:sc-propagate}
 \sup_{0\le\tau\le S}\big(V(\tau)+\eta_a\|W(\tau)\|_{H^1}\big)
 \lesssim V(0)+\eta_a\|W(0)\|_{H^1},\qquad \eta_a=\sqrt{a/R}.
\end{equation}
For an integrable forcing in this quotient add its time integral
in the same norm to the right side.
\end{proposition}
\begin{proof}
Fix $S'\le S$. To control the time spent near the envelope and
the endpoint terms, put
\[
 V_*=\sup_{\tau\le S'}V,\quad M_0=\|W(0)\|_{H^1},\quad
 M_*=\eta_a M_0,\quad Y_W=\|qW\|_{L^2([0,S']\times\mathbb R)} .
\]
In $\nu=\eta/R$ the free phase divided by $R/a$ is
$j\nu D_{{\rm fr},j}(R\nu)$. Its derivative stays away from zero
and the higher derivatives are bounded. Thus the argument of
\eqref{eq:cm-pole} gives $R/(R/a)=a$ in the retarded kernel and
$O(\sqrt a)$ in the homogeneous and dual estimates. By
\eqref{eq:cm-weighted-bernstein}, \eqref{eq:sc-D} and
\eqref{eq:seeded-current-test},
\[
 \begin{aligned}
 a^{-1}\|q^{-1}\partial_y\Delta W\|_2&\lesssim aR\|qW\|_2,\\
 \|q^{-1}D_a^{-1}C\|_2&\lesssim RV+aR\|qW\|_2 .
 \end{aligned}
\]
Absorbing $Ca^2R Y_W$ in the local estimate yields, for $m=0,1$,
\begin{equation}\label{eq:sc-W}
 \begin{aligned}
 Y_W&\lesssim\sqrt a M_0+aR\sqrt S\,V_*,\\
 \sup_{\tau\le S'}\|W\|_{H^m}
 &\lesssim M_0+\sqrt a R^{1+m}\sqrt S\,V_*+a^{3/2}R^{1+m}Y_W .
 \end{aligned}
\end{equation}

By skew symmetry in \eqref{eq:sc-system},
$E'=-2\langle C,W\rangle$ with the full $U$.
Integrate the leading term of \eqref{eq:seeded-current-test}
by parts and solve the mean equation for $\partial_yW_j$,
\[
 \partial_yW_j=-jaD_{{\rm fr},j}^{-1}
 ((W_j)_\tau+(D_a^{-1}C)_j)-D_{{\rm fr},j}^{-1}\partial_y(\Delta W)_j .
\]
To cancel $(W_j)_\tau$ we are led to
\begin{equation}\label{eq:sc-correct}
 l_j=j b_jD_{{\rm fr},j}^{-1},\qquad
 E_c=E+2a\sum_j\langle l_j(D_y)Z,W_j\rangle,\qquad
 |E_c-E|\lesssim a V\|W\|_2 .
\end{equation}
The two current multipliers are real and even. Hence
$\langle l_j Z,\widetilde b_j\partial_y Z\rangle=0$, and
differentiating \eqref{eq:sc-correct} gives
\[
 \begin{aligned}
 \tfrac12 E_c'
 &=a\sum_j\big(\langle l_j Z_\tau,W_j\rangle-\langle l_j Z,G_j\rangle\big)
       -\langle F,W\rangle\\
 &\quad-\sum_j\langle b_j Z,D_{{\rm fr},j}^{-1}\partial_y(\Delta W)_j\rangle .
 \end{aligned}
\]
For $Z_\tau=P_R[f\partial_y(v^\flat)_\tau-f_y(v^\flat)_\tau]$
move derivatives onto the filtered mean. By \eqref{eq:sc-coercive},
$L_aU$ in $H^{-1}$ costs two derivatives and $B_aW$ in $L^2$
costs one. The projection is bounded also on $L^2$ by interpolation.
It follows that
\[
 \sum_j|\langle l_j Z_\tau,W_j\rangle|
 \lesssim R^2 V\|qW\|_2+R\|qW\|_2^2 .
\]
The $\Delta$ term costs $Ca^2R V\|qW\|_2$, and the two error
terms cost $C(\|qW\|_2+aV)(aR^2V+aR\|qW\|_2)$. Thus
\begin{equation}\label{eq:sc-Eprime}
 |E_c'|\lesssim aR^2 V\|qW\|_2+aR\|qW\|_2^2+a^2R^2 V^2 .
\end{equation}

By \eqref{eq:sc-W} the integrals in \eqref{eq:sc-Eprime} satisfy
\[
 \begin{aligned}
 aR^2\sqrt S\,V_*Y_W
 &\lesssim aR^{5/2}\sqrt S\,V_* M_*+a^2R^3 S V_*^2,\\
 aR Y_W^2&\lesssim a R^2 M_*^2+a^3 R^3 S V_*^2,\\
 a^2R^2 S V_*^2&=o(1)V_*^2 .
 \end{aligned}
\]
For the endpoints in \eqref{eq:sc-correct} and the subtraction in
\eqref{eq:sc-coercive}, \eqref{eq:sc-W} with $m=0$ gives
$a\sup\|W\|_2\lesssim\sqrt{aR}M_*+o(1)V_*$.
Now $S=O_B(a^{-1}\log(1/a))$, $\xi<1/9$ imply
\[
 aR^{5/2}\sqrt S+a^2R^3 S=o(1),\qquad
 V_*^2\lesssim V(0)^2+M_*^2+o(1)V_*^2 .
\]
Absorb and use \eqref{eq:sc-W} with $m=1$,
\[
 \eta_a\sup\|W\|_{H^1}\lesssim M_*+aR^{3/2}\sqrt S\,V_*
                                    +a^2R^{3/2}Y_W .
\]
This proves \eqref{eq:sc-propagate}. The homogeneous estimate on
each translated interval gives the forced estimate by Duhamel.
\end{proof}

\subsection{The current and coercivity in terms of the Hessian}

We reduce \eqref{eq:seeded-current-test} to estimates on the
separate entries. Let $\mathfrak b_j$ be real constants. For the
coupling in \eqref{eq:cm-B}, projection onto $(1,1)/\sqrt2$ as in
\eqref{eq:cm-b} gives $\mathfrak b_j=-b_j=-\sqrt2\,b_j^0$.
Suppose that
\begin{equation}\label{eq:sc-blocks}
 \begin{aligned}
 L_a&=\operatorname{diag}(L_+,L_-)+T_a+V_1,&
       \|V_1\|_{H^1\to L^2}&\lesssim a,\\
 B_a&=B_0+B_1,& B_0W&=(f\textstyle\sum_j \mathfrak b_jP_RW_j,0),\\
 \|B_1q^{-1}\|_{2\to2}&\lesssim aR,&
 \|B_1q^{-1}\|_{2\to H^1}&\lesssim aR^2 .
 \end{aligned}
\end{equation}
Since $L_aU=L_aU^\flat$, the leading terms in
$C=B_a^*J_H(L_aU^\flat+B_aW)$ satisfy, by \eqref{eq:cm-current},
\begin{equation}\label{eq:sc-current}
 (B_0^*J_H\operatorname{diag}(L_+,L_-)U^\flat)_j
 =-\mathfrak b_j P_R(fL_-v^\flat)=\mathfrak b_jD_b\partial_y Z,\qquad
 B_0^*J_H B_0=0 .
\end{equation}
The last equality holds because the range of $B_0$ is in the
real component. By \eqref{eq:sc-kinetic} and \eqref{eq:sc-blocks},
\[
 \begin{aligned}
 \|q^{-1} B_0^*J_H(T_a+V_1)U^\flat\|_2&\lesssim(aR^2+a)V,\\
 \|q^{-1} B_1^*J_H L_aU^\flat\|_2&\lesssim aR^2\|L_aU^\flat\|_{H^{-1}},\\
 \|q^{-1}(B_a^*J_H B_a-B_0^*J_H B_0)W\|_2&\lesssim aR\|qW\|_2 .
 \end{aligned}
\]
The first estimate also holds for the odd Fourier part of the
kinetic mixing the two real components. The second uses duality,
and the third follows by expanding the three products containing
$B_1$. This proves the first identity of \eqref{eq:seeded-current-test}
with the constant multiplier $b_j(D_y)=\mathfrak b_jD_b I$.
For the second use \eqref{eq:sc-D} and the Neumann series,
\[
 D_a^{-1}-D_{\rm fr}^{-1}=-D_{\rm fr}^{-1}\Delta D_a^{-1},
 \qquad
 \|q^{-1}(D_a^{-1}-D_{\rm fr}^{-1})q^{-1}\|\lesssim a^2 .
\]
On the leading term of \eqref{eq:sc-current} this costs $Ca^2RV$,
giving $\widetilde b_j(D_y)=D_{{\rm fr},j}^{-1}b_j(D_y)$.

For coercivity we must control three scalar products. Indeed
projecting onto $u\perp f,f'$ and $v\perp f$ in \eqref{eq:cm-energy}
and estimating the cross terms by Young's inequality gives
\begin{equation}\label{eq:sc-three}
 \begin{aligned}
 \langle \operatorname{diag}(L_+,L_-)U^\flat,U^\flat\rangle
 &\ge c_1 V^2-C\big(|\langle f,u^\flat\rangle|^2\\
 &\hspace{3em}+|\langle f',u^\flat\rangle|^2
                  +|\langle f,v^\flat\rangle|^2\big).
 \end{aligned}
\end{equation}
For this test take $\Pi$ to be the $L^2$ orthogonal projection
onto the two corrected hard positions. If these are within
$O(a+\gamma)$ in $H^1$
of $(f',0),(0,f)$, orthogonality to them controls the last two
pairings by $C(a+\gamma)V$. It remains to show
\[
 |\langle f,u^\flat\rangle|\lesssim(a+\gamma)V+a\|qW\|_2 .
\]
Then \eqref{eq:sc-kinetic}, \eqref{eq:sc-blocks} and
\eqref{eq:sc-three} give \eqref{eq:sc-coercive} for small $\gamma,a$.
The second action can be imposed at the same time.

\subsection{The constrained physical center model}
\label{sec:center-coercivity}

We now verify the estimates of Section~\ref{sec:seeded-wide-model} for the physical Hessian.
The extension outside the measured interval must preserve the
two stationary solutions. A small error in a null direction would
enter the energy for the entire time $S$. We therefore correct the
two symmetry directions exactly after extending the coefficients.

\begin{proposition}[Centered quotient with the physical coefficients]
\label{prop:centered-quotient}
Fix sufficiently small $\gamma>0$. Use
Propositions~\ref{prop:center-separation} and~\ref{prop:interior-edge}
on a larger fixed carrier interval and take a smaller common plateau, with
the mean extractor and paired mixed Hessian of the preceding
paragraphs. There is a stationary extension and a localized finite-rank
Hessian correction, smaller than $a^Q$ at any prescribed fixed order
of derivatives after the construction accuracy is chosen, with the
following properties. Its two action rows and two kernel columns are
exactly isotropic. On their constrained quotient the hypotheses of
Proposition~\ref{prop:seeded-model} hold. In particular its
homogeneous and forced bounds apply through
$S=B_{\rm slow}a^{-1}\log(1/a)$ for fixed $B_{\rm slow}>0$. The extension agrees with the
interior coefficients before the extraction tapers up to the stated
arbitrarily small correction and finite-order remainders.
\end{proposition}

\begin{proof}
\emph{Extension of the three entries.}
Use the common amplitude coordinates in $L^2(dy)$ and pass to real
hard components by the isometry in \eqref{eq:cm-amplitudes}.
If $K_c$ is the canonical Hessian, \eqref{eq:cm-norm} gives
\begin{equation}\label{eq:sc-scale}
 \mathcal T=\operatorname{diag}(I,a w_d(aD_y)),\qquad
 K_{\rm slow}=a^{-2}\mathcal T^*K_c\mathcal T,\qquad
 a w_d(a\eta)\sim a/\sqrt d\quad (|\eta|\lesssim R).
\end{equation}
Use the signs of \eqref{eq:cm-pre} for $L_{\rm pre},B,D$.
For the hard free term use the quadratic kinetic plus $T_a$ in
Lemma~\ref{lem:seeded-wide-return}, supported in the domain of
\eqref{eq:sc-array} and exact on the hard plateau. For the mean use
\eqref{eq:sc-D}. Multiply the two diagonal perturbations on both
sides by wider smooth cutoffs. Use \eqref{eq:sc-edge} at the soft
end of both mixed terms and a hard cutoff equal to one near them.
Separated tails cost $O_Q(a^Q)$. A still wider mean interval
containing all the perturbed mean slots is invariant and has
uniformly nonzero free group velocities in the scaled variable.

\emph{The coefficients before adjusting the kernel.}
By \eqref{eq:sc-mean}, $D=D_{\rm fr}+\Delta$ satisfies
\eqref{eq:sc-D}, including two slow derivatives on each kernel
slot. Invert by the Neumann series in the unweighted and both
one-sided weighted spaces. For $B=B_0+B_1$ take $B_0$ in
\eqref{eq:sc-blocks} with $\mathfrak b_j=-\sqrt2\,b_j^0$ by
\eqref{eq:cm-b}, \eqref{eq:cm-amplitudes} and \eqref{eq:cm-B}.
In either orientation, for input $\eta_i$
and slow profile shift $\zeta$, the variation of the fundamental
vertex is bounded by
\[
 C(|x|+|l|+a)\lesssim a\langle\eta_i\rangle\langle\zeta\rangle .
\]
The same bound holds under scaled derivatives up to extra profile
moments. This costs $O(a):H^1\to L^2$. The degree-two undivided
vertex costs $O(a)$ by \eqref{eq:sc-end} and \eqref{eq:sc-scale},
and the higher mixed terms cost $O(a/R)$ by
\eqref{eq:sc-edge-cost}. The output hard Poisson matrix is constant.
Thus, allowing one derivative at cost $O(R)$ by the mean support,
\begin{equation}\label{eq:sc-B1}
 \begin{aligned}
 \|q^{-1}B_1q^{-1}\|_{2\to2}&\lesssim aR,\qquad
 \|B_1q^{-1}\|_{2\to H^1}\lesssim aR^2,\\
 \|B_1\|_{H^1\to L^2}+\|B_1^*\|_{H^1\to L^2}&\lesssim a .
 \end{aligned}
\end{equation}
The last bounds allow the two weights after division by the input
Sobolev multiplier. Both $B$ and $B^*$ preserve $H^1$ and the
one-sided weighted spaces uniformly, since the endpoint Sobolev
ratio costs only slow profile moments.

As in \eqref{eq:cm-elim} put $L=L_{\rm pre}+BD^{-1}B^*$.
To compare the latter term at zero offset, write $D^{(0)}$ for
the diagonal with entries $A(0)-jc$. On the active band,
\[
 \begin{aligned}
 |D_{{\rm fr},j}^{-1}-(D_j^{(0)})^{-1}|
 &\lesssim a^2\langle\eta\rangle^2,\\
 \|BD^{-1}B^*-B_0(D^{(0)})^{-1}B_0^*\|_{H^1\to L^2}
 &\lesssim a+a^2R+a^2\lesssim a .
 \end{aligned}
\]
The terms come from \eqref{eq:sc-B1}, the free multiplier including
$V-c=O(a^2)$, and the resolvent identity for $\Delta$. The output
is localized. For $L_{\rm pre}$ use \eqref{eq:fixedgap-kernel}
and Proposition~\ref{prop:interior-edge}. Their frozen terms
combine with the retained mean by \eqref{eq:cm-sum} and
\eqref{eq:cm-reduced}. Tapering the resulting potential costs
$O_\gamma(a)$ in the same norm since
$|1-\chi(a\eta)|\lesssim_\gamma a\langle\eta\rangle$ and changes
of endpoint cost only profile moments. The same bound holds with
the fixed spatial weights on the potential kernel. Thus
\begin{equation}\label{eq:sc-L}
 L=\operatorname{diag}(L_+,L_-)+T_a+V_1,\qquad
 \|V_1\|_{H^1\to L^2}\lesssim_\gamma a .
\end{equation}

\emph{Normalization of the two tests.}
To obtain order-one hard positions, apply \eqref{eq:sc-tests}
to the phase and envelope derivatives of the leading order-$a$
profile. Since $B_z+(p/\Omega)B_t=a\partial_y B$,
\begin{equation}\label{eq:sc-position}
 \begin{aligned}
 b_\theta&=-b_H/(a\Omega),&
 J_{\rm ph}b_\theta&=a^{-1}\partial_\theta B+r_B/(a\Omega),\\
 b_y&=((p/\Omega)b_H-b_{\rm tr})/a^2,&
 J_{\rm ph}b_y&=a^{-1}\partial_y B-p r_B/(a^2\Omega).
 \end{aligned}
\end{equation}
There is no order-$a$ term left in the numerator of $b_y$,
since at the fundamental
\[
 b_H^{(1)}=(A(p)-V)b_{\rm tr}^{(1)},\qquad
 \Omega=p(A(p)-V)+O(a^2).
\]
The detuning contributes $O(a^3)$ to the numerator. The
degree-one means vanish. Both unweighted mean rows therefore have
bounded fixed slow derivatives and moments after normalization.
By \eqref{eq:packet-first} the hard images of \eqref{eq:sc-position}
are, up to fixed nonzero factors, $(0,f)$ and $(f',0)$ with
$O(a)$ errors in these norms. Rescale each pair by its constant.

Transform each covector by the adjoint physical column map and
$S^*$, and its image by the inverse vector map. On the mean band
the endpoint factor in \eqref{eq:sc-end} gives $w_d^{-1}\lesssim
\sqrt d$, also in the terms of $S^*-I$ which contain at least one
power of $a$. The hard change is $O(a)$. The divisions in
\eqref{eq:sc-divide} affect these smooth tests by $O_Q(a^Q)$.
Indeed a divided slot on a path of length $n$ requires
\[
 |\eta|\ge R
 \quad\Longrightarrow\quad |\eta_{\rm in}|\ge R/2
       \quad\text{or}\quad\max_\nu|\zeta_\nu|\ge R/(2n).
\]
Use additional derivatives on the input or moments of the profile.
The remaining exponential tail is bounded by powers of $Ca/\sqrt d$.
The same estimate covers fixed derivatives of the tests, their
images and both cutoff tails.

Take their Fourier restrictions to the inner plateaux and denote
the resulting real covectors by $\ell_i$, $i=\theta,y$. Let
$p_i=J\ell_i$ in the common amplitude coordinates. Equations
\eqref{eq:centered-test}, \eqref{eq:sc-adjoint} and
\eqref{eq:sc-position} give, in the fixed weighted smooth norms,
\begin{equation}\label{eq:sc-null}
 \begin{aligned}
 \|K_c p_i\|&\lesssim_Q a^Q,&
 \|\ell_{i,s}\|&\lesssim\sqrt d,\qquad \|p_{i,s}\|\lesssim a/\sqrt d,\\
 p_{\theta,H}&=(0,f)+O(a),&p_{y,H}&=(f',0)+O(a).
 \end{aligned}
\end{equation}
The subscript $s$ here denotes the mean slot. Its Poisson
multiplier $-\mathrm i j a\eta w_d^2$ uses one extra derivative
of the row. The extended coefficients agree on the inner plateaux,
and any polynomial growth on the removed tails is paid for by
additional moments. The hard Gram matrix is uniformly invertible.

\emph{Exact constraints.}
Translation invariance and skew symmetry imply
\[
 \langle b_{\rm tr},J_{\rm ph} b_H\rangle=\langle B_z,b_H\rangle=0 .
\]
The angular pairing agrees up to the common measure factor and
$O_Q(a^Q)$, by integration by parts in $y$ on distinct harmonics.
The transformations preserve $J$, and the complementary components
are negligible by \eqref{eq:centered-test}. Number the two pairs
in \eqref{eq:sc-null} by $1,2$. To set their remaining pairing to
zero, take a real smooth hard test $h$ inside the plateau with
$\langle p_1,h\rangle=1$. Then
\begin{equation}\label{eq:sc-pair}
 d_{12}=\langle\ell_1,J\ell_2\rangle=O_Q(a^Q),\qquad
 \langle\ell_1,J(\ell_2+d_{12}h)\rangle=d_{12}-d_{12}=0 .
\end{equation}
Use the corrected $\ell_2$ and its image. For the orthogonal
projection $\Pi_c$ onto the resulting full pair $p_1,p_2$, put
\begin{equation}\label{eq:sc-repair}
 \begin{aligned}
 \widetilde K_c&=(I-\Pi_c)K_c(I-\Pi_c),\qquad
                         \widetilde K_c p_i=0,\\
 \widetilde K_c-K_c&=-\Pi_cK_c-K_c\Pi_c+\Pi_cK_c\Pi_c .
 \end{aligned}
\end{equation}
Every rank term contains $K_cp_i$ or its adjoint. By
\eqref{eq:sc-null}--\eqref{eq:sc-pair} the difference is
$O_Q(a^Q)$ from weighted $H^{-1}$ to inverse-weighted $H^m$
for each fixed $m$. Its mean slots lie in the wider band. The
conversion \eqref{eq:sc-scale} costs fixed powers only, so all
estimates just obtained hold for the corrected blocks on increasing
the starting accuracy.

\emph{Coercivity on the quotient.}
Keep $B,D,L$ for these corrected blocks. By \eqref{eq:sc-repair}
and the signs of \eqref{eq:cm-pre}, the positions satisfy
\[
 M_i=D^{-1}B^*p_{i,H},\qquad Lp_{i,H}=0 .
\]
Let $\Pi$ be the $L^2$ orthogonal projection onto the span of
the two hard components $p_{i,H}$.
It is uniformly bounded on the required Sobolev spaces by
\eqref{eq:sc-null}. Subtracting the full positions leaves $W$
unchanged and both actions zero by \eqref{eq:sc-pair}. In particular
\[
 0=\langle\ell_{\theta,H},U^\flat\rangle+
 \langle\ell_{\theta,s},a w_d(W+D^{-1}B^*U^\flat)\rangle .
\]
The mean row contributes at most
$C\sqrt d(a/\sqrt d)(\|qW\|_2+\|U^\flat\|_{H^1})$. The constant
invertible hard Poisson matrix identifies $\ell_{\theta,H}$
with a nonzero multiple of $(f,0)$ up to $O(a)$. Thus
\begin{equation}\label{eq:sc-mass}
 \begin{aligned}
 |\langle f,u^\flat\rangle|&\lesssim
                 a\|U^\flat\|_{H^1}+a\|qW\|_2,\\
 |\langle f',u^\flat\rangle|+|\langle f,v^\flat\rangle|
 &\lesssim a\|U^\flat\|_{H^1}.
 \end{aligned}
\end{equation}
Use \eqref{eq:sc-mass} in \eqref{eq:sc-three}, then
\eqref{eq:sc-L} and \eqref{eq:sc-kinetic}, fixing $\gamma$ small
before $a$. This proves the lower bound of \eqref{eq:sc-coercive}.
The upper and $H^{-1}$ bounds follow from $Lp_{i,H}=0$ and
the uniform form estimates. Equations \eqref{eq:sc-B1} and
\eqref{eq:sc-L} verify \eqref{eq:sc-blocks}, hence both rows in
\eqref{eq:seeded-current-test}.

At fixed $a,R$, the free hard Fourier group and the band-limited
mean group have bounded smooth potential and filtered coupling
perturbations on $H^1$. This gives the group first in $(U,M)$,
then in $(U,W)$ by \eqref{eq:cm-elim}. Since
$(J\widetilde K_c)^*\ell_i=-\widetilde K_cp_i=0$, the constraints
are invariant. Proposition~\ref{prop:seeded-model} now applies.
\end{proof}

\subsection{The comparison in physical variables}\label{sec:global-extraction}

Proposition~\ref{prop:centered-quotient} applies to the stationary
model. To use \eqref{eq:sc-propagate} for a solution of the physical
equations we have to estimate the terms entering and leaving the
measured bands. In particular, data outside a band need not be small.
Fix an accuracy $a^{Q_0}$, including the fixed powers lost in the
changes of norm. We choose the cutoffs and degrees before $B$ in
\eqref{eq:ex-rate}. We construct operators using the preparation.
By \eqref{eq:un-exact} their coefficients can be compared with
the exact reference in every required fixed unweighted Sobolev
norm. For known symmetry vectors we include the required fixed
derivatives in the accuracy.

\subsubsection{Extending the change of variables to the line}
To extend \eqref{eq:sc-S} beyond the measured intervals, cut off
the Hessian of its logarithm. In fact
\begin{equation}\label{eq:sc-log}
 N=\log S^{-1}=JD,\qquad D=D^*,\qquad
 \|q^{-1}Dq^{-1}\|\lesssim a .
\end{equation}
Each nonconstant term in \eqref{eq:sc-riesz} starts with $G_zJH$.
The diagonal factors $G_z,P$ commute with $J$, so the series for
$S^{-1}$ and its logarithm have the same left factor $J$ with a
localized remainder. By \eqref{eq:sc-S},
\[
 S^{-1}J=JS^*\quad\Longrightarrow\quad NJ+JN^*=0
 \quad\Longrightarrow\quad J(D-D^*)J=0 .
\]
Injectivity and dense range of $J$ give \eqref{eq:sc-log}.

Choose $\gamma_1$ small enough for the disjoint intervals
$|x|\le4\gamma_1$ to be inside the agreement region of
\eqref{eq:sc-array}. Multiply both ends of $D$ by the same real
offset cutoff, one up to $3\gamma_1$ and zero beyond $4\gamma_1$.
Under the unitary dilation and modulation of the $m$th component,
\[
 v(y)\longmapsto\sqrt a\,e^{\mathrm im(pz-\Omega t)}v(az),\qquad
 \partial_t e^{\mathrm im(pz-\Omega t)}
      =-\mathrm im\Omega e^{\mathrm im(pz-\Omega t)} .
\]
Use the adjoint map on each input. This gives a self-adjoint
$D_{\rm ph}(t)$. Apply $\exp(J_{\rm ph,c}D_{\rm ph})$ in
\eqref{eq:cm-coordinates}, where $J_{\rm ph,c}$ is the branch
Poisson multiplier. Its restriction under modulation is precisely
the unsaturated $J$.

In $|x|\le2\gamma_1$ the intervening cutoffs are one along every
retained path, up to $O(a^{Q_0})$. Indeed expand the resolvents,
logarithm and exponential through degree $n$, with enough angular
centers for every path. A path leaving the larger interval requires
$\max|\zeta_\nu|\gtrsim_{\gamma_1,n}1/a$. Use \eqref{eq:cm-schur}
with extra moments for those tails and convergence of the series
for the remaining orders. The time derivative gives the subtraction
$m\Omega$ in \eqref{eq:sc-array}.

On the outer transition we must still remove the entire term of
degree one. If $N_{\rm ph}=J_{\rm ph,c}D_{\rm ph}$, that term is
\begin{equation}\label{eq:sc-A1}
 A'_1=A_1+(\partial_t N_{\rm ph})_1+[(N_{\rm ph})_1,A_{\rm free}].
\end{equation}
All three terms have labels $\pm1$. In the interior the first
variation of the rotation is off diagonal between $P,Z$, so
$P A'_1 Z=Z A'_1 P=0$ and $P A'_1P=P A_1P$ to the chosen accuracy.
By \eqref{eq:un-gap}, the only small divisors are at the inner
mean and carrier pairs. Apply \eqref{eq:un-N} with the full
\eqref{eq:sc-A1} through the observation region and a wider
exterior interval. Retain $P_R$ on the inner pairs. Outside their
neighborhoods the gap is fixed, including the outer transition.

Inside, this change is block diagonal in $P,Z$. For the next
division two degree-one shifts have even sum, so the degree-two
fundamental is a direct mixed entry. By \eqref{eq:sc-count},
\[
 |A'_{1,\rm mix}|\lesssim a\sqrt{d+|l|},\qquad
 |A'_{2,\rm mix}|\lesssim a^2\sqrt{d+|l|},\qquad
 |N_j|\lesssim a^j/\sqrt{|l|}\quad (|l|\ge d,\ j=1,2).
\]
Use the second paired division of \eqref{eq:sc-divide}, with
outer cutoffs beyond the extraction where $|l|$ is bounded below.
As in \eqref{eq:sc-divide}, interchanging the slots preserves
the paired cutoffs and reverses the sign of the real divisor.
Multiplication by $\mathrm i/\Delta$ therefore preserves
self-adjointness of the Hessian kernel, so the changes are canonical. The differentiated bounds follow as in
\eqref{eq:ref-physical-reduction}.

Let $T_c(t)$ be the resulting transformation including the branch
normalization. On the exterior transition use the same change and
inverse as in \eqref{eq:ex-observation}. After demodulation the
interior $P$ block agrees with the stationary construction to
order $Q_0$ in both directions. A path with one critical endpoint
either stays in the region of exact separation of
Section~\ref{sec:extraction-progress} or requires a discarded
shift. This holds for arbitrary inputs. Indeed
$a/\sqrt d\le a^{1/2}$, and after the free commutator and time
derivative are combined, each generator remainder has an undivided
insertion. At bounded output the conservative flux estimate in
Section~\ref{sec:reference-propagation} puts the derivative on a
bounded frequency.

\emph{A common norm for the different frequency intervals.}
In the center we require the slow $H^1$ norm in
\eqref{eq:sc-propagate}. In the exterior we require the constant
$w_*=a^{-1}$ of \eqref{eq:ex-observation}. A shift by $hp$ should
leave the first weight unchanged. This suggests the periodic
weight and interpolation
\begin{equation}\label{eq:sc-weight}
 v_a(k)=\big(1+a^{-2}\sin^2(\pi k/p)\big)^{1/2},\qquad
 w(k)=v_a(k)^{1-\vartheta(k)}w_*^{\vartheta(k)} .
\end{equation}
Take $\vartheta$ smooth even, zero on a fixed interval containing
all retained paths from critical centers, one outside a larger
interval and between zero and one elsewhere. For $J$ bounding
the retained angular shifts choose
$\|\vartheta'\|_\infty(Jp+1)\le1/4$. With $l=hp+a\zeta$,
$|h|\le J$, $|a\zeta|\le1$, periodicity in \eqref{eq:sc-weight} gives
\begin{equation}\label{eq:sc-ratio}
 \frac{v_a(k+l)}{v_a(k)}\lesssim\langle\zeta\rangle,\qquad
 \frac{w(k+l)}{w(k)}\lesssim a^{-1/4}\langle\zeta\rangle,\qquad
 a^{-1}a^2a^{-1/4}=a^{3/4}.
\end{equation}
The same estimates hold in reverse and with scaled derivatives up
to extra moments, since differentiating the exponent costs at most
$Ca\log(1/a)$. The last product includes the retarded estimate
of \eqref{eq:cm-transverse} and explains the choice of transition
width. For higher terms use $w\le C/a$ only once after composition.
We apply the weight after the canonical changes.

\emph{The three observations.}
Write $b_{u,v}$ for an even smooth cutoff between zero and one,
equal to one on $[-u,u]$ and zero outside $(-v,v)$, $0<u<v$.
For offset $x=k-\iota p$ on the positive branch and $l=k$ on
both mean slots choose
\begin{equation}\label{eq:sc-cut}
 h(x)=b_{1/2,1}(x/\gamma_1),\qquad s(l)=b_{4,6}(l/d).
\end{equation}
Take the same-type coefficients and vacuum extensions equal to the
physical ones through a larger interval, beyond $\gamma_1$ for
the carrier and through $7d$ for the means. Use $s$ in both mixed
entries as in \eqref{eq:sc-edge}, with the hard cutoff one for
$|x|\le\gamma_1$.

For a physical input $z$, set $g=wT_cz$. Let $E_0z$ be $T_cz$
extracted by $(h,s)$, demodulated, dilated and written in real
components and the static coordinates of
Proposition~\ref{prop:centered-quotient}. Absorb the common
physical factor $\sqrt a$ of \eqref{eq:cm-norm} by unitary dilation.
Then
\begin{equation}\label{eq:sc-norm}
 \begin{aligned}
 \|(U,W)\|_{\rm c}&=\|U\|_{H^1_y}+\sqrt{a/R}\sum_j\|W_j\|_{H^1_y},\\
 \|E_0z\|_{\rm c}&\sim\|(hg)_H\|_2+\|(sg)_M\|_2 .
 \end{aligned}
\end{equation}
This equivalence holds also with $q^{\pm1}$, using $q_a^{\pm1}$
before dilation. Indeed
\[
 w(mp+a\eta)\sim\langle\eta\rangle,\qquad
 a w_d(a\eta)\sim\sqrt{a/R}\quad\text{on the mean band}.
\]
The ratios and their first two slow derivatives are bounded on
slightly wider cutoffs. By \eqref{eq:sc-B1} and \eqref{eq:sc-D}
the triangular change of mean and its inverse obey the same bounds.
An $H^1$ weight costs one more profile moment. These equivalences
also apply to critical sources.

For the transverse observation we want the multiplier to be one
where the cutoffs in \eqref{eq:sc-cut} vary. Choose
\begin{equation}\label{eq:sc-t}
 \begin{aligned}
 \mathsf{t}_h(x)&=1-b_{1/4,3/8}(x/\gamma_1),&
 \mathsf{t}_s(l)&=1-b_{5/2,7/2}(l/d),\\
 \mathsf{t}_o(k)&=b_{4,5}(k/M),&
 \mathsf{t}_j(k)&=\mathsf{t}_o(k)\mathsf{t}_s(k)
    \prod_{\iota=\pm1}\mathsf{t}_h(k-\iota p)^{\mathbf 1_{j=+}} .
 \end{aligned}
\end{equation}
On the negative branch omit both hard factors. Denote the branch
multiplier by $\mathsf{t}$ and take $G_T=\mathsf{t}g$. Increase the physical $M$
beyond the entire transition in \eqref{eq:sc-weight}, with all
retained displacements less than $M/8$. Take the compact changes
on a correspondingly wider plateau than $5M$. In particular $\mathsf{t}=1$
on $\operatorname{supp}P_{\mathcal A}$ and all its inverse paths.

Use the exterior variables of Section~\ref{sec:actual-exterior}
for the third observation. Equations \eqref{eq:ex-variables} and
\eqref{eq:annular-observer} give
\begin{equation}\label{eq:sc-high}
 \begin{aligned}
 H_e(z)&=w_*\|\chi_M Z(z)\|_2,\\
 \|\mathbf 1_{|k|\ge7M/2}\widehat g\|_{L^2(d\mu)}
     &\lesssim H_e(z)+C_{Q_0}a^{Q_0}\|z\|_2,\\
 w_*\|q_aP_{\mathcal A}Z(z)\|_2
     &\lesssim\|q_aG_T\|_2+C_{Q_0}a^{Q_0}\|z\|_2 .
 \end{aligned}
\end{equation}
The last line holds also with $q_a=1$. For the second, expand
$T_c$ and the inverse of \eqref{eq:ex-variables} through the
chosen order. Each retained input has $\chi_M=1$, all factors
before $w_*$ are bounded, and inputs below $2M$ require a discarded
shift or order.

\subsubsection{Matching the actions and reconstructing the difference}
\label{sec:sc-match}

The critical estimate is on a quotient. A bound for the physical
evolution also needs the full critical norm of the variable fed
back to the transverse equation. We therefore match the actions
and positions before estimating the error.

Use $P_e,\ell_e,G_e$ from \eqref{eq:ex-columns},
\eqref{eq:ex-actions} and \eqref{eq:ex-lift}. Let $P_m,\ell_m$ be
the two corrected stationary positions and rows in the static
coordinates. Choose consistent constant normalizations including
the unitary dilation. From \eqref{eq:sc-position}--\eqref{eq:sc-repair},
\begin{equation}\label{eq:sc-approx}
 E_0P_e=P_m+O(a^{Q_0}),\qquad \ell_m E_0=\ell_e+O(a^{Q_0}).
\end{equation}
For the row identity, pull the tests back by the adjoint of the
static change and undo the dilation and demodulation. On the
plateaux the transformations agree with the canonical changes on
the array. The complementary parts satisfy \eqref{eq:centered-test}.
Crossing an inner cutoff from a known profile requires slow
frequency $\gtrsim R$, so the remaining errors are arbitrarily
small in every required fixed derivative norm. Duality gives the
row estimate on arbitrary $L^2$ inputs. For columns use the
Poisson images along the same paths. Time differentiation acts on
the finite phases or the residual. For the exact rows and columns
use the field equations and \eqref{eq:un-exact}. This requires
only unweighted bounds on the difference from the preparation.
The corrections in \eqref{eq:sc-pair}--\eqref{eq:sc-repair} are
within the same error.

To impose \eqref{eq:sc-approx} exactly, take hard Gram tests
$\mu_0P_e=I$ as in \eqref{eq:ex-lift} and smooth hard lifts
$\ell_mG_m=I$ using the two independent limiting action rows.
The latter lifts are uniformly bounded in \eqref{eq:sc-norm}.
First correct the columns and then the rows,
\begin{equation}\label{eq:sc-exact}
 \begin{aligned}
 E_1&=E_0+(P_m-E_0P_e)\mu_0,& E_1P_e&=P_m,\\
 E&=E_1+G_m(\ell_e-\ell_mE_1),& EP_e&=P_m,\qquad \ell_mE=\ell_e .
 \end{aligned}
\end{equation}
Indeed $(\ell_e-\ell_mE_1)P_e=0$ by isotropy. For a rank $g\mu$
in $E-E_0$, the change in the generator error is
\[
 (\dot g-A_mg)\mu+g(\dot\mu+\mu L_0),
\]
where $A_m$ is the stationary generator in physical time. Either
the range is small in its generator domain or the smooth input
row is small in the adjoint domain. This holds for the required
time derivatives as well. Fixed polynomial factors, including the
hard $H^1$ derivative, are paid on known tests by increasing the
initial accuracy. The change is consequently a global error of
arbitrarily high order. Differentiating \eqref{eq:sc-exact} gives
\begin{equation}\label{eq:sc-zero}
 \begin{aligned}
 \mathcal D_c&=\dot E+EL_0-A_mE,\\
 \mathcal D_cP_e&=(EP_e)'-A_mP_m=0,\qquad
 \ell_m\mathcal D_c=\ell_e'+\ell_eL_0=0 .
 \end{aligned}
\end{equation}

Let $\mu_m$ take the two orthogonal projection coefficients onto
the hard positions, $\mu_mP_m=I$. In \eqref{eq:ex-lift} use
\begin{equation}\label{eq:sc-z}
 \mu=\mu_m E,\qquad \alpha=\ell_e e,\qquad
 c_*=\mu(e-G_e\alpha),\qquad z=e-G_e\alpha-P_e c_* .
\end{equation}
The argument of \eqref{eq:nonlin-ext-proj} uses only $\mu P_e=I$
and polynomial bounds for $\mu,\dot\mu,L_0^*\mu^*$, which follow
by pullback of the smooth positions. The lifts $G_e$ retain their
hard support. Combining \eqref{eq:sc-exact} and \eqref{eq:sc-z},
\[
 \ell_m Ez=\ell_e z=0,\qquad \mu_m Ez=\mu z=0 .
\]
Thus \eqref{eq:sc-propagate} controls the full norm $\|Ez\|_{\rm c}$
of this representative.

To reconstruct, in either inner interval use $1=\mathsf{t}+(1-\mathsf{t})b$,
$b=h$ or $s$, since $b=1$ on the inner support of $1-\mathsf{t}$.
At other frequencies inside $4M$ we have $\mathsf{t}=1$. Use
\eqref{eq:sc-high} for the outside. The inverses of $w,w_d$
and of the canonical changes are bounded on $L^2$ in this order.
By \eqref{eq:sc-norm} and \eqref{eq:sc-approx}--\eqref{eq:sc-exact},
after absorbing $C_Qa^Q\|z\|_2$ we obtain
\begin{equation}\label{eq:sc-reconstruct}
 \|z\|_2\lesssim_Q\|Ez\|_{\rm c}+\|G_T\|_2+H_e(z),\qquad
 \|\mathsf{t}wT_cP_e\|_{2}\lesssim_Q a^Q .
\end{equation}
For the second bound use \eqref{eq:centered-test} on the
complement, the rapid decay of the Fourier tails of the smooth
profiles beyond the inner cutoffs, and \eqref{eq:outer-columns}
on high harmonics. These errors are measured without spatial
weights.

\subsubsection{Transfer between the critical and transverse frequencies}
\label{sec:sc-transfer}

We measure the failure of each observation to solve its model
equation on an exact tangent solution. In physical time denote
the transverse and exterior maps by $\mathcal T=\mathsf{t}wT_c$ and
$\mathcal H z=w_*\chi_M Z(z)$, respectively. The vacuum generator
on the transverse branches is $A_{\rm v}=-\mathrm iR_j(D_z)$.
In addition to $\mathcal D_c$ from \eqref{eq:sc-zero} we need
\begin{equation}\label{eq:sc-defect}
 \mathcal D_T=\dot{\mathcal T}+\mathcal T L_0-A_{\rm v}\mathcal T,
 \qquad \gamma_I=a^3/\sqrt d .
\end{equation}
The scale $\gamma_I$ is the size of the mixed term at the
boundary of the mean band in Proposition~\ref{prop:interior-edge}.

\begin{proposition}[Two-way transfer for physical inputs]\label{prop:physical-two-way-transfer}
For each fixed $Q>0$ choose the preceding construction to sufficiently
high finite order. On all smooth physical inputs,
\begin{equation}\label{eq:physical-two-way-decomp}
 \begin{aligned}
 \mathcal D_c z&=K_{cT}\mathcal T z+R_c z,\\
 \mathcal D_T z&=K_{Tc}Ez+K_{TT}\mathcal T z+K_{TH}\mathcal H z+R_Tz .
 \end{aligned}
\end{equation}
The time-dependent operators satisfy
\begin{equation}\label{eq:physical-two-way-bounds}
 \begin{aligned}
 \|q^{-1}K_{cT}q_a^{-1}\|_{2\to{\rm c}}
 +\|q_a^{-1}K_{Tc}q^{-1}\|_{{\rm c}\to2}&\le C\gamma_I,\\
 \|q_a^{-1}K_{TT}q_a^{-1}\|_{2\to2}&\le C a^{7/4},\\
 \|q_a^{-1}K_{TH}\|_{2\to2}&\le C a^2,\\
 \|R_c z\|_{\rm c}+\|R_Tz\|_2&\le C_Q a^Q\|z\|_2 .
 \end{aligned}
\end{equation}
Use \eqref{eq:sc-norm} on the ambient critical space and extend
the mean multipliers by slightly wider smooth cutoffs. The weighted
products extend from smooth tests and the discrepancies extend
to physical $L^2$ inputs. The bounds are uniform in $a,t$ on the
reference interval for the fixed construction. The threshold on
$a$ may depend on $B$. Each transverse output may be taken in
the slope region of Lemma~\ref{lem:compact-slope} with the indicated
mean cutout. The identities in \eqref{eq:sc-zero} are exact, and
for $z$ in \eqref{eq:sc-z} the quotient norm controls the full
$\|Ez\|_{\rm c}$ in \eqref{eq:physical-two-way-decomp}.
\end{proposition}

\begin{proof}
Start with $E_0$ and the finite prepared coefficients. On paths of
length at most $n$ meeting the critical intervals impose
\begin{equation}\label{eq:sc-path}
 k_o-k_i=hp+a\sum_\nu\zeta_\nu,\qquad
 |a\zeta_\nu|\le d/(100n),\qquad
 |k_o-k_i-hp|\le d/100 .
\end{equation}
Terms excluded by \eqref{eq:sc-path} cost arbitrary powers of $a$
since $R=a^{-\xi}$. Apply \eqref{eq:cm-schur} with two derivatives
on each exterior Fourier slot. In the interior the ratio in
\eqref{eq:sc-ratio} costs only slow moments. The changes in
\eqref{eq:sc-norm} preserve these estimates with their two
localization weights.

\emph{Two endpoints of the same type.}
Write $b=h$ or $s$ as in \eqref{eq:sc-cut}, and $K_b$ for the
corresponding perturbation in physical time. Since the free part
commutes with $b$ and the stationary coefficients agree through
the extraction,
\[
 [b,K_b](k_o,k_i)=(b(k_o)-b(k_i))K_b(k_o,k_i)
\]
with each argument measured from its own center. If the difference
is nonzero, the input is within $d/100$ of the transition of $b$,
where $\mathsf{t}=1$ by \eqref{eq:sc-t}. In the reverse direction,
\[
 \mathsf{t}K_b g=K_b(\mathsf{t}g)+[\mathsf{t},K_b]g .
\]
The inner transitions of $\mathsf{t}_h,\mathsf{t}_s$ lie strictly inside the plateaux
of $h,s$ respectively, also after \eqref{eq:sc-path}. Thus the
commutator input is available from $E_0z$. Write
$\zeta=\sum_\nu\zeta_\nu$. At the mean edge we need
Proposition~\ref{prop:interior-edge} through $7d$ to account
for shifts of the $6d$ endpoint. Its proof applies unchanged, since
\begin{equation}\label{eq:sc-shift-buffer}
 4d\le |l|\le6d,\quad
 \sum_\nu |a\zeta_\nu|\le d/100
 \quad\Longrightarrow\quad
 3d\le|l+a\zeta|\le7d,\quad w_d(l+a\zeta)=d^{-1/2}.
\end{equation}
Indeed $d+|l+a\zeta|\sim d$ and $w_d$ is constant through $8d$.
Using \eqref{eq:sc-shift-buffer} and \eqref{eq:sc-mean} with the
output Poisson factor gives the two products
\begin{equation}\label{eq:sc-comm}
 \begin{aligned}
 \text{hard}\quad &Ca^2\,a|\zeta|/\gamma_1
                    \lesssim_{\gamma_1}a^3|\zeta|,\\
 \text{mean}\quad &Ca^2d\,a|\zeta|/d\lesssim a^3|\zeta| .
 \end{aligned}
\end{equation}
A scaled derivative on a cutoff costs $O(a/\gamma_1)$ or $O(a/d)$.
Consequently \eqref{eq:sc-comm} holds with $1+|\zeta|$ and extra
moments for the differentiated kernels. Both directions cost
$O(a^3)$, and $K_b(\mathsf{t}g)$ is a transverse self-interaction.

\emph{One mean and one carrier endpoint.}
Apply \eqref{eq:sc-edge} to the mean-from-hard Hessian $C$.
On retained paths to the mean extraction $h=1$. Before multiplying
by the two output Poisson factors we have
\begin{equation}\label{eq:sc-mixed}
 sC-(sC)h=0,\qquad
 hC^*-(C^*s)s=
 \begin{cases}
 C^*(1-s^2),&s\ne0,\\
 hC^*,&|l|\ge6d .
 \end{cases}
\end{equation}
Every nonzero input on the right has $\mathsf{t}_s=1$.
The retained degree-one and degree-two vertices have support
$|l|\le2d$, where \eqref{eq:sc-mixed} vanishes. Both corresponding
transverse output cutoffs vanish there too.

On the transition use Proposition~\ref{prop:interior-edge}.
For $6d\le|l|\lesssim\gamma_1$, repeat \eqref{eq:sc-higher} with
$b'=d+|l|$ at all comparable intermediate means. For each fixed
$n\ge5$,
\[
 \frac{a^3}{\sqrt{b'}}+\frac{a^4}{b'}
 +\sum_{j=5}^n\frac{a^j}{(b')^{(j-1)/2}}
 \lesssim_n\frac{a^3}{\sqrt{b'}}\le\gamma_I .
\]
Here $b'\ge d\ge a$. For the reverse direction, on each input
use $g=bg+(1-b)g$, with its own extractor $b$. The first term
is obtained from $E_0z$ by the inverse static map. The second
uses $\mathsf{t}=1$ on $\operatorname{supp}(1-b)$ in this interval and
costs at most $C\gamma_I\le Ca^2$ on the transverse input.
Each orientation uses its own Poisson factor. By \eqref{eq:sc-S}
no other angular path joins $P$ to $Z$ in this region up to the
chosen accuracy. This proves the first bound of
\eqref{eq:physical-two-way-bounds} for the retained interactions.

\emph{The remaining transverse and high frequencies.}
The removal of \eqref{eq:sc-A1} includes the outer transition.
The other compact transverse entries are $O(a^2)$ before the
weight, by separation on the array and fixed divisors at its edges.
At mean offsets $|l|\gtrsim d$, separate the two types of terms
beyond degree two. A divided mixed vertex and a raw mixed vertex
of total degree three can have like endpoints. This accounts for
the first $a^3$ in the diagonal bound,
\begin{equation}\label{eq:sc-diag-mixed}
 \begin{aligned}
 \text{diagonal}\quad &O(a^3+a^4/|l|)=O(a^2),\\
 \text{mixed}\quad &O(a^3/\sqrt{|l|})=O(a^2).
 \end{aligned}
\end{equation}
Here $d\ge a$. By \eqref{eq:sc-diag-mixed} and
\eqref{eq:sc-ratio} we have
\[
 a^2\sup\frac{w(k_o)}{w(k_i)\langle\zeta\rangle}
 \lesssim a^{7/4},\qquad
 a^2\frac{w(k_o)}{w(k_i)}=a^2
 \quad\text{near the outer transition of }\mathsf{t}_o .
\]
In the first bound the supremum is over retained shifts.
At the outer transition split $g=\mathsf{t}g+(1-\mathsf{t})g$. The second part
is supported there in $|k|\ge4M$, so \eqref{eq:sc-high} supplies
$\mathcal H z$ up to a global error. Use the full $O_M(a^2)$
bound for the commutator with $\mathsf{t}_o$ since angular labels can
differ. Only output localization is used on this high input.

The full transverse discrepancy in \eqref{eq:sc-defect} has a
left factor $\mathsf{t}$ since $[A_{\rm v},\mathsf{t}]=0$. Thus we may apply to
every term a common smooth multiplier equal to one on
$\operatorname{supp}\mathsf{t}$ and supported in
\[
 |k|<6M,\qquad |k|>2d,\qquad
 |k-\iota p|\ge\gamma_1/8\quad\text{on the positive branch}.
\]
Its scaled kernel moments bound it with either one-sided weight.
This puts each term in the region of \eqref{eq:cm-transverse}.

\emph{The global errors.}
Before inserting inverse weights on the retained operators, put
the series and large-shift tails, the error in \eqref{eq:un-exact}
and the finite-rank changes in \eqref{eq:sc-repair} and
\eqref{eq:sc-exact} into $R_c,R_T$. The derivative of a flux falls
on a bounded output frequency or a smooth adjoint row. The same
estimates control $\dot E-\dot E_0$ and the generator compositions
in \eqref{eq:sc-zero}. Increasing $Q_0$ to cover the fixed norm
losses gives the last line of \eqref{eq:physical-two-way-bounds},
including the replacement of $E_0z$ by $Ez$ in the retained terms.
This proves \eqref{eq:physical-two-way-decomp}. The final assertions
follow from \eqref{eq:sc-zero} and \eqref{eq:sc-z}.
\end{proof}

\subsubsection{The weighted estimate on an interval of smooth existence}
\label{sec:sc-prefix}

We apply Section~\ref{sec:sc-transfer} to \eqref{eq:sc-z} on the
interval in \eqref{eq:sc-goal}. Assume for now $s_*\le1$.
There are two different contributions to the time derivative
of the subtracted part. The change in the actions is quadratic.
The motion of the two positions may be linear, but drops out of
the constrained quotient. Indeed, by \eqref{eq:ex-proj},
\begin{equation}\label{eq:sc-source}
 \begin{aligned}
 z_t-L_0z&=F^\circ-P_ec_*',\qquad \alpha'=\ell_e S_e,\\
 F^\circ&=S_e+(L_0G_e-G_e')\alpha-G_e\alpha',\qquad
 S_e=-\partial_z\mathcal N(e),\\
 c_*'&=(\mu'+\mu L_0)z+\mu F^\circ .
 \end{aligned}
\end{equation}
Under $E$, the term $-P_ec_*'$ becomes $-P_mc_*'$.
It vanishes in the quotient. Its transverse image is small by
\eqref{eq:sc-reconstruct}, and \eqref{eq:nonlin-ext-proj}
accounts for it in the exterior.

\emph{The two actions.}
We estimate $\alpha$ without integrating $\alpha'$ over the
whole interval. As in Section~\ref{sec:comparison}, write
$U_i=(\rho_i-1,u_i)$ for $i=0,1$. For $\mathcal I=H_V,P_{\rm tr}$
in \eqref{eq:sc-tests}, conservation and Taylor's formula give
\begin{equation}\label{eq:sc-conservation}
 \begin{aligned}
 \mathcal I(U_1(t))-\mathcal I(U_0(t))
 &=\mathcal I(U_1(0))-\mathcal I(U_0(0)),\\
 \big|\mathcal I(U_1)-\mathcal I(U_0)
      -\langle\nabla\mathcal I(U_0),e\rangle\big|&\lesssim D(t)^2 .
 \end{aligned}
\end{equation}
The functionals are finite after subtraction of the rest terms.
In particular $P_{\rm tr}=\int(\rho-1)u$ and the electric part
of $H_V$ is evaluated at its stationary potential. Spatial cutoff
in the conservation identities and passage to the limit give the
first line for these smooth Sobolev states. The ion Hessians are
bounded in the chosen neighborhood. The electric Hessian is the
positive elliptic inverse of \eqref{eq:cm-hessian}, uniformly
bounded along the segment between the densities. This gives the
second line. By \eqref{eq:ex-actions} the rows $\ell_e$ are fixed
normalized combinations of these two gradients.

\emph{Polynomial losses.}
We record the powers used below so that the choice of $q_0$ in
\eqref{eq:nonlin-boot} precedes both $Q$ and $B$. Constants may
depend on the construction. At every fixed physical order used,
the reference fields and rest-subtracted fluxes are $O(\sqrt a)$
by \eqref{eq:un-exact} and Proposition~\ref{prop:gevrey}.
The largest normalization in \eqref{eq:ex-columns} is $a^{-3/2}$.
The hard Gram inverses are bounded, and for a Gram matrix $G$,
$(G^{-1})'=-G^{-1}G'G^{-1}$ with $\|G'\|\lesssim a^{-2}$.
Consequently
\[
 \begin{aligned}
 \|P_e\|_{H^2}+\|P_e'\|_{H^2}
   +\|\ell_e^*\|_{H^2}+\|(\ell_e^*)'\|_{H^2}&\lesssim a^{-1},\\
 \|G_e\|_{H^2}+\|G_e'\|_{H^2}+\|L_0G_e\|_2&\lesssim a^{-3}.
 \end{aligned}
\]
Norms of matrices of functions are taken column by column.

For a bounded output, \eqref{eq:sc-weight} and \eqref{eq:cm-weight}
give $Ca^{-1}d^{-1/2}\le Ca^{-3/2}$ for $E_0,\mathcal T$ from
physical $L^2$ into their measured norms. A spatial derivative
costs the fixed input frequency on a compact interval. A time
derivative costs a fixed angular frequency, or one differentiated
generator in the convergent exponential. The rows of the finite
rank corrections are smooth with the same bounds after increasing
the accuracy. Since $\mu_m$ is a bounded stationary hard test,
a common upper bound is
\begin{equation}\label{eq:sc-basic}
 \begin{aligned}
 \|E\|_{2\to{\rm c}}+\|E\partial_z\|_{2\to{\rm c}}
  +\|\mathcal T\|_{2\to2}+\|\mathcal T\partial_z\|_{2\to2}
    &\lesssim_Q a^{-4},\\
 \|\mu^*\|_2+\|(\mu^*)'\|_2+\|\partial_z\mu^*\|_2
                 +\|L_0^*\mu^*\|_2&\lesssim_Q a^{-4}.
 \end{aligned}
\end{equation}
Increasing the number of terms changes the fixed frequencies,
and the loss in \eqref{eq:sc-basic} is incurred once for the
composed operator.

Use $a^{-4}$ also for each of the preceding column and row bounds.
First \eqref{eq:sc-z} gives
\begin{equation}\label{eq:sc-rough}
 \begin{aligned}
 |\alpha|&\lesssim a^{-4}D,\qquad |c_*|\lesssim a^{-12}D,\\
 \|P_ec_*+G_e\alpha\|_{H^1}+\|z\|_2&\lesssim a^{-16}D .
 \end{aligned}
\end{equation}
Now use \eqref{eq:sc-conservation} on $\alpha$ and place the
derivative in \eqref{eq:sc-source} on the compact output or the
smooth test. By \eqref{eq:ex-flux-sizes} and \eqref{eq:sc-basic},
\begin{equation}\label{eq:sc-cost}
 \begin{aligned}
 |\alpha|&\lesssim a^{-4}(D_0+D^2),\qquad
                 |\alpha'|\lesssim a^{-4}AD,\\
 |c_*'|&\lesssim a^{-4}\|z\|_2+a^{-8}|\alpha|+a^{-12}AD,\\
 \|EF^\circ\|_{\rm c}+\|\mathcal T F^\circ\|_2
     &\lesssim a^{-12}\big[D_0+(A+D)D\big].
 \end{aligned}
\end{equation}
In the last line the two smooth lifts cost at most $a^{-8}$
before inserting $\alpha,\alpha'$. In \eqref{eq:ex-polarized}
the $H^1$ estimate in \eqref{eq:sc-rough} and boundedness of
$\mathbb K_H$ on $H^1$ give
\[
 w_*^2|\langle\mathbb K_H(P_ec_*+G_e\alpha),S_e\rangle|
 \lesssim a^{-18}AD^2,\qquad
 w_*^2|\mathcal E_\perp-E(z)|\lesssim a^{-2}AD^2 .
\]
Here $E(z)$ is the quadratic exterior energy defined in
\eqref{eq:ex-pullback} with $e=z$. Take the compact, column and exterior estimates
at accuracy at least $Q+64$ to cover the fixed losses in
\eqref{eq:sc-rough}--\eqref{eq:sc-cost}, including the squared
errors. By \eqref{eq:outer-columns} and \eqref{eq:sc-reconstruct}
the remaining column errors, including $\mathcal T P_ec_*'$,
are global tails. Their unweighted bounds suffice.

\emph{Data and integrable sources.}
The weighted suprema and the local spacetime norm required by
\eqref{eq:compact-transfer} are, on $[0,T']$,
\begin{equation}\label{eq:sc-four}
 \begin{aligned}
 C&=\sup\Lambda\|Ez\|_{\rm c},& H&=\sup\Lambda H_e(z),\\
 Z_t&=\sup\Lambda\|\mathcal T z\|_2,&
 Y_t&=\|\Lambda q_a\mathcal T z\|_{L^2_{t,z}},\qquad
 X_*=C+H+Z_t .
 \end{aligned}
\end{equation}
Here $C$ denotes the critical norm. We absorb fixed constants
in $\lesssim$. From \eqref{eq:sc-basic} and \eqref{eq:sc-rough}
the three initial norms cost at most $C_Qa^{-20}D_0$.
A global linear tail costs $C_Qa^QTY$ after integration, and
a squared tail costs $C_Qa^Q(1+T)Y^2$ including both endpoints.
Thus the following quantity bounds the data and the integrated
global sources up to a fixed factor,
\begin{equation}\label{eq:sc-data}
 \begin{aligned}
 D_f={}&a^{-20}D_0+a^{-12}\left(TD_0+
                   \int_0^{T'}\Lambda(A+D)D\,dt\right)\\
 &+a^{-9}\left(\int_0^{T'}\Lambda^2AD^2\,dt+
                         \sup_{[0,T']}\Lambda^2AD^2\right)^{1/2}\\
 &+\big(a^QT+a^{Q/2}\sqrt{1+T}\big)Y .
 \end{aligned}
\end{equation}
The square root comes from the exterior energy. A remote source
in the transverse equation uses the homogeneous observation bound
on each translated interval and Minkowski's inequality. This
costs $O(a^{-1/2})$ times its weighted $L^1_tL^2_z$ norm and
requires no inverse spatial weight on the source.

\emph{The three coupled estimates.}
Apply Proposition~\ref{prop:physical-two-way-transfer} to
\eqref{eq:sc-source}. By \eqref{eq:physical-two-way-decomp},
\[
 \begin{aligned}
 (\partial_t-A_m)Ez&=\mathcal D_c z+EF^\circ-P_mc_*',\\
 (\partial_t-A_{\rm v})\mathcal T z
   &=\mathcal D_Tz+\mathcal T(F^\circ-P_ec_*').
 \end{aligned}
\]
Use the common wider transverse cutoff on all summands, including
$R_Tz$ and the projected forces. By \eqref{eq:cm-transverse}
the homogeneous, dual and retarded constants are respectively
$O(a^{-1/2}),O(a^{-1/2}),O(a^{-1})$. The positive damping from
$\Lambda$ preserves these bounds. The localized terms in
\eqref{eq:physical-two-way-bounds} thus give
\begin{equation}\label{eq:sc-feedback}
 \begin{aligned}
 Y_t&\lesssim a^{-1/2}D_f+
 a^{-1}\big[\sqrt T(\gamma_I C+a^2 H)+a^{7/4}Y_t\big],\\
 Z_t&\lesssim D_f+
 a^{-1/2}\big[\sqrt T(\gamma_I C+a^2 H)+a^{7/4}Y_t\big],\\
 C&\lesssim D_f+\gamma_I\sqrt T\,Y_t .
 \end{aligned}
\end{equation}
For the last line apply \eqref{eq:sc-propagate} and Cauchy--Schwarz
in time. By \eqref{eq:sc-zero} the total forcing has zero action.
Project each term by $I-G_m\ell_m$ if necessary. This map is
uniformly bounded by \eqref{eq:sc-null} and \eqref{eq:sc-scale},
since the mean row costs $Ca\|qW\|_2$ and the hard rows and lifts
are bounded. We use $\mu_m Ez=0$ at observation time.

By \eqref{eq:sc-ratio}, absorb $O(a^{3/4})Y_t$ in the first line
of \eqref{eq:sc-feedback}. In the second line keep the full
interpolation loss. Substitution gives
\[
 a^{5/4}Y_t\lesssim
 a^{3/4}D_f+a^{9/4}\sqrt T H+\gamma_I a^{1/4}\sqrt T C ,
\]
each term bounded by the corresponding direct term there.

For the exterior, differentiate $\Lambda^2 w_*^2\mathcal E_\perp$.
By \eqref{eq:ex-strain}, \eqref{eq:ext-end} and \eqref{eq:ext-diff},
the coefficient on the normalized leading quadratic form is at most
\begin{equation}\label{eq:sc-damp}
 \lambda-2\beta\lambda+C_{\rm ext}a^3/M+O_M(a^4+a\lambda)
 \le-\tfrac14(2\beta-1)\lambda .
\end{equation}
Here $C_{\rm ext}$ is independent of $M$. First take
$C_{\rm ext}a^3/M<(2\beta-1)\lambda/2$ at the fixed
detuning, then take $a$ small. This includes the relative $O(a)$
high-frequency correction from the endpoints. For the annular
terms use both versions of \eqref{eq:sc-high}. Up to fixed constants,
the endpoint, damping and derivative contributions are bounded
respectively by
\[
 a Z_t^2,\qquad a\lambda T Z_t^2,\qquad a^3Y_t^2 .
\]
Use \eqref{eq:nonlin-ext-proj} and \eqref{eq:sc-data} for the
remaining terms. Integrating with \eqref{eq:sc-damp} gives
\begin{equation}\label{eq:sc-H}
 H^2\lesssim D_f^2+a(1+\lambda T)Z_t^2+a^3Y_t^2 .
\end{equation}
Thus \eqref{eq:sc-feedback} and \eqref{eq:sc-H} give
\eqref{eq:compact-transfer} with data $D_f$ and the permitted
endpoint coefficient. Since
$a(1+\lambda T)(1+\log(1/a))=o(1)$,
Proposition~\ref{prop:compact-transfer} gives
\[
 X_*\lesssim_B(1+\sqrt{\log(1/a)})D_f .
\]

\emph{Recovering the positions.}
By \eqref{eq:sc-goal},
$\sup\Lambda(A+D)D\le s_*Y$ and
$\sup\Lambda^2AD^2\le s_*Y^2$. Use $s_*\le1$,
$T\lesssim_B a^{-4}$ on the data term and
$1+\sqrt{\log(1/a)}\lesssim a^{-1}$ in \eqref{eq:sc-data}.
We obtain
\begin{equation}\label{eq:sc-stable}
 X_*\le C_{B,Q}a^{-25}
 \left[D_0+(1+T)\left(\sqrt{s_*}+a^{Q/2}\right)Y\right].
\end{equation}
With the estimate on $X_*$ available, integrate the position equation
using \eqref{eq:sc-cost}. By \eqref{eq:sc-reconstruct} and
\eqref{eq:sc-four},
\[
 \begin{aligned}
 \sup\Lambda\|z\|_2&\lesssim_Q X_*,
 &\sup\Lambda|\alpha|&\lesssim a^{-4}(D_0+s_*Y),\\
 \int_0^t\frac{\Lambda(t)}{\Lambda(s)}\,ds
 &=\frac{1-e^{-\beta\lambda t}}{\beta\lambda}\lesssim a^{-3}.
 \end{aligned}
\]
Using $|c_*(0)|\lesssim a^{-12}D_0$ and \eqref{eq:sc-z} yields
\begin{equation}\label{eq:sc-total}
 \begin{aligned}
 \sup\Lambda |c_*|&\lesssim_Q a^{-12}D_0
          +a^{-3}\big[a^{-4}X_*+a^{-12}(D_0+s_*Y)\big],\\
 Y&\le C_{B,Q}a^{-19}\big[D_0+X_*+s_*Y\big].
 \end{aligned}
\end{equation}
The product of the losses in \eqref{eq:sc-stable} and
\eqref{eq:sc-total} costs $a^{-2(25+19)}=a^{-88}$ after squaring.
Since $s_*^2\le s_*$, a sufficient common exponent is $q_0=100$.
We have proved
\begin{equation}\label{eq:physical-prefix-loss}
 Y^2\le C_{B,Q}a^{-q_0}D_0^2+
 C_{B,Q}(1+T)^2\big(a^{-q_0}s_*+a^{Q-q_0}\big)Y^2 .
\end{equation}
For $Q>q_0+10$ absorb the last term by \eqref{eq:ex-tail}.
This proves \eqref{eq:nonlin-boot}. By \eqref{eq:nonlin-parameters}
and \eqref{eq:nonlin-absorption}, the continuity argument of
Section~\ref{sec:comparison} improves both the bound on $Y$ and
$s_*\le1$ for the prescribed seed. Thus \eqref{eq:conditional-weight}
holds on every smooth interval of the required kind.
\section{Proof of compressive instability}\label{sec:conclusion}

Theorem~\ref{thm:conditional} reduces Theorem~\ref{thm:breaking}
to the reference bounds \eqref{eq:break-reference}--\eqref{eq:break-tube}
and the difference estimate \eqref{eq:conditional-weight}.
Theorem~\ref{thm:exact-reference} gives the former for each fixed
$B$. Section~\ref{sec:sc-prefix} gives the latter provided the
parameters satisfy \eqref{eq:nonlin-parameters}. The remaining
point is to choose the width and slope of the perturbation so that
its initial Sobolev norm is small and its compression is sufficient
to force breakdown before $T$.

\begin{proof}[Proof of Theorem~\ref{thm:breaking}]
Fix $c>0$, $s>5/2$, an integer $m\ge\max\{5,s\}$,
$1/2<\beta<1$ and $0<\xi<1/9$. Use the compressive detuning in
\eqref{eq:packet-rate}. We return to the physical time convention
of \eqref{eq:break-time},
\begin{equation}\label{eq:finish-time}
 \lambda=\lambda_0a^3,\qquad r(t)=e^{-\lambda t},\qquad
 r(T)=j=a^B,\qquad T=\frac B{\lambda_0a^3}\log(1/a).
\end{equation}
By \eqref{eq:un-exact}, \eqref{eq:pump-jac} and
\eqref{eq:packet-label} the exact solution with the prepared data
satisfies
\begin{equation}\label{eq:finish-ref}
 \begin{aligned}
 \|(n_0,u_0)(0)\|_m&\lesssim\sqrt a,&
 \sup_{t\le T}\|(n_0,u_0)(t)\|_{W^{2,\infty}}&\lesssim a,\\
 J_0(t,\alpha)&\sim r(t),&
 |\partial_\alpha\log Y_0(t,\alpha)|&\lesssim a
 \quad (|\alpha-\alpha_0|<d_0).
 \end{aligned}
\end{equation}
The decay in Proposition~\ref{prop:gevrey} and the error in
\eqref{eq:un-exact} give the remaining bound in \eqref{eq:break-reference},
\[
 |R_{0,-,x}(t,x)|\lesssim a\langle a(x-Vt)\rangle^{-2}+e^{-b'/a}.
\] Thus we may use $L=0$ in
\eqref{eq:break-tube} for every fixed $B$. If the operators of
Section~\ref{sec:global-extraction} require higher reference norms,
apply \eqref{eq:un-exact} at the larger fixed order. Uniqueness
gives the same reference solution.

\emph{Choosing the width and the compression time.}
The loss $q_0$ in \eqref{eq:physical-prefix-loss} is independent
of $B$ and the accuracy $Q$. To absorb the global errors by
\eqref{eq:ex-tail} and leave room for the estimate on the perturbed
ray in \eqref{eq:conditional-ray-loss}, fix in order
\begin{equation}\label{eq:finish-order}
 q_0=100,\qquad Q>q_0+10,\qquad P>q_0/2+1,\qquad
 D>\max\{2P+10,L,3\}.
\end{equation}
Here $D$ denotes the exponent in $N=a^{-D}$, and we again use
$d(t)$ for the physical norm in \eqref{eq:break-norms}.
By \eqref{eq:break-scales}, the slope required by
\eqref{eq:break-gain} fixes the amplitude $E$ once $N$ is chosen.
The two costs are therefore
\begin{equation}\label{eq:finish-powers}
 \begin{aligned}
 EN^{m-1/2}&=K\lambda_0a^{3+2B-(m-3/2)D},\\
 a^{-P}EN^{-1/2}j^{-\beta}
 &=K\lambda_0a^{3+(2-\beta)B+3D/2-P}
   =K\lambda_0a^{\kappa_B}.
 \end{aligned}
\end{equation}
The first must be $o(\sqrt a)$ in \eqref{eq:break-cost}.
For the second, \eqref{eq:break-amplitude} raises the bound to
the power $2/3$ before it is multiplied by $a^{-q_0}(1+T)^2$.
Thus we require
\[
 3+2B-(m-3/2)D>\tfrac12,\qquad
 \tfrac23\kappa_B>q_0+6 .
\]
For $D$ in \eqref{eq:finish-order}, choose $B$ sufficiently large
for Theorem~\ref{thm:conditional} and satisfying
\begin{equation}\label{eq:finish-B}
 B>\max\left\{0,\ \frac{(m-3/2)D-5/2}{2},\
       \frac{\tfrac32(q_0+6)-3-\tfrac32D+P}{2-\beta}\right\}.
\end{equation}
This is possible since $\beta<1$. Equations
\eqref{eq:finish-order} and \eqref{eq:finish-B} give
\eqref{eq:conditional-seed-budget} and \eqref{eq:nonlin-parameters}.

\emph{The physical data and the difference estimate.}
Choose $K$ with $k_0K>8$, where $k_0$ in \eqref{eq:break-kappa}
depends only on the reference bounds and the fixed neighborhood.
Keep $K$ fixed as $a$ decreases. For the function $H$ of
\eqref{eq:break-seed}, put $g_{\rm seed}=K\lambda j^2$ and
$E=g_{\rm seed}/N$. Inverting \eqref{eq:break-difference} at
$t=0$ gives the smooth data
\begin{equation}\label{eq:finish-data}
 \begin{aligned}
 w_+(0,x)&=m_0(0,\alpha_0)E H(N(x-\alpha_0)),\qquad w_-(0,x)=0,\\
 \rho_{\rm in}(x)&=\rho_0(0,x)\exp\!\big(w_+(0,x)/(2c)\big)>0,\\
 u_{\rm in}(x)&=u_0(0,x)+\tfrac12w_+(0,x).
 \end{aligned}
\end{equation}
The initial compression increment is $K\lambda j^2$ by
\eqref{eq:break-initial-slope}. Equations \eqref{eq:finish-ref},
\eqref{eq:finish-powers} and \eqref{eq:break-cost} give
\[
 \|(\rho_{\rm in}-1,u_{\rm in})\|_s
 \le C\sqrt a+C_K EN^{m-1/2}\le C'\sqrt a .
\]
For the solution from \eqref{eq:finish-data}, apply
\eqref{eq:physical-prefix-loss} on each smooth $[0,T']$ on which
$A\le\eta_0$. By \eqref{eq:ex-tail} and \eqref{eq:nonlin-absorption}
the continuity argument gives
\begin{equation}\label{eq:finish-d}
 \sup_{0\le t\le T'}r(t)^\beta d(t)
 \lesssim_{B,D,m,K} a^{-q_0/2}d(0)
 \lesssim_{B,D,m,K} a^{-P}EN^{-1/2}.
\end{equation}
By \eqref{eq:break-amplitude} and \eqref{eq:break-small},
$\sup A\lesssim a^{2\kappa_B/3}<\eta_0/2$ for small $a$.
Thus \eqref{eq:finish-d} verifies the third hypothesis without
assuming smooth existence of the perturbed solution up to $T$.

\emph{Breakdown and the time bound.}
Theorem~\ref{thm:conditional} now applies. More explicitly,
\eqref{eq:break-forcing}--\eqref{eq:break-deadline} give, once
$j^2+8/(k_0K)<1$,
\begin{equation}\label{eq:finish-bound}
 0<T_{\max}\le\frac1{2\lambda}
 \log\left(1+\frac8{k_0Kj^2}\right)
 <\frac1{2\lambda}\log(j^{-2})=T .
\end{equation}
This is an upper bound on the first singular time. The first
singularity could occur on another characteristic. By
\eqref{eq:break-near}, \eqref{eq:break-onesided} and
\eqref{eq:break-continue},
\[
 \begin{aligned}
 \sup_{t<T_{\max}}\|(n_1,u_1)(t)\|_\infty
 &\lesssim a+a^{2\kappa_B/3}=o(1),\\
 \liminf_{t\uparrow T_{\max}}\inf_x R_{1,\pm,x}(t,x)
 &=-\infty\quad\text{for at least one sign},\\
 \limsup_{t\uparrow T_{\max}}\|(n_1,u_1)(t)\|_s&=\infty .
 \end{aligned}
\]
In particular the density stays bounded away from zero, and
continuity gives passage through every prescribed fixed Sobolev
size above the initial one while the solution is classical.

Finally take $a=(\delta/(2C'))^2$. With all auxiliary choices
fixed in terms of $c,s$, \eqref{eq:finish-time} and
\eqref{eq:finish-bound} yield
\[
 \|(\rho_{\rm in}-1,u_{\rm in})\|_s\le\delta,\qquad
 T_{\max}<\frac B{\lambda_0}a^{-3}\log(1/a)
 \lesssim_{c,s}\mathcal L(\delta).
\]
This proves Theorem~\ref{thm:breaking} for every $s>5/2$.
For $s\ge4$, Theorem~\ref{thm:lifespan} applies to the same data,
and hence
\begin{equation}\label{eq:finish-sharp}
 b_{c,s}\mathcal L(\delta)\le \mathcal T_s(\delta)
 \le T_{\max}\le C_{c,s}\mathcal L(\delta).
 \qedhere
\end{equation}
\end{proof}

\begin{remark}[The perturbation alone]\label{rem:seed-alone}
What happens if we keep the perturbation in \eqref{eq:finish-data}
and remove the carrier? Keep $w=w_+(0,\cdot)$ exactly as prescribed
there, and take the constant state as reference. Inverting
$R_{+,\rm in}=w$, $R_{-,\rm in}=0$ gives
\begin{equation}\label{eq:seed-alone-data}
 \rho_{\rm in}^{\rm seed}=e^{w/(2c)},\qquad
 u_{\rm in}^{\rm seed}=\tfrac12 w,\qquad
 \varepsilon_4=\|(\rho_{\rm in}^{\rm seed}-1,u_{\rm in}^{\rm seed})\|_4 .
\end{equation}
The potential is determined by \eqref{eq:ep}. The scaling of
$H(N(\cdot-\alpha_0))$ and \eqref{eq:finish-powers}--\eqref{eq:finish-B}
give, since $m\ge5$,
\begin{equation}\label{eq:seed-alone-size}
 \varepsilon_4\lesssim EN^{7/2}
 =N^{4-m}\big(EN^{m-1/2}\big)=o(\sqrt a)=o(\delta).
\end{equation}
We can therefore use Theorem~\ref{thm:lifespan} at regularity $4$
even when the prescribed $s$ in Theorem~\ref{thm:breaking} lies
between $5/2$ and $4$. Denoting the lifespan of
\eqref{eq:seed-alone-data} by $T_{\max}^{\rm seed}$, we obtain
\begin{equation}\label{eq:seed-alone-time}
 \frac{T_{\max}^{\rm seed}}{\mathcal L(\delta)}
 \ge b_{c,4}\frac{\mathcal L(\varepsilon_4)}{\mathcal L(\delta)}
 =b_{c,4}\left(\frac{\delta}{\varepsilon_4}\right)^6
   \frac{\log(1/\varepsilon_4)}{\log(1/\delta)}
 \longrightarrow\infty .
\end{equation}
The carrier alone is smooth through $T$ by
Theorem~\ref{thm:exact-reference}. Yet \eqref{eq:finish-bound}
gives $T_{\max}<T\sim\mathcal L(\delta)$ for the two together.

The characteristic calculation explains the difference. For the
constant reference, $X_0(t,\alpha)=\alpha+ct$ and $J_0=1$.
The factor in \eqref{eq:break-amplification} is then one.
With the carrier, $J_0\sim r$ and \eqref{eq:break-gain-comparison}
gives
\[
 g_{\rm seed}T=o(1),\qquad
 g_{\rm seed}\int_0^T r(t)^{-2}\,dt=\tfrac K2(1-j^2).
\]
Only the second quantity can be made large by choosing $K$ fixed
and large before taking $a$ small.

Even increasing the amplitude to use the full $H^s$ budget at the
same width does not produce breakdown on this time scale. Indeed,
replace $w$ in \eqref{eq:seed-alone-data} by
$\widetilde E H(N(\cdot-\alpha_0))$ and denote the resulting pair
of initial perturbations by $\widetilde U_0$. The velocity component
and the $H^2$ composition bound give
\[
 \|\widetilde U_0\|_s\le\delta
 \ \Longrightarrow\
 |\widetilde E|N^{s-1/2}\lesssim\delta
 \ \Longrightarrow\
 \|\widetilde U_0\|_{H^2\times H^2}\lesssim\delta N^{2-s}.
\]
By \eqref{eq:finish-time} and \eqref{eq:finish-order},
\[
 T\delta N^{2-s}\lesssim
 a^{D(s-2)-5/2}\log(1/a)=o(1).
\]
Thus \eqref{eq:elementary-lifespan} at regularity $2$ already
gives $T_{\max}(\widetilde U_0)/T\to\infty$. These comparisons
leave open whether the perturbation by itself ever breaks down.
\end{remark}
\addtocontents{toc}{\protect\par\protect\addvspace{.55\protect\baselineskip}}
\appendix
\section{Compression and Sobolev norms at lower regularity}\label{app:low}
Throughout this appendix $c>0$ is fixed. We first construct data with
short classical lifespan and then estimate the norm during compression.
We use the characteristic equation and the conserved relative energy
from \cite{BCK}. The bounds in terms of the physical Sobolev size,
the endpoint argument in characteristic coordinates and the assertion
of norm inflation are derived below.

\subsection{Concentrated data for \texorpdfstring{\(3/2<s<5/2\)}{3/2 < s < 5/2}}
Fix a real \(f\in C_c^\infty((-1,1))\) with \(\min f'=-1\). Take
\[
 \rho_0=1,\qquad u_0(x)=Af(Nx),\qquad
 A=L N^{-2},\qquad G=AN,\qquad G^2=LA .
\]
There is a fixed \(L=L(c,f)>0\) such that for all sufficiently large
\(N\) the maximal classical lifespan satisfies
\[
 T_{\max}\sim G^{-1},\qquad
 \delta_N:=\|(\rho_0-1,u_0)\|_{H^s\times H^s}
          \sim A N^{s-1/2},\qquad
 T_{\max}\sim \delta_N^{-1/(5/2-s)} .
\]
The norm comparison follows by Fourier scaling. All the initial
perturbations have support in \([-1,1]\).

Write \(R_\pm=u\pm c\log\rho\), \(\mu=\sqrt{\rho}\),
\(g_\pm=-R_{\pm,x}/\mu\) and \(D_\pm=\partial_t+(u\pm c)\partial_x\).
The characteristic identity and conserved energy of \cite{BCK} give
\[
 D_\pm g_\pm=\tfrac12\mu g_\pm^2+F,\qquad
 F=\mu^{-1}(e^\phi-\rho),
\]
\begin{equation}
 \label{eq:low-energy}\mathcal H(t)=\int_{\mathbb R}
 \left[\tfrac12\rho u^2+c^2(\rho\log\rho-\rho+1)
       +\tfrac12\phi_x^2+(\phi-1)e^\phi+1\right]\,dx
 =\mathcal H(0)=\frac{A^2}{2N}\|f\|_2^2 .
\end{equation}
We estimate the forcing throughout the smooth lifespan. Suppose
\(M(t):=\max_\pm\|R_\pm(t)\|_\infty\le K A\) on a time interval
starting at zero, with \(K>\|f\|_\infty\) to be fixed. Once \(KA\)
is small, \(1/2\le\mu\le2\). The elliptic maximum principle gives
\(\inf_x\rho\le e^{\phi(x)}\le\sup_x\rho\), hence
\(\|F\|_\infty\le C_c K A\). If \(L\ge K\), the Riccati right-hand
side is nonnegative at \(g_\pm=-C_0G\) for a sufficiently large
\(C_0=C_0(c,f)>\|f'\|_\infty\). Since \(g_\pm(0,x)=-G f'(Nx)\),
comparison gives \(g_\pm\ge-C_0G\), or \(R_{\pm,x}\le 2C_0G\).
The energy controls
\(\|R_\pm\|_2^2\le C_{c,f}A^2/N\) on this density range.

For a real \(v\in L^2\) with \(v_x\le b\), \(b>0\), one has
\(\|v\|_\infty^3\le 3b\|v\|_2^2\). At a point with \(v(x)>0\),
integrate \((v(x)-by)^2\) for \(0\le y\le v(x)/b\) to the left
of \(x\). For a negative value integrate to the right.
Applied to \(R_\pm\), this gives
\[
 M(t)^3\le C_{c,f}G A^2/N=C_{c,f}A^3 .
\]
We may therefore fix \(K\) so large that \(M(t)\le KA/2\), then
fix \(L\ge K\) and take \(N\) large. Continuity closes the estimate
throughout the smooth lifespan.

Choose \(L\) also large enough that \(C_c K A\le G^2/8\).
Along the plus characteristic issued from a point where
\(f'(Nx)=-1\), one has \(g_+(0)=G\) and \(D_+g_+\ge g_+^2/8\)
as long as \(g_+\ge G\). Thus \(T_{\max}\le8/G\).
Conversely, the same equations and \(\|F\|_\infty\lesssim G^2\)
bound \(|g_\pm|\) by \(C G\) on each smooth prefix of
\([0,c_0/G]\) for some \(c_0=c_0(c,f)>0\), by comparison with
\(y'=C(y^2+G^2)\).
The density bounds and the classical continuation criterion give
\(T_{\max}\ge c_0/G\). At breakdown a first spatial derivative
is unbounded, so \(H^s(\mathbb R)\hookrightarrow W^{1,\infty}(\mathbb R)\)
gives \(\limsup_{t\uparrow T_{\max}}\|(\rho(t)-1,u(t))\|_{H^s\times H^s}
=\infty\).

In particular, \(T_{\max}\delta_N^2\to0\) for \(3/2<s<2\).
At \(s=2\) these examples break on the quadratic time scale.
For \(2<s<5/2\) their lifespan is longer than \(\delta_N^{-2}\).

\subsection{Arbitrarily short lifespan and norm divergence}
\label{app:fast}
We choose initial data whose slope is large in just one characteristic
family. There is a sequence of smooth perturbations supported in a fixed
compact interval such that
\[
 \|(\rho_0-1,u_0)\|_{3/2}\longrightarrow 0,\qquad T_{\max}\longrightarrow0,
 \qquad \lim_{t\uparrow T_{\max}}\|u(t)\|_{H^{5/6}}=\infty
\]
for each member of the sequence. By Sobolev inclusion the same data
give short-time norm divergence at every $5/6\le s\le3/2$.

\paragraph{Initial data and characteristic bounds.}
Write $w=R_+$ and $z=R_-$. Choose a real Schwartz function $v$
with Fourier support in $1<|k|<3/2$, $v(0)=0$ and $v'(0)=-1$.
Such a function is obtained by normalizing an odd function with
smooth Fourier transform on these bands.
Choose a smooth cutoff $\chi$ supported in $[-1,1]$ and equal to one
near zero. For an integer $J\to\infty$, set
\[
 w(0,x)=J^{-3/4}\chi(x)\sum_{j=1}^J 2^{-j}v(2^j x),\qquad z(0,x)=0 .
\]
The frequency supports before multiplication by $\chi$ are disjoint.
Each summand has bounded $H^{3/2}$ norm, so
$\|w(0)\|_{H^{3/2}}\le C J^{-1/4}$. Also
$\|w(0)\|_\infty\le C J^{-3/4}$ and $w_x(0,0)=-J^{1/4}$.
The physical data are $u_0=w(0)/2$ and $\rho_0=\exp(w(0)/(2c))$;
Sobolev composition gives the claimed smallness.

For $0\le t<\min(1,T_{\max})$, put
\[
 M(t)=\max\{\|w(t)\|_\infty,\|z(t)\|_\infty\},\qquad M_0=M(0).
\]
While $M$ is small, the elliptic maximum principle and the equation
give $\|\phi\|_\infty+\|\phi_{xx}\|_\infty\le C_c M$.
Taylor's formula then yields $\|\phi_x\|_\infty\le C_c M$.
Integrating $D_+w=D_-z=-\phi_x$ shows $M(t)\le M_0 e^{C_ct}$
and closes this bound for large $J$. In particular, $\mu=\sqrt\rho$
stays uniformly near one and $|F|=|\phi_{xx}/\mu|\le C M_0$.
Since $g_-(0)=0$, comparison with $y'=C(y^2+M_0)$ bounds
$|g_-|$ and hence $|z_x|$ on this interval. For each fixed datum,
$g_+$ has a finite lower barrier, by its Riccati equation. Thus
$w_x$ is bounded above. On the plus ray issued from zero,
$g_+(0,0)=J^{1/4}$, and $D_+g_+\ge g_+^2/8$ while $g_+\ge J^{1/4}$.
Hence $T_{\max}\le 8J^{-1/4}<1$ for large $J$.
The continuation criterion used in Section~\ref{sec:compression}
now forces unbounded negative $w_x$. The following estimate translates
that compression into divergence of the velocity norm.

\paragraph{Divergence of the velocity norm at \(s=5/6\).}
Let \((\rho,u,\phi)\) be a smooth solution of the isothermal Euler--Poisson
system on \(\mathbb R\times[0,T)\), with \(T<\infty\), sound speed \(c>0\),
and \(\phi_{xx}=e^\phi-\rho\). Put
\[
  w=u+c\log\rho,\qquad z=u-c\log\rho,\qquad \mu=\sqrt\rho,
  \qquad D_\pm=\partial_t+(u\pm c)\partial_x .
\]
Assume that the initial functions \(w,z\) have bounded derivatives through
order three, and that \(\rho,\rho^{-1},u,\phi,z_x\) and the positive part
of \(w_x\) are bounded on this time interval. Set
\(M(t)=\sup_x(-w_x(t,x))_+\). There are constants \(b>0\) and \(B<\infty\),
depending only on these bounds, \(c\) and \(T\), such that
\begin{equation}
  \|u(t)\|_{H^{5/6}(\mathbb R)}^2
     \ge b\log(1+M(t))-B .                           \label{eq:cusp-sob-lower}
\end{equation}
Consequently, if \(M\) is unbounded as \(t\uparrow T\), then the physical
norm \(\|(\rho(t)-1,u(t))\|_s\) tends to infinity for every
\(s\ge 5/6\).

\emph{Proof.}
The equations give \(D_+w=D_-z=-\phi_x\), together with
\(D_+\log\rho=-z_x\) and \(D_-\log\rho=-w_x\).
The Poisson equation bounds \(\phi_{xx}\), and boundedness of \(\phi\) and
\(\phi_{xx}\) bounds \(\phi_x\) by Taylor's formula over a unit interval.
Along any minus characteristic \(\gamma\), integration of
\(D_-w=-2c w_x-\phi_x\) bounds the signed integral of \(w_x\).
Since the positive part of \(w_x\) is bounded, this gives
\[
 \sup_{t<T,\gamma}\int_0^t |w_x(\sigma,\gamma(\sigma))|\,d\sigma<\infty .
\]
The normalized derivative \(p=z_x/\mu\) satisfies
\[
  D_-p=-\tfrac12\mu p^2-\phi_{xx}/\mu,qquad
  D_-p_x=-(u_x+\mu p)p_x
            -\tfrac12\mu_xp^2-\partial_x(\phi_{xx}/\mu).
\]
Here \(p\) is bounded by hypothesis. The identity
\(\rho_x=\rho(w_x-z_x)/(2c)\) and the differentiated Poisson equation
\(\phi_{xxx}=e^\phi\phi_x-\rho_x\) bound the coefficient of \(p_x\) and
the inhomogeneous terms by \(C(1+|w_x|)\). Gronwall's inequality along
the minus characteristics yields
\begin{equation}
  \|p_x(t)\|_\infty\le C,\qquad |z_{xx}(t,x)|\le C(1+|w_x(t,x)|).
                                                        \label{eq:cusp-zxx}
\end{equation}

Let \(X_t=u(t,X)+c\), \(X(0,a)=a\), be the plus characteristic map and
write \(f^\sharp(t,a)=f(t,X(t,a))\). Set \(J=X_a>0\),
\(Y=\mu^\sharp J\) and \(Q=\partial_a w^\sharp\). Direct differentiation
gives the linear system
\begin{equation}
  Y_t=\tfrac12\mu^\sharp Q,\qquad
  Q_t=-(\phi_{xx}/\mu)^\sharp Y .                       \label{eq:cusp-JQ}
\end{equation}
Its coefficient matrix is uniformly bounded. Gronwall's inequality,
applied forward and backward on \([0,t]\), gives
\[
  0<c_0\le |(Y,Q)(t,a)|\le C_0 .
\]
The lower bound follows from \(Y(0,a)=\sqrt{\rho(0,a)}\).

We next show \(\|\partial_a^j(Y,Q)\|_\infty\le C\) for \(j=1,2\),
uniformly for \(t<T\). Initially these derivatives are bounded. Since
\(J=Y/\mu^\sharp\), both \(J\) and
\(\partial_a z^\sharp=z_x^\sharp J\) are bounded. The identities
\[
  \mu^\sharp=\exp\big((w^\sharp-z^\sharp)/(4c)\big),\qquad
  \phi_{xx}^\sharp=e^{\phi^\sharp}-(\mu^\sharp)^2
\]
and \(\partial_a\phi^\sharp=\phi_x^\sharp J\) therefore bound the first
label derivatives of both coefficients in \eqref{eq:cusp-JQ}.
Differentiation of that system and Gronwall's inequality bound \(Y_a,Q_a\)
and hence \(J_a\). For the second derivatives, \eqref{eq:cusp-zxx} gives
\[
  |z_{xx}^\sharp|J^2\le C(J^2+|Q|J),\qquad
  \partial_a^2 z^\sharp=z_{xx}^\sharp J^2+z_x^\sharp J_a .
\]
Also \(\partial_a^2w^\sharp=Q_a\) and
\(\partial_a^2\phi^\sharp=\phi_{xx}^\sharp J^2+\phi_x^\sharp J_a\)
are bounded. The same two coefficient identities now bound their second
label derivatives. A second differentiation of \eqref{eq:cusp-JQ}
proves the asserted bound.

Fix \(t<T\) with \(M(t)\) sufficiently large and choose \(a_0\) with
\(-w_x^\sharp(t,a_0)\ge M(t)/2\). Write \(m=Y(t,a_0)\).
Since \(w_x^\sharp=\mu^\sharp Q/Y\), we have \(0<m\le C/M(t)\) and
\(Q(t,a_0)\le-c_0/2\) when \(M(t)\) is large enough.
The uniform bound on \(Q_a\) gives \(Q(t,a)\le-c_0/4\) for
\(a_0\le a\le a_0+d\), with \(d>0\) independent of \(t\).
Nonnegativity of \(Y\) on the whole label line and its uniform second
derivative bound imply \(|Y_a(t,a_0)|^2\le 2\|Y_{aa}\|_\infty m\),
by Taylor's formula. Thus
\[
  Y(t,a_0+h)\le C(m+h^2),\qquad 0\le h\le d .
\]
For each \(h=2^{-k}d\), \(k\ge0\), with \(h\ge\sqrt m\), let \(I_h\)
be the image under \(X(t,\cdot)\) of \([a_0+h/2,a_0+h]\).
These spatial intervals have disjoint interiors and length at most
\(C h^3\). Across the endpoints of \(I_h\) the absolute increment of
\(w\) is at least \(c_0h/8\), while that of \(z\) is at most
\(\|z_x\|_\infty |I_h|\). Decreasing \(d\) once, the identity
\(2u=w+z\) gives an absolute velocity increment of at least \(c_1h\)
on every such interval.

For \(1/2<\sigma<1\) and \(I=[l,r]\), the endpoint estimate is
\[
 |f(r)-f(l)|^2\le C_\sigma |I|^{2\sigma-1}
 [f]_{\dot H^\sigma(I)}^2,\qquad
 [f]_{\dot H^\sigma(I)}^2
   =\int_I\!\int_I\frac{|f(x)-f(y)|^2}{|x-y|^{1+2\sigma}}\,dx\,dy .
\]
Indeed, for intervals of lengths \(2^{-j}|I|\) nested at one endpoint,
the difference of consecutive averages is at most
\(C(2^{-j}|I|)^{\sigma-1/2}[f]_{\dot H^\sigma(I)}\) by
Cauchy--Schwarz. Summing this geometric series from each endpoint to the
average over \(I\) proves the estimate. At \(\sigma=5/6\) it gives
\[
 [u(t)]_{\dot H^{5/6}(I_h)}^2
     \ge c_2\,h^2/|I_h|^{2/3}\ge c_3,\qquad c_2,c_3>0 .
\]
Summing over the disjoint \(I_h\) yields a squared global seminorm at
least \(b\log(1/m)-B\), and \(m\le C/M(t)\) proves
\eqref{eq:cusp-sob-lower}.

Finally \(r=-w_x/\mu\) obeys
\(D_+r=\mu r^2/2+\phi_{xx}/\mu\).
The right-hand side is positive above a fixed threshold. Any value of
\(r\) above this threshold persists as a lower bound along its
characteristic up to \(T\). Hence unbounded \(M(t)\) as \(t\uparrow T\)
implies \(M(t)\to\infty\), and \eqref{eq:cusp-sob-lower} gives the
claimed divergence.\hfill\(\square\)

\paragraph{The index $3/2$ for the carrier examples.}
There is also an argument at $s=3/2$ that applies directly to
Theorem~\ref{thm:breaking} without assuming that the opposite slope
stays bounded. Put $W=(c\log\rho,u)$ and fix an integer $m\ge3$.
If $\sup_{t<T_{\max}}\|W(t)\|_{H^{3/2}}\le K$, splitting the
Fourier integral for $W_x$ at $R=(e+\|W\|_{H^m})^{1/(m-3/2)}$
gives
\[
 \|W_x\|_\infty\le C_m\big[1+K\sqrt{\log(e+\|W\|_{H^m})}\big].
\]
Indeed the low-frequency Cauchy--Schwarz integral costs
$O(\sqrt{\log(2+R)})$ and the tail costs
$O(R^{3/2-m}\|W\|_{H^m})$. The continuation estimate in
Section~\ref{sec:compression} then gives
$Y'\le C_{m,K}(1+\sqrt Y)$ for $Y=\log(e+\|W\|_{H^m})$.
This keeps $Y$ bounded up to the finite $T_{\max}$, contradicting
classical breakdown. Tame composition on the attained positive
density range therefore gives
$\limsup_{t\uparrow T_{\max}}\|(\rho-1,u)(t)\|_{3/2}=\infty$.

\subsection{Norm inflation before the first singular time}

Fix the isothermal sound speed $c>0$. For every $1/2\leq s<3/2$
and every $0<\delta<1$, $M>0$, $t_0>0$, there are smooth compactly
supported perturbations with
\[
  \|(\rho_0-1,u_0)\|_{H^s}<\delta
  \quad\hbox{and}\quad
  \|u(t)\|_{H^s}>M
\]
at some $0<t<t_0$ within the classical existence interval.
We compare with a scalar Burgers solution on an interval strictly
preceding its first shock. This is related to the small-dispersion
argument of Christ, Colliander and Tao \cite{CCT} and its use by Hur
\cite{Hur} for fractional KdV equations. Here we arrange for a whole
interval of labels to collapse in the Burgers limit to reach $s=1/2$.

Choose $F\in C_c^\infty(\mathbb R)$ with $F'=-2$ on $[-1,1]$ and
$F'>-2$ elsewhere. Let $B_\tau+BB_y/2=0$, $B(0)=F$. For $0\le\tau<1$,
\[
  B(\tau,X_\tau(q))=F(q),\qquad X_\tau(q)=q+\tfrac12\tau F(q).
\]
At $\tau=1$ the interval $[-1,1]$ collapses to a point. The limiting
profile $B_*$ has one-sided values $F(-1)$ and $F(1)$ there, differing
by $4$. These profiles have a common bounded support and a uniform
amplitude bound, so $B(\tau)\to B_*$ in $L^1\cap L^2$ as $\tau\uparrow1$.
The two sides of the jump contribute at least a positive multiple of
$\int_0^r\int_0^r(p+q)^{-2}\,dp\,dq=\infty$ to the squared
$\dot H^{1/2}$ seminorm. Consequently the Fourier integral of
$|\xi|^{2s}|\widehat B_*(\xi)|^2$ over $|\xi|>1$ diverges for
every $s\geq1/2$. In particular, for any $A>0$ one can choose
$0<\tau_0<1$ and a Schwartz test function $\psi$ with smooth Fourier
transform compactly supported away from zero such that
\[
   \|\psi\|_{\dot H^{-s}}=1,\qquad
   |\langle B(\tau_0),\psi\rangle|>A .
\]
Indeed, first use duality on a bounded frequency annulus for $B_*$,
then use $L^2$ convergence at fixed $\psi$.

Write $w=u+c\log\rho$, $z=u-c\log\rho$. For a length $0<\ell\leq1$
and amplitude $0<a\leq1$, take $w_0(x)=aF(x/\ell)$ and $z_0=0$.
Set $y=(x-ct)/\ell$, $\tau=at/\ell$, $w=aW$, $z=aZ$, and
$v=(W+Z)/2$. With $t=\ell\tau/a$, the scaled force is
\[
  G(\tau,y)=-\frac{\ell}{a^2}\phi_x(t,ct+\ell y).
\]
The exact equations become
\[
  (\partial_\tau+v\partial_y)W=G,\qquad
  (\partial_\tau+(v-2c/a)\partial_y)Z=G .
\]
For each fixed $0<\tau_0<1$, if $a$ is bounded by a sufficiently
small constant and $\ell/a$ is sufficiently small, the exact solution
exists up to $\tau_0$ and
\[
   \sup_{0\leq\tau\leq\tau_0}
   \big(\|W-B\|_{C^1}+\|Z\|_{C^1}\big)\leq C_{\tau_0}\ell/a .
\]
Here $a$ can be chosen small depending only on $c$ and $\|F\|_\infty$.
To see the estimate, bootstrap that the sum on the left is at most one.
Then $\|\rho-1\|_\infty\leq C a$, since
$\rho=\exp(a(W-Z)/(2c))$. The maximum principle for
$-\phi_{xx}+e^\phi=\rho$ gives $\|\phi\|_\infty\leq C a$, and the
equation gives $\|\phi_{xx}\|_\infty\leq C a$. The one-dimensional
interpolation inequality
$\|\phi_x\|_\infty^2\leq C\|\phi\|_\infty\|\phi_{xx}\|_\infty$
then implies $\|G\|_{C_y^1}\leq C\ell/a$.
For $R=W-B$ the transport source is $G-(R+Z)B_y/2$. Apply the
characteristic estimate to $R,Z$ and their first derivatives.
Their differentiated equations have the additional terms
$-v_y R_y$ and $-v_y Z_y$. The derivatives of $B$ through order two
are bounded on $[0,\tau_0]$, and the constant speed $-2c/a$ drops out
of the estimates. Gronwall's inequality from zero initial error
improves the bootstrap. For fixed $a,\ell$ this also bounds the
physical $C^1$ norms and keeps $\rho$ away from zero, so the classical
continuation criterion gives existence throughout the interval.

For fixed $F$, scaling and smooth composition give
$\|(\rho_0-1,u_0)\|_{H^s}\leq C_s a\ell^{1/2-s}$.
Choose $a=\kappa\delta\ell^{s-1/2}$ with a fixed sufficiently small
$\kappa>0$. This makes the initial norm less than $\delta$ and gives
$\ell/a\to0$ because $s<3/2$. Choose the Burgers time and test
function above with $A>4M/(\kappa\delta)$, then take $\ell$ small.
The uniform convergence to $(B,0)$ and $\psi\in L^1$ imply
$|\langle v(\tau_0),\psi\rangle|>A/4$. At physical time
$t=\ell\tau_0/a<t_0$ one obtains
\[
  \|u(t)\|_{H^s}\geq
  a\ell^{1/2-s}\|v(\tau_0)\|_{\dot H^s}
  \geq \kappa\delta |\langle v(\tau_0),\psi\rangle|>M .
\]

\subsection{Bounds below one half derivative at the breaking time}

\begin{proposition}\label{prop:low-bv}
Let a finite-energy solution with far field $(1,0,0)$ be smooth in
Sobolev spaces on each compact time interval in $[0,T)$, where
$T<\infty$. Suppose
$0<m\leq\rho\leq M$, $|u|\leq M$ on this interval, and the initial
density and velocity have finite total variation. Then
$(\rho-1,u)$ has a strong trace at $T$ in $H^s\times H^s$ for every
$s<1/2$. In addition, throughout $[0,T)$,
\[
 \|(\rho(t)-1,u(t))\|_{L^2\times L^2}
 \leq C_{c,m,M}\|(\rho(0)-1,u(0))\|_{L^2\times L^2}.
\]
This last estimate is independent of $T$ and of the initial variation.
\end{proposition}

\begin{proof}
Use the energy $\mathcal H$ in \eqref{eq:low-energy}, with the initial energy of the data under consideration. The maximum principle gives
$m\leq e^\phi\leq M$. Testing
$-\phi_{xx}+e^\phi-1=\rho-1$ against $\phi$ yields
$\|\phi\|_{H^1}\leq C_{m,M}\|\rho-1\|_2$.
Taylor's theorem on these bounded ranges gives
$\mathcal H\sim_{c,m,M}\|(\rho-1,u)\|_{L^2\times L^2}^2$.

Write $R_\pm=u\pm c\log\rho$, $p_\pm=\partial_xR_\pm$ and $v=\phi_x$.
Differentiating the elliptic equation gives $-v_{xx}+e^\phi v=\rho_x$.
To estimate variation before knowing that $p_\pm(t)\in L^1$, set
$w_\eta(x)=\exp(-\eta\sqrt{1+x^2})$ and
$\|f\|_{1,\eta}=\int w_\eta|f|\,dx$. These integrals are finite on
every smooth Sobolev interval compactly contained in $[0,T)$.
Testing $-(|v|)_{xx}+e^\phi|v|\leq|\rho_x|$ against $w_\eta$
and using $|w_\eta''|\leq(\eta+\eta^2)w_\eta$ gives
\[
 (m-\eta-\eta^2)\|v\|_{1,\eta}\leq\|\rho_x\|_{1,\eta}.
\]
The test follows by smooth approximation of the absolute value and a
spatial cutoff tending to one. For $G(x)=e^{-|x|}/2$ we have
$v_x=G'*(\rho_x+(1-e^\phi)v)$.
Since $w_\eta(x)\leq e^{\eta|x-y|}w_\eta(y)$, weighted convolution
gives $\|v_x\|_{1,\eta}+\|v\|_{1,\eta}\leq C_{m,M}\|\rho_x\|_{1,\eta}$
uniformly for sufficiently small $\eta>0$.

The differentiated transport equations imply
\[
 \partial_t|p_\pm|+\partial_x\big((u\pm c)|p_\pm|\big)\leq |v_x|.
\]
Set $V_\eta=\|p_+\|_{1,\eta}+\|p_-\|_{1,\eta}$.
Using $|w_\eta'|\leq\eta w_\eta$ and
$|\rho_x|\leq M(|p_+|+|p_-|)/(2c)$ gives
$V_\eta(t)\leq e^{Ct}V_\eta(0)$, with $C$ independent of $\eta$.
Monotone convergence as $\eta\downarrow0$ now bounds the variation of
both $R_\pm$, hence of $\rho$ and $u$, uniformly through $t<T$.
It also bounds $\|v\|_1$. Since
$\partial_tR_\pm=-(u\pm c)p_\pm-v$, we have a uniform $L^1$ bound for
$(\rho_t,u_t)$. Thus time differences of $(\rho,u)$ are $O(|t-t'|)$
in $L^1$ and $O(|t-t'|^{1/2})$ in $L^2$ by the amplitude bounds.

For $f=\rho-1,u$, the variation bound gives
$|\widehat f(\xi)|\leq C\operatorname{TV}(f)/|\xi|$ for $\xi\ne0$.
Together with the $L^2$ bound this gives a uniform $H^r$ bound for
every $0<r<1/2$. Interpolation with the $L^2$ Cauchy estimate gives
the strong trace for $0<s<r$. The $L^2$ trace also gives the result
for $s\leq0$.
\end{proof}

The breaking data in Theorem~\ref{thm:breaking} have finite initial
variation because the carrier profiles and their first derivatives
decay exponentially at each fixed amplitude and the perturbation of
the Riemann invariant is smooth and compactly supported. Compactly
supported smooth perturbations of the constant state also meet the
variation hypothesis. For $0<s<1/2$ the bound above depends on the
initial variation and on $T$. The trace gives a value at the first
singular time. Its evolution beyond that time is a separate question.

\medskip
\bibliographystyle{amsalpha}
{\linespread{1.00}\selectfont\raggedright
\bibliography{EP_sharp}
}
\end{document}